\documentclass[11pt,a4paper]{article}
\usepackage[T1]{fontenc}
\usepackage{lmodern}
\usepackage{microtype}
\usepackage{amsmath,amssymb,amsthm}
\usepackage[hmargin=23.1mm,top=25mm,bottom=25mm,headheight=14pt]{geometry}
\usepackage{xcolor}
\usepackage{booktabs,array}
\usepackage{hyperref}
\definecolor{ink}{RGB}{33,65,86}
\hypersetup{bookmarksdepth=2,bookmarksnumbered=true,colorlinks=true,linkcolor=ink,citecolor=ink,urlcolor=ink,
pdfauthor={Bo Zhang},pdftitle={Categorical motivic spectra and categorical motives}}
\numberwithin{equation}{section}
\newtheorem{introtheorem}{Theorem}

\newtheorem{theorem}{Theorem}[section]
\newtheorem{proposition}[theorem]{Proposition}
\newtheorem{lemma}[theorem]{Lemma}
\newtheorem{corollary}[theorem]{Corollary}
\newtheorem{conjecture}[theorem]{Conjecture}
\theoremstyle{definition}
\newtheorem{definition}[theorem]{Definition}
\newtheorem{remark}[theorem]{Remark}
\newtheorem{example}[theorem]{Example}
\makeatletter
\renewcommand*\l@section{\@dottedtocline{1}{0pt}{2.45em}}
\makeatother
\begin{document}

\thispagestyle{plain}
\begin{center}
{\huge\bfseries Categorical motivic spectra\\[3pt]and categorical motives\par}
\vspace{10pt}
{\large Bo Zhang\par}
\end{center}
\begin{abstract}
We develop a theory of categorical motivic spectra over quasi-compact
quasi-separated derived schemes. Using twisted framed correspondences
and categorical spectra, we construct the category
\(\mathrm{PCatSH}(S)\) of premotivic categorical spectra. We give
concrete conditions characterizing the compatible monoidal reflective
localizations of \(\mathrm{PCatSH}\) in which finite direct images
and Thom-twisted smooth pushforwards extend to a six-functor formalism
via the canonical comparison maps. The least such localization defines
the category \(\mathrm{CatSH}(S)\) of categorical motivic spectra.
For a commutative semiring \(R\), we construct the categorical
Eilenberg--Mac Lane spectrum \(HR_S\) and develop the six-functor
formalism for its modules, which we call categorical motives.

We identify the category \(\mathrm{MS}(S)\) of non-\(\mathbb A^1\)-invariant
motivic spectra with the full subcategory of \(\mathrm{PCatSH}(S)\)
consisting of objects satisfying the projective bundle formula for
\(\mathbb P^1\). This identifies \(\mathrm{MS}\) as a compatible
monoidal reflective localization in which direct image and exceptional
direct image agree for every proper morphism. In particular, we obtain
a full six-functor formalism for non-\(\mathbb A^1\)-invariant motivic
spectra.

We construct categorical Thom spectra and categorical algebraic
\(K\)-theory and study their realization under the canonical functor
from \(\mathrm{CatSH}(S)\) to \(\mathrm{MS}(S)\). Over bases of finite
Krull dimension we prove locality for the additive group completions
of vector bundles and finite syntomic schemes, and for \(HR_S\)
with arbitrary semiring coefficients. We introduce a categorical
Postnikov bifiltration and identify the layer of vector bundles in
bidegree \((0,0)\) with \(H\mathbb N_S\). We compute the mapping modules from smooth categorical motives to all Tate
twists of the unit with Boolean coefficients.
\end{abstract}

\begingroup
\linespread{0.95}\normalsize
\setlength{\parskip}{0pt}
\tableofcontents
\endgroup
\clearpage

\section{Introduction}\label{sec:intro}

Stable homotopy theory grew out of the study of phenomena that
persist under repeated suspension. Its basic objects, spectra,
organize successive deloopings of pointed spaces and represent
generalized cohomology theories. Morel and Voevodsky's motivic
homotopy theory \cite{mv} made it possible to pursue the same
questions in algebraic geometry. Over a scheme \(S\), one starts
with smooth \(S\)-schemes, imposes Nisnevich descent and
\(\mathbb A^1\)-invariance, and stabilizes with respect to the
pointed projective line. The resulting stable motivic homotopy
category \(\mathrm{SH}(S)\) varies with \(S\) by the six operations.

A second development extends the notion of a spectrum itself.
In the theory of categorical spectra introduced by Stefanich
\cite[Chapter~13]{stefanich}, the levels of a spectrum are pointed
higher categories. Taking loops means taking the endomorphisms of
the distinguished object. This construction allows noninvertible
morphisms in every categorical dimension. Masuda \cite{catsp}
developed the monoidal theory of the resulting category
\(\mathrm{CatSp}\), using a stabilization of the Gray tensor product.
Together these developments suggest a question.
\begin{quote}
\itshape What is the algebro-geometric analogue of a categorical
spectrum, and how should it vary with the base scheme?
\end{quote}

The requirement that the theory admit the six operations guides
our answer. We want to push forward along finite maps and to
integrate along smooth maps with the appropriate Thom twist.
These prescriptions must agree whenever they describe the same
morphism. We also want to retain information such as a perfect
complex with its automorphisms, or the additive monoid of a
semiring, before passing to additive group completion or
\(\mathbb A^1\)-localization.

\subsection{Framed transfers and the six operations}

Voevodsky's finite correspondences supply transfers for motives
\cite{voevodsky}. Framed correspondences provide transfers in
stable motivic homotopy theory itself. In the description of
Elmanto, Hoyois, Khan, Sosnilo and Yakerson \cite{framed,cobordism},
a framing is a path in algebraic \(K\)-theory trivializing the class
of a cotangent complex. We allow a virtual bundle on each end of a
correspondence. Their difference accounts for the cotangent class
of the finite leg. This allows transfers along derived zero loci
and makes the Tate twist invertible from the outset.

There is an independent reason to work before imposing
\(\mathbb A^1\)-invariance. Algebraic \(K\)-theory of singular
schemes and several cohomology theories of interest in arithmetic
geometry are sensitive to this distinction. Annala and Iwasa
\cite{annala-iwasa} studied motivic spectra in this generality.
Annala, Hoyois and Iwasa \cite{ahi,ati} developed algebraic
cobordism and Atiyah duality in the category \(\mathrm{MS}(S)\) of
non-\(\mathbb A^1\)-invariant motivic spectra. Their ambidexterity
theorem identifies the Thom-twisted smooth pushforward with direct
image for smooth projective maps. As they point out in
\cite[Introduction]{ati}, the usual closed--open localization
theorem used to construct the six operations in \(\mathrm{SH}\)
is unavailable in this generality.

We construct the exceptional operations by comparing finite and
smooth factorizations. One of our main results identifies
\(\mathrm{MS}(S)\) inside the resulting theory by a single projective
bundle formula. This gives exceptional operations for all finite-type
morphisms and identifies exceptional and ordinary direct images
for every proper morphism.

\subsection{The construction and the main theorems}

Let \(\mathrm{dSch}\) denote the category of quasi-compact
quasi-separated derived schemes. A test over \(S\) consists of a
smooth \(S\)-scheme \(X\) of finite presentation and a point
\(\alpha\in K(X)\). A correspondence from \((X,\alpha)\) to
\((Y,\gamma)\) is a span with \(p\) finite quasi-smooth and a path
\[
 X\xleftarrow{p}Z\xrightarrow{g}Y,\qquad
 [L_{Z/X}]+g^*\gamma\simeq p^*\alpha .
\]
At twists \(a,b\in\mathbb Z\) the virtual dimension of \(p\)
is \(a-b\). Thus \(j\) equations define a correspondence
from twist \(a\) to twist \(a+j\), even when the equations do not
form a regular sequence.

Let \(m(X,\alpha)\) denote the Nisnevich reflection of the
additive representable in the category \(\mathcal G(S)\) of
sheaves on these tests. With \(\mathbb F\) the monoidal unit of
\(\mathrm{CatSp}\), set
\[
 \mathrm{PCatSH}(S)=\mathrm{CatSp}\otimes\mathcal G(S),\qquad
 \Pi_S(X,\alpha)=\mathbb F\boxtimes m(X,\alpha).
\]
Write \(\Pi_S(X)=\Pi_S(X,0)\) and \(T_S=\Pi_S(S,1)=\mathbf1_S(1)[2]\).
The twists \(1\) and \(-1\) give mutually inverse objects.
Theorems~\ref{thm:compact} and~\ref{thm:coherent-pullback}
give compact generators and functoriality under arbitrary pullback.
The generators test every categorical dimension, a point illustrated
by Example~\ref{ex:cells}.

\begin{introtheorem}[Exceptional direct images]\label{intro:six}
In a compatible monoidal reflective localization of
\(\mathrm{PCatSH}\), the exchange and zero-section maps
\eqref{six:exchange} and~\eqref{six:zero} are invertible if and only
if all canonical comparisons for squares with finite horizontal
and smooth vertical arrows are invertible. There is a least such
localization
\[
 L_S^0:\mathrm{PCatSH}(S)\longrightarrow\mathrm{CatSH}(S).
\]
In every such system \(D_!\), the prescriptions
\[
 f_!=f_*\quad(f\ \text{finite}),\qquad
 p_!A=p_\sharp\bigl(A\otimes\operatorname{Th}(-[\Omega_p])\bigr)
       \quad(p\ \text{smooth})
\]
extend by these comparisons to a six-functor formalism.
\end{introtheorem}

More precisely, \(u^*\dashv u_*\) exists for every morphism and
\(u_!\dashv u^!\) for every morphism of finite type, including
nonseparated morphisms. The action of correspondences
\[
 \operatorname{Corr}(\mathrm{dSch},\mathrm{all},\mathrm{ft})
 \longrightarrow\operatorname{Pr}^{\mathrm L},\qquad
 (X\xleftarrow{a}W\xrightarrow{b}Y)\longmapsto b_!a^*
\]
encodes composition and derived base change. The projection
formulas and internal Homs take account of both orders of the Gray
product (Theorems~\ref{six:main} and~\ref{six:least}).
We call the objects of \(\mathrm{CatSH}(S)\) \emph{categorical
motivic spectra}.

\begin{introtheorem}[Categorical motives]\label{intro:motives}
For each commutative semiring \(R\) there is a categorical
Eilenberg--Mac Lane spectrum \(HR_S\), natural under arbitrary
pullback. The categories of categorical motives
\[
 \mathrm{CatDM}(S,R)=
 \operatorname{LMod}_{L_S^0(HR_S)}\bigl(\mathrm{CatSH}(S)\bigr)
\]
admit the six operations. The free module functor commutes with
pullback and exceptional direct image.
\end{introtheorem}

The construction starts with locally constant \(R\)-valued
functions and uses finite locally free degrees for transfers.
Induction from twist zero produces \(HR_S\) in
\(\mathrm{PCatSH}(S)\). Its modules there are the categorical
premotives \(\mathrm{PCatDM}(S,R)\)
(Theorem~\ref{thm:modules} and Proposition~\ref{prop:catdm-six}).
Both \(\mathrm{CatSH}\) and \(\mathrm{CatDM}(-,R)\) satisfy
continuity for affine transition maps and are recovered by
Nisnevich sheafification of the left Kan extension of their
restrictions to smooth schemes over \(\mathbb Z\)
(Theorem~\ref{thm:localized-continuity}).
For a \(\mathbb Q_{\geq0}\)-algebra \(R\) the module theory
satisfies \'etale hyperdescent over finite-dimensional bases
(Theorem~\ref{thm:localized-etale}).

For a separated finite-type map \(p\) the diagonal gives a
comparison \(p_!\to p_*\). Invertibility for proper maps is an
additional property. It can fail in \(\mathrm{CatSH}\) even for
the projective line (Proposition~\ref{six:failure}). To obtain a
system with proper agreement, let \(z_0\) be the transfer of the
coordinate origin on \(\mathbb P^1_S\) and let \(\epsilon\) be the
structure graph. The projective bundle formula for \(\mathbb P^1\)
requires locality with respect to
\[
 (\epsilon,z_0):\Pi_S(\mathbb P^1_S)\longrightarrow
                    \mathbf1_S\oplus T_S
\]
and all its tensor translates.

\begin{introtheorem}[The six operations on \(\mathrm{MS}\)]\label{intro:ms}
There are canonical monoidal reflections
\[
 \mathrm{PCatSH}(S)\longrightarrow\mathrm{CatSH}(S)
                  \longrightarrow\mathrm{MS}(S).
\]
The essential image of the composite right adjoint is precisely
the full subcategory of objects satisfying the projective bundle
formula for \(\mathbb P^1\). In particular, non-\(\mathbb A^1\)-invariant
motivic spectra admit a full six-functor formalism, with derived
base change, the projection formula and a canonical equivalence
\(f_!\simeq f_*\) for every proper morphism \(f\).
\end{introtheorem}

The projective bundle formula itself forces additive inverses
and elementary blowup excision (Theorems~\ref{ms:stability}
and~\ref{ms:excision}). To identify the resulting localization
we construct framed transfers on geometric motives and compare
the graph functor with the telescope of the framed kernels.
Theorem~\ref{ms:quotient} states the result, whose proof concludes
in Section~\ref{ms:identification}. The formalism includes the
adjunctions and correspondence action of Theorem~\ref{intro:six}.
It does not require a closed--open localization sequence.
Over classical bases further \(\mathbb A^1\)-localization gives
\(\mathrm{SH}(S)\). Imposing \(\mathbb A^1\)-invariance alone on
\(\mathrm{PCatSH}(S)\) can leave objects supported in a single
twist (Proposition~\ref{prop:rank-affine}).

\subsection{Thom spectra, algebraic \texorpdfstring{\(K\)}{K}-theory and coefficients}

Let \(\mathrm{CatM}_S\) be obtained by freely adjoining adjoints
in every stable dimension to the categorical coefficient of the
unit. A stable tangential structure is a map \(\beta:B\to K\)
of Nisnevich sheaves on smooth tests. Its categorical Thom spectrum
has the formula
\[
 \mathrm{CatM}B_S\simeq\mathrm{CatM}_S\otimes
        \operatorname*{colim}_{(U,b)\in\int B}\Pi_S(U,\beta(b)).
\]
Taking the inclusion of the rank-zero summand gives categorical
algebraic cobordism
\(\mathrm{CatMGL}_S=\mathrm{CatM}_S\otimes\mathrm{FSyn}_S\),
where \(\mathrm{FSyn}_S\) is induced from finite syntomic schemes.

\begin{introtheorem}[Realization]\label{intro:realization}
The canonical realization
\(\Theta_S^0:\mathrm{CatSH}(S)\to\mathrm{MS}(S)\)
takes \(\mathrm{CatM}B_S\) to the Thom spectrum of \(\beta\).
In particular, it takes \(\mathrm{CatMGL}_S\) to algebraic
cobordism. It takes the periodic spectrum \(\mathrm{EKGL}_S\)
of connective perfect complexes to the spectrum representing
nonconnective algebraic \(K\)-theory, with Bott class
\(1-[\mathcal O(-1)]\).
\end{introtheorem}

Theorems~\ref{thm:thom-origin} and~\ref{thm:kgl-origin}
prove the two assertions, since realization factors through
additive group completion. The distinction between a spectrum and
its group completion also matters for locality. Over every base,
integration of sections with finite support proves locality of
\(\mathrm{FSyn}_S\), the categorical Thom spectra, the vector bundle
spectrum \(\mathrm{Vect}_S\) and \(\mathrm{EKGL}_S\)
(Theorem~\ref{thm:thom-locality} and
Proposition~\ref{prop:bounded-locality}). In \(\mathrm{PCatSH}(S)\)
we form the group completions
\[
 \mathrm{MGL}_S=\mathrm{FSyn}_S\otimes\mathbb S,\quad
 \mathrm{kgl}_S=\mathrm{Vect}_S\otimes\mathbb S,\quad
 \mathrm{KGL}_S=\mathrm{EKGL}_S\otimes\mathbb S.
\]
A difference can have finite support even when neither term does.
To handle cancellation we use transfers along graphs of functions.

\begin{introtheorem}[Locality in finite dimension]\label{intro:graph-local}
Let \(S\) be a qcqs derived scheme of finite Krull dimension.
Then \(\mathrm{MGL}_S\), \(\mathrm{kgl}_S\) and \(HR_S\) for every
commutative semiring \(R\) belong to \(\mathrm{CatSH}(S)\).
\end{introtheorem}

Theorem~\ref{thm:graph-locality} proves a general result for objects
induced from ordinary framed tests. Its applications are collected
in Corollary~\ref{cor:graph-named} and Table~\ref{tab:catsh-locality}.
These three families commute with arbitrary pullback
(Propositions~\ref{prop:mgl-base} and~\ref{prop:degree-base}
and Theorem~\ref{thm:kbase}). Locality of the periodic
\(\mathrm{KGL}_S\) remains open even in finite dimension.
For this object reduction modulo a prime detects a failure of
base change even after reflection to \(\mathrm{CatSH}\)
(Corollary~\ref{cor:k-nis-failure}).

Section~\ref{sec:categorical-postnikov-bifiltration} constructs the
categorical Postnikov bifiltration \(P^{m,n}\) on \(\mathrm{CatSH}(S)\).
We index its layers by topological degree \(m\) and Tate weight \(n\).
The two elementary steps are \((1,0)\) and \((2,1)\), corresponding
to the categorical shift and the Tate suspension. Thus the two
quantities ordered independently are \(m-2n\) and \(n\).
Rank induces \(P^{1,0}\mathrm{Vect}_S\simeq H\mathbb N_S\) over
every base. In finite Krull dimension we obtain
\[
 P^{1,0}\mathrm{kgl}_S\simeq H\mathbb Z_S,\qquad
 P^{1,0}HR_S\simeq HR_S
\]
for every commutative semiring \(R\). In all three calculations
the answer is also the layer in bidegree \((0,0)\)
(Theorem~\ref{thm:postnikov-rank}).
Over any nonempty base, \(H\mathbb B_S(q)[p]\) has a single nonzero
layer, in bidegree \((p,q)\). These objects distinguish all stages
of the bifiltration (Proposition~\ref{prop:postnikov-boolean}).

For a commutative ring \(R\) and a classical base \(S\), the comparison
with non-\(\mathbb A^1\)-invariant motivic cohomology
\[
              \Theta_S(HR_S)\longrightarrow HR_S^{\mathrm{mot}}
\]
becomes an equivalence after \(\mathbb A^1\)-localization
(Proposition~\ref{prop:coeffcomparison}). Its integral form before
this localization is Conjecture~\ref{conj:coeff}.

The Boolean semiring \(\mathbb B\) gives a different class of
examples. For a smooth \(X/S\), Theorem~\ref{thm:boolean-local-hom}
computes
\[
 \bigl[M_{\mathbb B}(X),\mathbb B_S(q)[2q]\bigr]_{H_{\mathrm{cat}}(\mathbb B)}.
\]
It vanishes for \(q<0\). In degree zero it records clopen subsets
of \(X\), with union as addition. In degree \(q>0\) it is obtained
from finite quasi-smooth schemes of virtual dimension \(-q\)
by imposing finite syntomic covering relations and Nisnevich descent.
We relate these transfers to supports of perfect complexes
(Theorem~\ref{thm:support}) and prove conservativity of extension
of the ground field for Boolean premotives (Theorem~\ref{thm:fields}).

\paragraph{Acknowledgment of AI assistance.}
OpenAI's GPT models played a substantial role in the development
of the mathematical theory presented in this paper, including
the formulation of definitions, the discovery of mathematical
arguments, the development of proofs, and the preparation of the
manuscript. The author takes responsibility for the mathematical
content of the paper.

\paragraph{Conventions.}
Categories, limits, colimits and Kan extensions are understood in the
\(\infty\)-categorical sense. We write \(\operatorname{Map}\) for a mapping space and
\(\operatorname{map}\) for an ordinary mapping spectrum. For the
enrichment in categorical scalar modules we use
\([M,N]_{H_{\mathrm{cat}}(R)}\) as in Section~\ref{sec:coeff}.
We write \(+\) for adjoining
a disjoint basepoint, and \(\simeq\) as a superscript for passage to
the maximal subgroupoid. We abbreviate quasi-compact and quasi-separated
to qcqs. Unless a classical or analytic base is specified, schemes are
derived schemes over animated commutative rings. Fiber products are
derived. Finiteness, finite type, separatedness and properness of a
morphism are tested on classical truncations. Smooth morphisms are
taken to be of finite presentation.

\clearpage
\phantomsection
\addcontentsline{toc}{section}{Notation}
\section*{Notation}
\noindent
Here \(S\) is the base, \(X\) a smooth test and \(R\) a commutative semiring.
The page numbers link to definitions and explanations.
\par\medskip
\begingroup
\small
\renewcommand{\arraystretch}{1.31}
\setlength{\tabcolsep}{4pt}
\noindent
\begin{tabular}{@{}>{\raggedright\arraybackslash}p{.321\linewidth}>{\raggedright\arraybackslash}p{.579\linewidth}r@{}}
\toprule
\textbf{Symbol} & \textbf{Meaning} & \textbf{Page}\\
\midrule
\multicolumn{3}{@{}l}{\textbf{Correspondences and twists}}\\
\(\mathrm{Corr}^{\mathrm{tw}}(S)\) & Twisted framed correspondences over \(S\) & \pageref{def:twisted}\\
\(m(X,\alpha),\ \tau\) & Nisnevich representable and \(m(S,1)\) & \pageref{def:geometric}\\
\(J=Lj_!\) & Induction from ordinary framed tests & \pageref{def:geometric}\\
\(\Pi_S(X,\alpha)\) & Categorical suspension spectrum of a test & \pageref{def:catsh}\\
\(T_S=\mathbf 1_S(1)[2]\) & Tate suspension, with \(E(q)[p]=(T_S^{\otimes q}\otimes E)[p-2q]\) & \pageref{def:catsh}\\
\midrule
\multicolumn{3}{@{}l}{\textbf{Categorical spectra and coefficients}}\\
\(\mathbb F,\ \mathbb S\) & Gray unit and its additive group completion & \pageref{prop:group-completion}\\
\(A_{S,R},\ H^{\mathrm{geom}}_{S,R}\) & Locally constant functions with degree transfers and their induction \(JA_{S,R}\) & \pageref{def:motives}\\
\(H_{\mathrm{cat}}(R),\ D(R)\) & Categorical scalar and its category of left modules & \pageref{eq:base-coefficient-action}\\
\(HR_S\) & Categorical coefficient \(\mathbb F\boxtimes H^{\mathrm{geom}}_{S,R}\) & \pageref{def:motives}\\
\(H_{\mathrm{top}}(V),\ HR_S^{\mathrm{mot}}\) & Ordinary Eilenberg--Mac Lane spectrum and motivic cohomology with ring coefficients & \pageref{eq:realized-coeff}\\
\midrule
\multicolumn{3}{@{}l}{\textbf{Premotivic and motivic categories}}\\
\(\mathrm{PCatSH}(S),\ \mathrm{CatSH}(S)\) & Premotivic categorical spectra and their localization \(L_S^0\) by the two tests & \pageref{six:least}\\
\(\mathrm{PCatDM}(S,R)\) & Categorical premotives with coefficients in \(R\) & \pageref{def:motives}\\
\(\mathrm{CatDM}(S,R),\ R_S\) & Categorical motives and their tensor unit & \pageref{def:catdm}\\
\(M_R^{\mathrm{pre}}(X,\alpha),\ M_R(X,\alpha)\) & Free premotive and its motivic reflection & \pageref{def:catdm}\\
\([M,N]_{H_{\mathrm{cat}}(R)}\) & Mapping module in \(D(R)\) for the right scalar action & \pageref{eq:local-mapping-module}\\
\midrule
\multicolumn{3}{@{}l}{\textbf{Named spectra and realization functors}}\\
\(\mathrm{CatM}B_S\) & Categorical Thom spectrum of a map \(B\to K\) & \pageref{def:cat-thom}\\
\(\mathrm{FSyn}_S,\ \mathrm{MGL}_S\) & Finite syntomic schemes and group completion & \pageref{def:catmgl}\\
\(\mathrm{Vect}_S,\ \mathrm{EKGL}_S\) & Vector bundles and connective perfect complexes & \pageref{def:periodic}\\
\(\mathrm{kgl}_S,\ \mathrm{KGL}_S\) & Their respective additive group completions & \pageref{def:group-kgl}\\
\(\mathrm{catkgl}_S,\ \mathrm{CatKGL}_S\) & Vector bundles and complexes with adjoints & \pageref{def:periodic}\\
\(\Theta_S=\Theta_S^0 L_S^0\) & Realization in \(\mathrm{MS}(S)\) & \pageref{ms:quotient}\\
\(\Theta_{S,R}\) & Realization with motivic cohomology coefficients & \pageref{thm:coefficient-modules}\\
\(HR_B^{\mathrm{an}}\) & Analytic coefficient on a derived analytic space \(B\) & \pageref{def:an-motives}\\
\(\rho_S,\ \rho_{S,R}\) & Complex analytic realization of spectra and motives & \pageref{sec:analytic}\\
\midrule
\multicolumn{3}{@{}l}{\textbf{Localizations and the categorical Postnikov bifiltration}}\\
\(g_S\) & Additive group completion & \pageref{prop:group-completion}\\
\(P^U,\ P^{m,n}\) & Localization for an upper set and a principal stage & \pageref{def:postnikov-bifiltration}\\
\((m,n)\preceq(p,q)\) & \(m-2n\leq p-2q\) and \(n\leq q\) & \pageref{eq:postnikov-order}\\
\(\operatorname{gr}^{m,n}\) & Layer of topological degree \(m\) and Tate weight \(n\) & \pageref{def:postnikov-layer}\\
\bottomrule
\end{tabular}
\endgroup

\clearpage
\part{Premotivic categorical spectra and categorical premotives}
\section{Twisted framed correspondences and premotivic categorical spectra}
\label{sec:foundations}

\subsection{The correspondence category}

Let \(\mathrm{dSch}\) be the \(\infty\)-category of quasi-compact
quasi-separated derived schemes, with all morphisms. We work over
animated commutative rings. All fiber products of schemes are derived,
and \(t_0 X\) denotes the classical truncation of \(X\). A morphism
is finite if its classical truncation is finite \cite{virtual}. In particular, this
condition does not impose any bound on higher homotopy sheaves.
Nisnevich covers are families of derived \'etale maps inducing
Nisnevich covers on classical truncations. We use the equivalence of
the small \'etale sites of \(X\) and \(t_0X\), which carries the
Nisnevich topology to the Nisnevich topology.

Take schemes in a fixed universe and work in a larger universe for
diagrams of presentable categories. The categories of tests below
are essentially small, since the vertices and the finite quasi-smooth
supports are of finite presentation. One can first form spans in the
larger universe and then restrict the vertices.

We take \(\mathrm{Cat}_\infty\) with its Cartesian product when
forming \(\operatorname{CAlg}(\mathrm{Cat}_\infty)\). Its commutative
algebras are symmetric monoidal categories, and its morphisms of
algebras are strong symmetric monoidal functors.

Fix \(S\in\mathrm{dSch}\). Let \(\mathrm{Sm}_S\)
denote the \(\infty\)-category of smooth derived \(S\)-schemes of finite presentation.
For a derived scheme \(Z\) write \(K(Z)\) for the algebraic \(K\)-theory
space of perfect complexes on \(Z\). We use addition in this space,
including its paths coming from exact triangles. A twist is a point
of \(K(Z)\). A choice of identification of two twists is part of the
geometry of a correspondence.

\begin{definition}\label{def:twisted}
The objects of \(\mathrm{Corr}^{\mathrm{tw}}(S)\) are pairs
\((X,\alpha)\) with \(X\in\mathrm{Sm}_S\) and \(\alpha\in K(X)\).
A morphism \((X,\alpha)\to(Y,\gamma)\) is a span of derived
\(S\)-schemes with a path
\begin{equation}\label{eq:framing}
 X\xleftarrow{p}Z\xrightarrow{g}Y,\qquad
 [L_{Z/X}]+g^*\gamma\simeq p^*\alpha
 \quad\text{in }K(Z).
\end{equation}
The map \(p\) is finite quasi-smooth. We take the
space of these data, including equivalences of supports and all
homotopies. We call \(Z\) the support and \(g\) the map to the target,
or the label when the framing has already been specified.
Write \((X,a)\) for the twist \(a[\mathcal O_X]\) for \(a\in\mathbb Z\).
\end{definition}

All fiber products of supports are derived. For a second correspondence
\(Y\xleftarrow{q}W\xrightarrow{k}V\) with target twist \(\delta\),
write \(u,v\) for the projections of \(Z\times_Y W\). Transitivity gives
\[
 [L_{Z\times_Y W/X}]+v^*k^*\delta
 \simeq u^*[L_{Z/X}]+v^*([L_{W/Y}]+k^*\delta)
 \simeq u^*p^*\alpha .
\]
\begin{proposition}[The family of twisted correspondences]
\label{prop:twisted-family}
There is a functor
\[
 \mathrm{Corr}^{\mathrm{tw}}\colon\mathrm{dSch}^{\mathrm{op}}
       \longrightarrow\operatorname{CAlg}(\mathrm{Cat}_\infty)
\]
with objects and arrows as in Definition~\ref{def:twisted}. Its
values are semiadditive, its transition functors preserve finite
sums, and tensor product distributes over finite sums. For
\(f:S'\to S\) write \(b_f\) for the transition functor. It sends
\((X,\alpha)\) to \((X',\alpha|_{X'})\), where \(X'=X\times_S S'\),
and a correspondence to its derived base change with the pulled-back
framing. The graph functors
\[
 \int_{\mathrm{Sm}_S}K\longrightarrow\mathrm{Corr}^{\mathrm{tw}}(S)
\]
are symmetric monoidal and natural in \(S\). The source is the
category of elements of the space-valued presheaf \(K\), with
exterior product given by addition of pulled-back classes.
\end{proposition}

\begin{proof}
We use the labelled span construction of
\cite[Appendix~B]{cobordism}. We give the labels and their
functoriality explicitly to fix the sign of the twist and the
compatibility with arbitrary base change.

\emph{The underlying spans.}
Over \(S\) use the triple of derived \(S\)-schemes, finite quasi-smooth
morphisms, and arbitrary morphisms. The last
two classes specify the left and right legs. Both contain identities,
are closed under composition, and are stable under derived pullback.
For the finiteness condition this follows by taking truncations.
An \(n\)-simplex of spans consists of objects \(Z_{ij}\) for
\(0\leq i\leq j\leq n\) with maps to subintervals, whose canonical maps
\[
 Z_{ik}\longrightarrow Z_{ij}\times_{Z_{jj}} Z_{jk}
             \qquad (i\leq j\leq k)
\]
are equivalences. Maps toward the left and right endpoints belong
to the respective classes. Faces and degeneracies are restriction of
interval diagrams. For now allow all derived schemes at the vertices
\(Z_{ii}\).

\emph{The labels.}
For a chain \(\sigma=(V_0\leftarrow\cdots\leftarrow V_n)\)
of left legs, put \(p_{ij}:V_j\to V_i\). A relative filtration is a
diagram of perfect complexes \(F_i\) on \(V_i\) with compatible arrows
\(p_{ij}^*F_i\to F_j\). Write \(\operatorname{Filt}_\sigma\) for its
stable category and \(\operatorname{Gap}_\sigma\) for the full
subcategory with \(F_0=0\). The functor from filtrations to the latter
category takes the cofibers of \(p_{0i}^*F_0\to F_i\).
Use the space
\[
 \operatorname{fib}_{[\,L_{V_i/V_0}\,]_{i=0}^n}
 \bigl(K(\operatorname{Filt}_\sigma)
              \longrightarrow K(\operatorname{Gap}_\sigma)\bigr)
\]
of \cite[(B.0.6)]{cobordism}. The indicated point uses the
transitivity maps of relative cotangent complexes. Here \(K\)
also denotes the \(K\)-theory space of a stable category.
By additivity, successive graded pieces identify the displayed arrow
before taking its fiber with projection from
\(\prod_{i=0}^n K(V_i)\) onto the last \(n\) factors. In particular
evaluation at the initial vertex of a labelled chain is an
equivalence onto \(K(V_0)\). For initial value \(\xi\), evaluation at
\(i\) gives \(p_{0i}^*\xi+[L_{V_i/V_0}]\).

For \(\theta:[m]\to[n]\) restrict the filtration along \(\theta\).
On the quotient filtration one also takes the cofiber of the
pullback of its new initial term. For the cotangent filtration these
cofibers are \(L_{V_{\theta(j)}/V_{\theta(0)}}\) by transitivity.
Quotients of quotients are computed by the same pushout diagrams.
This is the simplicial construction of relative filtrations in
\cite[Appendix~B]{cobordism}. Cartesian maps of chains act by
pullback of complexes. The labels on an interval diagram are the
limit of these spaces on its chains of left legs with transition
maps induced by the Cartesian squares, as in
\cite[Definition~B.0.2]{cobordism}. The Segal condition for labels
follows from the initial-vertex equivalence on chains. Hence the
labelled span construction is Segal by
\cite[Proposition~B.0.3]{cobordism}.

Use \(-\alpha\) as the vertex label of \((X,\alpha)\) in that
construction. For an edge the matching path is then
\[
                -p^*\alpha+[L_{Z/X}]\simeq -g^*\gamma .
\]
Translation by \(p^*\alpha+g^*\gamma\) gives
\eqref{eq:framing}, and the inner face in degree two gives the
composition above. With left leg the identity, a graph of
\(v:X\to Y\) with \(\delta:\alpha\simeq v^*\gamma\) uses the inverse
path \(v^*\gamma\simeq\alpha\) in \eqref{eq:framing}.

\emph{The base and the symmetric monoidal structure.}
Index the construction by \(\mathrm{dSch}^{\mathrm{op}}\times
\mathrm{Fin}_*\), where \(\mathrm{Fin}_*\) denotes finite pointed
sets. At \((S,I_+)\) take \(I\) copies of the triple with the product
of their label spaces. For \(f:S'\to S\) and
\(\phi:I_+\to J_+\) first take derived base change to \(S'\).
For each \(j\in J\) take the product over \(S'\) of the resulting
factors indexed by \(\phi^{-1}(j)\), with empty product \(S'\).
These are the finite products in the slices of derived schemes with
their Cartesian transport in the base. They preserve the required
Cartesian squares and both classes of legs. The universal property
of products in the slices identifies any iterated product with the
limit of the one diagram of factors, coherently under refinements.

On each output chain take the direct sum of the input filtrations
pulled back by its projections. These exact functors commute with
the cofiber maps defining the quotient filtrations. They carry the
cotangent points to the cotangent points by derived base change and
the direct sum formula for the cotangent complex of a product.
These identifications are natural on the entire chains. Indeed a
derivation on the product relative to the product of the bases
amounts to a family of derivations on its factors with values in the
same module on the product. Restricting this family gives the
transitivity maps, and regrouping factors gives the same family of
derivations. Thus the representing complexes give the identifications
compatibly with composition of base changes, regrouping, permutations
and empty fibers. Taking \(K\)-theory and the indicated homotopy
fibers gives one diagram of labels, including all simplicial operators.

Apply the functor from labelled triples to simplicial spaces of
\cite[Appendix~B]{cobordism}, as in
\cite[\S4.3, especially 4.3.6]{framed}. The inert projections
exhibit the value at \(I_+\) as the product of \(I\) copies of the
value at \(\{*,1\}\). Passage from Segal spaces to the categories
they present preserves these products. Restrict now to the full
subcategories on smooth finitely presented vertices. These are
preserved by the displayed operations, since smooth morphisms of
finite presentation are closed under base change and finite products.
If \(X'=X\times_S S'\), then the corresponding support is
\(Z\times_X X'\). Its left leg remains finite because truncation
preserves fiber products. Restriction to graphs gives the asserted
natural transformation. Finally spans
split over a disjoint union at either end, and the spaces of twists
and paths split as products. This proves the biproduct assertion.
Products and base change distribute over those decompositions.
In particular a graph arrow with an identification of twists
is a genuine arrow in this diagram, with its identity and
composition homotopies.
\end{proof}

\begin{lemma}[Ranks]\label{lem:rank}
On every nonempty part of a support from rank \(a\) to rank \(b\),
\(\operatorname{vdim}(p)=a-b\leq0\). At equal ranks \(p\) is
finite syntomic. In particular the full subcategory on the objects
\((X,0)\) is the \(\infty\)-category of tangentially framed correspondences
\(\mathrm{Corr}^{\mathrm{fr}}(S)\).
\end{lemma}

\begin{proof}
The equality follows from \eqref{eq:framing}. On a geometric fiber,
a local presentation by \(c\) equations in a smooth scheme of relative
dimension \(r\) gives \(a-b=r-c\). The common zero is isolated on the
fiber, so the height theorem gives \(c\geq r\).
When \(a=b\), base change along \(t_0X\to X\) gives a quasi-finite
quasi-smooth morphism of virtual dimension zero over a classical
scheme. Thus \(Z\times_X t_0X\) is classical and flat over \(t_0X\)
by \cite[Lemma~2.2.1]{cobordism}. This implies flatness over \(X\).
Indeed locally write the finite morphism as \(A\to B\). On an open
where \(B\otimes_A\pi_0A\) is finite free, lift a basis to get
\(A^{\oplus d}\to B\). Its connective cofiber vanishes after tensoring
with \(\pi_0A\), hence vanishes by considering its first nonzero
homotopy group. Consequently \(p\) is finite locally free and
quasi-smooth, as required. The path between zero twists is precisely
a framing of the relative cotangent class by zero.
\end{proof}

Denote the inclusion by \(j_S\), or \(j\) when the base is clear.
The full subcategories on the zero twists are closed under products
and pullback. Hence the \(j_S\) form a natural transformation of
symmetric monoidal categories on \(\mathrm{dSch}^{\mathrm{op}}\).
The objects with arbitrary rank-zero twist can carry a nontrivial
class in \(K_0\). We reserve the term \emph{zero twist} for the
specified zero point of \(K(X)\). For \(b-a=n\geq0\) translation by
\(-a\) identifies the mapping space with
\[
 K_n(X,Y)=\operatorname{Map}_{\mathrm{Corr}^{\mathrm{tw}}(S)}
 ((X,0),(Y,n)).
\]
We call its elements framed kernels of degree \(n\). Thus
\(K_0(-,Y)=h^{\mathrm{fr}}(Y)\) is the ordinary framed representable.
For a function \(f\) on \(X\), the derived zero locus \(Z(f)\to X\)
has cotangent complex \(\mathcal O_{Z(f)}[1]\) over \(X\). Its equation
gives a degree-one kernel to \(S\), or to \(X\) if one retains the
projection as label. We call the kernel for the zero function the
\emph{split zero}. Its truncation is \(X\).

\begin{lemma}[Local equations with a label]\label{lem:equations}
Let \(n\geq0\). Every component of a degree-\(n\) kernel from \(X\)
to \(Y\) is, \'etale locally on \(X\), a finite sum of composites
\[
 (X,0)\longrightarrow(\mathbb A^n\times Y,0)
             \longrightarrow (Y,n).
\]
The first arrow is an ordinary framed correspondence and the second
cuts by the \(n\) coordinates and retains the label in \(Y\).
For general twists one may first choose local trivializations on the
source and on the target near the labels.
\end{lemma}

\begin{proof}
Take a strictly henselian local base at a geometric point of $X$.
The finite truncation of $Z$ splits into local factors. On one factor,
choose an affine open of $Y$ containing the image of its closed point.
The whole factor maps into this open. Embed $Z$ as a derived closed
subscheme of a smooth affine ambient scheme over the local base,
retaining the map to $Y$. Explicitly, use its graph in the product
of the chosen open of $Y$ with an affine space and choose the affine
coordinates to generate the finite algebra of its truncation.
The immersion is quasi-smooth by the cotangent triangle. After
shrinking the ambient scheme about the closed point, it is the
derived zero of $r+n$ functions, where $r$ is the relative dimension
of the smooth ambient scheme
\cite[\S2.3, in particular Proposition~2.3.8]{virtual}.

In the ambient closed fiber the common zero is isolated. Its local ring
is regular of dimension $r$. Choose $r$ independent linear combinations
of the functions which form a system of parameters there. For this
choice one can successively avoid the finitely many minimal primes of
the preceding cuts and the span of the preceding rows. The residue
field of the strictly henselian base is infinite, and the ideal of the
full tuple is primary to the maximal ideal of this local ring.
Complete the rows to an invertible matrix and lift the matrix to the
local base. The first $r$ equations cut out a quasi-finite derived
scheme near the point. The henselian decomposition of a separated
quasi-finite morphism gives the finite local factor through the point.
The decomposition on the truncation gives open and closed derived
factors. The chosen factor has virtual dimension zero and hence is
finite syntomic by the argument of Lemma~\ref{lem:rank}. Denote it by
$V$. The last $n$ equations
on $V$ recover $Z$, with the original label inherited from the ambient
scheme.

The cotangent class of $V$ has rank zero over a local ring and admits
a framing. After a choice, its composite with the coordinate framing
can differ from the prescribed framing on $Z$ by an element of
$K_1(Z)$. By \cite[Lecture~20]{lurie-k}, for a connective local ring this is $K_1$ of its ordinary
truncation, hence the group of units. The map
$\pi_0\mathcal O_V\to\mathcal O_{t_0 Z}$ is a surjective local homomorphism.
Lift the unit and adjust the framing of $V$. The composite framing now
represents the given component of the space of framings, as claimed.
This presents the kernel as a coordinate
zero precomposed with the framed span labelled by the remaining
functions and by $V\to Y$. All the presentation data descend to an
\'etale neighborhood by finite presentation.
\end{proof}

\subsection{Descent and the Tate object}

Let \(\mathcal P^{\mathrm{tw}}(S)\) and \(\mathcal P^{\mathrm{fr}}(S)\)
be the categories of additive presheaves of spaces on these two
correspondence categories. Additive means that finite coproducts
are taken to products, including the empty coproduct. We write
\(h(X,\alpha)\) for the twisted representable. The Yoneda embedding
preserves finite sums, and every additive presheaf is a sifted colimit
of representables. Day convolution preserves colimits separately and
on representables is induced by exterior product.

\begin{definition}\label{def:geometric}
Let \(L:\mathcal P^{\mathrm{tw}}(S)\to\mathcal G(S)\) be the localization
imposing Nisnevich descent on graphs. For each \((X,\alpha)\), the
twist on a test over \(X\) is pulled back from \(\alpha\). For every
finite covering family with disjoint union \(U\to X\) and
\v{C}ech nerve \(U_\bullet\) invert the augmentation
\[
       |h(U_\bullet,\alpha|_{U_\bullet})|\longrightarrow h(X,\alpha).
\]
We use ordinary descent here. Hyperdescent is imposed separately
when specified.
Use the notation
\[
 m(X,\alpha)=Lh(X,\alpha),\qquad m(X)=m(X,0),\qquad
 \tau=m(S,1),\qquad J=Lj_!.
\]
Here \(j_!\) is additive left Kan extension. We use \(L\) also with
other presentable coefficients.
\end{definition}

The covering augmentations are preserved by exterior product with
any test, so \(L\) is symmetric monoidal. Both \(j_!\) and \(J\) are
strong symmetric monoidal by Day convolution. The object \(\tau\)
is invertible with inverse \(m(S,-1)\). More generally every
\((S,\xi)\) is invertible even in the correspondence category.
No \(\mathbb A^1\)-invariance is imposed.

For later comparison we distinguish a further condition. Given
\(U\in\mathrm{Sm}_S\), \(r\geq1\) and \(\xi\in K(U)\), put
\(V=\mathbb A^r_U\), \(\widetilde V=\operatorname{Bl}_{0_U}V\) and
\(E=\mathbb P^{r-1}_U\). The diagram is obtained from the coordinate
blowup over \(\mathbb Z\) by base change. An object satisfies
\emph{elementary blowup excision} if it is local for the maps
\begin{equation}\label{eq:excision}
 h(\widetilde V,\xi)\amalg_{h(E,\xi)}h(U,\xi)\longrightarrow h(V,\xi),
\end{equation}
where the same letter denotes the pullback of \(\xi\) to each term.
This condition is absent from the definitions of \(\mathcal G(S)\)
and \(\mathrm{PCatSH}(S)\).

\begin{lemma}[Bases for descent]\label{lem:basis}
A morphism of additive presheaves on twisted correspondences
is a Nisnevich local equivalence if and only if its restriction
to graphs is one. Restriction to the full subcategory on finite
sums of \((X,a)\), with \(a\in\mathbb Z\) and \(X\) smooth affine of
finite presentation over an affine open of \(S\), induces an
equivalence on Nisnevich sheaves with transfers. Its inverse is
right Kan extension. The claims on detecting Nisnevich
equivalences and on restriction to affine charts also hold on the
ordinary framed category, using just zero twists.

\end{lemma}

\begin{proof}
Every twist admits a path to its rank Zariski locally, by a local
presentation
of a perfect complex by finite free terms. To check descent with
transfers, restrict the representable \v{C}ech nerve of a Nisnevich
cover to all sources. On underlying graphs this is the
\v{C}ech nerve of a locally surjective map. A lift amounts to
lifting the label of a fixed support, retaining the framing.
Over a henselian local source the truncation of the finite support
splits into henselian local factors. The label lifts on each factor,
and \'etaleness lifts it over the derived structure. The lifts
descend to a Nisnevich neighborhood by finite presentation.

We spell out the detection argument. Let \(U\) denote restriction
to \(\int_{\mathrm{Sm}_S}K\) with its canonical commutative monoid
structure on the values, obtained from the biproducts in the
correspondence category. The target consists of graph presheaves
of commutative monoids in spaces carrying disjoint unions to products.
Write \(F\) for the left adjoint, which exists by the adjoint functor
theorem since \(U\) preserves limits and filtered colimits.
The free graph generator at \(T\) represents evaluation at \(T\)
followed by passage to spaces. Thus \(F\) carries it to \(h(T)\).
Locality for the covering augmentations on free graph generators
is exactly descent on underlying spaces. Restriction is conservative. It preserves sifted
colimits by evaluation and finite coproducts by semiadditivity, hence
all colimits. The monad \(UF\) therefore preserves colimits. Nisnevich
sheafification on graph presheaves with commutative monoid values
is computed on the underlying spaces because sheafification is left
exact and the disjoint-union condition follows from descent. The
preceding calculation shows that \(UF\) carries the covering
augmentations on free graph generators to local equivalences.
Consequently it preserves their strongly saturated closure.
If \(U(v)\) is a local equivalence, each
\(F(UF)^n U(v)\) is a local equivalence with transfers, since
\(F\) preserves the generating relations. Realizing the augmented
bar resolution proves the assertion for \(v\), since after \(U\)
the augmentation is split. Conversely \(U\) takes the defining
augmentations to equivalences after graph sheafification by the
lifting argument, and it preserves colimits.

Apply this argument also on the affine integer basis, using finite
Nisnevich covers by affine charts. Their iterated fiber products
over an affine chart remain affine. For an arbitrary twisted test,
restrict the augmentation of a representable covering nerve to that
basis. The same lifting of labels proves that it is a local
equivalence there. By adjunction, right Kan extension of a local
object on the basis is therefore a Nisnevich sheaf on all tests.
The counit is an equivalence by fullness. The unit on sheaves is an
equivalence because it is so on trivializing affine charts, which
cover every test and every intersection of charts.
For a local object on the basis the right extension used here
is additive. In the additive presheaf presentation its value at
\(T\) is the space of maps from the restricted \(h(T)\), and
restriction preserves biproducts. The same proof on the full
subcategory of zero twists uses only finite syntomic supports.
For spectral values one can test descent by every shifted
infinite loop space. Equivalently tensor the presentations by
\(\operatorname{Sp}\), imposing the corresponding relations with
all shifts of the sphere. The equivalence for categorical values
follows by tensoring the equivalence of the localized presentations
with \(\mathrm{CatSp}\).
\end{proof}

\begin{lemma}[Intervals of twists]\label{lem:interval}
For an interval \(I\subseteq\mathbb Z\) let \(\mathcal G_I(S)\) use
only finite sums of integer tests of ranks in \(I\), with the graph
conditions at each rank. Extension by zero from a lower interval is
left Kan extension and from an upper interval is right Kan extension.
Both preserve local objects. The space of maps
\(m(X,a)\to m(Y,b)\) is contractible for \(a>b\) and can be computed
in \(\mathcal G_{[a,b]}(S)\) for \(a\leq b\). Moreover, writing
\(\tau_+\) for the rank-one test over \(S\), we have
\[
 \mathcal G_{[0,\infty)}(S)[\tau_+^{-1}]\simeq\mathcal G(S).
\]
\end{lemma}

\begin{proof}
Extension by zero
from a lower interval is additive left Kan extension, since arrows
from higher levels into it are zero. From an upper interval it is
additive right Kan extension by the dual argument. Both preserve
graph locality since graphs preserve level. Thus for \(a\leq b\)
one computes maps from \(m(X,a)\) to \(m(Y,b)\) entirely in
\(\mathcal G_{[a,b]}\). First the localized target is extended by
zero from ranks \(\leq b\). Within this range restriction to ranks
\(\geq a\) preserves localized representables there, by adjunction
against right extension by zero. For \(a>b\) the mapping space is
contractible. The argument works with spectral values as well.

The cyclic permutation of three trivial lines is homotopic to the
identity on \(\tau_+^3\), since the permutation matrix is trivial in
\(K_1(\mathbb Z)\). The symmetric object criterion
\cite[Corollary~2.22]{robalo} computes inversion by the sequential
colimit of tensoring with \(\tau_+\). On passing to right adjoints
this is the limit of restrictions through the increasing intervals
\([-l,\infty)\). Indeed the adjoint evaluates at the twist increased
by one. Every finite diagram of tests lies in one such interval and
the local conditions are levelwise. The limit is \(\mathcal G(S)\)
by Lemma~\ref{lem:basis}.
\end{proof}

\subsection{Categorical spectra and compact generators}

A categorical spectrum \(E\) is a sequence of pointed
\((\infty,\infty)\)-categories \(E_n\) with equivalences
\(E_n\simeq \operatorname{End}_{E_{n+1}}(*)\), pointed by the
identity. Write \(\Omega^{\infty-n}\) for evaluation at \(n\) and
\(\Sigma^{\infty-n}\) for its left adjoint. We use the stabilized
Gray product on \(\mathrm{CatSp}\) with unit
\(\mathbb F=\Sigma^\infty_+(*)\)
\cite[Definition~3.3.1 and Theorem~4.2.1]{catsp}.
Our shift \([1]\) is left tensoring by \(\mathbb F[1]\).
The tensor product of presentable categories below is that of
\(\operatorname{Pr}^{\mathrm L}\), with exterior product \(\boxtimes\).

\begin{definition}\label{def:catsh}
The category of \emph{premotivic categorical spectra} and the
suspension spectrum of a smooth test are
\[
 \mathrm{PCatSH}(S)=\mathrm{CatSp}\otimes\mathcal G(S),\qquad
 \Pi_S(X,\alpha)=\mathbb F\boxtimes m(X,\alpha),\qquad
 \Pi_S(X)=\Pi_S(X,0).
\]
Its product combines the Gray product and the geometric product.
The tensor unit is \(\mathbf1_S=\Pi_S(S)\).
The Tate object \(T=\mathbb F\boxtimes\tau\) is central and
invertible. For \(q\in\mathbb Z\) put
\(E(q)=(T^{\otimes q}\otimes E)[-2q]\). Thus
\(\Pi_S(X,a)=\Pi_S(X)(a)[2a]\).
\end{definition}

Let \(C_r\) denote the walking \(r\)-cell, the free higher category
on one \(r\)-morphism with its globular boundary. Thus \(C_0\) is
a point, \(C_1\) is the walking arrow and \(C_2\) has two parallel
arrows and a 2-cell between them. Put
\[
 G_{n,r}=\Sigma^{\infty-n}((C_r)_+),\qquad n,r\geq0,
\]
where the subscript \(+\) adjoins a disjoint basepoint.

\begin{theorem}[Canonical compact generators]\label{thm:compact}
For every quasi-compact quasi-separated \(S\), the category
\(\mathrm{PCatSH}(S)\) is compactly generated by the objects
\begin{equation}\label{eq:generators}
 \boxed{\quad
     \Sigma^{\infty-n}((C_r)_+)\boxtimes m(X,a),\qquad
     n,r\geq0,\quad a\in\mathbb Z,\quad X\in\mathrm{Sm}_S .
       \quad}
\end{equation}
One can restrict \(X\) to smooth affine schemes of finite presentation
over affine opens of \(S\). All the objects \(G_{n,r}\boxtimes
m(X,\alpha)\) are compact, including those with nonconstant twists.
The compact objects are exactly the retracts of finite colimits
of the displayed generators. In particular a map is an equivalence
as soon as it induces equivalences on the spaces of maps out of
the generators on this affine basis.
\end{theorem}

\begin{proof}
The presentation by additive presheaves and localization identifies
\(\mathrm{PCatSH}(S)\) with the additive \(\mathrm{CatSp}\)-valued
presheaves on \(\mathrm{Corr}^{\mathrm{tw}}(S)\) satisfying Nisnevich
descent. Indeed tensor the free presheaf presentation with
\(\mathrm{CatSp}\). The coproduct relations and covering augmentations
must be imposed with every categorical coefficient. Testing
against every such coefficient is exactly the corresponding limit
condition in \(\mathrm{CatSp}\). Thus for \(E\) in this presentation
and \(D\in\mathrm{CatSp}\) the tensor version of Yoneda gives
\[
 \operatorname{Map}_{\mathrm{PCatSH}(S)}(D\boxtimes m(X,\alpha),E)
 \simeq \operatorname{Map}_{\mathrm{CatSp}}(D,E(X,\alpha)).
\]
For \(D=G_{n,r}\), the right side is the space of \(r\)-cells
\begin{equation}\label{eq:cell-detection}
 \operatorname{Map}_{(\infty,\infty)\text{-}\mathrm{Cat}}
       (C_r,\Omega^{\infty-n}E(X,\alpha)),
\end{equation}
where we forget the pointing. The walking cells \(C_r\) are compact.
Indeed they are the globes among the finite higher categories.
They detect equivalences because the objects of the cell category
\(\Theta\) are obtained by pasting globes along their boundaries,
and the nerve on \(\Theta\) is fully faithful. Thus equivalences on
the spaces of globes give equivalences on the spaces of all such
pastings. The projections
\(\Omega^{\infty-n}\) jointly detect equivalences and preserve
filtered colimits, by the construction as a limit of right adjoints
preserving filtered colimits
\cite[\S2.1, Definition~3.3.1 and Corollary~3.5.6]{catsp}.
It follows that the family \(G_{n,r}\) consists of compact objects of
\(\mathrm{CatSp}\) and detects equivalences there.

It remains essential to check filtered colimits \emph{after} descent.
For a quasi-compact open immersion \(U\subset X\) and an \'etale
map \(V\to X\) of finite presentation inducing an isomorphism over the
reduced complement, Nisnevich excision requires
\[
 E(X,\alpha)\simeq E(U,\alpha)\times_{E(U\times_X V,\alpha)}
                         E(V,\alpha).
\]
Together with \(E(\varnothing)=0\) these finite conditions are equivalent
to Nisnevich descent. On the small site of \(X\) pass to the
equivalent site of \(t_0X\) and apply the excision criterion
\cite[Proposition~3.8]{hoyois-nis} to maps from the scalar generators.
This is ordinary descent, with no assumption of
hypercompleteness or finite Krull dimension.
Filtered colimits commute with finite limits in \(\mathrm{CatSp}\),
as one sees by mapping out of the compact detecting cells and using
the corresponding fact for spaces. Additivity and Nisnevich excision
are finite limit conditions. Thus a filtered
colimit of local objects is computed on each test. Formula
\eqref{eq:cell-detection} proves compactness.

If a map induces equivalences on all the indicated spaces, it is an
equivalence on each affine integer test, hence everywhere by
Lemma~\ref{lem:basis}. This proves generation. More explicitly, close
a small set of these objects under finite colimits and call the
result \(\mathcal A\). The functor
\(\operatorname{Ind}(\mathcal A)\to\mathrm{PCatSH}(S)\)
is fully faithful by compactness and preserves colimits since it
preserves finite and filtered colimits. Its right adjoint detects
equivalences by the test just proved, so the functor is an equivalence.
A compact object expressed as a filtered colimit of objects in
\(\mathcal A\) is a retract of one of them, by factoring its identity
through a stage.
\end{proof}

\begin{example}[The role of the cell dimension]\label{ex:cells}
Suppose \(S\) is nonempty. Keeping just the point \(C_0\), even with
arbitrary shifts and twists, loses information. Consider the symmetric
monoidal categories with objects \(\mathbb N\) and sum \(+\), one
discrete and the other ordered by \(\leq\). The inclusion induces a
map of connective categorical deloopings \(B^\infty\mathbb N_{\mathrm{disc}}
\to B^\infty(\mathbb N,\leq)\). It is an equivalence on the cores of
all levels. In degree zero both cores are discrete on \(\mathbb N\),
and in the positive deloopings only zero is invertible under addition,
with trivial automorphisms. The arrow \(0\to1\) distinguishes
their spaces of \(1\)-cells. Positive shifts of \(\mathbb F\)
test iterated endomorphisms of the basepoint at level zero.
These are terminal in both categories.

To see this in \(\mathrm{PCatSH}(S)\), fix a geometric point \(\bar s\)
with algebraically closed field. On rank zero use products of either
categorical spectrum indexed by \(X(\bar s)\), and extend by zero
elsewhere. For a varying twist first take its rank-zero clopen part. On a span sum over the geometric fiber, with the local
lengths as weights. These operations are induced by the actual
matrices on the two symmetric monoidal categories. The local lengths
multiply in a tower by freeness over each local Artin factor.
Lemma~\ref{lem:rank} justifies extension by zero. The \'etale
covering nerves are split on geometric point sets, so products give
local objects. The resulting map is detected at \(X=S\) by \(G_{0,1}\)
and is invisible to all shifts of all the \(\Pi_S(X,a)\).
\end{example}

\subsection{The grouplike category}
\begin{proposition}\label{prop:group-completion}
Write $\mathbb S$ for the ordinary sphere in $\mathrm{CatSp}$,
and also for $\mathbb S\boxtimes m(S)$ in $\mathrm{PCatSH}(S)$.
There is an equivalence of stable symmetric monoidal categories
\[
 \mathrm{PCatSH}(S)^{\mathrm{gp}}
   \simeq\operatorname{Sp}\otimes\mathcal G(S).
\]
Here an object is grouplike if the canonical addition on every
space of maps into it is grouplike. The reflection is
$g_S(E)=E\otimes\mathbb S$.

\end{proposition}

\begin{proof}
Let $U$ be the free commutative
monoid in spaces on one point. In a presentable semiadditive
category write $M\odot E$ for the action of a commutative monoid
in spaces. The map $E=U\odot E\to U^{\mathrm{gp}}\odot E$
is the grouplike reflection. Indeed its target has additive
inverses, and the tensor adjunction gives the universal property
on mapping into any grouplike object. Colimit-preserving functors
between such categories commute with the action, since evaluation
at $U$ determines a colimit-preserving functor out of commutative
monoids in spaces \cite[Theorem~4.6 and Corollary~4.9(i)]{ggn}.

In $\mathrm{CatSp}$, the functor $M\mapsto M\odot\mathbb F$
is connective categorical delooping of the symmetric monoidal
groupoid $M$. Both functors preserve colimits and take $U$ to
$\mathbb F$ \cite[\S3.3 and Proposition~4.3.9]{catsp}.
The monoid $U^{\mathrm{gp}}$ represents the underlying infinite
loop space on connective spectra. Its deloopings are groupoidal
and give the sphere $\mathbb S$. By separate colimit preservation
of the Gray product, the reflection is tensoring with $\mathbb S$.
It is the smashing monoidal localization from the
Gray product to the smash product on ordinary spectra
\cite[Proposition~4.3.7]{catsp}. Tensoring this localization
with $\mathcal G(S)$ gives the same reflection on exterior
products, hence on all objects by colimit preservation
\cite[Corollary~4.7]{ggn}. This
proves the identification above, with symmetry induced by the
two symmetric monoidal factors on the right.
\end{proof}

Equivalently, the right hand side consists of additive presheaves of
spectra on twisted correspondences satisfying Nisnevich descent.
The proof of Theorem~\ref{thm:compact} applies with spectra as
coefficients. In particular a family of compact generators is
\[
       \mathbb S[k]\boxtimes m(X,a),\qquad
       k,a\in\mathbb Z,\quad X\in\mathrm{Sm}_S .
\]
Indeed maps out of these objects compute the infinite loop spaces
of all the shifts of the values on the integer tests. They detect
equivalences, and filtered colimits are computed on each test by
the same finite excision argument.

\subsection{Ordinary stabilization and extension of scalars}\label{sec:scalar}
For a pointed presentable category $\mathcal A$, write $\Omega_{\mathrm{ord}}A=0\times_A0$. A spectrum object of $\mathcal A$ is a sequence $A_r\simeq\Omega_{\mathrm{ord}}A_{r+1}$. Ordinary stabilization has two descriptions \cite[Example 4.8.1.23 and Proposition 4.8.2.18]{higher-algebra}.
\begin{equation}\label{eq:stabilize}
 \mathcal A\otimes\mathrm{Sp}\simeq\operatorname{Sp}(\mathcal A),
 \qquad \mathcal V\otimes\mathrm{Sp}\simeq\mathcal V
 \quad\text{for stable presentable }\mathcal V.
\end{equation}
Under the second equivalence $N\boxtimes E$ is the action of the ordinary spectrum $E$ on $N\in\mathcal V$. In particular $\mathrm{Sp}\otimes\mathrm{Sp}\simeq\mathrm{Sp}$ by smash product.

Masuda's $\mathrm{CatSp}$ is the limit of pointed $(\infty,\infty)$-categories along the functor $\Omega_{\mathrm{cat}}(C,c)=\operatorname{End}_C(c)$ \cite[Definition 3.3.1]{catsp}. Its objects are towers $C_j\simeq\Omega_{\mathrm{cat}}C_{j+1}$. This endomorphism category retains noninvertible cells. On groupoids the same functor is ordinary looping, so the levelwise groupoidal towers form a full subcategory $i\colon\mathrm{Sp}\hookrightarrow\mathrm{CatSp}$. Its left adjoint is the spectral localization $L$. Masuda proves that $L$ is a strong monoidal localization from the Gray tensor product to smash. In particular $L(\mathbb F)\simeq\mathbb S$, where $\mathbb F$ and $\mathbb S$ are the respective units \cite[Example 3.3.2 and Proposition 4.3.7]{catsp}.

\begin{lemma}\label{lem:loops}
The ordinary loop object of a pointed $(\infty,\infty)$-category is groupoidal. Consequently $\Omega_{\mathrm{ord}}K$ belongs to $i(\mathrm{Sp})$ for every $K\in\mathrm{CatSp}$.
\end{lemma}
\begin{proof}
At finite categorical level $m$, use the complete $\Theta_m$-space model. Write $O_j$ for the walking $j$-cell. By completeness the identity-cell map $C(O_{j-1})\to C(O_j)$ is an equivalence onto the union of components of invertible $j$-cells \cite[Corollary 11.17]{rezk}. The iterated identity of the basepoint lies in this union. Taking based loops therefore turns each identity-cell map into an equivalence. Limits of complete $\Theta_m$-spaces are computed objectwise, so these are the identity-cell maps of $*\times_C *$. Rezk's criterion \cite[Proposition 11.26]{rezk} identifies this as a groupoid. Masuda's $(\infty,\infty)$-categories are the inverse limit of the finite categorical levels under truncation of noninvertible cells. Limits are computed at each level, giving the first assertion. Limits in the tower defining $\mathrm{CatSp}$ are also computed levelwise. Thus every level of $\Omega_{\mathrm{ord}}K$ is groupoidal, which proves the second assertion.\qedhere
\end{proof}

\begin{proposition}[The stabilized Gray product]\label{prop:gray}
Spectral localization induces a monoidal equivalence
\begin{equation}\label{eq:gray}
 \mathrm{CatSp}\otimes\mathrm{Sp}
 \xrightarrow{\ L\otimes\mathrm{id}\ }
 \mathrm{Sp}\otimes\mathrm{Sp}\simeq\mathrm{Sp}.
\end{equation}
In particular the stabilized Gray product has a symmetric monoidal refinement identified by \eqref{eq:gray} with ordinary smash. For every qcqs derived scheme $S$, this equips $\mathrm{PCatSH}(S)\otimes\mathrm{Sp}$ with the symmetric monoidal structure of $\mathcal G(S)\otimes\mathrm{Sp}$.
\end{proposition}
\begin{proof}
Every level of an ordinary spectrum object in $\mathrm{CatSp}$ is an ordinary loop object. Lemma~\ref{lem:loops} places each such level in the full subcategory $i(\mathrm{Sp})$. The inclusion preserves limits, so the loop identifications are exactly those of a spectrum object in $\mathrm{Sp}$. It follows that $\operatorname{Sp}(i)\colon\operatorname{Sp}(\mathrm{Sp})\to\operatorname{Sp}(\mathrm{CatSp})$ is fully faithful and essentially surjective. Under \eqref{eq:stabilize} it is the right adjoint of $L\otimes\mathrm{id}$, since stabilizing an adjunction acts on the right adjoint levelwise. This proves that \eqref{eq:gray} is an equivalence. It is already strong monoidal by Masuda's localization theorem. Transport the symmetry of smash across this monoidal equivalence and use $\mathrm{PCatSH}(S)=\mathrm{CatSp}\otimes\mathcal G(S)$ by construction.\qedhere
\end{proof}

\begin{corollary}[Stable extension]\label{thm:theta}
For every presentable category \(\mathcal V\), the grouplike part
of \(\mathrm{CatSp}\otimes\mathcal V\) is its ordinary stabilization
\(\operatorname{Sp}\otimes\mathcal V\). For a stable presentably
symmetric monoidal category \(\mathcal W\), restriction along
\(A\mapsto\mathbb S\boxtimes A\) induces an equivalence
\[
 \operatorname{Fun}^{\mathrm L,\otimes}
   (\mathrm{PCatSH}(S)^{\mathrm{gp}},\mathcal W)
 \simeq
 \operatorname{Fun}^{\mathrm L,\otimes}
   (\mathcal G(S),\mathcal W).
\]
The superscripts specify colimit-preserving strong symmetric
monoidal functors. If all primes in a set act invertibly on the
unit of \(\mathcal W\), one may first invert them in the source
on the left.
\end{corollary}
\begin{proof}
The group completion argument of Proposition~\ref{prop:group-completion}
uses only presentability of the other factor. Combine it with
\eqref{eq:gray} and the idempotence of \(\operatorname{Sp}\).
Extension of \(F\) from the geometric factor is given by
\((K,A)\mapsto K\otimes F(A)\), where the tensor on the right
is the spectral action. The unit of ordinary stabilization is
a monoidal localization in presentable categories since
\(\operatorname{Sp}\otimes\operatorname{Sp}\simeq\operatorname{Sp}\).
The displayed formula is its universal extension, including
coherences, since \(\mathcal W\) is stable. Scalar localization
at the indicated primes gives the last assertion.
\end{proof}

\section{Degrees and categorical premotives}\label{sec:coeff}

For a fixed base \(S\), the coefficient algebra is obtained in two
steps. First we use finite locally free degrees to define transfers
on locally constant functions on ordinary framed tests. We then
induce from twist zero. The distinction matters for a general
semiring, since a sum weighted by nonnegative integers makes sense
without a choice of additive inverses.

\subsection{Finite locally free degrees}

Let \(\mathrm{CSemiring}\) be the ordinary category of unital
commutative semirings and unital homomorphisms, regarded as an
\(\infty\)-category via its nerve. We construct a functor
\[
 \mathrm{CSemiring}\longrightarrow
 \operatorname{CAlg}(\mathcal P^{\mathrm{fr}}(S)),\qquad
 R\longmapsto A_{S,R}.
\]
On a smooth test \(T\) its value is the discrete space
\[
 A_{S,R}(T)=\operatorname{LC}(T,R)
   =\{a:|T|\to R\mid a\text{ is locally constant}\}.
\]
For a framed span \(X\xleftarrow{p}W\xrightarrow{g}Y\) and
\(a\in\operatorname{LC}(Y,R)\), write \(W_r\) for the clopen
locus where \(g^*a=r\). Let \(p_r\) denote the restriction of \(p\)
to \(W_r\). By Lemma~\ref{lem:rank}, \(p\) is finite syntomic, so
each \((p_r)_*\mathcal O_{W_r}\) is finite locally free. Put
\[
  (p_*g^*a)(x)=\sum_{r\in (g^*a)(|W|)}
           \operatorname{rank}_x((p_r)_*\mathcal O_{W_r})\,r .
\]
The sum is finite by quasi-compactness. The integer acts by repeated
addition.

Here are the transfer identities. Refining any clopen partition
leaves the sum unchanged by additivity of ranks, so a common
refinement proves additivity in \(a\). Formation of the sum commutes
with pullback by finite locally free base change. In a tower of two
finite locally free maps, first partition the intermediate scheme by
the ranks of the upper map on each piece of the chosen partition.
On a piece where the upper rank is \(n\), its contribution to the
composite rank is \(n\) times the rank of that piece over the base.
This follows by taking the dimension over each residue field of a
rank-\(n\) projective module over a finite algebra. This tower formula
and base change prove compatibility with composition of spans.
Disjoint unions of tests give products of spaces.

The exterior product of any finite family of functions is the product
of their pullbacks to the product scheme. On product partitions the
weights multiply, so these operations are natural in all framed
variables. The empty product is the constant function \(1\) on
\(S\). The operations satisfy the unit, permutation and substitution
identities in sets. Since all values are discrete and the transfers
are independent of framings, they define a lax symmetric monoidal
presheaf, equivalently a commutative algebra for Day convolution.
The same formulas commute with applying a semiring homomorphism,
which gives the stated functor.

\subsection{Modules and extension of coefficients}

We use a module base change fact in both symmetric monoidal
and associative monoidal categories. By a central symmetric
monoidal action of a presentably symmetric monoidal category
\(\mathcal V\) on a presentably monoidal category \(\mathcal T\)
we mean a colimit-preserving strong monoidal functor
\(F:\mathcal V\to\mathcal T\) equipped with coherent natural
equivalences \(F(v)\otimes t\simeq t\otimes F(v)\) giving a braided
lift to the monoidal center. In particular the interchange on
\(F(v),F(w)\) is induced by the symmetry of \(\mathcal V\).
In the applications the interchange is given by the symmetry of
a specified tensor factor.

\begin{lemma}[Extension of a module category]\label{lem:linear-change}
For such an action and a commutative algebra \(A\) in \(\mathcal V\)
there are natural monoidal equivalences
\[
 \mathcal T\otimes_{\mathcal V}\operatorname{Mod}_A(\mathcal V)
 \simeq \operatorname{RMod}_{F(A)}(\mathcal T)
 \simeq \operatorname{LMod}_{F(A)}(\mathcal T).
\]
The first functor sends \(t\boxtimes M\) to \(t\otimes F(M)\)
with its induced right action. If \(\mathcal T\) and \(F\) are
symmetric monoidal with the given symmetry as interchange, the
equivalences are symmetric monoidal.
\end{lemma}

\begin{proof}
The functor on pairs is balanced over \(\mathcal V\) by the
multiplication constraint of \(F\). It preserves colimits separately,
since colimits of modules are computed on underlying objects.
To see that it induces an equivalence, test it by mapping into
an arbitrary presentable left \(\mathcal T\)-module \(\mathcal W\).
Here the mapping categories consist of colimit-preserving linear
functors and their linear transformations.

For any associative algebra \(B\) of \(\mathcal T\), evaluation
on the regular right module gives
\[
 \operatorname{Fun}^{\mathrm L}_{\mathcal T}
     (\operatorname{RMod}_B(\mathcal T),\mathcal W)
      \simeq\operatorname{LMod}_B(\mathcal W).
\]
The left action on the value at \(B\) is induced by multiplication
\(B\otimes B\to B\) as a map of right modules. Conversely a left
module \(w\) gives \(N\mapsto N\otimes_B w\), the realization of
\(N\otimes B^{\otimes\bullet}\otimes w\). Evaluation on \(B\)
recovers \(w\) by the unit splitting. In the other direction,
the free resolution of \(N\) has terms
\(N\otimes B^{\otimes j}\otimes B\) for \(j\geq0\), using the
underlying object in the first factor. It realizes to \(N\)
by the same splitting after forgetting the action. Applying a
linear functor gives exactly the preceding bar with its value
at \(B\), naturally also in transformations. This proves the
displayed equivalence.

By the universal property of extension of scalars, testing the
left side of the lemma gives
\(\operatorname{Fun}^{\mathrm L}_{\mathcal V}
(\operatorname{Mod}_A(\mathcal V),\mathcal W)\), where the action
on \(\mathcal W\) is restricted along \(F\). The same computation
identifies this with \(\operatorname{LMod}_{F(A)}(\mathcal W)\).
The comparison preserves the regular module and its multiplication,
so precomposition is the identity under these identifications.
This proves the first equivalence by Yoneda.

Centrality transports right actions to left actions by interchange
and back by the inverse interchange. Commutativity of \(A\) makes
the two actions on a module commute. We use the resulting bimodules
to form relative tensor products in this order. On the source,
the monoidal structure comes from the two-sided bar in presentable
categories. Its structure maps are monoidal by centrality and
commutativity, and its realization is computed on the underlying
presentable categories by \cite[Proposition~3.2.3.1]{higher-algebra}.
On the target, interchange moves the second exterior factor \(t'\)
past the terms from \(\mathcal V\) in the relative tensor bar,
giving
\[
 (t\otimes F(M))\otimes_{F(A)}(t'\otimes F(N))
 \simeq (t\otimes t')\otimes F(M\otimes_A N).
\]
For several factors the same construction on the iterated bar
moves all \(\mathcal T\)-variables to the front in their given
order. The interchange axioms make it compatible with grouping
consecutive factors and insertion of units, and the empty product
goes to \(F(A)\). This proves monoidality, including compatibility
with permutations in the symmetric case.
\end{proof}

For a commutative semiring \(R\), write \(\mathcal P_R\) for the
category of animated \(R\)-semimodules. It consists of space-valued
presheaves on finite free \(R\)-semimodules carrying finite sums to
products. Use Day convolution for the tensor product of finite free
semimodules. The representables are projective for sifted colimits
and generate under these colimits. For a homomorphism \(R\to R'\)
the extension \(\mathcal P_R\to\mathcal P_{R'}\) is the sifted
extension of the functor applying the homomorphism to matrices.
It preserves finite sums, hence all colimits, and is strong
symmetric monoidal by the tensor product of bases. These functors
define a diagram in \(\operatorname{CAlg}(\operatorname{Pr}^{\mathrm L})\).
Indeed on finite free modules the composites and units are those
of matrices, and the universal property of sifted completion in
each variable extends the identities coherently.

Write \(\mathcal S\) for the category of spaces.
The distinction between \(\mathcal P_{\mathbb N}\) and the category
\(\operatorname{CMon}(\mathcal S)\) of commutative monoids in spaces
will matter. The respective free generators are the discrete monoid
\(\mathbb N\) and the free commutative monoid in spaces on a point.
In either category a discrete semiring \(R\) defines a commutative
algebra by its multilinear multiplication maps. In both cases the
category of modules over this algebra is \(\mathcal P_R\). To see
this, finite sums of the free rank-one module are projective for
sifted colimits by the free-module adjunction and computation of
such colimits on underlying spaces. Their mapping spaces are
discrete matrices over \(R\), with composition given by matrix
multiplication. They generate under sifted colimits by the free
module resolution, since each of the two starting categories is
generated under sifted colimits by finite sums of its free generator.
The assertion follows by the universal property of sifted completion.
It respects tensor products and extensions of scalars since these
agree on finite free modules and the relevant operations preserve
sifted colimits separately.

For ordinary framed tests put
\[
 \mathcal A_R(S)=
    \operatorname{Mod}_{A_{S,R}}(\mathcal P^{\mathrm{fr}}(S)),
 \qquad J_R(P)=A_{S,R}\otimes P .
\]
The tensor product is the relative tensor product over \(A_{S,R}\).
The free-module functor \(J_R\) is strong symmetric monoidal.
The modules \(J_R h^{\mathrm{fr}}(Y)\) generate under colimits
by the free module resolution and generation by representables.
There is a strong symmetric monoidal scalar functor
\[
 \operatorname{const}_{S,R}:\mathcal P_R\longrightarrow\mathcal A_R(S),\qquad
 R^m\longmapsto A_{S,R}^{\oplus m}.
\]
Indeed the endomorphism space of the regular module identifies by
adjunction with \(A_{S,R}(S)\), with composition equal to pointwise
multiplication. Send the entries of a matrix to constant functions.
This is compatible with sums, composition and Kronecker products,
and extends by sifted colimits as above.

\begin{lemma}[Change of degree coefficients]\label{lem:change-degree}
For every homomorphism \(R\to R'\) there is a natural symmetric
monoidal equivalence
\[
 \mathcal A_R(S)\otimes_{\mathcal P_R}\mathcal P_{R'}
      \simeq\mathcal A_{R'}(S).
\]
It identifies the extension of coefficients with extension of
modules along \(A_{S,R}\to A_{S,R'}\), carrying \(J_R(P)\) to
\(J_{R'}(P)\). Write \(e_R\) for this functor for
\(\mathbb N\to R\).
\end{lemma}

\begin{proof}
The finite free argument just given identifies
\(\mathcal P_{R'}\) with modules in \(\mathcal P_R\) over the
discrete \(R\)-algebra \(R'\). By Lemma~\ref{lem:linear-change}
it suffices to compute \(\operatorname{const}_{S,R}(R')\). For a test \(T\) and
an animated \(R\)-semimodule \(N\) the underlying space is
\[
  \operatorname{const}_{S,R}(N)(T)\simeq
       \operatorname*{colim}_{\pi} N^{\pi},
\]
where the colimit is over finite clopen partitions of \(T\) ordered
by refinement, and \(N^\pi\) uses the underlying space of \(N\).
Indeed for \(N=R^m\) this is the expression for a tuple of \(m\)
locally constant functions, naturally for matrices. Both sides
preserve sifted colimits since evaluation on an additive presheaf
does so and finite products of spaces commute with such colimits.
For \(N=R'\) the result is \(\operatorname{LC}(T,R')\).
For \(r'\in R'\), the function equal to \(r'\) on a clopen piece
and zero elsewhere is the image of its characteristic function
under the \(R\)-linear map \(R\to R'\), \(a\mapsto a r'\).
Naturality in this map shows that the piece transfers by the
rank of its inverse image. On a
product partition the exterior pairing of two coefficients is
their product by the same argument in two variables. This gives
\(A_{S,R'}\) as an algebra over \(A_{S,R}\). A module over this
algebra in \(A_{S,R}\)-modules is simply an \(A_{S,R'}\)-module,
with the \(A_{S,R}\)-action obtained by restriction. Indeed the
action factors through the tensor product over \(A_{S,R}\) by
associativity, and the unit forces that restriction. The relative
tensor products agree by iterating the two-sided bar. This also
gives the assertion on free modules.
\end{proof}

\subsection{Induction and categorical Eilenberg--Mac Lane spectra}

\begin{definition}\label{def:motives}
The geometric coefficient algebra and its category of geometric
modules are
\[
 H^{\mathrm{geom}}_{S,R}=JA_{S,R},\qquad
 \mathcal G(S,R)=\operatorname{Mod}_{H^{\mathrm{geom}}_{S,R}}(\mathcal G(S)).
\]
Write \(m_R(X,\alpha)=H^{\mathrm{geom}}_{S,R}\otimes m(X,\alpha)\) and
\(m_R(X)=m_R(X,0)\). We define the categorical Eilenberg--Mac Lane spectrum
and the category of categorical premotives by
\[
 \begin{aligned}
 HR_S&=\mathbb F\boxtimes H^{\mathrm{geom}}_{S,R},&
 \mathrm{PCatDM}(S,R)&=\mathrm{CatSp}\otimes\mathcal G(S,R),\\
 M_R^{\mathrm{pre}}(X,\alpha)&=\mathbb F\boxtimes m_R(X,\alpha),&
 M_R^{\mathrm{pre}}(X)&=M_R^{\mathrm{pre}}(X,0).
 \end{aligned}
\]
We write \(R_S^{\mathrm{pre}}=M_R^{\mathrm{pre}}(S)\) for the coefficient unit.
Definition~\ref{def:catdm} gives the corresponding objects
after localization.
\end{definition}

\begin{proposition}\label{prop:induced}
There are natural symmetric monoidal equivalences
\[
 \begin{aligned}
 \mathcal G(S,R)&\simeq
 \mathcal G(S)\otimes_{\mathcal P^{\mathrm{fr}}(S)}\mathcal A_R(S),\\
 \mathcal G(S,R')&\simeq
 \mathcal G(S,R)\otimes_{\mathcal P_R}\mathcal P_{R'}
                           \qquad(R\to R').
 \end{aligned}
\]
The right adjoint to localization identifies \(\mathcal G(S,R)\)
with the full subcategory of \(j_!A_{S,R}\)-modules in
\(\mathcal P^{\mathrm{tw}}(S)\) whose underlying presheaves are local.
The free geometric motive carries \(\tau\) to the invertible object
\(\tau_R=m_R(S,1)\).
\end{proposition}

\begin{proof}
Apply Lemma~\ref{lem:linear-change} to \(J\) for the first formula.
The scalar map from \(\mathcal P_R\) is \(\operatorname{const}_{S,R}\) followed
by \(J\) on modules. The second formula follows from the first
and Lemma~\ref{lem:change-degree} by transitivity of relative
tensor products. For the presheaf description, apply \(L\) to
a module and its action. Its right adjoint uses the lax monoidal
inclusion of local presheaves followed by restriction of scalars
along \(j_!A_{S,R}\to L^{\mathrm{right}}H^{\mathrm{geom}}_{S,R}\), where
\(L^{\mathrm{right}}\) is the right adjoint of \(L\). The adjunction
on free modules is the underlying adjunction, and the free module
resolution proves it for all modules. The counit is invertible on
underlying objects, and the unit is invertible exactly for local
underlying objects. Equivalently the presenting relations are the
free modules on the Nisnevich relations in Definition~\ref{def:geometric},
by the free-module adjunction. Finally the free-module functor is
strong symmetric monoidal, giving the assertion on \(\tau_R\).
\end{proof}

The scalar maps give a functor
\[
 \mathrm{CSemiring}\longrightarrow
 \operatorname{Fun}\bigl(\Delta^1,
             \operatorname{CAlg}(\operatorname{Pr}^{\mathrm L})\bigr),
 \qquad R\longmapsto
       \bigl(\mathcal P_R\longrightarrow\mathcal G(S,R)\bigr).
\]
One construction of the entire diagram uses the second equivalence
of Proposition~\ref{prop:induced} for \(\mathbb N\to R\). Push out
the fixed arrow \(\mathcal P_{\mathbb N}\to\mathcal G(S,\mathbb N)\)
along the diagram \(\mathcal P_{\mathbb N}\to\mathcal P_R\).
In commutative algebras of presentable categories the relative
tensor product computes this pushout, by its two-sided bar
presentation. The resulting transition is extension of modules
along \(H^{\mathrm{geom}}_{S,R}\to H^{\mathrm{geom}}_{S,R'}\). On finite free modules the scalar square
applies \(R\to R'\) entrywise to the matrices of constant
functions. These squares agree for strings of
homomorphisms by functoriality of pushout and the matrix description.

\begin{theorem}[Left and right modules]\label{thm:modules}
The premotivic categorical Eilenberg--Mac Lane spectrum \(HR_S\)
is a central algebra in \(\mathrm{PCatSH}(S)\), and there are
monoidal equivalences
\[
\begin{aligned}
 \operatorname{LMod}_{HR_S}(\mathrm{PCatSH}(S))
 &\simeq\mathrm{PCatDM}(S,R)\\
 &\simeq\operatorname{RMod}_{HR_S}(\mathrm{PCatSH}(S)).
\end{aligned}
\]
The coefficient unit is the regular module. The premotive
\(M_R^{\mathrm{pre}}(X,\alpha)\) is free on \(\Pi_S(X,\alpha)\), and the twist
\(R_S^{\mathrm{pre}}(q)\) is free on \(\mathbf1_S(q)\) for every \(q\in\mathbb Z\).
\end{theorem}

\begin{proof}
Use the functor \(\mathcal G(S)\to\mathrm{PCatSH}(S)\) given by
\(P\mapsto\mathbb F\boxtimes P\). Its interchange with
\(K\boxtimes Q\) is the identity on \(K\) and the symmetry
\(P\otimes Q\simeq Q\otimes P\) on the geometric factor.
All the centrality diagrams on exterior products are the symmetry
diagrams in \(\mathcal G(S)\) and the unit diagrams in the Gray
product. The universal property of the tensor product of presentable
categories in each variable extends these diagrams to all objects.
This gives \(HR_S\) the indicated central structure.
Apply Lemma~\ref{lem:linear-change} to \(H^{\mathrm{geom}}_{S,R}\) and this action.
The left side of that lemma identifies by associativity with
\[
  (\mathrm{CatSp}\otimes\mathcal G(S))
        \otimes_{\mathcal G(S)}\mathcal G(S,R)
       \simeq \mathrm{CatSp}\otimes\mathcal G(S,R).
\]
Under the equivalence, \(K\boxtimes M\) has its module action on
the geometric factor. In particular the free-module functor is
the identity on categorical coefficients tensored with the free
geometric module functor, proving the statements on tests and twists.
\end{proof}

\begin{corollary}\label{cor:compact-modules}
For every commutative semiring \(R\) the objects
\(G_{n,r}\boxtimes m_R(X,a)\) with indices as in
Theorem~\ref{thm:compact} form a family of compact generators of
\(\mathrm{PCatDM}(S,R)\).
\end{corollary}

\begin{proof}
The forgetful functor is conservative and preserves filtered colimits
since the monad \(HR_S\otimes-\) preserves colimits. Mapping out of
the free modules on the compact generators of \(\mathrm{PCatSH}(S)\)
therefore preserves filtered colimits and detects equivalences.
\end{proof}

\subsection{The scalar category and change of semiring}

For a discrete commutative monoid \(M\) put
\(H_{\mathrm{cat}}(M)=B^\infty M\) in \(\mathrm{CatSp}\).
For a commutative semiring \(R\) we apply this to \((R,+)\).
The resulting spectrum is the image of \(R\)
under the central action of \(\operatorname{CMon}(\mathcal S)\)
on the Gray unit, by Proposition~\ref{prop:group-completion}.
Indeed \(\operatorname{CMon}(\mathcal S)\) is the tensor unit among
presentable semiadditive categories \cite[\S\S4--5]{ggn}.
Its action commutes with the Gray product in either variable by
separate colimit preservation. This supplies the central interchange
and takes multiplication on \(R\) to that on \(H_{\mathrm{cat}}(R)\).
We use left modules for the definition of \(D(R)\). The central
structure gives the equivalent right-module description by
Lemma~\ref{lem:linear-change}, with no symmetry assumption on the
Gray product. Thus
\begin{equation}\label{eq:base-coefficient-action}
 D(R)=\operatorname{LMod}_{H_{\mathrm{cat}}(R)}(\mathrm{CatSp})
     \simeq \mathrm{CatSp}\otimes\mathcal P_R
     \simeq \operatorname{RMod}_{H_{\mathrm{cat}}(R)}(\mathrm{CatSp}) .
\end{equation}
Here the relative tensor over \(\operatorname{CMon}(\mathcal S)\)
is the ordinary tensor in \(\operatorname{Pr}^{\mathrm L}\).
Indeed both factors are semiadditive, so the unit from spaces to
commutative monoids in spaces induces an equivalence after tensoring
with either factor. Inserting these units identifies the two-sided
bar with a constant simplicial object. The module category over
the discrete algebra \(R\) in commutative monoids in spaces was
identified with \(\mathcal P_R\) above.

Tensoring the geometric scalar arrows with the associative algebra
\(\mathrm{CatSp}\) now gives a functor
\[
 \begin{aligned}
 \mathrm{CSemiring}&\longrightarrow
  \operatorname{Fun}\bigl(\Delta^1,
             \operatorname{Alg}(\operatorname{Pr}^{\mathrm L})\bigr),\\
 R&\longmapsto\bigl(D(R)\xrightarrow{\lambda_{S,R}}\mathrm{PCatDM}(S,R)\bigr).
 \end{aligned}
\]
The product in the source and target of each arrow uses the Gray
order on the first factor. On geometric coefficients
\(\lambda_{S,R}\) sends \(R^m\) to \(\bigl(H^{\mathrm{geom}}_{S,R}\bigr)^{\oplus m}\)
and matrices to the corresponding matrices of constant functions.
For \(R\to R'\) the transition on categorical premotives, in the
right-module description, is
\(N\mapsto N\otimes_{HR_S}HR'_S\), with \(HR'_S\) denoting the
coefficient algebra for \(R'\). Indeed on exterior products the
relative tensor bar is the geometric bar tensored with the
unchanged categorical factor. Equivalently there is an equivalence
of presentable right \(D(R')\)-modules
\[
 \mathrm{PCatDM}(S,R)\otimes_{D(R)}D(R')
                  \simeq\mathrm{PCatDM}(S,R').
\]
Here the balanced functor sends a pair to the extension of the
first entry tensored on the right by the second. In the two-sided
bar the categorical part is the bar for the two regular modules
over \(\mathrm{CatSp}\), and the geometric part computes
\(\mathcal G(S,R)\otimes_{\mathcal P_R}\mathcal P_{R'}\).
The two realizations can be taken separately by finality of
the diagonal of \(\Delta^{\mathrm{op}}\). The first gives
\(\mathrm{CatSp}\) by the unit splitting and the second gives
\(\mathcal G(S,R')\) by Proposition~\ref{prop:induced}.

In particular \(M\triangleleft V=M\otimes\lambda_{S,R}(V)\)
is a right action. Its right adjoint in \(V\) defines the mapping
module \([M,N]_{H_{\mathrm{cat}}(R)}\in D(R)\) by
\[
 \operatorname{Map}_{D(R)}(V,[M,N]_{H_{\mathrm{cat}}(R)})
  \simeq \operatorname{Map}_{\mathrm{PCatDM}(S,R)}(M\triangleleft V,N).
\]
It exists by presentability and preservation of colimits.
Successive evaluations induce composition in the order
\([M,N]_{H_{\mathrm{cat}}(R)}\otimes_{H_{\mathrm{cat}}(R)}[N,P]_{H_{\mathrm{cat}}(R)}\to[M,P]_{H_{\mathrm{cat}}(R)}\).
The action constraints give the unit and associativity, including
their higher compatibilities.

\subsection{The degree identity with all twists}

Put \(A=j_!A_{S,R}\), and let \(E\) be an \(A\)-module in
\(\mathcal P^{\mathrm{tw}}(S)\). The full faithfulness of \(j\)
gives \(A(U,0)=A_{S,R}(U)\). For \(\alpha\in K(U)\) the action on
values is the composite
\[
 A(U,0)\times E(U,\alpha)
   \longrightarrow E(U\times_S U,\operatorname{pr}_2^*\alpha)
   \xrightarrow{\Delta^*}E(U,\alpha).
\]
The first arrow is the exterior action for Day convolution. The
module identities follow from those for exterior action and the
iterated diagonal. In particular these operations are compatible
with restriction along graphs with the twists pulled back.

\begin{lemma}\label{lem:degree}
Let \(p:V\to U\) be finite syntomic with a framing
\(\theta:[L_{V/U}]\simeq0\). Put
\(d_p=\operatorname{rank}(p_*\mathcal O_V)\cdot1_R\in A_{S,R}(U)\).
On \(E(U,\alpha)\) the endocorrespondence with both legs \(p\)
and path \(\theta\) translated by \(p^*\alpha\) acts by \(d_p\).
If \(V\) is also a smooth test, write \(\operatorname{tr}_{p,\theta}\)
for the transfer from \(E(V,p^*\alpha)\) along the span with left
leg \(p\) and right leg the identity. Then
\[
 \operatorname{tr}_{p,\theta}\,p^*
          \simeq d_p\cdot\mathrm{id}_{E(U,\alpha)}.
\]
These identities of operations on spaces are natural under changes
of chart, with the framing and the twist pulled back.
\end{lemma}

\begin{proof}
Let \(c:(U,0)\to(S,0)\) be the ordinary framed correspondence
\(U\xleftarrow{p}V\to S\) with framing \(\theta\). Its pullback
of the unit \(1\in A(S,0)\) is \(d_p\) by the formula for ranks.
By naturality of exterior action in the first test and the module
unit identity, acting by \(c^*1\) on \(E(U,\alpha)\) is restriction
along the composite
\[
 (U,\alpha)\xrightarrow{\Delta}(U,0)\otimes(U,\alpha)
         \xrightarrow{c\otimes\mathrm{id}}(S,0)\otimes(U,\alpha)
         \simeq (U,\alpha).
\]
The fiber product defining this composite is \(V\), with both
legs \(p\), and the transitivity path is exactly \(\theta\) plus
the identity of \(p^*\alpha\). When \(V\) is a test, this is also
the span defining the composite of transfer with graph pullback.
In particular taking \(p=\mathrm{id}_U\) shows that a change of
framing of the identity acts trivially. The comparison for an
iterated change of chart is obtained by pulling back the same
diagram of spans. The Cartesian identifications are compatible
with composing changes of chart, and the comparison of actions
uses only the naturality and unit of the module action, giving
the asserted coherence.
\end{proof}

\section{Variation of the base}\label{sec:variation}

\subsection{The category of values}

In \(\operatorname{Pr}^{\mathrm L}\) the morphisms are
colimit-preserving functors and the tensor product represents functors
preserving colimits separately. Its unit is the category
\(\mathcal S\) of spaces. We write \(\operatorname{Alg}\) for
unital associative algebras and \(\operatorname{CAlg}\) for
commutative algebras. Thus a morphism in
\(\operatorname{Alg}(\operatorname{Pr}^{\mathrm L})\) is a strong
monoidal left adjoint. In the undercategory at \(\mathrm{CatSp}\)
its data include a specified monoidal equivalence of the two
composites out of \(\mathrm{CatSp}\). The Gray product is used on
\(\mathrm{CatSp}\) throughout.

\begin{theorem}[The functor of premotivic categorical spectra]
\label{thm:coherent-pullback}
There are functors
\begin{equation}\label{eq:global-functors}
\begin{aligned}
 \mathcal G &: \mathrm{dSch}^{\mathrm{op}}\longrightarrow
                      \operatorname{CAlg}(\operatorname{Pr}^{\mathrm L}),\\
 \mathrm{PCatSH} &: \mathrm{dSch}^{\mathrm{op}}\longrightarrow
           \operatorname{Alg}(\operatorname{Pr}^{\mathrm L})_{\mathrm{CatSp}/}.
\end{aligned}
\end{equation}
Their values are those of Definitions~\ref{def:geometric}
and~\ref{def:catsh}. The structure map at \(S\) is
\[
 \iota_S:\mathrm{CatSp}\longrightarrow\mathrm{PCatSH}(S),
                 \qquad D\longmapsto D\boxtimes m(S,0).
\]
For \(f:S'\to S\) both transition functors are denoted by \(f^*\).
With \(b_f\) as in Proposition~\ref{prop:twisted-family} they satisfy
\[
 \begin{aligned}
 f^*m(X,\alpha)&\simeq m(b_f(X,\alpha)),\\
 f^*(D\boxtimes m(X,\alpha))&\simeq D\boxtimes m(b_f(X,\alpha)).
 \end{aligned}
\]
These equivalences are natural in the test, including its
correspondences, and compatible with products and composition of
base maps. In particular \(f^*\iota_S\simeq\iota_{S'}\) and
\(f^*T_S\simeq T_{S'}\) coherently. The right adjoint on local
categorical presheaves is given by
\begin{equation}\label{eq:direct-image}
              (f_*E)(X,\alpha)\simeq E(b_f(X,\alpha)).
\end{equation}
\end{theorem}

We record how to pass from presentations over individual bases to a
functor. This also specifies which compatibilities are needed when we
change coefficients or topology.

\begin{lemma}[Localization in a diagram]\label{lem:diagram-localization}
Let \(I\) be an \(\infty\)-category and
\(P:I\to\operatorname{CAlg}(\operatorname{Pr}^{\mathrm L})\) a functor.
For each \(i\) let \(\ell_i:P(i)\to Q_i\) be a symmetric monoidal
localization generated by a set of maps \(W_i\). Suppose for each
\(a:i\to j\) that \(\ell_j P(a)\) inverts \(W_i\). The localizations
assemble into a natural transformation \(P\to Q\), with a
contractible space of choices for the extension with these components.
The same holds for associative algebras and for diagrams with a
fixed structure map from a constant algebra.
\end{lemma}

\begin{proof}
Precomposition with \(\ell_i\) identifies the space of symmetric
monoidal left adjoints out of \(Q_i\) with the subspace of those
out of \(P(i)\) inverting \(W_i\). Indeed the underlying functor
factors by localization. Tensor comparisons and their coherences
descend by full faithfulness of precomposition in each variable.
Colimits descend since they are computed by applying \(\ell_i\)
to colimits of representatives. See \cite[\S2.2.1]{higher-algebra}.

Pull the source evaluation of the arrow category of
\(\operatorname{CAlg}(\operatorname{Pr}^{\mathrm L})\) back along
\(P\). In this total category take the full subcategory on the
chosen arrows \(\ell_i\). The fiber of its mapping space over
\(a:i\to j\), from \(\ell_i\) to \(\ell_j\), is the space of
factorizations of \(\ell_j P(a)\) through \(\ell_i\), including
the commuting homotopy. It is contractible by the first paragraph.
The projection to \(I\) is therefore fully faithful and essentially
surjective. An inverse gives the required coherent diagram of arrows.
The proof for associative products is identical. A given cone into
\(P\) is carried to a cone into \(Q\) by composition.
\end{proof}

\begin{proof}[Proof of Theorem~\ref{thm:coherent-pullback}]
\emph{Presheaves.}
Day convolution makes the presheaf category on a small symmetric
monoidal category its free presentably symmetric monoidal completion
\cite[Proposition~4.8.1.10 and Corollary~4.8.1.12]{higher-algebra}.
The natural universal property makes this completion functorial,
by left Kan extension along the opposite of each functor on tests.
Apply it to Proposition~\ref{prop:twisted-family}. Localize at
\[
 \coprod_{i\in I}y(X_i,\alpha_i)\longrightarrow
                 y\left(\coprod_{i\in I}(X_i,\alpha_i)\right)
                 \qquad (I\ \text{finite}),
\]
where \(y\) denotes ordinary Yoneda and \(I=\varnothing\) is allowed.
These maps are preserved by tensoring with representables and by
base change. By generation under colimits the localization is monoidal.
Lemma~\ref{lem:diagram-localization} gives the functor
\(\mathcal P^{\mathrm{tw}}\). Its transition \(f^*_{\mathrm{raw}}\)
has right adjoint restriction \(b_f^*\) along \(b_f\), which preserves
additivity. The same argument applies to \(\mathcal P^{\mathrm{fr}}\).

\emph{Geometric localization.}
For a finite Nisnevich covering family with disjoint union \(U\to X\)
and nerve \(U_\bullet\) take the maps
\[
  |h(U_\bullet,\alpha|_{U_\bullet})|\longrightarrow h(X,\alpha)
\]
for all twists. Derived pullback preserves these augmentations.
Indeed it preserves \'etale morphisms and their fiber products,
and on truncations the covering condition is stable under every
base change.
Lemma~\ref{lem:diagram-localization} gives \(\mathcal G\) together
with a natural transformation \(L:\mathcal P^{\mathrm{tw}}\to
\mathcal G\). In particular
\[
                f^* L_S\simeq L_{S'} f^*_{\mathrm{raw}}.
\]
The twist-zero inclusions of Lemma~\ref{lem:rank} are natural in
the base. Applying the same construction to them gives the natural
transformations \(j_!:\mathcal P^{\mathrm{fr}}\to
\mathcal P^{\mathrm{tw}}\) and \(J=Lj_!\). For the first one this
uses the diagram of the two test categories indexed by
\(\mathrm{dSch}^{\mathrm{op}}\times[1]\).

\emph{The structure under categorical spectra.}
Regard \(\mathcal G\) as a diagram of associative algebras by
forgetting the symmetry. Tensor its unit transformation
\(\mathcal S\to\mathcal G\) with the constant associative algebra
\(\mathrm{CatSp}\) in the symmetric monoidal category
\(\operatorname{Pr}^{\mathrm L}\). This produces a natural
transformation of diagrams of associative algebras
\[
 \underline{\mathrm{CatSp}}\simeq
 \underline{\mathrm{CatSp}}\otimes\underline{\mathcal S}
       \longrightarrow \underline{\mathrm{CatSp}}\otimes\mathcal G .
\]
The underline denotes a constant diagram. A diagram equipped with
this cone is precisely a functor to the undercategory in
\eqref{eq:global-functors}. Its component at \(S\) is \(\iota_S\).
For \(S''\xrightarrow{g}S'\xrightarrow{f}S\) the equivalence
\(g^*f^*\simeq(fg)^*\) and the triangle on \(\iota_S\) are induced
by the same simplex of this diagram. Higher simplices supply all
further compatibilities.

The formula on tests follows by Yoneda. In the presentation by
categorical presheaves of Theorem~\ref{thm:compact}, left Kan
extension followed by localization sends the exterior presheaf
generator \(D\boxtimes y(X,\alpha)\) to
\(D\boxtimes m(b_f(X,\alpha))\). The two constructions agree
naturally in \(D\) and the test, hence agree by the free presheaf
property. Restriction \(E\circ b_f^{\mathrm{op}}\) preserves local
objects by preservation of the defining diagrams. Taking right
adjoints therefore gives \eqref{eq:direct-image}.
\end{proof}

\subsection{Smooth pushforward and base change}

\begin{proposition}[Smooth pushforward]\label{prop:smooth-adjunction}
If \(p:U\to S\) is smooth and finitely presented, then \(p^*\)
has a left adjoint \(p_\sharp\) with
\[
 p_\sharp\Pi_U(X,\alpha)\simeq\Pi_S(X,\alpha),\qquad
 p_\sharp(E\otimes p^*F)\simeq p_\sharp E\otimes F .
\]
For \(f:S'\to S\), let \(p':U'\to S'\) and \(f':U'\to U\) be the
projections from \(U'=U\times_S S'\). The base change map
\(p'_\sharp(f')^*\to f^*p_\sharp\) is an equivalence.
The same statements hold for geometric motives \(m(X,\alpha)\)
in \(\mathcal G\).
\end{proposition}

\begin{proof}
Write \(c_p\) for the functor on tests composing their structure
maps with \(p\), leaving the supports and twists unchanged. Since
the cotangent complex of a left leg is relative to its source test,
no class from \(U/S\) occurs. Forgetting \(U\) preserves the fiber
products over intermediate tests in a string of correspondences.
This defines \(c_p\) on the interval diagrams and label spaces of
Proposition~\ref{prop:twisted-family}.

A support over a \(U\)-test \(X\) already maps to \(U\) through
\(X\). An \(S\)-label to a smooth \(Y/S\) is therefore the same
as a \(U\)-label to \(Y\times_S U\). In the twist convention of
Section~\ref{sec:foundations} the two framing conditions agree
term by term. This identifies the entire mapping spaces, naturally in
both variables since the identification commutes with taking further
fiber products and with the paths of framings. Thus \(c_p\dashv b_p\). On presheaves
\(p^*_{\mathrm{raw}}\) is restriction to these tests, as one sees
on representables and then on sifted colimits. Its left adjoint
is extension along the functor forgetting the base \(U\).
Forgetting the base carries covering nerves to covering nerves,
with the same twists in each degree.
Restriction consequently takes local objects to local objects.
This proves the localized adjunction. On categorical spectra the
same assertion follows by tensoring both adjoints and the unit and
counit with the identity of \(\mathrm{CatSp}\). In particular, on
local categorical presheaves \(p^*\) is restriction along
\(c_p^{\mathrm{op}}\), whereas \(p_*\) is restriction along
\(b_p^{\mathrm{op}}\) by \eqref{eq:direct-image}.

More precisely the projection map is adjoint to
\[
 E\otimes p^*F \xrightarrow{\ \eta_E\otimes 1\ }
           p^*p_\sharp E\otimes p^*F
           \simeq p^*(p_\sharp E\otimes F).
\]
For a test \(X/U\) and a test \(Y/S\), the identification
\(X\times_U(Y\times_S U)=X\times_S Y\) with its two pulled-back
twists proves the projection formula on representables.
The base change map is the mate of
\((f')^*p^*\simeq(p')^*f^*\), formed by the unit of \(p_\sharp\)
and counit of \(p'_\sharp\). On tests it is induced by
\(X\times_U U'=X\times_S S'\). The formulas are natural in all maps of tests.
On exterior products with categorical coefficients one tensors
the geometric formula with the identity on those coefficients, in
their given Gray order. Extending by colimits proves both assertions.
For composable smooth maps the identification
\((pq)_\sharp\simeq p_\sharp q_\sharp\) is induced by composition of
the \(c_p\) on tests. The unit and counit just used are its mates
under the corresponding pullback equivalence. Thus base change for
a rectangle is the paste of the maps for its two squares, and
iteration of the projection map agrees with the associativity
constraint. These identities hold on the whole diagrams by the
mapping-space adjunction and its triangle identities.
\end{proof}

\begin{corollary}\label{cor:sharp-unit}
For \(p:U\to S\) smooth of finite presentation and \(\xi\in K(U)\),
\[
 p_\sharp\mathbf1_U\simeq\Pi_S(U,0),\qquad
 p_\sharp\Pi_U(U,\xi)\simeq\Pi_S(U,\xi).
\]
In particular \(\operatorname{Map}(\Pi_S(U,0),E)\simeq
\operatorname{Map}(\mathbf1_U,p^*E)\).
\end{corollary}

\begin{proof}
Apply Proposition~\ref{prop:smooth-adjunction} to the identity test
of \(U\), then use the adjunction.
\end{proof}

For smooth \(p\) one can also form the adjoint pair
\[
 p_\sharp\bigl(\Pi_U(U,-[\Omega_{U/S}])\otimes-\bigr)
 \ \dashv\ \Pi_U(U,[\Omega_{U/S}])\otimes p^* .
\]
This follows from invertibility of twists over \(U\). Its left
adjoint takes the unit to \(\Pi_S(U,-[\Omega_{U/S}])\). The
adjunction alone gives no identification with \(p_*\) for proper
\(p\). Proposition~\ref{prop:projective-direct-image} will give an
obstruction to any such identification for the projective line.

\begin{remark}\label{rem:etale-extension}
For a separated \'etale \(p\) of finite presentation there is also a
symmetric monoidal equivalence
\[
 \mathcal P^{\mathrm{tw}}(U)
   \otimes_{\mathcal P^{\mathrm{tw}}(S)}\mathcal G(S)
     \simeq \mathcal G(U).
\]
Indeed, the graph \(X\to X\times_S U\) of a \(U\)-test is clopen,
by the corresponding property of the diagonal of \(p\). It gives a
summand with its original twist, naturally for graph maps over \(U\).
Each defining diagram over \(U\) is therefore a retract of the
pullback of the same diagram viewed over \(S\). This identifies
the relations in the indicated pushout.
\end{remark}

\subsection{Affine evaluation of pullback}

Let \(D\) be an animated commutative ring. For an animated
\(D\)-algebra \(A\), let \(\mathcal I_D(A)\) be the \(\infty\)-category
of smooth finitely presented \(D\)-algebras \(B\) with a map
\(B\to A\) over \(D\). A morphism includes the homotopy identifying
the composites into \(A\). This category has finite coproducts,
computed by tensor products over \(D\), and is therefore sifted.
A functor \(F\) of animated \(D\)-algebras is left Kan extended
from smooth algebras if
\[
  \operatorname*{colim}_{B\in\mathcal I_D(A)} F(B)
          \longrightarrow F(A)
\]
is an equivalence for each \(A\). Equivalently it is a colimit of
functors represented by smooth affine schemes of finite presentation
over \(D\).

\begin{lemma}[Approximation of twisted correspondences]
\label{lem:smooth-kernels}
Fix a smooth finitely presented \(Y/\operatorname{Spec}D\) and
\(\gamma\in K(Y)\). On affine inputs \(\operatorname{Spec}A\)
consider the space of data
\[
 \alpha\in K(A),\qquad
 \operatorname{Spec}A\xleftarrow{p}Z\xrightarrow{g}Y,\qquad
 [L_{Z/\operatorname{Spec}A}]+g^*\gamma\simeq p^*\alpha ,
\]
where \(p\) is finite quasi-smooth.
This functor of \(A\) is left Kan extended from smooth algebras.
The assertion holds also with \(\alpha\) fixed to any integer
twist. Both assertions apply to ordinary and to derived affine inputs.
\end{lemma}

\begin{proof}
First omit the path and the source twist. The moduli of supports
with labels satisfy Mathew's criterion
\cite[Proposition~A.0.1]{cobordism}. We give the three checks.
For filtered colimits use finite-presentation approximation, as
in \cite[Proposition~1.6]{toen-approximation}. Here the supports
are affine. Their algebras are compact in the category of algebras
over the given base, and descend along filtered colimits by the
finite cell presentation up to retract. Maps and equivalences
descend by compactness. The Tor-amplitude bound on the perfect
relative cotangent complex descends by the openness of the locus
of this bound and quasi-compactness. Finiteness descends on
classical truncations. The label descends by finite presentation
of \(Y\). Across a henselian surjection one can lift an affine
quasi-smooth support and retain the finite summand meeting the
given closed fiber \cite[Lemma~2.5.2 and proof of Lemma~2.5.3]{cobordism}.
The induced pair on the lifted support is henselian by finiteness. Smoothness of \(Y\) gives a lift of the label
\cite[proof of Proposition~A.0.4]{cobordism}. This proves surjectivity
on components. Finally, across a pullback of henselian surjections
the supports glue by \cite[Lemma~2.3.4]{cobordism}. One can
check finiteness on the two closed pieces. Indeed the resulting
map on truncations is of finite presentation, quasi-finite and
proper, the latter by descent along the finite surjection from
the disjoint union of the two pieces. The glued support is their
pushout along the common restriction, so labels glue as well.
For a variable source twist we take the product with \(K(A)\),
which is left Kan extended by \cite[Example~A.0.6]{cobordism}.
Siftedness ensures that the product has the same property.

Pull the resulting colimit of smooth representables back along the
forgetful map from the data with paths. Universality of colimits of
spaces reduces the problem to a single support
\(\operatorname{Spec}F\to\operatorname{Spec}B\) in this colimit,
with \(B\) smooth over \(D\), and to the two specified points
\(v,w\in K(F)\). Put \(F_C=F\otimes_B^{\mathrm L} C\) for a
\(B\)-algebra \(C\). We show that the functor
\[
       C\longmapsto \operatorname{Path}_{K(F_C)}(v_C,w_C)
\]
is left Kan extended from smooth \(B\)-algebras.

For this purpose first consider the space of finite projective
modules over \(F_C\). It preserves filtered colimits and satisfies
Milnor patching for pullbacks of surjections. Indeed these pullbacks
remain pullbacks after derived tensor with \(F\), since the square on
underlying modules is a pullback in the stable module category.
The surjectivity on \(\pi_0\) ensures that its pullback is connective.
A henselian surjection of \(B\)-algebras remains henselian after the
same base change, by finiteness. Hence the spaces of finite projectives
induce bijections on components along these surjections
\cite[Lemma~2.5.1]{cobordism}. The criterion applies again.
Group completion then gives the left Kan extension statement for
\(K(F_C)\) by \cite[Lemma~A.0.5 and Example~A.0.6]{cobordism}.

Take the augmented simplicial resolution \(C_\bullet\to C\) of
\cite[proof of Proposition~A.0.1]{cobordism}, with ind-smooth terms
and henselian surjections to the matching objects. Each term also
maps to \(C\) by a henselian surjection. Every smooth representable
sends this resolution to a realization diagram, and so does any
colimit of such representables. Thus
\[
  |K(F_{C_\bullet})|\simeq K(F_C),\qquad
  K_0(F_{C_i})\simeq K_0(F_C).
\]
The second isomorphism follows by group completing isomorphism
classes of projectives. In particular the two points lie in
distinct components throughout, or in the same component throughout.
In the first case all path spaces are empty. In the second, we
restrict to the corresponding connected components. They realize
to the chosen component since the simplicial set of components
is constant. Geometric realization now commutes with the pullback
of the two endpoints over these connected spaces
\cite[Lemma~5.5.6.17]{higher-algebra}. This proves that the
path-space functor realizes the resolution. Its smooth left Kan
extension does so too and agrees with it on the ind-smooth terms by
finitarity. This proves the claim. Composing smooth morphisms gives
the assertion over \(D\).
\end{proof}

\begin{proposition}[Pullback on affine tests]\label{prop:affine-pullback}
Let \(f:\operatorname{Spec}D'\to\operatorname{Spec}D\) and
let \(A\) be a smooth finitely presented \(D'\)-algebra. For
\(P\in\mathcal P^{\mathrm{tw}}(\operatorname{Spec}D)\) and
\(a\in\mathbb Z\) there is a natural equivalence
\begin{equation}\label{eq:affine-pullback}
 (f^*_{\mathrm{raw}}P)(\operatorname{Spec}A,a)
   \simeq\operatorname*{colim}_{B\in\mathcal I_D(A)}
                       P(\operatorname{Spec}B,a).
\end{equation}
The same formula holds for additive presheaves valued in spectra
or in categorical spectra. It also holds, omitting the twists,
for ordinary framed presheaves. In particular, for
any morphism \(f:S'\to S\) of qcqs derived schemes and every \(n\geq0\),
the map on ordinary framed presheaves
\[
 f^*_{\mathrm{raw}} K_{n,S}(-,Y)
       \longrightarrow K_{n,S'}(-,Y\times_S S')
\]
is a Nisnevich local equivalence, compatible with composition and
exterior products of kernels.
\end{proposition}

\begin{proof}
The maps \(B\to A\) induce a comparison from the colimit by
pullback along graphs. For \(P=h(Y,\gamma)\) this is the fixed
twist assertion of Lemma~\ref{lem:smooth-kernels}. Indeed, a
\(D\)-label to \(Y\) on a support over \(A\) is the same as a
\(D'\)-label to \(Y_{D'}\). Both sides preserve sifted colimits in
\(P\). The representables generate under such colimits, giving
\eqref{eq:affine-pullback}.

For coefficients in a presentable semiadditive category \(\mathcal V\),
the presheaf represented by a test \(W\) with coefficient
\(D_0\in\mathcal V\) has value at \(T\) given by
\[
 \operatorname{Map}_{\mathrm{Corr}^{\mathrm{tw}}(S)}(T,W)
       \otimes D_0 .
\]
Here \(S=\operatorname{Spec}D\), the mapping space has its additive structure, and
the tensor denotes the action of commutative monoids in spaces
on \(\mathcal V\) \cite[\S\S4--5]{ggn}. This formula follows
by mapping to an additive presheaf and applying Yoneda to the
presheaf of commutative monoids of maps from \(D_0\).
The space-valued comparison on representables is additive and
the forgetful functor on commutative monoids computes sifted
colimits. Thus tensoring that comparison with \(D_0\) proves
the claim on these generators. Evaluation preserves all colimits
of additive \(\mathcal V\)-valued presheaves because finite products
are finite coproducts in \(\mathcal V\). This extends the claim to
all such presheaves and applies in particular to
\(\operatorname{Sp}\) and \(\mathrm{CatSp}\). The proof for
ordinary framed presheaves uses the same argument with both
twists zero.

Apply the ordinary formula to \(K_{n,S}(-,Y)\), using
Lemma~\ref{lem:smooth-kernels} for target \((Y,n)\) and source
twist zero. This proves the kernel comparison on smooth affine
tests over affine bases. For general bases, pullback to a
quasi-compact open is restriction by the smooth adjunction, also
for ordinary framed presheaves. We may thus work on affine opens of
\(S'\) over affine opens of \(S\), where the calculation suffices by
Lemma~\ref{lem:basis}. Compatibility follows from derived base change
of supports and the cotangent transitivity triangle.
\end{proof}

\begin{remark}
For a general \(\alpha\in K(A)\) one takes the homotopy fiber at
\(\alpha\) of
\[
 \operatorname*{colim}_{B\in\mathcal I_D(A)}
      \left(\operatorname*{colim}_{\xi\in K(B)}
                  P(\operatorname{Spec}B,\xi)\right)\longrightarrow K(A)
\]
for space-valued \(P\). The inner colimit is the total space over
\(K(B)\), using transport along paths of twists. The argument on
representables now uses the variable twist assertion of
Lemma~\ref{lem:smooth-kernels}. The formula extends by sifted
colimits since passage to a fiber over a fixed space preserves
colimits. These are presheaf computations. To pull back a localized
object one applies \(L\) to the resulting presheaf.
\end{remark}

\subsection{The coefficient algebra and the functor of premotives}

\begin{proposition}[Pullback of the coefficient algebra]\label{prop:degree-base}
For every \(f:S'\to S\) and every commutative semiring \(R\) there
are canonical equivalences
\[
 f^*H^{\mathrm{geom}}_{S,R}\xrightarrow{\ \simeq\ } H^{\mathrm{geom}}_{S',R},\qquad
 f^*HR_S\xrightarrow{\ \simeq\ } HR_{S'}
\]
of commutative geometric algebras and of central algebras,
respectively. In the second formula equip
\(f^*HR_S=\mathbb F\boxtimes f^*H^{\mathrm{geom}}_{S,R}\) with the central
structure given by the geometric symmetry over \(S'\).
The equivalences are coherent in \(f\) and natural in \(R\).
\end{proposition}

\begin{proof}
Write \(b_f\) also for the functor on ordinary framed tests.
The right adjoint \(b_f^*\) to \(f^*_{\mathrm{raw}}\) is lax
symmetric monoidal. Pullback of functions along \(X'\to X\) gives
a morphism of commutative Day algebras
\[
 A_{S,R}\longrightarrow b_f^* A_{S',R}.
\]
Indeed pullback preserves clopen decompositions, the ranks of
their finite locally free direct images, and all exterior products.
These equations of functions hold for every string of base maps
and commute with application of every homomorphism of semirings.
Since the targets on tests are discrete this gives the coherent
comparison. Its adjoint
\(f^*_{\mathrm{raw}} A_{S,R}\to A_{S',R}\)
is compatible with composition by the naturality of the adjunction
equivalences for composites.
On affine tests over an affine base we have
\[
 \operatorname{LC}(X,R)=
 \operatorname*{colim}_{\substack{F\subset R\\ F\ \mathrm{finite}}}
\operatorname{Map}_S\left(X,\coprod_{r\in F} S\right),
\]
since the mapping spaces on the right are the discrete spaces of
clopen decompositions and a locally constant function on a
quasi-compact space has finite image. The schemes on the right
are smooth affine over \(S\).
Formula~\eqref{eq:affine-pullback} therefore identifies the comparison
on affine tests with the identity on locally constant functions.
This gives a Nisnevich equivalence by open restriction and
Lemma~\ref{lem:basis}. The inclusions \(j\) commute with base change,
so their additive left Kan extensions commute with presheaf pullback.
Induction takes ordinary framed Nisnevich relations to Nisnevich
relations on the twisted tests. Applying \(J\) now gives the first
assertion. For the second, take the exterior product with
\(\mathbb F\). The half-braiding on \(D\boxtimes m(Y,\xi)\)
uses the unit constraints on \(D\) and the geometric symmetry.
The transition is the identity on the first factor and symmetric
monoidal on the second. Hence the half-braiding comparison commutes
on exterior generators and, by colimits, on all objects pulled back
from \(S\). On an arbitrary object over \(S'\) the compatibility
is the naturality of the geometric symmetry with respect to
\(f^*H^{\mathrm{geom}}_{S,R}\to H^{\mathrm{geom}}_{S',R}\). This constructs the comparison directly
without assuming a functor on monoidal centers.
\end{proof}

\begin{theorem}[The functor of categorical premotives]\label{thm:motivic-pullback}
For a commutative semiring \(R\) there are functors
\[
 \begin{aligned}
 \mathcal G(-,R)&:\mathrm{dSch}^{\mathrm{op}}\longrightarrow
       \operatorname{CAlg}(\operatorname{Pr}^{\mathrm L})_{\mathcal P_R/},\\
 \mathrm{PCatDM}(-,R)&:\mathrm{dSch}^{\mathrm{op}}\longrightarrow
          \operatorname{Alg}(\operatorname{Pr}^{\mathrm L})_{D(R)/}.
 \end{aligned}
\]
The structure maps in the second line are \(\lambda_{S,R}\) of
Section~\ref{sec:coeff}. The free-module functors form a natural
transformation from \(\mathrm{PCatSH}\) to \(\mathrm{PCatDM}(-,R)\)
under \(\mathrm{CatSp}\), using the scalar extension
\(\mathrm{CatSp}\to D(R)\) on the target. For \(f:S'\to S\),
\[
 f^*M_R^{\mathrm{pre}}(X,\alpha)\simeq M_R^{\mathrm{pre}}(b_f(X,\alpha)).
\]
The pullbacks commute with change of semiring. More precisely,
\((S,R)\mapsto(D(R)\to\mathrm{PCatDM}(S,R))\) defines a functor on
\(\mathrm{dSch}^{\mathrm{op}}\times\mathrm{CSemiring}\) to the arrow
category of \(\operatorname{Alg}(\operatorname{Pr}^{\mathrm L})\),
where \(\mathrm{CSemiring}\) denotes commutative semirings.
\end{theorem}

\begin{proof}
Fix \(S_0\) and vary \(S\) over it. There is a natural comparison
\begin{equation}\label{eq:module-base-pushout}
 \mathcal G(S)\otimes_{\mathcal G(S_0)}\mathcal G(S_0,R)
                   \xrightarrow{\ \simeq\ }\mathcal G(S,R).
\end{equation}
Indeed apply Lemma~\ref{lem:linear-change} to pullback from \(S_0\)
and use Proposition~\ref{prop:degree-base} to identify the
pulled-back coefficient algebra. The comparison carries an exterior
pair to the tensor product of the first factor with the pullback of
the second, with its induced module action. Its construction uses the
comparison of coefficient algebras, so the compositions agree by the
compatibility in that proposition.

Here is a construction of the functors that supplies all the
coherences at once. Take \(S_0=\operatorname{Spec}\mathbb Z\).
Since it is initial in \(\mathrm{dSch}^{\mathrm{op}}\),
Theorem~\ref{thm:coherent-pullback} lifts \(\mathcal G\) to a
diagram under \(\mathcal G(S_0)\). The left side of
\eqref{eq:module-base-pushout} is the pushout of commutative
algebras in \(\operatorname{Pr}^{\mathrm L}\) along the free-module
functor at \(S_0\). Indeed the relative tensor bar computes this
pushout, since the tensor of two commutative algebras is their
coproduct and the underlying category computes geometric realizations
of commutative algebras \cite[Corollary~3.2.3.2]{higher-algebra}.
Taking pushouts gives a functor under \(\mathcal G(S_0,R)\).
Precompose its structure maps with
\(\mathcal P_R\to\mathcal G(S_0,R)\). This constructs the first
line of the theorem. The equivalence \eqref{eq:module-base-pushout}
identifies its arrows with pullback of modules by the formula on
exterior pairs. In particular the other maps into the pushouts
are the free-module functors.

Varying \(R\) in these pushout diagrams uses the scalar arrows of
Section~\ref{sec:coeff}. Functoriality of the pushout in the entire
span gives the compatibility between the two variables, including
all higher simplices. Tensor this diagram of arrows with the constant
associative algebra \(\mathrm{CatSp}\). Its source at \(R\) becomes
\(D(R)\) by \eqref{eq:base-coefficient-action} and its target becomes
\(\mathrm{PCatDM}(S,R)\) by Theorem~\ref{thm:modules}. This proves
the categorical assertions and identifies the formula on free tests.
\end{proof}

\begin{corollary}\label{cor:compact-pullback}
Pullback along any morphism of qcqs derived schemes preserves compact
objects in \(\mathrm{PCatSH}\) and \(\mathrm{PCatDM}(-,R)\).
For a smooth finitely presented \(p:U\to S\), the smooth adjunction,
projection formula and base change of
Proposition~\ref{prop:smooth-adjunction} also hold for premotives with
coefficients. The functor \(p_\sharp\) preserves compact objects
in both categories.
\end{corollary}

\begin{proof}
Pullback takes a compact generator
\(G_{n,r}\boxtimes m(X,a)\) to
\(G_{n,r}\boxtimes m(X\times_S S',a)\). The latter is compact by
Theorem~\ref{thm:compact}, even when the base-changed scheme is
not affine. Compact objects are retracts of finite colimits of the
generators. The same argument applies to modules by
Corollary~\ref{cor:compact-modules}, since pullback commutes with
the free-module functor.

By Proposition~\ref{prop:degree-base} the algebra over \(U\) is
\(p^*HR_S\). For a module \(N\) over it, give \(p_\sharp N\) the
action
\[
 HR_S\otimes p_\sharp N
   \simeq p_\sharp(p^*HR_S\otimes N)\longrightarrow p_\sharp N .
\]
Coherence of the projection formula gives the module axioms. On free
modules this functor is left adjoint to pullback by the ordinary
adjunction, and the bar resolution extends the assertion to all
modules. The same resolution gives base change and the projection
formula for relative tensor products. Finally \(p^*\) preserves
filtered colimits, so its left adjoint preserves compact objects.
\end{proof}

\begin{corollary}[Functoriality of the adjoints]\label{cor:adjoints}
Let \(\mathrm{dSch}_{\mathrm{sm}}\) be the wide subcategory of
\(\mathrm{dSch}\) on smooth morphisms of finite presentation.
Passing to adjoints gives functors
\[
 \begin{aligned}
 \mathrm{dSch}&\longrightarrow\operatorname{Pr}^{\mathrm R},
        & S&\longmapsto\mathrm{PCatSH}(S),& f&\longmapsto f_*,\\
 \mathrm{dSch}_{\mathrm{sm}}&\longrightarrow\operatorname{Pr}^{\mathrm L},
        & S&\longmapsto\mathrm{PCatSH}(S),& p&\longmapsto p_\sharp.
 \end{aligned}
\]
Here \(\operatorname{Pr}^{\mathrm R}\) has presentable categories as
objects and accessible right adjoints as morphisms. Both assertions
also hold for \(\mathrm{PCatDM}(-,R)\) at fixed \(R\). In the first
line for premotives the underlying direct image is given by
\eqref{eq:direct-image}, with the module action induced by adjunction.
\end{corollary}

\begin{proof}
Forget the algebra structures in
Theorems~\ref{thm:coherent-pullback} and~\ref{thm:motivic-pullback}.
Use the equivalence
\((\operatorname{Pr}^{\mathrm L})^{\mathrm{op}}\simeq
\operatorname{Pr}^{\mathrm R}\) given by passing to right adjoints
\cite[\S5.5.3]{htt-slices}. On the smooth subcategory the pullbacks
also belong to \(\operatorname{Pr}^{\mathrm R}\) by
Proposition~\ref{prop:smooth-adjunction} and
Corollary~\ref{cor:compact-pullback}. Hence they define a diagram
there, since being a right adjoint is a property of an edge.
Passing to left adjoints gives the second functor.

For a module \(N\) over \(HR_{S'}\), let \(N_0\) be its underlying
object. The action on \(f_*N_0\) is adjoint to the composite
\[
 f^*(HR_S\otimes f_*N_0)
 \simeq HR_{S'}\otimes f^* f_*N_0
 \longrightarrow HR_{S'}\otimes N_0\longrightarrow N_0 .
\]
It inherits the action identities from the lax monoidal structure
on \(f_*\). On free modules the adjunction is the underlying
adjunction. Resolving the source module by free ones proves it for
every module.
\end{proof}

For example, let a Cartesian square have vertical maps \(f':X'\to S'\)
and \(f:X\to S\), and horizontal maps \(u':X'\to X\) and \(u:S'\to S\).
For arbitrary \(u\) there is a mate
\(u^* f_*\to f'_* (u')^*\). When \(u\) is smooth of finite presentation
it is invertible, since it is right adjoint to the base change
equivalence \(u'_\sharp(f')^*\simeq f^*u_\sharp\) of
Proposition~\ref{prop:smooth-adjunction}. This argument uses smoothness
of the horizontal maps.

\paragraph{Group completion in the base.}
The functor \(S\mapsto\operatorname{Sp}\otimes\mathcal G(S)\)
takes values in
\(\operatorname{CAlg}(\operatorname{Pr}^{\mathrm L})_{\operatorname{Sp}/}\).
By Proposition~\ref{prop:group-completion} its values identify with
\(\mathrm{PCatSH}(S)^{\mathrm{gp}}\). The maps \(g_S\) form a
natural transformation of associative algebra diagrams under
\(\mathrm{CatSp}\), using the scalar reflection
\(\mathrm{CatSp}\to\operatorname{Sp}\) on the grouplike side.
Indeed this transformation is the exterior product of that scalar
reflection with the identity of the functor \(\mathcal G\).
Under the presheaf description, the right adjoints \(f_*\) on the
grouplike side are restrictions of the categorical direct images
since \eqref{eq:direct-image} preserves spectrum-valued objects.

\subsection{Limits and sifted colimits of the theories}

\begin{lemma}\label{lem:limits-target}
For an associative algebra \(D\) in \(\operatorname{Pr}^{\mathrm L}\),
the forgetful functor
\[
 \operatorname{Alg}(\operatorname{Pr}^{\mathrm L})_{D/}
                    \longrightarrow\operatorname{Pr}^{\mathrm L}
\]
detects equivalences and computes small limits and sifted colimits
on the underlying presentable categories. The same statements hold
for commutative algebras with a fixed commutative algebra as source.
In particular a limit in either target can be computed on underlying
\(\infty\)-categories.
\end{lemma}

\begin{proof}
For a limit, the cone from \(D\) is given by the compatible cones
to the individual terms. For a sifted colimit the domain of the
induced arrow is still \(D\), since the indexing category has
contractible groupoid completion. This deals with the undercategories.
Algebra limits are created on underlying objects. For sifted colimits
the same holds since tensor product preserves colimits in each variable
and the diagonal into each finite power of the indexing category is
final \cite[Corollary~3.2.2.4 and Proposition~3.2.3.1]{higher-algebra}.
The underlying-object functors are conservative since equivalences
of algebras are detected on the unique color. Finally limits of
presentable categories and left adjoints are computed in the category
of large categories \cite[Proposition~5.5.3.13]{htt-slices}.
\end{proof}

In particular tensoring a diagram of commutative algebras with
\(\mathrm{CatSp}\), with the cone of
Theorem~\ref{thm:coherent-pullback}, preserves sifted colimits.
For limits we will instead exhibit an inverse to the descent
comparison. This distinction matters even for a finite cover.

\begin{theorem}[Continuity]\label{thm:continuity}
Let \(I\) be filtered and \((S_i)_{i\in I^{\mathrm{op}}}\) an inverse
system of qcqs derived schemes with affine transition maps. Write
\(S=\lim_i S_i\). Pullback induces equivalences
\[
 \begin{aligned}
  \operatorname*{colim}_{i\in I}\mathrm{PCatSH}(S_i)
      &\simeq \mathrm{PCatSH}(S),\\
  \operatorname*{colim}_{i\in I}\mathrm{PCatDM}(S_i,R)
      &\simeq \mathrm{PCatDM}(S,R).
 \end{aligned}
\]
The first colimit is taken in
\(\operatorname{Alg}(\operatorname{Pr}^{\mathrm L})_{\mathrm{CatSp}/}\)
and the second in
\(\operatorname{Alg}(\operatorname{Pr}^{\mathrm L})_{D(R)/}\).
The analogous formulas for \(\mathcal G\) and \(\mathcal G(-,R)\)
hold in \(\operatorname{CAlg}(\operatorname{Pr}^{\mathrm L})\)
and its undercategory at \(\mathcal P_R\), respectively.
\end{theorem}

\begin{proof}
We first record the approximation argument for the test schemes.
After passing to a cofinal category of stages over one fixed
stage we may choose a finite affine cover there and pull it back
throughout the system. Over an affine base the assertion is
finite-presentation approximation as in
\cite[Proposition~1.6]{toen-approximation}. For animated rings the
affine argument uses the description of compact algebras as the
idempotent completion of finite cell algebras. Finite cell algebras
descend because each attaching map has compact source. Their
mapping spaces commute with passage to the limit by compactness.
For a retract, descend its projector in the homotopy category
and split that projector in the homotopy category of animated
algebras at the chosen stage, as in the proof of
\cite[Lemma~1.7]{toen-approximation}. The resulting retract is
again compact and its pullback recovers the original algebra.
The perfect
relative cotangent complex descends with the algebra and the locus
where it has Tor-amplitude zero is open. Its complement disappears at
a finite stage if it disappears on the limit, by quasi-compactness
and affine transition maps. This proves the smooth affine assertion.

For arbitrary tests glue affine pieces by binary open covers.
The open subsets needed for gluing descend, since on affines
they are finite unions of principal opens on truncations. The
intersections for a separated scheme are affine, and the
intersection of two affine opens in the general case is
quasi-compact and separated. Thus a second finite affine cover
of each such intersection reduces to the separated case. For maps
into a given target one first refines the source by affine opens
mapping into affine opens of the target. The compatibility of maps
on overlaps is computed by the pullback for a binary open cover,
which commutes with filtered colimits of spaces. This also proves
descent of the equivalences used for gluing. The same argument
applied to the chosen cover of the base proves approximation for
the original system.

On these schemes the space of twists commutes with passage to
the limit. Indeed perfect
complexes, their mapping spaces and finite diagrams of them descend
by affine approximation and gluing on a finite affine cover.
One can compute the gluing by successive pullbacks for binary open
covers, reducing the intersections of affine opens to the separated
case. Algebraic \(K\)-theory commutes with filtered colimits
\cite{k-continuity}.

For a pair of twisted tests descending to a fixed stage, the
correspondence space is likewise the filtered colimit of those at
later stages. First descend the finite quasi-smooth support and its
label, by \cite[Proposition~1.6]{toen-approximation} and finiteness
on truncations, as in \cite[Proposition~2.3.1(ii)]{cobordism}.
Here a label over a later stage is equivalent to a label in the
fixed target over the initial stage, since the base map of the
support is specified by the source. Over a fixed support the two
endpoints of the framing commute with pullback. Its space of paths
commutes with this colimit by finitarity of \(K\)-theory on the
support and exactness of filtered colimits of spaces. This proves
the claim with all its homotopies. Disjoint union, composition and
exterior product are preserved. The twisted test category is thus
the filtered colimit of the stage categories with these operations.
Its free sifted completion with Day convolution has the same
property by the universal property of additive presheaves.

A finite Nisnevich cover descends to a finite family of \'etale
maps at one stage, using the same argument for the vanishing of
the relative cotangent complex. Their disjoint union becomes
completely decomposed at a later stage by applying
\cite[Lemma~37.78.5]{stacks} on truncations. The entire
\v{C}ech diagram with its twists then comes from this stage.
Thus every relation on the limit comes from a stage and every
stage relation holds on the limit. For any presentably symmetric
monoidal target, a
strong symmetric monoidal left adjoint out of \(\mathcal G(S)\)
amounts to a finite-sum-preserving symmetric monoidal functor on
the tests carrying the specified covering nerves to colimit cones.
Here finite sums means finite
coproducts. This follows by the two localizations in the proof of
Theorem~\ref{thm:coherent-pullback}. These conditions on a functor
on the colimit of the test categories are exactly the conditions at
the stages, by the descent of the diagrams just proved. This proves
the colimit formula for \(\mathcal G\) by its mapping spaces. For the coefficient formula take \(S_0=\operatorname{Spec}
\mathbb Z\) in \eqref{eq:module-base-pushout}. The pushout functor preserves colimits in the
undercategory by adjunction to restriction. Lemma~\ref{lem:limits-target}
allows us to compute the sifted colimits before adding the structure
arrows and to tensor with \(\mathrm{CatSp}\). This proves the two
categorical statements.
\end{proof}

\subsection{Nisnevich descent in the base}

\begin{theorem}\label{thm:descent}
The functors \(\mathrm{PCatSH}\) and \(\mathrm{PCatDM}(-,R)\) are
Nisnevich sheaves on \(\mathrm{dSch}\) with values in
\(\operatorname{Alg}(\operatorname{Pr}^{\mathrm L})_{\mathrm{CatSp}/}\)
and \(\operatorname{Alg}(\operatorname{Pr}^{\mathrm L})_{D(R)/}\),
respectively.
For a finite Nisnevich covering family with disjoint union \(U\to S\)
and \v{C}ech nerve \(U_\bullet\), the equivalences are
\[
 \begin{aligned}
 \mathrm{PCatSH}(S)&\simeq\lim_{[n]\in\Delta}\mathrm{PCatSH}(U_n),\\
 \mathrm{PCatDM}(S,R)&\simeq\lim_{[n]\in\Delta}\mathrm{PCatDM}(U_n,R).
 \end{aligned}
\]
The geometric categories satisfy the same descent property.
\end{theorem}

\begin{proof}
We can work with separated \'etale maps of finite presentation.
Indeed these families form a basis by affine refinement and
existence of finite completely decomposed subfamilies
\cite[Tag 0GTL]{stacks}. Finite disjoint unions of bases give
products by decomposition of supports and additivity. The graph
relations split componentwise, and finite products of presentable
categories are also coproducts in \(\operatorname{Pr}^{\mathrm L}\),
so they are preserved by tensoring with \(\mathrm{CatSp}\).

Write \(p_n:U_n\to S\) for the structure maps. By
Proposition~\ref{prop:smooth-adjunction} and the Nisnevich relation
on the test \(S\), the counits give an equivalence
\begin{equation}\label{eq:descent-counit}
 \left|[n]\longmapsto (p_n)_\sharp p_n^* E\right|
  \simeq |\Pi_S(U_\bullet)|\otimes E\xrightarrow{\ \simeq\ } E .
\end{equation}
For a compatible family \(E_\bullet\) in the limit, define
\(E=|[n]\mapsto (p_n)_\sharp E_n|\).
For an operator \(h:U_n\to U_m\) of the nerve, the simplicial
map is
\[
 (p_n)_\sharp E_n\simeq (p_m)_\sharp h_\sharp h^*E_m
                  \xrightarrow{(p_m)_\sharp\varepsilon_h}
                   (p_m)_\sharp E_m .
\]
These adjunctions exist since the maps of the nerve are \'etale
of finite presentation. By adjunction the map corresponds to
\(E_n\simeq h^*E_m\) followed by the pullback of the unit
\(E_m\to p_m^*(p_m)_\sharp E_m\). Transposing the coherent descent
datum in this way gives all simplicial identities, since the
counit for a composite is the paste of the two counits. Denote the projections of
\(U_m\times_S U_n\) to \(U_m\) and \(U_n\) by \(q_n,r_n\).
On this product, identified with \(U_{m+n+1}\), the descent datum
gives \(r_n^* E_n\simeq q_n^* E_m\). Base change yields
\[
 p_m^* E\simeq |(q_n)_\sharp r_n^*E_n|
       \simeq |(q_n)_\sharp q_n^* E_m|\simeq E_m ,
\]
where the last equivalence is \eqref{eq:descent-counit} for the
pullback cover over \(U_m\). These identifications are compatible
with all maps of the nerve by functoriality of the adjunctions and
base change. Explicitly, under an operator in either
variable the identification on \(U_m\times_S U_n\) is the one
for the two projections of the concatenated string. Compatibility
in that variable is the descent identity for the corresponding map
of concatenated strings. Taking mates gives the displayed comparison
of simplicial objects by the pasting law of
Proposition~\ref{prop:smooth-adjunction}. Together with
\eqref{eq:descent-counit} this proves that realization is the
inverse to the comparison functor on underlying categories. The proof for \(\mathcal G\) uses \(m(U_n)\)
in place of \(\Pi_S(U_n)\).

By Proposition~\ref{prop:degree-base} the coefficient algebra
corresponds to the compatible family of coefficient algebras in
this limit. An algebra and a left module in a limit of monoidal
categories are precisely a compatible family of such pairs, by
the two-colored operad describing their operations. Taking the
fiber over the given algebra proves descent for its module category
by Theorem~\ref{thm:modules}. The equivalences are monoidal since
pullback preserves the relative tensor bars, and the given scalar
actions are compatible. Lemma~\ref{lem:limits-target} now promotes the resulting
equivalences of underlying categories to the asserted equivalences
in the two undercategories.
\end{proof}

\subsection{Reconstruction from smooth bases}

The continuity formula has a counterpart for animated rings that
need not be filtered colimits of smooth rings. It uses the full
category \(\mathcal I_{\mathbb Z}(A)\) of smooth algebras mapping to
a given animated ring \(A\). The colimit in the next lemma is a colimit of
\(\infty\)-categories. Thus we must account for compositions of
correspondences as well as individual arrows.

\begin{lemma}\label{lem:strings}
Let \(\mathrm{Corr}^{\mathrm{tw}}_{\mathrm{aff}}(A)\) denote the
full subcategory on smooth affine tests over \(\operatorname{Spec}A\)
with all twists. There is an equivalence
\[
 \operatorname*{colim}_{B\in\mathcal I_{\mathbb Z}(A)}
     \mathrm{Corr}^{\mathrm{tw}}_{\mathrm{aff}}(B)
     \xrightarrow{\ \simeq\ }
     \mathrm{Corr}^{\mathrm{tw}}_{\mathrm{aff}}(A)
\]
preserving sums and exterior products.
\end{lemma}

\begin{proof}
Fix an animated ring \(D\) and a smooth affine finitely presented
\(D\)-scheme \(V\). For a \(D\)-algebra \(A\), let \(P_V(A)\)
be the space of smooth affine finitely presented \(A\)-schemes
\(X\) with a \(D\)-map to \(V\). This functor satisfies Mathew's
criterion \cite[Proposition~A.0.1]{cobordism}. It preserves filtered
colimits by the approximation argument of
Theorem~\ref{thm:continuity}. Across a pullback of henselian
surjections, derived closed gluing
\cite[Lemma~2.3.4 and its proof]{cobordism} applies also with
cotangent amplitude zero. The glued scheme is affine, since the
pushout of affines along closed immersions is affine, and the
pushout property glues the maps to \(V\).

For the lifting assertion let \(A'\to A\) be surjective on
\(\pi_0\). View the given label as a morphism \(X\to V_A\),
where \(V_A=V\times_{\operatorname{Spec}D}\operatorname{Spec}A\).
This morphism is quasi-smooth by the cotangent triangle for a
map between smooth schemes. Apply
\cite[Lemma~2.5.2]{cobordism} to the closed immersion
\(V_A\to V_{A'}\). This gives an affine quasi-smooth lift
\(X'\to V_{A'}\), including the specified label. The smooth locus
of \(X'\to\operatorname{Spec}A'\) contains the entire closed fiber
\(X\), since the cotangent complex restricts to that of \(X/A\).
A principal open contained in this locus and containing \(X\)
exists by comaximality of the two disjoint closed subsets in
\(t_0X'\). Replacing \(X'\) by this open gives the required smooth
lift.

More generally, for a functor \(F\) of \(D\)-algebras, consider
the space of smooth affine \(X=\operatorname{Spec}C\) over \(A\)
of finite presentation, equipped with an element of \(F(C)\).
Forming this total space over the groupoid of choices of \(X\)
preserves colimits in \(F\). The preceding calculation for
\(F(C)=V(C)\) therefore applies to every \(F\) left Kan extended
from smooth \(D\)-algebras.

Use the simplicial space of strings of composable twisted spans,
with equivalences of the underlying tests and paths of twists
at the vertices. Its completion presents the test category.
We prove by induction on the length of a string that its space
is left Kan extended from smooth \(\mathbb Z\)-algebras. For length
zero apply the total space calculation to \(D=\mathbb Z\) and
\(F(C)=K(C)\). For the induction step, forget the first arrow
and express the space of tails as a colimit of smooth affine
representables \(\operatorname{Spec}D\) over \(\mathbb Z\), each
carrying a chosen tail. Pull this presentation back to the space
of longer strings. By universality of colimits it suffices to
extend any one of these tails.

Let \((Y,\gamma)\) be the first vertex of the chosen tail.
Over a \(D\)-algebra \(A\), the additional data are a smooth
affine \(X=\operatorname{Spec}C\) over \(A\), a twist on \(X\)
and a span to \((Y_A,\gamma_A)\). For fixed \(X\) this is the
variable twist functor of Lemma~\ref{lem:smooth-kernels} on \(C\),
since the map from the support to \(\operatorname{Spec}A\) is
already specified by \(X\). The total space calculation and
composition of smooth morphisms prove the induction. Thus the
colimit of the simplicial spaces is computed as asserted in each
degree. Passage to the categories they present is a left adjoint.
Finally, sifted colimits commute with finite products, so disjoint
union, exterior product and their coherences pass to this colimit.
\end{proof}

\begin{theorem}[Reconstruction]\label{thm:reconstruction}
For every animated ring \(A\) and commutative semiring \(R\), pullback gives
monoidal equivalences
\[
 \begin{aligned}
 \operatorname*{colim}_{B\in\mathcal I_{\mathbb Z}(A)}
        \mathrm{PCatSH}(\operatorname{Spec}B)
      &\simeq \mathrm{PCatSH}(\operatorname{Spec}A),\\
 \operatorname*{colim}_{B\in\mathcal I_{\mathbb Z}(A)}
        \mathrm{PCatDM}(\operatorname{Spec}B,R)
      &\simeq \mathrm{PCatDM}(\operatorname{Spec}A,R).
 \end{aligned}
\]
Let \(i:\mathrm{Sm}_{\mathbb Z}\hookrightarrow\mathrm{dSch}\)
include the smooth finitely presented schemes among qcqs derived schemes.
The smooth schemes over \(\mathbb Z\) are classical by flatness.
Writing \(a_{\mathrm{Nis}}\) for Nisnevich sheafification in the
base, the canonical maps
\[
 \begin{aligned}
 a_{\mathrm{Nis}}\operatorname{Lan}_{i^{\mathrm{op}}}
        (i^*\mathrm{PCatSH}) &\longrightarrow \mathrm{PCatSH},\\
 a_{\mathrm{Nis}}\operatorname{Lan}_{i^{\mathrm{op}}}
        (i^*\mathrm{PCatDM}(-,R)) &\longrightarrow \mathrm{PCatDM}(-,R)
 \end{aligned}
\]
are equivalences of functors to
\(\operatorname{Alg}(\operatorname{Pr}^{\mathrm L})_{\mathrm{CatSp}/}\)
and \(\operatorname{Alg}(\operatorname{Pr}^{\mathrm L})_{D(R)/}\),
respectively. The pointwise colimits above are taken in these
same categories. The analogous formulas for the geometric
categories use the targets of Theorem~\ref{thm:continuity}.
\end{theorem}

\begin{proof}
By Lemma~\ref{lem:basis} we may use the smooth affine basis.
Taking additive presheaves with Day convolution preserves the colimit
of Lemma~\ref{lem:strings} by the universal property of the sifted
completion. We check the defining relations on this basis.

Write \(C_0=\pi_0 C\) and \(E_0=\pi_0 E\) for animated
algebras \(C,E\). By the equivalence of small \'etale sites
with those of the truncations, the Nisnevich topology on the
affine basis is generated by the empty cover of the empty scheme
and the pairs
\[
 D(f)\longrightarrow\operatorname{Spec}C
       \longleftarrow\operatorname{Spec}E,\qquad
E/C\ \text{\'etale},\quad f\in C_0,\quad C_0/fC_0\xrightarrow{\sim} E_0/fE_0
\]
by \cite[Proposition~A.2(f)]{norms-motivic}. We show that every
such pair over \(A\) with its twist on \(\operatorname{Spec}C\)
is the pullback of one at a smooth base stage. Choose a polynomial
algebra \(P\) over \(\mathbb Z\) mapping to \(A\) surjectively on
\(\pi_0\), allowing arbitrarily many variables. By the lifting argument
of Lemma~\ref{lem:strings}, with trivial label, choose a smooth
finitely presented \(P\)-algebra \(C'\) with
\(C'\otimes_P A\simeq C\). The algebra \(C'\) is classical since
\(P\) is classical. Let \(H\) be its henselization along the kernel of
\(C'\to C_0\), with \(I=\ker(H\to C_0)\). Lift \(f\) to \(t\in H\)
and \(E_0\) to an \'etale \(H\)-algebra \(Q\) by
\cite[Tag 04D1]{stacks}. The pair \((H/tH,I(H/tH))\) is henselian.
Consequently the section over \(C_0/fC_0\) lifts to a section of
\(\operatorname{Spec}(Q/tQ)\to\operatorname{Spec}(H/tH)\).
Its image is open and closed by separatedness and \'etaleness.
The idempotent defining that image reduces to \(1\) modulo \(I\).
Choose \(g\in Q\) reducing to this idempotent modulo \(tQ\) and
to \(1\) modulo \(IQ\), which is possible since the prescriptions
agree modulo \(tQ+IQ\). Then \(Q[1/g]\) has fiber \(E_0\) over
\(C_0\) and fiber \(H/tH\) over \(H/tH\).

Since \(K_0(C)\simeq K_0(C_0)\), lift the twist up to a path by
lifting two finite projectives over \(C_0\) to \(H\) by
\cite[Lemma~2.5.1]{cobordism}. All the finite data, including
the inverse over the closed complement, descend to an affine
\'etale neighborhood of \(\operatorname{Spec}C_0\) in
\(\operatorname{Spec}C'\) with unchanged \(C_0\)-fiber. It also
has unchanged derived \(A\)-fiber, since an \'etale map over \(C\)
that is an equivalence on truncations is an equivalence.
For the same reason the lifted \'etale algebra recovers \(E\)
after derived base change. The entire diagram now descends to a
polynomial subalgebra of \(P\) on finitely many variables by
finite presentation. This lifts the pair and its entire
\v{C}ech nerve with pulled-back twists. The empty relation is
already defined over \(\mathbb Z\).

The universal property of localization proves the first affine
formula for \(\mathcal G\). Applying \eqref{eq:module-base-pushout}
with \(S_0=\operatorname{Spec}\mathbb Z\) gives the second for
\(\mathcal G(-,R)\). The indexing category is sifted, so tensoring
with \(\mathrm{CatSp}\) gives the two asserted formulas as in
Theorem~\ref{thm:continuity}.

It remains to identify these comparisons with the pointwise Kan
extension and to justify sheafification in the indicated targets.
At \(S\) the comma category for left Kan extension along
\(i^{\mathrm{op}}\) has objects \(y:S\to Y\) with \(Y\) smooth
and finitely presented over \(\mathbb Z\). A morphism from \(y\) to
\(y'\) is a map \(Y'\to Y\) carrying \(y'\) to \(y\). It has finite
coproducts given by products of targets over \(\mathbb Z\), with
initial object \(S\to\operatorname{Spec}\mathbb Z\). It is essentially small since the
finitely presented smooth schemes over the integers form an
essentially small category. Hence it is a small sifted index up
to equivalence, and the required colimits exist by
Lemma~\ref{lem:limits-target}.

When \(S=\operatorname{Spec}A\), the full subcategory with \(Y\)
affine is \(\mathcal I_{\mathbb Z}(A)\). For a given \(y\) the
category of arrows from \(y\) into that subcategory is the category
of elements of
\[
 (B\to A)\longmapsto
Y(B)\times_{Y(A)}\{y\}.
\]
Its groupoid completion is the fiber at \(y\) of
\[
 \operatorname*{colim}_{B\in\mathcal I_{\mathbb Z}(A)} Y(B)
              \longrightarrow Y(A)
\]
by universality of colimits of spaces. This map is an equivalence
by \cite[Proposition~A.0.4]{cobordism}. Thus the inclusion is final.
The preceding affine formulas show that the counit of left Kan
extension is an equivalence at every affine scheme.

Let \(j_{\mathrm{aff}}\) be the inclusion of the affine basis in
\(\mathrm{dSch}\). A Nisnevich sheaf \(H\) in any of the stated
targets is right Kan extended from its affine restriction. Indeed
the right Kan extension uses limits, and applying each representable
mapping-space functor reduces the assertion to the basis comparison
for sheaves of spaces. For either theory, precomposition with the
counit therefore induces an equivalence on mapping spaces into \(H\),
by the right Kan extension adjunction and the affine computation.
Since the target of the counit is a sheaf by
Theorem~\ref{thm:descent}, this is exactly the universal property of
Nisnevich sheafification.
\end{proof}

\clearpage
\part{Categorical motivic spectra and the six-functor formalism}
\section{Exceptional direct images and compatible localizations}\label{six:intro}

The problem is to combine the direct image for finite maps with
the smooth pushforward twisted by the negative cotangent bundle.
One must compare different factorizations and control these
comparisons under changes of base. For the second problem the
choice of fiber product matters. A finite algebra and a new base
enter the formula for pullback by their \emph{derived} tensor product.
This is precisely the fiber product in the category used here.

Write \(\mathrm{ft}\) for morphisms of finite type.
We retain the conventions of Section~\ref{sec:foundations}.
In particular \(\operatorname{Th}_S(\alpha)=\Pi_S(S,\alpha)\).
For a smooth map \(p:Y\to S\) and a finite map \(f:X\to S\), put
\begin{equation}\label{six:prescriptions}
 p_!A=p_\sharp(A\otimes\operatorname{Th}_Y(-[\Omega_p])),
 \qquad f_!A=f_*A .
\end{equation}
Here \(p_\sharp\dashv p^*\) and \(f^*\dashv f_*\dashv f^!\).
The right adjoint of \(p_!\) is
\(p^!B=p^*B\otimes\operatorname{Th}_Y([\Omega_p])\).
All these twists are central. On sheaves \(f_*\) is restriction to
base-changed tests. It preserves colimits since raw restriction
preserves sifted colimits and biproducts and preserves Nisnevich
equivalences, as proved in Section~\ref{six:foundations}. Both prescriptions compose
within their own classes and agree on finite \'etale maps.

\begin{definition}\label{six:compatible}
Suppose given a family of monoidal reflective localizations
\(L_S:\mathrm{PCatSH}(S)\to\mathcal D(S)\) of presentable
monoidal categories, one for each base \(S\). Denote the class
of arrows inverted by \(L_S\) by \(W_S\). The family is
\emph{compatible} if
\[
\begin{aligned}
 u^*(W_S)&\subseteq W_X &&\text{for every }u:X\to S,\\
 p_\sharp(W_Y)&\subseteq W_S &&\text{for smooth }p:Y\to S,\\
 f_*(W_X)&\subseteq W_S &&\text{for finite }f:X\to S.
\end{aligned}
\]
This is a property of the family of localizations.
All three functors in the conditions are formed in \(\mathrm{PCatSH}\).
\end{definition}

\begin{proposition}[Descent of the operations]\label{six:compatible-descent}
Compatibility is equivalent to the existence of an induced functor
\[
 \mathcal D:\mathrm{dSch}^{\mathrm{op}}\longrightarrow
   \operatorname{Alg}(\operatorname{Pr}^{\mathrm L})_{\mathrm{CatSp}/}
\]
making \(L\) natural, with smooth left adjoints and invertible
canonical comparisons
\[
 L_Xu^*\simeq u^*_{\mathcal D}L_S,\qquad
 L_Sp_\sharp\simeq p_{\sharp,\mathcal D}L_Y,\qquad
 L_Sf_*\simeq f_{*,\mathcal D}L_X .
\]
The induced operations and their coherences are determined up to
contractible choice.
\end{proposition}

\begin{proof}
For a functor \(F\) between two original fibers, the composite
\(L_{\mathrm{target}}F\) factors through \(L_{\mathrm{source}}\)
precisely when \(F\) preserves the indicated local equivalences.
When it exists, the factorization is unique up to contractible
choice. It preserves colimits if \(F\) does, by computing
colimits of local objects by reflection. Apply this first to
pullback. Precomposition with a localization is fully faithful
on functor categories, also in each of several variables.
The monoidal constraints, the structural functors from
\(\mathrm{CatSp}\) and all composition diagrams therefore descend.
This constructs \(\mathcal D\) and gives the first comparison.

Apply the same argument to both functors of the adjunctions
\(p_\sharp\dashv p^*\) and \(f^*\dashv f_*\). Their units and
counits descend as natural transformations between the corresponding
composites. Full faithfulness descends the triangle identities
and their compatibilities with composition. Thus the descended
functors are the indicated adjoints, and the last two comparisons
are induced by the mates
\[
 p_{\sharp,\mathcal D}L_Y\longrightarrow L_Sp_\sharp,\qquad
 L_Sf_*\longrightarrow f_{*,\mathcal D}L_X .
\]
In particular the finite direct image in the quotient
is right adjoint to the induced pullback. Conversely each displayed
equivalence implies the corresponding inclusion of local equivalences.
\end{proof}

We reserve \(D_!\) for a compatible localization that also satisfies
the two conditions below. Throughout, the comparisons in a compatible
localization are those induced by Proposition~\ref{six:compatible-descent}.

 For a finite \(f\) write
\[
 e_f:f_*\mathbf1_X\otimes\Pi_S(\mathbb A^1_S)
        \longrightarrow f_*\Pi_X(\mathbb A^1_X).
\]
We continue to use \eqref{six:prescriptions} in compatible localizations.

Let \(\pi_S:\mathbb A^1_S\to S\) be the projection and
\(z_S:S\to\mathbb A^1_S\) its zero section. Write
\(f_1:\mathbb A^1_X\to\mathbb A^1_S\) for the base change of \(f\).
We formulate two tests in any compatible quotient.
\begin{enumerate}
\item For each finite \(f:X\to S\) and each smooth affine test \(W\)
over \(\mathbb A^1_X\), require the exchange map
\begin{equation}\label{six:exchange}
 (\pi_S)_\sharp(f_1)_*\Pi_{\mathbb A^1_X}(W)
  \longrightarrow f_*(\pi_X)_\sharp\Pi_{\mathbb A^1_X}(W)
\end{equation}
to be invertible. Here one may take \(S\) affine. The map is adjoint
to applying \((f_1)_*\) to the smooth adjunction unit and using
\((f_1)_*\pi_X^*=\pi_S^*f_*\).
\item On each affine base require the canonical map of Section~\ref{six:squares}
\begin{equation}\label{six:zero}
  (\pi_S)_!(z_S)_*\mathbf1_S\longrightarrow\mathbf1_S
\end{equation}
to be invertible. Equivalently its source is
\((\pi_S)_\sharp (z_S)_*\mathbf1_S\otimes\operatorname{Th}_S(-1)\).
\end{enumerate}
Taking \(W=\mathbb A^1_X\) in \eqref{six:exchange} gives \(e_f\).
The test allows a smooth scheme \emph{over} the line with its given
map to the line. It need not be a product with the line.

\begin{definition}\label{six:system}
A system \(D_!\) is a compatible localization of
\(\mathrm{PCatSH}\) satisfying \eqref{six:exchange} and \eqref{six:zero}.
We write \(\mathrm{CatSH}\) for the least such localization,
constructed in Theorem~\ref{six:least}. Its fiber
\(\mathrm{CatSH}(S)\) is the category of \emph{categorical motivic
spectra} over \(S\). The order refers to inclusion of the classes
of inverted arrows. Thus \(\mathrm{CatSH}(S)\) has the largest
subcategory of local objects among these systems. We denote the
adjunction by
\[
 L_S^0:\mathrm{PCatSH}(S)\rightleftarrows\mathrm{CatSH}(S):i_S .
\]
\end{definition}
We use the same symbols for the images of the geometric generators
and twists in any such system.

\begin{theorem}\label{six:main}
In a compatible localization the two tests are equivalent to
invertibility of the canonical comparisons of
Section~\ref{six:squares} for all commutative squares with finite
horizontal and smooth vertical arrows.
In every resulting system \(D_!\) the prescriptions \eqref{six:prescriptions} determine an action
\[
 \operatorname{Corr}(\mathrm{dSch},\mathrm{all},\mathrm{ft})
       \longrightarrow\operatorname{Pr}^{\mathrm L},\qquad
 (X\xleftarrow{a}W\xrightarrow{b}Y)\longmapsto b_!a^* .
\]
In particular, for \(u:X\to S\) in \(\mathrm{ft}\) there are
adjunctions \(u^*\dashv u_*\) and \(u_!\dashv u^!\).
The first exists for every map in \(\mathrm{dSch}\).
For every derived Cartesian square
\begin{equation}\label{six:bcdiag}
\begin{array}{ccc}
 X'&\xrightarrow{\ v\ }&X\\
 {\scriptstyle u'}\downarrow&&\downarrow{\scriptstyle u}\\
 S'&\xrightarrow{\ g\ }&S
\end{array}
\end{equation}
with \(u\) in \(\mathrm{ft}\), and \(A\in D_!(X), B\in D_!(S)\),
there are coherent equivalences
\begin{align}
 g^*u_!&\simeq u'_!v^*,&
 u^!g_*&\simeq v_*u'^!, \label{six:bcform}\\
 u_!(A\otimes u^*B)&\simeq u_!A\otimes B,&
 u_!(u^*B\otimes A)&\simeq B\otimes u_!A. \label{six:pfform}
\end{align}
The tensor product has internal Homs in both orders. The system
has Nisnevich descent. For any presentation \(u=pi\) with \(i\)
finite and \(p\) smooth, \(u_!\simeq p_!i_*\) coherently.
The zero-section test need only be imposed over
\(\operatorname{Spec}\mathbb Z\).
\end{theorem}

The tensor product of categorical coefficients is the Gray product.
We retain its order. The correspondence action is equipped with
associative exterior products, and no symmetry of arbitrary
categorical coefficients is presumed. The theorem does not require
a closed--open localization sequence. Theorem~\ref{six:unitcriterion}
gives a separate necessary and sufficient condition for proper
agreement. Proposition~\ref{six:failure} shows why it is needed.

\section{The coefficient system and finite base change}\label{six:foundations}

\subsection{Operations on tests}
Recall the construction of Section~\ref{sec:variation}.
Base change of tests preserves the products, paths and covering
nerves. Additive left Kan extension therefore gives a coherent
functor
\[
 \mathrm{dSch}^{\mathrm{op}}\longrightarrow
 \operatorname{Alg}(\operatorname{Pr}^{\mathrm L})_{\mathrm{CatSp}/}.
\]
Its transition functors \(u^*\) are monoidal and their right adjoints
evaluate on base-changed tests. For a smooth \(p\), composition of
smooth tests gives \(p_\sharp\) by left Kan extension. Pullback is
also restriction along this composition, since the map from a
support to the smooth base is already specified on such a test.
This proves the adjunction and gives smooth base change and the
smooth projection formulas directly on generators. The cotangent
sequence gives composition for \(p_!\).

We give a useful check on Nisnevich equivalences. For a fixed
twisted test, restrict to the small Nisnevich site of its source,
pulling the twist back. Regard the values as commutative monoids
in spaces by additivity. This restriction preserves sifted colimits
and finite sums, and therefore colimits. After ordinary Nisnevich
sheafification it inverts the covering relations on labels. Indeed,
over a fixed support with a fixed framing the covering nerve is
the nerve of the space of lifts of its label. The support over
a henselian local input splits into finitely many henselian local
pieces on truncations. Thus this map of spaces of labels is
locally an effective epimorphism. The same argument works with
the empty support, giving the empty-cover relation. These
restrictions followed by sheafification consequently factor
through the localization with transfers. On local objects they
are jointly conservative, since evaluation at the final object
recovers the original value. In particular a raw equivalence
on affine inputs of integer twist suffices after localization.
Every twisted test is covered by these inputs, by local
trivialization of the class of a perfect complex.

For a finite \(f:X\to S\) write \(R_f\) for presheaf restriction,
\[
 (R_fF)(T,\alpha)=F(T_X,\alpha|_{T_X}),\qquad T_X=T\times_S X .
\]
It preserves colimits by additivity and pointwise sifted colimits.
It also preserves Nisnevich equivalences. In fact, in the nerve of
a covering of the label, fix a support and its framing. On a
henselian local test the truncations of \(T_X\) and then of the
support split into finitely many henselian local schemes. On each
piece the label lifts through the cover. The lift on the derived
scheme follows by \'etale invariance, and the section descends to
a neighborhood by finite presentation of the \'etale map. Thus
the label-lift map is locally an effective epimorphism and its
\v{C}ech nerve gives the required equivalence. This argument
checks covering nerves and needs no hypercompleteness. It applies
to tensor translates by taking products of labels. It follows that
\(R_f\) descends to \(f_*\) as a colimit-preserving right adjoint
to \(f^*\), with a further right adjoint. For finite \'etale maps
the natural identification \(f_\sharp\simeq f_*\) follows by
factoring the support through the specified \'etale label, with
unchanged cotangent class.

All assertions about adjunctions between colimit-preserving
functors extend to categorical coefficients by tensoring the
adjunctions themselves. In a compatible localization both sides
of \(p_\sharp\dashv p^*\) and \(f^*\dashv f_*\) descend, including
their units and counits. In particular the descended finite direct
image is the intrinsic right adjoint of pullback. An arbitrary
pullback in the quotient has its own right adjoint by presentability.
We never require reflection to commute with every ordinary right
adjoint.

\subsection{An affine calculation}

For an animated \(A\)-algebra \(C\) let \(\mathcal I_A(C)\) be
the \(\infty\)-category of smooth finitely presented \(A\)-algebras
\(R\) with an \(A\)-map to \(C\). All algebra maps here include
their homotopies. The category is sifted by finite coproducts.
For an additive presheaf \(F\) on twisted tests over
\(\operatorname{Spec}A\) put
\[
 \widehat F_n(C)=
 \operatorname*{colim}_{R\in\mathcal I_A(C)}F(\operatorname{Spec}R,n),
 \qquad n\in\mathbb Z .
\]
This is an auxiliary functor before sheafification.
We need the affine calculation of Section~\ref{sec:variation}
together with its compatibility with restriction along finite
maps. We spell out how the two uses of left Kan extension interact.

\begin{lemma}\label{six:affine}
For \(g:\operatorname{Spec}A'\to\operatorname{Spec}A\)
and \(C\) smooth over \(A'\), the raw pullback on the integer
test \((\operatorname{Spec}C,n)\) is \(\widehat F_n(C)\).
If \(A\to B\) is finite on \(\pi_0\) and \(H\) on animated
\(B\)-algebras is left Kan extended from smooth algebras, then
\[
 C\longmapsto H(B\otimes_A^{\mathrm L} C)
\]
is left Kan extended from smooth \(A\)-algebras.
\end{lemma}

\begin{proof}
For the first assertion take a representable with label
\((Y,\gamma)\). On arbitrary derived affine inputs consider
the space of finite quasi-smooth supports with
label in \(Y\) and a path
\([L]+\gamma|_Z\simeq n\). Without the path this is left Kan
extended from smooth algebras by Mathew's criterion
\cite[Proposition A.0.1]{cobordism}. We recall the checks.
Finite presentation of quasi-smooth supports and of the label
gives filtered continuity, with finiteness checked on truncations.
Closed gluing follows from \cite[Lemma 2.3.4 and Proposition
2.3.5]{cobordism}. The glued support is the pushout along the common
closed restriction, so the labels glue. For a henselian surjection
lift the affine quasi-smooth support and keep the finite summand
meeting the given fiber as in \cite[Lemma 2.5.2 and proof of
Lemma 2.5.3]{cobordism}. The induced pair on this support is henselian.
Smoothness gives the lifting of the label on components, as in
\cite[Proposition A.0.4]{cobordism}.

Universality of colimits of spaces reduces the path condition to
the fiber over a smooth representable mapping into the unframed
functor. This fixes a finite quasi-smooth algebra \(Q\) over a
smooth \(A\)-algebra \(R\) and two points of \(K(Q)\). On animated
\(R\)-algebras \(C\) take the paths between their images in
\(K(Q\otimes_R^{\mathrm L}C)\). To see that this path functor is
left Kan extended, use the simplicial resolution of \(C\) by
ind-smooth algebras \(C_\bullet\) with henselian surjections to
matching objects in the proof of \cite[Proposition A.0.1]{cobordism}.
Finite projective modules over \(Q\otimes_R^{\mathrm L}(-)\)
satisfy the same criterion by Milnor patching, henselian lifting
and finitarity. Indeed derived tensor preserves pullbacks along
surjections on \(\pi_0\), by exactness on underlying modules
and connectivity of the pullback. The pair stays henselian
by finiteness on \(\pi_0\). Group completion as in
\cite[Lemma A.0.5 and Example A.0.6]{cobordism} gives the assertion
for the \(K\)-theory space. Its values on the resolution thus
realize to the value on \(C\). Moreover the maps on \(K_0\)
to the augmentation are isomorphisms by
\cite[Lemma 2.5.1]{cobordism}. The endpoints therefore lie in
distinct components everywhere or in the same component everywhere.
In the latter case restrict to those connected components.
Realization commutes with the path pullback over connected spaces.
Indeed loops on connected pointed spaces commute with
geometric realization by the equivalence with group objects
in spaces. The same holds for paths between two sections,
by choosing a path in degree zero and using its degeneracies.
This proves descent along the resolution for the path functor.
Its smooth left Kan extension also has this descent and agrees
on the ind-smooth terms by finitarity. This proves the path
assertion. Composing smooth maps finishes the reduction over \(A\).

A label over \(A\) on a support over \(C\) is equivalently a label
in the base change of \(Y\) to \(A'\). This identifies the answer
with the raw pullback on representables. Both sides preserve
sifted colimits, and additive representables generate under such
colimits.

For the last assertion expand \(H\) as a colimit of smooth affine
representables. For each one apply the same criterion over \(A\).
Tensor with \(B\) preserves filtered colimits and the indicated
pullbacks by the underlying module argument. It preserves henselian
surjections by finiteness of \(\pi_0 B\) over \(\pi_0 A\).
The smooth representable preserves the pullbacks and gives the
lifting on components. The result follows by colimits.
\end{proof}

\begin{proposition}[Finite base change]\label{six:finitebc}
For any derived Cartesian square \eqref{six:bcdiag} with \(u\) finite,
the canonical map \(g^*u_*\to u'_*v^*\) is an equivalence in
\(\mathrm{PCatSH}\) and in every compatible localization.
\end{proposition}
\begin{proof}
Work on affines with \(A\to B\) finite on \(\pi_0\), \(A\to C\)
arbitrary, \(B'=B\otimes_A^{\mathrm L} C\). For a smooth \(C\)-algebra
\(R\), the comparison on a presheaf \(F\) over \(B\), evaluated
at integer twist \(n\), is
\[
 \widehat F_n(B\otimes_A^{\mathrm L}R)
     \longrightarrow
 \widehat F_n(B'\otimes_C^{\mathrm L}R).
\]
Indeed the left side follows from both parts of Lemma~\ref{six:affine}
applied to \(R_u F\), and the right side from its first part at
the smooth \(B'\)-algebra \(B'\otimes_C^{\mathrm L}R\).
The mate is the associativity identification, as is seen on the
graphs in the indexing colimit. This is where the derived fiber
product is essential. For example, the self-intersection of
\(0\) in the line over a field \(k\) uses
\(k\otimes_{k[t]}^{\mathrm L}k\), which has \(\pi_1=k\).

The check on affine inputs of integer twist suffices after
Nisnevich localization by the preceding restriction argument.
The preservation of Nisnevich equivalences by \(R_u\) and
\(R_{u'}\) allows the raw composites to compute the reflected ones. On arbitrary bases restrict
to affine opens mapping into affine opens of the target, using
smooth restriction for these open base changes. Extend the
geometric adjunctions with their mates to categorical coefficients.
Compatibility of reflection with finite direct image and pullback
then descends this very map to the quotient.
\end{proof}

\section{The comparison for a square}\label{six:squares}

Consider a commutative square
\begin{equation}\label{six:square}
\begin{array}{ccc}
 V&\xrightarrow{\ i\ }&Y\\
 {\scriptstyle q}\downarrow&&\downarrow{\scriptstyle p}\\
 X&\xrightarrow{\ f\ }&S
\end{array}
\qquad i,f\text{ finite},\qquad q,p\text{ smooth}.
\end{equation}
We construct, before any new localization,
\begin{equation}\label{six:chi}
 \chi:p_!i_*\longrightarrow f_*q_!.
\end{equation}
For a smooth twisted test \((T,\alpha)\) over \(Y\), let
\(T_V=T\times_Y V\) and \(T_X=T\times_S X\). The specified commutativity homotopy gives a map
\(h_T:T_V\to T_X\), which is finite. Indeed \(T_V\to T\) is finite
and \(T_X\to T\) is separated, so we can factor through the
closed graph and a finite projection. Both schemes are smooth
over \(X\). Consequently \(h_T\) is quasi-smooth and
\begin{equation}\label{six:class}
 [L_{h_T}]=[\Omega_q]-[\Omega_p]
\end{equation}
on \(T_V\), with the path given by transitivity. We suppress
pullbacks of classes. This formula uses cancellation of the two
copies of the cotangent bundle of \(T/Y\).

The mate \(i_*A\to p^!f_*q_!A\) at \((T,\alpha)\) is
\begin{equation}\label{six:mate}
\begin{aligned}
 A(T_V,\alpha)&\longrightarrow
 (q_!A)(T_V,\alpha-[\Omega_q])\\
 &\longrightarrow (q_!A)(T_X,\alpha-[\Omega_p]).
\end{aligned}
\end{equation}
The first map is the unit of \(q_!\dashv q^!\). The second
is the action of the correspondence with finite leg \(h_T\)
and identity label, framed by \eqref{six:class}. A change of test by
a span pulls the finite leg back to its support and then composes
finite legs. Derived base change and the transitivity path identify
the resulting spans in the two orders. Thus \eqref{six:mate} is natural
on the full category of tests.

For a Cartesian square, \(h_T\) is an isomorphism. In this case
\(\chi\) is the usual smooth and finite exchange with the cotangent
twist. The projection formula with an invertible factor holds
before localization by applying the projection map twice with
inverse factors. Hence invertibility of the twisted and untwisted
exchanges for all inputs is equivalent.

For \(q=\mathrm{id}_X\), with \(i:X\to Y\) and \(f=pi\) finite,
we obtain precisely
\begin{equation}\label{six:triangle}
 \epsilon_{p,i}:p_!i_*\longrightarrow (pi)_* .
\end{equation}
Its mate just transfers along \(T\times_Y X\to T\times_S X\)
with class \(-[\Omega_p]\). There is no requirement that \(i\)
be quasi-smooth. For \(p=\pi_S,\ i=z_S\) this gives \eqref{six:zero}.

\begin{lemma}[Pasting]\label{six:pasting}
The maps \eqref{six:chi} paste horizontally and vertically, with
coherent identifications for subdivisions of rectangular grids.
Identity squares give the unit identifications.
\end{lemma}
\begin{proof}
For horizontal composition, first take the mate for the right square.
Its finite transfer, evaluated on a direct image for the lower left
finite map, is the transfer obtained by base change along that map.
The other finite transfer is the one for the left square evaluated
on the test pulled back along the upper right finite map. In order
from the source of the transfer to its target, the two finite legs
are
\[
 T_A\longrightarrow T_B\times_E D\longrightarrow T_D
\]
for rows \(A\to B\to C\) and \(D\to E\to F\) and a test \(T/C\).
Here \(T_B=T\times_C B\), \(T_D=T\times_F D\), and
\(T_A=T\times_C A\). Their composite is the outer finite leg.
The intermediate fiber products are derived over the prescribed
bases, with the paths supplied by the given diagram. The intermediate cotangent terms
cancel by transitivity.

For vertical composition, move the second smooth unit past the
first transfer by naturality on the corresponding twisted span.
The two smooth units then form the unit for the composite and the
finite legs form the outer transfer. The successive twists add
by the two smooth cotangent sequences. With rows
\(A\to B,D\to E,G\to H\), the successive tests over \(G\)
are \(T\times_B A,\ T\times_E D,\ T\times_H G\).

For higher coherence use all subrectangles of the grid. For each
chain of cuts keep the successive tests just described, the maps
between them and the filtration of their relative cotangent complexes.
Forgetting a cut composes adjacent finite legs or adjacent units
and takes the corresponding subfiltration. The products are limits
of the same diagrams and all identifications are the canonical ones
preserving projections. The paths in \(K\)-theory for the sums of
the graded pieces are those of the filtered objects, compatibly
with refinement by additivity. Naturality of the units on these
diagrams gives the interchange between cuts in the two directions.
This constructs the pasting homotopies on every flag of subdivisions,
including repetitions. Taking mates transports the same diagrams to
\eqref{six:chi}.
\end{proof}

\section{From the affine line to Cartesian squares}

All the arguments below can be performed on geometric generators
and then tensored with categorical coefficients. Every operation
appearing in \eqref{six:chi} is colimit-preserving. An integer twist
passes through a finite direct image by invertibility, and through
a smooth pushforward by the smooth projection formula. These
identifications respect \eqref{six:mate}. Variable twists become integer
twists on an open cover. Thus \eqref{six:exchange} on the stated
generators implies exchange on arbitrary objects over \(\mathbb A^1_X\).

We use open descent repeatedly. On a base \(B\) one has the resolution
of any object by the maps \(j_\sharp j^*A\to A\) for a covering
diagram of opens. It follows by tensoring the covering resolution
of the unit with \(A\). All the resolutions and the conservativity
of covering restrictions persist under a compatible localization.
Smooth restriction on the output of a finite direct image commutes
with it by evaluation on the identical base-changed test. This
statement uses smooth base change only.

\begin{lemma}\label{six:etale}
If \eqref{six:square} is Cartesian and \(p\) is \'etale, \(\chi\)
is already invertible in the Nisnevich theory.
\end{lemma}
\begin{proof}
First take a quasi-compact open immersion \(j:Y\to S\) for \(p\).
Write \(j':V\to X\) for its base change. The comparison is the
open counit on \(f_*j'_\sharp A\), since restriction to \(Y\)
gives \(i_*A\). For \(A\) a twisted representable, a section of
the raw target on \(T/S\) is given by a support \(Z\) finite over
\(T_X\) on truncations, labelled in the given smooth test over
\(V\). Its image \(C\) in \(T\) is closed by finiteness and is
contained in \(T_Y\). Over \(T_Y\) use the inverse of the restricted
counit. On quasi-compact opens in \(T\setminus C\) use zero.
On overlaps these prescriptions agree by the empty support. These
opens together with \(T_Y\) cover \(T\), even if the whole complement
of \(C\) is not quasi-compact.

This defines a map from the raw target to the sheafified source.
For a change of test \(T'\leftarrow L\to T\), the new closed image
is the image of the inverse image of \(C\) in \(L\) under the
finite leg. Thus restriction off the new image sees only the
zero prescription. On the open over \(Y\) the identification is
the restricted counit. The data agree on strings by composition
of supports, and hence give a natural inverse after sheafification.
Its composite on the source can also be checked after \(j^*\)
by full faithfulness of \(j_\sharp\). Now use colimits.

For a chart standard \'etale on truncations write \(p=bj\),
where \(j:Y\to Z\) is open and \(b:Z\to S\) is finite. To
obtain this presentation, lift the coefficients of the monic
polynomial in a standard presentation on truncations to the
animated base ring. Its derived zero locus is finite free by
monicity. On the indicated open its derivative is invertible,
so the result is \'etale. The equivalence of \'etale sites under
truncation identifies this open with the required scheme. There is a natural equivalence
\begin{equation}\label{six:standard}
 p_\sharp\simeq b_*j_\sharp .
\end{equation}
Indeed a support over \(T_Z\) labelled in a smooth \(Y\)-test
factors through \(T_Y\). Over this open the cotangent complex of
the support over \(T_Z\) equals that over \(T\) since \(T_Y/T\)
is \'etale. Conversely a support finite over \(T\) with the given
label is finite over \(T_Z\) by the closed graph argument. These
operations on twisted representables are mutually inverse and
respect composition of spans. Extend by colimits.

Use \eqref{six:standard} also after base change to \(X\). If
\(f_Z:Z_X\to Z\) is the base change of \(f\), the comparison
becomes \(b_*\) applied to open exchange for \(j,f_Z\), followed
by composition of finite direct images. To check the map, on a
generator both adjoints send a labelled support to the same support
with its prescribed factorization through \(T_Y\). This is the
smooth unit in \eqref{six:mate}. No assertion of arbitrary base change
for \(b_*\) is involved.

On truncations an \'etale morphism is locally standard \'etale
on the source over an affine target \cite[Tag 02GT]{stacks}. Resolve the input on \(V\)
by the preimages of such opens of \(Y\), using affine refinements
on intersections. Open exchange moves the extension by zero through
\(i_*\). By vertical pasting the assertion on each term is the
one for the chart. One can first work on affine opens of \(S\)
by smooth restriction. This proves the lemma.
\end{proof}

\begin{proposition}\label{six:cart}
Inverting \eqref{six:exchange} gives all Cartesian comparisons
\eqref{six:chi}. It also implies the finite projection formula.
\end{proposition}
\begin{proof}
Vertical pasting gives exchange for projections of affine spaces
by induction on dimension. A smooth morphism is locally a composite
of an \'etale map and such a projection. Indeed choose coordinates
on the truncation \cite[Tag 054L]{stacks} and lift the coordinate
functions on affine charts. The resulting map is \'etale by the
smooth cotangent criterion.
Apply Lemma~\ref{six:etale} and the same open resolution.
For the projection formula take \(A\) over \(X\) and the generator
\(\Pi_S(Y)\) for \(p:Y\to S\) smooth. In the Cartesian square
\eqref{six:square} we obtain
\[
\begin{aligned}
 f_* A\otimes\Pi_S(Y)
 &\simeq p_\sharp p^* f_* A
 \simeq p_\sharp i_*q^* A\\
 &\xrightarrow{\ \sim\ } f_*q_\sharp q^* A
 \simeq f_*(A\otimes f^*\Pi_S(Y)).
\end{aligned}
\]
Taking mates gives precisely the canonical projection map.
Pass to twists and colimits as above. On categorical coefficients
this calculation keeps their given order, using exterior products
and linearity of the geometric operations. The proof with the
parameter on the left works in the same manner.
\end{proof}

For instance take \(W=\mathbb G_{m,X}\) with its open map to the
line. By open exchange, \eqref{six:exchange} at this input is exactly
the projection comparison with \(\mathbb G_m\) on the unit. This
illustrates how coefficients varying on the line enter the result.

\section{From zero to an arbitrary finite triangle}

Write \(\tau_{p,s}:p_!s_*\to\mathrm{id}\) for \eqref{six:triangle}
when \(s\) is a finite section of \(p\). Work in a compatible
localization satisfying the two tests.

\begin{lemma}\label{six:cancel}
For every finite section of a smooth morphism, \(\tau_{p,s}\)
is an equivalence.
\end{lemma}
\begin{proof}
First take \(p=\pi_S,\ s=z_S\). Proposition~\ref{six:cart} and the
smooth projection formula identify
\[
 p_!s_* A\simeq p_!(s_*\mathbf1_S\otimes p^*A)
       \simeq (p_!s_*\mathbf1_S)\otimes A.
\]
Under this identification the map is \(\tau_{p,s}(\mathbf1_S)
\otimes\mathrm{id}_A\). To check it, use the projection maps in
the direction from the external tensor product before localization.
On a generator their composite with \eqref{six:mate} just keeps the
external label when composing the finite leg with the graph
of the section. Cutting the graph first gives the same labelled
span and the same transitivity path. This proves the identity on
generators and hence by colimits. Thus \eqref{six:zero} suffices.
The zero section of affine \(n\)-space is a composite of \(n\)
successive zero sections of lines. For the last coordinate
horizontal pasting gives the line cancellation applied to the
finite direct image along the preceding zeros. Vertical pasting
and induction give the assertion.

For a general section, work on affine opens of the base and then
shrink the smooth ambient scheme around its image. Such a shrinking
does not affect the comparison, by open exchange for the finite
section and vertical pasting. After further restriction on the
base, take \'etale coordinates \(t:Y\to\mathbb A^n_S\) near the
section. Subtract their values on the section, keeping the induced
homotopy with zero. Its image is now
open and closed in the zero fiber, since the map of that fiber
to the base is \'etale and the section is finite. Remove the other
part of this fiber and choose quasi-compact neighborhoods of
the section inside the resulting open. We may thereby arrange
that the square
\[
\begin{array}{ccc}
 S&\xrightarrow{\ s\ }&Y\\
 \Vert&&\downarrow{\scriptstyle t}\\
 S&\xrightarrow{\ 0\ }&\mathbb A^n_S
\end{array}
\]
is Cartesian. By pasting, the comparison is \'etale exchange
followed by the cancellation for affine \(n\)-space.
\end{proof}

\begin{proposition}\label{six:all}
All maps \eqref{six:triangle} and all comparisons \eqref{six:chi}
are invertible.
\end{proposition}
\begin{proof}
Suppose \(i:X\to Y\) and \(f=pi:X\to S\) are finite. Put
\(P=X\times_S Y\), let \(a:P\to X,\ b:P\to Y\) be the
projections, and write \(s=(\mathrm{id}_X,i):X\to P\).
This section of \(a\) is finite by the graph argument on truncations over \(Y\)
since \(i\) is finite and \(b\) separated. Horizontal pasting gives
\begin{equation}\label{six:graph}
 p_!i_*\simeq p_! b_*s_*
 \longrightarrow f_*a_!s_*
 \longrightarrow f_* .
\end{equation}
The two arrows are Cartesian exchange and \(f_*\tau_{a,s}\).
This proves the triangular assertion, even for nonseparated \(p\).

Factor \eqref{six:square} horizontally through \(Y_X=Y\times_S X\).
The right square is Cartesian. The other comparison has the form
\[
 b_!h_*\longrightarrow a_!,
 \qquad h:V\to W\text{ finite},\quad
 a:V\to X,\ b:W\to X\text{ smooth},\quad bh=a .
\]
It suffices to work on affines. Indeed first restrict on the bottom
right of \eqref{six:square}, then cover the top right by affines and
resolve the input by the preimages of these opens under the top
finite arrow. Open exchange and pasting identify the comparisons
on the terms with the restricted squares. Both left vertices of
each resulting square are affine by finiteness.

In the affine case the graph \(d=(\mathrm{id},h):V\to V\times_X W\)
is closed. Denote the projections by \(l,r\). The equalities
\(ld=\mathrm{id}\), \(rd=h\), \(al=br\) give a commutative triangle
of comparisons
\[
\begin{array}{ccc}
 (al)_!d_* &\xrightarrow{\ b_!\epsilon_{r,d}\ }& b_!h_*\\
 &\searrow{\scriptstyle a_!\epsilon_{l,d}}&\downarrow\\
 && a_! .
\end{array}
\]
Indeed the two routes are vertical pastings for the same outer
square. The horizontal and diagonal maps are invertible by
\eqref{six:graph}. This proves the assertion.
\end{proof}

Conversely the two tests are instances of \eqref{six:chi}, cancelling
the invertible line twist for \eqref{six:exchange}. This proves the
equivalence of conditions in Theorem~\ref{six:main}. By Proposition~\ref{six:finitebc}
and smooth base change the source of \eqref{six:zero} pulls back
from the integers. The map itself does as well, since the
framed finite leg in \eqref{six:mate} pulls back with its cotangent
path. This proves the assertion about the single universal
zero section.

\section{Construction of the least localization}\label{six:localization}
The construction of the correspondence action works in any \(D_!\).
For example, a transformation between composites of the
descending functors on \(\mathrm{PCatSH}\) descends by the fully
faithful restriction on functor categories along a localization.
The same applies to homotopies and coherent diagrams. The images
of the original generators generate by colimits. They need not
remain compact. A compatible localization need not be obtained by
localizing the geometric factor alone.

\begin{theorem}[The least compatible localization]\label{six:least}
There is a compatible localization \(L_S^0:\mathrm{PCatSH}(S)\to
\mathrm{CatSH}(S)\) satisfying the two tests through which every \(D_!\)
factors by an essentially unique compatible localization.
It is obtained by extending coefficients from a localization of
\(\mathcal G(S)\).
\end{theorem}
\begin{proof}
Fix a universe
for schemes. Take presheaf values and colimits in a larger universe
in which the bases and their finite diagrams form a small family.
The presentation below is set-sized with this convention. In the geometric Nisnevich category start with the
two maps \eqref{six:exchange} and \eqref{six:zero} at the indicated bases,
with the categorical unit omitted. Apply all finite strings of
\begin{enumerate}
\item tensoring with a twisted representable,
\item pullback along a morphism of bases,
\item \(p_\sharp\) for a smooth morphism,
\item \(f_*\) for a finite morphism.
\end{enumerate}
Include the empty string. At each output base take the strongly
saturated class generated by these arrows. Use the resulting
geometric localization with \(\mathrm{CatSp}\) coefficients.
Equivalently take tensor translates on both sides in the categorical
theory, using a small family of colimit generators for the coefficients.
The maps \(e_f\) are already included by the unit case of
\eqref{six:exchange} and open descent.

Every operation listed preserves colimits. Applying a further
operation sends generating arrows to generating arrows, and
therefore preserves the respective classes. This includes tensors
by arbitrary objects, by generation. The adjunctions for smooth
and finite maps descend with their units and counits since both
functors in each adjunction descend. More explicitly, preservation
of local equivalences by pullback implies that its right adjoint
preserves local objects. Preservation of local equivalences by
\(f_*\) means that applying it to a localization unit yields a
local equivalence. Together these give the canonical comparison
\(L_S f_*\simeq f_*^{\mathrm{loc}}L_X\) for the reflection \(L\).
In particular the images of the maps under discussion are their
intrinsic comparisons in the quotient. The diagrams of Sections~\ref{six:foundations} and~\ref{six:squares}
descend by precomposition with the essentially surjective
localizations, using the fully faithful restriction on functors
out of a localization.

Any compatible system inverting the two tests inverts each of
the displayed strings by induction and thus factors uniquely up
to contractible choice through this one.
\end{proof}
In particular the right adjoint inclusion of any such system
takes values in \(\mathrm{CatSH}\). We will use the explicit presentation
by translated tests to recognize local objects.

\section{Coherent composition}

We give the construction explicitly. The point of using a diagram
for a whole chain is to obtain the higher associativities at the
same time as the binary composition maps.

\subsection{Simultaneous affine presentations}

Fix a chain of maps in the class \(\mathrm{ft}\) between derived affines
\[
 X_0\longrightarrow X_1\longrightarrow\cdots\longrightarrow X_n .
\]
The individual schemes need not be of finite type over the integers.
Write \(\mathrm{dAff}_{\mathrm{ft}}\) for derived affines with arrows
in \(\mathrm{ft}\). Let \(I_n\) be the poset of pairs \(0\leq i\leq j\leq n\)
ordered componentwise. Consider the \(\infty\)-category of coherent
diagrams of derived affines on \(I_n\), with values \(P_{ij}\), \(0\leq i\leq j\leq n\), with
\begin{itemize}
\item \(P_{ii}=X_i\), with the given chain induced on the diagonal,
\item \(P_{ij}\to P_{i,j+1}\) finite and \(P_{ij}\to P_{i+1,j}\) smooth
whenever defined.
\end{itemize}
Use entrywise smooth transformations and take the homotopy
fiber over the displayed chain of the restriction to the diagonal.
Thus an identification with that chain is part of the data. In degree two such a diagram has the form
\[
\begin{array}{ccccc}
 X_0&\longrightarrow&P_{01}&\longrightarrow&P_{02}\\
 &&\downarrow&&\downarrow\\
 &&X_1&\longrightarrow&P_{12}\\
 &&&&\downarrow\\
 &&&&X_2 .
\end{array}
\]

\begin{lemma}\label{six:contract}
The classifying space of this \(\infty\)-category is contractible.
\end{lemma}
\begin{proof}
Choose \(X_i\hookrightarrow\mathbb A^{d_i}_{X_{i+1}}\)
by lifting a finite list of generators on \(\pi_0\). These
maps are closed immersions on truncations, which suffices. Put
\(P_{ij}=\mathbb A^{d_i}_{P_{i+1,j}}\) for \(j>i\), starting at
the bottom. The first finite arrow in each row is the chosen
immersion and later ones are its analogues obtained by base
change from the next row. Products and the chosen maps into
affine spaces give the diagram \(P^0\). Its diagonal is identified
with the specified chain using the Segal equivalence for composable
arrows. No choice of discrete representatives for the mapping spaces
is made.
For an arbitrary diagram \(P\), form
\[
 R(P)_{ij}=P_{ij}\times_{X_j}P^0_{ij}.
\]
Vertical arrows and the two projections are smooth. The horizontal
arrow factors through the change of product base from \(X_j\) to
\(X_{j+1}\) followed by the product of two finite maps. On truncations the first
step is a closed immersion since \(X_j\to X_{j+1}\) is separated.
Thus \(R\) is an endofunctor with natural transformations to the
identity and to the constant diagram \(P^0\). This contracts the
nerve. No equalizer of parallel refinements is needed.
\end{proof}

\subsection{The maps on a diagram}

Write \(a_{ij}:X_i\to P_{ij}\) and \(b_{ij}:P_{ij}\to X_j\)
for the row and column composites. Assign to the interval \([i,j]\)
the functor
\[
 F_{ij}=(b_{ij})_!(a_{ij})_* .
\]
For \(i<j<k\), the rectangle with upper row \(P_{ij}\to P_{ik}\)
and lower row \(X_j\to P_{jk}\) gives
\begin{equation}\label{six:interval}
 F_{ik}\longrightarrow F_{jk}F_{ij}.
\end{equation}
Indeed use \(\chi\) on that rectangle, precompose with
\((a_{ij})_*\) and postcompose with \((b_{jk})_!\).
Proposition~\ref{six:all} makes this an equivalence. A refinement
\(h:P'\to P\) induces \(F'_{ij}\to F_{ij}\) by applying
\((b_{ij})_!\) to \(\epsilon_{h_{ij},a'_{ij}}\).
These maps too are equivalences.

We detail the coherence argument. For each interval use the poset
of its subdivisions ordered by adding breakpoints. A subdivision
receives the composite of the functors of its consecutive blocks.
Inserting a breakpoint uses \eqref{six:interval}. For a flag of
subdivisions use the rectangles between the corresponding paths
in the triangular diagram. Cutting two neighboring blocks in either
order amounts to the two pastings of their common region.
Lemma~\ref{six:pasting} gives a diagram on the full nerve of the
subdivision poset. It restricts on subdivisions containing a
fixed vertex to the composite of the two diagrams on the shorter
intervals. These are precisely the diagrams specifying the
homotopy coherent simplex, whose mapping posets from \(i\) to
\(j\) are subsets of \([i,j]\) containing its endpoints.
All transition maps now belong to the spaces of equivalences
between functors.

For a refinement, compare the paths for a single breakpoint.
The upper horizontal arrows are \(X_i\to P'_{ij}\to P'_{ik}\).
One can first descend along the refinement and then use the
rectangle, or first use the primed rectangle and then descend
on the two pieces. Both are pastings for the same outer square
because the two vertical composites \(P'_{ik}\to P_{jk}\) agree.
In the second pasting the additional square on the \(X_j\)-edge
has identity left side. Its comparison is exactly the refinement
map for \(F_{jk}\). Lemma~\ref{six:pasting} applies to every flag of
refinements and subdivisions. This gives the same coherent simplex
in families over the nerve of the presentation category.

More formally, let \(\mathcal G_n\) have these triangular
diagrams with varying diagonal and smooth entrywise transformations
that are equivalences on the diagonal. The diagonal lands in the
space \(\operatorname{Fun}([n],\mathrm{dAff}_{\mathrm{ft}})^\simeq\).
Transport along an equivalence of chains changes the diagonal
identification and gives an equivalence of the corresponding
fibers. The classifying space of \(\mathcal G_n\) is the homotopy
sum of the classifying spaces of these fibers over the space of
chains. Indeed groupoid completion of a family over a space is its
space-indexed colimit. Thus by Lemma~\ref{six:contract} projection
is a degreewise equivalence onto the Rezk nerve. This step retains
the higher homotopies of maps of derived schemes.

Restriction along order-preserving maps gives the simplicial
structure, with identity arrows at repeated indices. The coherent
subdivision diagrams give a map from this simplicial space to
the Rezk nerve of \(\operatorname{Pr}^{\mathrm L}\). On equivalences
of diagrams the construction uses transport of tests and their
cotangent paths. All mates and all identifications in the
pasting argument are natural on these spaces of diagrams. It follows that we obtain an
\(\infty\)-functor on affines. For finite chains choose
\(P_{ij}=X_j\), and for smooth chains \(P_{ij}=X_i\).
These choices recover the two original composition laws. On the
overlap the comparison is the usual finite \'etale identification,
as is seen by the prescribed label in \eqref{six:mate}.

Every affine square \eqref{six:square} occurs as the middle rectangle
of a degree-two diagram for \(V\to X\to S\) with
\(P_{01}=V,\ P_{02}=Y,\ P_{12}=S\). For the other path
\(V\to Y\to S\) use \(P_{01}=P_{02}=P_{12}=Y\).
They share the long edge. Thus the induced comparison is the
specified \(\chi\), with the direction in \eqref{six:chi}.

\subsection{Passage to schemes}

Take right adjoints to the affine construction. This gives a
contravariant functor \(u\mapsto u^!\) with \(j^!=j^*\) for
open immersions of affines. The localized categories have Zariski
descent under these restrictions. Indeed the smooth adjunction,
its smooth base change and projection formula descend. The
covering resolution of the unit then gives descent, with inverse
on a cover obtained by realizing the smooth extensions by zero
of the compatible data on the covering nerve.

For a finite type \(u:X\to Y\) and \(A\in D_!(Y)\), use on an
affine open \(U\subset X\) mapping into an affine open \(V\subset Y\)
the object
\[
 (u|_{U\to V})^!(A|_V).
\]
These pairs form an open basis. For a refinement the two
restrictions agree by affine functoriality and the open formula.
Any two choices on an overlap admit local simultaneous refinements.
Descent gives \(u^!A\). For a chain of maps take affine opens at
each vertex mapping into the next. Such charts cover the first
vertex, also after any restriction, by choosing the neighborhoods
from the last vertex backwards. On these charts use the affine
composition diagrams. Their compatibility with refinements gives
all the composition coherences by descent. Equivalently, for every
face one uses the restricted list of opens and passes to the common
basis of refinements. The functor \(u^!\) is accessible and preserves
limits, since its components on a small basis do, and descent
expresses it by a small limit of these functors. Thus it has a
left adjoint \(u_!\).

For smooth \(u\) this gives the stated formula since the cotangent
bundle restricts to that of the chart. For finite \(u\) the
preimage of an affine target open is already affine. The right
adjoint of finite direct image restricts to that chart by taking
right adjoints of open exchange. Further source restrictions are
handled by the affine composition law. This proves agreement
with the original \(u_*\). The same open resolutions as in
Proposition~\ref{six:all} identify the global square comparisons
with the given ones.

This descent argument works in the Nisnevich topology for
the coefficient categories and ordinary restriction. For a
cover with nerve \(p_n\), the augmentation
\(\left|(p_n)_\sharp p_n^* B\right|\to B\) is invertible by
the smooth projection formula and the covering relation for
the unit. For compatible data \(B_n\) use
\(\left|(p_n)_\sharp B_n\right|\). Pullback to any term of
the nerve gives back the prescribed datum by smooth base change
and the same covering relation.

\section{Base change and the projection formulas}\label{six:base}

We extend Proposition~\ref{six:finitebc} to arbitrary \(u\) in
\(\mathrm{ft}\). The issue is the compatibility of the finite
and smooth exchange isomorphisms with the comparison used to
construct composition.

\begin{lemma}\label{six:cubical}
The transformations \eqref{six:chi} commute with pullback of the
whole square \eqref{six:square} along any \(S'\to S\), using
finite base change and smooth base change on the four sides.
They also commute with tensoring on either side by the pullback
of a parameter from \(S\), using the projection comparisons.
These compatibilities respect pasting.
\end{lemma}
\begin{proof}
For base change write \(y:Y'\to Y,\ x:X'\to X,\ v:V'\to V\).
Use smooth base change and take the mate for \(p'_!\). Both
routes now start at \(y^*i_*A\). Take the mate for \(y^*\)
as well. On a twisted \(Y\)-test \(T\), the first step in the
resulting map from \(i_*A\) to the restriction from \(Y'\)
uses the unit mapping sections on \(T_V\) to sections over
\(T_V\times_V V'\). This is the definition of the finite
base change mate. The smooth unit for \(q\) goes over to the
unit for \(q'\) by smooth base change. What remains is to compare
the two transfers in \eqref{six:mate}. For \(T'=T\times_Y Y'\),
\[
 T'_{V'}\simeq T_V\times_X X',\qquad
 T'_{X'}\simeq T_X\times_X X'.
\]
The new finite leg is the base change of the old one over \(X\),
with precisely the pulled-back transitivity path. The equality
is naturality of the pullback unit on this framed span.
This calculation is made in \(\mathrm{PCatSH}\) and then reflected.

For the projection maps take an external twisted test from \(S\).
In \eqref{six:mate} the extra label is pulled back along both legs
of the graph transfer. They give the same label by commutativity
over \(S\), with the same twist. This proves compatibility with
the canonical projection comparisons, first by the Day adjunction
and then by colimits. Categorical coefficients are kept in their
given order. For several parameters the argument retains the
ordered list of labels. For a flag of base changes the successive
restrictions of \(h_T\) are the same iterated fiber product. The
construction on subrectangles in Lemma~\ref{six:pasting} therefore
provides the compatibilities on all flags simultaneously.
\end{proof}

\begin{proposition}\label{six:generalbc}
The equivalences \eqref{six:bcform} and \eqref{six:pfform} hold
compatibly with composition and with one another.
\end{proposition}
\begin{proof}
For a presentation \(u=pi\), pull it back to \(u'=p'i'\).
Define the first map in \eqref{six:bcform} by
\[
 g^*p_!i_*\simeq p'_!g_P^*i_*
              \simeq p'_!i'_*v^* ,
\]
where \(g_P\) changes the ambient scheme. Smooth base change
includes the equality of smooth cotangent classes. Similarly
the projection maps are the composites for the two factors,
which are invertible by Proposition~\ref{six:cart} and the smooth
projection formula. A smooth refinement of the ambient changes
the comparison by \eqref{six:triangle}. Hence Lemma~\ref{six:cubical}
makes these constructions natural on the presentation diagrams.

Here is the simultaneous version for affines. Take a rectangle
of chains in \(\mathrm{ft}\), with vertical base changes toward
row zero and all squares Cartesian. Choose a triangular diagram
on row zero. Its value in position \(ij\) over row \(r\) is
\[
       P^r_{ij}=P^0_{ij}\times_{X_j^0} X_j^r .
\]
The Cartesian conditions on the given rectangle make both the
horizontal and the vertical edges of the triangular diagram
Cartesian under row change. This also holds for the refinement
arrows. The space of decorations after groupoid completion is
contractible over a fixed rectangle by Lemma~\ref{six:contract}.
Deleting row zero uses its pulled-back diagram on the new first
row. Lemma~\ref{six:cubical} gives compatible maps for all the
subintervals, their subdivisions, the refinement arrows, and
deletions and repetitions of rows. Thus the affine comparison
is coherent under horizontal and vertical pasting. For the
projection formulas, the same diagrams can be taken in functors
with left and right actions of \(D_!(X_j)\) on interval \(ij\),
where source actions are through pullback. Lemma~\ref{six:cubical}
is precisely the compatibility needed for the transitions.

We explain the globalization to avoid any assumption that a given
scheme embeds globally into a smooth scheme. Resolve the input
on \(X\) by \(j_\sharp j^*A\) for affine opens \(j:U\to X\)
landing in affine opens \(W\subset S\). By functoriality,
\(u_!j_\sharp=(uj)_!\). The map \(uj\) admits a presentation
\(U\to\mathbb A^d_W\to S\), with ambient separated and smooth
over \(S\). Its comparison after any base change is the displayed
composite, whether or not the new source is affine.

For precision, if \(U'\subset U\) is a refinement with a second
such ambient \(P'\), replace \(P'\) by \(P'\times_S P\), where
\(P\) is the ambient of \(U\). The map of \(U'\) into this
product is finite since it is finite to \(P'\) and \(P/S\) is
separated. Projection to \(P'\) compares the two presentations
of \(U'\), and projection to \(P\) gives a square of the form
\eqref{six:square} whose left side is the open \(U'\to U\).
Lemma~\ref{six:cubical} now identifies the transition maps in the
open resolutions. For a flag of opens take the product of the
ambients of all larger opens at each stage, including its own.
Forgetting factors gives the same comparison along every subflag
by pasting. The same product with a fixed choice contracts the
space of choices, as in Lemma~\ref{six:contract}. These diagrams
pull back to the corresponding diagrams of opens over \(S'\).
The resulting maps realize to the desired equivalence since
both sides commute with colimits and open extension commutes
with pullback.

For a chain the same verification may be made on affine charts
at each vertex mapping into the next. On a smaller chain of
charts the transition uses open extension at its vertices.
The above refinement construction, or the simultaneous product
of the two triangular diagrams over the larger chart at each
column, gives the same transitions. In the latter description a
smaller diagonal vertex maps by an open immersion to the larger
one. The horizontal maps remain finite by the graph argument,
and vertical maps to the larger diagram are smooth by the open
condition and the smoothness of all column maps. Equivalently
these compatibilities can be checked after restricting on the
output and resolving on the input as just done, since a finite
chain admits common successive chart refinements. Descent then
gives the pasting identities on arbitrary schemes. The second
equivalence of \eqref{six:bcform} follows by taking right adjoints
of the first.
\end{proof}

\begin{remark}
For \eqref{six:bcdiag}, one does not in general obtain
\(g^*u_*\simeq u'_*v^*\) by taking right adjoints.
For the ordinary direct image this formula holds when \(u\)
is finite and also when \(g\) is smooth. In the latter case
take right adjoints of smooth base change for \(g_\sharp\)
along \(u\).
\end{remark}

\section{The six operations and correspondences}\label{six:six}

\subsection{Adjunctions and internal Homs}
For every \(S\) the monoidal category \(D_!(S)\) is presentable
and its tensor product preserves colimits separately. Write
\([A,B]_{\mathrm r}\) for the value at \(B\) of the right adjoint
to \(-\otimes A\), and \([A,B]_{\mathrm l}\) for the analogous
object for \(A\otimes-\). These exist by the adjoint functor
theorem. Together with
\[
 u^*\dashv u_*,\qquad u_!\dashv u^!
\]
they give the six operations, with the second pair defined for
\(u\) in \(\mathrm{ft}\). On any presentation \(u=pi\) as above,
\[
 u_!A\simeq p_\sharp(i_*A\otimes\operatorname{Th}(-[\Omega_p])),
 \qquad
 u^!B\simeq i^!(p^*B\otimes\operatorname{Th}([\Omega_p])) .
\]
In particular for an \'etale map \(p\) one has \(p^!=p^*\).
For a finite \'etale map the three pushforwards agree.

For \(A\) over \(X\) and \(B,C\) over \(S\), we obtain
\begin{align*}
 u_*[u^*B,A]_{\mathrm r}&\simeq[B,u_*A]_{\mathrm r},\\
 u_*[A,u^!B]_{\mathrm r}&\simeq[u_!A,B]_{\mathrm r},\\
 u^![B,C]_{\mathrm r}&\simeq[u^*B,u^!C]_{\mathrm r}.
\end{align*}
The first formula uses only monoidality and adjunction, so applies
to all maps. For the second, mapping from \(E\) into the left
side gives maps \(u_!(u^*E\otimes A)\to B\). Use
\eqref{six:pfform} to identify these with maps \(E\otimes u_!A\to B\).
For the third, maps from \(F\) into the left side correspond to
maps \(u_!F\otimes B\to C\), hence to maps
\(F\otimes u^*B\to u^!C\). The other order gives all three
formulas for \([-, -]_{\mathrm l}\). In particular an object with
both duals may be moved across \(u^!\) using its pullback on
the source. This last assertion follows by writing tensor by
the object as internal Hom out of its appropriate dual.

\subsection{The correspondence action}
Use spans with arbitrary left leg and right leg in \(\mathrm{ft}\).
Both classes are closed under the required base changes. For
two spans
\[
 X\xleftarrow{a}W\xrightarrow{b}Y,\qquad
 Y\xleftarrow{c}V\xrightarrow{d}Z,
\]
let \(r,s\) be the projections from \(W\times_Y V\) to \(W,V\).
Define composition by
\[
 d_!c^* b_!a^*
   \simeq d_!s_!r^*a^*
   \simeq (ds)_!(ar)^* .
\]
A twisted span with label \(\xi\in K(W)\) acts by
\(b_!(a^*(-)\otimes\operatorname{Th}_W(\xi))\).
In the composite with a span labelled by \(\eta\in K(V)\)
the new label is \(r^*\xi+s^*\eta\), by \eqref{six:pfform}.
All paths of labels act through the Thom functor.

To spell out the higher composition law, an \(n\)-simplex of
the span category consists of the vertices \(X_i\), intervals
\(M_{ij}\) over \(X_i,X_j\), and the Cartesian identifications
\[
 M_{ik}\simeq M_{ij}\times_{X_j}M_{jk}
 \qquad(i\le j\le k),\qquad M_{ii}=X_i
\]
in a coherent interval diagram. Assign to each interval its
functor above. From a subdivision to a coarser one use the
displayed composition, on the grid of projections of the iterated
fiber products. More explicitly, removing a cut uses the Cartesian
square of the two adjacent intervals. Removing several cuts
uses the rectangles of projections onto the smaller intervals.
All elementary squares in such a rectangle are Cartesian by the
interval condition. Proposition~\ref{six:generalbc} gives a diagram
on every flag of subdivisions, compatible with concatenation at
a fixed cut. As for \eqref{six:interval}, this is the coherent simplex
of functors, using inverses in the space of equivalences if the
subdivision order is reversed. Forgetting vertices restricts
these diagrams, and inserting a repeated vertex uses identity
squares. The construction is natural under equivalences of
interval diagrams. Thus it defines the asserted \(\infty\)-functor.
With labels the same proof uses the projection compatibilities
of Lemma~\ref{six:cubical} and addition in the \(K\)-theory space.

For products of schemes over a common base use the exterior product
\(A\boxtimes B=\operatorname{pr}_1^*A\otimes\operatorname{pr}_2^*B\).
It commutes with pullback, and for \(b,d\) in \(\mathrm{ft}\)
\[
 (b\times d)_!(A\boxtimes B)\simeq b_!A\boxtimes d_!B .
\]
Factor \(b\times d\) by changing one coordinate at a time and
apply \eqref{six:bcform} and the two orders of \eqref{six:pfform}.
For a list of factors the same proof uses the Cartesian grids
changing those coordinates, with the labels kept in order.
The unit constraint is supplied by the tensor unit over the common base.
This proves Theorem~\ref{six:main}.

\begin{corollary}
Any further compatible monoidal reflection between such systems
commutes with \(u_!\) for every \(u\) in \(\mathrm{ft}\).
\end{corollary}
\begin{proof}
For a presentation this follows from \eqref{six:prescriptions}.
Use the open resolution in Proposition~\ref{six:generalbc} and
preservation of colimits for the general case. The comparisons
on the resolution descend because the square maps are canonical
mates with transfers, transported by the reflection.
\end{proof}

\subsection{Categorical motives and the six operations}
\label{sec:localized-motives}

Fix a commutative semiring \(R\). We apply the least reflection
to the coefficient algebra as well as to the objects on which it
acts. Write \(A_S=L_S^0(HR_S)\) in this subsection. By
Theorem~\ref{six:least} the reflection is obtained from a
symmetric monoidal localization of the geometric factor.
Consequently \(A_S\) is central, with interchange given by the
geometric symmetry as in Theorem~\ref{thm:modules}.
Proposition~\ref{prop:degree-base} and the compatibility of \(L^0\)
give coherent identifications \(u^*A_S\simeq A_X\) for every
\(u:X\to S\).

\begin{definition}[Categorical motives]\label{def:catdm}
Write \(HR\) for the cartesian algebra of the coefficient system
\(\mathrm{CatSH}\) whose value at \(S\) is \(L_S^0(HR_S)\).
The category of categorical motives with coefficients in \(R\) is
\[
 \boxed{\displaystyle
 \mathrm{CatDM}(S,R)=
 \operatorname{LMod}_{HR}(\mathrm{CatSH})(S)
 =\operatorname{LMod}_{L_S^0(HR_S)}\bigl(\mathrm{CatSH}(S)\bigr).}
\]
The coefficient of the scalar category \(D(R)\) is \(H_{\mathrm{cat}}(R)\) as in
\eqref{eq:base-coefficient-action}.
Write \(L^0_{S,R}\) for the functor on modules induced by \(L_S^0\).
For a smooth test define
\[
 \begin{aligned}
 M_R(X,\alpha)&=L^0_{S,R}M_R^{\mathrm{pre}}(X,\alpha)
       \simeq A_S\otimes \Pi_S(X,\alpha),\\
 M_R(X)&=M_R(X,0),\qquad R_S=M_R(S).
 \end{aligned}
\]
In particular \(M_R(X,q)=M_R(X)(q)[2q]\).
\end{definition}

\paragraph{Notation for local objects.}
We identify \(\mathrm{CatSH}(S)\) with the full subcategory of
local objects via \(i_S\). Whenever \(E\to i_SL_S^0E\) is known
to be an equivalence, we also write \(E\) for its image in
\(\mathrm{CatSH}(S)\). This applies to \(\Pi_S(X,\alpha)\) above
by Corollary~\ref{cor:compact-locality}. It applies to \(HR_S\)
for additively conical \(R\) over every base by
Theorem~\ref{loc:summary}, and for all \(R\) over a base of finite
Krull dimension by Corollary~\ref{cor:graph-named}. In either case
\[
 \mathrm{CatDM}(S,R)=
 \operatorname{LMod}_{HR_S}\bigl(\mathrm{CatSH}(S)\bigr).
\]
For a general base and arbitrary coefficients we retain the
reflection in Definition~\ref{def:catdm}.

\begin{proposition}[Localization of modules]\label{prop:module-local}
There is a monoidal reflective localization
\[
 L^0_{S,R}:\mathrm{PCatDM}(S,R)
       \rightleftarrows\mathrm{CatDM}(S,R):i_{S,R}.
\]
Its local objects are precisely the premotives whose underlying
premotivic categorical spectra are local for \(L_S^0\).
The scalar functor \(L^0_{S,R}\lambda_{S,R}\) defines a right
action of \(D(R)\) on \(\mathrm{CatDM}(S,R)\). The corresponding
mapping modules satisfy
\begin{equation}\label{eq:local-mapping-module}
 [L^0_{S,R}P,N]_{H_{\mathrm{cat}}(R)}\simeq[P,i_{S,R}N]_{H_{\mathrm{cat}}(R)}
 \qquad\text{in }D(R).
\end{equation}
\end{proposition}

\begin{proof}
Let \(i_S\) be the right adjoint of \(L_S^0\). Apply the lax
monoidal functor \(i_S\) and restrict the resulting module along
\(HR_S\to i_S A_S\). This gives \(i_{S,R}\). The adjunction on
free modules is the underlying adjunction. The free module
resolution extends it to all modules. Its unit and counit are
the underlying unit and counit on forgetting the actions, which
proves the assertion about local objects and full faithfulness.
The reflection preserves relative tensor products by applying it
to the two-sided bar construction. Thus it intertwines the
right scalar actions. For \(V\in D(R)\) we have
\[
 \begin{aligned}
 \operatorname{Map}_{\mathrm{CatDM}(S,R)}
    \bigl((L^0_{S,R}P)\triangleleft V,N\bigr)
 &\simeq\operatorname{Map}_{\mathrm{PCatDM}(S,R)}
    \bigl(P\triangleleft V,i_{S,R}N\bigr).
 \end{aligned}
\]
The defining adjunction of Section~\ref{sec:coeff} gives
\eqref{eq:local-mapping-module}.
\end{proof}

\begin{proposition}[Six operations with coefficients]\label{prop:catdm-six}
For fixed \(R\) the categories \(\mathrm{CatDM}(S,R)\) have
Nisnevich descent and the six operations of Theorem~\ref{six:main},
with relative tensor products and their two internal Homs.
The formation of a free module commutes with pullback and with
exceptional direct image.
\end{proposition}

\begin{proof}
Pullback acts on modules by the identification \(u^*A_S\simeq A_X\).
Descent for objects, actions and their compatibilities follows
from descent in \(\mathrm{CatSH}\) and this identification.
For \(u\) in \(\mathrm{ft}\) give \(u_!N\) the action
\[
 A_S\otimes u_!N\simeq u_!(A_X\otimes N)
                   \longrightarrow u_!N .
\]
The projection formula gives the unit and associativity and
identifies the exceptional direct image of a free module with the
free module on the exceptional direct image. By
Proposition~\ref{six:generalbc}, the comparisons for composition
and base change respect these actions on every subdivision of a
diagram of spans. Thus the correspondence action lifts to modules.
The two projection formulas for relative tensors follow by applying
\eqref{six:pfform} to the terms of the relative tensor bars and
taking their realizations.

Both \(u^*\) and, for \(u\) in \(\mathrm{ft}\), \(u_!\) preserve
colimits. Their right adjoints have underlying functors \(u_*\)
and \(u^!\), respectively, as one sees by testing on free modules.
For finite \(u\) the action on \(u_!N=u_*N\) is adjoint to
\[
 u^*A_S\otimes u^*u_*N\longrightarrow A_X\otimes N
                    \longrightarrow N,
\]
so it gives exactly the ordinary module direct image. For smooth
\(u\) the projection formula lifts \(u_\sharp\) in the same way.
Centrality of the Thom twist then gives the smooth prescription
in \eqref{six:prescriptions}. Taking mates gives the remaining
base change formula. The two internal Homs exist by separate
preservation of colimits by the relative tensor product.
\end{proof}

\section{Continuity and reconstruction of categorical motivic spectra}
\label{sec:localized-continuity}

The presentations of Section~\ref{sec:variation} extend to the least
localization. The issue is the use of all finite direct images in
Theorem~\ref{six:least}. A finite algebra over a limit base need
not be defined at any finite stage. We will approximate its direct
image by colimits of direct images for finite maps of finite
presentation.

\begin{theorem}[Continuity and reconstruction]\label{thm:localized-continuity}
Let \(R\) be a commutative semiring and let \(\mathcal C\) denote
either \(\mathrm{CatSH}\) or \(\mathrm{CatDM}(-,R)\).
\begin{enumerate}
\item For a filtered category \(I\) and an inverse system
\((S_i)_{i\in I^{\mathrm{op}}}\) of qcqs derived schemes with
affine transition maps, pullback gives an equivalence
\[
 \operatorname*{colim}_{i\in I}\mathcal C(S_i)
       \simeq\mathcal C\bigl(\lim_i S_i\bigr).
\]
\item For every animated ring \(A\), pullback gives an equivalence
\[
 \operatorname*{colim}_{B\in\mathcal I_{\mathbb Z}(A)}
           \mathcal C(\operatorname{Spec}B)
       \simeq\mathcal C(\operatorname{Spec}A).
\]
In particular, for \(i:\mathrm{Sm}_{\mathbb Z}\hookrightarrow
\mathrm{dSch}\) the canonical map
\[
 a_{\mathrm{Nis}}\operatorname{Lan}_{i^{\mathrm{op}}}
                  (i^*\mathcal C)\longrightarrow\mathcal C
\]
is an equivalence.
\end{enumerate}
The categories of values are
\(\operatorname{Alg}(\operatorname{Pr}^{\mathrm L})_{\mathrm{CatSp}/}\)
and \(\operatorname{Alg}(\operatorname{Pr}^{\mathrm L})_{D(R)/}\),
respectively.
\end{theorem}

\subsection{A criterion for a compatible localization}

For a system \(D_!\), write \(W(S)\) for the arrows of
\(\mathrm{PCatSH}(S)\) inverted by its reflection. We use strong
saturation in the underlying presentable category. In particular
a class of local equivalences is closed under colimits of arrows.

\begin{proposition}\label{prop:local-relation-criterion}
Let \(S\to S_i\) be the maps from the limit in the first assertion of
Theorem~\ref{thm:localized-continuity}, or the maps
\(\operatorname{Spec}A\to\operatorname{Spec}B\) in the second.
The corresponding colimit formula for \(D_!\) holds if and only if
\(W(S)\) is strongly generated by the pullbacks of \(W(S_i)\).
The same criterion holds for a diagram of localizations of
\(\mathcal G\) compatible with pullback.
\end{proposition}

\begin{proof}
The indexing categories are sifted. By Lemma~\ref{lem:limits-target}
we may compute the colimits in \(\operatorname{Pr}^{\mathrm L}\).
Theorems~\ref{thm:continuity} and~\ref{thm:reconstruction} identify
the colimit before localization. A left adjoint from this colimit to
a presentable category factors through the colimit of the reflections
precisely when its restriction at each stage inverts the stage
relations. Indeed the spaces of such factorizations are contractible
when nonempty, by full faithfulness of precomposition with a
localization. This gives the universal property of localization at
the pullbacks of the stage relations. Its class of equivalences is
their strong saturation, which proves both assertions.
\end{proof}

\subsection{Approximating finite direct images}

In this subsection a realization means a geometric realization of
a simplicial diagram. We say the diagram of animated rings has
constant \(\pi_0\) if every simplicial operator induces an isomorphism
on \(\pi_0\). The augmentation to its realization then induces the
same isomorphisms since \(\pi_0\) preserves colimits.

\begin{lemma}\label{lem:smooth-constant-realization}
A space-valued functor on animated \(D\)-algebras left Kan extended
from smooth finitely presented \(D\)-algebras preserves filtered
colimits and realizations with constant \(\pi_0\).
\end{lemma}

\begin{proof}
Both properties pass to colimits of functors. By density it suffices
to treat \(C\mapsto X(C)\) with \(X=\operatorname{Spec}E\) smooth
affine of finite presentation over \(D\). Finite presentation
gives the first property.

Choose a polynomial \(D\)-algebra \(P\) on finitely many variables
mapping to \(E\) surjectively on \(\pi_0\). Henselize \(P\) along
the kernel on \(\pi_0\), using the filtered colimit of the affine
\'etale neighborhoods of the closed fiber. The map \(P\to E\)
extends to the henselization \(P^{\mathrm h}\) by \'etale invariance.
The resulting \(P^{\mathrm h}\to E\) is a henselian surjection.
By the smooth lifting assertion in the proof of
\cite[Proposition~A.0.4]{cobordism}, the identity of \(E\) lifts,
up to homotopy, to a \(D\)-map \(E\to P^{\mathrm h}\). By finite
presentation it factors through an \'etale neighborhood \(P'\).
Thus \(E\) is a retract of \(P'\) as a \(D\)-algebra.

For \(Y=\operatorname{Spec}P'\) and \(V=\operatorname{Spec}P\),
formal \'etaleness gives
\[
 Y(C)\simeq V(C)\times_{V(\pi_0C)}Y(\pi_0C).
\]
The two discrete terms are constant along the given simplicial
diagram. Realizations commute with this base change in spaces,
and the affine space \(V\) preserves sifted colimits. This proves
the assertion for \(Y\) and therefore for its retract \(X\).
\end{proof}

Fix \(A\) and let \(f_B:\operatorname{Spec}B\to\operatorname{Spec}A\)
vary over finite \(A\)-algebras. For a fixed animated ring \(D\),
allow also a map \(h_B:\operatorname{Spec}B\to\operatorname{Spec}D\).
For \(F\in\mathcal G(\operatorname{Spec}D)\) consider
\begin{equation}\label{eq:finite-parametric}
                 (f_B)_*h_B^*F .
\end{equation}
A map \(B\to B'\) compatible with the given maps induces a
transition in this expression by the pullback unit for
\(\operatorname{Spec}B'\to\operatorname{Spec}B\).

\begin{lemma}\label{lem:finite-parametric}
Expression~\eqref{eq:finite-parametric} preserves filtered colimits
and realizations with constant \(\pi_0\) whenever the terms and
the colimit are finite over \(A\). The same holds for the exchange
arrow \eqref{six:exchange} in the geometric category when the label
is pulled back from a fixed smooth affine scheme over
\(\mathbb A^1_D\).
\end{lemma}

\begin{proof}
Choose an additive presheaf representing \(F\). Before Nisnevich
localization, the value of~\eqref{eq:finite-parametric} on a smooth
affine \(A\)-test \((\operatorname{Spec}C,n)\) of integer twist is
\[
                  \widehat F_n(B\otimes_A^{\mathrm L}C)
\]
by Lemma~\ref{six:affine}, with the hat taken over \(D\). The
transition maps are those of this functor, by the description of
the pullback unit on tests. Tensoring over \(A\) preserves these
colimits and takes a diagram with constant \(\pi_0\) to one with
constant \(\pi_0\). Apply Lemma~\ref{lem:smooth-constant-realization}.
Sifted colimits of additive presheaves are computed on values.
The calculation therefore suffices after Nisnevich localization by
Lemma~\ref{lem:basis} and the preservation of Nisnevich equivalences
by finite restriction in Section~\ref{six:foundations}.

For the source of the exchange arrow apply this argument over
\(A[t]\) to \(B[t]\) and then apply the smooth left adjoint
for the projection of the line over \(A\). For the target use
smooth base change to pull the smooth pushforward of the fixed
label back from \(D\) before applying~\eqref{eq:finite-parametric}.
These identifications commute with the exchange map. Indeed its
adjoint is obtained from the smooth unit and restriction to the
base-changed test. The smooth unit commutes with pullback by
smooth base change, and restriction commutes with the change from
\(B\) to \(B'\) by associativity of derived base change. This gives
the asserted colimit in the arrow category.
\end{proof}

For an animated ring \(P\) and elements \(a_j\) write
\(P/\!/(a_j)_{j\in J}\) for the derived quotient, obtained by
pushing out the two maps from \(P[y_j]_{j\in J}\) to \(P\) sending
the variables to \(a_j\) and to zero, respectively.

\begin{lemma}\label{lem:finite-koszul-models}
Consider~\eqref{eq:finite-parametric} with \(D\) smooth of finite
presentation over \(\mathbb Z\) and \(F\) an object or an arrow,
or the exchange arrow with an arbitrary smooth affine label.
The following data suffice to generate the corresponding values
under colimits.
\begin{enumerate}
\item The finite \(A\)-algebra has the form
\[
 P/\!/(a_1,\ldots,a_r),\qquad
 P=A[x_1,\ldots,x_m]/(g_1(x_1),\ldots,g_m(x_m)),
\]
where the \(g_i\) are monic of positive degree. The algebra \(P\)
is finite free over \(A\).
\item For~\eqref{eq:finite-parametric} with \(\operatorname{Spec}D\)
smooth affine over \(\mathbb Z\), the map \(h_B\) is retained.
For the exchange arrow one may start with any smooth affine label
over \(B[t]\) and retain a smooth affine label at each stage.
\end{enumerate}
Each finite presentation in the first item, together with the
respective data in the second, is a derived base change from a
smooth affine base of finite presentation over \(\mathbb Z\).
\end{lemma}

\begin{proof}
Choose algebra generators for \(\pi_0 B\) over \(\pi_0 A\),
lift them to \(B\), and choose a monic relation for each generator.
Lift its coefficients to \(A\) and choose a nullhomotopy of its
value in \(B\). This gives \(P\to B\) surjective on \(\pi_0\).
The monic quotients above can equivalently be formed as derived
quotients. Successive division by the monics gives the free basis
of monomials of degrees below their respective degrees, also
after arbitrary base change. Choose representatives of generators
of the kernel of \(\pi_0P\to\pi_0B\) and nullhomotopies of their
images. Thus
\[
                 C=P/\!/(a_j)_{j\in J}\longrightarrow B
\]
induces an isomorphism on \(\pi_0\). Here \(J\) may be infinite.
If \(\operatorname{Spec}D\) is smooth over \(\mathbb Z\), lift
\(D\to B\) to \(C\) by smooth lifting for this henselian surjection.
For the exchange map lift the smooth affine label from \(B[t]\)
to \(C[t]\) by the lifting argument of Lemma~\ref{lem:strings}.
In either case the given data now come from \(C\).

We explain why one can resolve \(B\) using only further equations
of value zero over \(C\). Consider the full category of animated
\(C\)-algebras \(E\) for which \(\pi_0C\to\pi_0E\) is an isomorphism.
It is closed under sifted colimits. The functor to spaces
\[
                E\longmapsto\Omega(E,0)
\]
takes loops of the underlying additive space. It is conservative
by translation between components. It preserves realizations since
the component of zero commutes with these realizations by base
change over the fixed set \(\pi_0 C\), and loops on connected
pointed spaces commute with realizations. The latter follows from
the equivalence with group objects in spaces, whose realizations
are computed on underlying spaces.

Its left adjoint on a set \(I\) is \(C/\!/(0)_{i\in I}\), since
a map out of this algebra specifies a nullhomotopy of zero for
each \(i\). On spaces use realizations of simplicial sets. The
augmented simplicial free resolution for this adjunction realizes
to \(B\), since after applying the right adjoint it is split.
Each free term is thus itself a realization of free terms on
sets, and the latter are filtered colimits over finite subsets.
All these realizations have constant \(\pi_0\). The algebras in
them remain finite over \(A\), and the label or map chosen over
\(C\) pulls back throughout. Finally \(C\) is the filtered
colimit over finite subsets of \(J\). The map from \(D\) or the
smooth affine label descends to a finite subset by finite
presentation and smooth approximation as in
Theorem~\ref{thm:continuity}. Adjoining finitely many further zero
equations commutes with this colimit. Applying
Lemma~\ref{lem:finite-parametric} at each step proves the generation
assertion.

To descend a finite presentation of the stated form, choose a
polynomial ring \(P_0\) over \(\mathbb Z\) mapping to \(A\)
surjectively on \(\pi_0\), allowing infinitely many variables.
Lift the coefficients of the monics and then the finitely many
elements of the resulting finite free algebra. This gives a
finite algebra \(\widetilde B\) of finite presentation over
\(P_0\) with the prescribed derived \(A\)-fiber \(B\).
For the smooth affine label the map
\(\widetilde B[t]\to B[t]\) is surjective on \(\pi_0\), so the
lifting argument of Lemma~\ref{lem:strings} applies again.
For a map from \(D\), first replace \(P_0\) by its henselization
along the kernel of \(P_0\to\pi_0 A\) and base change
\(\widetilde B\) accordingly. The map to \(A\) extends by
\'etale invariance. Finiteness gives a henselian pair on
\(\pi_0\widetilde B\) with quotient \(\pi_0 B\), so the map
from \(D\) lifts by \cite[proof of Proposition~A.0.4]{cobordism}.
Descend the finite data to an affine \'etale neighborhood and
then to an \'etale algebra of finite presentation over a polynomial
ring in finitely many variables. This gives the required smooth
integer base, with its map to \(A\).
\end{proof}

\subsection{Generation of the least relations}

\begin{proof}[Proof of Theorem~\ref{thm:localized-continuity}]
Let \(W^0(S)\) be the class in the geometric category
\(\mathcal G(S)\) constructed in Theorem~\ref{six:least}. For affine
\(S\) define \(V(S)\) to be the strong saturation of
\begin{equation}\label{eq:smooth-parameter-relations}
 h^*w,\qquad h:S\to U,\quad U\ \text{smooth affine over }\mathbb Z,
                  \quad w\in W^0(U).
\end{equation}
We claim that \(V(S)=W^0(S)\). The inclusion in \(W^0(S)\)
follows from compatibility. We establish the reverse inclusion
by checking the operations and generators of
Theorem~\ref{six:least}.

Pullback between affines preserves \(V\) by composition.
For a smooth map \(p:Y\to S\) between affines and \(h:Y\to U\)
as in~\eqref{eq:smooth-parameter-relations}, the pair \((p,h)\)
is obtained from a smooth affine family with label in \(U\)
over a smooth integer base. Indeed lift the pair to a polynomial
ring surjecting onto \(\pi_0\mathcal O(S)\) as in
Lemma~\ref{lem:strings}, and descend to finitely many variables.
Smooth base change now puts \(p_\sharp h^*w\) in \(V(S)\).
The functor \(p_\sharp\) preserves colimits, so this proves
\(p_\sharp V(Y)\subseteq V(S)\). Tensoring with an integer Tate
twist preserves \(V\) since the twist comes from the integers.
By the smooth projection formula, tensoring with \(m(Y,n)\) acts
by \(p_\sharp p^*\) followed by such a twist. These objects
generate under colimits by Lemma~\ref{lem:basis}, so \(V\) is
closed under arbitrary tensor translates.

On an affine scheme membership in \(V\) can be checked on an
affine open cover. Indeed an arrow is recovered from its open
restrictions by the \v{C}ech colimit of their smooth pushforwards,
as in \eqref{eq:descent-counit}. The intersections are affine and
these pushforwards preserve \(V\). On a general base define
membership in \(V\) by restriction to all affine opens. The affine
cover criterion makes this definition local and gives stability
under arbitrary pullback by refining the source by affine opens.
It also gives stability under tensor product and under smooth
pushforward. For the latter, restrict to an affine target by
smooth base change and resolve the source by an affine open
cover. The intersections are quasi-compact separated opens in
affines, so one more affine cover has affine intersections.
Applying the colimit formula twice reduces to smooth maps between
affines. The same open resolution for \(W^0\) shows that
\(V(S)\subseteq W^0(S)\) on every base.

For finite direct image, by Proposition~\ref{six:finitebc}
we can work over an affine target, and the source is then affine.
Since finite direct image preserves colimits, it suffices to
consider \((f_B)_*h_B^*w\) as in~\eqref{eq:smooth-parameter-relations}.
By Lemma~\ref{lem:finite-koszul-models} this arrow is generated
under colimits by those for which the finite map and the parameter
descend together to a smooth affine integer base. For each of
these arrows finite base change identifies it with the pullback
of a member of \(W^0\) on that base. This verifies stability under
finite direct image.

The zero-section comparison \eqref{six:zero} is pulled back from
the integers. For \eqref{six:exchange} use the second assertion
of Lemma~\ref{lem:finite-parametric} and the approximation in
Lemma~\ref{lem:finite-koszul-models}, now with the smooth affine
label over the line. On the resulting finite presentations the
exchange is pulled back from a smooth integer base by smooth
and finite base change. Indeed its defining smooth unit pulls
back to the smooth unit, and the finite restrictions to
base-changed tests are identified by the same associativity
as in Proposition~\ref{six:finitebc}. Thus both comparisons
belong to \(V\). This proves the claim by the construction of
\(W^0\).

Proposition~\ref{prop:local-relation-criterion} gives the affine
reconstruction formula for the geometric quotient. To obtain
continuity, first take affine stages. Every parameter \(S\to U\)
in~\eqref{eq:smooth-parameter-relations} then descends to a
stage by finite presentation of \(U\). For general stages choose
a finite affine cover at a fixed stage and pull it back throughout
the system. Cover its intersections once more by finitely many
affines at the same stage, as above. The resulting affine charts
and their affine intersections remain affine by the hypothesis on
transition maps. The open resolutions show that \(W^0(S)\) is
strongly generated by \(j_\sharp h^*w\) for those affine charts
\(j\) of the limit and the corresponding parameters in
\eqref{eq:smooth-parameter-relations}. Each \(h\) descends on its
chart to some stage and \(j_\sharp\) commutes with pullback.
This verifies the stage criterion also in this case.

Tensoring the geometric quotient with \(\mathrm{CatSp}\) gives
\(\mathrm{CatSH}\) and preserves the sifted colimits in question
by Lemma~\ref{lem:limits-target}. For coefficients one may first
take modules in the geometric quotient over the image of
\(H^{\mathrm{geom}}_{S,R}\). This algebra is pulled back from the integers by
Proposition~\ref{prop:degree-base}. Lemma~\ref{lem:linear-change}
and the pushout argument of \eqref{eq:module-base-pushout}
therefore preserve both colimit formulas, and tensoring with
\(\mathrm{CatSp}\) gives \(\mathrm{CatDM}(-,R)\) by the same
module comparison as in Theorem~\ref{thm:modules}.
Finally the affine finality and Nisnevich sheafification argument
of Theorem~\ref{thm:reconstruction} applies verbatim, using
Theorem~\ref{six:main} and Proposition~\ref{prop:catdm-six}
for descent in the base.
\end{proof}

\begin{example}[A compatible system without continuity]
\label{ex:noncontinuous-system}
For every base \(S\) further localize \(\mathrm{CatSH}(S)\)
by inverting
\[
               0\longrightarrow u_!A
\]
for all finite-type \(u:T\to S\) with \(T\) a \(\mathbb Q\)-scheme
and \(A\in\mathrm{CatSH}(T)\). The universe convention of
Theorem~\ref{six:least} and colimit generators in each fiber
give a set of relations. Both projection formulas give closure
under tensor translates. Base change gives compatibility with
pullback. Composition gives compatibility with finite direct
images and also with smooth pushforward, since its Thom twist can
be absorbed into \(A\) by the projection formula.
Thus the composite reflections form a system \(D_!\).

Over every scheme \(S\) of finite type over \(\mathbb Z\) these
relations are vacuous. A nonempty scheme of finite type over
\(\mathbb Z\) has a point of finite residue characteristic, so
no such \(T\) can be nonempty. In contrast,
\(D_!(\operatorname{Spec}\mathbb Q)=0\) by the identity map.
Consequently the two colimits of Theorem~\ref{thm:localized-continuity},
one for the stages \(\operatorname{Spec}\mathbb Z[1/n!]\) and the
other for the smooth parameters of \(\mathbb Q\), both give
\(\mathrm{CatSH}(\operatorname{Spec}\mathbb Q)\) for this system.
This category is nonzero, for instance by the degree-zero case of
Theorem~\ref{thm:boolean-local-hom} below. Nisnevich sheafification
cannot correct the discrepancy at a field, since every Nisnevich
cover there admits a section.
\end{example}

\section{A criterion for agreement of the direct images}\label{six:diagonal}

The construction below is the diagonal comparison familiar
from cohomological properness \cite[Construction 2.3.6]{zavyalov}.
Compare also the test on global sections in
\cite[Proposition 6.11]{scholze}. In the derived setting a
diagonal need not be a monomorphism. We use its finiteness
directly, without an induction on the truncation degree of the
morphism, and keep the order of the tensor factors.

Let \(p:X\to S\) be separated and in \(\mathrm{ft}\).
Its diagonal \(\delta:X\to X\times_S X\) is finite in our
convention, irrespective of its derived Tor-amplitude. Denote
the projections by \(d_1,d_2\). Define
\begin{equation}\label{six:evaluation}
 \rho^p_A:p^*p_!A\simeq (d_2)_!d_1^*A
 \longrightarrow (d_2)_!\delta_*\delta^*d_1^*A
 \simeq A .
\end{equation}
The arrow is the unit of \(\delta^*\dashv\delta_*\), and the
last equivalence uses \(\delta_*=\delta_!\) and \(d_2\delta=\mathrm{id}\).
Its adjoint under \(p^*\dashv p_*\) is the canonical comparison
\(c_p:p_!\to p_*\).

\begin{proposition}\label{six:compare}
The comparisons \(c_p\) are the identity for finite maps under
the given identification and are compatible with composition
of separated maps in \(\mathrm{ft}\). In \eqref{six:bcdiag} with
\(u\) separated, the square
\[
\begin{array}{ccc}
 g^*u_! &\xrightarrow{\ g^*c_u\ }&g^*u_*\\
 \downarrow{\scriptstyle\simeq} && \downarrow\\
 u'_!v^*&\xrightarrow{\ c_{u'}v^*\ }&u'_*v^*
\end{array}
\]
commutes, with the ordinary base change map on the right.
\end{proposition}
\begin{proof}
For finite \(p\), finite base change is the mate of the ordinary
pullback square. Under this mate, restriction along the diagonal
in \eqref{six:evaluation} is the counit \(p^*p_*\to\mathrm{id}\).
Indeed composing the pulled-back counit with restriction along
\(\delta\) evaluates it on \(d_1\delta=\mathrm{id}\). For an
arbitrary change of base, the diagonal and its unit pull back
to the new diagonal and its unit by finite base change. Thus
\(v^*\rho^u_A\) identifies with \(\rho^{u'}_{v^*A}\) using
exceptional base change. Taking mates gives the displayed square.

We give the compatibility with composition in detail. In a
Cartesian square with finite horizontal arrows \(i',i\) and
vertical arrows \(h',h\) in \(\mathrm{ft}\), the composite
\[
 h_!\longrightarrow h_!i'_*i'^*
 \simeq i_*h'_!i'^*
\]
agrees under base change with \(h_!\to i_*i^*h_!\).
For smooth \(h\) this is the defining mate of Cartesian
exchange in \eqref{six:mate}, with the cotangent twists pulled
through. For finite \(h\) it is the defining mate of finite
base change along \(i\). The assertion pastes, so it follows
for a presentation and then for general \(h\) by the open
resolution of Proposition~\ref{six:generalbc}.

Now take \(X\xrightarrow{u}Y\xrightarrow{v}S\) separated in
\(\mathrm{ft}\). The diagonal of \(vu\) factors as
\[
 X\xrightarrow{\delta_u}X\times_Y X
       \xrightarrow{j}X\times_S X .
\]
The map \(j\) is the pullback of the graph
\(i:X\to Y\times_S X\) along
\(h=u\times_S\mathrm{id}_X\), and \(i\) is a pullback of
\(\delta_v\). Writing \(u^*\rho^v_{u_!A}\) on \(Y\times_S X\)
uses the unit for \(i\). Moving it through \(h_!\) by the
preceding calculation gives the unit for \(j\), followed by
pushforward along the second projection. Applying \(\rho^u_A\)
then uses the unit for \(\delta_u\). The two units compose to
the unit for \(\delta_{vu}\), proving
\[
 \rho^{vu}_A=\rho^u_A\circ u^*(\rho^v_{u_!A}).
\]
Taking mates proves the composition formula. For a longer chain
the same argument uses the successive partial diagonals and
the compatible pastings of Proposition~\ref{six:generalbc}.
\end{proof}

\begin{theorem}[A test on the unit]\label{six:unitcriterion}
For a separated map \(p:X\to S\) in \(\mathrm{ft}\), the
following conditions are equivalent.
\begin{enumerate}
\item The canonical map \(p_!\to p_*\) is invertible on all objects.
\item There is a map \(\lambda:\mathbf1_S\to p_!\mathbf1_X\)
such that
\begin{equation}\label{six:lift}
 \mathbf1_X\xrightarrow{p^*\lambda}p^*p_!\mathbf1_X
       \xrightarrow{\rho^p_{\mathbf1_X}}\mathbf1_X
 \quad\text{is homotopic to }\mathrm{id}_{\mathbf1_X}.
\end{equation}
\end{enumerate}
When these conditions hold, the space of lifts with the indicated
homotopy is contractible, and the conditions persist under every
derived base change and every further compatible reflection.
\end{theorem}
\begin{proof}
The space in question is the homotopy fiber over the identity of
\[
 \operatorname{Map}_S(\mathbf1_S,p_!\mathbf1_X)
 \longrightarrow
 \operatorname{Map}_X(\mathbf1_X,\mathbf1_X)
\]
induced by \(c_p\) and adjunction. This gives necessity and
contractibility once sufficiency is known.

Given a lift, define a candidate unit
\[
 \eta_B:B\xrightarrow{\lambda\otimes\mathrm{id}}
          p_!\mathbf1_X\otimes B\simeq p_!p^*B
\]
and use \(\rho^p\) as counit. The first triangle
\(\rho^p_{p^*B}\circ p^*\eta_B\) is \eqref{six:lift} tensored
on the right with \(p^*B\). Indeed the diagonal unit commutes
with a pulled-back parameter by the finite projection formula.

For the other triangle, write its middle object in the two orders
of integration over \(X\times_S X\).
\[
 p_!p^*p_!A
 \simeq p_!(d_2)_!d_1^*A
 \simeq p_!(d_1)_!d_1^*A
 \simeq p_!(p^*p_!\mathbf1_X\otimes A).
\]
The last step uses the projection formula for \(d_1\) and
base change with the two projections exchanged. Under this
identification \(\eta_{p_!A}\) is
\(p_!(p^*\lambda\otimes\mathrm{id}_A)\).
Indeed the two ways to write
\(p_!\mathbf1_X\otimes p_!A\) as the integral of \(d_1^*A\)
are the two factorizations of the exterior product on the ordered
pair of factors \(2,1\), as in Section~\ref{six:six}. The map \(p_!\rho^p_A\)
is \(p_!(\rho^p_{\mathbf1_X}\otimes\mathrm{id}_A)\), since
interchanging the projections fixes the diagonal and the label
\(d_1^*A\) now comes from the output of \(d_1\).
Thus the second triangle is \(p_!\) applied to \eqref{six:lift}
tensored with \(A\). This argument uses both projection formulas
and never switches two categorical coefficients.

Consequently the usual maps of mapping spaces defined by
\(\eta,\rho^p\) are inverse equivalences, so \(p^*\dashv p_!\)
with counit \(\rho^p\). Uniqueness of right adjoints identifies
\(c_p\) with an equivalence. Finally \eqref{six:evaluation} is preserved
by base change and further reflection, as it uses only pullbacks,
exceptional images and the unit for a finite diagonal.
Transporting \eqref{six:lift} proves the last assertions.
\end{proof}

\begin{corollary}
To obtain proper agreement for every map admitting, locally on the
target, a factorization as a finite map followed by a projective
space projection, it is necessary and sufficient to solve
\eqref{six:lift} for \(\mathbb P^n_{\mathbb Z}\to\operatorname{Spec}\mathbb Z\)
for each \(n\). For all proper morphisms the exact criterion is
\eqref{six:lift} for each of them.
\end{corollary}
\begin{proof}
Pull back the indicated lifts and use Proposition~\ref{six:compare}
for finite maps and composition. Agreement is local on the target
since ordinary direct image commutes with open restriction.
Necessity follows by applying the assertion to the projections
themselves. The last statement is Theorem~\ref{six:unitcriterion}.
\end{proof}

The test asks that the identity admit a lift. It imposes no
prior preservation of colimits by the ordinary direct image.
It is a condition on a localization, without a claim that freely
adjoining a lift is itself a reflective localization.

\section{Failure of proper agreement on the projective line}\label{six:proper}

We distinguish the agreement of the two direct images on finite
maps from the additional requirement of agreement for all proper
maps. Even an abstract natural equivalence in the latter assertion
can fail.

\begin{proposition}\label{six:failure}
In the least system \(\mathrm{CatSH}\) of Theorem~\ref{six:least}, let
\(k\) be an algebraically closed field and
\(r:\mathbb P^1_k\to\operatorname{Spec}k\). There is no natural
equivalence \(r_!\simeq r_*\).
\end{proposition}

\subsection{Realization by finite subsets}
Let \(\mathcal J\) be the ordinary category of join semilattices
with zero. Its tensor product represents maps preserving finite
joins separately, with unit the two-element semilattice.
Write \(P_{\mathrm{fin}}(I)\) for the free object on a set \(I\),
the finite subsets under union.

For a point \(\sigma:\operatorname{Spec}k\to S\) define on
geometric generators
\[
 R_{S,\sigma}h_S(T,\alpha)=P_{\mathrm{fin}}(T_\sigma(k)).
\]
Here \(h\) denotes the geometric representable and \(T_\sigma\)
is the fiber. A span takes a singleton to the set of labels
of points of its support over that singleton. Finiteness makes
this a finite set. Maps from \(\operatorname{Spec}k\) into
derived schemes have discrete mapping spaces, and taking these
points preserves fiber products. This proves composition, including
independence of the framing. The functor is additive and monoidal,
since free semilattices carry products of sets to tensor products.
By Day extension it defines a colimit-preserving monoidal
functor. Its right adjoint evaluated at \(L\) has values
\(L^{T_\sigma(k)}\), with transfers given by finite joins.
Nisnevich covers are surjective on these sets of points, so
the functor descends through the Nisnevich localization.

For an additive presheaf \(F\), its image is generated by symbols
\([t,s]\) with \(t\in T_\sigma(k)\) and
\(s\in\pi_0 F(T,\alpha)\). For \(c:T\leftarrow Z\to U\) with label
map \(b\), the defining relations, including the empty join, are
\[
 [t,c^*s]=\bigvee_{w\in Z_t(k)}[b(w),s] .
\]
Indeed maps from this presentation to \(L\) are exactly natural
maps to the displayed right adjoint. On representables, hence
by colimits, one has
\[
 R_{S',\sigma'}g^*\simeq R_{S,g\sigma'},\qquad
 R_{S,\sigma}p_\sharp\simeq
 \bigoplus_{x\in Y_\sigma(k)}R_{Y,x}
\]
for \(g:S'\to S\) arbitrary and \(p:Y\to S\) smooth.

\begin{lemma}\label{six:points}
For a finite \(f:X\to S\) the map given by evaluation on all
lifts of \(\sigma\) is an isomorphism
\[
 R_{S,\sigma}f_*F\longrightarrow
 \bigoplus_{x\in X_\sigma(k)}R_{X,x}F .
\]
\end{lemma}
\begin{proof}
The map takes each symbol to the family of its evaluations on
the base-changed test at the lifted points. The indexing set
is finite, so here product and coproduct agree. Finite base
change reduces the assertion to \(S=\operatorname{Spec}k\).
The reduction concerns this very map by naturality of the
pullback unit on tests. Both sides preserve colimits. By open
covers we may take \(F=h_X(Y,a)\), with \(Y\) affine smooth
over the derived finite scheme \(X\), twist \(a\) an integer
and \(\Omega_{Y/X}\) trivial of rank \(d\). We work with raw
representables by preservation of Nisnevich equivalences.

The right side is \(P_{\mathrm{fin}}(Y(k))\). Pull back a
symbol on the left along the graph of its point \(t\), choosing
a path from the restricted twist to its rank. We are reduced to
\([*,s]\), where \(s\) is a framed span
\(X\leftarrow Z\xrightarrow{b}Y\) of input twist \(n\).
Its image is \(b(Z(k))\). Choose
\(l:Y\to\mathbb A^m_k\) a closed immersion on truncations
by lifting algebra generators. The universal span
\[
 s_Y=(\mathbb A_X^m\longleftarrow Y
                    \xrightarrow{\mathrm{id}}Y)
\]
has input twist \(a+d-m\). Its left leg is quasi-smooth between
smooth \(X\)-schemes and finite. The assignment
\(y\mapsto[l(y),s_Y]\) defines a section on free generators.
We check the other composite using finite graphs.

For \(u:Z\to\mathbb A^j_k\) let \(\gamma_u(s)\) use the same
support with left map to \(\mathbb A^j_X\) given by the graph,
lowering the input twist by \(j\). Then
\begin{equation}\label{six:symbol}
 [*,s]=\bigvee_{z\in u(Z(k))}[z,\gamma_u(s)] .
\end{equation}
Choose monic polynomials in the separate coordinates annihilating
the tuple in \(\pi_0\mathcal O(Z)\). They give a finite map
\(h:\mathbb A^j_k\to\mathbb A^j_k\) with \(hu\simeq0\).
Transfer along \(h\), framed by the two coordinate bundles,
carries \(\gamma_u(s)\) to \(\gamma_0(s)\) by transitivity.
The latter is the zero-section transfer of \(s\). Apply the
symbol relation at zero to both transfers. Any point over zero
outside the image of the support gives zero by open restriction.
This proves \eqref{six:symbol}.

Now take \(u=(w,lb)\), where \(w\) consists of \(e\) generators
of \(\pi_0\mathcal O(Z)\) over \(k\). With \(Q=\mathbb A^{e+m}_k\)
we have closed immersions on truncations
\[
 Z\longrightarrow \mathbb A^e_k\times_k Y\longrightarrow Q .
\]
The first map is quasi-smooth by cotangent transitivity over
\(X\). Near each point of the support it is the derived zero
locus of a tuple of functions \cite[Proposition 2.3.8]{virtual}.
Lift those functions locally to \(Q\) using surjectivity on
\(\pi_0\). The graph span is therefore locally obtained by
pulling \(s_Y\) back along the projection to \(\mathbb A^m_k\)
and precomposing with the span on \(Q\) whose two legs are
the inclusion of this lifted derived zero locus. The number
of equations is \(a+d+e-n\), exactly the difference of twists.

It suffices to have this equality on components of framings.
At the point the discrepancy lies in \(K_1\) of the connective
local ring of \(Z\). This is the unit group of its \(\pi_0\),
by the description of \(K_1\) by stable general linear groups
and determinant over a commutative local ring. Lift the unit
locally to \(Q\) and adjust the framing of the cutting span.
The equality then holds on a neighborhood by filtered continuity
of \(K\)-theory. The adjusted span still has just one point
over the chosen point of the support. Its symbol relation
identifies that summand of \eqref{six:symbol} with
\([l(b(z')),s_Y]\), where \(z'\) is the point of \(Z\) above
it. Taking the join proves the required inverse.
\end{proof}

\subsection{Detecting the difference}
Under the formulas just obtained, \eqref{six:exchange} identifies
two sums over the same pairs consisting of a lift of the base
point to \(X\) and a point of the affine line over it. The
smooth unit preserves the label, so the comparison is the
identity under this identification. In \eqref{six:zero} only
the point zero contributes, and the transfer in \eqref{six:mate}
takes the singleton there to the singleton of the base. Twists
have no effect. The formulas for arbitrary pullback, smooth
pushforward, tensor and finite direct image therefore show by
induction that all the generating arrows in
Section~\ref{six:localization} become isomorphisms for every point.
Consequently \(\mathrm{id}_{\mathrm{CatSp}}\otimes R_{S,\sigma}\)
is defined on \(\mathrm{CatSH}(S)\).

We record how to read morphisms after this realization.
If \(\mathbb F\) is the categorical unit, the monoidal functor
\[
 \mathcal J\longrightarrow\mathrm{CatSp}\otimes\mathcal J,\qquad
 L\longmapsto\mathbb F\boxtimes L
\]
is fully faithful. Here is the evaluation argument of
Lemma~\ref{lem:cat-eval}. In the presentation by functors from
\(\mathcal J^{\mathrm{op}}\) to \(\mathrm{CatSp}\) taking
colimits to limits, \(\mathbb F\boxtimes L\) is
\(C\mapsto B^\infty\operatorname{Hom}_{\mathcal J}(C,L)\).
Indeed categorical delooping preserves limits of semilattices
because only zero is invertible, so the complete iterated
nerves are levelwise finite powers of the discrete monoid.
For a target functor \(E\), the spaces
\(\operatorname{Map}(\mathbb F,E(C))\) are discrete semilattices
by the Boolean matrix action on finite sums of \(C\).
The delooping adjunction and Yoneda thus identify maps from
the displayed functor to \(E\) with
\(\operatorname{Map}(\mathbb F,E(L))\). Evaluating this formula
on another such object proves full faithfulness.

\begin{proof}[Proof of Proposition~\ref{six:failure}]
Set \(M=r_\sharp\mathbf1\) and \(N=r_!\mathbf1\).
At the identity point of \(k\) both realize to the image of
\(P_{\mathrm{fin}}(I)\) for the infinite set \(I=\mathbb P^1(k)\).
The point maps \(\mathbf1\to M\) realize to its singleton
generators.

Suppose \(r_!\simeq r_*\). By the two projection formulas
the functors \(T=(-)\otimes M\) and \(U=(-)\otimes N\)
identify with \(r_\sharp r^*\) and \(r_*r^*\), respectively.
We would have \(T\dashv U\). Write \(\eta,\epsilon\) for
its unit and counit. The triangle identity gives
\[
 M\xrightarrow{T(\eta_{\mathbf1})}M\otimes N\otimes M
 \xrightarrow{\epsilon_M}M,
\qquad \epsilon_M\circ T(\eta_{\mathbf1})\simeq \mathrm{id}_M .
\]
After realization \(\eta_{\mathbf1}\) selects a finite
subset \(C\subset I\times I\). By naturality of \(\epsilon\)
for each point map \(x:\mathbf1\to M\), the image of a
singleton \((x,y,z)\) under \(\epsilon_M\) is contained in
\(\{x\}\). Hence the composite on every singleton is contained
in the finite first projection of \(C\). It cannot be the
identity on \(I\). This contradiction proves the proposition.
\end{proof}

In particular the identity of \(\mathbf1_{\mathbb P^1_k}\)
has no lift in \eqref{six:lift} for this example. A geometric
localization satisfying proper agreement must change the
answer to that lifting problem.

\section{Proper agreement and reduction to the projective line}\label{proper:intrinsic}
Fix a system \(D_!\) as in Definition~\ref{six:system}.
A further compatible reflection \(L_S:D_!(S)\to E(S)\)
is monoidal and commutes with pullbacks, smooth \(p_\sharp\)
and finite direct images, hence with every \(p_!\).
We use a superscript \(E\) on operations when needed.

For a separated finite type \(p:X\to S\), the diagonal
\(\delta:X\to X\times_S X\) is finite. Its adjunction unit gives
\begin{equation}\label{proper:rho}
 \rho_A:p^*p_!A\simeq(d_2)_!d_1^*A
 \longrightarrow(d_2)_!\delta_*\delta^*d_1^*A\simeq A ,
\end{equation}
where \(d_1,d_2\) are the projections. Its adjoint is
\(c_p(A):p_!A\to p_*A\). Write
\[
 N_p=p_!\mathbf1_X,\qquad
 \nu_p=c_p(\mathbf1_X):N_p\longrightarrow p_*\mathbf1_X .
\]
We say \(p\) satisfies \emph{proper agreement} if \(c_p\) is
an equivalence. This condition makes sense for any separated
map of finite type. For the diagonal construction see also
\cite[Proposition 6.11]{scholze} and
\cite[Construction 2.3.6]{zavyalov}. Here the derived diagonal
need not be a monomorphism. We use its finiteness directly.

\begin{definition}\label{proper:def}
A system \(E\) is a compatible localization of \(\mathrm{CatSH}\) such
that for every proper \(p:X\to S\) the intrinsic map
\[
 \nu_p^E=c_p^E(\mathbf1_X^E):
 p_!^E\mathbf1_X^E\longrightarrow p_*^E\mathbf1_X^E
\]
is an equivalence. Both the right adjoint and the comparison
are formed in \(E\). Equivalently, \(E\) is a system \(D_!\)
with proper agreement for every proper morphism.
\end{definition}
The equivalence in the definition is the following consequence
of Theorem~\ref{six:unitcriterion}.
\begin{lemma}\label{proper:test}
Proper agreement is equivalent to invertibility of \(\nu_p\).
It suffices that some \(w:\mathbf1_S\to N_p\) make
\(a=\rho_{\mathbf1_X}p^*w\) an automorphism of \(\mathbf1_X\).
The condition persists under any base change and further
compatible reflection. It is local on the target for open covers.
\end{lemma}
\begin{proof}
If \(\nu_p\) is invertible take
\(w=\nu_p^{-1}\eta_{\mathbf1_S}\), where \(\eta\) is the unit
of \(p^*\dashv p_*\). This gives \(a=\mathrm{id}\).
If \(a\) is merely invertible set \(\lambda=p_!(a^{-1})w\).
Naturality gives \(\rho_{\mathbf1_X}p^*\lambda=\mathrm{id}\).

Theorem~\ref{six:unitcriterion} applies to this normalized
lift. In particular the condition persists under base change and
compatible reflection. Conversely agreement implies invertibility
on the unit. Finally ordinary direct image commutes with open
restriction by smooth base change, so the test is local on
the target.
\end{proof}

\begin{proposition}\label{proper:local}
Let \(E\) here denote any compatible further reflection of \(D_!\),
before requiring proper agreement.
Inverting the existing arrow \(\nu_p\) by a compatible
localization suffices for proper agreement in \(E\). More exactly,
\(L_S\nu_p\) is invertible if and only if both of the following hold.
\begin{enumerate}
\item There is proper agreement for \(p\) in \(E\).
\item The comparison \(L_Sp_*\mathbf1_X\to p_*^E\mathbf1_X^E\)
is invertible.
\end{enumerate}
\end{proposition}
\begin{proof}
Let \(\beta\) be the pullback mate in the second condition.
The triangle and the unit identity are
\[
 \nu_p^E=\beta\circ L_S\nu_p,\qquad
 \beta\circ L_S\eta_{\mathbf1_S}=\eta^E_{\mathbf1_S^E}.
\]
Indeed the two maps in the first identity have the same adjoint
by \eqref{proper:rho}. The second identity is the defining property
of the mate. If \(L_S\nu_p\) is invertible put
\[
 \lambda_E=(L_S\nu_p)^{-1}L_S\eta_{\mathbf1_S}.
\]
Then \(\nu_p^E\lambda_E=\eta^E_{\mathbf1_S^E}\).
Lemma~\ref{proper:test} gives the first condition, and the triangle
now gives the second. The converse follows from the triangle.
\end{proof}

In particular one can impose the arrows \(\nu_p\) for all
proper \(p\) by closing them under tensors, pullbacks, smooth
pushforwards and finite direct images as in Theorem~\ref{six:least}.
This is a set-sized presentation with the universe convention
of Theorem~\ref{six:least}. This stronger universal property
does not assert that a least system satisfying only
Definition~\ref{proper:def} exists.

For smooth separated \(p\), put \(M_p=p_\sharp\mathbf1_X\).
Then \(p_*\mathbf1_X=[M_p,\mathbf1_S]_{\mathrm r}\) by
adjunction and the smooth projection formula. For
\(P=\mathbb P^1_{\mathbb Z}\) the arrow \(\nu_p\) is thus the
transpose of the explicit pairing
\begin{equation}\label{proper:pair}
 \Pi(P,-[\Omega_p])\otimes\Pi(P)\longrightarrow\mathbf1 .
\end{equation}
Its span has support the diagonal, with cotangent class
\(-[\Omega_p]\). Apply the smooth adjunction to \eqref{proper:rho}
and use finite section cancellation to see this description.

\begin{remark}
There is an exact criterion for a given reflection using
only arrows of its source, at the price of allowing a choice of
diagram. Range over cospans \(N_p\xrightarrow{t}A
\xleftarrow{u}\mathbf1_S\). Form the pushout
\[
 H=\mathbf1_X\amalg_{p^*N_p}p^*A
 \quad\text{using }\rho_{\mathbf1_X},p^*t,\qquad
 \gamma:\mathbf1_X\xrightarrow{p^*u}p^*A\to H .
\]
There is proper agreement in \(E\) exactly when \(L\) inverts
\(t\) and \(\gamma\) for at least one such cospan. Indeed if
\(Lt\) is invertible, \(LH\simeq\mathbf1_X^E\) and \(L\gamma\)
becomes the endomorphism of Lemma~\ref{proper:test} for
\(w=(Lt)^{-1}Lu\). Conversely take \(A\) to be the fully faithful
image of \(L_SN_p\), \(t\) the localization unit, and \(u\)
adjoint to the normalized lift in \(E\). This is a disjunction
of tests. Inverting all these arrows simultaneously would impose
a different condition.
\end{remark}

\subsection{Reduction to the projective line}\label{proper:reduction}

\begin{theorem}\label{proper:main}
Suppose that the coefficient categories are stable. Then all
proper morphisms satisfy proper agreement if and only if the
single arrow
\[
 \nu_\pi:\Pi_{\mathbb Z}(\mathbb P^1,-[\Omega_\pi])
 \longrightarrow \pi_*\mathbf1_{\mathbb P^1},\qquad
 \pi:\mathbb P^1_{\mathbb Z}\longrightarrow\operatorname{Spec}\mathbb Z,
\]
is invertible in the system under consideration. In a general
\(D_!\) an exact criterion is this arrow together with the
maps \eqref{proper:cube} for the two families below, computed in
that system.
\end{theorem}

We first explain the finite diagrams used in the proof. Fix a
proper \(p:X\to S\) and a finite open cover \(U_i\) of \(X\)
indexed by a nonempty finite set \(I\). Suppose we have proper
\(q_i:Y_i\to X\) which are isomorphisms over \(U_i\). For
\(J\subseteq I\) let \(q_J:Y_J\to X\) be their fiber product
over \(X\), taking \(q_\varnothing=\mathrm{id}_X\). Set
\[
 A_J=(q_J)_*\mathbf1_{Y_J}.
\]
The inclusion maps of the cube are the ordinary adjunction units
for projections between these fiber products, followed by direct
image. We test the map
\begin{equation}\label{proper:cube}
 p_!\mathbf1_X\longrightarrow
 \lim_{\varnothing\ne J\subseteq I}p_! A_J .
\end{equation}
In particular the maps in the diagram need no chosen sections of
a direct image comparison.

\begin{lemma}\label{proper:cubelemma}
Assume that \(q_i\) and \(pq_i\) satisfy proper agreement for
each \(i\). Then \eqref{proper:cube} is invertible if and only if \(p\)
satisfies proper agreement. It is automatically invertible if
\(p_!\) preserves finite limits.
\end{lemma}
\begin{proof}
The cube \(A_J\) is Cartesian. Indeed open restriction preserves
limits by the smooth adjunction and commutes with ordinary direct
image. Over \(U_i\) all arrows in direction \(i\) are equivalences,
which makes that cube Cartesian. Open descent proves the assertion.
Consequently \(p_* A_J\) is Cartesian.

For nonempty \(J\), both \(q_J\) and \(pq_J\) satisfy proper
agreement. Choose \(i\in J\) and factor through \(Y_i\), using
base change and composition. By compatibility of the comparisons
with composition Proposition~\ref{six:compare},
\[
 c_{pq_J}(\mathbf1)=
 c_p(A_J)\circ p_!(c_{q_J}(\mathbf1)).
\]
Thus \(c_p(A_J)\) is invertible for all nonempty \(J\).
Naturality identifies \eqref{proper:cube} with \(\nu_p\) after passing
to the limit of those equivalences. Apply Lemma~\ref{proper:test}.
The last assertion follows from the original Cartesian cube.
\end{proof}

\subsection{Two modifications of projective space}

Suppose \(\nu_\pi\) is invertible. All projective line bundles
of vector bundles satisfy proper agreement by base change and
open descent. Assume inductively the result for projective spaces
of dimension smaller than \(n\), where \(n\geq2\).
Take \(X=\mathbb P^n_{\mathbb Z}\), using the convention of lines
in \(V=\mathcal O^{n+1}\). For each of two disjoint coordinate
sections \(a,b\), use the incidence scheme
\[
 Y_a=\{(\ell,L)\in \mathbb P(V)\times\mathbb P(V/a)
                  \mid \ell\subseteq \operatorname{pr}_a^{-1}L\}.
\]
Here \(a\subset V\) is the coordinate line. This is a projective
line bundle over \(\mathbb P(V/a)\). The first projection \(q_a\)
is an isomorphism away from \(a\), and factors through a closed
immersion followed by a projective \((n-1)\)-space projection.
Thus \(q_a\) and \(pq_a\) satisfy proper agreement, and likewise
for \(b\). The two complementary opens cover \(X\). This gives
the first family of \eqref{proper:cube}, one square for each \(n\geq2\).
The corner indexed by both centers needs no separate calculation,
since \(Y_a\times_X Y_b\to Y_a\) is the base change of \(q_b\).

By Lemma~\ref{proper:cubelemma} the induction proceeds whenever these
squares remain Cartesian after \(p_!\). Base change then gives
the same result on all bases. In particular every composite of
a finite map and a projective space projection satisfies proper
agreement.

\subsection{Proper derived schemes}

We give the construction of the second family. Its purpose is
to use the ordinary form of Chow's lemma while keeping the derived
structure on the selected open.

\begin{lemma}\label{proper:modification}
Let \(p:X\to S\) be proper with \(S\) derived affine. For every
nonempty affine open \(U\subseteq X\) there is a map
\(q:Y\to X\) which is an isomorphism above \(U\), such that
both \(q\) and \(pq\) factor as a finite map followed by a
projective space projection.
\end{lemma}
\begin{proof}
Use a subscript \(0\) for classical truncation. Take the
scheme-theoretic closure of \(U_0\) in \(X_0\). It is proper
over \(S_0\) and \(U_0\) is a quasi-compact dense
quasi-projective open in it. The refined Chow lemma
\cite[Corollary 2.6]{conrad} gives a projective modification of
this closure which is unchanged over \(U_0\) and quasi-projective
over \(S_0\). Since it is proper over \(S_0\), its open immersion
into a projective scheme over \(S_0\) is also closed.
Call the modification \(Z\). As \(S_0\) is affine, choose a
closed embedding \(Z\hookrightarrow\mathbb P^m_{S_0}\).
Thus \(Z\) embeds as a closed subscheme of
\(X_0\times_{S_0}\mathbb P^m_{S_0}\) by the graph, and its
projection to projective space is a closed immersion.

Lift the resulting \(U_0\to\mathbb P^m_{S_0}\) to
\(U\to\mathbb P^m_S\). On an affine the corresponding invertible
module lifts from \(\pi_0\) to the animated ring, by the
classification of finite projective modules on components.
Lift the generating sections. Surjectivity of the resulting
map onto the line is detected on \(\pi_0\). Write
\(T=X\times_S\mathbb P^m_S\) and let \(j:U\to T\) be the graph
followed by the open inclusion of the ambient over \(U\).

The morphism \(j\) is affine. Indeed its graph in \(U\times_S T\)
is closed since \(T\) is separated over \(S\), and
\(U\times_S T\to T\) is affine. In quasi-coherent algebras
on \(T\) put
\[
 B=j_*\mathcal O_U,\qquad
 H=\operatorname{im}(\pi_0\mathcal O_T\to\pi_0 B),\qquad
 C=B\times_{\pi_0 B}H .
\]
We view the two discrete algebras on \(T\) via its truncation.
Since \(j\) is affine, \(B\) is connective. The projection to
\(\pi_0 B\) is surjective on components, so \(C\) is connective
with \(\pi_0 C=H\). On the ambient above \(U\) the graph is
a closed immersion, hence affine, and the construction recovers
its own algebra. Therefore \(Y=\operatorname{Spec}_T C\)
agrees with \(U\) there.

The truncation of \(Y\to T\) is a closed immersion. Its support
lies in the topological closure of the graph of \(U_0\), since
the direct image vanishes away from that closure. This support
therefore lies in \(Z\). The projection of \(Y_0\) to
\(\mathbb P^m_{S_0}\) is proper as \(X_0\) is proper, and
has finite fibers since \(Z\) embeds into projective space.
A proper quasi-finite map is finite \cite[Tag 02LS]{stacks}.
Thus \(Y\to T\) and \(Y\to\mathbb P^m_S\) are both finite in
our convention. Their projections give the two factorizations.
\end{proof}

\begin{proof}[Proof of Theorem~\ref{proper:main}]
Necessity follows from Lemmas~\ref{proper:test} and~\ref{proper:cubelemma}.
Conversely, the projective space induction gives the first step.
Work on affine opens of the target of a proper morphism. Take
a finite affine open cover of its source and apply
Lemma~\ref{proper:modification} for each member. The resulting cubes
are the second family in the statement. The lemma supplies the
two proper agreements needed for Lemma~\ref{proper:cubelemma}, proving
the result. An empty source is immediate. In stable categories
a colimit-preserving functor preserves finite limits, so no
extra cube conditions are needed.
\end{proof}

The maps \eqref{proper:cube} in this theorem are computed internally.
Finite limits in a new localization can change. The theorem does
not identify their images under an arbitrary reflection with
the corresponding new limits.

\clearpage
\part{The six-functor formalism for non-\texorpdfstring{\(\mathbb A^1\)}{A1}-invariant motivic spectra}
\section{The projective line formula and the six operations}\label{ms:line}

Let \(p:P=\mathbb P^1_S\to S\), and put
\(M=\Pi_S(P)\), \(N=\Pi_S(P,-[\Omega_p])\).
The coordinate at the origin frames the span
\(P\xleftarrow{0}S\xrightarrow{\mathrm{id}}S\) with target
twist one. Write \(z_0\) for this transfer and \(\epsilon\)
for the structure graph. The projective line formula is the
inversion, with all tensor translates, of
\begin{equation}\label{ms:b}
 b_S=(\epsilon,z_0):M\longrightarrow\mathbf 1_S\oplus T_S .
\end{equation}
Let \(\mu_S\) be the resulting monoidal localization of
\(\mathrm{PCatSH}(S)\). It exists by inverting translates by the
generators of Theorem~\ref{thm:compact} on both sides. Separate
colimit preservation then gives all translates. Pullback and
smooth pushforward descend by the smooth projection formulas,
since \(b_S\) comes from \(\operatorname{Spec}\mathbb Z\).

\begin{theorem}[The six-functor formalism on \(\mathrm{MS}\)]\label{ms:quotient}
The projective line localization of \(\mathrm{PCatSH}\) is a
stable system with proper agreement. It commutes with finite
direct image and satisfies \eqref{six:exchange} and \eqref{six:zero}.
The graph functor identifies this system, as a monoidal coefficient
system, with \(\mathrm{MS}\). There are canonical monoidal reflections
\[
 \mathrm{PCatSH}(S)\xrightarrow{L_S^0}\mathrm{CatSH}(S)
       \xrightarrow{\Theta_S^0}\mathrm{MS}(S).
\]
The essential image of the right adjoint of the composite
\(\Theta_S=\Theta_S^0 L_S^0\) consists precisely of objects
satisfying the projective bundle formula for \(\mathbb P^1\)
in Definition~\ref{def:full-line}.

In particular, there is a full six-functor formalism on
\(\mathrm{MS}\). It has \(u^*\dashv u_*\) for every morphism,
\(u_!\dashv u^!\) for every finite-type morphism, and the tensor
product and internal Hom. These operations satisfy the derived
base change and projection formulas of Theorem~\ref{six:main}.
For every proper \(u\) the canonical comparison
\(u_!\to u_*\) is an equivalence.
\end{theorem}

The proof has two stages. In this section we establish the
assertions about operations directly in the projective line
localization. The identification with \(\mathrm{MS}\) occupies
Sections~\ref{ms:blowups}--\ref{ms:identification}. It is completed
by transporting the operations along the graph equivalence.
Throughout the first stage \(p_!\) for a smooth map initially
denotes \(p_\sharp(-\otimes\operatorname{Th}(-[\Omega_p]))\).

\subsection{The reduced origin before group completion}

Take the cofiber in the original pointed category and write
\[
 \widetilde P_S=\operatorname{cofib}
  \bigl(\mathbf1_S\xrightarrow{\infty}\Pi_S(\mathbb P^1_S)\bigr),
 \qquad e_S:\widetilde P_S\longrightarrow T_S .
\]
The empty restriction of \(z_0\) at infinity supplies the specified
nullhomotopy defining \(e_S\). The subscript distinguishes this
origin from the finite projection maps \(e_f\) of
Section~\ref{six:intro}. Inverting a map throughout this section
means inverting its tensor translates on both sides.

\begin{definition}\label{def:full-line}
An object \(E\in\mathrm{PCatSH}(S)\) satisfies the
\emph{projective bundle formula for the projective line} if
for every \(W\in\mathrm{PCatSH}(S)\) the map
\begin{equation}\label{eq:full-line}
\begin{split}
 \operatorname{Map}(W,E)\times\operatorname{Map}(W\otimes T_S,E)
 &\longrightarrow \operatorname{Map}(W\otimes M,E),\\
 (a,b)&\longmapsto a(1\otimes\epsilon)+b(1\otimes z_0)
\end{split}
\end{equation}
is an equivalence. Here \(M=\Pi_S(\mathbb P^1_S)\) as above.
\end{definition}

It suffices to use the canonical compact generators of
Theorem~\ref{thm:compact} for \(W\), since the two functors of
\(W\) take colimits to limits. Equivalently one may use integer
twists of smooth affine tests and require an equivalence of
\emph{mapping categorical spectra}. The categorical factor matters
before group completion, as Example~\ref{ex:cells} illustrates.
The maps \(b_S,e_S\) come from the symmetric geometric factor, so
the test includes all two-sided translates.

\begin{theorem}[The projective line forces additive inverses]
\label{ms:stability}
Every object satisfying \eqref{eq:full-line} is grouplike.
There are natural monoidal equivalences
\begin{equation}\label{eq:unstable-origin}
 \mathrm{PCatSH}(S)[e_S^{-1}]
 \simeq \mathrm{PCatSH}(S)[b_S^{-1}]
 \simeq \mathrm{PCatSH}(S)^{\mathrm{gp}}[e_S^{-1}].
\end{equation}
In the last category the origin is the group completion of the
displayed reduced map. These localizations are stable.
\end{theorem}
\begin{proof}
A monoidal reflective localization of our semiadditive category
is semiadditive. Indeed local objects are closed under finite
products, which in the source are also finite coproducts, and
the zero object is local. In any such localization inverting
\(b_S\), take cofibers of the sections at infinity on its source
and of the first summand on its target. This inverts \(e_S\).
The converse requires an argument since a retraction in a
semiadditive category need not give a direct sum decomposition.

Work in a monoidal reflection in which \(e_S\) is invertible.
Use the same letters for the images of objects and arrows.
Translation \(t:x\mapsto x-1\) fixes infinity. Its action
\(\widetilde t\) on \(\widetilde P_S\) satisfies
\[
 e_S\widetilde t=u e_S,\qquad
 u=e_S\widetilde t e_S^{-1}\in\operatorname{Aut}(T_S).
\]
Let \(U_i=\mathbb P^1_S\setminus\{i\}\) for \(i=0,1\), with
both opens pointed at infinity. Write \(\widetilde\Pi(V)\)
for the cofiber of that section on a pointed open \(V\).
The restriction of \(e_S\) to \(\widetilde\Pi(U_0)\) is pointedly
null by the empty support, including the chosen trivialization
at infinity. The same holds for \(e_S\widetilde t\) on
\(\widetilde\Pi(U_1)\), hence for \(e_S\) there since \(u\)
is invertible.

Pointed Zariski descent presents \(\widetilde P_S\) as the
pushout of the two pointed opens over their pointed intersection.
Collapsing both opens gives
\[
 \operatorname{cofib}\bigl(
 \widetilde\Pi(U_0)\oplus\widetilde\Pi(U_1)
      \longrightarrow\widetilde P_S\bigr)
 \simeq \Sigma\widetilde\Pi(U_0\cap U_1).
\]
This is the pushout of the two zero objects over the intersection,
by associativity of pushouts. The two nullhomotopies therefore
factor \(e_S\) through this suspension. Composing the first map
of the factorization with \(e_S^{-1}\) exhibits \(T_S\) as a
retract of the suspension.

In a pointed semiadditive category the identity of a suspension
has an additive inverse. On components of maps out of a suspension,
addition and loop concatenation have the same unit and satisfy
interchange, so they coincide. Retracting gives an additive inverse
of \(\operatorname{id}_{T_S}\). Tensoring by the inverse twist
then gives an additive inverse of the identity of the unit, and
tensoring once more gives such an inverse for every identity.
Precomposition supplies inverses on the components of every
mapping space. For the localization \(L\) with fully faithful
right adjoint \(i\), the equivalence
\[
 \operatorname{Map}(W,iE')\simeq\operatorname{Map}(LW,E')
\]
respects addition. Hence every local object in the original
category is grouplike. In particular this holds for all objects
of Definition~\ref{def:full-line}, since that condition is precisely
locality for \(b_S\).

By Proposition~\ref{prop:group-completion} the reflection now
factors through a stable symmetric monoidal category. Its local
equivalences there are closed under all shifts by tensoring with
shifts of the unit. This makes the quotient stable. In it the
retraction at infinity splits \(M\) as
\(\mathbf1_S\oplus\widetilde P_S\), using the projection
\(\epsilon\) and the cofiber map. Under this splitting \(b_S\)
is \(\operatorname{id}\oplus e_S\). This proves the converse and
all the equivalences in \eqref{eq:unstable-origin} by the universal
properties. Each construction is compatible with pullback.
\end{proof}

We write \(\widetilde P=g_S\widetilde P_S\) and \(e=g_Se_S\)
in the grouplike category. Hence \(\mu_S=Q_Sg_S\), where

\[
 Q_S:\mathrm{PCatSH}(S)^{\mathrm{gp}}\longrightarrow
      \mathrm{PCatSH}(S)^{\mathrm{gp}}[e^{-1}]
\]
is symmetric monoidal localization. Group completion commutes
with the operations in Theorem~\ref{ms:quotient} that are
defined before localization and preserve colimits, by extension
of scalars from categorical spectra to spectra. From now on
we use the same notation for geometric objects in the spectral
Nisnevich category and their images when the category is clear.
On grouplike objects we identify \(\mu_S\) with \(Q_S\).
For an additive Nisnevich sheaf of spectra \(A\) on twisted tests,
the local condition reads
\begin{equation}\label{ms:pbf}
 A(X,a)\oplus A(X,a+1)
 \xrightarrow{\,(\epsilon^*,z_0^*)\,}
 A(X\times_S P,a),\qquad a\in\mathbb Z ,
\end{equation}
where the arrow must be an equivalence for every smooth test
\(X/S\). Indeed integer translates and their shifts generate by
Proposition~\ref{prop:group-completion}. The same conclusion for
arbitrary twists follows also from local triviality in \(K\)-theory.

\subsection{A splitting at a point}

There is a map \(w:\mathbf 1_S\to\mu_S N\) splitting the point
transfer \(e_0:\mu_S N\to\mathbf 1_S\) with conormal framing.
We recall the calculation to avoid assuming any exchange with
finite direct image. The fiber of \(\epsilon\) identifies with
\(T_S\) via \(z_0\). Projective linear changes of variable act
on this fiber. The group of components of automorphisms of an
invertible object is abelian. The commutator of \(x\mapsto ux\)
and \(x\mapsto1/x\) therefore acts trivially on the fiber.
It is scaling by \(u^2\). Pulling back \(z_0\) by this scaling
changes its framing by \(u^2\) or its inverse. Hence the Thom
automorphism of a square unit is homotopic to the identity,
also over the overlap of the two standard charts.

The frames \(dx,-d(1/x)\) of \(\Omega_p\) differ by \(x^{-2}\).
Choosing the resulting homotopy on the overlap gives by descent
\(\operatorname{Th}_P(-[\Omega_p])\simeq p^*T_S^{-1}\), agreeing
with the coordinate frame near zero. Consequently
\[
 \mu_S N\simeq \mu_S M\otimes T_S^{-1},\qquad
 e_0=z_0\otimes T_S^{-1}.
\]
For the second identification one uses the natural point transfer
\(p_\sharp F\to z^*F\otimes T_S\), where \(z:S\to P\) is the
zero section. On a smooth test \(Y/P\) it is the span supported
on \(Y\times_P S\) with that same scheme as label. Pulling this
span back to the support of any correspondence over \(P\) proves
naturality by derived base change. Both functors descend, so it
can be applied to the equivalence of Thom objects just constructed.
The inverse of \eqref{ms:b} on the \(T_S\)-summand now supplies \(w\).

\subsection{Finite direct images}

Let \(f:X\to S\) be finite. For \(F\) in the spectral theory over
\(X\) write \(D(F)=\mu_S f_*F\). For an unlocalized factor \(K\) over \(S\)
there are associative natural projection maps
\[
 D(F)\otimes\mu_S K\longrightarrow D(F\otimes f^*K).
\]
They are invertible for \(K=\mathbf 1,T_S\) by tensor
invertibility. We show the same for \(K=M\), using two
presentations of the diagonal.
For a smooth \(W/S\) write \(D_W=D(F\otimes f^*\Pi_S(W))\).
Let \(\Delta:N\to N\otimes M\) be the diagonal graph and
\(e_\Delta:M\otimes N\to\mathbf 1\) the diagonal transfer, with conormal
from the second coordinate. A reverse map to
\(c:D(F)\otimes\mu_S M\to D_P\) is the composite
\[
\begin{aligned}
 D_P &\xrightarrow{\,1\otimes(\mu_S\Delta)w\,}
 D_P\otimes\mu_S N\otimes\mu_S M\\
 &\longrightarrow D(F\otimes f^*(M\otimes N))\otimes\mu_S M
 \xrightarrow{\,D(1\otimes f^*e_\Delta)\otimes 1\,}D(F)\otimes\mu_S M .
\end{aligned}
\]
Call this \(r\). Only unlocalized factors pass through \(f_*\). The splitting \(w\) is used only after applying \(\mu_S\).

For \(g:W\to P\), let
\(k_g:\Pi_S(W)\otimes N\to\Pi_S(W)\)
be the transfer along the graph \(u=g(y)\) in \(W\times P\)
with label \(y\in W\). Its conormal \(g^*\Omega_p\) supplies
the required framing. Define \(d_g\) on \(D_W\) by inserting
\(w\), using the projection map for \(N\), then applying
\(D(1\otimes f^*k_g)\).
Denote by \(d_g^0\) the same operation on \(\mu_S\Pi_S(W)\)
without \(D\) or \(F\). Then
\[
 cr=d_{\mathrm{id}_P},\qquad rc=1\otimes d^0_{\mathrm{id}_P}.
\]
Indeed in the first composite the retained coordinate \(u\)
equals \(y\) on the diagonal. In the second, naturality for \(e_\Delta\)
allows the cut on the external factors. These equalities use
the same conormal frame in the two cuts.

The constant map \(g=0\) gives the identity by \(e_0w=1\) and
naturality of the projection map for \(e_0\).
For a family \(h:W\times P\to P\) and a parameter
\(t:S\to P\), insert its graph by the projection map
\(D_W\otimes\mu_S M\to D_{W\times P}\), apply \(d_h\), and
forget the parameter. This gives \(d_{h(-,t)}\) by pullback
of the graph of \(h\), and similarly for \(d^0\).
Consequently the operations at \(0\) and \(1\) agree. The two parameter graphs \(S\to P\) agree after \(\mu_S\)
since both have components \((1,0)\) for the formula using infinity.
On an affine chart with coordinate \(x\), the opens where \(x\)
or \(1+x\) is a unit cover. The formulas \(s x\) and
\(s(1+x)-1\), respectively, then extend in \(s\) to projective
lines and join the inclusion to constants. Those constants can
be joined to zero by projective lines, also on the reciprocal
chart. The operations for open subobjects of \(P\) are natural
under their inclusions by pullback of the graph. They are
equivalences on this cover and all intersections. Open descent
on the label gives the equivalences globally, as \(f_*\) already
preserves colimits in the Nisnevich theory (Section~\ref{six:foundations}).
This proves \(c\) invertible.

Apply naturality to \(b_S\). In the resulting commutative
square the two horizontal projection maps are invertible by
the calculation for \(M\) and additivity for
\(\mathbf1_S\oplus T_S\). The left vertical map is
\(D(F)\otimes\mu_S b_S\). Thus the right vertical map
\(\mu_S f_*(F\otimes b_X)\) is invertible for every \(F\). By colimits and
saturation \(f_*\) descends. The descended adjunction with
\(f^*\) identifies it with the intrinsic finite direct image.

\subsection{Exchange and the zero section}

Let \(\pi_S:\mathbb A^1_S\to S\) be the projection and
\(s:S\to\mathbb A^1_S\) its zero. For finite \(f:X\to S\)
write \(f_1\) for its base change to the affine line. To verify
\eqref{six:exchange} and \eqref{six:zero} we prove invertibility
of the following exchange and section maps.
\begin{equation}\label{ms:two}
 (\pi_S)_\sharp(f_1)_*\longrightarrow f_*(\pi_X)_\sharp,
 \qquad
 (\pi_S)_!s_*\mathbf 1_S\longrightarrow\mathbf 1_S .
\end{equation}

First construct an adjunction \(p^*\dashv p_!\) for the projective
line directly. On a smooth twisted test \((g:Y\to P,\xi)\) the
map \(p^*p_!\to\mathrm{id}\) is the transfer
\[
 Y\times_S P\xleftarrow{\,(\mathrm{id},g)\,}Y
 \xrightarrow{\mathrm{id}}Y .
\]
The source twist is \(\xi-g^*[\Omega_p]\) pulled back from \(Y\).
The graph has conormal \(g^*\Omega_p\). Base change of the graph
to the support of a span over \(P\) identifies the two composite
transfers with their transitivity paths. Thus this defines a
natural transformation \(\rho\) by colimits and localization.
For the latter assertion both the source and target functors
carry local equivalences to equivalences after reflection.
It commutes with change of base. The proposed unit is
\(w\otimes\mathrm{id}:B\to N\otimes B\simeq p_!p^*B\).

The graph transfer commutes with tensoring by pullbacks from the
base. This is the exterior product of its defining span with the
identity span on the new factor. Both triangle composites are
equivalences. The first is multiplication by \(a=\rho_{\mathbf 1_P}p^*w\).
At zero it is the identity by \(e_0w=1\).
Over either chart, after base change to that chart, compare the
tautological section to zero via the section at \(1\). Two sections
lying in the same affine chart have equal graphs in the homotopy
category by the projective line formula at the omitted point.
More explicitly, for a chart \(j:U\to P\), pull \(a\) back
to \(P_U\) along \(P_U\to P\). Under
\((p_U)_\sharp\dashv p_U^*\) the resulting endomorphism
corresponds to a map \(\Pi_U(P_U)\to\mathbf1_U\).
Precomposing with the graph of the section defined by \(j\)
gives \(j^*a\), whereas the zero section gives the identity.
Thus \(a\) is invertible on both charts and hence on \(P\).

For the second triangle evaluate on \((Y,\xi)\) as above.
Inserting \(w\) introduces a new coordinate \(u\in P\).
Applying \(p_!\rho\) cuts out \(u=g(y)\) and keeps \(y\), with
final twist \(\xi-g^*[\Omega_p]\). With the conormal taken in
the \(u\)-coordinate this is smooth pushforward from \(Y\) of
multiplication by \(g^*a\) on that twist, by the smooth projection
formula. Interchanging the two coordinates of the diagonal
changes the conormal identification by \(-1\), an invertible
change of framing on the retained \(Y\). Hence this composite is
invertible as well. These tests and their shifts generate, and
the functors in this triangle preserve colimits. On mapping
spaces the two proposed adjunction maps therefore have both
composites invertible. In particular \(\rho\) exhibits \(p_!\)
as right adjoint to \(p^*\).

Write \(f_P:P_X\to P\) for the base change of \(f\).
The smooth base change equivalence \(f^*p_!\simeq(p_X)_! f_P^*\)
respects this counit, since the graph transfer pulls back.
Consequently its mate
\[
 p_!(f_P)_*\longrightarrow f_*(p_X)_!
\]
is an equivalence. Indeed under the new adjunctions it identifies
the two right adjoints of the same composite pullback. This is the
twisted exchange map, as is also seen by taking its \(f^*\)-adjoint
and applying the counit of \(f_P^*\dashv(f_P)_*\).
Exchange for open immersions already holds by Lemma~\ref{six:etale}.
Factoring the affine line through the projective line now gives
the first test in \eqref{ms:two}, since an invertible cotangent twist
passes through a finite direct image.

For the second test, write \(z:S\to P\) for the zero section.
The canonical map \(p_!z_*\mathbf 1_S\to\mathbf 1_S\) composed
with \(p_!\) of the adjunction unit
\(\mathbf 1_P\to z_*\mathbf 1_S\) is \(e_0\), by the defining
transfer of Section~\ref{six:squares}. It is therefore split surjective
in the homotopy category. Its source is equivalent to
\(p_*z_*\mathbf 1_S\simeq\mathbf 1_S\). Since endomorphisms of
the tensor unit commute on components, this split epimorphism is
invertible. Restriction to the open affine chart gives exactly the
second test by pasting. More explicitly, extension by zero of
\(s_*\mathbf 1_S\) on that chart is \(z_*\mathbf 1_S\), by open
exchange and empty restriction off the section.

This establishes both tests, and hence \(\mu_S\) factors through
\(\mathrm{CatSH}(S)\) by minimality. We can now apply Theorem~\ref{six:main}. The intrinsic diagonal
counit \eqref{six:evaluation} for \(p\) is the graph transfer just used,
by the formula for finite section cancellation applied to the
diagonal. Hence \(\nu_p\) is invertible. Stability and
Theorem~\ref{proper:main} give the assertion for all proper maps.
This proves proper agreement in the projective line localization.
It remains to identify this localization with \(\mathrm{MS}\).
The comparison will be completed in Section~\ref{ms:identification}.

\begin{corollary}\label{ms:further}
In a compatible localization of \(\mathrm{PCatSH}\), invertibility
of \(b_{\mathbb Z}\) alone implies stability and proper agreement,
as well as the exchange and zero-section conditions.
\end{corollary}
\begin{proof}
The reflection factors through \(\mu\) by pullback and
monoidality. This factorization is compatible with the three
operations of a compatible localization since they descend from
the same operations on \(\mathrm{PCatSH}\). The exchange and zero-section conditions
descend with their defining maps. The splitting \(w\) and the
invertibility of \(\rho_{\mathbf1_P}p^*w\) also descend.
Apply Theorem~\ref{ms:stability} and Theorem~\ref{proper:main}.
\end{proof}

\section{Elementary blowup excision from the projective line}\label{ms:blowups}

\begin{theorem}\label{ms:excision}
The reflection \(\mu_S\) inverts every elementary blowup map
\eqref{eq:excision}, with arbitrary twists and categorical
coefficients. Equivalently, each spectral sheaf satisfying
\eqref{ms:pbf} takes every elementary blowup square to a
pullback.
\end{theorem}

The argument uses a quadratic finite correspondence on the
blowup of the plane. Its virtual dimension supplies the twist
needed to use the inverse of the reduced origin transfer.
The calculation works integrally, including in characteristic two.

It suffices to prove the coordinate case over
\(S=\operatorname{Spec}\mathbb Z\). Indeed pullback to any
derived base preserves the square by its definition in
\eqref{eq:excision}. Tensoring with \(\Pi_S(U,\xi)\)
then inserts all smooth parameters and twists, and we may
tensor further with any coefficient. We work in the stable
quotient, omitting the reflection from the notation. For a
closed subscheme \(Z\subset X\) with both terms smooth over
the base, put
\[
 \Pi_S(X/Z)=\operatorname{cofib}(\Pi_S(Z)\to\Pi_S(X)).
\]
The desired assertion is the equivalence on these cofibers
induced by blowdown. We may check inverses and splittings in
the homotopy category.

\subsection{Splittings on the projective line}

Write \(P_{\mathrm{red}}\) for the fiber of
\(\epsilon:\Pi_S(P)\to\mathbf1_S\). In this section put
\[
 w_0:\mathbf1_S\longrightarrow\Pi_S(P,-1)
\]
equal to the inclusion of this fiber tensored with \(T_S^{-1}\),
after identifying the fiber with \(T_S\) by \(z_0\).
Thus \(w_0\) is defined with the constant twist \(-1\).
All the following calculations can be made over smooth parameters
and carried back to \(S\) by smooth pushforward.

\begin{lemma}\label{ms:action}
Translations in the affine coordinate act trivially on
\(P_{\mathrm{red}}\). The automorphism of the unit induced
by a square unit is homotopic to the identity.
\end{lemma}
\begin{proof}
Translation fixes infinity and induces the identity on its
conormal line. Thus it preserves the transfer at infinity, which
is an equivalence on the reduced summand. The second assertion
is the commutator calculation in the proof of
Theorem~\ref{ms:quotient}.
\end{proof}

In particular the transfer of the graph \(t=c\) of a regular
function, with coordinate \(t-c\), composed with \(w_0\) over
that parameter is the identity. In the reciprocal chart the
corresponding composite is an automorphism, since exchanging
the two coordinates acts invertibly on the reduced summand.

\begin{lemma}\label{ms:split}
For any line bundle with total space \(L\) on a smooth \(H/S\)
and complement \(L^\times\) of the zero section, both maps below
are split epimorphisms.
\[
 \Pi_S(\mathbb G_m)\longrightarrow \Pi_S(\mathbb A^1),\qquad
 \Pi_S(L^\times)\longrightarrow \Pi_S(L/H).
\]
\end{lemma}
\begin{proof}
Compactify \(L\) to its projective line bundle \(\overline L\)
with infinity section. On \(\Pi_S(\overline L)\) the projection and
transfer at infinity give an isomorphism
\[
 \Pi_S(\overline L)\longrightarrow
       \Pi_S(H)\oplus \Pi_S(H,[N^*_{\infty/\overline L}]).
\]
The transfer has this target twist by the conormal formula.
The assertion follows by trivializing the line on open charts of
\(H\) and applying \eqref{ms:b} over those charts. The inclusion
of \(L\) has zero second component. The projection \(L\to H\)
splits the zero section, so \(\Pi_S(L/H)\) is a summand of \(\Pi_S(L)\)
with zero projection. Its inclusion has zero composite to
\(\Pi_S(\overline L)\). By the Zariski cover by \(L\) and
\(\overline L\setminus H\) this inclusion lifts to \(\Pi_S(L^\times)\).
This proves the second assertion. For the trivial line the
remaining summand \(\Pi_S(S)\) also lifts. Use the section \(1\) of
\(\mathbb G_m\) and correct its difference from the zero section
through the already lifted reduced summand.
\end{proof}

\subsection{The blowup of the plane}

Let \(V=\mathbb A^2_S\) with coordinates \((a,b)\).
For this calculation we use \(M\) for a line bundle. Regard \(P\)
as the scheme of lines in the trivial plane, write \(L=\mathcal O(-1)\)
for the tautological subbundle and \(M=L^\vee\). The volume form on
the plane identifies its quotient by \(L\) with \(M\). The blowup
is the incidence scheme
\[
 B=\{(v,\ell)\in V\times P\mid v\in\ell\}
       =\operatorname{Tot}(L),\qquad
 D=P\subset B .
\]
Let \(\beta:B\to V\) be the blowdown and
\(V^\times=V\setminus 0_S=B\setminus D\). Write
\[
       Q_B=\Pi_S(B/D),\qquad Q_V=\Pi_S(V/0_S),\qquad
       \overline\beta:Q_B\longrightarrow Q_V
\]
and \(q_B,q_V\) for the quotient maps.

\paragraph{The quadratic correspondence.}

Over \(B\), let \(x\) be the tautological vector in the line
\(\ell\) and introduce another vector \(y\) in the same line.
Define \(W\) by the single equation
\[
                   y\otimes(y-x)=0\quad\text{in }\ell^{\otimes2}.
\]
In each trivialization this is a monic quadratic in one variable,
so \(W\to B\) is finite locally free of rank two and syntomic.
The composite \(q:W\to B\hookrightarrow V\times P\) is finite
quasi-smooth. Label \(W\) in \(B\) by \((\ell,y)\). The crucial
calculation is
\begin{equation}\label{ms:framing}
       [L_{W/(V\times P)}]=[M]-[M^{\otimes2}]-[L]\simeq-1
       \quad\text{on }W ,
\end{equation}
where all bundles on the right are pulled back from \(P\).
Indeed the ambient fiber coordinate \(y\) contributes \(M\),
its equation contributes \(-M^{\otimes2}\), and the conormal of
the incidence divisor is \(L\). Use the exact sequences
\[
 0\to L\to\mathcal O^2\to M\to0,\qquad
 0\to\mathcal O\to M^{\oplus2}\to M^{\otimes2}\to0
\]
to specify the path in \eqref{ms:framing}. Hence this span gives a map
\(\Pi_S(V\times P,-1)\to \Pi_S(B)\). Define
\begin{equation}\label{ms:candidate}
 u:\Pi_S(V)\xrightarrow{1\otimes w_0}\Pi_S(V\times P,-1)
             \xrightarrow{[W]}\Pi_S(B)\xrightarrow{q_B}Q_B .
\end{equation}
The essential point of the quadratic equation is that it provides
the missing twist for this map. The incidence divisor alone has
cotangent class \(-[L]\).

\begin{lemma}\label{ms:chart}
Choose the constant sign of the path in \eqref{ms:framing} as in the
proof below. On the principal open \(V_a=\{a\ne0\}\), the restriction
of \(u\) is the graph of the lift \(V_a\to B\), followed by \(q_B\).
Over \(V^\times\) there is an automorphism
\(\theta:\Pi_S(V^\times)\to \Pi_S(V^\times)\) such that
\[
 u|_{V^\times}=
       \bigl(\Pi_S(V^\times)\longrightarrow \Pi_S(B)\xrightarrow{q_B}Q_B\bigr)
                \circ\theta .
\]
\end{lemma}
\begin{proof}
Over \(V^\times\), the incidence scheme is the graph of the
direction \(v\mapsto[v]\) in \(V^\times\times P\). The two roots
\(0,x\) give disjoint sections, since \(x\) is a basis of the
tautological line there. The zero branch has label in \(D\) and
vanishes in the quotient. On the other branch the label is exactly
the lift of \(v\). Take \(\theta\) to be the insertion of \(w_0\)
followed by the transfer of this graph with its induced framing
and with label \(v\) in \(V^\times\).

We check the framing on \(V_a\). In the chart
\(\ell=(1,t)\), with the resulting basis of \(L\), the equations
and the surviving branch read
\[
          b-at=0,\qquad y(y-a)=0,\qquad t=b/a,\quad y=a .
\]
The two exact sequences specifying \eqref{ms:framing} use the ordered
basis \(((1,t),(0,1))\) and its tensor by the dual basis of the
line. The changes from the ordinary bases are elementary unipotent
matrices. Their classes in \(K_1\) vanish. Thus the path on this
chart is the coordinate path up to a constant sign from ordering
the summands.

Compare the conormal of the graph with generator \(t-b/a\) to
these equations. The first generator changes by \(-a\). In the
relative cotangent complex the second equation maps to \(a\,dy\),
so cancelling the resulting acyclic pair contributes the class
of \(a\) or its inverse. More explicitly the two-term complex has
the two equation generators in degree \(-1\), a basis \(dy\)
in degree zero, and differential \((0,a)\). It splits as the
first generator and the isomorphism with matrix \((a)\).
Consequently the discrepancy in \(K_1\) from the graph framing,
modulo the constant sign, is a square of a unit, allowing the
trivial square. This computes the full change of path up to
homotopy, using only one-dimensional changes of basis and elementary
matrices. Normalize the constant sign by the pullback of a loop
from \(S\). Lemma~\ref{ms:action} removes the square. The graph
transfer with coordinate \(t-b/a\) composed with \(w_0\) is the
identity by translation. This proves the first assertion.

On \(V_b=\{b\ne0\}\) use the reciprocal chart. There the graph
transfer in the standard framing is again invertible after
insertion of \(w_0\). Any change of the framing on this graph is a
loop on \(V_b\) and gives an automorphism of the output. Thus
\(\theta\) is locally an equivalence. The construction of \(\theta\)
uses the same branch on every open of \(V^\times\), and is natural
for open inclusions by base change of spans. Hence the two opens
and their intersection give a map of Zariski pushout diagrams
which is an equivalence term by term. This proves the global
assertion without having to trivialize the framing globally on
the punctured plane.
\end{proof}

\begin{proposition}\label{ms:plane}
The map \(\overline\beta\) is an equivalence.
\end{proposition}
\begin{proof}
Restrict \(u\) to the axis \(b=0\). On its punctured line it
agrees with the lift \(a\mapsto((a,0),[1:0])\) followed by \(q_B\).
The latter map exists on the whole axis. The first split
epimorphism of Lemma~\ref{ms:split} makes the two maps equal in the
homotopy category on the entire axis. At \(a=0\) the lifted
point lies in \(D\). Thus \(u|_{0_S}\) is null, and we can choose
\(\overline u:Q_V\to Q_B\) with \(\overline u q_V=u\).

On \(V_a\) we have \(\overline\beta u=q_V\) by Lemma~\ref{ms:chart}.
Since \(\Pi_S(V_a)\to \Pi_S(V)\) is the first split epimorphism of
Lemma~\ref{ms:split} tensored with \(\Pi_S(\mathbb A^1)\), this equality
holds on \(V\). The quotient \(q_V\) is a split epimorphism since
the structure map of \(V\) retracts the zero section. It follows that
\[
                        \overline\beta\,\overline u=1 .
\]
On the other hand \(\Pi_S(V^\times)\to Q_B\) is a split epimorphism
by the second part of Lemma~\ref{ms:split}, applied to \(L\) on \(P\).
Lemma~\ref{ms:chart} now shows that
\[
            \Pi_S(V^\times)\longrightarrow Q_V
                         \xrightarrow{\overline u}Q_B
\]
is a split epimorphism. Therefore \(\overline u\) is itself a
split epimorphism. It already has the left inverse
\(\overline\beta\), so the two maps are inverse equivalences.
\end{proof}

\subsection{A flag of coordinate centers}

\begin{proof}[Proof of Theorem~\ref{ms:excision}]
The blowup of a Cartier divisor is the identity. Proposition~\ref{ms:plane}
gives the case \(n=2\), with arbitrary parameters and twists by
tensor product. Inductively assume the result in codimensions less
than \(n\), where \(n\geq3\). We can also use these cases for
pairs which are Zariski locally coordinate pairs, by descent.
Write \(X=\mathbb A^n_S\), \(O=0_S\) and \(Z=\mathbb A^1_S\)
for the last coordinate axis. Form
\[
 \begin{array}{lll}
 Y=\operatorname{Bl}_Z X,& F=\mathbb P^{n-2}_S\times Z,
                          & F_0=\mathbb P^{n-2}_S\times O,\\
 X'=\operatorname{Bl}_O X,& E=\mathbb P^{n-1}_S,
                          & Z'=\operatorname{Bl}_O Z\simeq Z .
 \end{array}
\]
Here \(F,E\) are the respective exceptional divisors, \(Z'\)
is the strict transform of the axis, and \(O'=Z'\cap E\simeq O\).
There is a common refinement
\[
              W=\operatorname{Bl}_{F_0}Y
                         \simeq \operatorname{Bl}_{Z'}X'.
\]
Indeed the two constructions principalize both coordinate ideals
\(I=(x_1,\ldots,x_{n-1})\) and \(J=(x_1,\ldots,x_n)\).
On \(Y\) the ideal \(J\mathcal O_Y\) cuts out \(F_0\).
On \(X'\) one has \(I\mathcal O_{X'}=J\mathcal O_{X'} I_{Z'}\).
The identities follow by dividing by the chart coordinate. The
universal property of blowup gives inverse maps, since the
exceptional factors are invertible ideals on the common refinements.

Write \(D\) for the exceptional divisor over \(F_0\), \(F'\) for the
exceptional divisor over \(Z'\), and \(K=D\cap F'\). Viewed over
\(Y\), \(F'\) is the strict transform of \(F\), hence is \(F\)
itself because \(F_0\) is a Cartier divisor in \(F\). Viewed over
\(X'\), \(D\) is the strict transform of \(E\), so
\(D=\operatorname{Bl}_{O'} E\) and \(K\simeq F_0\). For example, in
the last chart of \(X'\) the coordinates are \(x_n,x_i/x_n\)
for \(i<n\). Here \(E\) is \(x_n=0\), and \(Z'\) is the vanishing
of the other coordinates. This also checks transversality and the
claimed identifications in the only chart meeting \(Z'\).

Consider the iterated cofiber
\[
 A=\operatorname{cofib}
 \bigl(\Pi_S(D)\amalg_{\Pi_S(K)}\Pi_S(F')\longrightarrow \Pi_S(W)\bigr).
\]
First divide by \(D\), then by the remaining \(F'\). By induction
for \(F_0\subset Y\) of codimension two, and for \(Z\subset X\)
of codimension \(n-1\), this gives
\[
 A\simeq\operatorname{cofib}\bigl(\Pi_S(F/F_0)\to \Pi_S(Y/F_0)\bigr)
       \simeq \Pi_S(Y/F)\simeq \Pi_S(X/Z).
\]
In the other order, induction for \(Z'\subset X'\) and \(O'\subset E\)
of codimension \(n-1\) gives
\[
 \begin{aligned}
 A&\simeq\operatorname{cofib}\bigl(\Pi_S(E/O')\to \Pi_S(X'/Z')\bigr)\\
  &\simeq\operatorname{cofib}\bigl(\Pi_S(Z'/O')\to \Pi_S(X'/E)\bigr).
 \end{aligned}
\]
These identifications come from the maps of pairs in the same
refinement over \(X\). Thus the induced map of this last cofiber
to \(\Pi_S(X/Z)\) is the comparison just proved invertible. The map
\(\Pi_S(Z'/O')\to \Pi_S(Z/O)\) is also invertible. Comparing the two
cofiber sequences proves \(\Pi_S(X'/E)\simeq \Pi_S(X/O)\) under the
blowdown. This completes the induction.
\end{proof}

\section{Ordinary framed tests and geometric realization}\label{sec:geom}
Write \(\mathrm{MS}(S)\) for the category obtained from
Nisnevich sheaves of spectra on smooth \(S\)-schemes by
imposing elementary blowup excision and tensor-inverting the
pointed projective line \cite[\S2]{ati}. We use the Nisnevich
version of the constructions of \cite[\S\S3, 7]{ahi}. Denote
by \(G_S\) the realization from ordinary spectral presheaves
on smooth tests, by \(M_S(Y)\) the resulting ordinary motive
of \(Y\), and by \(P_{\mathrm{mot}}\) the reduced projective
line. Thus \(\mathrm{MS}(S)\) and its pullbacks are defined
using graphs alone.

Theorem~\ref{ms:excision} produces a functor out of this
graph category. To prove full faithfulness we first construct
a comparison in the other direction on ordinary framed tests.
We do this independently of any proper pushforward on
\(\mathrm{MS}\).

In the geometric calculation from here through
Section~\ref{sec:origin} the base is classical and qcqs.
Derived intersections of supports are still required. Put
\(P_S=P_{\mathrm{mot}}\), let \(K_S=\mathbf1_{S,\mathbb Q}^{+}\)
be the rational plus unit in \(\mathrm{MS}(S)\), and write
\[
 A_S:\mathrm{MS}(S)\rightleftarrows\mathrm{SH}(S):j_S
\]
for \(\mathbb A^1\)-localization and its fully faithful right adjoint.
For a set of primes \(\Pi\) put
\(\Lambda=\mathbb S[\Pi^{-1}]\). In a stable category brackets
\([\Pi^{-1}]\) denote scalar extension to \(\Lambda\)-modules.
For a commutative monoid of spaces used as coefficients of an
ordinary graph presheaf, \(G_S\) includes passage to its additive
group completion as a connective spectrum.

\subsection{Restriction to twist zero}
Write
\[
 \mathcal P_S=\mathcal P^{\mathrm{fr}}(S)
     =\mathcal P_\Sigma(\mathrm{Corr}^{\mathrm{fr}}(\mathrm{Sm}_S))
\]
for the ordinary framed presheaves of Section~\ref{sec:coeff}.
They take finite sums to products.
Write $h_S(Y)$ for a framed representable. We omit the subscript $S$ on
$\mathcal P$, $h$, $M$, and the other constructions below when the base is fixed.
Day convolution satisfies $h(X)\otimes h(Y)\simeq h(X\times_S Y)$, with unit
$h(S)$. We write $\mathrm{Corr}^{\mathrm{fsyn}}(\mathrm{Sm}_S)$ for the span category with the same objects and finite syntomic left legs, in which the data of an arrow consist of the two legs and their common support. 
For \(n\geq0\) let \(K_{n,S}(X,Y)\) be the space of spans
\(X\xleftarrow{p}Z\xrightarrow{g}Y\) with \(Z\) derived, \(p\)
finite quasi-smooth, and a path
\[
  [L_{Z/X}]+[\mathcal O_Z^{\oplus n}]\simeq 0\quad\text{in }K(Z).
\]
In particular $p$ has virtual relative dimension $-n$. The finite quasi-smooth
relative dimension zero lemma identifies $K_{0,S}(-,Y)$ with $h_S(Y)$ on
classical tests \cite[Lemma 2.2.1]{cobordism}. Framed composition makes $K_n(-,Y)$
a framed presheaf and makes it covariant in $Y$ for framed correspondences.
Disjoint unions split supports, so this assignment preserves finite sums. It
therefore determines a colimit-preserving endofunctor $\widetilde D_n$ on
$\mathcal P$ by $\widetilde D_n h(Y)=K_n(-,Y)$.

Put $T_0=K_1(-,S)$. Exterior product followed by composition of kernels gives the
\emph{power map}
\begin{equation}\label{eq:power}
 c_{n,A}\colon T_0^{\otimes n}\otimes A\longrightarrow
 \widetilde D_1^{\,\circ n}A\longrightarrow\widetilde D_n A .
\end{equation}
For a representable its composite is the exterior product of $n$ degree-one kernels
with the labelled degree-zero correspondence. In each composition of these
external factors the intermediate identity leg makes the derived fiber product
equal to the external product, with the direct sum framing. The same description
gives compatibility with permutations of the external factors.

In terms of Definition~\ref{def:twisted},
\(K_{n,S}(X,Y)\) is the value at \((X,-n)\) of the twisted
representable of \((Y,0)\). The maps \eqref{eq:power} are maps
of ordinary framed presheaves. Their computation after realization
is required for the graph comparison. No power relation is imposed
on \(\mathcal G(S)\).
\begin{lemma}[Smooth affine models and change of base]\label{lem:smooth-base-tests}
Let $S$ be a qcqs scheme.
\begin{enumerate}
\item If $S=\operatorname{Spec}A$ and $Y$ is a smooth affine test over $S$,
there exist a smooth finitely presented $\mathbb Z$-algebra $D$, a map $D\to A$,
and a smooth affine $D$-scheme $Y_D$ with $Y\simeq Y_D\times_D A$.
\item Let $f:S'\to S$ be a morphism of qcqs schemes. After
Nisnevich localization the canonical pullback of $K_{n,S}(-,Y)$ identifies with
$K_{n,S'}(-,Y\times_S S')$. The comparison holds both for framed pullback
and for ordinary pullback after restriction to graphs. It respects the
specified framing paths, exterior products, composite kernels, and the
coordinate origin. On affine bases with smooth affine label, the ordinary graph formula extends to every animated affine input before localization by left Kan extension of the full kernel from smooth finitely presented algebras.
\item After Nisnevich localization in the source test, the functor
$Y\mapsto K_{n,S}(-,Y)$ takes the augmented \v Cech nerve of a finite
Nisnevich cover of a label to a colimit diagram. This also holds upon
additive group completion and passage to graph spectra.
\end{enumerate}
\end{lemma}
\begin{proof}
Choose a polynomial $\mathbb Z$-algebra $P$ surjecting onto $A$, allowing as
many variables as necessary. A smooth finitely presented $A$-algebra lifts
along $P\to A$ to a smooth finitely presented $P$-algebra
\cite[Tag 07M8]{stacks}. Finite presentation descends the algebra to a
polynomial subalgebra on finitely many variables. Smoothness descends after
enlarging that finite set, by limit approximation for smooth morphisms.
This proves~(1).

For (2), apply Proposition~\ref{prop:affine-pullback} to the framed
kernel and Lemma~\ref{six:affine} to the same twisted representable
on the affine graph site. The comparisons in both calculations
are induced by base change of the very same spans. In particular
they preserve the transitivity filtrations, all framing paths
and the trivialization off the origin. Descent over affine opens
in the source and in the base, and the label descent proved next,
give the assertions for qcqs schemes.
For~(3), put $V=\coprod_i V_i$ for a finite Nisnevich covering family of $Y$,
and fix an underlying framed support over a test $X$. Lifts of its label
$Z\to Y$ to $V$ form the space of sections of $V\times_Y Z\to Z$.
A section of this \'etale morphism is determined on $t_0Z$. Over a henselian
local $X$, the finite algebra of $t_0Z$ splits as a product of henselian local
algebras. For each factor the residue-field lifting property of the cover,
followed by henselian lifting, supplies a section. These finitely presented
data descend to a Nisnevich neighborhood of the original source point.
Consequently the map of label spaces is locally surjective on components.
With support and framing fixed, its iterated fiber products are the spaces
of labels into the iterated fiber products of $V$ over $Y$. Taking the total
space over the groupoid of framed supports preserves this description of its
\v Cech nerve. Sheafification preserves finite limits, and a locally surjective
map on components is an effective epimorphism of sheaves of spaces. Its
\v Cech realization is therefore the desired kernel. Disjoint families give
the same construction on each finite pointed set. Realization, followed by
additive group completion and spectral realization, gives the last assertion.
\end{proof}

\subsection{Extension and the power comparison}\label{sec:input}
\begin{proposition}\label{prop:test}
A finite-sum-preserving strong symmetric monoidal functor from
ordinary framed tests to a presentably symmetric monoidal
category has a colimit-preserving strong symmetric monoidal
extension \(F\) to \(\mathcal P_S\), unique up to contractible
choice. To check invertibility of \(F(c_{n,A})\) for all \(A\)
it suffices to take \(A=h_S(Y)\) with \(Y\) smooth.
\end{proposition}
\begin{proof}
The additive presheaf category is the sifted completion of the
tests. The extension preserves finite sums by the commutation
of sums with sifted colimits, hence all colimits. Day convolution
extends the monoidal structure in each variable. The source and
the target of the power comparison preserve colimits in \(A\),
which proves the assertion by generation.
\end{proof}

For a framed lift of the ordinary graph functor \(M_S\) we will
establish the following comparisons in \(\mathrm{MS}(S)\).
\begin{equation}\label{eq:checks}
 F(T_0)\simeq P,\qquad
 F(T_0)^{\otimes n}\otimes M(Y)
   \xrightarrow{\ F(c_{n,h(Y)})\ }F(K_n(-,Y)).
\end{equation}
The second test concerns the specific arrow induced by the power map. An abstract identification of its two objects would leave the test open.

\begin{lemma}[Reduction to the unit]\label{lem:unit}
Over a qcqs scheme $S$, assume a framed lift and write $A_n=K_n(-,S)$. Let $b_n\colon T_0^{\otimes n}\to A_n$ be the power map on the unit. It suffices to check $F(b_n)$ and the labelled exterior products
\[
 F(A_n)\otimes M(Y)\longrightarrow F(K_n(-,Y))
\]
are equivalences, together with $F(T_0)\simeq P$. Once the labelled exterior products are known, the power-map test reduces to the tensor unit.
\end{lemma}
\begin{proof}
Exterior product defines $A_n\otimes h(Y)\to K_n(-,Y)$. By the description of \eqref{eq:power}, precomposing it with $b_n\otimes\mathrm{id}$ gives $c_{n,h(Y)}$. Apply $F$ and use Proposition~\ref{prop:test}. Taking $Y=S$ recovers $b_n$.\qedhere
\end{proof}

\section{Integral transfers on geometric motives}\label{sec:geometric-transfer-input}
Fix a classical qcqs base \(S\). We construct transfers on the
ordinary motives of smooth schemes, using the Gysin map for a
single closed immersion of smooth schemes and smooth projective
duality. The construction will let us compare the framed kernels
with graph motives before identifying the two projective line
localizations. In particular it uses no exceptional direct image
on \(\mathrm{MS}\) for a singular support.

For \(x:X\to S\) smooth of finite presentation put
\[
 J_X:K(X)\longrightarrow\operatorname{Pic}(\mathrm{MS}(X)),\qquad
 M_S(X,\xi)=x_\sharp J_X(\xi),\qquad M_S(X)=M_S(X,0).
\]
We use the locally free sheaf convention for Thom spectra. For a regular closed
immersion \(i\), \(N_i\) denotes its conormal sheaf. A tangential framing is a path
\(\tau:[L_f]\simeq 0\) in the space of algebraic \(K\)-theory. A correspondence from
\(X\) to \(Y\) is a span \(X\xleftarrow{f}Z\xrightarrow{g}Y\) with \(f\) finite
syntomic and a tangential framing of \(f\). Isomorphisms of spans and the spaces of
such paths are retained.

\begin{proposition}[Integral framed transfers]\label{prop:raw}
The smooth motive functor has a finite-sum-preserving strong symmetric
monoidal extension
\[
 F_S:\operatorname{Corr}^{\mathrm{fr}}(\operatorname{Sm}_S)
                \longrightarrow \mathrm{MS}(S).
\]
The extension commutes with pullback in the classical qcqs base. Its \(\mathbb A^1\)-localization is the classical framed suspension spectrum. Its
colimit-preserving Day extension, also denoted by $F_S$, carries the
graph Nisnevich and elementary blowup relations to equivalences.
\end{proposition}

Suppose first that \(X,Z\) are smooth affine over an affine \(S\). Choose a closed
presentation \(i=(f,s):Z\hookrightarrow X\times_S Q\) with \(Q\) a product of
projective spaces. Write \(A_Q=M_S(Q,-\Omega_{Q/S})\). Give it the duality pairing
with \(M_S(Q)\) using the conormal identification of a graph over its first factor.
Let \(u_Q:\mathbf 1\to A_Q\) be dual to the augmentation for this pairing. The
transfer is
\begin{equation}\label{eq:integral-transfer-smooth}
 \begin{split}
 M_S(X)&\xrightarrow{1\otimes u_Q} M_S(X\times_S Q,-\operatorname{pr}_Q^*\Omega_{Q/S})\\
 &\xrightarrow{\operatorname{gys}(i)}
 M_S(Z,N_i-s^*\Omega_{Q/S})
 \xrightarrow{\ \simeq\ }M_S(Z).
 \end{split}
\end{equation}
The transitivity triangle represents \(L_f\) by \([N_i\to s^*\Omega_{Q/S}]\) in
degrees \(-1,0\). Thus the last equivalence uses the additive inverse of \(\tau\),
under the canonical identification of its source twist with \(-[L_f]\). A loop
changing \(\tau\) is carried through this equivalence by \(J_Z\). The rest of the
proof constructs \eqref{eq:integral-transfer-smooth} on simultaneous choices for whole
towers and extends it to every span. Twisted one-immersion Gysin maps and projective
duality are used as in \cite{tang,ati}. The arguments with marked flags and framed
smooth models are additional.

\subsection{Smooth flags with ambient conormal classes}\label{sec:marked-flag-transfer}

For a smooth map $p:X\to T$ and $\xi\in K(X)$, write
$J_X(\xi)$ for its invertible Thom object in $\mathrm{MS}(X)$ and
$M_T(X,\xi)=p_\sharp J_X(\xi)$. We use the convention
$\mathbb V(E)=\operatorname{Spec}\operatorname{Sym}(E)$ for the
geometric vector bundle associated with a locally free sheaf $E$.
Thus the bundle sheaf appearing in the Thom target of a closed
immersion is its conormal sheaf. All paths between virtual bundles
in this section are paths in the space of algebraic $K$-theory.

Let the bases range over classical qcqs schemes in a fixed universe, taking spaces of families in a larger universe. Fix a sequence of codimensions $(r_1,\ldots,r_n)$. Consider a flag
of regular closed immersions of smooth $T$-schemes
\[
   Y=X_0\hookrightarrow X_1\hookrightarrow\cdots
   \hookrightarrow X_n=X.
\]
Write $C_j$ for the conormal sheaf of $X_{j-1}$ in $X_j$, and
$N_j$ for the conormal sheaf of $Y$ in $X_j$. Put $N=N_n$ and
$G_j=C_j|_Y$. There are short exact sequences
\[
    0\longrightarrow G_j\longrightarrow N_j
      \longrightarrow N_{j-1}\longrightarrow 0 .
\]
In addition to a twist $\xi\in K(X)$, specify an actual vector bundle
$H_j$ on $X$ and a path
$\alpha_j:H_j|_{X_{j-1}}\simeq C_j$ for every $j$.
We keep the vector bundles and all the paths as data. Pullback acts on
these data. Removing an internal vertex adds the two corresponding
ambient bundles. The path for their sum uses the two given paths and
the additivity path of the conormal exact sequence. Restriction to
a subflag pulls back the relevant ambient bundles. In particular,
if $H=\bigoplus_j H_j$, additivity gives a path $H|_Y\simeq N$,
natural with respect to the marked flag. The additivity paths for a
filtered vector bundle are those supplied by the flag object in
algebraic $K$-theory.

Let $O$ be the spectrum of natural families of arrows
\[
        M_T(X,\xi)\longrightarrow M_T(Y,N+\xi|_Y).
\]
The indexing maps are grids whose step squares are derived Cartesian, with
compatible twists and markings, arbitrary pullbacks of the base,
and smooth changes of structure map on the base, acting by smooth
pushforward. More explicitly, form the category of flags fibred over
spans of qcqs bases $T\leftarrow U\to T'$ whose second arrow is smooth.
A base span acts by pullback followed by smooth change of structure
map. The two displayed endpoints are sections of the coefficient
fibration with transport $b_\sharp a^*$ along a base span $(a,b)$.
Take their mapping spectrum in sections. This definition retains the
homotopies on all grids, including grids with empty bottom.

Let $C$ be the spectrum of pullback-natural families of endomorphisms
of the unit in $\mathrm{MS}(Y)$ depending on
\[
  (Y;E_1,\ldots,E_n; H_1',\ldots,H_n';
       \beta_j:H_j'\simeq E_j;\eta\in K(Y)).
\]
Here $E_j$ and $H_j'$ are vector bundles of rank $r_j$, and the
$\beta_j$ are $K$-theory paths. Equivalences of these data include
the corresponding homotopies of the paths. In particular, a path
$\beta_j$ does not identify the two actual vector bundles in the
index category. Both are retained.

\begin{lemma}[Rigidity for marked flags]\label{lem:marked-transfer-rigidity}
Restriction to the split normal flags and the projective Thom
comparison induce an equivalence of spectra $e:O\simeq C$.
\end{lemma}
\begin{proof}
To define $e$,
put $E=\bigoplus_j E_j$ and test an operation on the nested zero
subbundles $\mathbb V(E_1\oplus\cdots\oplus E_j)$ over $Y$, with all
the markings and the twist $\eta$ pulled back from $Y$. The operation
is canonically zero on the complement of the bottom zero section,
by the grid with empty bottom. It therefore supplies a map from
the quotient supported on the zero section. Precompose with the
projective Thom comparison
\[
 J_Y(E)\longrightarrow
 \mathbb V(E)/(\mathbb V(E)-Y),
\]
tensored with $J_Y(\eta)$. This comparison quotients
$\mathbb P(E\oplus\mathcal O)/\mathbb P(E)$ by the complement of
the zero section and uses open excision. The result is an
endomorphism of $J_Y(E+\eta)$, hence a scalar by invertibility.
The same scalar is obtained by evaluating on the full projective flag
$\mathbb P(N_j\oplus\mathcal O)$ in the split case $N_j=\bigoplus_{a\le j}E_a$,
taking the quotient by infinity. On the projective flag use the
ambient bundles $H_j'\otimes\mathcal O(-1)$ and the induced paths to the
conormals. The affine chart canonically trivializes $\mathcal O(-1)$.
The comparison follows by using the common supported quotient on
the affine chart. This observation applies equally to filtered
normal bundles.

For a family of scalars $b\in C$ define an operation $k(b)$ by the
single-immersion twisted Gysin map
\[
 M_T(X,\xi)\longrightarrow M_T(Y,N+\xi|_Y)
\]
followed by smooth pushforward of the scalar evaluated at
$(G_j,H_j|_Y,\alpha_j|_Y,\xi|_Y)$ acting on the Thom object.
Naturality of this map with its twist is the functoriality of the
Gysin transformation in \cite[Remarks~2.10--2.11]{ati}. The projective zero-section
normalization, including the nullhomotopy on the complement, shows
$ek\simeq\mathrm{id}$. For a twist pulled back from $Y$ this
normalization is obtained by tensoring the untwisted one in
$\mathrm{MS}(Y)$.

We prove $ke\simeq\mathrm{id}$. Write $L=\mathcal O_{\mathbb P^1}(1)$,
and distinguish $0,1\in\mathbb P^1$. The extra ambient twist on
$X\times\mathbb P^1$ will be
\[
    \gamma=H-H\otimes L\simeq H\otimes L^{-1}-H,
    \qquad \zeta=\xi+\gamma .
\]
Bundles and twists from $X$ are pulled back throughout. The displayed
path is induced by the Euler sequence of $\mathbb P^1$. Choose the
usual coordinate trivializations of $L$ on the two individual
fibers. These identify $\zeta$ there with $\xi$.

For every $j$ take the simultaneous deformation
\[
 D_j=\operatorname{Bl}_{Y\times0}(X_j\times\mathbb P^1),\qquad
 B_j=\operatorname{Bl}_Y X_j,\qquad
 P_j=\mathbb P_Y(N_j\oplus\mathcal O).
\]
Here $B_j$ is the strict transform of the special fiber and $P_j$ is
the exceptional divisor. We have $D_0=Y\times\mathbb P^1$, $B_0$
empty and $P_0=Y$. The grids from the fiber at $1$, the strict
transform, and the exceptional divisor into the deformation flag
are transverse. This follows in simultaneous smooth coordinates for
the flag by blowing up the ideal generated by the normal coordinates
and the deformation parameter. On the strict transform the pulled-back
ideal of each successive embedding has one exceptional Cartier
factor. Consequently its conormal sheaf is the pullback of $C_j$
tensored with $\mathcal O(P_n)|_{D_{j-1}}$. Explicitly a block of equations for a
stratum is divided by a local generator of the exceptional ideal on the charts meeting
its strict transform. Its basis changes are those of the original conormal tensored
with the exceptional line. Under a transverse grid the pulled-back normal blocks are
again regular sequences with the specified conormals. The blowup charts and these
divided equations pull back to the charts and equations for the new flag, giving
transverse grids between deformations. Off the center this is ordinary base change.
These descriptions also apply to relative pairs under arbitrary base change, since
their strata are smooth over the base. Mark the deformation
flag by the bundles $H_j\otimes\mathcal O(P_n)$ pulled from $X$ and
twisted on $D_n$, with paths obtained from the $\alpha_j$ by this
identification. On $P_n$ they become
$H_j|_Y\otimes\mathcal O_{P_n}(-1)$. On the affine normal chart the
original markings on $Y$ are recovered. On $D_0$ the total conormal
is $N\otimes L$, since $P_n$ cuts the point $0$ on the parameter
line. The marked path $H|_Y\simeq N$ now gives the cancellation
\[
  (N\otimes L)+\zeta|_{D_0}\simeq
          \operatorname{pr}_Y^*(N+\xi|_Y).
\]
It is this identification that gives the common projection on the
two bottom fibers. On either fiber it agrees with cancellation
of the two identical ambient terms, by naturality of the marked path
and the chosen trivialization of the parameter line.

Apply an arbitrary operation $a$ on the deformation flag with
ambient twist $\zeta$. Project its bottom to $Y$ using the last
identification. Since $B_0$ is empty, the specified nullhomotopy
on the strict-transform flag gives a factorization through
\[
   M_T(D_n,\zeta)/M_T(B_n,\zeta)
       \longrightarrow M_T(Y,N+\xi|_Y).
\]
Its value on the fiber at $1$ is $a$ on the given flag. Its value
on $P_n/(P_n\cap B_n)$ is the operation on the projective filtered
normal flag divided by infinity. The twists on $P_n$ are pulled from
$Y$, and $P_n\cap B_n=\mathbb P_Y(N)$. This value is therefore the
smooth pushforward of the scalar extracted on the filtered affine
normal flag, acting on $J_Y(N+\xi|_Y)$.

For clarity, the cofiber sequence through which this factorization
recovers the value at $1$ is
\[
\begin{split}
 M_T(Y,N+\xi|_Y)&\longrightarrow M_T(D_n,\zeta)/M_T(B_n,\zeta)\\
 &\longrightarrow
 M_T(X\times\mathbb P^1,\zeta)/M_T(X\times0,\zeta).
\end{split}
\]
Apply smooth blowup excision with the pulled-back twist to the two
blowups $D_n\to X\times\mathbb P^1$ and $B_n\to X$, and take the
cofibers of their comparison. The first arrow is inclusion of
the exceptional quotient just identified. Twisted blowup excision
also follows on a Zariski cover of the smooth ambient by trivializing
the Thom object and using descent as in \cite[Proposition~4.4(iii)]{ati}.

The map of the fiber at $1$ into the last quotient has a natural
nullhomotopy. Indeed, apply \cite[Construction~4.2]{ati}
over the base $X$, to the divisor $0$ in $\mathbb P^1_X$ and the
actual vector bundle $H\otimes L^{-1}$. Tensor the resulting
comparison in $\mathrm{MS}(X)$ by $J_X(\xi-H)$ and push forward to
$T$. By the Euler path this identifies the last quotient with the
quotient for the constant twist $\xi$. Away from $0$ the divisor
modification is the isomorphism induced by the trivialization of
$\mathcal O(0)$ there. Thus the section at $1$ becomes the constant
twist section, up to its fiber twist identification. The two sections
$0$ and $1$ of $\mathbb P^1_X$ are naturally homotopic in
$\mathrm{MS}(X)$ \cite[Theorem~4.1]{ahi}. Quotienting by $0$
and tensoring gives the asserted nullhomotopy. Precomposition by the
automorphism comparing the fiber trivializations transports this
nullhomotopy if needed. Equivalently, over $X$ the supported Gysin map at $\infty$
identifies this last relative quotient with its Thom target there by applying
\cite[Corollary 4.5(i)]{ati} for $H(-1)$ and tensoring by $J_X(\xi-H)$. Its
restriction to the disjoint section $1$ has the specified support nullhomotopy. Either
construction gives a natural lift.

Hence the fiber-at-$1$ inclusion lifts to a map
$M_T(X,\xi)\to M_T(Y,N+\xi|_Y)$ independent of $a$. Applying the
factorization above expresses $a$ as this lift followed by its
filtered normal scalar. Apply the same argument to the twisted
single-immersion Gysin operation on the composite of the flag.
Its filtered scalar is $1$ because the total projective normal pair is
the projective zero section for $N$, with twist pulled from $Y$.
It follows that this lift agrees with the twisted Gysin map.

Finally the filtered scalar agrees with $e(a)$ evaluated on its
graded pieces with the given markings. Use the Rees family of the
filtered geometric normal bundle and its nested subbundles, extended
to $Y\times\mathbb P^1$ by the constant filtered bundle away from
$0$. Applied to the dual sheaves, the successive graded pieces in
this family are the pullbacks of $G_j$ tensored with parameter
line bundles of the respective Rees weights. Tensor $H_j|_Y$ and
the marked path to $G_j$ by exactly the same line bundle. With the
fiber trivializations furnished by the Rees construction, the
fibers at $1$ and $0$ are the given filtered and the split marked
flags. Use the pullback of $\xi|_Y$ as twist. The relative normal
scalar is an endomorphism of the unit over $Y\times\mathbb P^1$.
The two evaluations agree by smooth adjunction and the homotopy
between $0$ and $1$ over $Y$. This proves the claimed recovery.
All the comparisons use natural maps of flags, Thom objects and
cofibers, and fixed homotopies over the parameter line. They apply
to families of operations with spectral parameters, giving the
homotopy $ke\simeq\mathrm{id}$ on the operation spectrum itself.
\end{proof}

\subsection{Composition and external products of marked flags}

We spell out the passage from the equivalence of operation spectra to the simplices of
a transfer functor. In this section the target of an operation on a flag uses the
intrinsic conormal of the composite. We use its path to the sum of the marks whenever
two flags are joined. All constructions are made on the spaces of marked flags. Thus
normalization has to hold naturally as the paths in the markings vary.

\paragraph{The two faces at a vertex.}
Omitting a vertex replaces two marks by their direct sum and composes their paths
using conormal additivity. On a split flag the corresponding two graded sheaves are
replaced by their sum. The projective comparison for the total normal space is
unchanged. For a retained cut at \(X_d\), first use the operation on \(X_d\to\cdots\to
X_n\) with twist \(\xi\), then the operation on \(X_0\to\cdots\to X_d\) with twist
\(\xi|_{X_d}+N_{X_d/X_n}\). Conormal additivity identifies the output with the
specified target. On a split flag over \(Y\), put \(A=\bigoplus_{j\le d}E_j\),
\(B=\bigoplus_{j>d}E_j\). The scalar on this composite is
\begin{equation}\label{eq:integral-transfer-cut}
 b_{\mathrm{early}}((E_j,H'_j,\beta_j)_{j\le d},\eta+B)\,
 b_{\mathrm{late}}((E_j,H'_j,\beta_j)_{j>d},\eta).
\end{equation}
Here scalars act on invertible objects using the tensor unit.

Indeed the later flag over \(\mathbb V(A)\) is pulled back from the split flag for
\(B\) over \(Y\). Base pullback, smooth change of structure map and the projection
formula give its operation with the earlier affine-space factor carried along. This
also applies over each open used to form the support quotient. In \(\mathbb
V(A)\times_Y\mathbb V(B)\), puncture the \(A\) factor or the \(B\) factor. On the
first open the earlier operation has empty bottom, on the second the later one does.
On their intersection the restrictions and nullhomotopies come from the same natural
diagram including empty-bottom flags. Computing the total cofiber gives the tensor
product of the two quotients supported on the zero sections. The two induced supported
maps compose with the twist in \eqref{eq:integral-transfer-cut}. The map from the
projective Thom object to a supported quotient is multiplicative for direct sums,
coherently for finite lists \cite[Proposition 2.19, Remark 2.20]{tang}. This proves
\eqref{eq:integral-transfer-cut}, including its naturality as a comparison of
operations. No invertibility of a map from a projective Thom object to a supported
quotient was used.

For multiple cuts the punctured opens are indexed by blocks, and their intersections
by subsets of blocks. The total cofiber is the tensor product of the supported
quotients. The input twist for a block adds the sum of the bundles in all later
blocks. Merging blocks takes the union of their punctured opens. Taking the colimit in
stages gives exactly the canonical comparison to the colimit for the composite
merging, also on the specified nullhomotopies. Omitting vertices inside blocks just
adds consecutive graded pieces, with the additivity simplex for the filtration. In
algebraic \(K\)-theory these simplices are furnished by the filtered object in the
Waldhausen construction, whose faces omit a filtration step or pass to a quotient.
This gives the compatibilities between \eqref{eq:integral-transfer-cut}, omissions and
arbitrary strings of cuts.

\paragraph{Several flags.}
For a finite family of independently based flags define operations between the
external products of their sources and targets, natural in each flag and its base
exactly as for one flag. The extraction equivalence holds with scalars over the
product of the bottoms and with all the lists of test data retained. Indeed, puncture
each independent affine normal space and take the total cofiber. The maps from the
individual projective Thom objects tensor to the map for the sum of the pulled-back
normal bundles. For an inverse, take the external product of the unary Gysin maps for
the total immersions and then the scalar on the product of the bottoms. In the proof
of recovery, perform the marked deformation in each independent factor with all the
other factors held fixed. Exterior product carries the corresponding cofiber sequence
to a cofiber sequence and preserves the specified section lift. The Rees comparison
then applies in each factor. Choices of order compose by the interchange of iterated
colimits. This proves extraction for every finite family, including families with
zero-length intervals.

One can also take a product flag before applying an operation. In each factor choose a
nondecreasing list of vertices, repeating vertices if needed, and take the product at
each position. The new ambient mark at a step is the sum of the pulled-back marks of
every interval traversed at that step. The path to the product conormal uses the
external direct sum and the interval filtrations. On split tests, extraction for this
operation is evaluation on those sums, using the same projective Thom product. For
simultaneous cuts and products use the puncture indexed by each pair consisting of a
factor and an interval in that factor. Puncturing a whole product block is the union
of these individual opens. Intersections are products of opens. Regrouping consecutive
intervals and taking products over a partition are thus induced by unions of subsets,
including on all diagrams of intersections. The associativity and symmetry comparisons
come from these maps of diagrams and composition of their colimit functors. For bases
with a common structure map form the product after pulling all the flags to their
common base. Equivalently take external products and then pull back along the
diagonal. Smoothness of the strata over their bases ensures transversality.

\paragraph{Coherent choices.}
Here is an explicit way of using the normalizations. An operation is equipped with a
path from its extraction to the constant unit scalar, natural on all its test data.
For each shape, including the external families, the space of these equipped
operations is contractible by the preceding equivalence of spectra. At an omitted
vertex pull back the equipped operation on the shorter string. At a retained vertex
compose the two operations and use \eqref{eq:integral-transfer-cut} to multiply their
normalization paths. The puncture diagrams just described give the identifications on
intersections of faces, including when there are external products. Thus the formulas
operate on the normalization data themselves.

In the cubical resolution of composition, a string of length \(n\) has an
\((n-1)\)-cube of comparison data. Prescribe its zero faces by omission and its one
faces by retained cuts. For a string of length three this gives a square whose corners
are the four choices of keeping its two cuts. For every shape the boundary map extends
over the cube, with contractible space of extensions, in the space of equipped
operations. More formally, at each length use the homotopy pullback along restriction
from the cube to its boundary, then take the inverse limit in length. The same
construction for products uses shapes that also record the successive partitions of
the factors. One can equivalently do the skeletal extension on the trees of the
operadic resolution, in which contracting an internal edge composes the associated
operations, and grafting subdivides into the operations on the subtrees. Restrictions
of the scalar tests under product flags and exterior products satisfy these relations
by the puncture calculation. Extraction is an equivalence at each shape and hence on
the homotopy limits specifying compatible systems. The unit scalar system therefore
lifts. We may prescribe the twisted one-immersion Gysin operation at length one since
its normalization is the identity. Identity steps have zero conormal and unit
normalization. Equivalently one first uses the nonunital resolution and restores units
by quasi-unitality, since the maps on identity immersions are the identity maps. This
supplies the marked Gysin maps, their higher composition, and their external products
used below. Varying ranks are handled by the finite clopen rank decomposition on the
relevant strata. In the applications each projective factor has fixed relative
dimension.

\subsection{Projective integration on smooth framed towers}\label{sec:projective-framed-transfer}
\paragraph{Ordered graph operations.}
Write $M_S(T,\xi)=p_\sharp J_T(\xi)$ for $p:T\to S$ smooth and $M_S(T)=M_S(T,0)$.
Put $A_V=M_S(V,-\Omega_{V/S})$ for $V$ smooth and projective over $S$.
Products of these motives use external sums of the displayed twists.
Use the normalized twisted Gysin operations for closed flags with
ambient extensions of their conormal classes constructed above,
including their coherences for cutting flags, transverse grids, and external
products. In the following operations all the ambient extensions are actual
bundles.

On $A_V$ use the nonunital associative operad of nonempty ordered words.
A multiplication of a consecutive nonempty block is the small diagonal
of $V$ with one coordinate for each element of the block. The root is
the first element. For an ordered partition of an input word, extend the
conormal from the product of repeated-coordinate loci to the whole input
product by the direct sum of the cotangent bundles of its nonroot
coordinates. For a succession of partitions the surviving representative
of a block is its first element in the original word. Consequently the
ambient bundles $H_j$ for the stages, extended to the original input product by these
representatives, sum to the bundle for the composite. The identifications
in $K$ are obtained from the cotangent transitivity sequences and cancellation
of the surviving cotangent summands. The additivity simplex of the successive quotients of the cotangent
filtration gives coherence for every chain. In the repeated-coordinate factors this can
also be seen by writing the differences of each discarded coordinate and
its block root. Passing through several partitions replaces a direct
difference by a sum of the differences along the path to the root. This
change preserves the increasing prefix filtration and induces the identity
on its graded factors, so filtered additivity identifies the two $K$-paths
and their restrictions along every refinement.

Let $T$ be a smooth $S$-scheme, called the host of the action, with twist $\xi$ and labels $t_b:T\to V_b$ for a
finite collection of distinct colors $b$. For one module input $M_S(T,\xi)$
and a word of algebra inputs for each color, use the graph which repeats
$t_b$ at every input of color $b$. The host is always retained. At each
unrooted input position use the cotangent bundle of that position as the
ambient summand, with the cotangent transitivity identification above.
A block substituted in an algebra input is an ordered, nonempty block
with its first root. Substitution in the host concatenates its words color
by color. The interchanges between independent colors simply rearrange
independently indexed product factors and use the symmetric direct-sum coherence in the $K$-theory and Thom functors. Thus these operations give commuting
nonunital right associative actions on $M_S(T,\xi)$. An additional closed
immersion of hosts over their common labels is a map for all such actions,
including the whole diagram for a chain of immersions. To obtain these
assertions one applies the normalized flag operations simultaneously to
the chains of the indicated graph, diagonal, and host immersions.

\paragraph{Units for several independent colors.}
For the binary diagonal, identify its conormal $N$ with $\Omega_{V/S}$ by retaining the first coordinate as host and using the second coordinate for the conormal. Let
\[
 e_V:M_S(V)\otimes A_V\longrightarrow\mathbf{1}
\]
be this twisted diagonal Gysin map followed by augmentation. It is a perfect pairing.
Indeed, the first-factor convention in \cite[Construction~3.1, Remark~3.2 and
Corollary~5.15]{ati} gives a perfect pairing. Changing the isomorphism
$N\simeq\Omega_{V/S}$ changes the cancellation on the center by the Thom automorphism
of the change of isomorphism. This automorphism extends from the center to the second
input via the projection $V\times V\to V$. Naturality of the one-immersion Gysin map
in its source twist \cite[Remark~2.11]{ati} moves the automorphism to that input.
Thus the new pairing differs from the original one by an automorphism of $A_V$. The
construction uses the one-immersion normalization, independently of the choice of
ambient bounds for flags.

Let $u_V:\mathbf{1}\to A_V$ correspond to the augmentation of $M_S(V)$ under $e_V$. For a label $t:T\to V$, the one-input graph action is
\[
 M_S(T,\xi)\otimes A_V
 \xrightarrow{M_S(1,t)\otimes 1}M_S(T,\xi)\otimes M_S(V)\otimes A_V
 \xrightarrow{1\otimes e_V}M_S(T,\xi).
\]
Indeed, pull the diagonal back along the map $(x,v)\mapsto(x,t(x),v)$ and project the
resulting bottom $T\times V$ to $T$. The square is transverse and the retained
coordinate gives exactly the graph conormal convention. The evaluation identity for
$u_V$ and the graph section identity show that $u_V$ acts by the identity. Applying
this to $(T,\xi)=(V,-\Omega_{V/S})$ gives the right unit law for the binary
multiplication $\mu$.

For the left unit, transposition of $V\times V$ identifies the two underlying twisted
closed-pair Gysin maps, before the identification of their Thom targets with $A_V$.
After this identification, the difference is an automorphism of the Thom target
arising from the two $K$-paths on $V$. Thus $\mu(u_V\otimes1)$ is an equivalence since
$\mu(1\otimes u_V)$ is the identity. It is idempotent up to homotopy by associativity
and $\mu(u_V\otimes u_V)\simeq u_V$. An invertible idempotent in the homotopy category
is the identity. This also follows under the dual-diagonal identifications of
\cite[Remark~5.16]{ati} with its input and output identifications transported
together. The associative quasi-unit theorem \cite[Section 5.4.4]{higher-algebra} now gives a
unital associative $A_V$. Its unit $v_V$ is identified with $u_V$ by the explicit
chain $v_V\simeq\mu(v_V\otimes u_V)\simeq u_V$, using the established right unit law
for $u_V$ and the promoted left unit law for $v_V$. This comparison also works for
diagrams of base changes and products, since the pairings, graph squares and promotion
are natural.

For clarity, the promotions of modules can be performed simultaneously.
For a color $b$, let $A_b^+=\mathbf{1}\oplus A_b$ be its formal
associative unitalization. For a finite set of colors $I$, the graph
operations define a unital module over
$B_I=\bigotimes_{b\in I}A_b^+$. Indeed, expand a word of $B_I$ inputs
by distributivity. In each summand, collect the nonunit input slots of each
color in their original order and apply the graph operation. Multiplication
of adjacent inputs is the ordered multiplication on adjacent nonunit slots
of each color. A formal unit deletes its slot. All substitutions are
exactly the flag comparisons already constructed, including the empty
word on the host. This construction also applies to diagrams of module
maps. For the promoted $A_b$ the formal unitalization identifies with
$\mathbf{1}\times A_b$ by $(\lambda,a)\mapsto(\lambda,\lambda u_b+a)$.
Here the formula denotes the algebra map with components the augmentation
and the universal extension of the identity on the nonunital algebra.
It is an equivalence on underlying objects. Distributivity gives
\[
 B_I\simeq\prod_{J\subseteq I}\bigotimes_{j\in J}A_j .
\]
The element $u_b$ in the nonunital summand projects onto the components
whose index contains $b$. Since it acts invertibly on each host, the module
has only its $J=I$ component. Thus it is canonically a unital module over
$\bigotimes_{b\in I}A_b$. This is a full subcategory of $B_I$-modules.
The identifications and restrictions to smaller sets of available colors
commute, by the displayed product decomposition. In particular unital
module diagrams are determined by their underlying nonunital diagrams as
soon as every available quasi-unit acts invertibly.

\paragraph{Presentations.}
Use finite indexed families of projective coordinates and injections
preserving their coordinate functions. Composition takes indexed disjoint
unions. The products and sums are formed over the sets of positions.
An ordering can be chosen to display them. The category of presentations of
any fixed arrow with smooth affine source is contractible after
groupoidification. Appending a fixed presentation gives an endofunctor
receiving natural transformations from the identity and the constant
functor with this fixed value, by the two summand inclusions.
For a finite syntomic framed arrow $f:Z\to X$ between smooth affine schemes choose an
ordered list of projective coordinates giving a closed presentation
$j:Z\hookrightarrow X\times W$. Finite algebra generators give a closed immersion in
$X\times\mathbb A^m$. Viewing each coordinate in $\mathbb P^1$ gives a proper
immersion in $X\times(\mathbb P^1)^m$, hence a closed immersion there. One may
therefore use only copies of the projective line and pull back its unital algebra over
$\operatorname{Spec}\mathbb Z$ to every base. Take $u_W$ to be the external product of
the units of the factors,
preserving their order. This is the unit dual to the augmentation
of the product. Indeed the pairing on a product is the tensor product
of the diagonal pairings by the marked product comparison, and the
augmentation is multiplicative. The arrow for this presentation is
\[
 M_S(X)\xrightarrow{1\otimes u_W} M_S(X)\otimes A_W
 \xrightarrow{\operatorname{gys}(j)}M_S(Z,-j^*\Omega_{W/S}+N_j)
 \xrightarrow{\simeq} M_S(Z).
\]
Here $j^*\Omega_{W/S}$ means the pullback along the coordinate map. The cotangent
transitivity triangle identifies $[N_j]=[j^*\Omega_{W/S}]-[L_{Z/X}]$. The given path
from $[L_{Z/X}]$ to zero supplies the final equivalence and the ambient bounding
bundle is the pullback of $\Omega_{W/S}$ from $W$. Every closed presentation and every
refinement uses this same framing on $f$.

For presentations of an entire tower $X_j\to X_{j-1}$, with projective coordinate
blocks $W_j$, give the vertex $L_i=X_i\times\prod_{k>i}W_k$ the twist
$-\sum_{k>i}[\Omega_{W_k/S}]$ (pulled back from the factors). The immersions
$L_j\hookrightarrow L_{j-1}$ form one bounded flag, with ambient bounds $H_j$ pulled
back from $W_j$ at the top. On an interval of the tower the sum of these bounds is
precisely the bound of its concatenated presentation. The cotangent transitivity
simplices and the specified edge framings make their bounding paths agree along cuts.
A cut factoring out a common suffix gives the external product with the identity on
the twisted suffix. More explicitly, on each interval $[i,j]$ we have a multimap
\[
 M_S(X_i)\otimes\bigotimes_{i<k\le j} A_{W_k}\longrightarrow M_S(X_j).
\]
The cut comparisons of the flag identify substitution of these multimaps at an
intermediate vertex with the multimap of the full interval. Inserting $u_{W_k}$ in
every projective input therefore gives a simplex with vertices $M_S(X_i)$. This uses
the interval multimaps before tensoring on a common suffix.

For a chain of refinements identify all positions with their images in the largest
ordered list. Every added position $b$ is a distinct color, even if its projective
scheme $V_b$ or its coordinate function occurs at another position. Write $k(b)$ for
the edge to which it is added and $B_i=\{b:k(b)\leq i\}$. Use the poset of pairs
$(i,D)$ where $D\subseteq B_i$, ordered by increasing $i$ and inclusion in $D$. To
this pair assign the scheme and twist
\[
 L_{i,D}=L_i\times\prod_{b\notin D}V_b,\qquad
 -\sum_{k>i}[\Omega_{W_k/S}]-\sum_{b\notin D}[\Omega_{V_b/S}].
\]
For $(i,D)\leq(j,E)$ the immersion $L_{j,E}\to L_{i,D}$ is the horizontal immersion on
the original factors, the label map on each $b\in E\setminus D$, and the identity on
the remaining free factors. It carries the sum of the cotangent bounds for the
horizontal steps and for these consumed positions. For a chain of states these are
again actual bundles on its largest ambient product. Thus normalized Gysin operations
give a diagram on the whole state poset. Its fiber maps are the graph module actions.
Every horizontal map preserves the labels in $B_i$ since their values pull back along
the tower. It is consequently a module map for all those colors, as a statement about
strings of horizontal maps and graph operations. This is obtained by applying the flag
operations to the same horizontal and graph immersions with the corresponding extra
input factors.

The state-space maps from the unrefined tower that insert the free units
$\bigotimes_{b\notin D}u_{V_b}$ are natural on this poset. In a fiber $i$, their
naturality simplices are the unit substitution simplices of the unital module over the
available colors. Factors whose positions have not yet been born simply tensor with
their units. Across $i\leq j$ the horizontal map is linear over the previously
available colors, so all these unit substitution simplices are natural in horizontal
chains. The state poset is the Grothendieck construction of $i\mapsto\{D:D\subseteq
B_i\}$, with transition maps inclusions. The fiberwise transformations and their
horizontal naturality therefore give the indicated transformation including mixed
simplices.

On an interval ending at $j$, the possible positions for consuming a position $b$ born
in that interval form the finite chain from $k(b)$ to $j$. For any refinement level
consume its present positions at birth and its absent positions at the terminal
vertex, after the horizontal arrow. Up to the terminal graph, the absent factors were
identities on the corresponding presentation, and their terminal unit cancellation
recovers its normalized map. A subdivision instead admits cancellation at the end of
each subinterval. Evaluating all choices of positions at each vertex gives a monotone
map from the product of the placement chains (ordered by consumption moving earlier)
and the vertex chain to the state poset. A terminal graph may be recorded by
duplicating its terminal vertex. Its nerve therefore supplies the comparisons for all
refinements, subdivisions, chains of either, and their mixtures. Previously consumed
factors disappear at a cut, and a position born after a cut is an untouched tensor
factor on the prefix. Thus restriction to a subinterval gives precisely its
substitution comparison. An empty presentation for the canonically framed identity
duplicates a vertex. If the underlying map is the identity with a different framing,
the last Thom equivalence in the displayed arrow retains that loop in $K$-theory.

In horizontal degree $n$ the category of presented length-$n$ towers, with refinement
arrows and transport by isomorphisms, has groupoidification the space of the
underlying towers with their framings. Indeed, the fiber over a tower is the product
of its contractible presentation categories, and position choices and refinements pull
back along all isomorphisms and framing paths. Horizontal faces concatenate ordered
lists or omit an outside edge. These equivalences are therefore levelwise equivalences
on the simplicial presentation of towers. The comparison simplices above descend the
unit-inserted transfers along them. Finally a Cartesian map of smooth towers pulls the
presented flags and all of their graph refinements to transverse grids since the
presented left legs are finite flat. Arbitrary Cartesian base change in the target
computes their derived pullbacks, and the other directions are projective products and
graph pullbacks. The forward Thom maps have exactly the pulled-back twists and
bounding paths. All unit-insertion maps commute with these grids by the same
module-map diagrams, now with the additional grid parameter. This proves Cartesian
naturality in every simplicial degree and also compatibility with changes of the
external base on which the smooth towers are defined.

\paragraph{Products of smooth towers.}
For a finite family of presented towers over the same base use the
disjoint union of the projective positions at each edge, pulling each
coordinate back from its factor. The product of closed presentations
is a closed presentation of the product arrow. At a cut it is the
product of the two flags with the corresponding cut. Its marked
conormal path is the external sum of their paths by the cotangent
triangle for a product. Consequently the flag comparison for products
identifies every interval multimap with the tensor product of its
factor multimaps, with the indicated permutation of the inputs.
The units inserted at the projective positions are indexed external
products of the same single-position unit. The states for simultaneous
refinements have one subset of consumed positions in each factor.
Their disjoint union is the subset in the product tower. Taking unions
commutes with restrictions to subintervals, with permutations of the
factors and with forming a product in stages. The graph algebras use
ordered words within a single color. Permutations of projective
positions permute entire colors, including their units and modules,
and preserve the order within each word. These maps of the diagrams of
states give the comparisons for all refinements and their strings.
Equivalently one can index a finite family by a finite set and a
successive formation of products by a chain of its partitions.
Restriction to a subchain takes the corresponding unions of labeled
positions. At each level the indexing category of choices before
taking products is a product of the contractible presentation
categories. This gives the comparisons over every chain of partitions
after descent as well. The empty family gives the unit and the
singleton gives the identity. Thus the smooth transfer diagrams have
the coherences for the symmetric monoidal product.

\subsection{Smooth models of affine towers}\label{sec:universal-transfers}

Work first over a classical affine scheme \(S\), and let
\(\mathcal Q\) be the category of smooth affine finitely presented
\(S\)-schemes. A framed tower \(T_n\to\cdots\to T_0\) has finite
syntomic arrows \(f_i:T_i\to T_{i-1}\) with specified paths
\([L_{f_i}]\simeq 0\) in the algebraic \(K\)-theory space of \(T_i\).
Morphisms are Cartesian maps of towers equipped with identifications
of their framings. All the categories of models and their slices
below retain these identifications and their higher homotopies.

\paragraph{Framings of a fixed family.}
Let \(R\) be a ring, let \(C\) be a finite locally free \(R\)-algebra,
and fix points \(x,y\in K(C)\). For a classical \(R\)-algebra \(A\)
put \(C_A=C\otimes_R A\) and
\[
 F(A)=\operatorname{Map}_{K(C_A)}(x_A,y_A).
\]
This functor is left Kan extended from smooth finitely presented $R$-algebras.
Indeed, use the fixed-family path calculation of
Lemma~\ref{lem:smooth-base-tests}. In that calculation finiteness
and local freeness of $C$ suffice for the path spaces, since they
ensure preservation of closed gluing squares and henselian
surjections under extension of scalars. In this case $C$ is flat, so derived base
change agrees with ordinary tensor product on classical algebras. The same calculation
applies to a finite product of these spaces because the indexing category of smooth
algebras over a given input is sifted. In particular it presents a tower with all its
prescribed paths and all homotopies among the paths.

\paragraph{Affine unframed charts.}
Fix an affine framed tower \(T_\bullet\), an index \(j\), and a
label \(y:T_j\to Y\) with \(Y\in\mathcal Q\). Write \(\mathcal H\)
for the stack of unframed towers of length \(n\) with a \(Y\)-label
on stage \(j\). We need an affine chart \(V\to\mathcal H\) smooth
and finitely presented through the given labelled point, such that
every stage \(V_i\) of its universal tower is in \(\mathcal Q\).
Here \(V_0=V\). The chart need only cover the given point.

For one unlabelled arrow, choose a finite tuple of algebra generators
of the given finite algebra and use the finite syntomic locus of the
Hilbert scheme of points of affine space. Over an algebra, the
tuples generating it form an open in a vector bundle, so this is a
smooth chart for the moduli stack. Both the chart and its universal
finite family are smooth over \(S\). This follows by taking the
frame torsor of the underlying finite locally free algebra and using
the smoothness of the schemes of based finite syntomic algebras and
of such algebras with a point (Stacks Project,
Tags \href{https://stacks.math.columbia.edu/tag/0FL1}{0FL1} and \href{https://stacks.math.columbia.edu/tag/0FL3}{0FL3}).
The bounded-degree Hilbert charts here are quasi-projective over
\(S\). Replace such a chart by an affine vector bundle torsor using
Jouanolou's trick \cite[Proposition 2.20, with trivial group]{transfer-jouanolou}. The chosen point lifts
because its source is affine and the pullback vector bundle has
vanishing first quasi-coherent cohomology. The new universal family
is affine, finite over its base, and smooth over \(S\). Degrees that
vary on the given affine scheme are treated by a finite disjoint
union of charts on its clopen rank pieces.

Inductively take a first chart \(A\to H\) and a chart \(W\) for
the tail through the given point over \(T_1\). Here \(A\) is the
first universal finite family and \(H\) its chart base. Over \(H\)
the combined chart is
\(\operatorname{Res}_{A/H}(A\times_S W)\). This is affine, and
smoothness of the charts over their moduli stacks follows from
smooth lifting under finite locally free Weil restriction. Its first
universal family maps smoothly to \(W\) by evaluation. To check the
last assertion, lift a marked point of \(A\) across a square-zero
extension \(D'\twoheadrightarrow D\) using smoothness of \(A/S\).
The resulting finite \(D'\)-algebra \(E\) has an augmentation to
\(D'\). With \(I=\ker(D'\to D)\), the homomorphism
\[
 E\longrightarrow (E/IE)\times_D D'
\]
is surjective with square-zero kernel. Surjectivity uses the
structure map \(D'\to E\) to correct the value of a lift at the
marked point. A map to \(W\) on the quotient and a prescribed lift
at the marked point therefore extend by smoothness of the affine
scheme \(W/S\). This proves the infinitesimal lifting criterion
for evaluation. The remaining universal stages are base changes of
this smooth evaluation along the stages over \(W\), hence smooth
over \(S\). A label on a single stage is added by the Weil
restriction of \(Y\) along the composite finite locally free map
from that stage. This is again affine and smooth over the preceding
chart, so all universal vertices stay smooth. Since the choices
above comprise finitely many finite-presentation charts, all the
resulting vertices are finitely presented over \(S\).
The diagonal of \(\mathcal H\) is affine since isomorphisms of finite
algebras form an affine scheme, the transition maps of the tower
impose closed equations, and the requirement that the labels agree
is closed since \(Y\) is affine.

\paragraph{Initiality with the framing.}
Write \(\mathcal C_T\) for the category of Cartesian framed maps
from \(T_\bullet\) to framed towers all of whose stages belong to
\(\mathcal Q\). For every \(j\) the functor
\[
 \mathcal C_T\longrightarrow(T_j\downarrow\mathcal Q),
 \qquad W_\bullet\longmapsto(T_j\to W_j)
\]
is initial. To prove this, fix \(y:T_j\to Y\) as above. The
corresponding comma category \(\mathcal D\) has a factorization of
\(y\) through the stage \(W_j\) of every model. Take an unframed
chart \(V\) through the given point as constructed above, and fix
its lift \(T_0\to V\) together with its tower identification. A
global framing of the family over \(V\) is unnecessary.

Let \(\mathcal D^V\) be the category obtained by giving a model
in \(\mathcal D\) a factorization through \(V\) of the unframed
classifying map from its root, compatible with the specified lift of
\(T_0\). Denote forgetting this factorization by \(p\).
There is a functor \(c:\mathcal D\to\mathcal D^V\) that replaces
a root \(W_0\) by \(W_0\times_{\mathcal H}V\) and pulls back the
framing from \(W_\bullet\). The new root is affine by the affine
diagonal. Its projections to \(W_0\) and the corresponding stages
above it are smooth because \(V\to\mathcal H\) is smooth. Thus
it is an allowed model. The projection gives a natural
transformation \(pc\to\operatorname{id}\). For objects equipped
with a map to \(V\), the graph of that map gives a natural
transformation \(\operatorname{id}\to cp\). The induced maps on
groupoidifications are inverse equivalences.

Write \(V=\operatorname{Spec}R\) and \(V_i=\operatorname{Spec}C_i\).
Over \(V\) the presheaf of framing choices is
\[
 P(D)=\prod_{i=1}^{n}
 \operatorname{Map}_{K(C_i\otimes_R D)}
 \big([L_{V_i/V_{i-1}}]_D,0\big).
\]
Here cotangent complexes commute with the indicated base changes
because the tower is flat over \(V\). By the fixed-family assertion
this presheaf is left Kan extended from smooth affine \(V\)-schemes.
Let \(\mathcal I\subset\mathcal D^V\) consist of those objects whose
roots are smooth and finitely presented over \(V\). Their later
stages are smooth over the corresponding \(V_i\), so all belong
to \(\mathcal Q\). The groupoidification of \(\mathcal I\) is
contractible. Indeed, given \(T_0=\operatorname{Spec}D\) with its
specified \(\tau\in P(D)\), it is the homotopy fiber at \(\tau\)
of the smooth left Kan extension formula
\[
 \operatorname*{colim}_{B\to D,\ B\ \mathrm{smooth\ over}\ R}
 P(B)\longrightarrow P(D).
\]
To see this identification, use the category of elements of the
diagram on the left and include the comparison path to \(\tau\).
In scheme variance its indexing category is the opposite of the
algebra-indexed category of elements, with the same
groupoidification.

The inclusion \(\mathcal I\to\mathcal D^V\) is final. For
\(W\in\mathcal D^V\), its category of arrows into \(\mathcal I\)
is the category of smooth-over-\(V\) factorizations of the framed
affine point \(W_0\). Its groupoidification is contractible by
exactly the same homotopy fiber argument, applied to the
\(R\)-algebra of \(W_0\) and its given element of \(P(W_0)\).
The map from \(T_0\) and its comparison path at the new
factorization are obtained by composition. Including these together
with their triangle gives a contractible space of choices.
This step allows the map \(W_0\to V\) of an arbitrary model to be
any morphism. Finality, the contractibility of \(\mathcal I\), and
the two natural transformations above prove that \(\mathcal D\)
is weakly contractible. This proves evaluation initiality.

\paragraph{Consequence for coherent transfers.}
Suppose a functor \(M:\mathcal Q\to\mathcal E\), with \(\mathcal E\)
complete, has a coherent transfer simplex on every framed tower in
\(\mathcal Q\), natural in Cartesian framed maps and compatible with
subsequences and degeneracies. Define on affines
\[
 M^{\mathrm r}(U)=\lim_{(U\to Y)\in(U\downarrow\mathcal Q)} M(Y).
\]
Taking the limit of transfer simplices over \(\mathcal C_T\) now
gives a simplex with vertices \(M^{\mathrm r}(T_j)\). In each
simplicial degree this is the pointwise right Kan extension from
all-vertices-smooth towers. Indeed the opposite direction of the
arrows in a right Kan formula gives exactly models receiving a map
from the given tower. For a Cartesian framed map \(T\to T'\),
precomposition carries \(\mathcal C_{T'}\) to \(\mathcal C_T\) and
induces the graph maps \(M^{\mathrm r}(T_j)\to M^{\mathrm r}(T'_j)\)
on vertices. Restricting models along a simplicial operator gives a
comparison of the resulting simplices which is an equivalence on
every vertex by evaluation initiality. These comparisons compose by
restriction of the indexing diagrams. This gives the entire coherent
system on affine towers, including the base-change squares. In
particular, constructing the all-vertices-smooth input suffices for
framed spans with smooth affine endpoints and possibly singular apex.

\subsection{Correspondences and change of base}

\paragraph{The span functor on affine schemes.}
Apply the preceding right Kan construction with \(M=M_S\) and \(\mathcal E=\mathrm{MS}(S)\). For a framed span with affine vertices the arrow is
\begin{equation}\label{eq:integral-transfer-span}
 M^{\mathrm r}_S(X)\xrightarrow{T_{f,\tau}}M^{\mathrm r}_S(Z)
       \xrightarrow{M^{\mathrm r}_S(g)}M^{\mathrm r}_S(Y).
\end{equation}
For affine smooth \(X,Y\) both end objects are ordinary smooth motives. The grids of
Cartesian maps between framed towers, including the paths comparing framings, give the
double category of arbitrary forward arrows and framed finite syntomic backward
arrows. Transitivity of the cotangent complex composes the framings, with the
additivity simplex on every tower \cite[Appendix B]{cobordism}. The preceding construction
gives its map to the double category of commutative squares in \(\mathrm{MS}(S)\),
reversing the finite syntomic direction. Equivalently, on an \(n\)-simplex of the span
category apply the transfers and the forward maps to its triangular diagram of
iterated pullbacks. Every pasted pullback comparison comes from restriction of the
same grid of towers. The span--squares universal property makes
\eqref{eq:integral-transfer-span} a functor \cite{span-squares}. On the canonically
framed identity the transfer is the identity. Thus the restriction to ordinary graphs
is the prescribed functor. Finite disjoint unions are biproducts of correspondences
and their graph inclusions go to the coproduct inclusions of smooth motives. The empty
object goes to zero.

\paragraph{External products through singular middle schemes.}
For a finite family of affine schemes $(T_i)_{i\in I}$ form
\[
 L((T_i))=
 \lim_{(T_i\to U_i)\in\prod_i(T_i\downarrow\mathcal Q)}
                    M_S\bigl(\textstyle\prod_i U_i\bigr).
\]
Products in this paragraph are over $S$. There are natural maps
\[
 \bigotimes_i M_S^{\mathrm r}(T_i)\longrightarrow L((T_i))
       \longleftarrow M_S^{\mathrm r}\bigl(\textstyle\prod_iT_i\bigr).
\]
The first map tensors the component cones. The second restricts the
cone along the functor taking products of smooth tests. At smooth
affine $T_i$ both maps are equivalences by the initial identity
models. For a family of towers compute the middle diagram by taking
the limit over their independent model categories. The product of the
vertex evaluation functors is initial, so this gives the displayed
middle value at every vertex. On these models the smooth product
comparison gives the first map on transfer diagrams. Taking the
product of models gives a model of the product tower and gives the
second map on these diagrams. The two comparisons also act on maps
of towers and on the grids defining spans. For a chain of partitions
of $I$, form these limits with independent smooth models for the
blocks at each level. Along each refinement restrict the cone by the
product-of-models functor, or tensor its component cones.
The maps to each final independent model are the same tensor products
of cone projections with their canonical associativity. The
universal property of the limits therefore supplies the comparisons
on the entire chain. Permuting $I$ just reindexes these diagrams.
After evaluation on spans the vertices are smooth endpoints, where
all the comparisons are equivalences. These diagrams, including the
empty family, give a strong symmetric monoidal functor there. This
argument does not require tensor products to commute with the limits
defining singular-vertex objects.

\paragraph{Arbitrary smooth endpoints over an affine base.}
Extend the affine functor by colimits to additive presheaves on the framed
correspondence category of smooth affines. Localize this presheaf category at graph
Nisnevich covering diagrams. The extended functor factors through this localization,
since its values on graphs are the smooth motives, which satisfy the covering colimit
formula. For any smooth \(Y/S\) take the image of its framed representable, restricted
to affine tests, in this localization. This definition is functorial in arbitrary
framed spans with smooth endpoints.

Here is why it gives back \(M_S(Y)\) on graphs. For a finite Nisnevich cover \(V\to
Y\), written as one map by taking the finite disjoint union, the \v{C}ech diagram in
the label of the restricted representable is a covering colimit after graph Nisnevich
localization. On underlying graph presheaves one can fix the finite support with its
framing and vary just its label. Each henselian local test has a finite support which
is a finite union of henselian local schemes. Its label therefore lifts to the cover,
and finite presentation descends the lift to a Nisnevich neighborhood. Over fixed
framed support the iterated intersections are the iterated spaces of lifts of the
label. This proves that the covering sieve has locally full image and the \v{C}ech
realization gives its image, retaining the whole framing space \cite[Proposition
2.3.1(iii)]{cobordism}. Here the comparison of graph Nisnevich localization with underlying
sheafification works on the affine basis as well. Indeed, the proof of
\cite[Proposition 3.2.14]{framed} uses the preservation of covering sieves by the free
framed presheaf functor. The preceding lifting argument applies on that basis, which
is closed under finite sums. In more detail, the free-then-forget monad on additive
graph presheaves preserves sifted colimits. Its graph-localized value inverts the
covering generators, including after adjoining any representable as a disjoint summand
(adjoin the identity cover of that summand). Additive presheaves are sifted colimits
of representables. Coproducts and geometric realizations generate the pushouts of
these generators, giving preservation of their saturated localization. Sheafifying the
simplicial free resolution therefore detects framed Nisnevich equivalences on
underlying graph presheaves. This reasoning uses only covering sieves and their
\v{C}ech nerves. For separated \(Y\), take a finite affine open cover and its affine
intersections. In general its intersections are separated, and their affine covers
give the same result. Ordinary graph descent now identifies the constructed value
naturally with \(M_S(Y)\).

\paragraph{Base change.}
For a morphism \(b:S'\to S\) between affine bases and an affine \(T/S\), set \(T'=T\times_S S'\) and introduce
\[
 D_b(T)=\lim_{T\to U,\, U\ \mathrm{smooth\ affine}/S}
                   M_{S'}(U\times_S S').
\]
There is a natural diagram
\begin{equation}\label{eq:integral-transfer-base-change}
 b^*M_S^{\mathrm r}(T)\longrightarrow D_b(T)
                 \longleftarrow M_{S'}^{\mathrm r}(T').
\end{equation}
The left arrow applies pullback to the cone, and the right arrow restricts the cone
over smooth \(S'\)-tests to base changes of smooth \(S\)-tests. For a tower the two
maps extend to its entire transfer simplex. Indeed initiality of the vertex evaluation
holds for any coefficient diagram, and the smooth transfer simplices from
\eqref{eq:integral-transfer-smooth}, including their framings and projective units,
pull back together. The same restriction of cones works on Cartesian grids, on forward
maps and on a chain of base maps. Hence \eqref{eq:integral-transfer-base-change}
compares the span functors. Both arrows are equivalences at smooth affine endpoints by
the initial identity test. This proves base change there without commuting \(b^*\)
with infinite limits of singular motives. Nisnevich graph descent extends it to all
smooth endpoints, with the comparisons for composite base maps given by the iterated
restrictions of the same cones.

Finally \(\mathrm{MS}(-)\) satisfies Zariski descent \cite{ati}. For a direct
verification, glue Nisnevich sheaves and their structure maps over the open cover, and
impose elementary blowup excision and projective-line stability locally. For a
classical qcqs \(S\), take its full basis of affine opens \(U\). Restrict
correspondences to \(U\) and use the functors already constructed. Their comparisons
\eqref{eq:integral-transfer-base-change} give a compatible cone. Since
\(\operatorname{Fun}(\operatorname{Corr}^{\mathrm{fr}}(\operatorname{Sm}_S),-)\)
preserves limits, this cone gives \(F_S\). The full basis includes the affine
refinements of every overlap. The same comparison on affine opens in the source
mapping into affine opens of the target gives arbitrary base change. Graph
normalization and the finite-sum property can be checked on this basis.

On affine endpoints the Day extension is strong symmetric monoidal
by the product calculation. Products of affine open covers and their
iterated intersections give the same assertion on arbitrary smooth
endpoints by the preceding descent argument. The base-change cones
for $b$ and for finite products are compatible since base change takes
the product of the chosen models to the product of their base
changes. Descent of the symmetric structure amounts to applying the
same limit argument to finite families and chains of their partitions.
The stable Day extension inverts graph Nisnevich and elementary
blowup relations since its value on each of the graph diagrams is the
original smooth motive diagram in $\mathrm{MS}(S)$.
After \(\mathbb A^1\)-localization it also inverts the graph affine-line
projections, and takes the reduced graph projective line to the
invertible Tate sphere. It therefore factors through stable framed
motivic spectra. Composing with the graph functor from ordinary stable
motivic spectra gives the identity by their graph and projective-line
stabilization presentation. The graph functor is an equivalence by
framed reconstruction \cite[Theorem 18]{reconstruction}. This proves
the assertion about the classical framed suspension spectrum and
finishes the proof of Proposition~\ref{prop:raw}.

\subsection{Finite syntomic transfers with a coherent orientation}
\label{sec:arithmetic-transfers}

\begin{proposition}[Transfers on cobordism modules]
\label{prop:integral-syntomic-transfers}
Write $R_S=\mathrm{MGL}^{\mathrm{MS}}_S$ for the Thom cobordism algebra in
$\mathrm{MS}(S)$. There is a finite-sum-preserving strong symmetric
monoidal functor
\[
 \operatorname{Corr}^{\mathrm{fsyn}}(\operatorname{Sm}_S)
 \longrightarrow \operatorname{Mod}_{R_S}(\mathrm{MS}(S)),\qquad
 X\longmapsto R_S\otimes M_S(X).
\]
It commutes with arbitrary change of classical qcqs base. After
restriction to framed correspondences it agrees with extension of
scalars applied to Proposition~\ref{prop:raw}. In particular the
cohomology of every $R_S$-module has finite syntomic transfers,
including on all its Tate twists.
\end{proposition}

\begin{proof}
Put $P_T^R=R_T\otimes P_T$ on a base $T$. Tensor products of
modules in this proof are over $R_T$. In the rank-zero Thom colimit
defining $R_T$ the structure map for a virtual bundle $v$ gives an
$R_T$-linear equivalence $R_T\otimes J_T(v)\to R_T$. The maps for
$v$ and $-v$ multiply to the map for zero, and this supplies its
inverse after the Thom tensor identifications. The commutative Thom
colimit furnishes the multiplication and its coherences for all
finite lists, permutations and pullbacks
\cite[Section 7]{ahi}. Equivalently, the composite of the
connective $K$-theory spectrum with the Picard spectrum of
$R_T$-modules, restricted to the fiber of the rank, has a specified
nullhomotopy. The locally constant rank is onto, using trivial
bundles on the open-and-closed rank pieces. The cofiber of its fiber
is therefore the Eilenberg--Mac Lane spectrum of locally constant
integer ranks. The $R_T$-linear Thom map factors through it with
the specified comparison, and rank one maps to $P_T^R$.
This identifies all Thom twists of rank $a$ with $(P_T^R)^{\otimes a}$
as a multiplicative system, including the symmetry on several
rank twists.

Here is the unmarked closed-flag construction. For a list of
codimensions of total $r$, take the operation spectrum with source
$R_T\otimes M_T(X)$ and target
$(P_T^R)^{\otimes r}\otimes (R_T\otimes M_T(Y))$, over flags with
no ambient bounding bundles or paths. Evaluate on the split flag over
the bottom with conormal pieces $G_j$, take the quotient supported at
the zero section, and precompose with the projective Thom comparison.
Cancel $(P_Y^R)^{\otimes r}$. This yields a pullback-natural
endomorphism of $R_Y$ on each such list of bundles. Conversely compose
the oriented single Gysin map of the total immersion with the smooth
pushforward of this scalar. These assignments are inverse on
operation spectra. Indeed, in the simultaneous deformation of
Section~\ref{sec:marked-flag-transfer} the bottom conormal
$N\otimes\mathcal O(1)$ has its oriented rank-$r$ twist, pulled
back from $Y$. Thus the bottom of the deformation can be projected
to $Y$ with this fixed twist. The strict transform has empty bottom
and yields the factorization through its cofiber. The blowup square
gives as before a fiber sequence with first term the oriented normal
Thom motive and with last term the ordinary parameter quotient
$M_T(X)\otimes (M_T(\mathbb P^1_T)/M_T(0))$ after extension of
scalars. The fiber at $1$ has the supported nullhomotopy furnished by
Gysin at $\infty$. Its lift is the single-immersion Gysin map by
applying the construction to that map and using the zero-section
normalization. In the Rees family the extraction is an endomorphism
of the oriented unit over $Y\times\mathbb P^1$. Evaluation at $0$
and $1$ agrees by the projective-line section homotopy. This
identifies extraction on the filtered and split normal flags. The
argument is natural on diagrams, hence identifies the operation
spectra, including their homotopies.

For cuts, first puncture the normal block on either side of the cut.
Their total cofiber is the product of the supported Thom quotients.
The projective comparisons on these quotients multiply. The extracted
scalar of a cut is consequently the product of its two scalars.
Regrouping blocks takes unions of the punctured opens. For independent
flags one uses an open for every block of every factor. The iterated
cofibers and the Thom multiplication then identify the product
normalization on every chain of partitions. As in the marked
construction the fibers of extraction over the specified unit
normalizations are contractible. Lifting that system on cuts and
products gives the unmarked normalized operations with their higher
composition. Pull this system back to marked flags and apply the
coherent orientation to reintroduce the arbitrary source twists.
Its normalization is the same unit as that for the extension of
scalars of the framed system. The marked extraction argument works
in $R$-modules by applying the same cofiber sequences, smooth
pushforwards and Thom inverses there. It identifies the two systems
over all cuts and products with the given normalizations.

For a finite syntomic map $f:Z\to X$ between smooth affine schemes
present it by $i=(f,s):Z\hookrightarrow X\times W$ as before.
Now $N_i$ and $s^*\Omega_{W/S}$ have the same rank. Formula
\eqref{eq:integral-transfer-smooth} in $R$-modules uses the oriented
rank cancellation at its last step. The diagonal action and its unit
are constructed from the unmarked normalized operations just proved.
The same graph-unit substitutions and diagrams of projective
positions descend this formula to smooth unframed towers and their
products. After giving the tower a framing, the comparison of the
two systems just obtained identifies its formula with the scalar
extension of the framed formula. Indeed, on a virtual class of rank zero,
the coherent Thom trivialization is natural for every path to zero.

For an arbitrary affine unframed tower, use the affine charts of
Section~\ref{sec:universal-transfers} and the same category of
models, dropping the framing presheaf. In the initiality proof the
presheaf of choices $P$ is now constant at a point. The remaining
steps are the chart pullback, the smooth-model contraction, and the
limit of transfer simplices. Applied to the unframed and framed
models together this procedure respects forgetting a framing by restricting
the cone of unframed models to the image of the framed models. At
each vertex the change of cones is an equivalence by evaluation
initiality for the two model categories. To compare extension of
scalars with the framed limit, first apply $R_S\otimes-$ to its
cone and pass to the common limit of the extended component motives.
This comparison is an equivalence at smooth endpoints by their
identity models. This gives the asserted comparison on spans without
requiring extension of scalars to preserve singular-vertex limits.
The product cones, Nisnevich label descent and Zariski descent of
modules over the cartesian algebra $R_S$ give the statement for
arbitrary smooth endpoints over every classical qcqs $S$.

For $E\in\operatorname{Mod}_{R_S}(\mathrm{MS}(S))$, apply the
contravariant mapping-spectrum functor
$\operatorname{map}_{R_S}(-,E)$ and use free-module adjunction.
The result evaluates to $\operatorname{map}(M_S(X),E)$ on $X$.
It applies as well after any Tate twist of $E$. The hypothesis here
is a module structure in the stable infinity-category. The
homotopy-category universality for a first Chern class
\cite[Theorem 7.5]{ahi} by itself supplies no chosen coherent
module action.
\end{proof}

\paragraph{A ramified example.}
Take \(S=\operatorname{Spec}\mathbb F_p\) and \(f:\mathbb A^1_u\to\mathbb A^1_t\),
\(t=u^p\). Embed its graph in \(\mathbb A^1_t\times\mathbb P^1\) using the coordinate
\(u\). The affine presentation has conormal generator \(u^p-t\) and differential
generator \(du\). Together these give the framing by additivity for the complex
\[
 [\,\mathcal O\xrightarrow{0}\mathcal O\,]
\]
in degrees \(-1,0\). Formula \eqref{eq:integral-transfer-smooth} with \(Q=\mathbb
P^1\) is its integral transfer. Pulling back at \(t=0\) gives the framed support
\(\operatorname{Spec}(\mathbb F_p[u]/(u^p))\) and its label in \(\mathbb A^1_u\). The
map of this span is \(T_{f,\tau}\circ M_S(0)\) by the Cartesian comparison. This
calculation uses the vanishing differential to describe the complex and uses its two
specified bases to trivialize its class in \(K\)-theory.

\section{The exterior product with a smooth label}\label{sec:labelled-cone}

We continue to work over classical qcqs schemes. Put
$A_{n,S}=K_{n,S}(-,S)$. The issue in this section is a label
on the support itself. For an individual span $X\leftarrow Z\to Y$
its label need not extend to a map $X\to Y$. We use auxiliary
finite syntomic schemes carrying the label and record the derived
zero on which the framing is given.

\begin{proposition}[The exterior product with a smooth label]\label{prop:labelled-strength}
Let $S$ be a classical qcqs scheme and let
$F:\mathcal P_S\to\mathrm{MS}(S)$ be a colimit-preserving strong
symmetric monoidal functor which inverts Nisnevich equivalences and
whose restriction to smooth graphs is the motive $h_S(Y)\mapsto M_S(Y)$. Use integral coefficients in $\mathrm{MS}(S)$.
For every smooth finitely presented $Y/S$ and $n\geq0$, exterior
product induces an equivalence
\begin{equation}\label{eq:label}
 F(A_{n,S})\otimes M_S(Y)\longrightarrow F(K_{n,S}(-,Y)).
\end{equation}
For every $B\in\mathcal P_S$ it also induces an equivalence
$F(A_{n,S})\otimes F(B)\to F(\widetilde D_{n,S}B)$.
For the family $F_S$ of Proposition~\ref{prop:raw} these equivalences
commute with pullback in $S$.
\end{proposition}

The case $n=0$ is the Yoneda product. For $n>0$ we give the projective
resolution and construct an inverse to the specified exterior product
on affine noetherian bases of finite Krull dimension. We then pass
to all $S$ using a smooth affine model for a label and evaluate its
projective resolution in the given target $\mathrm{MS}(S)$.

Denote by $\mathrm{FQSm}^n(Y)(X)$ the
space of finite quasi-smooth derived $X$-schemes $Z$ of virtual
dimension $-n$, equipped with a map $g\colon Z\to Y$. Forgetting the path in $K(Z)$
gives a map $K_n(-,Y)\to \mathrm{FQSm}^n(Y)$ of framed presheaves.

\subsection{A resolution by projective families}

In this construction $B_0$ is an affine noetherian scheme of finite Krull dimension
and $Y$ is smooth over $B_0$. We apply it in particular to smooth finitely presented
affine schemes over $\mathbb Z$ and to spectra of fields. Write $h,F,M,A_n,K_n$ for
the constructions over $B_0$.

For an affine test $X$ and an integer $q\geq0$, set
\[
 S_q=\mathbb P^q_X,\qquad
 V_q=\operatorname{Tot}_{S_q}(\mathcal O(-1)^{\oplus n}).
\]
Let $C_q$ be the affine cone over $X$ on the Segre embedding of
$\mathbb P^q\times\mathbb P^{n-1}$. The projection $V_q\to C_q$
is projective, is an isomorphism off the vertex $X$, and has zero
section $S_q$ as its fiber there. Write $C_q^h$ for henselization
along the vertex and $V_q^h=V_q\times_{C_q}C_q^h$. For $q=0$ the
contraction is the identity on affine $n$-space.

An object of $R_q(Y)(X)$ consists of $(Z,g)\in \mathrm{FQSm}^n(Y)(X)$, a finite
quasi-smooth scheme $W\to V_q^h$ of virtual dimension $-n$, a map
$W\to Y$, and a specified equivalence over $S_q$ and $Y$
\[
 W\times^{\mathrm R}_{V_q^h} S_q
       \simeq Z\times_X S_q .
\]
We require a representative on a pointed affine \'etale cone
neighborhood for which $W\to S_q$ is quasi-finite near the marking.
Neighborhoods can be taken to have vertex fiber exactly $X$. All
maps of the data preserve the map to $V_q^h$ and the marking,
including its label. An order-preserving injection $[p]\to[q]$ gives
a coordinate-face embedding. Derived restriction along
$V_p^h\to V_q^h$ gives the face map $R_q(Y)\to R_p(Y)$.
Henselization along the vertex commutes with the finite base change
of cones for a coordinate face \cite[Tag 0DYE]{stacks}.

These constructions give an augmented semisimplicial framed presheaf
$R_\bullet(Y)\to \mathrm{FQSm}^n(Y)$ on the affine basis. For a framed span,
pull back along its right leg and compose along its finite syntomic
left leg. The latter is another finite base change on the cones.
More explicitly, a pointed affine \'etale model over the source of a
finite syntomic left leg gives a pointed affine \'etale neighborhood
of the target cone by Weil restriction along its finite locally free
change of cones. The evaluation map after base change is \'etale.
Quasi-finiteness near the marking is preserved by this pullback and
composition. These operations have the canonical base-change
identifications on strings of spans. Use the same definitions on
possibly singular intermediate affine schemes when composing.
Define
\[
 R'_q(Y)=R_q(Y)\times_{\mathrm{FQSm}^n(Y)}K_n(-,Y).
\]
The path in $K$ on this last object belongs to the marked zero
scheme $Z$.

\begin{lemma}\label{lem:cone-hypercover}
The augmentations $|R_\bullet(Y)|\to\mathrm{FQSm}^n(Y)$ and $|R'_\bullet(Y)|\to
K_n(-,Y)$ are Nisnevich equivalences on the finite-dimensional noetherian models
$B_0$. They induce equivalences after integral graph realization and after any framed
realization that inverts Nisnevich equivalences.
\end{lemma}

\begin{proof}
Test the first map at the henselization $X=\operatorname{Spec}A$ of a smooth $B_0$-test at a point, with closed point $x$ and residue field $\kappa$. The ring $A$ is noetherian.
Fix $(Z,g)$. The relative homotopy matching object in degree $q$ is
indexed by the nonempty proper subsets of $\{0,\ldots,q\}$.
A matching point specifies the finite schemes on all coordinate
faces, their coherent identifications on intersections, and their
markings by the restrictions of $(Z,g)$. Let $B\subset S_q$ be the
union of the coordinate hyperplanes and put
\[
 \Pi=S_q,\qquad V=V_q^h,\qquad T=\Pi\cup(V|_B)\subset V.
\]
Take $B=\varnothing$ in degree zero. Coordinate-face unions are
iterated closed pushouts of their faces along the indicated
intersections since in affine coordinates the corresponding ring fiber
products are along surjections and compute derived pullbacks.
The same reasoning applies to the union defining $T$. First glue the
face data over $V|_B$, then glue to $Z\times_X\Pi$ on the zero
section along $B$. Closed gluing for spaces of quasi-smooth schemes
\cite[Lemma 2.3.4]{cobordism} yields a finite quasi-smooth $D\to T$.
Finiteness may be checked on the affine closed-gluing squares, or
by properness and quasi-finiteness on their closed pieces. The
domains form the corresponding pushout. This follows on affines by tensoring the
defining finite fiber product of base rings with the glued algebra
and using exactness on derived modules. Thus the maps to $Y$ glue as
well. In particular $D$ realizes the higher identifications in the
matching point.

The henselized cone is a henselian local ring since its vertex
quotient $A$ is henselian local. The scheme $D$ is proper over
$C_q^h$. Its closed fiber has underlying space
$|Z_x\times_{\kappa}\mathbb P^q_\kappa|$, with the label induced
by $g$. Split off its parts according to the finitely many local
factors of $Z_x$ by proper henselian specialization
\cite[Tag 0CT9]{stacks}. For each part choose an affine open
$Y_0\subset Y$ about the image of the corresponding support point.
The entire part maps into $Y_0$, since the proper image of the
closed complement misses the closed point of the cone. Treat each
factor separately and take their disjoint union. Shrink $Y_0$ to
have constant relative dimension $d$ over $B_0$.

Let $J$ be the vertex ideal. It generates the zero-section ideal
on $V$. In positive degree $j$, the associated graded of
$\mathcal O_T$ for the $J$-filtration is
\[
  J^j\mathcal O_T/J^{j+1}\mathcal O_T
       \simeq \mathcal O_B(j)
               \otimes_{\mathbb Z}\operatorname{Sym}^j((\mathbb Z^n)^\vee).
\]
This follows using the polynomial grading on the vector bundle
before flat henselization. The boundary has degree $q+1$. The exact
sequence with terms $\mathcal O_{\Pi}(j-q-1)$, $\mathcal O_{\Pi}(j)$ and
$\mathcal O_B(j)$ therefore gives
$H^i(B,\mathcal O_B(j))=0$ for $i>0$ and $j\geq1$. These cohomology assertions are computed by extending scalars
from projective space and its coordinate boundary over $\mathbb Z$. The sections have their usual monomial basis modulo the boundary equation $x_0\cdots x_q$, so degree-zero direct image commutes with the required base changes.
For $q=0$ the positive graded pieces on $T$ are zero.

We use the following consequence twice. Let $L$ be smooth affine
of finite presentation over $X$ and let $K$ be perfect on $L\times_X T$, with derived zero-section
restriction pulled back from a connective complex on $L$. Then
sections in homotopy degree zero on $L\times_X\Pi$ lift to
$L\times_X T$. Indeed the graded calculation kills $H^1$ after
derived tensor of $K$ with each successive graded piece. Hence an
$H^0$ class lifts successively through the ordinary infinitesimal
quotients, with $K$ restricted to them by derived tensor. The
Milnor exact sequence lifts the compatible classes to $H^0$ of
the derived inverse limit. The scheme $L\times_X T$ is proper over
the affine noetherian $L\times_X C_q^h$ for the choices of $L$
below. The theorem on derived formal functions identifies this inverse limit with
the derived $J$-completion of $R\Gamma(K)$
\cite[Tag 0A0H]{stacks}. Its $H^0$ is the completion of a finite
module. Restriction to $L\times_X\Pi$ factors through reduction
modulo $J$, which does not change on completion. Thus the lift is
algebraic.

Choose a closed embedding $Z\to\mathbb A^m_X$ and take its graph
with the smooth label in $N=Y_0\times_{B_0}\mathbb A^m_X$.
The scheme $N$ is smooth of relative dimension $d+m$ over $X$.
The conormal of the resulting quasi-smooth closed immersion has
rank $r=d+m+n$ and is free on the semilocal $Z$. Choose $r$
sections in homotopy degree zero of its derived ideal lifting a
conormal basis. These exist by affineness and the conormal
Hurewicz map. Their Koszul locus receives a map from $Z$ which is
an equivalence near $Z$. This is the local presentation of a
quasi-smooth closed immersion \cite[\S2.4 and proof of Lemma
2.5.2]{cobordism}.

Apply the lifting calculation first to $(D\to T)_*\mathcal O_D$.
This is perfect since the finite quasi-smooth morphism is proper
and perfect. Lift the $m$ affine coordinates of the embedding,
retaining paths to their prescribed restrictions. Together with
the label this gives a finite map $a\colon D\to N\times_X T$.
Use the graph to see finiteness. Its direct image of the structure
sheaf is again perfect, since the graph is a section of a smooth
morphism. Apply the lifting calculation over the affine base $N$
to
\[
 \operatorname{fib}(\mathcal O_{N\times_X T}\longrightarrow
                                  a_*\mathcal O_D).
\]
Its derived restriction over the zero section is the pullback of
the connective derived ideal of $Z\to N$. Lifting the $r$ classes
in this ideal lifts both functions and their nullhomotopies on
$D$. The resulting single map from $D$ to the Koszul locus on
$N\times_X T$ is an equivalence near the marked support.
Indeed the comparison is an equivalence on the zero section near
$Z$, and derived Nakayama applies to its bounded coherent cofiber.

The underlying functions extend from $N\times_X T$ to
$N\times_X V$. Under the affine projection of the vector bundle
before henselization the ideal of $T$ has degree-$j$ part
$\mathcal O_{\Pi}(j-q-1)\otimes_{\mathbb Z}\operatorname{Sym}^j((\mathbb Z^n)^\vee)$
for $j\geq1$, and no degree-zero part. These have vanishing $H^1$,
also after affine base change to $N$ and flat base change to
$C_q^h$. Descend the functions to a pointed affine \'etale cone
neighborhood. Their Koszul scheme has relative virtual dimension
zero over $\Pi$.

We perturb the $r$ equations one at a time by functions vanishing on $T$. Write $U$
for the open of the geometric parameter family away from the zero section and the
preimage of $B$, on the chosen finite-type cone neighborhood over $\kappa$. Its map to
the affine scheme $N_x\times_{\kappa}(C_q)_x$ is quasi-finite. Choose affine
coordinates $s_1,\ldots,s_v$ on that scheme and generators $g_1,\ldots,g_w$ for the
ideal of the cone on $B$, using the vertex ideal if $q=0$. Their pullbacks $g_a$
vanish on $T$ and have no common zero on $U$. These functions can be chosen on the
model before reduction to $\kappa$.

Fix the preceding equations and their partial zero locus on $U$. Write $f$ for the
next equation. There is a uniform integer $D\geq1$ with the following property. On a
finite affine atlas of the current locus over affine charts of the parameter $\Pi_x$,
take closed affine embeddings in which $f,g_a,s_j$ are coordinates, by adjoining their
graphs. For every geometric parameter point the projective closures of the irreducible
components on these affine charts have degrees at most $D$. Indeed the number and
degrees of the defining polynomials in the affine variables admit fixed bounds, which
persist under specialization. Homogenize them and intersect successively with their
hypersurfaces. A component contained in the next hypersurface retains its degree. On
any other component the sum of degrees of the resulting components is at most its
degree times that of the equation, by B\'ezout. Discarding components at infinity
preserves the bound.

Order the pairs $(a,j)$ and number them $1,\ldots,wv$. Put $B'=4D+2$ and replace $f$ by
\[
 f+\sum_{a,j}g_a s_j^{(B')^{\operatorname{index}(a,j)}} .
\]
This equation is defined over $\kappa$ and preserves the entire boundary prescription.
We claim it contains no positive-dimensional irreducible component of a geometric
fiber of the current locus on $U$. Intersect the projective closure of such a
component on one of the affine charts with general hyperplanes over the algebraically
closed geometric residue field to obtain an integral curve $C$ of degree at most $D$
meeting the affine open densely. Here one may take any component of the general
one-dimensional section meeting that open. The quasi-finiteness of the map given by
the $s_j$ implies that some $s_j$ is nonconstant on $C$, and some $g_a$ is nonzero
there. On the smooth projective normalization of $C$, each nonzero function in the
list $f,g_a,s_j$ is a ratio of two linear coordinates on $C$. Its orders of zeros and
poles are bounded in absolute value by $D$, the upper bound on the degree of the
pulled-back hyperplane bundle.

At a pole of a nonconstant $s_j$, let $m$ be the greatest index for which the
corresponding $g_a$ is nonzero on $C$ and the corresponding $s_j$ has a pole there.
The term of index $m$ has pole order at least $(B')^m-D$. The terms with a smaller
index have pole order at most $D(1+(B')^{m-1})$. A term of larger index is zero or has
pole order at most $D$, as does $f$ if it is nonzero. The unique largest pole thus
survives in the sum. This proves the claim without any cardinality hypothesis on
$\kappa$.

Recompute $D$ after each cut. The initial geometric parameter fibers have dimension at
most $r$ on $U$, and each cut reduces the dimension of every positive-dimensional
component by at least one. After the $r$ cuts all these fibers are at most
zero-dimensional. The displayed perturbations lift to $A$ using the chosen coordinates
and ideal generators. On $B$ the equations already give the prescribed quasi-finite
neighborhood of the mark. On the zero section the zeros near the mark are finite over
each parameter. Consequently the perturbed locus is quasi-finite at the whole marking
over $x$. The non-quasi-finite locus on the mark has proper image in the local $X$, so
it misses the entire marking.

Take the resulting quasi-finite open near the marking on an
algebraic cone neighborhood. It is syntomic by
\cite[Lemma 2.2.1]{cobordism}. Pull back to the henselized cone. In its
closed fiber the part supported on $Z_x\times\mathbb P^q_\kappa$
is open by the Koszul comparison and closed by properness. By
\cite[Tag 0CT9]{stacks} it lifts to a proper open-and-closed
part over $C_q^h$. This proper part is unique because the difference of
two such clopen parts would be proper and would miss the closed
fiber. It is proper over $V$ by separation of $V$ over the cone, and quasi-finite over $V$ by construction, hence finite
there. This gives the required $W$. Its restriction to the faces
agrees with their prescribed finite models, since the Koszul
comparison over the entire $T$ identifies them near the marked
fiber, and both proper parts have their entire closed fiber
there. Restricting that comparison retains its higher face
identifications. All schemes, maps and finite matching data
descend from henselizations by finite presentation.

Thus every relative homotopy matching map is an effective
epimorphism on the stalk. An augmented semisimplicial hypercover
of spaces realizes to its augmentation, by freely adjoining degeneracies
and applying hypercover descent in spaces. The same holds for
$R'_\bullet(Y)$ since the relative matching condition is preserved by
base change.

There is one point about the colimit denoted by the bars in the
statement. Framed correspondences form a semiadditive category.
An additive presheaf of spaces on it has a canonical pointwise
commutative monoid structure, whose addition is induced by the diagonal
into the biproduct in the source. Equivalently, one can take
finite-sum-preserving presheaves with values in commutative monoids in
spaces. Their colimits are computed pointwise in commutative monoids,
because coproducts of finitely many monoids are also products. Passing
to a henselian stalk commutes with these colimits. To compute the
particular semisimplicial colimit, model a commutative monoid by its
special $\Gamma$-space, whose value on a pointed set with $d$ nonbasepoint
elements is the $d$th power of its underlying space. Each finite
power of our augmentation is again a hypercover of spaces. Realizing
at every such pointed set therefore gives the $\Gamma$-space of the
augmentation, which already satisfies the product identities.
Consequently the colimit in commutative monoids has the asserted value.
All Nisnevich stalks on the finite-dimensional noetherian test basis have now been
covered. Finite-dimensional noetherian smooth tests have finite Nisnevich homotopy
dimension and form a basis, so stalks detect the asserted Nisnevich equivalence. For
graph realization take the associated connective spectra of the additive group
completions. These operations and realization are compatible with Nisnevich
localization as in Lemma~\ref{lem:smooth-base-tests}. For framed realization use the
Nisnevich equivalence just proved and the hypothesis on the realization.
\end{proof}

\subsection{Evaluation and the two composites}

An Euler presentation on a test $U$ is a separated quasi-finite
syntomic $W\to U$, a line bundle carrying $n$ sections on $W$,
and a map $W\to Y$, such that the derived zero $Z\to U$ is finite.
For the following construction retain a degree-$n$ framing of
$Z/U$. Take germs under \'etale neighborhoods inducing equivalences
on the marked zero with its label and framing. Denote the resulting
presheaf by $H^{\mathrm{fr}}_n(Y)$. A presentation in $R'_q(Y)(X)$ gives an
Euler germ on $X\times_{B_0}\mathbb P^q_{B_0}$. To obtain it, choose a finite-type
pointed \'etale cone model, restrict to its quasi-finite syntomic
open near the zero, and retain the pullbacks of the $n$ tautological
sections of $\mathcal O(-1)$. Two such representatives agree in
the germ. The marking identifies their zero with
$Z\times_{B_0}\mathbb P^q_{B_0}$. This gives face-compatible evaluations
\[
  R'_q(Y)\otimes h(\mathbb P^q)\longrightarrow H^{\mathrm{fr}}_n(Y)
\]
after Nisnevich localization. By the Day convolution adjunction this amounts to
a framed natural map into $X\mapsto H^{\mathrm{fr}}_n(Y)(X\times_{B_0}\mathbb P^q_{B_0})$.

We construct a map after realization
\begin{equation}\label{eq:framed-germ-map}
 F(H^{\mathrm{fr}}_n(Y))\longrightarrow F(A_n\otimes h(Y)).
\end{equation}
First use presentations finite syntomic over $U$. Choose a framing
$\rho$ of $W/U$. This is possible Nisnevich locally because a
finite algebra over a henselian local ring is semilocal and
$[L_{W/U}]$ has rank zero. Subtract the restriction of $\rho$
from the marked framing using cotangent transitivity. This gives
$\kappa\in A_n(W)$ on $Z/W$. Write $y\colon W\to Y$ for the
label. The term in the Day tensor product is given by the span
\[
 U\xleftarrow{\,\rho\,}W
       \xrightarrow{\,\Delta\,}W\times_{B_0}W
\]
together with $\kappa$ on the first factor and the graph of $y$
on the second. This formula applies to singular affine $W$.
Indeed, extend along the inclusion of smooth affine framed tests
in all affine framed tests by left Kan extension. This extension
preserves the Day product and its restriction to the small category
is the identity, by the symmetric monoidal universal property of
Day convolution \cite[\S4.8]{higher-algebra}. Its value for $A_n$ on an affine $W$ is the actual
$K_n(W,B_0)$ by the smooth left Kan extension calculation of
Lemma~\ref{lem:smooth-base-tests}. More
explicitly, ordinary smooth left Kan extension and framed left
Kan extension followed by evaluation agree on a framed representable
by the degree-zero calculation there, hence agree on spherical
presheaves by sifted colimits. Apply the degree-$n$ calculation to
$A_n$. The same affine-basis computation permits a smooth label $Y$
which is not affine, by target Nisnevich descent.

The choices of $\rho$ form a torsor under $\Omega K(W)$. For an
identity-span loop $\delta$ on $W$, one has
$\Delta\circ\delta=(\delta\otimes\mathrm{id})\circ\Delta$
in framed correspondences, with the canonical coherences of
exterior product. A change of $\rho$ by $\delta$ can therefore
be moved to the first Day factor, where it cancels the opposite
change of the relative framing of $\kappa$. This identity is
natural in the space of loops since on a string of changes it adds
their paths in $K(W)$ and subtracts precisely the same string
on $Z$. It gives descent along the \v{C}ech nerve of the
Nisnevich effective epimorphism that chooses $\rho$. Composition
with a framed span is the same pullback and composite transfer in
this formula, so the descended map respects framed transfers.

To pass to germs, the finite chart where the $n$ sections have
empty zero maps to the basepoint since $\kappa$ is empty. The
cofiber of that subchart in the additive stabilization of the
finite chart computes the stabilized Nisnevich germ presheaf.
Indeed, over a henselian local test keep the finite local factors
of a separated quasi-finite presentation whose closed points meet
the finite zero. They contain the whole zero and form a canonical
representative of the germ by henselian decomposition
\cite[Tag 04GJ]{stacks} and Zariski's main theorem. An \'etale germ
map is an isomorphism of these retained finite factors since there it
is finite \'etale and has degree one at the closed points. The
inclusions of retained factors give the comparison with the
localized groupoid, including the inherited marking. For finite
presentations the other factors are exactly the empty-zero
subchart, independently under disjoint union. Group completion turns the product decomposition into a biproduct, so
the cofiber of the inclusion of the empty-zero factor is the retained
factor. A colimit-preserving functor from additive framed presheaves to
a stable category factors through additive group completion, by the
universal property of the latter. The stalk calculation therefore
gives the cofiber after applying $F$. This proves
\eqref{eq:framed-germ-map}.

\begin{lemma}[The projective coordinate simplex]\label{lem:projective-coordinate-section}
For every classical qcqs scheme $S$, the projection of the coordinate-face diagram
$M_S(\mathbb P^q_S)\to\mathbf1_S$ has an integral coherent section $s_q$, compatible with base change. For each fixed $a\geq1$, the iterated diagonal on $s_q$ agrees with $s_q^{\otimes a}$ as maps of coordinate-face diagrams.
\end{lemma}
\begin{proof}
Let $D_q\subset\mathbb P^q_S$ be the hyperplane with equation $t_0+\cdots+t_q=0$, with
$D_0=\varnothing$. Restriction to every coordinate face inserts zero coordinates in
this equation and gives the corresponding hyperplane. The square is transverse because
the restricted equation is again a regular hyperplane equation, or a unit when the
face is a vertex. Write
\[
 M_q=M_S(\mathbb P^q_S),\qquad
 \mathcal T_q=\operatorname{Th}_{D_q/S}(N_{D_q/\mathbb P^q_S}),\qquad
 d_q=\operatorname{gys}_{D_q}:M_q\longrightarrow \mathcal T_q ,
\]
where $N$ is the conormal sheaf in the convention of \cite{ati} and $\mathcal T_0=0$. Projection $\pi_q$ and transverse functoriality of the Gysin map give a map of coordinate-face diagrams
\[
             (\pi_q,d_q):M_q\longrightarrow\mathbf1_S\oplus \mathcal T_q.
\]
To test it in degree $q$ choose a coordinate vertex. Its line complements $D_q$ in the underlying linear decomposition. Thus the inclusion of that point and $d_q$ form a cofiber sequence
$\mathbf1_S\to M_q\to \mathcal T_q$ by \cite[Corollary~4.5(i), with zero
twist]{ati}. Projection retracts the first map. This proves that $(\pi_q,d_q)$ is
an equivalence termwise, hence in the diagram category. Its inverse on the unit
summand is $s_q$. The definition uses only projection and the indicated Gysin map,
which commute with base change. The map from the hyperplane complement to $M_q$ has a
specified zero composite with $d_q$ by the supported Gysin construction, so it factors
as the projection to the unit followed by $s_q$.

For the diagonal, $M_q$ has coaction given by its own diagonal, and $\mathcal T_q$ has
its Thom coaction into $\mathcal T_q\otimes M_q$ induced by the graph of
$D_q\hookrightarrow\mathbb P^q_S$. To see that $d_q$ intertwines these coactions, pull
the external product of the pair $(\mathbb P^q_S,D_q)$ and $\mathbb P^q_S$ back along
the diagonal. The pullback is transverse, and the map on Thom objects is the Thom
coaction. The same calculation with extra unchanged copies supplies the iterated
coaction and its coassociativity, naturally on all faces, by Gysin functoriality in
pairs and external linearity \cite[Theorem~2.3(i) and Remarks~2.4--2.5]{ati}.
Tensor products preserve fibers, so $J_q=\operatorname{fib}(d_q)$ inherits a coaction
$J_q\to J_q\otimes M_q$ for which its inclusion in $M_q$ is a comodule map. Identify
$J_q$ with $\mathbf1_S$ by $\pi_q$. Under this identification the coaction is a map
$u_q:\mathbf1_S\to M_q$ and the inclusion is $s_q$. The comodule-map identity gives
\[
        \Delta s_q=(s_q\otimes\operatorname{id})u_q.
\]
Applying $\pi_q$ to the first factor gives $u_q=s_q$ by the counit law. Iterating this
identity in the face diagram gives the asserted equality for each ordered tensor
power. This argument supplies the common-parameter comparisons used below.
\end{proof}

\begin{lemma}[The marked-zero map on graph presheaves]\label{lem:graph-euler-section}
For every finite-dimensional noetherian model $B_0$ as above, the map
$H_n^{\mathrm{fr}}(Y)\to K_n(-,Y)$ taking the marked zero has a
section after restriction to graphs, additive group completion,
Nisnevich and elementary blowup localization, and projective-line
stabilization.
\end{lemma}
\begin{proof}
In this proof $G_{B_0}$ applied to a presheaf of commutative
monoids in spaces includes its objectwise additive group completion
to connective spectra before ordinary graph realization. Evaluation of a
$q$-presentation on $X\times_{B_0}\mathbb P^q_{B_0}$ is natural for
graph maps in $X$ and additive in the presentation. It gives
\[
 M_{B_0}(\mathbb P^q_{B_0})\otimes G_{B_0}R'_q(Y)
           \longrightarrow G_{B_0}H_n^{\mathrm{fr}}(Y).
\]
Indeed, before stabilization this is the external action of an
ordinary graph parameter on the evaluation. The ordinary Day product
with a graph representable has this adjunction. The operation on a
list of presentations acts entrywise, hence gives the indicated
map on additive spectra. The composite with marked zero is the
projective projection tensored with the augmentation, by the
identification of the zero in the definition of $R'_q(Y)$.
Precompose with the section of Lemma~\ref{lem:projective-coordinate-section}
and realize on the coordinate faces. Lemma~\ref{lem:cone-hypercover}
identifies the resulting source with $G_{B_0}K_n(-,Y)$ and identifies
the composite with the identity.
\end{proof}

\begin{proof}[Proof of Proposition~\ref{prop:labelled-strength}]
First work over $B_0$ as in Lemma~\ref{lem:cone-hypercover}.
Compose the section of Lemma~\ref{lem:projective-coordinate-section}
in each degree with the framed evaluation and \eqref{eq:framed-germ-map}.
The face identity for a presentation restricted from $q$ to $p$
is evaluation of the same family on the included projective
$p$-face. Thus these maps descend through semisimplicial
realization to
\[
 F(K_n(-,Y))\longrightarrow F(A_n\otimes h(Y))
\]
by Lemma~\ref{lem:cone-hypercover}. Composing with exterior
strength takes the Day span to its composite marked zero with its
original label and framing, by cotangent transitivity. Hence this
composite is induced by the augmentation of $R'_\bullet(Y)$ and
is the identity.

For the other composite use the natural maps
\[
 R'_q(B_0)\otimes h(Y)\longrightarrow R'_q(Y).
\]
On an external pair with presenting ambient $W_1$ and a framed
span with middle scheme $W_2$ labelled in $Y$, take the ambient
$W_1\times_{B_0} W_2$ with its induced map to the cone, and the mark
$Z_1\times_{B_0} W_2$ with its external framing. Cones and parameters
are pulled back along the projections of the product tests. The
construction commutes with faces and with the two augmentations.
In evaluating \eqref{eq:framed-germ-map} choose the product of a local framing of $W_1$
and the given framing of $W_2$. The relative degree-$n$ kernel
is then the pullback of the relative kernel on $W_1$. The Day
coend relation for the projections identifies the resulting span
with the external product of the original marked degree-$n$
kernel on the first test and the original framed correspondence
into $Y$ on the second. This identification is natural in both
tests and the projective parameter. The coherent sections and
the augmentation of $R'_\bullet(B_0)$ therefore identify the other
composite with the identity as well. This proves \eqref{eq:label} over the indicated finite-dimensional noetherian models with integral coefficients.

Now suppose $S=\operatorname{Spec}A$ and $Y$ is a smooth affine
test. By Lemma~\ref{lem:smooth-base-tests} there are a smooth
finitely presented $\mathbb Z$-algebra $D$, a map $D\to A$ and a
smooth affine test $Y_D$ with $Y\simeq Y_D\times_{\operatorname{Spec}D}\operatorname{Spec}A$.
Write $b:S\to\operatorname{Spec}D$ and apply the preceding construction
on $B_0=\operatorname{Spec}D$ with realization
\[
  \mathcal P_{B_0}\xrightarrow{b^*}\mathcal P_S
                    \xrightarrow{F}\mathrm{MS}(S).
\]
This composite is colimit preserving and strong symmetric monoidal. The matching
equivalences and the Euler germ cofiber hold after Nisnevich localization over $B_0$
before applying this composite. Base change carries the generating Nisnevich covering
diagrams to
covering diagrams, so the composite inverts Nisnevich equivalences.
On a smooth graph $V/B_0$ it has value $M_S(V\times_{B_0}S)$.
To check that the inverse just constructed works with this target,
the augmentations of Lemma~\ref{lem:cone-hypercover} and the finite
Euler germ cofiber are formed in presheaves over $B_0$, before applying
the composite. The coherent sections needed after applying it are
the sections in $\mathrm{MS}(S)$ of
$M_S(\mathbb P^q_S)\to\mathbf1_S$ from
Lemma~\ref{lem:projective-coordinate-section}. The face identity,
cotangent transitivity and the Day coend identity above all hold for
the original presentations over $B_0$ and persist under $Fb^*$.
Thus the two composites in $\mathrm{MS}(S)$ are identities. By
Lemma~\ref{lem:smooth-base-tests}, framed base change identifies
$b^*A_{n,B_0}$ and $b^*K_{n,B_0}(-,Y_D)$ with $A_{n,S}$ and
$K_{n,S}(-,Y)$ after Nisnevich localization, compatibly with the
exterior products. Hence the arrow just inverted is \eqref{eq:label}
for the given $F$. Both sides preserve Nisnevich covering colimits
in the label by Lemma~\ref{lem:smooth-base-tests} and the graph
presentation. Mapping into a target spectrum and using the affine
basis for sheaves extends the equivalence to every smooth label on
this affine base.

For general $S$ take a quasi-compact affine open immersion $j:U\to S$.
Let $j_\sharp:\mathcal P_U\to\mathcal P_S$ be induced by viewing a
smooth $U$-test as a smooth $S$-test. This functor preserves colimits
and takes a Nisnevich covering diagram of representables to the same
covering diagram over $S$. Since $j$ is a monomorphism, products of
$U$-tests over $U$ are their products over $S$. Therefore $j_\sharp$
preserves the Day tensor product of two objects, first on
representables and then by colimits. It takes the source unit to
$h_S(U)$. After $j^*F$ the map $h_S(U)\to h_S(S)$ becomes the
unit equivalence $M_U(U)\to\mathbf1_U$. The resulting
$F_U=j^*Fj_\sharp:\mathcal P_U\to\mathrm{MS}(U)$ is thus a
unital strong symmetric monoidal functor. Its restriction to graphs
is $M_U$.

For $C\in\mathcal P_S$ there is a natural equivalence
$j_\sharp j^*C\simeq h_S(U)\otimes C$. On $C=h_S(X)$ both sides
are $h_S(U\times_S X)$, naturally for framed correspondences
by base change of their support and framing. Both sides preserve
colimits, which gives the formula for $C$. Under it the map
$j_\sharp j^*C\to C$ is induced by $U\to S$. Applying $j^*F$
therefore identifies $F_U j^*C\simeq j^*F(C)$. These identifications
respect exterior products, since for any finite list of tests they
are induced by $U\times_S U=U$ and its iterates. Base change for
kernels identifies the restriction of \eqref{eq:label} with the
exterior product for $F_U$ and $Y\times_S U$. This is an equivalence
by the affine case. The open pullbacks detect equivalences in
$\mathrm{MS}(S)$ by Zariski descent.

Finally both functors of $B$ preserve sifted colimits and finite
sums. The representable calculation therefore proves the assertion
for every $B$. For the particular family of Proposition~\ref{prop:raw},
compatibility with arbitrary base change follows from its pullback
identifications and the base-change law for the external kernel
product in Lemma~\ref{lem:smooth-base-tests}.
\end{proof}

\section{Framed kernels and the Tate sphere}\label{sec:kernel-comparison}

Still over a classical qcqs scheme $S$, we use integral coefficients.
Write $F=F_S$ for the colimit-preserving
monoidal extension of Proposition~\ref{prop:raw}, $M=M_S$ for its
restriction to graphs and $P=P_S=M(\mathbb P^1_S)/M(\infty_S)$.
Set $A_n=K_{n,S}(-,S)$, $V_n=F(A_n)$ and $V=V_1$.
All zeros of sections and all intersections of marked schemes below are
derived. We use $M_S(U,\xi)=u_\sharp J_U(\xi)$ for a smooth structure
map $u:U\to S$ and the motivic Thom functor $J_U$.
In this convention the twist in the Gysin map of a smooth closed pair
is its conormal sheaf.

\subsection{The unframed calculation}

Here $\operatorname{FSyn}(Y)$ is the ordinary framed presheaf of
finite syntomic schemes with a label in $Y$, and
$\operatorname{FSyn}=\operatorname{FSyn}(S)$. It lies on the
zero-twist tests. We write $\mathrm{FQSm}^n_S$ for the corresponding
presheaf of finite quasi-smooth schemes of virtual dimension $-n$
with no framing and no extra label. The exponent records the
negative of the virtual dimension. For $\xi\in K(U)$ let
$h^{\mathrm{fr}}(U,\xi)$ be the restriction of the twisted
representable of $(U,\xi)$ to zero-twist tests. Its value at $X$
is the space of spans $X\xleftarrow{p}Z\xrightarrow{g}U$ with a
path $[L_p]+g^*\xi\simeq0$ and $p$ finite quasi-smooth.

\begin{proposition}[Finite syntomic and finite quasi-smooth supports]\label{prop:unframed}
For every classical qcqs scheme $S$ there are pullback-compatible
equivalences
\[
 F_S(\operatorname{FSyn})\simeq\mathrm{MGL}^{\mathrm{MS}}_S,\qquad
 F_S(\mathrm{FQSm}^{n}_S)\simeq
 P_S^{\otimes n}\otimes\mathrm{MGL}^{\mathrm{MS}}_S\quad(n>0).
\]
The degree-zero equivalence is an equivalence of commutative algebras,
with multiplication on finite schemes given by exterior product.
\end{proposition}

\begin{lemma}[The rank-zero Thom diagram]\label{lem:ground-unframed}
For every smooth $U/S$ and every rank-zero class $\xi\in K(U)$,
the realization of the twisted framed representable
$h^{\mathrm{fr}}(U,\xi)$ is $M_S(U,\xi)$. The equivalence is natural
on the category of pairs and is compatible with exterior products.
\end{lemma}
\begin{proof}
A morphism of pairs consists of a graph $f:U\to U'$ and a path
from the source class to $f^*$ of the target class. On pairs with
zero class a morphism is thus a graph with a specified loop.
Both constructions take $(U,0)$ to $M(U)$. The framed identity
with a loop acts by the Thom automorphism. To see this, use Proposition~\ref{prop:raw}
with the identity presentation and
no ambient projective coordinates. The entire dependence on the
path is the last Thom equivalence in that formula. To check the sign,
write a twisted framing on $p:Z\to X$ with label $g:Z\to U$ as
$[L_p]+g^*\xi\simeq0$. The associated identification of target
twists is $-[L_p]\simeq g^*\xi$, obtained by negating and translating
that path. On postcomposition by a path $\xi\simeq\xi'$ the latter
identification is postcomposed by $g^*\xi\simeq g^*\xi'$.
This agrees with the covariant Thom convention. The calculation
is natural on the loop space, under addition of paths and under
graph pullback, by functoriality of $J$.

The presheaf of trivializations of a rank-zero class is locally
nonempty on $U$ since a perfect complex is locally a bounded complex
of finite free modules and its virtual rank is zero.
Both functors take the augmented \v{C}ech diagrams of covers
trivializing $\xi$ to colimits. For the twisted representable this
is target Nisnevich descent for labels on finite supports
\cite[Proposition 2.3.1(iii)]{cobordism}. For the Thom motive it is descent
for Thom objects and smooth pushforward \cite[Sections 3 and 7]{ahi}.
On intersections the changes of trivialization and their higher
identifications belong to the same loop diagram just computed.
Descent gives the comparison of pairs, including maps of pairs
by simultaneous refinement of their covers. On product covers the
construction uses direct sum of paths and the monoidal structure of
$J$. Refining any finite list of covers together gives the coherent
exterior product comparison.
\end{proof}

Taking the smooth rank-zero colimit gives
\begin{equation}\label{eq:kernel-rank-zero}
 F(\operatorname{FSyn})\simeq\mathrm{MGL}^{\mathrm{MS}}_S .
\end{equation}
Indeed, on the framed side the colimit is the finite syntomic
presheaf after Nisnevich localization
\cite[Proposition 3.3.7, Lemma 4.1.1 and Example A.0.8]{cobordism}.
Rank-zero finite quasi-smooth schemes over classical tests are finite
syntomic \cite[Lemma 2.2.1]{cobordism}. On the Thom side the colimit is the
definition of algebraic cobordism \cite[Section 7]{ahi}. Exterior
products of twists induce the two algebra structures. Inserting a
smooth factor with zero twist similarly gives
\begin{equation}\label{eq:kernel-rank-zero-label}
 F(\operatorname{FSyn})\otimes M(Y)\xrightarrow{\simeq}
 F(\operatorname{FSyn}(Y))
\end{equation}
for smooth $Y/S$. The product on zero twists is the Yoneda product
and the preceding cover computation applies after inserting the factor.

For comparison, let $H_n$ denote Euler germs without a framing.
A label on the finite syntomic ambient is a line with $n$ sections,
hence a point of $[\mathbb A^n/\mathbb G_m]$. The open of labels
with empty zero is $\mathbb P^{n-1}$. On henselian local tests the
ambient is semilocal and its lines are free. The simplicial atlas for
the quotient therefore computes its labels, including automorphisms.
Passing to germs discards the finite local factors with empty zero,
as in Section~\ref{sec:labelled-cone}. After group completion this
takes the cofiber of the corresponding open-label subpresheaf.
Equation~\eqref{eq:kernel-rank-zero-label}, the weighted homotopy for
the quotient stack and the classifying map of the tautological line
\cite[Corollary 4.8 and Theorem 5.3]{ahi} consequently give
\begin{equation}\label{eq:kernel-unframed-chart}
 F(H_n)\simeq\mathrm{MGL}^{\mathrm{MS}}_S\otimes
 \operatorname{cofib}\bigl(M(\mathbb P^{n-1}_S)
                \longrightarrow M(\mathbb P^\infty_S)\bigr).
\end{equation}

There is also a calculation by translation of twists. For a rank-zero
$\xi$ on a smooth $U$ the composition map
\[
 \widetilde D_n h^{\mathrm{fr}}(U,\xi)\longrightarrow
             h^{\mathrm{fr}}(U,\xi+[\mathcal O^n])
\]
is a Nisnevich equivalence. After trivializing $\xi$ it is the
definition of $K_n(-,U)$. Both sides satisfy the covering-colimit
formula in $U$. On the left this follows because $\widetilde D_n$
preserves those colimits. Its values on the generating covers are
the covering colimits for labels on a finite support, by
Lemma~\ref{lem:smooth-base-tests}. Taking the smooth rank-zero
colimit on the left and translating its indexing diagram by
$[\mathcal O^n]$ on the right identifies
$\widetilde D_n\operatorname{FSyn}$ with $\mathrm{FQSm}^n_S$
Nisnevich locally \cite[Proposition 3.3.7 and Example A.0.8]{cobordism}.
By Proposition~\ref{prop:labelled-strength} this proves
\begin{equation}\label{eq:kernel-unframed}
 F(\mathrm{FQSm}^n_S)\simeq V_n\otimes\mathrm{MGL}^{\mathrm{MS}}_S .
\end{equation}
The same proposition gives the actual exterior map
\begin{equation}\label{eq:kernel-exterior}
 V_n\otimes M(Y)\xrightarrow{\simeq}F(K_{n,S}(-,Y))
\end{equation}
and its extension to every additive framed presheaf. The identification
of $V_n$ below completes the proof of Proposition~\ref{prop:unframed}.

\subsection{The unit and the power maps}

Over $\mathbb P^1_S$ the closed point at zero has conormal
trivialized by the coordinate $x$. Its derived pullbacks give the
section of $A_1$ with empty restriction at $\infty$. Applying $F$
to the corresponding map from the framed representable and
dividing by the section at $\infty$ gives $e_1:P\to V$. Denote
by $e_n:P^{\otimes n}\to V_n$ the map obtained from the product
of these supports, divided by all infinity faces. Denote by
$b_n:V^{\otimes n}\to V_n$ the image under $F$ of the specified
exterior product on the unit. These are maps in $\mathrm{MS}(S)$,
where the pointed line $P$ is already invertible.

\begin{proposition}[The framed Tate comparison]\label{prop:tatecomparison}
On every classical qcqs base the coordinate-framed origin induces an
equivalence $e_n:P^{\otimes n}\xrightarrow{\simeq} V_n$ for every
$n\geq0$. For every additive framed presheaf $A$ the corresponding map
$P^{\otimes n}\otimes F(A)\to F(\widetilde D_n A)$ is an
equivalence. The comparisons carry the specified power maps and their
compositions to equivalences and commute with base change.
\end{proposition}

\begin{lemma}[Euler flags and the unary origin]\label{lem:ground-framed-origin}
The specified product $b_n:V^{\otimes n}\to V_n$ is an equivalence.
The specified origin $e_1:P\to V$ has a left inverse.
\end{lemma}
\begin{proof}
By the base change of Lemma~\ref{lem:smooth-base-tests} and
Proposition~\ref{prop:raw} it suffices to do the constructions for the
unit label over $S=\operatorname{Spec}\mathbb Z$. The origin, the
products and their boundary restrictions are defined over this base.
We give the calculations on smooth affines. A calculation with a
projective parameter is read on affine opens and glued by Nisnevich
descent.

\emph{Evaluation of flags.}
Let $W\to X$ be a finite syntomic Euler ambient with framed final
mark. On a henselian local $X$ choose a framing of $W/X$ and a
trivialization of the Euler line on $W$. Write the resulting ordered
functions as $f_1,\ldots,f_n$ and put
\[
 Z_0=W,\qquad Z_i=Z_W(f_1,\ldots,f_i)\quad(1\leq i\leq n).
\]
Every arrow $Z_i\to Z_{i-1}$ is finite,
has virtual dimension $-1$ and has a coordinate framing. Give the
first $n-1$ arrows those framings and change the last one by the
difference between the framing of the composite, including $W/X$,
and the prescribed framing on $Z_n$. The latter difference is a
point of $\Omega K(Z_n)$. Cotangent additivity for a filtration
supplies the identifications for all placements of parentheses.

Here is a comparison of coends that allows all intermediate affines
in this formula. Let $j$ include the framed category of smooth affine
tests in the framed category of animated affine tests over the same
ordinary affine base. An arrow in either category has a finite
syntomic framed left leg. In the larger category this is derived
finite flat and quasi-smooth. The rank-zero criterion is
\cite[Lemma 2.2.1]{cobordism}. A degree-$m$ kernel, by contrast, is a
profunctor on that category, with a finite quasi-smooth left leg of
virtual rank $-m$ and the specified shifted framing. Let
$\widetilde D_m^{\mathrm{big}}$ be its coend endofunctor.
For an additive presheaf $B$ on the small category one has
\[
 (j_!^{\mathrm{fr}} B)|_{\mathrm{graphs}}
       \simeq j_!^{\mathrm{graphs}}(B|_{\mathrm{graphs}}),\qquad
 j_!^{\mathrm{fr}}\widetilde D_m B\simeq
             \widetilde D_m^{\mathrm{big}}j_!^{\mathrm{fr}}B .
\]
For the first comparison evaluate the canonical map from graph left
Kan extension to restriction of framed left Kan extension on a small
framed representable $h(Y)$. It is precisely smooth left Kan extension
of $K_0(-,Y)$ on animated affine sources, Lemma~\ref{lem:smooth-base-tests}.
Both constructions preserve sifted colimits, which generate all
additive presheaves from the representables. For the second comparison
use composition of profunctors to define the map from the smaller
coend to the larger one. On $h(Y)$ its underlying graph map is the
same smooth left Kan comparison for $K_m(-,Y)$ by the first formula.
Extend by sifted colimits again. These calculations are made on
affine labels. Where labels are glued, use target Nisnevich descent.
If expressed in Nisnevich localizations all the functors used
descend since a label in a finite support lifts to a Nisnevich cover on
each henselian local factor, in every degree including its derived
thickening. This also applies to the covers in the larger category.
The comparisons commute with iteration and with composition of the
profunctors by associativity of the coend. Finally
$j^*j_!^{\mathrm{fr}}$ is the identity by full faithfulness, also on
the local categories by the same covering calculation.

Thus one may evaluate the displayed flag in the big iterated coend
and restrict back to smooth tests. The arrow $W\to X$ is an initial
degree-zero framed span $X\leftarrow W\to W$. In its $i$th
positive-degree slot put $Z_{i-1}\leftarrow Z_i\to Z_i$, with the
last right leg replaced by the map to $S$. All these objects are
animated affines. For the unary Gysin construction below we also
need a more explicit smooth presentation of the framed tail.
Let $R$ be the base ring, put $D=R[t_1,\ldots,t_a]$, and let $B$ be
an animated $D$-algebra. For the remaining $a$ functions the final
adjustment is a loop in $K(C_B)$, where $C_B=B\otimes_D^{\mathrm L}R$.
The functor $B\mapsto\Omega K(C_B)$ is left Kan extended from smooth
$D$-algebras. For $\mathrm{GL}_m(C_B)$ use the derived version of
\cite[Proposition A.0.1]{cobordism}. The construction commutes with
filtered colimits. A henselian surjection induces one on
$\pi_0C_B=\pi_0B/(t_1,\ldots,t_a)$, so invertible matrices lift on
components. The underlying module of $C_B$ is computed by the finite
Koszul complex. Tensoring preserves the pullback squares of modules
in the criterion, which are connective because of the surjections.
Taking matrices and the union of invertible components preserves
these squares. Delooping, taking the disjoint union of formal finite
free ranks and group-completing preserve smooth left Kan extension,
since smooth algebras over a given algebra form a sifted category
\cite[Lemma A.0.5]{cobordism}. Its rank-zero component is connected and
is obtained by restriction over a discrete rank set. Loops on
connected pointed spaces preserve sifted colimits, by the equivalence
with grouplike associative monoids. Cofinality of finite free modules
in finite projectives identifies those loops with $\Omega K(C_B)$.
Allowing the ordered functions to vary takes the total space over
$\operatorname{Map}(D,B)$, or equivalently composes the left Kan
extension with the forgetful functor on algebras under $D$.
Smooth $D$-algebras are smooth over $R$. This gives the full space
of tails as a colimit over graphs to smooth intermediate labels.

For descent of the auxiliary choices, one can retain a loop in
$K(Z_i)$ along with a tail on $Z_i$. The two functors, and any finite
product of them, are smooth left Kan extended, by siftedness.
Thus a change of intermediate framing is represented on smooth
intermediate charts by a framed identity. The two faces of its bar
simplex place the loop on the outgoing arrow or its pullback on the
incoming support. A string of such changes uses the corresponding
higher bar simplices. Changing the line trivialization by a unit
changes the successive coordinate framings by the restrictions of
its class to the partial zeros. Moving those changes to the final
slot cancels them against the prescribed difference there. Changing
the framing on $W$ has the same cancellation, starting at its initial
transfer. For units and their changes the joint presentations use
$\mathbb G_m$ parameters. These are smooth. This gives descent along
the nerves of both spaces of choices. On a finite local factor
with empty final zero one of the $f_i$ is a unit. The flag then has
an empty stage. In the smooth tail presentation the invertible
function can be kept invertible by localizing its parameter.
The operation has the specified zero there, compatibly with deleting
that factor. Disjoint families use the corresponding coproducts in
the additive bar. Henselian decomposition and the cofiber calculation
for germs in Section~\ref{sec:labelled-cone} now give an evaluation
of the stabilized Euler germs in the iterated coend. Pullback by the
right leg of a framed span pulls back the entire flag. Composition
with its left leg composes the initial transfer. These are precisely
the two actions on the iterated coend, with compatibility on strings
given by associativity. The evaluation therefore has framed
naturality before applying $F$.

Evaluate the semisimplicial presentation of
Lemma~\ref{lem:cone-hypercover} on the coherent sections of
Lemma~\ref{lem:projective-coordinate-section}. The flag operation,
followed by composition of kernels, takes the given marked zero
with its original framing in every degree. The resulting composite
on $V_n$ is the identity by the augmentation. To compute the
opposite composite identify the realized iterated coend with
$V^{\otimes n}$ by the successive exterior comparisons of
Proposition~\ref{prop:labelled-strength}. Use the simultaneous
degree-one presentations on the $n$ external factors. Their
external realizations can be taken on the diagonal parameter because
the product of the augmented semisimplicial hypercovers on a
tuple of henselian stalks is a hypercover by the matching
criterion. This holds for every finite power in the additive
presheaves, hence after group completion, multilinear Day extension
and realization.

For the common $\mathbb P^q$ parameter, the $n$ block projections
of the total cone pull back the $n$ unary presentations. Their
product over the parameter is a degree-$n$ presentation with
direct-sum framing of its mark. If $W_i$ are its individual
ambients and $Z'_i$ their zeros, its $i$th intermediate scheme is
\[
    Z'_1\times\cdots\times Z'_i\times W_{i+1}\times\cdots\times W_n,
\]
where all products are relative to the common parameter.
The bar relations identify this flag with the tuple of exterior
factors. Explicitly one may factor the initial transfer as the
successive transfers for the $W_i\to X_i$, carrying the other factors
along. Commute each of these degree-zero transfers past independent
earlier partial zeros. The two fiber products in that interchange are
the same product with the same direct-sum framing. At the $i$th
step project away the consumed $Z'_i$ from the right label.
The two faces of the bar simplex for this graph identify keeping the
consumed factors in the subsequent supports with pulling back the
tail along the projection. Thus the remaining tail has test the
product of the remaining factors. In particular its next
degree-zero transfer is precisely the one for $W_{i+1}\to X_{i+1}$.
Absorb the $i$th initial transfer into its own degree-one slot so that
the resulting support in that factor is the original $Z'_i\to X_i$
with its full framing. These relations are legitimate on the animated
intermediate schemes by the coend comparison above. For strings of
moves use the bar simplices for the strings of graphs and transfers.
Their identifications on products use ordinary associativity of
derived fiber product and of cotangent transitivity.
If the original unary factors carry residual framing loops $\delta_i$ on
$Z'_i$, pull $\delta_i$ back to the partial zero displayed above. The
identity-span bar relation moves its pullback from the final slot back
to slot $i$. For a list of changes the corresponding bar simplex
supplies the same comparison on every face.
The resulting tuple consists of the original framed marks,
by their markings over $\mathbb P^q$. Evaluation on the sections
therefore gives the original exterior factors. Equivalently one
can evaluate the factors separately and use the iterated diagonal
compatibility of Lemma~\ref{lem:projective-coordinate-section}.
This proves invertibility of the specified $b_n$.

\emph{The unary divisor operation.}
On a trivialized unary Euler chart retain the framing $\rho$ of
$W/X$, the function $f$ on $W$, and the residual framing on its
derived zero. Apply the smooth presentation above with $a=1$.
A smooth model $U\to\mathbb A^1_S$ has smooth divisor
$i:D=U\times_{\mathbb A^1_S}0\hookrightarrow U$ with coordinate
conormal, a graph $W\to U$ and a loop on $D$ pulling back to the
residual framing. Use the composite
\[
 M(X)\longrightarrow M(U)\xrightarrow{\operatorname{gys}(i)}
 M_S(D,N_i)\longrightarrow P\otimes M(D)
                 \longrightarrow P .
\]
The first arrow is the span $X\xleftarrow{\rho}W\to U$. The
third is the Thom equivalence given by the coordinate framing
adjusted by the residual path, with the convention
$-[L_i]\simeq[\mathcal O]$ used in Lemma~\ref{lem:ground-unframed}.
The last arrow uses $D\to S$. A map of smooth models over
$\mathbb A^1_S$ gives a transverse square of divisors, even for
a nonflat map between the models, since both models are smooth over
the line. Base change of twisted Gysin maps and of their support
nullhomotopies, and functoriality of the Thom equivalence, give the
cocone on the model category \cite[Theorem 2.3 and Remarks 2.4--2.5]{ati}, \cite[Construction 3.1]{tang}.
The smooth presentation of the full residual loop space gives a map
from the space of charts to the mapping space displayed by this formula.

For a change of $\rho$ jointly present the extra loop on $W$ and
the residual loop on the divisor. On a simultaneous model naturality
of twisted Gysin in a path of input twists moves the Thom
automorphism from $U$ to its restriction on $D$ by \cite[Remark 2.11]{ati}. The change of
residual framing is its inverse. For a change $f\mapsto uf$,
use models smooth over $\mathbb A^1\times\mathbb G_m$ with coordinate
function and unit. Both $f$ and $uf$ are smooth maps to the affine
line on these models. They define the same divisor, and the coordinate
conormal identifications differ by precisely the multiplier used to
change the residual framing. These are identities of paths of
Thom equivalences and of maps of the twisted Gysin diagrams. Iterated
changes use the joint models for the successive units and loops,
with composition given by their multiplication and addition.
The construction is natural in framed tests. Indeed, precomposing a span
pulls back its Euler ambient along the right leg and composes its
framed finite transfer along the left leg. The same chosen smooth
divisor model can then be used, and the first arrow of the formula
is the composite in Proposition~\ref{prop:raw}. This proves framed
naturality also on strings of spans. For an empty zero, take the
models over $\mathbb G_m$. The support nullhomotopy is then the empty
one. Additivity and the germ cofiber descend the operation to Euler
germs, as for the flag. Evaluation on the sections of the projective
presentation now gives $r:V\to P$.

To compute $re_1$, take the degree-zero presentation of the origin
in $\mathbb P^1_x$. In $\mathbb P^1_x\times\mathbb A^1_v$ take the
closed graph $x=v$ of the standard affine open, and henselize along
$v=0$. This is finite over the cone chart as a closed immersion.
Over $\mathbb P^1_x$ it is quasi-finite and its Euler germ at the
mark is the affine coordinate $x$, with the prescribed conormal
basis. At infinity its zero is empty. The augmentation of this chart
is the specified origin, and $s_0$ in simplicial degree zero is the
identity of the unit. On the affine coordinate neighborhood the
displayed unary operation is the divisor Gysin for $0\hookrightarrow
\mathbb P^1$ with its coordinate framing. On the open complementary
to the mark it has the same support nullhomotopy. Nisnevich excision
for the supported map identifies the resulting composite on
$M(\mathbb P^1)/M(\infty)$ with that framed divisor Gysin.
It is an equivalence by the hyperplane cofiber sequence
\cite[Corollary 4.5(i)]{ati}. Composing $r$ with the inverse of
this automorphism of $P$ gives a left inverse of the actual $e_1$.
\end{proof}

\begin{proof}[Proof of Proposition~\ref{prop:tatecomparison}]
Split $V=P\oplus C$ using Lemma~\ref{lem:ground-framed-origin}.
The map $b_3$ intertwines the cyclic permutation of the three tensor
factors with the same permutation of the three framing coordinates.
Its matrix has determinant $+1$ and hence represents zero in
$K_1(\mathbb Z)$. A path from that loop to the constant loop pulls
back to every support. It gives a homotopy of the induced endomorphism
of $V_3$ to the identity, natural in all framed tests. As $b_3$ is an
equivalence, the cycle acts by the identity on $V^{\otimes3}$.
Include $C\otimes P\otimes P$ and project back to that summand.
The identity gives its identity and the cycle gives zero. Since $P$
is invertible, $C=0$.

The external product of $n$ ordered coordinate origins is the
coordinate origin in $(\mathbb P^1)^n$. Its restrictions to the
infinity faces are the same empty supports, including on all their
intersections. Thus $b_ne_1^{\otimes n}=e_n$ on the total cofiber.
This gives the assertion for all $n$, including the identity at
$n=0$. Apply \eqref{eq:kernel-exterior} and colimits for the
statement on arbitrary inputs. The argument identifies the given
external-product and composition maps themselves. Their associativity
and permutation diagrams are those of derived products and cotangent
additivity. Base change preserves these diagrams, the infinity faces
and their total cofibers. Equation~\eqref{eq:kernel-unframed} now
finishes Proposition~\ref{prop:unframed}.
\end{proof}

\begin{corollary}[Realization of ordinary framed kernels]\label{cor:geom}
For every classical qcqs scheme $S$ the equivalences
\[
 P_S^{\otimes n}\otimes M_S(Y)\xrightarrow{\simeq}
 F_S(K_{n,S}(-,Y))
\]
are compatible with the degree-one transition given by the
coordinate origin. For $n=0$ the map is the identity on the smooth
motive. For any $m,n$ the composition of the two successive kernel
operations of degrees $m,n$ agrees with the operation of degree
$m+n$ under these identifications.
\end{corollary}
\begin{proof}
Apply Proposition~\ref{prop:tatecomparison} first to $h_S(Y)$,
then to $\widetilde D_{n,S}h_S(Y)$. On the product of the pointed
lines, concatenating the ordered coordinates gives the same
framed support and the same empty restrictions to the faces at
infinity in both constructions. The identification on the total
cofiber gives the assertion. The same identification for any
ordered list is compatible with subdivisions by transitivity of
the cotangent filtration.
\end{proof}

\subsection{Arithmetic specialization}\label{sec:arithmetic-powers}

\begin{proposition}[Rational plus power comparisons]\label{prop:arithmetic-plus-powers}
The rational plus projection of the integral framed realization sends
the coordinate origin and the labelled exterior products to
equivalences on every smooth arithmetic stage and on every classical
qcqs base. These comparisons agree with the arithmetic realization
through finite syntomic transfers.
\end{proposition}
\begin{proof}
Projection is strong symmetric monoidal and preserves colimits. Apply
it to Proposition~\ref{prop:tatecomparison}. For the agreement, in
the rational plus category the orientation identifies the $J$-twist
of a virtual class with the rank twist, with its direct-sum
compatibilities. Here the $E_\infty$-orientation of the rational plus unit is the augmentation in \cite[Remark 9.18]{ati}, and its modules are the rational plus objects by \cite[Theorem 7.4]{sphere}. Thus erasing the framing
on a smooth finite syntomic presentation gives precisely the oriented
projective transfer, by the Gysin and projective-duality formula in
Proposition~\ref{prop:raw}. The same comparison holds on the smooth
models for towers and descends on their spaces of presentations.
It respects the origin and exterior products because these are
specified before realization. This gives the stated comparison
on arithmetic models and under their base changes.
\end{proof}

\begin{corollary}[Arithmetic realization]\label{cor:arithmetic-realization}
For every classical qcqs scheme $S$, the ordinary framed
realization and its \(\mathbb A^1\)-localization
\[
 \mathcal P_S\xrightarrow{F_S}\mathrm{MS}(S)
 \longrightarrow\mathrm{SH}(S)
\]
are pullback-compatible strong symmetric monoidal left adjoints.
They take $K_{n,S}(-,Y)$ to the $n$-fold Tate suspension
of the corresponding smooth motive. In $\mathrm{SH}(S)$ the
identification on the framed representables agrees with framed
reconstruction and the one on the kernels is the classical Thom
comparison.
\end{corollary}
\begin{proof}
The first functor and its composition with \(\mathbb A^1\)-localization
have the stated properties by Proposition~\ref{prop:raw} and
Corollary~\ref{cor:geom}. Under framed reconstruction the comparison
on the coordinate divisor is the standard framing of its conormal
line. Exterior products of this divisor give the Thom comparisons
for trivial bundles of arbitrary rank
\cite[Theorem~3.2.1]{cobordism}. Their products with the graph of $Y$
give the asserted identifications.
\end{proof}

\section{The graph telescope of the framed kernels}\label{sec:origin}

\subsection{The degree-zero graph and its retraction}

Let $S$ be a classical qcqs scheme. We compare two ways of passing
from an ordinary framed presheaf to a motivic spectrum. The functor
$F_S$ of Proposition~\ref{prop:raw} uses framed transfers. The second
construction first restricts to graphs. For a smooth label $Y$ we will
show that, after forming the telescope of the marked kernels, the
second construction gives $M_S(Y)$ integrally. The retraction needed
in the proof will be constructed using only the first functor and
Proposition~\ref{prop:tatecomparison}.

Write $G_S$ for the colimit-preserving realization of ordinary
spectral presheaves on smooth tests in $\mathrm{MS}(S)$. It sends
the free spectral presheaf on $X$ to $M_S(X)$. For an additive
framed presheaf $A$, write $A^{\mathrm{gp}}$ for the ordinary
spectral presheaf obtained by taking the connective spectrum of the
additive group completion on graph inputs. There is a natural map
\[
 g_A:G_S(A^{\mathrm{gp}})\longrightarrow F_S(A).
\]
Indeed, a section over $X$ induces $M_S(X)\to F_S(A)$ by applying
$F_S$ to its Yoneda map. This assignment respects disjoint sums
and is natural for graphs. The correspondence between connective
spectra and grouplike commutative monoids gives a map
\[
 A^{\mathrm{gp}}(X)\longrightarrow
 \operatorname{map}_{\mathrm{MS}(S)}(M_S(X),F_S(A)).
\]
Now apply the adjunction for $G_S$. This description also proves
compatibility of $g_A$ with exterior products. On pairs of sections
the comparison is the monoidal structure of $F_S$ on their Yoneda
maps. The same argument for finite families supplies the iterated
comparisons.

Set
\[
 H_S(h_S(Y))=
 \operatorname*{colim}_{n\geq0}
 P_S^{-n}\otimes G_S\bigl(K_{n,S}(-,Y)^{\mathrm{gp}}\bigr).
\]
Here $h_S(Y)$ is the ordinary framed representable and $P_S$ is the
reduced projective line. Exterior product with the coordinate origin,
using its specified empty restriction at infinity, gives the transition
before desuspension
\[
 P_S\otimes G_S\bigl(K_{n,S}(-,Y)^{\mathrm{gp}}\bigr)
 \longrightarrow G_S\bigl(K_{n+1,S}(-,Y)^{\mathrm{gp}}\bigr).
\]
Write $i_Y:M_S(Y)\to H_S(h_S(Y))$ for the degree-zero graph.
At level $n$ use $g_{K_{n,S}(-,Y)}$ followed by the inverse of the
specified comparison
\[
 P_S^n\otimes M_S(Y)\xrightarrow{\ \simeq\ }
                  F_S(K_{n,S}(-,Y))
\]
of Proposition~\ref{prop:tatecomparison}. These maps agree on the
transitions after desuspending. Indeed on $\mathbb P^1$ the two
composites are obtained by adjoining the same ordered coordinate
origin. The emptiness at infinity is preserved, so the comparison
passes to the reduced line. This also identifies the composites
for any list of successive coordinates. We obtain
\[
 r_{h(Y)}:H_S(h_S(Y))\longrightarrow M_S(Y).
\]
Its composite with $i_Y$ is the identity since $F_S$ on the
degree-zero graph is the ordinary motive functor.

\subsection{Contraction on the parameter line}

\begin{lemma}[The pointed scalar contraction]\label{lem:telescope-scalar}
Let $X$ be smooth over a base $B$, let $V$ be a vector bundle on
$X$, and put $L=\mathcal O([0])$ on $T=\mathbb P^1_X$. Write
$M_X(T,\xi)$ for the smooth pushforward to $X$ of the Thom object
$J_T(\xi)$, where $\xi\in K(T)$. In the quotient
\[
 R=M_X(T,-V\otimes L)/M_X(0,-V\otimes L|_0)
\]
the inclusion of the entire affine chart $T-\{\infty\}$ has a
nullhomotopy relative to its zero fiber. This gives a nullhomotopy
of the fiber at $1$ with its chosen trivialization. The construction
commutes with base change, bundle isomorphisms, and tensoring by a
Thom object from $X$. The ordinary zero and one graph sections of
$T$ are homotopic over $X$.
\end{lemma}
\begin{proof}
The Euler sequence on the parameter line gives the path
$-V\otimes L\simeq V\otimes L^{-1}-V^{\oplus2}$ in $K(T)$.
Apply the complementary-projective-subspaces Gysin sequence
\cite[Corollary 4.5(i)]{ati} to $0$ and $\infty$ with actual
bundle twist $V\otimes L^{-1}$ and tensor by $J_X(-V^{\oplus2})$.
It identifies $R$ with the Thom object supported at $\infty$ by its
Gysin map. On the affine chart this map has the specified
empty-support nullhomotopy. Its restriction to $0$ is the
nullhomotopy defining the map out of the quotient, by Construction
3.3 of the same reference. Consequently the nullhomotopy descends
to the quotient of the affine chart by its zero fiber. For the
untwisted assertion the fiber of the Gysin map at $\infty$ is the
copy of $\mathbf1_X$ included by $0$. Projection to $X$ identifies
this fiber with $\mathbf1_X$. The entire affine chart maps into the
fiber over its projection, which compares its two sections over $X$.
\end{proof}

\subsection{The integral graph comparison}

\begin{lemma}[Graph realization of the framed kernels]\label{lem:graph-telescope}
For every classical qcqs scheme $S$ and every smooth finitely presented
$Y/S$, the graph comparison and its retraction are inverse equivalences
integrally, and hence after any extension of spectral scalars.
\begin{equation}\label{eq:graph-telescope-test}
 i_Y:M_S(Y)\xrightarrow{\simeq}H_S(h(Y)),\qquad
 r_{h(Y)}:H_S(h(Y))\xrightarrow{\simeq}M_S(Y).
\end{equation}
\end{lemma}
\begin{proof}
The graph kernels commute with change of base by smooth left Kan
extension on affine tests, as in Lemma~\ref{lem:smooth-base-tests}. Sifted colimits in this
formula preserve finite products. Additive group completion, graph
realization and stabilization carry the base change identifications
to the graph spectra. The coordinate origin, its empty restriction and
the degree-zero graph all pull back. This identifies the transition
maps and $i_Y$ under change of base.

First take $B$ smooth affine of finite presentation over
$\operatorname{Spec}\mathbb Z$ and $Y/B$ smooth affine. Write
$H_B(Y)=H_B(h_B(Y))$ and $Q_B(Y)=\operatorname{cofib}(i_Y)$.
The retraction $r_{h(Y)}$, furnished by the power comparison of
Proposition~\ref{prop:tatecomparison}, makes $Q_B(Y)$ a retract of
$H_B(Y)$. It suffices to null, for each $n$, the composite
\begin{equation}\label{eq:graph-stage-null}
 P_B^{-n}\otimes G_B\bigl(K_{n,B}(-,Y)^{\mathrm{gp}}\bigr)\longrightarrow H_B(Y)
                  \longrightarrow Q_B(Y).
\end{equation}
Indeed, $B$ is noetherian and finite-dimensional. Nisnevich
distinguished squares and elementary blowup squares give relations
between compact objects in the presentation of graph spectra. The
smooth motives, their shifts and their Tate desuspensions compactly
generate $\mathrm{MS}(B)$. A map from any such generator to $Q_B(Y)$
lifts to the telescope by the retract and hence factors through a
stage. A nullhomotopy of \eqref{eq:graph-stage-null} kills this map.
This reduction avoids any need to choose the nullhomotopies
compatibly as $n$ varies.

\paragraph{Thom actions on the successive stages.}
For a smooth $p:X\to B$ write $Y_X=X\times_B Y$.
For $\xi\in K(X)$ define $H_{X,\xi}(Y_X)$ by the same graph
telescope, with the framing path at stage $m$ on a finite quasi-smooth
support $D\to T$ of a smooth $X$-test given by
$[L_{D/T}]+m+[\xi|_D]\simeq0$. In this definition one keeps the $K$-theory path in each
graph kernel before taking additive group completion. The
untwisted object is $p^*H_B(Y)$ by the base change calculation
above. A pullback comparison at a nonzero twist can be checked
after trivializing the twist on a Zariski cover. On a chart where
the twist has been identified with an integer, its tail is just
a reindexing of the untwisted telescope.
For a vector bundle $E$ on $X$ the relative zero section defines
\begin{equation}\label{eq:graph-relative-thom-action}
 t_{E,\xi}:J_X(E)\otimes H_{X,\xi}(Y_X)
             \longrightarrow H_{X,\xi+E}(Y_X).
\end{equation}
Take the exterior product of a support with the zero section in
$\mathbb P_X(E\oplus\mathcal O)$. Its restriction to the hyperplane
$\mathbb P_X(E)$ is empty. The resulting map on the quotient
gives \eqref{eq:graph-relative-thom-action}, compatibly with the
stabilizing origins. For $E=\mathcal O^a$, the target levels are the
source levels shifted by $a$. The map is induced by the $a$ successive
origin transitions with the block permutation that moves the new
coordinates past the preceding stabilization coordinates. The map
of diagrams uses this actual permutation on the framings and its
image under $J$ on the Thom factors, with the symmetric monoidal
braidings for iterates. To test the resulting map on groups of maps
out of shifts of compact generators, compute the filtered colimit
on its cofinal even levels $m$. The block permutation has determinant
$(-1)^{am}=1$, so its framing loop has zero class in
$K_1(\mathbb Z)$ and its image under $J$ acts as the identity on
these groups. The induced map on the groups is the cofinal shift
isomorphism. This argument uses equality on homotopy classes only
to test for an equivalence. This proves the comparison is an equivalence
on the noetherian tests under consideration. For general $E$ it
follows by Zariski descent.

For a finite list of bundles the common compactification of the
product of the affine bundles and the affine bundle of their sum
gives the coherent direct-sum comparisons for $J$
\cite[Section 3, Proposition 3.6]{ahi},
\cite[Definition 2.18 and Remark 2.20]{tang}. The zero supports pull back
identically on the common affine chart and are empty on every
boundary stratum. Thus these same comparisons make the maps
\eqref{eq:graph-relative-thom-action} equivariant for the action
of vector bundles by direct sum. To describe the passage to virtual bundles, consider the family
$J_X(-\xi)\otimes H_{X,\xi}(Y_X)$ indexed by $K(X)$. The maps
\eqref{eq:graph-relative-thom-action} give coherent invariance
of this family under translation by the symmetric monoidal
groupoid of vector bundles on $X$. On an affine, the group
completion of this groupoid is $K(X)$, since exact sequences
of finite projectives split. Invariance by equivalences therefore
extends to its group completion. Equivalently, the action diagram
for this family factors through the action groupoid of $K(X)$ on
itself by translations, whose total space is contractible.
Thus the family is canonically identified with its value at zero,
compatibly with paths in $K(X)$. Zariski descent gives the same
identifications on smooth tests. In
particular reordering two blocks uses the symmetry of the same
two Thom factors. These constructions commute with the comparison
from pullback of a twisted telescope to the telescope of the
pulled-back twist, induced on supports by derived base change.

Let $j:Z\hookrightarrow X$ be a closed immersion of smooth
$B$-schemes, with label $g:Z\to Y$, bundle $V$ on $X$ and path
$\alpha:V|_Z\simeq N_j$ in $K(Z)$, with $N_j$ the conormal bundle.
Since $L_{Z/X}\simeq N_j[1]$, the marked pair is a point in the
degree-zero kernel over $\operatorname{id}_X$ with twist $V$
and label $(j,g):Z\to Y_X$. Its image in the telescope is
$m_j:\mathbf1_X\to H_{X,V}(Y_X)$. Transpose using
$t_{V,0}^{-1}$ and $p_\sharp\dashv p^*$ to obtain
\[
 a(j):M_B(X,-V)\longrightarrow H_B(Y).
\]
For $V=E\oplus\mathcal O^n$, this is equivalently a map
$M_B(X,-E)\to P_B^n\otimes H_B(Y)$, with the specified stage-$n$
class by the shift just described. Pulling back $m_j$ along a
graph always pulls back the support in the derived sense. For
derived Cartesian maps of smooth marked pairs this proves
naturality of $a(j)$, including its $K$-paths. Restriction to
an empty mark supplies the constant nullhomotopy.

For any finite quasi-smooth $j:Z\to X$ with
$[L_{Z/X}]+V|_Z\simeq 0$, the same stage-zero construction of
$m_j$ and its transpose $a(j)$ are still defined. We use this
extension in the following identity. For an additional bundle
$E$ on $X$ form $(j,0):Z\to\mathbb P_X(E\oplus\mathcal O)$.
Its marking uses $V\oplus E$ pulled back from $X$. Its relative
class modulo the hyperplane is exactly
\[
 J_X(E)\xrightarrow{1\otimes m_j}
 J_X(E)\otimes H_{X,V}(Y_X)\xrightarrow{t_{E,V}}
 H_{X,V+E}(Y_X).
\]
Indeed, on a test over the projective bundle both expressions use
the derived intersection of the pullback of $Z$ from $X$ with the
pullback of the zero section. The cotangent paths are the same
ordered sums and the restrictions at infinity are literally empty.
Thus on collapsing the hyperplane and cancelling $J_X(E)$ the new
operation is $a(j)$. Iterating gives the same identity on the common
compactification for any list of added blocks, including the
specified empty restrictions.

\paragraph{Determination by the projective normal bundle.}
The deformation to the normal bundle must give a nullhomotopy
natural on the whole diagram of marked pairs. We therefore carry
it out on the spectrum of operations. Fix a coefficient
$D\in\mathrm{MS}(B)$ and retain the label in $Y$. Let $\mathcal O(D)$
be the spectrum of natural families $M_B(X,-V)\to D$ on the above
smooth marked pairs. Maps of pairs are derived Cartesian on the
centers, preserve the ambient bundle up to isomorphism and respect
the markings and the labels up to their specified paths. The family
is supplied with a nullhomotopy on the full subdiagram of empty
marks. Equivalently take the fiber of restriction to that subdiagram
on the limit of the mapping spectra over the category of elements of
these data. There is also an objectwise description retaining this
relative structure. Write $U=X\setminus Z$. The empty marked pair
over $U$, with the restricted ambient bundle, is final in the category
of empty pairs mapping to the given pair. Indeed such an ambient
map factors uniquely through $U$, with its prescribed bundle
identification. The left Kan extension of the empty subdiagram
therefore has value $M_B(U,-V|_U)$ here. Taking its cofiber in the
diagram category identifies $\mathcal O(D)$ with the spectrum of
natural maps
\[
   M_B(X,-V)/M_B(U,-V|_U)\longrightarrow D .
\]
This description applies with any list of additional ambient bundles
retained as parameters.

Normal data consist of a smooth $Z$, bundles $N,V_0$ on $Z$, a
path $V_0\simeq N$ and a label $g:Z\to Y$. Let $\mathcal N(D)$
be the spectrum of natural maps $M_B(Z,N-V_0)\to D$ on these data.
Evaluation $u:\mathcal O(D)\to\mathcal N(D)$ takes the projective
zero section of $N$, with ambient bundle pulled back from $V_0$,
and divides by its hyperplane using the specified empty restriction.
A map $v$ in the other direction precomposes a normal family at
$(Z,N_j,V|_Z,\alpha,g)$ with the twisted Gysin map
\[
 M_B(X,-V)\longrightarrow M_B(Z,N_j-V|_Z).
\]
Twisted functoriality and support are those of
\cite[Theorem 2.3 and Remarks 2.10--2.11]{ati}.
The projective zero-section normalization, including the
nullhomotopy on the hyperplane, gives $uv\simeq\mathrm{id}$.

For the other composite set
$A=\operatorname{Bl}_{Z\times0}(X\times\mathbb P^1)$,
$A_0=\operatorname{Bl}_Z X$, the strict transform of the zero
fiber, and $P_N=\mathbb P_Z(N_j\oplus\mathcal O)$, the exceptional
divisor. The strict mark in $A$ is $Z\times\mathbb P^1$ with
label pulled back from $Z$. Its conormal is $N_j\otimes L$.
Indeed in the deformation chart its equations are $f_i/t$, where the
$f_i$ generate the ideal of $Z$ and $t$ cuts out $0$.
Mark it by $V\otimes L$ pulled back from $X\times\mathbb P^1$.
It is disjoint from $A_0$ and transverse to $P_N$ and the
fiber at $1$. Choose the coordinate trivializations of $L$ on the
individual fibers $0$ and $1$. Smooth blowup excision, with the
ambient Thom twist pulled back to both blowups, gives the sequence
\[
 \begin{split}
 M_B(Z,N_j-V|_Z)&\longrightarrow
 M_B(A,-V\otimes L)/M_B(A_0,-V\otimes L)\\
 &\longrightarrow
 M_B(X\times\mathbb P^1,-V\otimes L)/M_B(X\times0,-V\otimes L).
 \end{split}
\]
This is the cofiber of the comparison of the two blowup squares
\cite[Construction 3.1]{tang}. The left term is the
exceptional divisor modulo its hyperplane with the constant fiber
twist. Twisted excision follows by trivializing the Thom object
locally over the ambient and applying descent.

Apply the same cofiber sequence over $U$ and divide the displayed
sequence termwise by this restriction. Over $U$ the center is empty,
the deformation is $U\times\mathbb P^1$, and the exceptional term
is zero. Thus the left term is unchanged. In the middle and on the
right we additionally collapse the same relative term over
$(U\times\mathbb P^1,U\times0)$. The fiber at $1$ gives a map
from $M_B(X,-V)/M_B(U,-V|_U)$ to the new middle term. Its composite
to the new right term has the relative null of
Lemma~\ref{lem:telescope-scalar}, by its functoriality for $U\to X$.
This construction gives a lift from the entire relative source.

For an operation $c$, the new middle term maps to $D$ by its value on
the strict mark. Both the strict transform of the zero fiber and the open deformation
over $U$ lie in the complement of that mark. The two restrictions
and their overlap therefore have the common null supplied by the
relative operation. The restriction
to the first term is $u(c)$ at the normal data. By
Lemma~\ref{lem:telescope-scalar} the fiber at $1$ has a lift to that
first term, independent of $c$. The same lift is the twisted Gysin
map on the relative source used to define $v$. To see this, apply the supported twisted Gysin
operation to the strict mark in $A$ before mapping to $D$. Its
target is the motive of $Z\times\mathbb P^1$ with twist
$(N_j-V|_Z)\otimes L$. Using $\alpha$, cancel this twist,
project to $Z$ and restore $N_j-V|_Z$ using $\alpha$. On the
fiber at $1$ this gives the twisted Gysin of $j$. On the
exceptional quotient it is the identity by projective zero-section
normalization. This identifies the lift with the required map.
Fiber trivializations in this argument use the same path
$V|_Z\simeq N_j$ in both cancellations. We obtain $vu(c)\simeq c$.
The construction is natural in derived Cartesian marked diagrams.
The regular immersion and its conormal, its Rees deformation and
the indicated exceptional and strict transforms commute with such
base change. Locally this follows by pulling back the regular
sequence and its deformation chart. The construction also works
with a spectrum of parameters for $c$, since restriction,
cofibers and composition are maps of spectra. This proves
$\mathcal O(D)\simeq\mathcal N(D)$.

Apply the equivalence to the actual operation $a$ followed by
$H_B(Y)\to Q_B(Y)$. Before this quotient, its normal value is
\[
 M_B(Z,N-V_0)\simeq M_B(Z)\xrightarrow{M_B(g)}
 M_B(Y)\xrightarrow{i_Y}H_B(Y).
\]
Indeed, in the relative category over $Z$ its marked zero section
is \eqref{eq:graph-relative-thom-action} applied to the identity
correspondence labelled by $g$. Divide by the hyperplane and
transpose with the given path from $V_0$ to $N$. The cofiber defining
$Q_B(Y)$ supplies a fixed natural null of this normal value. Its
space of lifts to a null of the supported operation, over this fixed
null, is contractible.

We record two compatibilities of this lift. Adjoining a zero block
$E$, dividing by its hyperplane and cancelling $J(E)$ defines a
restriction on operation spectra with $E$ as additional ambient
bundle. On normal data its two possible evaluations use
$\mathbb P_Z(N\oplus\mathcal O)\times_Z
\mathbb P_Z(E|_Z\oplus\mathcal O)$ and
$\mathbb P_Z(N\oplus E|_Z\oplus\mathcal O)$ respectively.
The common compactification for the Thom sum maps to both. Its
maps are isomorphisms near the marks and all its boundary strata
have the empty restriction. Taking cofibers of their boundary
diagrams identifies the evaluations, for arbitrary supported
operations. The corresponding compactification for a finite list
gives these identifications on refinements and permutations.
For disjoint centers in one ambient the same deformation proof
applies with the individual components recorded. The normal model
is the disjoint union of their projective normal models. Keeping
a sublist makes the mark empty on each discarded summand. Hence
normal evaluation intertwines sums and deletions as well. In
both cases the cofiber null of $i_Y$ is preserved. Taking inverses
of the equivalences of operation spectra in these diagrams gives
all the compatibilities of the lifted null. In particular its
restriction on an empty Euler factor is the specified constant
null. This construction needs only the unary pointed contraction
of Lemma~\ref{lem:telescope-scalar}.

\paragraph{Application to the Euler presentation.}
For $n>0$ the projective matching presentation and the integral
coordinate sections give the graph-realized section of the marked-zero
map in Lemma~\ref{lem:graph-euler-section}. By the henselian
decomposition in Section~\ref{sec:labelled-cone}, the group-completed
Euler germ is the cofiber of the finite presentations with empty zero
inside all finite presentations. It suffices to null the actual
stage operation on finite Euler ambients, additively and relative to
the entire empty-zero diagram. For $n=0$ use the finite syntomic
supports directly, with their labels and framings.

\paragraph{Smooth universal marked centers.}
Let $U\to H$ be a finite syntomic Hilbert chart as in
Section~\ref{sec:universal-transfers}. Both schemes are smooth over
$\mathbb Z$. A finite Euler presentation has a line on its ambient and $n$
sections. On the finite algebra of a henselian local test the line is
free. With a trivialization, the parameter for the functions and its
universal ambient are
\[
 H'=\operatorname{Res}_{U/H}(\mathbb A^n_U),\qquad
 U'=U\times_H H'.
\]
The simultaneous universal evaluation $U'\to\mathbb A^n_{\mathbb Z}$ is
smooth. Over $U$ it is evaluation of a vector bundle onto the trivial
rank-$n$ bundle along the marked point of the finite algebra. The map
of vector bundles is split surjective by constant functions, and $U$
is smooth over $\mathbb Z$. Thus its derived zero $Z'\subset U'$ is classical
and smooth over $\mathbb Z$. The map $Z'\to H'$ is finite and quasi-smooth of
virtual dimension $-n$, without a flatness requirement. For $n=0$ set
$H'=H$ and $Z'=U'=U$.

For this \emph{fixed} support, work on an affine chart
$\operatorname{Spec}D_0\subset H'$ and write
$\operatorname{Spec}C$ for its marked zero. For a $D_0$-algebra $A$
put $C_A=C\otimes_{D_0}^{\mathrm L} A$ and
$\ell_A=[L_{C_A/A}]+[C_A^{\oplus n}]$. Lemma~\ref{lem:smooth-base-tests} shows that the whole space
$\operatorname{Map}_{K(C_A)}(\ell_A,0)$ is left Kan extended from
smooth finitely presented $D_0$-algebras. Here is why the endpoints
are retained. Finite projectives on $C_A$ satisfy Milnor patching for
the pullback squares of henselian surjections and lift across such
surjections. Together with filtered continuity, the smooth-algebra
criterion gives the assertion for vector bundles and their group
completion \cite[Appendix A]{cobordism}. On the augmented simplicial
ind-smooth resolution $A_\bullet\to A$ of that criterion, the
augmentations are henselian surjections, so the induced $K_0(C_{A_q})$
are all identified with $K_0(C_A)$. Thus the two endpoints lie in
different components at every level or in the zero component at every
level. In the first case all the path spaces are empty. In the second
case realization on the connected pointed components commutes with
taking the path space between the specified endpoints, giving
$\operatorname{Map}_{K(C_A)}(\ell_A,0)$. To compare with the
left Kan extension of the restricted path functor, express that
extension as a colimit of smooth representables. Each smooth
representable takes this augmented resolution to a colimit diagram
by the proof of \cite[Proposition A.0.1]{cobordism}. The same holds for
their colimit. The comparison with the actual path functor is an
equivalence on the ind-smooth levels by filtered continuity, and
therefore on the augmentation by the connected-component calculation.
This proves the smooth presentation with all its path simplices. Taking the colimit
over objects $V\to H'$ of the smooth affine site carrying a choice of
such a path on $Z'_V$ now supplies the full framing diagram.
The label is on the finite syntomic ambient. Its parameter is
\[
 L=\operatorname{Res}_{U'_B/H'_B}(U'_B\times_B Y),\qquad
 L_V=L\times_{H'} V,
\]
where the subscript $B$ denotes product with $B$ over $\mathbb Z$. On these
parameters both $L_V$ and the marked zero $Z'\times_{H'}L_V$ are
smooth over $B$. Indeed $Z'_V$ is smooth over $Z'$ and $L_V$ is
smooth over $B\times_{\mathbb Z} V$. The smoothness assertion follows simultaneously for all stages of
the framing diagram. The label on the entire finite flat ambient is
what makes its Weil restriction smooth. An
individual pullback of a universal mark to a test can have singular
support.

On one such smooth chart $X$ let $w:W\to X$ be its finite syntomic
ambient, $f:Z\to X$ its finite marked zero, and $g:Z\to Y$ its
label. At this stage $X$ and $Z$ are smooth over $B$. Take
$E=w_*\mathcal O_W$, a finite locally free sheaf. The canonical
surjection $\operatorname{Sym}(E)\to w_*\mathcal O_W$ embeds $W$ in
$\mathbf V_X(E)=\operatorname{Spec}_X\operatorname{Sym}(E)$.
Consequently $j:Z\to\mathbb P_X(E\oplus\mathcal O)$ is a closed
immersion. In the affine chart the cotangent triangle and the
degree-$n$ framing of $f$ give
\[
 [N_j]\simeq [E|_Z]-[L_{Z/X}]
          \simeq [E|_Z]+[\mathcal O_Z^n].
\]
Use $E\oplus\mathcal O^n$, pulled back from $X$, as the ambient
marking. The supported null just constructed applies to this
closed immersion and to its quotient by the ambient hyperplane.

It remains to identify the resulting null with one on the
original stage. Over $X\times\mathbb P^1$, multiply the embedding
coordinates by a section of $L=\mathcal O([0])$ vanishing at $0$
and trivialized at $1$. In our conormal convention this gives
coordinates $E\otimes L^{-1}\to\mathcal O_{Z\times\mathbb P^1}$.
Write $E_t=E\otimes L^{-1}$. The resulting map of $Z\times\mathbb
P^1$ to the projective completion of $\mathbf V(E_t)$ is finite
and quasi-smooth throughout. Indeed its graph into the smooth
relative affine bundle over $Z\times\mathbb P^1$ is a section, and
projection to the affine bundle over $X\times\mathbb P^1$ is the
base change of $f$. Its cotangent class is $[L_f]-[E_t|_Z]$.
This gives a kernel with the transported framing even at the
zero-coordinate fiber. The support misses the relative hyperplane.
Dividing by that hyperplane and cancelling $J(E_t)$ by
\eqref{eq:graph-relative-thom-action} over the whole parameter,
before evaluating either end, gives an untwisted section of
$P^n\otimes H_{X\times\mathbb P^1}(Y_{X\times\mathbb P^1})$.
By smooth adjunction it is a map
$M_B(X\times\mathbb P^1)\to P_B^n\otimes H_B(Y)$.
At $1$ it is the closed-mark operation after cancellation. At $0$
the zero-block identity identifies it with the original stage
class of $f$. The ordinary endpoint homotopy over $X$ in
Lemma~\ref{lem:telescope-scalar} compares these two evaluations.
This gives the required null in $P_B^n\otimes Q_B(Y)$.

The embedding by the multiplication algebra commutes with every
base change of the Euler ambient. In a disjoint union it restricts
on each component to that component's embedding with zero
coordinates in all complementary summands. This holds over the
entire scaling family, with the same parameter section. The
zero-block, permutation and deletion compatibilities above therefore
apply to all finite pointed sets indexing the additive presentation.
On a component with empty mark this whole family is empty.
Changes of Hilbert chart, of the trivialization of the Euler line
and of the framing parameters carry the construction to their
pullbacks. To see the Cartesian assertion, work first over a
fixed universal family with its universal functions. The framing
parameters are smooth over the parameter scheme of the functions.
Each marked zero is obtained by derived base change of the same
universal zero. The same holds on common refinements of the Hilbert
charts, since the additional choices of algebra generators form
an open of a vector bundle, and changes of trivialization are
parameterized by units in the finite locally free algebra. The
Weil restriction giving the label is smooth and commutes with these
base changes. This gives derived Cartesian diagrams of marks on
the simultaneous smooth charts. On an arbitrary smooth graph test a derived pullback
of that zero may be singular. Its kernel class and the homotopy
on it are obtained by graph precomposition from the universal chart.
One applies the smooth-pair calculation on the universal chart.
The smooth left Kan extension of framing paths established above
includes all simplices, so the homotopies descend on the framing
diagram, as well as on the nerves of the Hilbert and line charts.
Realizing these additive diagrams, passing to the germ cofiber and
composing with its graph-realized section gives
\eqref{eq:graph-stage-null}. The compact-generator argument proves
\eqref{eq:graph-telescope-test} on the smooth arithmetic models.

Finally a smooth affine label over an affine base lifts to a
smooth affine label over a smooth finitely presented
$\mathbb Z$-algebra mapping to that base, by
Lemma~\ref{lem:smooth-base-tests}(1). Base change of the actual graph map
therefore gives the comparison on these labels. Each graph kernel
carries Nisnevich covers in the label to covering colimits after
Nisnevich localization. Indeed on a henselian local graph test the
truncation of a finite support splits into henselian local factors.
The label lifts on each factor to a cover piece, by the Nisnevich
condition. A lift along an \'etale map is determined on the
truncation. Such lifts descend to neighborhoods by finite
presentation. With the support and framing fixed, the spaces of
lifts on the cover intersections give precisely the \v Cech nerve.
Thus sheafification gives an effective epimorphism and its nerve.
This reasoning applies to each finite tuple before group completion.
The affine basis comparison extends the result to all smooth labels.
Restriction to affine opens and Zariski descent give the assertion
on every classical qcqs base. The specified retraction is the inverse.
\end{proof}

\begin{corollary}[The graph telescope in \(\mathrm{SH}\)]
\label{lem:telescope-field-classical}
For a classical qcqs scheme $S$ and $Y\in\mathrm{Sm}_S$, the map
\begin{equation}\label{eq:telescope-classical}
 \Sigma^\infty_{\mathbb P^1}Y_+
 \longrightarrow
 \operatorname*{colim}_{n\geq0}
 L_{\mathbb A^1}\bigl(P_S^{-n}\otimes
               G_S(K_{n,S}(-,Y)^{\mathrm{gp}})\bigr)
\end{equation}
in $\mathrm{SH}(S)$ is an equivalence.
\end{corollary}
\begin{proof}
Apply the colimit-preserving \(\mathbb A^1\)-localization to
\eqref{eq:graph-telescope-test}. Under the identification of
$L_{\mathbb A^1}M_S(Y)$ with the suspension spectrum of $Y_+$,
the comparison is still induced by the degree-zero graph.
In particular the result uses exactly the coordinate origin on
all transitions, in agreement with the framed Thom comparison
\cite[Construction 3.1.1 and Theorem 3.2.1]{cobordism} and framed
reconstruction \cite[Theorem 18]{reconstruction}.
\end{proof}

\section{Identification with non-\texorpdfstring{\(\mathbb A^1\)}{A1}-invariant motivic spectra}\label{ms:identification}

We again allow an arbitrary qcqs derived base. We use the graph
definition of \(\mathrm{MS}(S)\) and the notation of
Section~\ref{sec:geom}. In particular \(P_{\mathrm{mot}}\)
is the reduced graph projective line in \(\mathrm{MS}(S)\).

Theorem~\ref{ms:excision} shows that the graph functor takes the
elementary blowup squares to pushouts. This includes squares which are
Zariski locally coordinate squares with disjoint summands, by
descent and additivity. The reduced projective
line goes to the invertible object \(Q_Sg_ST_S\), so we obtain
an adjunction
\[
 \Phi_S:\mathrm{MS}(S)\ \rightleftarrows\
 \mathrm{PCatSH}(S)^{\mathrm{gp}}[e^{-1}]:\Gamma_S,\qquad
 \Phi_SM_S(Y)=\mu_S\Pi_S(Y).
\]
The left adjoint is symmetric monoidal and natural in \(S\).
Indeed graphs and products of tests commute with pullback
by Proposition~\ref{prop:twisted-family}. Pullback also
preserves the localization maps and the reduced line. The
universal properties of localization and tensor inversion
therefore give the transformation
\[
 \Phi:\mathrm{MS}(-)\longrightarrow
       \mathrm{PCatSH}(-)^{\mathrm{gp}}[e^{-1}]
 \quad\text{in }\operatorname{Fun}\bigl(\mathrm{dSch}^{\mathrm{op}},
  \operatorname{CAlg}(\operatorname{Pr}^{\mathrm L})_{\operatorname{Sp}/}\bigr),
\]
including its compatibilities for strings of pullbacks.

\subsection{The kernel calculation over a derived base}

For an integer \(n\geq0\), let \(K_{n,S}(X,Y)\) be the space of
finite quasi-smooth spans \(X\leftarrow Z\to Y\), with a path \([L_{Z/X}]+n\simeq0\).
Write \(K_{n,S}(-,Y)^{\mathrm{gp}}\) for the ordinary presheaf
of connective spectra obtained by additive group completion on
graph inputs. The degree-zero graph gives a comparison
\begin{equation}\label{ms:kernel}
 i_Y:M_S(Y)\longrightarrow
 \operatorname*{colim}_{n\geq0}
 P_{\mathrm{mot}}^{-n}\otimes G_S\bigl(K_{n,S}(-,Y)^{\mathrm{gp}}\bigr).
\end{equation}
The transitions use exterior product with the framed origin and
its specified empty restriction at infinity. Concretely one
first has a map from \(P_{\mathrm{mot}}\otimes
G_S(K_{n,S}(-,Y)^{\mathrm{gp}})\) to
\(G_S(K_{n+1,S}(-,Y)^{\mathrm{gp}})\), then tensors by
\(P_{\mathrm{mot}}^{-n-1}\).

\begin{lemma}\label{ms:graph}
The map \eqref{ms:kernel} is an equivalence for every
\(S\in\mathrm{dSch}\) and smooth finitely presented \(Y/S\).
\end{lemma}
\begin{proof}
For a classical base this is Lemma~\ref{lem:graph-telescope}.
Its comparison \(M_S(Y)\to H_S(h_S(Y))\) uses the same graph in
degree zero and the same marked origin for the transitions.
We reduce the derived case to this calculation.

To check base change of the kernels after Nisnevich localization
we may work on affine bases and use the affine subsite. Indeed
the counit from left Kan extension of restriction to that subsite
is a local equivalence, since it is an equivalence on a basis.
Base change of ordinary presheaves preserves the local equivalences.
For a label pulled back from the original base, the graph kernel
on derived affine tests is given by smooth left Kan extension by
Lemma~\ref{six:affine}, applied to source twist \(-n\) and target
twist zero. Restriction to graphs therefore commutes with base
change on these kernels. Indeed the formula in that lemma is
exactly the ordinary pullback on affine graph presheaves, indexed
by smooth algebras mapping to the test algebra. Sifted colimits
commute with finite products. Group completion and realization
then give the base change assertion for \eqref{ms:kernel}, including
the origin transitions.

Locally on the base and the label one can take \(Y\) to be a
standard smooth affine scheme. A standard smooth presentation of
its truncation has finitely many polynomial coefficients and
an inverted Jacobian minor. Replacing the coefficients by
indeterminates gives a smooth affine label over a polynomial
ring over \(\mathbb Z\). Choose lifts of the coefficients to
the animated base. The resulting chart is the desired one,
by the uniqueness of the \'etale lift over the affine space
of free coordinates. Thus \eqref{ms:kernel} on these charts follows
from the classical case. For descent on the base,
open restrictions in \(\mathrm{MS}\) are jointly conservative
for a finite cover. Indeed extension by zero on graph tests
descends by preservation of Nisnevich and coordinate blowup
relations and the projection formula for the reduced line.
Ordinary motives, their shifts and their Tate translates are
generated under colimits by those over the opens, by descent
on the tests. Adjunction then gives joint conservativity.
For descent on the label, take the sieve of standard smooth
affine opens and their refinements. A support over a henselian
local input is finite and splits into henselian
local summands. Each summand maps into a chart containing the
image of its closed point. Two such choices admit a common
refinement around that point by a standard smooth principal
open. Disjoint union of the summands thus gives a lift locally
on the input, and the nerve of choices over a fixed label is
contractible. These lifts descend to Nisnevich neighborhoods
by finite presentation, as in Lemma~\ref{lem:basis}. This
gives the asserted colimit after additive Nisnevich localization
and proves the reduction to charts.
\end{proof}

\subsection{Reconstruction of the framed quotient}

\begin{theorem}\label{ms:comparison}
The graph functor \(\Phi\) is an equivalence of symmetric
monoidal coefficient systems on \(\mathrm{dSch}\).
\end{theorem}
\begin{proof}
Write \(h(Y,\xi)\) also for the additive spectral Yoneda image
of a twisted test, with \(h(Y)=h(Y,0)\). On presheaves this
means the connective spectrum of the additive group completion
at each test. This convention follows from the spectral Yoneda
adjunction, or by mapping into the underlying infinite loop
spaces of an additive spectral presheaf.
Let \(q\) take additive spectral presheaves on twisted tests to
the projective line quotient by Nisnevich localization followed
by \(Q_S\). For such a presheaf \(A\) form
\[
 \mathcal R(A)=\operatorname*{colim}_{n\geq0}
     P_{\mathrm{mot}}^{-n}\otimes G_S\bigl(A(-,-n)\bigr).
\]
The structure maps come from precomposition with the origin
from input twist \(-n-1\) to target twist \(-n\). Evaluation and
realization preserve colimits. The degree \(n\) graph level of
\(h(Y,a)\) is \(K_{n+a,S}(-,Y)^{\mathrm{gp}}\) once \(n+a\geq0\),
since the framing path is \([L_{Z/X}]+a\simeq-n\). Thus \eqref{ms:kernel} and
cofinal reindexing give
\begin{equation}\label{ms:testR}
               \mathcal R(h(Y,a))\simeq
                       P_{\mathrm{mot}}^a\otimes M_S(Y)
\end{equation}
naturally on graphs.

A Nisnevich cover in the label of a twisted representable gives
a Nisnevich equivalence of the realized covering nerve at each
graph level. Indeed a finite support over a henselian local test
splits on truncations into henselian local schemes. The label
lifts on each factor, and \'etale lifting retains the derived label
and its cotangent path. The lifts descend to neighborhoods.
The nerve for a fixed support and framing is the nerve of its
label lifts, so its augmentation is a sheaf equivalence. Additive
group completion preserves the resulting colimit. This is the
basis argument of Lemma~\ref{lem:basis}. Hence \(\mathcal R\)
respects Nisnevich relations, and integer twists suffice for the
remaining checks.

For the map inducing \(e\) before passage to sheaves,
compare the degree-zero graph in its source with the
degree-one kernel in the target \(h(S,1)\). On the reduced line
the composite is exactly the first origin suspension of the
identity graph of \(S\). Its class in the telescope of the target
is the identity under \eqref{ms:testR}. The same calculation with
a label \(Y\) leaves that label unchanged. Integer translates
follow by the shift formula. Indeed for \(\tau=h(S,1)\) the
evaluation of \(\tau\otimes A\) at \(-n\) is that of \(A\) at
\(-n-1\). This gives
\(\mathcal R(\tau\otimes A)\simeq
P_{\mathrm{mot}}\otimes\mathcal R(A)\) by deleting the first
term. Place the fixed translate on the outside and append each
origin in the same order. The identifications then commute with
the transitions by associativity of exterior product. This proves
that \(\mathcal R\) descends to a functor \(\overline{\mathcal R}\)
on the quotient.

There is a natural map \(\Phi_S\mathcal R(A)\to qA\). At stage \(n\)
it is induced by evaluation, since a section on \((X,-n)\) gives
a map from \(q h(X,-n)\) to \(qA\). Equivalently use the graph Kan
extension counit with the indicated twist. The maps commute with
the transitions because \(\Phi_S(P_{\mathrm{mot}})\simeq Q_Sg_ST_S\) uses the
same origin. On \(h(Y)\), the composite with the degree-zero graph
of \eqref{ms:kernel} is the identity. This proves invertibility
there and on every integer translate by the shift formula. These
tests generate after descent, so
\(\Phi_S\overline{\mathcal R}\simeq\mathrm{id}\).

For the other composite, exterior product with graph labels gives
\[
 M_S(X)\otimes\mathcal R(A)\longrightarrow
                 \mathcal R(h(X)\otimes A).
\]
It comes from exterior product at each level, commutes with the
origin, and is associative and unital. On \(h(Y,a)\) it is the
ordinary product equivalence by \eqref{ms:testR}, since the degree-zero
graph comparison respects exterior product with a graph. It is
therefore an equivalence by descent and colimits. This makes
\(\overline{\mathcal R}\) linear over the graph category before
projective-line inversion, and hence over its tensor inversion
\(\mathrm{MS}(S)\). Indeed restriction on module functors along
a tensor inversion is fully faithful, since tensoring the localized
algebra over the original algebra with itself returns the same
algebra by the universal property. Thus
\(\overline{\mathcal R}\Phi_S\) is a linear endofunctor of the
regular module and is tensoring with its value on the unit.
That value is the unit by \eqref{ms:kernel} for \(Y=S\).
\end{proof}

\subsection{The six operations on non-\texorpdfstring{\(\mathbb A^1\)}{A1}-invariant motivic spectra}

\begin{proof}[Conclusion of the proof of Theorem~\ref{ms:quotient}]
By Theorem~\ref{ms:comparison}, the right adjoint \(\Gamma_S\)
is the monoidal inverse of \(\Phi_S\). Thus
\[
 \Theta_S=\Gamma_S Q_S g_S:
  \mathrm{PCatSH}(S)\longrightarrow\mathrm{MS}(S)
\]
is the projective line reflection followed by a monoidal
equivalence. Transport the results of Section~\ref{ms:line}
along this equivalence. The transported pullbacks are the
ordinary ones by naturality of \(\Phi\). Uniqueness of adjoints
identifies the smooth left adjoints and all direct images with
the corresponding functors of \(\mathrm{MS}\). The reflection is
therefore compatible, and Theorem~\ref{six:least} gives the
factorization through \(\mathrm{CatSH}\) by \(\Theta_S^0\).

By Theorem~\ref{ms:stability} the essential image is given by
\eqref{eq:full-line}. Inverting the reduced origin \(e_S\) gives
the same localization. Its universal property applied to the
factorization just obtained gives
\[
 \boxed{\displaystyle
 \mathrm{PCatSH}(S)[e_S^{-1}]
   \simeq\mathrm{CatSH}(S)[e_S^{-1}]
   \simeq\mathrm{MS}(S).}
\]
Here \(e_S\) in the middle term denotes its image under \(L_S^0\).
On the grouplike part of \(\mathrm{PCatSH}(S)\) the kernel of
\(\Theta_S\) is the localizing tensor ideal generated by
\(\operatorname{cofib}(g_Se_S)\). Indeed the cofibers of all
tensor translates of \(g_Se_S\) are the corresponding translates
of this cofiber. The quotient by the localizing subcategory they
generate has exactly the universal property of the inversion.

Explicitly, there is an action
\[
 \operatorname{Corr}(\mathrm{dSch},\mathrm{all},\mathrm{ft})
 \longrightarrow\operatorname{Pr}^{\mathrm L},\qquad
 (X\xleftarrow{a}W\xrightarrow{b}Y)\longmapsto b_!a^*
\]
on \(S\mapsto\mathrm{MS}(S)\). We have \(u^*\dashv u_*\)
for all morphisms, \(u_!\dashv u^!\) for \(u\) in
\(\mathrm{ft}\), tensor product and internal Hom, with the
base change and projection formulas of Theorem~\ref{six:main}.
For smooth \(u:X\to S\) the prescriptions are
\[
 \begin{aligned}
 u_!A&=u_\sharp(A\otimes\Theta_X\operatorname{Th}_X(-[\Omega_u])),\\
 u^!B&=u^*B\otimes\Theta_X\operatorname{Th}_X([\Omega_u]).
 \end{aligned}
\]
For every proper \(u\) the diagonal comparison \(c_u:u_!\to u_*\)
is an equivalence. In particular proper base change holds for
arbitrary derived Cartesian squares. For smooth locally
projective maps compare \cite[Theorem~5.9 and
Proposition~5.13]{ahi}. The identification for all proper maps
uses compatibility with finite direct image and the stable
criterion of Theorem~\ref{proper:main}.

In this case the action has a lax symmetric monoidal refinement
with respect to products of schemes. Indeed the external products
of Section~\ref{six:six} now use the symmetric monoidal structure of
the spectral category. For a finite list of spans, relabeling the
factors relabels the same Cartesian grid of projections. The
comparison with the product of the pushforwards is obtained from
base change and the projection formulas on this grid. The
compatibility for flags of subdivisions there gives naturality
under permutations, grouping and insertion of units. The
external products therefore supply the structure maps of the
lax symmetric monoidal functor, with the ordinary tensor product
on each fiber obtained by restriction to the diagonal.

\end{proof}

Write \(U_S\) for the right adjoint of the restriction of
\(\Theta_S\) to grouplike objects. Under the spectral description
of Proposition~\ref{prop:group-completion}, adjunction gives
\[
 (U_SE)(X,a)\simeq\operatorname{map}_{\mathrm{MS}(S)}
          (P_{\mathrm{mot}}^{\otimes a}\otimes M_S(X),E)
 \qquad(a\in\mathbb Z).
\]
In particular the normalization identifies the specified transfer
\(z_0\) with the quotient to the reduced line. This comparison
is over the generating graphs and is natural in the base.

\section{The affine line and the framed origin}\label{sec:affine-ranks}

The projective line formula identifies the reduced projective line
with the invertible twist. \(\mathbb A^1\)-invariance requires invariance
under the projections \(X\times_S\mathbb A^1_S\to X\). We describe
their joint effect and then separate the two conditions.

\subsection{The simultaneous localization}

Call \(E\) \(\mathbb A^1\)-invariant if the map
\begin{equation}\label{eq:full-affine-line-test}
 \operatorname{Map}(W,E)\longrightarrow
 \operatorname{Map}(W\otimes\Pi_S(\mathbb A^1_S),E)
\end{equation}
is invertible for every \(W\) in \(\mathrm{PCatSH}(S)\). In the
description by sheaves with values in categorical spectra this
means that pullback along the projection is an equivalence at
every twist. Indeed the generators of Theorem~\ref{thm:compact}
test exactly the equivalences on these values. For grouplike \(E\),
Proposition~\ref{prop:group-completion} gives the equivalent conditions
\begin{equation}\label{eq:stable-affine-line-test}
 E(X,a)\longrightarrow E(X\times_S\mathbb A^1_S,a)
 \quad\text{is an equivalence of spectra for every } a\in\mathbb Z
\end{equation}
on all smooth affine tests. Here \(E(X,a)\) is the mapping spectrum
out of \(g_S\Pi_S(X,a)\). The affine basis suffices by
Lemma~\ref{lem:basis}.

\begin{corollary}[Simultaneous localization]\label{cor:stable-affine-line}
On classical qcqs schemes the composite
\[
 \mathrm{PCatSH}(S)\xrightarrow{\Theta_S}\mathrm{MS}(S)
          \xrightarrow{A_S}\mathrm{SH}(S)
\]
is a monoidal reflection onto the objects satisfying both the
projective line formula and \eqref{eq:full-affine-line-test}.
On grouplike objects its right adjoint is \(U_S j_S\).
The same description on grouplike objects holds after any
prime inversion.
\end{corollary}

\begin{proof}
Locality for the projective line formula implies grouplikeness by
Theorem~\ref{ms:stability}. By Theorem~\ref{ms:comparison} the image
of \(g_S\Pi_S(X,a)\) is \(M_S(X)\otimes P_{\mathrm{mot}}^{\otimes a}\).
Adjunction now identifies \eqref{eq:stable-affine-line-test} on the
image of \(U_S\) with the defining relations for \(\mathbb A^1\)-localization of \(\mathrm{MS}(S)\). The presentation by these
relations commutes with extension of spectral scalars by the universal
property of the tensor product of presentable categories.
\end{proof}

\subsection{Objects concentrated in one rank}

\begin{proposition}\label{prop:rank-affine}
Over any field there exist \(\mathbb A^1\)-invariant objects which
are not grouplike, and grouplike \(\mathbb A^1\)-invariant objects
which fail the projective line formula. In the projective
line test \eqref{ms:pbf} one cannot in general restrict to
\(a\leq 0\).
\end{proposition}

\begin{proof}
Fix \(S=\operatorname{Spec}k\) and \(r\in\mathbb Z\).
On integer tests put
\[
 E_r(X,a)=
 \begin{cases}
 H_{\mathrm{top}}(\operatorname{LC}(X,\mathbb Z)),& a=r,\\
 0,&a\ne r .
 \end{cases}
\]
Here \(H_{\mathrm{top}}\) is the ordinary Eilenberg--Mac Lane functor.
In rank \(r\) take the finite locally free degree transfers of
Section~\ref{sec:coeff}. They act on locally constant functions
and hence on their Eilenberg--Mac Lane spectra. Extend by zero using
Lemma~\ref{lem:interval}. Indeed, a nonempty composable chain
with equal endpoint ranks has that same rank at every intermediate
vertex on the support, by Lemma~\ref{lem:rank}. Thus the zero
operations between distinct ranks respect composition. As in
Lemma~\ref{lem:basis}, the sheaf on the integer basis determines
the sheaf on all twists.

We verify descent at the level of spectra. A smooth finite type
scheme over \(k\) is regular, with a finite disjoint union of
irreducible components. For an \'etale \(V\to X\), its generic
points are precisely the points of the fibers over the generic
points of \(X\). Hence on the small Nisnevich site the displayed
spectrum is the product of copies of \(H_{\mathrm{top}}(\mathbb Z)\) indexed by
those fibers. On each generic fiber a Nisnevich cover has a
section, so the augmented \v{C}ech nerve there is split.
This proves descent. The same argument works for products of
any fixed categorical spectrum with graph maps given by pullback
of functions on the finite sets of generic points.

The components of \(X\times\mathbb A^1\) and \(X\) correspond,
so \(E_r\) is \(\mathbb A^1\)-invariant. Equation~\eqref{ms:pbf} for
\(X=S\) and \(a=r-1\) is the map \(H_{\mathrm{top}}(\mathbb Z)\to0\). Taking
\(r=2\) gives an object on which every test with \(a\leq0\) has
both sides zero. Finally replace the value at each component by
\(B^\infty\mathbb N_{\mathrm{disc}}\) as in Example~\ref{ex:cells}.
The degree matrices act by the corresponding homomorphisms of
discrete additive monoids and then by categorical delooping.
This gives an \(\mathbb A^1\)-invariant object whose space of maps from
\(\Pi_S(S,r)\) has additive monoid of components \(\mathbb N\).
\end{proof}

\begin{example}[A failure of locality over a field]\label{ex:rank-not-local}
The spectrum \(E_r\) of Proposition~\ref{prop:rank-affine},
concentrated in rank \(r\), fails the zero-section test.
Indeed \((z_S)_*\mathbf 1_S\) vanishes on positive ranks since
finite direct image evaluates the unit on the base-changed test.
By Lemma~\ref{lem:interval} it is generated under colimits by
tests of rank at most zero with categorical coefficients.
The functor \((\pi_S)_\sharp\) preserves that bound, and the
twist by \(-1\) in \((\pi_S)_!\) lowers it by one. Hence maps
from the source of \eqref{six:zero} tensored with \(T^r\) to \(E_r\)
form a contractible space. Maps from \(T^r\) itself have components
\(\mathbb Z\). The same argument applies to the version with
components \(\mathbb N\) in that proposition.
\end{example}

\begin{corollary}\label{prop:proper-origin}
Over any nonempty qcqs derived scheme \(S\) the cofiber of
\(g_Se_S\) in \(\mathrm{PCatSH}(S)^{\mathrm{gp}}\) is nonzero
after any inversion of primes. It lies outside the essential
image of the corresponding right adjoint of realization.
\end{corollary}

\begin{proof}
Pull back to a residue field. The reduced line, the twist and
the framed point with its empty restriction at infinity all
commute with this pullback. With \(\mathbb Q\) in place of
\(\mathbb Z\), the preceding example with \(r=1\) detects failure
of \eqref{ms:pbf} at \(a=0\) and \(X=\operatorname{Spec}k\).
Indeed the reduced line maps trivially to this object and the
twist has mapping spectrum \(H_{\mathrm{top}}(\mathbb Q)\) into it. Thus \(g_Se_S\)
cannot be invertible even after prime inversion. Its cofiber
has zero realization, and a local object with zero realization
is zero by the adjunction.
\end{proof}

\begin{example}[The first Tate level of filtered de Rham cohomology]
Over $s=\operatorname{Spec}\mathbb Q$, let $H\in\mathrm{MS}(s)$ be
the zeroth filtration piece of the Hodge-filtered de Rham motivic spectrum.
For $E=U_sH$, adjunction and \cite[Remark 3.17, equation (3.16)]{filtered-dr}
give, for every smooth $X/s$,
\[
 \operatorname{map}\bigl(g_s\Pi_s(X,-n),E\bigr)
 \simeq R\Gamma(X,\Omega^{\geq n}_{X/\mathbb Q})[2n].
\]
At $n=0$ this is full algebraic de Rham cohomology, which is
$\mathbb A^1$-invariant. Integration in the polynomial variable gives
a chain homotopy on affine tests, and Zariski descent gives the result
for $X$. At $n=1$ the truncated de Rham complex vanishes on $s$, whereas
on $\mathbb A^1_s$ it has $\mathbb Q[t]\,dt$ in degree one and no
incoming differential. Thus $E$ passes every level-zero test and fails
\eqref{eq:stable-affine-line-test} for $a=-1$ and $X=s$.
\end{example}

\subsection{A coherent cohomology realization}

The rank condition also gives a multiplicative detector. Its value
on the Tate twist records the sign of the symmetry.

\begin{lemma}\label{lem:origin-field-detector}
Let \(s=\operatorname{Spec}k\) be the spectrum of a field. There
is a stable presentably symmetric monoidal category \(\mathcal V_k\)
with nonzero unit and a colimit-preserving strong symmetric
monoidal functor
\[
 R_k:\mathrm{PCatSH}(s)^{\mathrm{gp}}\longrightarrow\mathcal V_k,
 \qquad
 R_k(\widetilde P)=0,\quad R_k(g_s T_s)\simeq\mathbf1[1].
\]
It factors through inversion of all primes invertible in \(k\).
\end{lemma}

\begin{proof}
For a twist \(\alpha\) on a smooth test \(X\) put
\[
 \mathcal L_X(\alpha)=\det(-\alpha)[-\operatorname{rk}\alpha],
\]
taking the shift separately on the clopen rank strata. The graded
determinant is symmetric monoidal for addition of virtual classes.
The sign for interchanging two determinants is the Koszul sign
of the indicated shifts. In the derived category of \(k\)-modules
take the small idempotent-complete stable tensor subcategory
\(\mathcal D_k\) generated by all \(R\Gamma(X,\mathcal L_X(\alpha))\).
Let \(J:\mathcal D_k^{\mathrm{op}}\to
\mathcal V_k=\operatorname{Ind}(\mathcal D_k^{\mathrm{op}})\)
be the inclusion. On generators set
\[
 R_k(g_s\Pi_s(X,\alpha))=J R\Gamma(X,\mathcal L_X(\alpha)).
\]

For a twisted span \(X\xleftarrow{p}Z\xrightarrow{g}Y\) from
\((X,\alpha)\) to \((Y,\gamma)\) retain only the clopen part on
which \(p\) has virtual dimension zero. This operation respects
composition and products since the virtual dimensions add and
are all nonpositive. The retained map is finite syntomic and
classical by Lemma~\ref{lem:rank}. Write \(\omega_p\) for its
relative dualizing line. Its framing and the canonical
identification \(\det(L_p)\simeq\omega_p\)
\cite[Lemma 7.1]{gorenstein} give
\[
 g^*\mathcal L_Y(\gamma)
 \simeq p^*\mathcal L_X(\alpha)\otimes\omega_p .
\]
Use pullback along \(g\) followed by the finite duality trace
along \(p\). This gives the cohomology map in the direction
reversed by \(J\). The determinant identification is compatible
with composition and base change by the same lemma. On finite
locally free algebras the trace on the dual is evaluation at \(1\).
Tensoring two such evaluations gives the evaluation for the
product, and iterating them gives evaluation for a tower under
the tensor--Hom adjunction. These identifications respect all
regroupings, so the trace maps define coherent transfers.
The K\"unneth equivalence over the field supplies the tensor
constraint. It follows on affine tests by tensoring complexes
and on general tests by finite Zariski descent.

These complexes send Nisnevich distinguished squares to pullbacks,
by descent for quasi-coherent complexes. Applying \(J\) therefore
gives pushouts. The distinguished-square criterion on the smooth
affine basis \cite[Proposition A.2(f)]{norms-motivic} applied after mapping
to any object of \(\mathcal V_k\) proves Nisnevich descent.
Additive Day extension with spectral coefficients gives the stated
functor. Restriction to infinity on \(R\Gamma(\mathbb P^1,\mathcal O)\)
is an equivalence, while \(J(k[-1])=\mathbf1[1]\) by passage to
the opposite stable category. The unit \(J(k)\) is nonzero and
the required primes act invertibly on it.
\end{proof}

Over an \(\mathbb F_2\)-scheme the symmetry of \(T_S^{\otimes2}\)
is homotopic to the identity. The permutation matrix represents
the trivial class in \(K_1(\mathbb F_2)=\mathbb F_2^\times\),
and the path pulls back to \(S\). Under a symmetric monoidal
functor to a stable category carrying \(T_S\) to \(\mathbf1[1]\)
the same symmetry would be minus the identity. Hence \(2\) must
annihilate the target unit. After inverting \(2\) this rules out
a nonzero realization with this prescribed Tate value, whereas
Corollary~\ref{prop:proper-origin} still detects the cofiber.

\section{The arithmetic of \texorpdfstring{\(\mathbb A^1\)}{A1}-localization}\label{sec:detect}

Throughout this section \(S\) is a classical qcqs scheme. We
first identify what \(\mathbb A^1\)-localization kills in
\(\mathrm{MS}(S)\), then give detectors over the residue fields.

\begin{lemma}[The reduced affine line]\label{lem:affine-line-ideal}
For a classical qcqs scheme $S$ put
\[
 I_S=\operatorname{cofib}\bigl(\mathbf1_S\xrightarrow{0} M_S(\mathbb A^1_S)\bigr)
       \quad\text{in }\mathrm{MS}(S).
\]
The kernel of \(\mathbb A^1\)-localization is the localizing tensor
ideal generated by \(I_S\).
\end{lemma}
\begin{proof}
The zero section splits the projection. The fiber of the
affine-line projection on the motive of \(X\) is therefore
\(M_S(X)\otimes I_S\). These projections with their Tate
translates present \(\mathbb A^1\)-localization. All the indicated
fibers are in the tensor ideal and \(I_S\) itself is one of them.
\end{proof}

\subsection{Detection by Hochschild and crystalline cohomology}

\begin{proposition}\label{prop:hh}
Let $S$ be a nonempty classical qcqs scheme and let $\Pi$ be any set of primes, including the empty set. The projection
\[
 M_S(\mathbb A^1_S)\longrightarrow M_S(S)
\]
fails to be an equivalence in $\mathrm{MS}(S)[\Pi^{-1}]$. Hochschild homology detects this failure at a characteristic-zero point and at a point of characteristic $p$ when $p\notin\Pi$. Rational crystalline cohomology detects it at every positive-characteristic geometric point for every $\Pi$. The projection in \(\mathrm{PCatSH}(S)^{\mathrm{gp}}[\Pi^{-1}]\) also fails to be an equivalence.
\end{proposition}
\begin{proof}
Choose a geometric point $i:\operatorname{Spec}k\to S$. Symmetric monoidal pullback takes the projection to its counterpart over $k$. If $k$ has characteristic zero, the spectrum $H_k$ representing Hochschild homology of perfect complexes is rational and hence $\Pi$-local \cite[Example 6.4]{ati}. On degree-zero homology the projection gives the inclusion $k\to k[t]$, which misses $t$. Over a nonempty qcqs $\mathbb Q$-scheme one can equally use $H_S$ itself. Multiplication by the universal coordinate on $\mathcal O_{\mathbb A^1_S}$ defines a Hochschild class whose restriction to any nonempty affine open $\operatorname{Spec}A\subset S$ is $t\in A[t]$. A class coming from $S$ would restrict to the image of $A$.

Suppose $k$ has characteristic $p>0$. If $p\notin\Pi$, Hochschild homology over $k$ is $\Pi$-local, and the degree-zero computation $k\to k[t]$ already detects the failure. It also detects it with spectral coefficients $H_{\mathrm{top}}(\mathbb F_p)$ because this cohomology theory takes values in $k$-modules, and hence is an $H_{\mathrm{top}}(\mathbb F_p)$-module under the spectral action. To obtain a detector that survives every prime inversion, use the motivic spectrum representing crystalline cohomology over $W(k)$, with $p$ inverted \cite[Example 6.17]{ati}. This spectrum represents rational crystalline cohomology on smooth tests. By compactness of the smooth suspension motives, evaluation commutes with the telescope inverting $p$. The coefficient field $W(k)[1/p]$ has characteristic zero, so the spectrum is $\Pi$-local. The point has zero first crystalline cohomology. For the affine line the smooth lift $W(k)[t]$ computes rational crystalline cohomology by the complex
\[
 W(k)\langle t\rangle[1/p]\xrightarrow{d}
 W(k)\langle t\rangle[1/p]\,dt,
\]
where the coefficients of a restricted series tend to zero $p$-adically. See \href{https://stacks.math.columbia.edu/tag/07LI}{Stacks Project, Example 60.22.2} for the calculation over $\mathbb F_p$. The same completed de Rham calculation works over $W(k)$. A primitive of
\[
 \sum_{j\geq1}p^j t^{p^j-1}\,dt
\]
would have coefficient $1$ at every $t^{p^j}$, which violates this convergence condition. The displayed form therefore has nonzero first cohomology class after inverting $p$.

In either case, if $H$ denotes the detecting spectrum over $k$, the right adjoint $i_*$ of base change gives the detector $i_*H$ over $S$. Testing the categorical projection against $U_S i_*H$ gives the same map of spectra by adjunction with realization.
\end{proof}

For the empty scheme, descent for the empty cover makes both categories zero. For any nonempty base, the affine chart $V=\mathbb P^1_S-0_S$ containing $\infty_S$ also measures the failure of collapse. The inclusions $\infty_S\subset V\subset\mathbb P^1_S$ yield a cofiber sequence in $\mathrm{MS}(S)[\Pi^{-1}]$
\[
 \operatorname{cofib}\bigl(M_S(S)\to M_S(V)\bigr)
   \longrightarrow P_{\mathrm{mot}}
   \longrightarrow\operatorname{cofib}\bigl(M_S(V)\to M_S(\mathbb P^1_S)\bigr).
\]
Zariski excision identifies the last term with the motive of $\mathbb A^1_S/(\mathbb A^1_S-0_S)$. The first term is nonzero by Proposition~\ref{prop:hh}, since $V\simeq\mathbb A^1_S$ and its projection has the section $\infty_S$. Thus the collapse from $P_{\mathrm{mot}}$ fails to be an equivalence and becomes one after \(\mathbb A^1\)-localization.

For every smooth projective $X/S$, Atiyah duality gives a dual of $M_S(X)$ \cite[Theorem 1.1]{ati}. Whenever the localized unit is \(\mathbb A^1\)-local, every dualizable object $D$ is local. Indeed maps from an acyclic $W$ into $D$ identify with maps from $W\otimes D^\vee$ into the unit, and the acyclics form a tensor ideal.

Singular characteristic-zero bases can behave differently. Over $S=\operatorname{Spec}(\mathbb Q[\varepsilon]/(\varepsilon^2))$ the determinant detects the class of $1+\varepsilon t$ in $K_1(\mathbb A^1_S)\otimes\mathbb Q$ outside the image from $S$. Indeed the subgroup of units $1+\varepsilon\mathbb Q[t]$ is additively $\mathbb Q[t]$, and the units from the base contribute only constants there. Locality of the unit would imply locality of its rational plus summand and of all the Tate twists of this summand. Local objects are closed under colimits \cite[Proposition 6.1]{ati}. The Adams decomposition and the identification of the rational plus unit with the zeroth Adams summand would consequently make the rational spectrum of nonconnective algebraic \(K\)-theory in \(\mathrm{MS}(S)\) \(\mathbb A^1\)-local \cite[Proposition 9.13 and Remark 9.20]{ati}, \cite[Corollary 6.3]{sphere}. The determinant calculation rules this out.

\subsection{Change of spectral coefficients}

Let \(A\) be a commutative ring spectrum, and denote extension
of a stable presentable category \(\mathcal D\) to \(A\)-modules by
\(\mathcal D_A=\mathcal D\otimes_{\operatorname{Sp}}
\operatorname{Mod}_A(\operatorname{Sp})\). There is an equivalence
\begin{equation}\label{eq:torsion-graph-comparison}
 \mathrm{MS}(S)_A\simeq
 \bigl(\mathrm{PCatSH}(S)^{\mathrm{gp}}\bigr)_A
                [(A\otimes g_Se_S)^{-1}]_{\otimes}.
\end{equation}
Indeed the two sides have the same universal property for
\(A\)-linear symmetric monoidal left adjoints, by
Theorem~\ref{ms:comparison}. Free \(A\)-modules on the smooth
affine tests in all integer twists and their shifts give the
corresponding projective line criterion.

The additional comparison with $\mathrm{SH}(S)_A$ is an equivalence precisely when the free $A$-module on the reduced affine line $I_S$ vanishes. Necessity follows by applying \(\mathbb A^1\)-localization to $I_S$. Sufficiency follows because all the graph affine-line projections have fibers $M_S(X)\otimes I_S$, and these maps and their Tate desuspensions present \(\mathbb A^1\)-localization.
\clearpage
\part{Locality and categorical Thom spectra}
\section{Integration with finite support}\label{loc:finite}

We now give a test for an object of \(\mathrm{PCatSH}(S)\) to
belong to the essential image of the right adjoint
\(\mathrm{CatSH}(S)\hookrightarrow\mathrm{PCatSH}(S)\).
Call the additive monoid of a semiring \(R\) \emph{conical}
if \(a+b=0\) implies \(a=b=0\).
This includes \(\mathbb N,\mathbb Q_{\geq0}\) and \(\mathbb B\).

\begin{theorem}\label{loc:summary}
For every \(S\), the spectra \(HR_S\) with \(R\) additively
conical and \(\mathrm{EKGL}_S\) are local in \(\mathrm{CatSH}(S)\).
The same holds for their integer Tate translates and for every
object in the essential image of \(\mathrm{MS}(S)\).
\end{theorem}

For this calculation \(h_S\) denotes additive Yoneda, or its
Nisnevich reflection when working in the sheaf category. We work
first in the geometric factor \(\mathcal G(S)\) and with ordinary
mapping spaces. The coefficient \(H^{\mathrm{geom}}_{S,R}\) is defined in
Section~\ref{sec:coeff}. The presheaf \(\operatorname{Perf}^{\mathrm{cn}}_S\) of connective
perfect complexes, with transfers by pullback and finite direct
image, is constructed in Section~\ref{sec:perfect}.

We allow arbitrary derived affine inputs over an affine base in
the calculations. Left Kan extension from smooth affines to these
inputs, with the same twisted spans, sends representables to
representables. On an integer twist it is the smooth affine left
Kan extension on graphs by Lemma~\ref{six:affine}. This also identifies
the extension of \(f_*h_X(W,\gamma)\) with the presheaf of spans
over the actual base-changed affine input. Indeed there is a map
from the extension to that presheaf by adjunction, and the lemma
computes it on affine integer tests. For variable twists one can
work locally, or retain the input point of \(K\) in the extension
formula as in Proposition~\ref{prop:affine-pullback}. We use the identifications
after Nisnevich sheafification. Extension takes covering relations
to equivalences after sheafification, since labels lift on finite
supports over henselian local inputs. In particular a transformation
out of the preceding presheaf on smooth tests can be evaluated on
the larger tests when the target extends to them. Apply extension
to the transformation and then the counit to the chosen extension
of the target.

\subsection{The integration maps}

Fix a derived affine \(U\). For \(V=\mathbb A^m_U\) write \(r:V\to U\).
The geometric targets \(H^{\mathrm{geom}}_{S,R}\) and \(\operatorname{Perf}^{\mathrm{cn}}_S\) extend to the larger
tests. For the first use the same diagram of smooth labels defining
the induction, evaluated on the larger inputs, followed by Nisnevich
sheafification. For the second use connective perfect complexes.
Restriction back to smooth affines recovers the original sheaves,
since members of a small Nisnevich cover of a smooth scheme are
smooth. For an integer translate or a smooth restriction of a target
use the same extension with the translated or restricted input.

Each target \(F\) has a closed support, natural by inverse image on
graphs and finite image on transfer. The empty support has
contractible fiber. For a section supported on a closed set finite
over \(U\) we use a map
\begin{equation}\label{loc:int}
 \int_{V/U}:F(V,r^*\alpha-[\Omega_{V/U}])_{\mathrm{fin}/U}
       \longrightarrow F(U,\alpha).
\end{equation}
A bound by a finite closed subscheme on truncations suffices.
The maps commute with change of \(U\) by graphs and with finite
quasi-smooth transfers in \(U\), with the indicated twists.
For a finite \(U\)-map \(b:V\to V'\) between such spaces, use
the framing \([L_b]=[\Omega_{V/U}]-b^*[\Omega_{V'/U}]\).
We have
\begin{equation}\label{loc:funint}
 \int_{V'/U} b_*=\int_{V/U},\qquad
 \int_{V/U}s_*=\mathrm{id}
\end{equation}
for a section \(s\). These are identities with their composition
coherences.

For connective perfect complexes take the affine direct image.
Over an affine input the finite bound is contained in the zero
scheme of separate monic polynomials in the coordinates. For a
perfect complex \(C\) with that support, powers of the monics
act by zero in the homotopy category, by compactness and
localization. Tensoring with their two-term Koszul complexes
exhibits \(C\) as a retract of the resulting tensor product.
The simultaneous quotient is finite free over the base,
so the affine direct image is perfect. It is connective by
affineness. The assertions follow from composition and derived
base change for restriction of scalars.

\subsection{The positive labels in the induction}

For \(H^{\mathrm{geom}}_{S,R}\) use the presheaf presentation as the colimit
of \(h_S(Y,0)\) indexed by pairs \((Y,c)\) with
\(c\in\operatorname{LC}(Y,R)\). One may use only labels whose
weight is positive everywhere. Indeed put \(Y_+=\{c\ne0\}\).
If an arrow from \((Y,c)\) to \((Y',c')\) is a span, its part
labelled in \(Y'_+\) is over \(Y_+\) and surjects onto \(Y_+\).
This follows from the degree law and the absence of nontrivial
sums equal to zero. Restricting to these parts defines a retraction
of the index to its positive objects, with natural map to the
retraction given by the partial identity on \(Y_+\). For a positive
target every arrow factors uniquely through this partial identity,
including its space of choices. Thus inclusion of positive objects
is final. The positive index still has finite coproducts, hence
is sifted.

For a span into a positive label use the image of its left leg
as support. Every transition preserves this closed set exactly.
Imposing containment in a fixed closed set commutes with this
colimit, by universality of colimits of spaces over a set.
The only term of empty support in each representable is the
empty span. These supports and the empty-fiber assertion persist
under sheafification, since closed subsets form a sheaf and
sheafification is left exact.

For raw sections supported finitely over \(U\), compose the
left leg to \(V\) with \(r\). It remains quasi-smooth and becomes
finite. Indeed powers of separate monics vanish in
the truncation of the support algebra, which was finite over \(V\).
The new framing is given by cotangent transitivity. This operation
is natural in the positive label diagram. In particular it defines
a map on the full colimit of spaces, retaining the higher paths.

\subsection{Descent of the integral}

Bound the support by \(i:K\hookrightarrow V\) cut out by separate
monics, so \(a:K\to U\) is finite. On the small Nisnevich site of
\(V\), the subpresheaf with this bound is invariant under \'etale
neighborhoods inducing an isomorphism over \(K\). In fact a
representing span has a unique lift of its support to that
neighborhood, with contractible choices. On truncations the
defining ideal acts nilpotently, and the lift on the reduction
is prescribed. Use \'etaleness to lift over the derived structure.
For the converse, composition with the neighborhood is finite
on this support since over a thickening of \(K\) the neighborhood
is still an isomorphism. This works with every positive label.

More explicitly the bounded presheaf on the affine \'etale basis
is \(i_*G\), for \(G\) its presheaf inverse image on \(K\).
To compute the unit at an \'etale affine \(W/V\), take the
neighborhood colimit over \'etale affines \(W'/V\) with a map
\(W_K\to W'_K\). The neighborhoods of \(W_K\) over \(W\)
are cofinal. In \(W\times_V W'\) retain the prescribed graph
over \(W_K\), removing the other part of the fiber. One may take
a principal open containing the graph and missing that other part,
as the two are disjoint closed subsets in the affine product.
Products give common refinements and the open equalizer of two
maps agreeing over the closed part allows further shrinking.
This proves the cofinality and the unit assertion by the preceding
invariance. The calculation respects clopen decompositions by
splitting a span into its parts.

Restriction along a finite map of small Nisnevich sites commutes
with sheafification on disjoint-union preserving presheaves of
commutative monoids in spaces. To recall the argument, restriction
preserves sifted colimits and finite sums. It takes the covering
relations on free generators to local equivalences. On a henselian
local input the base change is a finite union of henselian local
schemes, so each of a finite list of labels lifts separately on
each clopen factor. The covering nerve of these lifts is locally
effective. This checks the generating relations, as in
Section~\ref{six:foundations}. Restriction also preserves sheaves.
Applying this first to \(i\) and then to \(a\), the sheaf of
bounded sections on \(V_{U'}\), for \(U'\) \'etale over \(U\),
is the sheafification of the raw bounded sections. Indeed the
two presentations on \(U\) are \(a_*L_{\mathrm{Nis}}G\) and
\(L_{\mathrm{Nis}}a_*G\). Bounding a section commutes with
sheafification by the discrete support map.

The raw integral therefore induces \eqref{loc:int}. Any two bounds
are contained in a third by multiplying the monics in each
coordinate. Composition of the same finite legs gives
\eqref{loc:funint} and the mixed base change identities before
sheafification. These identities descend with their coherences
by functoriality of sheafification. For finite changes of input
one uses the same finite-restriction calculation.

\section{Comparisons on a square}\label{loc:square}

Consider a commutative square of affines
\begin{equation}\label{loc:diagram}
\begin{array}{ccc}
 Y&\xrightarrow{\ h\ }&V=\mathbb A^m_S\\
 {\scriptstyle q}\downarrow&&\downarrow{\scriptstyle p}\\
 X&\xrightarrow{\ f\ }&S
\end{array}
\qquad h,f\ \text{finite},\quad q\ \text{smooth}.
\end{equation}
We do not require the square to be Cartesian. Denote the canonical
comparison of Section~\ref{six:squares} by \(\chi:p_!h_*\to f_*q_!\).

\begin{proposition}\label{loc:comparison}
For each \(F\) of Section~\ref{loc:finite} and \(A\) over \(Y\),
precomposition with \(\chi\) induces an equivalence
\[
 \operatorname{Map}(f_*q_!A,F)
   \longrightarrow\operatorname{Map}(p_!h_*A,F).
\]
\end{proposition}

\begin{proof}
By colimits take \(A=h_Y(W,\gamma)\) with \(W\) smooth affine
over \(Y\). Write the right side by adjunction as maps
\(\psi:h_*A\to p^!F\), where evaluation of \(p^!F\) on
\((U,\beta)\) uses \(F(U,\beta-[\Omega_p])\). A raw element
of \(f_*q_!A\) over \((U,\alpha)\) is a span
\[
 s=(U_X\leftarrow Z\to W),\qquad
 [L_{Z/U_X}]+\gamma|_Z-[\Omega_q]|_Z=\alpha|_Z .
\]
For \(v:Z\to W\to Y\to V\) use the graph of this coordinate.
On the \(V\)-test \(U\times_S V\) there is an element
\(\widetilde s\) of \(h_*A\) given by
\[
 U\times_S Y\longleftarrow Z\longrightarrow W .
\]
Its left leg is finite by the graph argument, and quasi-smooth
with cotangent class \([L_{Z/U_X}]-[\Omega_q]\).
The input twist is \(\alpha\) pulled back from \(U\).
Define
\[
                  (I\psi)(s)=\int_{U\times_S V/U}\psi(\widetilde s).
\]
The value is supported on the image of \(Z\) under
\((Z\to U,v)\), since off this image the input is empty.
This image is finite over \(U\). A change of \(U\) by
a span acts on the graph by the product span with \(V\).
The mixed base change property of \eqref{loc:int} proves naturality.
The construction is functorial in the spaces of inputs and of
transformations.

For a \(V\)-test \(U\), the mate of \(\chi\) composes the finite
leg from \(U\times_VY\) to \(U_X\) and changes the input twist
by \(-[\Omega_p]\). Lifting this composite back by the preceding
formula is exactly the transfer along the graph
\(U\to U\times_S V\) of the structural map. This is an arrow of
\(V\)-tests with \(V\) acting by the second projection on the
product. Its integration is the identity by \eqref{loc:funint}.
Hence \(\chi^*I=\mathrm{id}\).

For the other composite let \(\phi:f_*q_!A\to F\). Write
\(\Gamma_u s\) for the span obtained by retaining the label
and inserting \(u:Z\to\mathbb A^n_U\) in the left leg. Its
input twist is \(\alpha-[\Omega_{\mathbb A^n_U/U}]\).
Then
\begin{equation}\label{loc:other}
 (I\chi^*\phi)(s)=\int_{\mathbb A^m_U/U}\phi(\Gamma_v s).
\end{equation}
To compare it with \(\phi(s)\) one must contract the extra
coordinate compatibly with all spans. We give the coherence
argument next.

For a finite affine \(Z/U\) let \(\mathcal I(U,Z)\) have objects
\((n,u:Z\to\mathbb A^n_U)\), and morphisms finite \(U\)-maps
\(b:\mathbb A^n_U\to\mathbb A^{n'}_U\) with a path \(bu\simeq u'\).
Use the corresponding undercategory with the indicated class of
arrows, so all homotopies are retained. Its classifying space
is contractible. Indeed every tuple can be sent to zero by
separate monics annihilating it on \(\pi_0\), with a choice of
nullhomotopies. The zero tuple receives the zero section from
the empty tuple. The classifying space is therefore connected.
Taking products of ambient spaces with concatenation of tuples
makes it a commutative monoid in spaces. The diagonal is finite
and gives a natural transformation from the identity to doubling.
A connected commutative monoid in spaces is grouplike, so
cancelling the identity shows that the identity map is homotopic
to the constant at the unit.

The assignment
\begin{equation}\label{loc:coordinates}
 (n,u)\longmapsto \int_{\mathbb A^n_U/U}\phi(\Gamma_u s)
\end{equation}
is a diagram in the space \(F(U,\alpha)\). Indeed
\(b_*\Gamma_u s=\Gamma_{bu}s\) by cotangent transitivity, and
integration cancels \(b_*\). This gives the paths on arrows
and their compatibilities on all simplices. The empty tuple
gives \(\phi(s)\). The desired comparison on a test now comes
from a contractible space of paths between the two tuples in
the classifying space.

For clarity we spell out how the comparison gives a path of
transformations. Take the category of elements of the source
presheaf with arrows directed by precomposition. An arrow
from \((U_0,s_0)\) to \((U_1,s_1)\) uses a span
\(U_1\xleftarrow{a}D\xrightarrow{b}U_0\) and the specified
identification of the resulting element with \(s_1\).
The new support is \(D\times_{U_0}Z_0\).

For an interval \([i,j]\) of a string of arrows write its composite
span, apex and support as
\[
 U_j\xleftarrow{a_{ij}} D_{ij}\xrightarrow{b_{ij}}U_i,
 \qquad W_{ij}=D_{ij}\times_{U_i} Z_i\simeq Z_j .
\]
Here \(Z_i\) is the support of \(s_i\), and the last identification
uses the given simplex in the category of elements. Put
\(s_{ij}=b_{ij}^*s_i\) on the apex, so
\((a_{ij})_*s_{ij}=s_j\). In these formulas the twist on
\(D_{ij}\) is the one pulled back from \(U_i\), with the path
of the span used for the transfer to \(U_j\). Evaluation on these
possibly nonsmooth affines uses the extension at the start of
Section~\ref{loc:finite}.

Use the category \(\mathcal I(D_{ij},W_{ij})\) on this interval.
For a terminal enlargement to \([i,l]\) the support is obtained
by base change along \(D_{il}\to D_{ij}\). For an initial
enlargement to \([r,j]\) write
\[
 D=D_{ij},\qquad D'=D_{rj}=D\times_{U_i}D_{ri},
 \qquad \rho:D'\longrightarrow D .
\]
The map \(\rho\) is finite quasi-smooth. The identification
\(Z_i\simeq D_{ri}\times_{U_r}Z_r\) gives an equivalence
\(W_{rj}\simeq W_{ij}\) over \(D\), compatible with the labels.
The comparison
\[
 W_{rj}\longrightarrow D'\times_D W_{ij}
\]
is the graph of the additional projection, given by the relative
diagonal on the \(D_{ri}\) factor. For instance take all tests
and bases equal to \(\operatorname{Spec} k\), all twists zero,
the initial support the identity and the preceding span finite
\'etale with apex \(D_{ri}=\operatorname{Spec} k\amalg
\operatorname{Spec} k\). For the identity interval at \(i=j\)
the enlarged support has two points and the displayed target
has four.

For a tuple \(u:W_{ij}\to\mathbb A^n_D\), first base change
the ambient space and then restrict the resulting tuple along
this graph. This gives \(u':W_{rj}\to\mathbb A^n_{D'}\).
Finite maps of ambient spaces base change, and paths of tuples
restrict in the same way. These operations give a diagram of
classifying spaces on the twisted arrow category of the category
of elements.

On \([i,j]\) evaluate \eqref{loc:coordinates} at \(s_{ij}\)
and transfer along \(a_{ij}\). For the initial enlargement
one has identities of framed spans
\[
 s_{ij}=\rho_*s_{rj},\qquad
 \Gamma_u s_{ij}=(\rho\times\mathrm{id}_{\mathbb A^n})_*
                       \Gamma_{u'}s_{rj}.
\]
Indeed the finite leg on the right is composed with the
projection, retaining the same coordinate and label on the
support. The paths are those of cotangent transitivity.
The transfer here is along \(\rho\), whereas the graph above
is used only to restrict coordinates. Naturality of \(\phi\)
and compatibility of integration with finite transfers now give
\[
 \int_{\mathbb A^n_D/D}\phi(\Gamma_u s_{ij})
 \simeq
 \rho_*\int_{\mathbb A^n_{D'}/D'}\phi(\Gamma_{u'}s_{rj}).
\]
Composing with \((a_{ij})_*\) yields the value for the enlarged
interval. At the terminal end the corresponding identity follows
by pulling back the graph and the integral along the label of
the appended span and then composing the finite legs.

Successive initial enlargements restrict the tuple along the
composite map of supports. Initial and terminal enlargements
commute by base change in the Cartesian square of apices
\(D_{rl}\simeq D_{rj}\times_{D_{ij}}D_{il}\).
For longer strings all these comparisons are induced by the
projections of the same iterated fiber product and the filtration
of its relative cotangent complex. The coherence of the transfers
and of \eqref{loc:funint} therefore supplies a map of diagrams into
the values of \(F\) at the terminal vertices of the intervals.

The limit of those latter values is the space of sections
over the category of elements, by the end formula applied
to the constant point and the diagram of values. The limit
of the classifying spaces is contractible since each term is.
Both the empty tuple and the pulled-back label coordinate
define points of this limit. Their images are \(\phi\) and
\eqref{loc:other}, respectively. The resulting path is natural
in \(\phi\), as the contractible diagram is independent of
\(\phi\). This proves \(I\chi^*\simeq\mathrm{id}\).
\end{proof}

\section{Iteration and categorical coefficients}\label{loc:iterate}

The following step is needed because one must test the two arrows
after strings of operations, including finite direct images.
In the original geometric theory denote by \(f^!\) the right
adjoint of \(f_*\) for finite \(f\), and by \(q^!\) the twisted
pullback for smooth \(q\). In particular these individual right
adjoints are available before imposing the tests.

Consider the family generated under limits by objects
\[
                 g_* f^! F,\qquad
 X\xrightarrow{f} S,\quad X\xrightarrow{g} R',
\]
in the fiber over \(R'\). Here \(S\) is affine, \(f\) is finite,
\(g\) is arbitrary, and \(F\) runs through the targets of
Section~\ref{loc:finite}, their smooth restrictions and their
integer translates. The original targets on any base belong to
this family by open descent.

Every member is right orthogonal to \eqref{six:exchange} and \eqref{six:zero}. Indeed
for a generator first pull the test back along \(g\), using
smooth and finite base change, and then apply \(f_*\).
For the exchange test use the square for
\(p:\mathbb A^1_S\to S\) and \(f\) to move \(f_*\) through
the smooth pushforward when mapping into \(F\). This step is
allowed by Proposition~\ref{loc:comparison} for all inputs on
\(\mathbb A^1_X\). The remaining comparison is for the composite
finite map by horizontal pasting. For zero cancellation the
same argument gives the square for the finite map \(zf\) into
the line over \(S\), with lower map \(f\) and left vertical
identity. Proposition~\ref{loc:comparison} applies to both.
Here and below the cotangent twist of affine space passes through
finite direct image by invertibility.

We verify closure under the right adjoints of all four operations
used to generate \(\mathrm{CatSH}\).
\begin{itemize}
\item Arbitrary ordinary direct images compose. Finite extraordinary
pullback passes through \(g_*\) by taking right adjoints of finite
base change, and two finite extraordinary pullbacks compose.
\item Smooth restriction passes through \(g_*\) by smooth base
change for the smooth left adjoint. To restrict \(f^!F\) along a
smooth \(q:Y\to X\), work on affine charts of \(Y\) trivializing
\(\Omega_q\). On such a chart embed \(Y\) into some
\(\mathbb A^m_S\) by lifting generators of its truncation over
the affine base. This is possible because \(X\) is finite over
\(S\). It gives \eqref{loc:diagram}. Taking mates in
Proposition~\ref{loc:comparison} gives
\[
                         q^! f^! F\simeq h^!p^!F .
\]
Removing the integer twist gives the desired assertion. The
integer twist passes through \(f^!\) by the projection comparison
for invertible objects and adjunction. Restore the original object
by the limit of ordinary direct images from the affine open basis.
\item For a smooth label \(u:W\to R'\), internal Hom from its
untwisted generator is \(u_*u^*\) by the smooth projection
formula. For a twisted label insert the inverse twist on \(W\).
This reduces to integer shifts by open descent.
\end{itemize}
All these right adjoints preserve limits. Thus the family is right
orthogonal to the two tests after every string of generating
operations, proving geometric locality.

For the passage to categorical spectra use
Lemma~\ref{lem:cat-eval}. For all these targets the space of additive
units is contractible on every test. This follows from the empty
fiber of support for the induced objects and from direct sum
for perfect complexes. In particular for any geometric \(G\)
and categorical coefficient \(C\) one has
\[
 \operatorname{Map}(C\boxtimes G,\mathbb F\boxtimes F)
 \simeq\operatorname{Map}_{\mathrm{CatSp}}
       (C,B^\infty\operatorname{Map}(G,F)).
\]
The lemma uses categorical delooping preserving limits of these
monoids, since the positive deloopings have contractible cores.
Thus geometric locality suffices for all categorical translates.
This proves the assertion for the indicated spectra, and
integer translates are handled by the same proof. The assertion
for \(\mathrm{MS}(S)\) follows by factorization of the reflection
through \(\mathrm{CatSH}(S)\) and composition of right adjoints.
This completes the proof of Theorem~\ref{loc:summary}.

\begin{remark}\label{loc:principle}
The proof applies to any geometric sheaf extended to the larger
affine tests with the following properties. It has a closed support
taking sums to unions, compatible with graphs and finite transfers,
with contractible empty fiber. On sections with a finite bound it
has the additive maps \eqref{loc:int} with their base change, transfer
and composition identities \eqref{loc:funint}, including the same
properties after smooth restriction and translation of twists.
Indeed only these assertions about the target enter the graph
construction and its two inverse identities. An analogous argument
with categorical coefficients is given below.
\end{remark}

\subsection{Locality after inversion of the split zero}

There is a further class of coefficients for which one can dispense
with any support assumption on sections. Let
\(d:\mathbf 1_S\to T_S\) be the transfer of the derived zero of
the zero function on \(S\), with the framing supplied by that
presentation. Write \(d\) also for the induced operation
\(F(U,\alpha)\to F(U,\alpha-1)\) on sections.

\begin{proposition}\label{loc:split-zero}
Every object of \(\mathrm{PCatSH}(S)\) on which the split zero
acts invertibly is local in \(\mathrm{CatSH}(S)\).
\end{proposition}

\begin{proof}
Consider first a geometric target \(F\) with this property.
Use its left extension to the larger affine tests of
Section~\ref{loc:finite}. The operation remains invertible there,
since extension respects the constant twist and its split zero
transfer. We prove the assertion of
Proposition~\ref{loc:comparison} with target \(F\). Keep the
notation \(s,Z,v,\widetilde s,\psi\) of its proof.

A choice of equations for \(v\) consists of a monic polynomial in
each coordinate, over \(U\), with nullhomotopies of their values
on \(Z\). Such choices exist by finiteness. For a
nonempty finite ordered list \(J\) of choices take the simultaneous
derived zero locus
\[
 b_J:K_J\longrightarrow U\times_S V,\qquad
 a_J:K_J\longrightarrow U .
\]
The composite \(a_J\) is finite quasi-smooth of virtual dimension
\(m-m|J|\), with the framing from the relative coordinates and
the equations. Put
\[
 (I_J\psi)(s)=d^{-m|J|}
       (a_J)_*\, b_J^*\psi(\widetilde s)\in F(U,\alpha).
\]
Here the starred operations are graph pullback and framed
transfer on tests. Before applying the inverse power the resulting
twist is \(\alpha-m|J|\).

For a sublist \(J'\) the map \(K_J\to K_{J'}\) is a
\(V\)-map. Pullback followed by transfer along it acts on the
restriction of \(\widetilde s\) by \(m(|J|-|J'|)\) split zeros.
Indeed this operation appends the deleted equations on the
support of that restriction, where the specified nullhomotopies
identify them with zero. This is an identity of framed spans by
cotangent transitivity. Applying \(\psi\) and composing transfers
therefore identifies \(I_J\) with \(I_{J'}\). For nested deletions
these identifications are coherent. The derived intersections are
indexed by the equations, the identifications with split equations
are products of the specified paths, and the framings use the
additivity of the cotangent filtration for forgetting factors.
Equivalently, before cancelling \(d\), these form a map from the
constant point to the diagram of section spaces with transitions
given by adjoining the indicated split equations. The maps from
\(F(U,\alpha)\) given by adjoining all the split equations of each
list trivialize that diagram by equivalences. This description
includes the symmetries that reorder the summands of a framing.

The category of nonempty lists, with order-preserving sublist
inclusions and paths of their entries, has contractible classifying
space. Prepending one fixed choice receives natural maps from the
identity and from the constant singleton. Thus the formula defines
\((I\psi)(s)\) independently of choices. To obtain naturality, use
the interval construction of Proposition~\ref{loc:comparison} with
the classifying space of lists in place of the space of tuples.

On \([i,j]\) take the monic equations over \(D_{ij}\), with
nullhomotopies of their values on \(W_{ij}\). Evaluate the formula
at \(s_{ij}\) and transfer the answer along \(a_{ij}\).
For a terminal enlargement the equations and the nullhomotopies
both undergo base change. For an initial enlargement use
\(\rho:D'=D_{rj}\to D=D_{ij}\) as above. Pull the equations
back along \(\rho\) and restrict the nullhomotopies along
\(W_{rj}\to D'\times_D W_{ij}\). Denote the resulting list by
\(J_\rho\). Derived zero loci of the ambient equations satisfy
\[
 K_{J_\rho}=D'\times_D K_J .
\]
Write \(\rho_K:K_{J_\rho}\to K_J\) for the projection.
The lifted spans satisfy
\(\widetilde{s}_{ij}=(\rho\times\mathrm{id}_V)_*
\widetilde{s}_{rj}\) by composition of finite legs.
Naturality of \(\psi\) and base change along \(b_J\) give
\[
 b_J^*\psi(\widetilde{s}_{ij})
 \simeq(\rho_K)_* b_{J_\rho}^*\psi(\widetilde{s}_{rj}).
\]
Since \(a_J\rho_K=\rho a_{J_\rho}\) and the split zero commutes
with transfers, we obtain
\[
 (I_J\psi)(s_{ij})\simeq \rho_*(I_{J_\rho}\psi)(s_{rj}).
\]
These identifications respect sublist inclusions since the
nullhomotopies for deleted equations restrict along the same
map of supports. The Cartesian squares of equation loci and
the maps of supports compose under nested enlargements as in
Proposition~\ref{loc:comparison}. This gives the required map of
diagrams. The limit of the classifying spaces is contractible,
so the end formula supplies a transformation naturally in \(\psi\).

For \(I\chi^*\phi\) the operation inside \(\phi\) pulls the graph
of \(v\) to \(K_J\) and composes back to \(U\). Its support is
the derived zero of all the chosen equations on \(Z\).
The same paths identify this with \(d^{m|J|}s\), proving
\(I\chi^*\phi\simeq\phi\). For the opposite composite on a
\(V\)-test \(U\), the lifted span is the transfer along the graph
of \(U\to V\), as in Proposition~\ref{loc:comparison}. Choose the
single list entry consisting of the coordinate functions minus
their values on that graph. Then \(K_J=U\) and the graph
self-intersection contributes \(d^m\), exactly cancelled in
the displayed formula. This choice is compatible on every
interval because the spans are over \(V\). Thus
\(\chi^*I\simeq\mathrm{id}\).

The proof of Section~\ref{loc:iterate} applies since the property
of inverting \(d\) persists under smooth restriction and integer
translation. Finally evaluate a categorical target on each
coefficient \(G_{n,r}\). The resulting geometric sheaves invert
\(d\), and the operations used to generate the localization act
on exterior products through the geometric variable. The
comparison for these sheaves therefore proves the categorical
assertion by generation.
\end{proof}

In particular any group completion followed by reflection at the
split zero is local. For the group completion of connective
perfect complexes, the split zero induces the sum of the identity
and the operation induced by shifting a complex by one.
Inverting this sum is an additional condition. Over a field the
group of components of the split group completion is freely
generated by the shifts \(k[i]\) for \(i\geq0\), and this
endomorphism is multiplication by \(1+t\) on \(\mathbb Z[t]\).
It is injective and fails to be surjective.

\section{Categorical Thom spectra}\label{sec:thom}

The twist on a smooth test allows us to associate a motive to a family
of virtual bundles. Varying the family over the algebraic \(K\)-theory
space gives a Thom construction. Two features of this construction
will be important. A path between virtual bundles acts on the framing
of a correspondence, and the fiber of a family over a virtual bundle
is a space of choices of structure on a finite derived scheme.

\subsection{The Thom diagram}

Write \(\mathcal H(S)=\operatorname{Sh}_{\mathrm{Nis}}(\mathrm{Sm}_S)\)
for the \(\infty\)-topos of Nisnevich sheaves of spaces, and \(yU\)
for the sheaf represented by a smooth test. Let \(K\) be the sheaf of
algebraic \(K\)-theory spaces of perfect complexes, using
the infinite loop space of nonconnective \(K\)-theory. This has
the usual connective \(K\)-theory space as its underlying space. A \emph{stable
tangential structure} on the smooth site is a map
\(\beta\colon B\to K\) in \(\mathcal H(S)\). For a presheaf of
structures we first take its Nisnevich sheafification. The rank is
the composite of \(\beta\) with the map from \(K\) to the sheaf of
locally constant integers.

Let \(A=L_{\infty\text{-}\mathrm{adj}}\mathbb F\) be the categorical
spectrum obtained from the Gray unit by freely adjoining left and
right adjoints in all stable dimensions. Restriction along
\(\mathbb F\to A\) induces an equivalence on mapping spaces into
every categorical spectrum having these adjoints. The right adjoint of the monoidal localization is lax monoidal.
Applying it to the localized unit gives \(A\) its associative
multiplication
\cite[Remark~6.1.4 and Theorem~6.1.8]{catsp}. Under the framed
cobordism hypothesis, \(A\) has a model given by the infinite
delooping of the category of stably framed bordisms
\cite[Theorem~6.4.1]{catsp}. We use its universal property.
Set
\[
 \mathrm{CatM}_S=A\boxtimes m(S).
\]
For \(P\in\mathcal G(S)\) we have
\(\mathrm{CatM}_S\otimes(\mathbb F\boxtimes P)\simeq A\boxtimes P\).
This formula applies the free adjoint construction to the coefficient
\(\mathbb F\) of the exterior product. It requires no assertion that
localization on arbitrary categorical spectra is smashing.

The graph functor \(yU\mapsto m(U)\) of
Proposition~\ref{prop:twisted-family} extends to a symmetric monoidal
colimit-preserving functor from \(\mathcal H(S)\), with its cartesian
product, to \(\mathcal G(S)\). Indeed, the covering relations hold
by definition, and the product formula on representables extends
by colimits in both variables. In particular \(\mathcal H(S)\) acts
on \(\mathrm{PCatSH}(S)\) through the geometric factor. For a sheaf
\(D\), we use the following model for diagrams indexed by \(D\)
in these coefficients \cite{internal-presentable},
\[
 \mathrm{PCatSH}(S)[D]=
 \operatorname{Fun}^{\mathrm L}_{\mathcal H(S)}
       \bigl(\mathcal H(S)_{/D},\mathrm{PCatSH}(S)\bigr).
\]
The subscript denotes module functors and module natural
transformations. The action on the slice sends \(V\) and
\(Y\to D\) to \(V\times Y\to Y\to D\). At \(D=*\), evaluation at
the terminal sheaf identifies the category with \(\mathrm{PCatSH}(S)\).
Its inverse sends \(E\) to \(V\mapsto\Pi_S(V)\otimes E\), where
\(\Pi_S(V)\) is the extension of \(\Pi_S\) from smooth tests by
colimits. This follows from linearity applied to \(V\times *\).

To specify variance, let \(f:D\to D'\) be a map in \(\mathcal H(S)\).
Write \(\Sigma_f\) for postcomposition on slices and \(f^\star\)
for its right adjoint, pullback in the topos. Both are linear and
preserve colimits, since colimits in a topos are universal. Define
\[
 f^*F=F\circ\Sigma_f,\qquad f_!G=G\circ f^\star
\]
for diagrams \(F\) on \(D'\) and \(G\) on \(D\). The unit
\(\mathrm{id}\to f^\star\Sigma_f\) and counit
\(\Sigma_f f^\star\to\mathrm{id}\), composed on the left with \(G\)
and \(F\) respectively, exhibit \(f_!\dashv f^*\). For composable
maps the identifications for \(\Sigma_f\) are given by composition
in the topos, and those for \(f^\star\) are their right adjoint
mates. These operations are on indexing sheaves over one fixed
base. In particular \(f_!\) here denotes a colimit of diagrams,
independently of any exceptional pushforward between base schemes.

\begin{lemma}\label{lem:thom-diagram}
There is a colimit-preserving \(\mathcal H(S)\)-linear functor
\[
 \mathcal M_S\colon \mathcal H(S)_{/K}\longrightarrow\mathcal G(S),
 \qquad (yU\xrightarrow{\xi} K)\longmapsto m(U,\xi).
\]
Its values on labeled representables and their morphisms determine
it uniquely. It is symmetric monoidal for the product
\((B,\beta)\otimes(B',\beta')=(B\times B',\beta+\beta')\), where
the two maps are pulled back to the product before addition.
\end{lemma}

\begin{proof}
Let \(\int K\to\mathrm{Sm}_S\) be the right fibration of elements
of \(K\). Proposition~\ref{prop:twisted-family} supplies the
symmetric monoidal graph functor from \(\int K\) to the twisted
correspondences. On \(v:U'\to U\) with \(\delta:\xi'\simeq v^*\xi\)
the framing of the graph is \(\delta^{-1}\). Compose this functor
with localized Yoneda and extend by colimits. Presheaves on
\(\int K\) identify with presheaves over \(K\), by taking the
fiber at \(\xi\) on each \(U\). Under this identification the
local objects for the covering nerves on labeled tests are the
sheaves over \(K\). Indeed the descent map for an object over
\(K\) is a map over the descent equivalence for \(K\), and its
fibers are precisely the labeled descent maps. The graph functor
inverts these covering relations after localization by
Definition~\ref{def:geometric}. This produces the required
colimit-preserving functor on the slice.

The product in the statement preserves colimits in each variable.
Its restriction to labeled representables sends
\((U,\xi),(V,\eta)\) to
\((U\times_S V,\operatorname{pr}_U^*\xi+\operatorname{pr}_V^*\eta)\).
Consequently the comparison with the Day product is an equivalence
on representables and hence on all sheaves. More explicitly, the
multilinear extension in every arity is fully faithful on natural
transformations by density in each variable. The symmetric monoidal
constraints of the graph functor therefore extend together with all
their coherences. Restriction along the symmetric monoidal functor
\(V\mapsto(V,0)\) gives precisely the action of \(\mathcal H(S)\).
This proves linearity and the uniqueness assertion.
\end{proof}

\begin{definition}\label{def:cat-thom}
The \emph{categorical Thom spectrum} of \(\beta\colon B\to K\) is
the internal colimit
\[
 \mathrm{CatM}B_S=\pi_!\beta^*(A\boxtimes\mathcal M_S),
 \qquad \pi\colon B\longrightarrow *.
\]
We include the map to \(K\) in the notation when it is ambiguous.
\end{definition}

The functor \(A\boxtimes\mathcal M_S\) is linear since the
\(\mathcal H(S)\)-action is through the geometric factor. Explicitly,
the universal property of the colimit is
\[
 \operatorname{Map}_{\mathrm{PCatSH}(S)}(\mathrm{CatM}B_S,E)
 \simeq
 \operatorname{Map}_{\mathrm{PCatSH}(S)[B]}
   \bigl(\beta^*(A\boxtimes\mathcal M_S),\pi^*E\bigr).
\]
Here the constant diagram \(\pi^*E\) on an object \(Y\to B\) has
value \(\Pi_S(Y)\otimes E\).

\begin{proposition}[Thom formula]\label{prop:thom-colimit}
Let \(\int B\) be the category of elements of \(B\) on smooth tests.
There are natural equivalences
\begin{equation}\label{eq:thom-colimit}
 \mathrm{CatM}B_S
 \simeq A\boxtimes\mathcal M_S(\beta)
 \simeq A\boxtimes
   \operatorname*{colim}_{(U,b)\in\int B}m(U,\beta(b)).
\end{equation}
If \(\beta\) has constant rank \(r\), the geometric factor is
\[
 \mathcal M_S(\beta)\simeq
 \tau^{\otimes r}\otimes J\left(
 \operatorname*{colim}_{(U,b)\in\int B}
 h^{\mathrm{fr}}(U,\beta(b)-r[\mathcal O_U])\right),
\]
where \(h^{\mathrm{fr}}(U,\eta)=j^*h(U,\eta)\) for a twist \(\eta\)
of rank zero. The colimit in parentheses is taken in
\(\mathcal P^{\mathrm{fr}}(S)\).
\end{proposition}

\begin{proof}
The pullback of the terminal sheaf along \(\pi\) is the identity of
\(B\). Postcomposition with \(\beta\) then gives \(B\to K\).
This proves the first equivalence, including functoriality.
Indeed for a map \(h:B\to B'\) over \(K\), the colimit map
is induced by the diagram counit \(h_!h^*\to\mathrm{id}\).
On evaluation at the terminal sheaf it applies
\(A\boxtimes\mathcal M_S\) to \(h\) with the specified homotopy
over \(K\). The counits compose by the adjunction identities.
In the slice, \(B\to K\) is the
colimit of \(yU\xrightarrow{b} B\to K\) over \(\int B\).
Apply Lemma~\ref{lem:thom-diagram} and use colimit preservation of
the exterior product. The arrows in this formula include all paths
\(b'\simeq v^*b\) over maps \(v\colon U'\to U\).

For a rank-zero twist \(\eta\) consider the counit
\(Jh^{\mathrm{fr}}(U,\eta)\to m(U,\eta)\). Choose a finite open
cover of \(U\) on which \(\eta\) admits paths to zero. There the
counit is an equivalence by the formula for induction of a
representable. The covering nerve is effective also on the source
of the counit. Indeed a lift to the cover changes only the label
of a finite syntomic scheme. Over a henselian local source the support
splits into local factors, each admitting such a lift. Thus the
realized nerve of ordinary framed presheaves maps by a Nisnevich
equivalence to \(h^{\mathrm{fr}}(U,\eta)\), as in
Lemma~\ref{lem:basis}. Applying \(J\) gives the claim by descent.
The counit is natural in labeled tests, independently of the chosen
cover. Tensoring by \(\tau^{\otimes r}\) translates the twist by
\(r\), proving the formula.
\end{proof}

In particular \(\beta\mapsto\mathrm{CatM}B_S\) preserves colimits
and has a lax monoidal structure for addition of labels. On the
geometric factor the structure maps are equivalences by
Lemma~\ref{lem:thom-diagram}. On the categorical factor they are
the multiplication and unit of \(A\). Thus an associative monoid
over \(K\) gives an associative algebra in \(\mathrm{PCatSH}(S)\).
A commutative monoid over \(K\) gives a commutative algebra on
the geometric factor.

\paragraph{Change of base for tangential structures.}
For \(u:S'\to S\) let
\(u_{\mathrm{sm}}^*:\mathcal H(S)\to\mathcal H(S')\)
be the colimit extension of \(yU\mapsto y(U\times_S S')\).
The extension descends because base change preserves covering
nerves. It preserves finite products by separate colimit
preservation and the product formula on tests. Write \(K_S\) for
\(K\) on the smooth site of \(S\). Pullback of perfect complexes
defines \(u_{\mathrm{sm}}^*K_S\to K_{S'}\), compatible with addition.
For \(\beta:B\to K_S\), define \(u_{\mathrm{sm}}^*\beta\) to be
the composite
\[
  u_{\mathrm{sm}}^*B\longrightarrow u_{\mathrm{sm}}^*K_S
                        \longrightarrow K_{S'}.
\]
We have natural equivalences
\begin{equation}\label{eq:thom-base-change}
 \begin{aligned}
 u^*\mathcal M_S(\beta)&\simeq
       \mathcal M_{S'}(u_{\mathrm{sm}}^*\beta),\\
 u^*\mathrm{CatM}B_S&\simeq\mathrm{CatM}\bigl(u_{\mathrm{sm}}^*B\bigr)_{S'}.
 \end{aligned}
\end{equation}
Indeed both sides of the first comparison preserve colimits of
objects over \(K_S\). On the labeled representables the comparison
is Theorem~\ref{thm:coherent-pullback}, with naturality supplied by
Proposition~\ref{prop:twisted-family}. The same density argument
as in Lemma~\ref{lem:thom-diagram} extends the constraints on every
string of base changes and all exterior products. The second
equivalence follows since pullback acts identically on \(A\).
These comparisons concern the indicated pullback of the structure.
For a family of structures already specified on different bases,
one also needs the comparison with the structure on the new base.

\subsection{Structures on finite derived schemes}

Let \(\widetilde B\) be the presheaf on derived \(S\)-schemes obtained
by left Kan extension of \(B\) from smooth tests. It comes with a
map to \(K\) given by pullback of virtual bundles. On a test
\((X,\alpha)\) let \(\mathcal Z_\beta(X,\alpha)\) be the space of
finite quasi-smooth \(p\colon Z\to X\), a point \(b\in\widetilde B(Z)\),
and a path
\begin{equation}\label{eq:thom-structure}
 \widetilde\beta(b)\simeq p^*\alpha-[L_{Z/X}]\quad\text{in }K(Z).
\end{equation}
A correspondence acts by pulling back the structured scheme along
its label and composing the finite legs. Cotangent transitivity
and the framing of the correspondence give the new path.

\begin{lemma}\label{lem:thom-supports}
There is a natural equivalence
\(\mathcal M_S(\beta)\simeq L\mathcal Z_\beta\).
\end{lemma}

\begin{proof}
The category \(\int B\) has finite coproducts since \(B\) takes
disjoint unions to products. It is therefore sifted. Before
applying \(L\) the colimit of the representables in
\eqref{eq:thom-colimit} is computed objectwise. Forget the labels
and the paths and fix a finite quasi-smooth scheme \(p\colon Z\to X\).
The space over \(p\) in this colimit is the fiber over
\(p^*\alpha-[L_{Z/X}]\) of the map
\[
 \operatorname*{colim}_{(U,b)\in\int B}
       \operatorname{Map}_S(Z,U)\longrightarrow K(Z),
 \qquad (g,b)\longmapsto g^*\beta(b).
\]
Indeed colimits of spaces are preserved by pullback in a slice.
The source is exactly \(\widetilde B(Z)\) by the Kan extension
formula. More precisely, the colimit is formed over the groupoid
of supports and its fiber is taken by base change from that
groupoid. This retains the action of every automorphism of \(Z/X\).
For a chain of correspondences the pullback of this fiber is
computed on the iterated product of the supports. The identifications
of the distinguished classes are precisely the paths on the
intervals of the chain from Proposition~\ref{prop:twisted-family}.
Thus the fiber calculation identifies the presheaf colimit with
\(\mathcal Z_\beta\) including its transfers. In particular it
constructs their coherences. The same calculation for exterior
products adds the distinguished classes, by the direct sum formula
for cotangent complexes. This proves the lemma.
\end{proof}

Write \(K_{\mathrm{rk}=r}\) for the rank-\(r\) summand of \(K\).
\begin{definition}[Finite syntomic schemes]\label{def:fsyn}
Let \(\operatorname{FSyn}\) be the ordinary framed presheaf whose
value on \(X\) is the space of finite syntomic schemes over \(X\)
and their equivalences.
A framed span \(X\leftarrow Z\to Y\) acts by pulling a finite
syntomic scheme over \(Y\) back to \(Z\) and composing with the
finite syntomic map to \(X\). Disjoint union and fiber product
over the test give addition and multiplication. Induction to
twisted tests and extension by the categorical unit give
\[
 \mathrm{FSyn}_S=\mathbb F\boxtimes J\operatorname{FSyn}
       \quad\text{in }\mathrm{PCatSH}(S).
\]
\end{definition}

For comparison on all twists, let \(\operatorname{FQSm}_S(X,\alpha)\) classify
finite quasi-smooth derived schemes \(p\colon Z\to X\) such that
\(\operatorname{vdim}(p)=p^*\operatorname{rk}(\alpha)\), with no
further structure. The framing relation on a correspondence makes
this condition compatible with transfers.

\begin{proposition}[The rank-zero Thom spectrum]\label{prop:fsyn}
The framed point \(*\xrightarrow{0}K\) gives \(\mathrm{CatM}_S\).
For \(\iota\colon K_{\mathrm{rk}=0}\hookrightarrow K\), there are
equivalences of geometric commutative algebras
\[
 \mathcal M_S(\iota)\simeq L\operatorname{FQSm}_S\simeq J\operatorname{FSyn}.
\]
In particular, for every integer \(r\),
\[
 A\boxtimes\mathcal M_S(K_{\mathrm{rk}=r}\hookrightarrow K)\simeq
 T^{\otimes r}\otimes\mathrm{CatM}_S\otimes\mathrm{FSyn}_S.
\]
The algebra \(\mathrm{FSyn}_S\) commutes with arbitrary change
of base.
\end{proposition}

\begin{proof}
For the framed point, \((S,*)\) is terminal in the category of
elements. Its virtual bundle is zero. For \(\iota\), forgetting the label and the path in
\eqref{eq:thom-structure} gives a map to \(\operatorname{FQSm}_S\).
It respects products and units since exterior product of structured
supports takes the fiber product of the underlying schemes over
\(S\) and adds the labels. Equivalently these maps on labeled
representables are induced by forgetting the paths and retaining
only the ranks in Proposition~\ref{prop:twisted-family}. Thus they
give a morphism of commutative Day algebras after extension and
localization.

We check the equivalence Nisnevich locally on the base using
Theorem~\ref{thm:descent}. Restriction to an open subscheme of \(S\)
is restriction on tests by Proposition~\ref{prop:smooth-adjunction}.
On the smooth site without transfers it is likewise restriction,
because composition with the open immersion is left adjoint to
pullback on tests. Hence it preserves the indicated rank sheaf, and
\eqref{eq:thom-base-change} identifies the restricted comparison
with the one over the open. Assume \(S\) affine.

Use just the smooth affine basis in the slice presentation of
Lemma~\ref{lem:thom-diagram}. This computes the same colimit
\emph{after} applying \(L\), by the comparison of sites and density
of affine representables. Denote the resulting presheaf colimit
before \(L\) by
\[
 P=\operatorname*{colim}_{\substack{(U,\xi)\in\int K_{\mathrm{rk}=0}\\
                              U\ \mathrm{affine}}}h(U,\xi).
\]
Finite disjoint unions stay in the basis, so this colimit is still
sifted. For an affine test \(X\) and finite support \(Z/X\), the
derived scheme \(Z\) is affine since its truncation is affine.
The fiber calculation of Lemma~\ref{lem:thom-supports} applied to
\(P\) now uses the left Kan extension from smooth \emph{affines}.
That extension is \(K_{\mathrm{rk}=0}(Z)\) itself by
\cite[Examples~A.0.6 and A.0.8]{cobordism}. The homotopy fiber of
\(K_{\mathrm{rk}=0}(Z)\to K(Z)\) over \(p^*\alpha-[L_{Z/X}]\)
is contractible if the rank of this class vanishes everywhere and
empty otherwise. This is exactly the condition defining
\(\operatorname{FQSm}_S\). It follows that
\(P\to\operatorname{FQSm}_S\) is an equivalence on affine tests,
hence after localization by Lemma~\ref{lem:basis}.

By Lemma~\ref{lem:rank},
\(j^*\operatorname{FQSm}_S=\operatorname{FSyn}\).
Consider the natural square
\[
 \begin{array}{ccc}
 Jj^*P &\longrightarrow& LP\\
 \downarrow &&\downarrow\\
 J\operatorname{FSyn}&\longrightarrow& L\operatorname{FQSm}_S .
 \end{array}
\]
The right arrow was just proved invertible. The left arrow is
invertible by the same affine comparison on ordinary tests,
since \(J\) inverts ordinary Nisnevich equivalences. Restriction
\(j^*\) preserves sifted colimits by evaluation. Thus the top arrow
is the colimit of the counits for rank-zero labeled representables,
which are invertible by Proposition~\ref{prop:thom-colimit}.
The lower arrow is therefore invertible. It is the localized counit
of the monoidal induction adjunction and hence a map of commutative
algebras. Translation by \(r[\mathcal O]\) identifies the remaining
rank summands with the rank-zero one and introduces the indicated
factor \(T^{\otimes r}\).

For the assertion about change of base we record the comparison
on the smooth site. For any \(u:S'\to S\), the natural maps
\[
 u_{\mathrm{sm}}^* K_S\longrightarrow K_{S'},\qquad
 u_{\mathrm{sm}}^* (K_S)_{\mathrm{rk}=0}
                    \longrightarrow (K_{S'})_{\mathrm{rk}=0}
\]
are equivalences. This can be checked on affine opens of \(S'\)
mapping into affine opens of \(S\), by the restriction calculation
above. Write these bases as \(\operatorname{Spec}D'\) and
\(\operatorname{Spec}D\). For a sheaf \(F\) on the latter smooth
site use its presentation by affine representables \(yU\).
On a smooth affine \(D'\)-test \(Y\), the resulting presheaf
before sheafification has value
\[
 \operatorname*{colim}_{\substack{(U,b)\in\int F\\ U\ \mathrm{affine}}}
 \operatorname{Map}_{D'}(Y,U_{D'})
 =
 \operatorname*{colim}_{\substack{(U,b)\in\int F\\ U\ \mathrm{affine}}}
 \operatorname{Map}_{D}(Y,U).
\]
The right side is evaluation on \(Y\) of the left Kan extension
from smooth affine \(D\)-schemes to all affine \(D\)-schemes.
Apply \cite[Examples~A.0.6 and A.0.8]{cobordism} to the two sheaves
in question. This proves the comparisons on the affine basis and
hence on sheaves. In particular no commutation of arbitrary
pullbacks of sheaves with homotopy fibers is needed.

Now apply \eqref{eq:thom-base-change} to \(\iota\). The resulting
comparison on \(J\operatorname{FSyn}\) is the one induced by
pullback of finite syntomic schemes. Indeed the square of counits
above is natural for pullback of labeled representables, and the
forgetful map sends a pulled-back span to its base-changed support.
These identifications hold for strings of pullbacks by the same
description. Exterior product with \(\mathbb F\) proves the assertion.
\end{proof}

\begin{definition}[Categorical algebraic cobordism]\label{def:catmgl}
We denote the categorical Thom spectrum of the inclusion
\(\iota:K_{\mathrm{rk}=0}\hookrightarrow K\) by
\(\mathrm{CatMGL}_S\). By Proposition~\ref{prop:fsyn} it is the
algebra
\[
               \mathrm{CatMGL}_S=\mathrm{CatM}_S\otimes\mathrm{FSyn}_S .
\]
Its multiplication uses the multiplication of the categorical
coefficient and the fiber product of finite syntomic schemes.
We define algebraic cobordism by additive group completion
\[
 \mathrm{MGL}_S=g_S(\mathrm{FSyn}_S)
       =\mathrm{FSyn}_S\otimes\mathbb S
       \quad\text{in }\mathrm{PCatSH}(S)^{\mathrm{gp}}.
\]
Write \(L_S^0(\mathrm{MGL}_S)\) for its reflection in
\(\mathrm{CatSH}(S)^{\mathrm{gp}}\) and
\(\mathrm{MGL}^{\mathrm{MS}}_S\) for the algebraic cobordism
spectrum in \(\mathrm{MS}(S)\).
\end{definition}

\begin{proposition}[Base change for cobordism]\label{prop:mgl-base}
For any \(u:S'\to S\) the canonical maps
\[
 \begin{aligned}
 u^*\mathrm{CatMGL}_S&\longrightarrow\mathrm{CatMGL}_{S'},\\
 u^*\mathrm{MGL}_S&\longrightarrow\mathrm{MGL}_{S'},\\
 u^* L_S^0(\mathrm{MGL}_S)&\longrightarrow L_{S'}^0(\mathrm{MGL}_{S'})
 \end{aligned}
\]
are equivalences of algebras, the first two in \(\mathrm{PCatSH}(S')\)
and the last in \(\mathrm{CatSH}(S')\). Moreover
\(g_S(\mathrm{CatMGL}_S)\simeq\mathrm{MGL}_S\).
\end{proposition}

\begin{proof}
The coefficients \(A\) and \(\mathbb S\) are constant under
pullback. Apply Proposition~\ref{prop:fsyn} and monoidality for
the first two comparisons, then compatibility of \(L^0\) with
pullback for the third. Every spectrum admits all adjoints as a
categorical spectrum. Thus the map \(\mathbb F\to A\) becomes
an equivalence after group completion by its universal property.
This proves the last assertion.
\end{proof}

\begin{corollary}\label{cor:thom-periodic}
The Thom spectrum for \(\mathrm{id}_K\) has the decomposition
\[
 \mathrm{CatM}K_S\simeq
 \coprod_{r\in\mathbb Z} T^{\otimes r}\otimes\mathrm{CatMGL}_S .
\]
In particular it is Tate-periodic.
\end{corollary}

\begin{proof}
The sheaf of locally constant integers is the coproduct of copies
of the terminal sheaf indexed by \(\mathbb Z\). Pulling this coproduct
back along rank expresses \(K\) as the coproduct of its rank summands
in the topos. Use colimit preservation and Proposition~\ref{prop:fsyn}.
Tensoring the resulting coproduct by \(T\) reindexes the summands.
\end{proof}

\subsection{Integration for categorical Thom spectra}
\label{sec:thom-integral}

The support of a structured finite scheme also controls the cells of
its categorical spectrum after adjoining adjoints. We give the
argument since locality of a geometric factor alone does not imply
locality after an arbitrary change of categorical coefficients.

Let \(\Lambda\) be a join semilattice with zero. Write \(D(\Lambda)\) for the
following categorical spectrum. In every level take the same pointed
strict higher category. Its objects are the elements of \(\Lambda\), with
basepoint zero. For any prescribed parallel boundaries, its cells
of positive dimension are indexed by the elements of \(\Lambda\) greater
than or equal to both boundary labels. An identity retains its label,
and composition in any direction takes the join of the labels.
The inequalities on boundaries imply the unit laws. Associativity
and interchange follow from the laws for the join. Endomorphisms
of the basepoint give the same pointed higher category, providing
the structure equivalences of a categorical spectrum.

All equivalences in this strict model are identities. Indeed a
strict inverse would force the labels of both cells and of their
boundaries to agree. Parallel cells with the same label coincide.
In each finite truncation, descending induction on dimension then
shows that all equivalences are identities. Thus its nerve
is complete in the presentation of \cite[\S2.1]{catsp}. Every
cell admits both adjoints. Reverse its direction, retaining its
label, and take the unit and counit with that same label. Both
triangles give identities by the rule for composition. In
particular, for \(C=\mathbb F\) and for \(C=A\) we have
\[
 \operatorname{Map}_{\mathrm{CatSp}}(C,D(\Lambda))\simeq \Lambda
\]
as commutative monoids. Addition on objects is composition in the
next level.

For a commutative monoid \(N\) in spaces let \(N\odot C\) denote
the tensor in the presentable semiadditive category
\(\mathrm{CatSp}\). A monoid map \(N\to \Lambda\) thus supplies a grading
\(N\odot C\to D(\Lambda)\). For \(j\in \Lambda\) put
\(\Lambda_{\leq j}=\{i\in \Lambda:i\leq j\}\) and
\(N_{\leq j}=N\times_\Lambda \Lambda_{\leq j}\).

\begin{lemma}[Bounds on categorical cells]\label{lem:graded-cells}
For \(C=\mathbb F,A\) the natural square
\[
 \begin{array}{ccc}
 N_{\leq j}\odot C &\longrightarrow& N\odot C\\
 \downarrow &&\downarrow\\
 D(\Lambda_{\leq j})&\longrightarrow&D(\Lambda)
 \end{array}
\]
is Cartesian. Thus a cell belongs to the upper left corner precisely
when its label is at most \(j\).
\end{lemma}

\begin{proof}
We first describe restriction of a categorical spectrum over
\(D(\Lambda)\) to the indicated subobject. Call labels in \(\Lambda_{\leq j}\)
bounded. Restriction has a right adjoint. Level by level this right
adjoint keeps the bounded cells and supplies a contractible space
of cells for every unbounded label with any specified admissible
boundary. Here admissibility refers to the inequalities in \(D(\Lambda)\).
In particular it supplies one object over each unbounded object.

We detail the construction in the iterated enrichment description
of \cite[\S2.1]{catsp}. In dimension zero it is extension of a family
of spaces by terminal spaces. Inductively, for any two objects of
the extended family, extend the category of arrows between them
by the same construction one dimension lower, over the corresponding
category of arrows of the label category. If an endpoint is
unbounded then there are no bounded labels in this category of
arrows and one takes the whole label category of arrows. For
bounded endpoints one starts with the given category of arrows.
For any string of objects the part of the product of arrow
categories on which the composite label is bounded is exactly the
product of their bounded parts. This holds in every dimension since
a join is bounded precisely when every summand is bounded.
Consequently the lower-dimensional adjunction extends the
composition functors uniquely from the bounded parts. It extends
their coherences by the same equivalence of mapping spaces in every
arity. Identities at new objects are forced. This defines an
enriched category and gives the right adjunction on functors, since
the same extension works for every compatible family of maps on
objects and arrows. The construction respects completeness.
An equivalence must project to an identity in the label category.
Over a bounded identity the corresponding cells are unchanged,
and over an unbounded identity all the required choices are
contractible. The construction is compatible with right truncation,
so passing to the limit gives the assertion for higher categories.
The point is bounded and the construction on its endomorphisms
is the construction one level lower. We therefore get the stated
right adjoint on categorical spectra. In particular restriction
preserves colimits in the slice.

Restriction and its right adjoint preserve the property of admitting all adjoints.
For restriction, the two triangle identities in the label category
force the labels of a cell, its adjoint, the unit and the counit
to coincide. For the right adjoint, the adjunction of an added cell
is given by the lift of the reversed cell and of the unit and
counit described above. All added cells in these diagrams have
contractible choices with the indicated boundaries.

First take a free monoid on a point of label \(i\), so the object
over \(D(\Lambda)\) is \(C\) with its specified grading. If \(i\leq j\)
the grading factors through \(D(\Lambda_{\leq j})\) and restriction
returns \(C\). Otherwise restriction returns zero. Indeed, mapping
the restriction into a bounded graded object amounts to mapping
\(C\) into its right adjoint extension over the given grading. For
\(\mathbb F\) this is the space of objects with label \(i\) at level
zero, which is contractible. For \(A\) one can test against objects
admitting all adjoints, since the restriction itself admits all
adjoints. Their extensions still have this property, so the same
calculation applies by the universal property of \(A\). The zero
object over the bounded label category is initial also among
objects admitting all adjoints. This proves the assertion for a
point.

For a free monoid on a space over \(\Lambda\) take the colimit of this
calculation over that space. A finite family has bounded join if
and only if all its members are bounded. For general \(N\) use
the simplicial free commutative monoid resolution over \(\Lambda\).
Restriction of monoids to bounded labels commutes with this
realization, since realizations are computed on spaces and
pullback of spaces preserves colimits in a slice. The tensor
\((-)\odot C\) preserves colimits, as does the restriction on
categorical spectra just proved. This gives the required square.
\end{proof}

\begin{proposition}\label{prop:adjoint-locality}
Let \(H\in\mathcal G(S)\) extend on affine charts to derived affine
inputs as in Section~\ref{loc:finite}. Suppose it has closed supports
with contractible empty fiber, taking sums to unions, graph
pullbacks to inverse images and finite transfers to finite images.
Suppose also that the integrations of Section~\ref{loc:finite}
exist on sections with a fixed finite bound, are additive, and
carry supports to their images. We require the same compatibility
with graphs, transfers, change of bound and composition as there.
Then both \(\mathbb F\boxtimes H\) and \(A\boxtimes H\) are local
in \(\mathrm{CatSH}(S)\).
\end{proposition}

\begin{proof}
Take \(C=\mathbb F,A\). Before Nisnevich sheafification the exterior
product is represented by the additive presheaf
\[
            (X,\alpha)\longmapsto H(X,\alpha)\odot C.
\]
Indeed the formula holds for additive representables by the
tensor adjunction and Yoneda, and extends by sifted colimits.
Evaluate it on the compact detecting objects \(G_{n,r}\) of
Theorem~\ref{thm:compact}. A section is now an \(r\)-cell in
level \(n\). Grading by the semilattice of closed subsets of \(X\)
gives its support. The grading respects sums and all changes
of input because these act on labels by maps preserving zero and
finite unions. By Lemma~\ref{lem:graded-cells} the subspace with
bound \(K\subseteq X\) is
\[
 \operatorname{Map}_{\mathrm{CatSp}}
       (G_{n,r}, H(X,\alpha)_{\subseteq K}\odot C).
\]
In particular the empty fiber is contractible. Apply
\((-)\odot C\) to integration on the bounded monoids, then take
these cell spaces. The result has the same composition and
base change identities. Naturality of the grading gives the
prescribed image of the support.

We explain passage to sheaves. A categorical spectrum is a
finite-limit-preserving functor from the opposite of the compact
objects of \(\mathrm{CatSp}\) to spaces, by the compact generation
argument of Theorem~\ref{thm:compact}.
In this description sheafification is computed on each compact
probe, since ordinary sheafification is left exact. More precisely,
one first uses Nisnevich sheafification with transfers in the
geometric variable, which by Lemma~\ref{lem:basis} is ordinary
sheafification on graphs. It preserves finite limits, so the
result is still a functor of the required kind. Its universal
property follows by the objectwise adjunction. This applies also
on the enlarged affine site by the same lifting of labels.
The sheaf of closed subsets is discrete, so bounding a cell still
commutes with sheafification.

On the small site of an affine space with bound \(K\) cut out by
separate monics, the bounded presheaf of cells is invariant under
\'etale neighborhoods inducing an isomorphism over \(K\). In fact
this is true of the bounded monoids of \(H\) by Nisnevich excision
and contractibility of the empty fiber. Applying the displayed
formula gives the assertion for cells. Hence the calculation with
the two finite maps from \(K\) in Section~\ref{loc:finite} descends
the integrals and their coherences to the sheaves of cells.
The same reasoning applies to smooth restrictions and integer
translates.

Proposition~\ref{loc:comparison} and the argument of
Section~\ref{loc:iterate} now apply to each geometric sheaf of cells.
They therefore test the generating maps and all their prescribed
translates against \(C\boxtimes H\) with any coefficient
\(G_{n,r}\) on the source. The operations on the geometric factor
commute with exterior products. Since the \(G_{n,r}\) generate by
colimits, this tests all categorical coefficients, as required.
\end{proof}

\begin{theorem}\label{thm:thom-locality}
For every stable tangential structure \(\beta:B\to K\), the objects
\[
 \mathbb F\boxtimes\mathcal M_S(\beta),\qquad
 \mathrm{CatM}B_S
\]
are local in \(\mathrm{CatSH}(S)\). In particular this holds for the unit,
all twisted smooth generators \(\Pi_S(X,\alpha)\),
\(\mathrm{CatM}_S\), \(\mathrm{FSyn}_S\) and \(\mathrm{CatMGL}_S\).
\end{theorem}

\begin{proof}
Work over an affine chart and evaluate the diagram of
Lemma~\ref{lem:thom-supports} on all derived affine inputs, using
the same smooth labels over the original base. Its restriction
after sheafification is the original object, since the members
of a small Nisnevich cover of a smooth scheme are smooth. Every
transition changes the label and its path while preserving the
underlying finite scheme. Thus the closed image of that scheme
defines a support on the colimit. For a fixed bound we can take
the colimit of the bounded subspaces, by universality of colimits
over the discrete set of closed subsets. The empty fiber is
contractible since the label category is sifted. Pullback,
transfer and disjoint union give precisely the indicated laws
for supports.

For \(r:V=\mathbb A^m_U\to U\) and a section represented by
\(p:Z\to V\) with label \(b\), compose \(p\) with \(r\), retaining
\(b\). Indeed the path for the input is
\[
 \widetilde\beta(b)\simeq
 p^*(r^*\alpha-[\Omega_{V/U}])-[L_{Z/V}]
 \simeq (rp)^*\alpha-[L_{Z/U}].
\]
The composite is quasi-smooth, and the finite bound ensures
finiteness by the monic polynomial argument of
Section~\ref{loc:finite}. This construction is additive and
commutes with every change of smooth label. The identity for
successive integrations follows from the cotangent filtration
for the composite. Pullback of the same finite support and
pasting of this filtration give the mixed base change identities.
On an \'etale neighborhood of a fixed bound the support lifts
uniquely up to contractible choice, including its derived
structure. The label is retained under this lift. Hence the
bounded section argument of Section~\ref{loc:finite} applies to
the whole sifted diagram, and descends these integrations to
\(\mathcal M_S(\beta)\).

Apply Proposition~\ref{prop:adjoint-locality} and
\eqref{eq:thom-colimit}. For a representable structure use
Lemma~\ref{lem:thom-diagram}. The other assertions follow from
Proposition~\ref{prop:fsyn} and the definition of
\(\mathrm{CatMGL}_S\).
\end{proof}

\begin{corollary}[Locality before group completion]\label{cor:mgl-local}
For every qcqs derived scheme \(S\), the units of \(L_S^0\dashv i_S\)
on \(\mathrm{FSyn}_S\) and \(\mathrm{CatMGL}_S\) are equivalences.
\end{corollary}

\begin{proof}
Apply Theorem~\ref{thm:thom-locality} to
\(\iota:K_{\mathrm{rk}=0}\hookrightarrow K\).
Proposition~\ref{prop:fsyn} identifies the geometric object with
coefficient \(\mathbb F\) with \(\mathrm{FSyn}_S\), and the
object with coefficient \(A\) with \(\mathrm{CatMGL}_S\).
In terms of supports, the integral in the proof above simply
composes the finite quasi-smooth leg with the smooth projection
on the locus with a fixed finite bound. Cotangent transitivity
adds the relative dimension of that projection, exactly
compensating for the input twist. No choice of a framing of the
finite syntomic scheme is required.
\end{proof}

The unit \(\mathrm{MGL}_S\to i_SL_S^0(\mathrm{MGL}_S)\) is an
equivalence when \(S\) has finite Krull dimension
(Corollary~\ref{cor:graph-named}). This requires a separate argument
after group completion. The base change and realization formulas
hold over every base.

\begin{corollary}\label{cor:compact-locality}
Every member of the canonical generating family of
Theorem~\ref{thm:compact} already belongs to \(\mathrm{CatSH}(S)\).
If \(R\) is additively conical, the underlying objects of the
corresponding free \(HR_S\)-modules also belong to \(\mathrm{CatSH}(S)\).
\end{corollary}
\begin{proof}
We give the change of coefficient argument, since a localization
of presentable categories need not preserve arbitrary colimits
under its right adjoint. For \(C=G_{n,r}\), use the grading
\[
 \Lambda\longrightarrow
 \operatorname{Map}_{\mathrm{CatSp}}(G_{n,r},D(\Lambda))
\]
which assigns to \(i\) the \(r\)-cell at level \(n\) with label
\(i\) on the cell and on every iterated boundary, including
its objects. This gives a commutative monoid map. Addition on
these diagrams is pointwise join, by the endomorphism description
one level higher, and their spaces in the label category are discrete.

With this grading the square of Lemma~\ref{lem:graded-cells}
is Cartesian for \(C=G_{n,r}\). Indeed, for a free monoid on a
point of unbounded label, maps over \(D(\Lambda)\) into the
right adjoint extension are computed on a free \(r\)-cell.
Choose its objects first, then all parallel boundary cells in
order and finally the cell itself. At each step the space of
choices is contractible because all these labels are unbounded.
This proves that the restriction is zero. In the bounded case it
is the whole free object. The resolution by free monoids and the
proof of Proposition~\ref{prop:adjoint-locality} now apply verbatim.

For a twisted representable the support is the image of the
span, with integration as in Theorem~\ref{thm:thom-locality}.
For \(H^{\mathrm{geom}}_{S,R}\otimes m(X,\alpha)\) take the positive label diagram
of Section~\ref{loc:finite} and multiply each label by
\((X,\alpha)\) before sheafification. A transition acts on the
first factor by a finite locally free correspondence surjective
onto its source and on the second by the identity. After every
change of test the closed image of the support is therefore
unchanged. The empty fiber, integration by composition of the
left leg and descent with a fixed bound are exactly as in that
section, with the second label and its framing path retained.
The preceding change of coefficient argument applies to both
geometric factors. The underlying object of the free module is
\(G_{n,r}\boxtimes (H^{\mathrm{geom}}_{S,R}\otimes m(X,\alpha))\), as required.
\end{proof}

\subsection{Thom spectra and the projective line}\label{sec:thom-origin}

We use the framed comparison of Section~\ref{ms:identification},
with the functors \(Q_S,\Phi_S,\Gamma_S\) of that section. In
particular elementary blowup excision is available after imposing
the projective line relation, by Theorem~\ref{ms:comparison}.

For \(u\colon U\to S\) smooth of finite presentation and \(\xi\in K(U)\), let
\(\operatorname{Th}_{U/S}(\xi)=u_\sharp\operatorname{Th}_U(\xi)\)
in \(\mathrm{MS}(S)\). For an actual vector bundle \(E\), our
convention is
\[
 \operatorname{Th}_{U/S}(E)=
 \Sigma^\infty_{\mathbb P^1}
 \bigl(\mathbb P_U(E\oplus\mathcal O)/\mathbb P_U(E)\bigr),
\]
where projective bundles parametrize line quotients.
The Thom spectrum \(M_S(\beta)\) is the colimit of
\(\operatorname{Th}_{U/S}(\beta(b))\) over \((U,b)\in\int B\).
In particular \(M_S(\iota)=\mathrm{MGL}^{\mathrm{MS}}_S\).

\begin{theorem}\label{thm:thom-origin}
For every stable tangential structure \(\beta\colon B\to K\) there
is a natural equivalence
\[
 Q_S\bigl(\mathrm{CatM}B_S\otimes\mathbb S\bigr)
       \simeq \Phi_S M_S(\beta).
\]
Equivalently,
\(\Theta_S\mathrm{CatM}B_S\simeq M_S(\beta)\).
In particular
\[
 Q_S\bigl(\mathrm{FSyn}_S\otimes\mathbb S\bigr)
 \simeq Q_S\bigl(\mathrm{CatMGL}_S\otimes\mathbb S\bigr)
 \simeq \Phi_S\mathrm{MGL}^{\mathrm{MS}}_S .
\]
\end{theorem}

\begin{proof}
We construct an equivalence on the diagram of twists. For a bundle
\(E\) on \(U\), take the section
\(s\colon U\to\mathbb P_U(E\oplus\mathcal O)\) corresponding to the
projection onto the last summand. Its conormal bundle is \(E\).
Thus \(L_s\simeq E[1]\) and the cancellation
\([E[1]]+[E]\simeq0\) supplies the path for a correspondence with
legs \(s\) and \(\mathrm{id}_U\) and target twist \([E]\).
Its support misses \(\mathbb P_U(E)\), so it gives a map
\begin{equation}\label{eq:thom-origin}
 \Phi_S\operatorname{Th}_{U/S}(E)\longrightarrow
        Q_Sg_S\Pi_S(U,[E]).
\end{equation}
This construction is natural under isomorphisms and base changes
of bundles. For an isomorphism \(E\to F\), the associated map of
projective bundles uses the inverse isomorphism on the sheaves
of linear forms. The induced map on conormals is precisely
\(F\to E\), which transports the framing as prescribed by the
arrow of labeled tests.

To check multiplicativity, work first over \(U\) itself. For a finite
family \((E_i)\) compare \(\prod_i\mathbb P_U(E_i\oplus\mathcal O)\)
with \(\mathbb P_U((\bigoplus_i E_i)\oplus\mathcal O)\) by the
common refinement of compactifications of
\cite[\S3, (3.1)]{ahi}. After collapsing the boundaries the two
projections become equivalences by elementary blowup excision.
They are the identity on the common open vector bundle and have
inverse image of its zero section equal to that same zero section.
Hence the two pulled-back spans are identified there by cartesian
base change, with conormal identification
\(\bigoplus_i E_i\). On every boundary stratum both restrictions
are empty. This supplies the compatible nullhomotopies required by
the quotient by the boundary.

For clarity about higher coherences, the construction in
\cite[\S3, (3.8)--(3.11)]{ahi} uses, for a string of decompositions
\(I=I_0\to\cdots\to I_n=*\), a diagram of compactifications indexed
by the twisted arrow category of \([n]\). Work on the groupoid of
bundles in each base. For each entry in this diagram take its zero
section with the framing above, using the direct sum of the
corresponding \(E_i\). Each transition between compactifications
is an isomorphism over the common vector bundle and sends boundary
to boundary. The square on zero sections is therefore derived
Cartesian. These squares define a transformation of the entire
diagram to the constant twisted test of the sum. Indeed the squares
compose by pasting, the conormals are identified by the canonical
maps between iterated sums, and the restriction to the boundary is
the unique span with empty support. Restricting the string to a face
or inserting an identity gives the corresponding transformation
for the new string. For a general pointed finite set of outputs
use the product of this construction over the nonbasepoint outputs.
Thus the same twisted arrow diagrams as in the construction of
the Thom product carry the comparison maps. Inverting their
transition maps gives a symmetric monoidal transformation, natural
also for base change. For the trivial line it is \(Q_U e\), an
equivalence, so it is an equivalence for free bundles.

For a smooth finitely presented \(u:U\to S\), the adjunction of
Proposition~\ref{prop:smooth-adjunction} passes to group completion,
since both functors preserve colimits and the action of the
categorical coefficients. On the grouplike categories its
projection formula gives
\[
 u_\sharp(e_U\otimes D)\simeq e_S\otimes u_\sharp D .
\]
Thus the left adjoint preserves the new local equivalences.
The right adjoint \(u^*\) takes local objects to local objects
by this formula and adjunction, and commutes with the localization
since it also preserves the generating equivalences. This proves
the smooth adjunction on the quotients. The mate
\[
 u_\sharp\Phi_U\longrightarrow\Phi_S u_\sharp
\]
of the pullback comparison is an equivalence. On a smooth test over
\(U\) it is the identity on the same test over \(S\) by the graph
description of the unit in the smooth adjunction. For tensor powers
of the inverse pointed line this follows from the projection
formula on both sides, since the pointed line is pulled back from
\(S\). These objects and their spectral shifts generate under
colimits. By construction as mates the comparisons are compatible
with the adjunction units and their compositions.

Consequently \eqref{eq:thom-origin} is the smooth pushforward of
the corresponding map over \(U\). For a trivializing Zariski cover
of \(U\), the map is an equivalence on the terms of its covering
nerve by the free bundle case. Realizing the nerve gives the
comparison over \(S\), by descent on the two projective bundles
defining the cofiber and on the twisted test. This also proves
the equivalence over \(U\) itself by taking \(S=U\).

Over an affine test \(U\), both relative functors
\[
 E\longmapsto \Phi_U\operatorname{Th}_U(E),\qquad
 E\longmapsto Q_Ug_U\Pi_U(U,[E])
\]
take values in the Picard space of the quotient. The first assertion
is Thom invertibility \cite[Corollary~3.7 and \S7]{ahi}, and the
second follows by negating the twist. On an affine derived scheme the group completion
of the space of vector bundles under direct sum is \(K(U)\)
by \cite[Lemma~2.1.1]{cobordism}. This is a group completion in commutative monoids in
spaces, functorially in affine \(U\). Apply the group completion
adjunction in the category of presheaves on smooth affine tests,
with target the presheaf of Picard spaces of the quotients.
The equivalence just constructed extends uniquely up to
contractible choice to the two functors on \(K\), including
all higher paths.

Apply \(u_\sharp\) to these equivalences. For \(v:V\to U\) over
\(S\), the transition on a relative object \(D\) over \(U\) is
\[
 (uv)_\sharp v^*D\longrightarrow u_\sharp D,
\]
adjoint to \(v^*D\to v^*u^*u_\sharp D\) given by the unit.
The structure maps \(u\) and \(uv\) are smooth, and no smoothness
of \(v\) is required. For two successive maps the transition is
the composite of the two transitions, by the triangle identity
for the intermediate adjunction. Equivalently the transitions
are the mates of the pullback identifications, so the same
description applies to arbitrary chains. On twisted tests this
is exactly the graph map by Proposition~\ref{prop:smooth-adjunction}.
For Thom objects it is the corresponding map of relative Thom
spectra. The mate comparison with \(\Phi\) above identifies their
units. This gives an equivalence of diagrams on affine labeled
tests. Such tests suffice on both sides by density. For Thom
objects, descent in \(U\) follows from
\(u_\sharp D\simeq |(u p_\bullet)_\sharp p_\bullet^*D|\) for a
covering nerve \(p_\bullet\) of \(U\). Indeed the projection
formula reduces the corresponding identity over \(U\) to
Nisnevich descent for the unit before applying \(u_\sharp\).
Taking colimits and using \eqref{eq:thom-colimit} and
\(A\otimes\mathbb S\simeq\mathbb S\)
proves the general formula. Its specialization to \(\iota\), together
with Propositions~\ref{prop:fsyn} and~\ref{prop:mgl-base}, proves
the last assertion. The comparison respects products for the
rank-zero inclusion, since the bundle comparisons commute with
direct sum and the Thom colimit is monoidal.
\end{proof}

\subsection{Realization of cobordism modules}\label{sec:cob-modules}

By Theorem~\ref{six:least}, \(L_S^0\) is induced from the
geometric category. It commutes with extension of coefficients to
spectra, and on grouplike objects it is a stable symmetric monoidal
localization. Restrict the realization \(\Theta_S^0\) of
Theorem~\ref{ms:quotient} to these objects. By the Thom calculation
we have an equivalence of commutative algebras
\[
  \Theta_S^0(L_S^0(\mathrm{MGL}_S))
    \simeq\Theta_S(\mathrm{MGL}_S)
    \simeq\mathrm{MGL}^{\mathrm{MS}}_S.
\]
The first equivalence uses the factorization
\(\Theta_S=\Theta_S^0 L_S^0\), so the formula holds over every base.

\begin{theorem}[The kernel on cobordism modules]\label{thm:cobordism-kernel}
Realization induces a symmetric monoidal reflective localization
\begin{equation}\label{eq:cobordism-modules}
 \operatorname{Mod}_{L_S^0(\mathrm{MGL}_S)}
           \bigl(\mathrm{CatSH}(S)^{\mathrm{gp}}\bigr)
 \longrightarrow
 \operatorname{Mod}_{\mathrm{MGL}^{\mathrm{MS}}_S}\bigl(\mathrm{MS}(S)\bigr).
\end{equation}
Its kernel is the localizing tensor ideal generated by
\[
 L_S^0(\mathrm{MGL}_S)\otimes
        \operatorname{cofib}\bigl(L_S^0g_S(e_S)\bigr).
\]
\end{theorem}

\begin{proof}
First consider the reflection on underlying objects. It inverts
the framed origin in \(\mathrm{CatSH}(S)^{\mathrm{gp}}\), by factorization
and the universal property in Theorem~\ref{ms:quotient}.
On modules the right adjoint uses the lax monoidal right adjoint
on underlying objects and restriction of scalars along the algebra
unit. The free module resolution gives the adjunction, and the
counit is invertible on underlying objects. A module belongs to
the image precisely when its underlying object is local for the
origin. By the free module adjunction this is orthogonality to
the free modules on all tensor translates of the origin. Free
modules are strong monoidal and generate under colimits. Taking
cofibers therefore gives exactly the claimed tensor ideal.
\end{proof}

\clearpage
\part{Categorical algebraic \texorpdfstring{\(K\)}{K}-theory and motivic cohomology}
\section{Perfect complexes and periodicity}\label{sec:perfect}

The inclusion of vector bundles into connective perfect complexes
induces a comparison \(\mathrm{Vect}_S\to\mathrm{EKGL}_S\).
To construct it, we first describe transfers on perfect complexes.
They preserve connectivity at every twist. The trivial line in
twist \(1\) then gives the periodicity equivalence, and inverting
its class recovers \(\mathrm{EKGL}_S\) from nonnegative twists.

\subsection{Perfect complexes as a functor on correspondences}

We use cohomological indexing. Write
\(\operatorname{Perf}^{[u,v]}(X)\) for the full subcategory of
perfect complexes of Tor-amplitude in \([u,v]\). It contains only
the zero object if \(u>v\). We write
\(\operatorname{Perf}^{\leq 0}(X)\) for the connective perfect
complexes. On a quasi-compact test every such complex has a finite
lower bound on its Tor-amplitude. Thus
\[
 \operatorname{Perf}^{\leq 0}(X)^{\simeq}
 \simeq \operatorname*{colim}_{n\geq 0}
          \operatorname{Perf}^{[-n,0]}(X)^{\simeq}.
\]
The term at \(n=0\) is the space of vector bundles
\(\operatorname{Vect}(X)^{\simeq}\).
Along ordinary framed spans we use derived pullback followed by
finite locally free direct image. These operations preserve every
one of the intervals. All smooth schemes in this section are of
finite presentation over the base unless otherwise specified.

\begin{lemma}[Resolutions on affines]\label{lem:amplitude-resolution}
Let \(X\) be affine and \(n\geq 0\). Every
\(M\in\operatorname{Perf}^{[-n,0]}(X)\) has a resolution by
finite projectives of length at most \(n\). In particular it is
a successive extension of shifts \(E[i]\) of finite projectives
with \(0\leq i\leq n\).
\end{lemma}

\begin{proof}
At \(n=0\) this is the Tor-amplitude criterion for finite
projectivity. For \(n>0\), choose a finite free module \(F\)
and a map \(F\to M\) surjective on \(\pi_0\), using finite
generation of \(\pi_0M\). The fiber is perfect. After tensoring
with any discrete module, the map is still surjective in degree
zero by connectivity. The cohomology sequence thus places the
fiber in Tor-amplitude \([1-n,0]\). Resolve it by induction
and use the resulting fiber sequence.
\end{proof}

\begin{lemma}\label{lem:bounded-push}
Suppose \(p:Z\to X\) is finite quasi-smooth of virtual dimension \(-j\),
with \(j\geq0\). Direct image sends
\(\operatorname{Perf}^{[u,v]}(Z)\) into
\(\operatorname{Perf}^{[u-j,v]}(X)\) and commutes with derived
base change.
\end{lemma}

\begin{proof}
Over an affine open of \(X\) the truncation of \(Z\) is affine,
hence so is \(Z\). Direct image is restriction of scalars and the
base change formula is the associativity of derived tensor product.
Over a strict henselization the finite support splits into local
factors. On each factor \(K_0\) is given by rank, so one can choose
a path from \([L_{Z/X}]\) to the class of \(-j\) trivial lines.
The path descends to an \'etale neighborhood. Applying
Lemma~\ref{lem:equations} with the structural label, we see that
\'etale locally on \(X\) the algebra
of \(Z\) is a finite product of Koszul algebras on \(j\) elements
of finite locally free algebras. Consequently \(Rp_*\mathcal O_Z\)
is perfect of Tor-amplitude in \([-j,0]\). In particular restriction
of scalars preserves perfect objects, since on affines each is
obtained from the algebra by finitely many shifts, cones and retracts.

For a discrete \(\mathcal O_X\)-module \(N\), the pullback \(Lp^*N\)
has cohomology in \([-j,0]\). Tensoring its Postnikov filtration
with \(E\in\operatorname{Perf}^{[u,v]}(Z)\) gives cohomology in
\([u-j,v]\). Restriction of scalars is exact for the standard
\(t\)-structures. The projection formula now gives the stated bound
on \(Rp_*E\).
\end{proof}

For a function \(t\) on \(X\) the derived zero has direct image
\([\mathcal O_X\xrightarrow{t}\mathcal O_X]\) in degrees \(-1,0\).
In particular the split zero acts by \(E\mapsto E\oplus E[1]\).
Both the upper bound and the change in the lower bound of
Lemma~\ref{lem:bounded-push} are attained in this example.

\begin{proposition}[Transfer functor]\label{prop:perf-transfer}
There is a lax symmetric monoidal functor
\[
 \operatorname{Perf}^{\mathrm{tw}}_S:
   \mathrm{Corr}^{\mathrm{tw}}(S)^{\mathrm{op}}
        \longrightarrow \operatorname{Cat}_{\infty}^{\mathrm{perf}}
\]
to small idempotent complete stable categories with their tensor
product for exact functors. Its value on \((X,\alpha)\) is
\(\operatorname{Perf}(X)\), and the action of
\(X\xleftarrow{p}Z\xrightarrow{g}Y\) is \(Rp_*Lg^*\). Its structure
maps are exterior products, with unit \(\mathcal O_S\). It sends
disjoint unions to products. For \(u:S'\to S\), write \(b_u\)
for base change on tests. Pullback of complexes defines a monoidal
natural transformation
\[
 \operatorname{Perf}^{\mathrm{tw}}_S
   \longrightarrow
 \operatorname{Perf}^{\mathrm{tw}}_{S'}\circ
                          b_u^{\mathrm{op}},
\]
coherently for strings of base changes.
\end{proposition}

\begin{proof}
First allow all qcqs derived schemes over \(S\), and use spans
with arbitrary left leg and affine right leg, in the direction
in which they act on complexes. Restricting at the end to the
opposite of the correspondence category in
Proposition~\ref{prop:twisted-family} reverses the written spans
and forgets the framing. The finiteness hypothesis on the original
left leg makes it affine, as in Lemma~\ref{lem:bounded-push}.

Start with contravariant pullback on \(\operatorname{QCoh}\), using
a larger universe for the categories of all complexes. For an affine
morphism \(p\), pullback has right adjoint \(Rp_*\). In a derived
Cartesian square with \(p\) on one side, the mate between pullback
and affine direct image is invertible. On affine charts, for an
algebra \(B\) over \(D\), a \(B\)-module \(M\) and a base change
\(D\to D'\), it is the associativity isomorphism
\[
 D'\otimes_D M \simeq
 (D'\otimes_D B)\otimes_B M,
\]
viewed in \(D'\)-modules. The tensor products here are derived.
The universal property of spans for contravariant right adjointable
functors \cite[Corollary~2.6(3)]{unfurling} extends this functor
across affine direct images. Passing to the underlying
\((\infty,1)\)-categories gives a functor on spans, including the
homotopies for all their compositions.

For the monoidal structure apply the same universal property to
finite products of the indexing category. Exterior product is a
natural transformation on pullbacks in the separate variables.
Its mate for a tuple of affine maps \(p_i\) is
\[
 \mathop{\boxtimes}\limits_i Rp_{i*}M_i
      \longrightarrow
 R\bigl(\textstyle\prod_i p_i\bigr)_*
                    \bigl(\mathop{\boxtimes}\limits_i M_i\bigr).
\]
On affine charts over a common affine base both sides are the
tensor product of the modules over that base, with the same
restriction of scalars. Hence this transformation extends to
spans. The universal property is fully faithful on the spaces
of such transformations. It therefore extends the diagrams for
partitions of finite sets, permutations and units, with all their
homotopies. This gives the lax symmetric monoidal structure.
The same mate for base change along \(u\) is the Cartesian
comparison above. Applying full faithfulness to the pullback
comparisons for a string of base schemes extends the entire
diagram of transformations.

Now restrict the test categories. By Lemma~\ref{lem:bounded-push}
each resulting operation preserves perfect objects and is exact.
Exterior products are exact separately, so they factor through
the tensor products of small stable categories, compatibly with
all the preceding diagrams by their universal property. Finally
complexes on a disjoint union are tuples. The span of a disjoint
union of supports acts by the sum of the corresponding functors,
by the direct image along the fold map.
\end{proof}

\begin{definition}\label{def:bounded}
Write \(\operatorname{Perf}^{\mathrm{cn}}_S\) for the presheaf on
twisted tests given by
\[
 \operatorname{Perf}^{\mathrm{cn}}_S(X,\alpha)
       =\operatorname{Perf}^{\leq 0}(X)^{\simeq}.
\]
A span \(X\xleftarrow{f}Z\xrightarrow{g}Y\) acts by \(Rf_*Lg^*\).
Multiplication is exterior tensor product.
\end{definition}

\begin{proposition}\label{prop:perfect-local}
The presheaf \(\operatorname{Perf}^{\mathrm{cn}}_S\) is a commutative
algebra in \(\mathcal G(S)\).
\end{proposition}

\begin{proof}
Lemma~\ref{lem:bounded-push} shows that the transfers of
Proposition~\ref{prop:perf-transfer} preserve connectivity.
The connective subcategories contain the unit and are closed under
exterior products. Taking cores gives an additive lax symmetric
monoidal presheaf of spaces, hence a commutative Day algebra.
Perfect complexes satisfy Nisnevich descent and connectivity
can be checked locally.
\end{proof}

\begin{definition}[Vector bundles and connective perfect complexes]\label{def:periodic}
Write \(\operatorname{Vect}^{\simeq}\) for the ordinary framed
presheaf \(X\mapsto\operatorname{Vect}(X)^{\simeq}\).
In \(\mathrm{PCatSH}(S)\) put
\[
 \begin{aligned}
 \mathrm{Vect}_S&=\mathbb F\boxtimes J\operatorname{Vect}^{\simeq},&
 \mathrm{EKGL}_S&=\mathbb F\boxtimes\operatorname{Perf}^{\mathrm{cn}}_S,\\
 \mathrm{catkgl}_S&=A\boxtimes J\operatorname{Vect}^{\simeq},&
 \mathrm{CatKGL}_S&=A\boxtimes\operatorname{Perf}^{\mathrm{cn}}_S .
 \end{aligned}
\]
Here \(A=L_{\infty\text{-}\mathrm{adj}}\mathbb F\) and
\(\mathrm{CatM}_S=A\boxtimes m(S)\).
On ordinary framed tests the inclusion of vector bundles into
connective perfect complexes gives a map of commutative algebras
\[
 \operatorname{Vect}^{\simeq}
      \longrightarrow j^*\operatorname{Perf}^{\mathrm{cn}}_S.
\]
Its adjoint on the geometric factor and the unit \(\mathbb F\to A\)
give a commutative square of algebras
\[
 \begin{array}{ccc}
 \mathrm{Vect}_S &\xrightarrow{\ v_S\ }&\mathrm{EKGL}_S\\
 \downarrow &&\downarrow\\
 \mathrm{catkgl}_S &\longrightarrow&\mathrm{CatKGL}_S .
 \end{array}
\]
\end{definition}

The top row consists of commutative algebras in the center.
Tensoring it with \(\mathrm{CatM}_S\) gives the bottom row of
associative algebras.
In the first row the central structure interchanges the geometric
factors and uses the unit constraints for the Gray product.
The algebra structure of \(A\) is induced by the monoidal
localization adjoining adjoints \cite[Theorem~6.1.8]{catsp}.
The square commutes with the comparison maps
associated to a base change \(u:S'\to S\). Indeed the
transformation of Proposition~\ref{prop:perf-transfer} preserves
both vector bundles and connective perfect complexes. By
adjunction against restriction along \(b_u\)
it gives the comparison maps on additive presheaves. Induction
from ordinary framed tests commutes with the left Kan extensions
along \(b_u\), since the square of inclusions of ordinary tests
commutes and left Kan extensions compose. Applying \(L\) and
taking exterior products gives the comparisons of both rows. We
study when these maps are equivalences in Section~\ref{sec:kbase}.

\subsection{Sections and operations}

We first give a criterion for computing sections of an exterior
product with the Gray unit. For a commutative monoid \(N\) in
spaces let \(N^\times\) be the space of its additively invertible
elements. Denote its connective categorical delooping by
\(B^\infty N\), taking \(N\) as a symmetric monoidal groupoid
\cite[Proposition~3.3.7 and Example~3.3.10]{catsp}.

\begin{lemma}\label{lem:cat-eval}
Suppose \(H\in\mathcal G(S)\) and \(H(X,\alpha)^\times\) is
contractible for all tests. For each \(U\in\mathcal G(S)\) and
\(K\in\mathrm{CatSp}\) there is a natural equivalence
\[
 \operatorname{Map}_{\mathrm{PCatSH}(S)}
    (K\boxtimes U,\mathbb F\boxtimes H)
 \simeq
 \operatorname{Map}_{\mathrm{CatSp}}
    \bigl(K,B^\infty\operatorname{Map}_{\mathcal G(S)}(U,H)\bigr).
\]
\end{lemma}

\begin{proof}
The monoids \(N_U=\operatorname{Map}_{\mathcal G(S)}(U,H)\)
have contractible units. Indeed this holds on the generators, and
taking units is a right adjoint, so the assertion extends by limits.
On monoids with this property \(B^\infty\) preserves limits.
The core of \(BN\) is connected with based loop space \(N^\times\).
It is therefore contractible, and by induction the same holds for
the core of \(B^rN\) when \(r>0\). For a diagram of such monoids
the comparison \(B^r(\lim_i N_i)\to\lim_i B^rN_i\) is an equivalence
for \(r=0\), since groupoids are closed under limits. In higher
degrees the cores are contractible, and the comparison on
endomorphisms of the base object is the preceding one. This proves
the claim by essential surjectivity and full faithfulness. Limits
of categorical spectra are computed levelwise.

In the description of the tensor product by functors
\(\mathcal G(S)^{\mathrm{op}}\to\mathrm{CatSp}\) carrying colimits
to limits, \(U\mapsto B^\infty N_U\) thus defines an object.
For any other such functor \(H'\), a natural transformation to
\(H'\) is, by the delooping adjunction, a transformation
\[
 N_U\longrightarrow \operatorname{Map}_{\mathrm{CatSp}}(\mathbb F,H'(U))
\]
of commutative monoids. Both functors preserve finite products on
\(\mathcal G(S)^{\mathrm{op}}\), so natural transformations on
underlying spaces preserve these additions with their coherences
\cite[Corollary~2.5(iii)]{ggn}. Yoneda gives
\(\operatorname{Map}_{\mathrm{CatSp}}(\mathbb F,H'(H))\).
This identifies the object with \(\mathbb F\boxtimes H\).
Evaluation at \(U\) gives the asserted equivalence.
\end{proof}

\begin{proposition}[Sections of perfect complexes]\label{prop:sections}
For \(X\in\mathrm{Sm}_S\) and \(n\in\mathbb Z\) there is a natural
equivalence of commutative monoids in spaces
\[
 \operatorname{Map}_{\mathrm{PCatSH}(S)}
   (T^{-n}\otimes\Pi_S(X),\mathrm{EKGL}_S)
       \simeq\operatorname{Perf}^{\leq 0}(X)^{\simeq}.
\]
The associated mapping categorical spectrum is
\(B^\infty(\operatorname{Perf}^{\leq 0}(X)^{\simeq})\).
The addition is direct sum. A framed kernel acts between the
indicated twists by derived pullback and direct image.
\end{proposition}

\begin{proof}
A direct sum of perfect complexes is zero only when each summand
is zero, and the automorphism space of zero is contractible.
Apply Lemma~\ref{lem:cat-eval} with \(H=\operatorname{Perf}^{\mathrm{cn}}_S\)
and \(U=m(X,-n)\), then evaluate by Yoneda. Indeed, for the
right scalar action and any \(K\in\mathrm{CatSp}\), one has
\[
 (T^{-n}\otimes\Pi_S(X))\otimes(K\boxtimes m(S))
 \simeq K\boxtimes m(X,-n).
\]
Taking \(K=\mathbb F\) gives the assertion on spaces.
The fold transfer is direct sum. The equivalences are natural in the test, so they
also give the stated action of kernels.
\end{proof}

The next proposition and corollary concern a classical base \(S\).
The transferred perfect complexes and their sections above are
defined for every derived base.

For comparison with sections on the ordinary framed category,
let \(V\in\mathrm{Sm}_S\) and write
\[
 \operatorname{Perf}^{[-n,0]}_V(X)
   =\operatorname{Perf}^{[-n,0]}(X\times_S V)^{\simeq},
 \qquad
 \operatorname{Perf}^{\leq 0}_V(X)
   =\operatorname{Perf}^{\leq 0}(X\times_S V)^{\simeq}.
\]
The parameter \(V\) is retained by taking the exterior product
of every span with its identity. In the next display \(p\) and
\(g\) acting on complexes mean \(p\times\mathrm{id}_V\) and
\(g\times\mathrm{id}_V\).

\begin{proposition}[Operations on framed kernels]\label{prop:operations}
For \(j\geq1\), \(n\geq0\) and smooth \(Y,V\) over \(S\) the map
\begin{equation}\label{eq:slice-operation}
\begin{aligned}
 \operatorname{Perf}^{[j-n,0]}_V(Y)&\longrightarrow
 \operatorname{Map}_{\mathcal P^{\mathrm{fr}}(S)}
          (K_j(-,Y),\operatorname{Perf}^{[-n,0]}_V),\\
 B&\longmapsto
 \bigl[(X\xleftarrow{p}Z\xrightarrow{g}Y)\longmapsto Rp_*Lg^* B\bigr]
\end{aligned}
\end{equation}
is an equivalence. The same holds with both amplitude intervals
replaced by the connectivity condition \(\leq 0\).
\end{proposition}

\begin{proof}
Appendix~\ref{app:slice-operations} proves the assertion for finite
\(n\). The inverse evaluates at the coordinate zero of
\(\mathbb A^j\times Y\) with label in \(Y\) and takes direct image
along the projection to \(Y\), retaining \(V\).

For the connective case evaluate an operation on the same coordinate zero.
The resulting complex has a finite lower bound \(-N\) on its
Tor-amplitude. By Lemma~\ref{lem:equations} every degree-\(j\)
kernel is \'etale locally on components a disjoint union of
precomposites of this zero with framed finite syntomic spans.
The label in \(Y\) is included in that presentation. Direct sums
and finite locally free direct images preserve the interval
\([-N,0]\), which may be checked \'etale locally. Hence the given
operation factors through \(\operatorname{Perf}^{[-N,0]}_V\).
The space of such factorizations is contractible, since the inclusion is a union of
components objectwise. The maps on spaces of operations are
therefore inclusions of unions of components too. Taking the
filtered union of the finite-\(N\) formulas proves the assertion.
\end{proof}

\begin{corollary}\label{cor:kernel-evaluation}
The evaluation \(JK_j(-,Y)\to m(Y,j)\) induces an equivalence
\[
 \begin{aligned}
 &\operatorname{Map}_{\mathcal G(S)}
    (m(Y,j)\otimes U,\operatorname{Perf}^{\mathrm{cn}}_S)\\
 &\qquad\longrightarrow
 \operatorname{Map}_{\mathcal G(S)}
    (JK_j(-,Y)\otimes U,\operatorname{Perf}^{\mathrm{cn}}_S)
 \end{aligned}
\]
for every \(U\in\mathcal G(S)\) and \(j\geq0\).
The exterior product
\[
 \bigl(JK_1(-,S)\bigr)^{\otimes j}\otimes m(Y)
                   \longrightarrow JK_j(-,Y)
\]
induces an equivalence on the same mapping spaces, also after
tensoring the source and target with \(U\).
\end{corollary}

\begin{proof}
Take \(U=m(V,a)\). By Day adjunction the target is the space of
operations into \(\operatorname{Perf}^{\leq 0}_V\), independently of
\(a\). The source by Yoneda is \(\operatorname{Perf}^{\leq 0}_V(Y)\).
For \(j>0\) the comparison is the map in the connective case of
Proposition~\ref{prop:operations}. Degree
zero is ordinary Yoneda. The integer twists generate by
Lemma~\ref{lem:basis}, so taking limits proves the result.
The composite of the exterior product with evaluation is the
tensor product of the \(j\) degree-one evaluations and the identity
of \(m(Y)\). This is the equality of the two constructions on
framed spans, with the framing summands ordered by the factors.
Apply the first assertion \(j\) times and use two out of three.
\end{proof}

\subsection{The categorical Postnikov bifiltration}
\label{sec:categorical-postnikov-bifiltration}

We filter the whole category \(\mathrm{CatSH}(S)\) by bounding the
categorical dimension of sections on tests of sufficiently large
Tate rank. We index the stages so that the twist and shift
\(E\mapsto E(q)[p]\) translate bidegrees by \((p,q)\).

\paragraph{The order on bidegrees.}
The two operations used to vary the tests are the categorical shift
\([1]\) and tensoring with \(T=\mathbf 1_S(1)[2]\). Their bidegrees
are \((1,0)\) and \((2,1)\). To see the meaning of the first coordinate,
recall that ordinary complex Betti realization on
\(\mathrm{SH}(\mathbb C)\) sends the simplicial circle \(S^{1,0}\)
to \(S^1\) and the pointed projective line \(S^{2,1}\) to
\((\mathbb P^1(\mathbb C),\infty)\simeq S^2\)
\cite[\S2.1]{gheorghe-betti}. Thus \(S^{m,n}\) realizes to \(S^m\).
A Tate suspension adds two to the topological degree and one to the
weight. A pure twist \((1)\) has bidegree \((0,1)\) and leaves the
topological degree unchanged. This motivates the indexing over
every base. We use no comparison of Postnikov filtrations under
realization.

We order bidegrees by the nonnegative combinations of the two
suspension directions. Put
\[
 \Lambda=\mathbb N(1,0)+\mathbb N(2,1),\qquad
 (m,n)\preceq(p,q)\quad\Longleftrightarrow\quad
 (p-m,q-n)\in\Lambda .
\]
Indeed, the unique decomposition
\[
 (m,n)=(m-2n)(1,0)+n(2,1)
\]
identifies this order with the coordinatewise order on categorical
degree \(m-2n\) and Tate weight \(n\). In particular
\begin{equation}\label{eq:postnikov-order}
 (m,n)\preceq(p,q)
 \quad\Longleftrightarrow\quad
 m-2n\leq p-2q\quad\text{and}\quad n\leq q .
\end{equation}
The two immediate successors of \((m,n)\) are therefore
\((m+1,n)\) and \((m+2,n+1)\).

\paragraph{Boundary tests.}
For \(X\) smooth of finite presentation over \(S\) and \(a\in\mathbb Z\),
write \(E(X,a)=(i_SE)(X,a)\), where \(i_S\) is the right adjoint of
\(L_S^0\). We use \(\Pi_S(X,a)\) also for its image under
\(L_S^0\), as justified by Corollary~\ref{cor:compact-locality}.
For \(D\in\mathrm{CatSp}\), the right scalar action and
\eqref{eq:cell-detection} give
\[
 \operatorname{Map}_{\mathrm{CatSH}(S)}
   (\Pi_S(X,a)\otimes D,E)
 \simeq \operatorname{Map}_{\mathrm{CatSp}}(D,E(X,a)).
\]
Recall the walking cells \(C_k\) of Theorem~\ref{thm:compact}.
Their boundaries are given by
\(\partial C_0=\varnothing\) and
\(\partial C_{k+1}=C_k\amalg_{\partial C_k}C_k\).
For \(r,k\geq0\) put
\[
 G_{r,k}=\Sigma^{\infty-r}((C_k)_+),\qquad
 \partial G_{r,k}=\Sigma^{\infty-r}((\partial C_k)_+).
\]
Here \(\Sigma^{\infty-r}\) is left adjoint to evaluation at level \(r\)
of a categorical spectrum \cite[\S3.3]{catsp}.

\begin{definition}[Categorical Postnikov bifiltration]\label{def:postnikov-bifiltration}
Assign to the boundary map
\[
 \Pi_S(X,a)\otimes\partial G_{r,k}
 \longrightarrow \Pi_S(X,a)\otimes G_{r,k}
\]
the bidegree
\[
 (k-r-1)(1,0)+a(2,1)=(k-r-1+2a,a).
\]
For an upper set \(U\subseteq\mathbb Z^2\), meaning \(U+\Lambda\subseteq U\),
let \(P^U\) be the localization at all these maps of bidegree in \(U\).
The principal stages are
\[
 U_{m,n}=(m,n)+\Lambda,\qquad P^{m,n}=P^{U_{m,n}}.
\]
Thus the tests for \(P^{m,n}\) are precisely those with
\(k-r-1\geq m-2n\) and \(a\geq n\).
\end{definition}

The localizations exist by presentability, since a small skeleton of
smooth tests suffices. If \(U\subseteq V\), every \(P^V\)-local object
is \(P^U\)-local. Hence there is a canonical map \(P^UE\to P^VE\)
under \(E\) and
\[
 P^VP^U E\simeq P^V E\simeq P^UP^V E .
\]
The maps are coherently compatible with inclusions by the universal
property of reflection. Since \((m,n)\preceq(p,q)\) implies
\(U_{p,q}\subseteq U_{m,n}\), the bifiltration is a functor
\((\mathbb Z^2,\preceq)^{\mathrm{op}}\to\mathrm{CatSH}(S)\)
with elementary transitions
\begin{equation}\label{eq:postnikov-transitions}
 P^{m+1,n}E\longrightarrow P^{m,n}E
                   \longleftarrow P^{m+2,n+1}E .
\end{equation}

\begin{proposition}\label{prop:categorical-postnikov-tests}
Put \(d=m-2n\). An object \(E\) is \(P^{m,n}\)-local if and only if
\(\Omega^{\infty-r}E(X,a)\) is categorically \((d+r-1)\)-truncated
for every \(X\), every \(a\geq n\) and every \(r\geq\max(0,1-d)\).
\end{proposition}
\begin{proof}
By adjunction the test asks that restriction from \(C_k\) to
\(\partial C_k\) induce an equivalence of mapping spaces into
\(\Omega^{\infty-r}E(X,a)\). Thus level \(r\) has unique filling in
dimensions \(k\geq d+r+1\). For \(d+r-1\geq0\) this is the globular
criterion for categorical truncation
\cite[Definitions~3.3.13--3.3.14, Lemma~3.3.16 and Remark~3.3.26]{gepner-heine-postnikov}.
If \(d\leq0\), level \(1-d\) is a poset. All lower levels are terminal,
since each is the pointed endomorphism category of the next.
Thus the remaining boundary conditions are automatic.
\end{proof}

In particular \(P^{1,0}\) requires level \(r\) to be categorically
\(r\)-truncated at every nonnegative rank. At level zero the allowed
categories are posets. Their cores are discrete. This observation
will give the rank calculation in Theorem~\ref{thm:postnikov-rank}.

One may also impose just one of the two bounds. The upper set
\(\{(i,a)\mid i-2a\geq d\}\) imposes the same categorical truncation
at every rank. The upper set \(\{(i,a)\mid a\geq n\}\) requires
\(E(X,a)=0\) for all \(a\geq n\), since filling every boundary,
including the empty one, forces each level to be terminal.

\paragraph{Translations.}
For \(p,q\in\mathbb Z\), write \(U-(p,q)\) for the translate of
\(U\) by \((-p,-q)\). There are natural equivalences
\begin{equation}\label{eq:postnikov-translation}
 \begin{aligned}
 P^U(E(q)[p])&\simeq (P^{U-(p,q)}E)(q)[p],\\
 P^{m,n}(E(q)[p])&\simeq (P^{m-p,n-q}E)(q)[p].
 \end{aligned}
\end{equation}
Indeed, put \(e=p-2q\). By Definition~\ref{def:catsh},
\(E(q)[p]=(T^{\otimes q}\otimes E)[e]\). Moving the inverse
translation onto the source of a test replaces
\(\Pi_S(X,a)\otimes D\) by \(\Pi_S(X,a-q)\otimes D[-e]\),
using centrality of \(T\) and the left shift convention. Hence
\[
 (E(q)[p])(X,a)\simeq E(X,a-q)[e].
\]
For sufficiently large \(r\) its level \(r\) is level \(r+e\) of
\(E(X,a-q)\) \cite[Proposition~4.3.1]{catsp}. The two
truncation bounds agree since
\[
 (m-p)-2(n-q)+(r+e)-1=m-2n+r-1 .
\]
The criterion of Proposition~\ref{prop:categorical-postnikov-tests}
can be checked on any tail, since taking pointed endomorphisms
lowers a positive truncation bound by one. This proves the
correspondence of local objects for principal upper sets. The case
of arbitrary upper sets follows by writing each as a union of
principal ones and intersecting their local subcategories.
The formulas now follow by the universal property of reflection.

\paragraph{Layers.}
The fibers of the two transitions in \eqref{eq:postnikov-transitions} are
\[
 \operatorname{fib}(P^{m+1,n}E\longrightarrow P^{m,n}E),
 \qquad
 \operatorname{fib}(P^{m+2,n+1}E\longrightarrow P^{m,n}E).
\]
The first transition adds precisely the tests of bidegrees
\((m+2j,n+j)\) for \(j\geq0\), all of categorical degree \(m-2n\).
The second adds those of bidegrees \((m+j,n)\) for \(j\geq0\),
all of weight \(n\). The two families meet only at \((m,n)\).

\begin{definition}[Bigraded layers]\label{def:postnikov-layer}
Remove the least element of the principal upper set to obtain
\[
 U^\circ_{m,n}=U_{m,n}\setminus\{(m,n)\}
              =U_{m+1,n}\cup U_{m+2,n+1}.
\]
The transition at \((m,n)\) and its layer are
\[
 P^{U^\circ_{m,n}}E\longrightarrow P^{m,n}E,\qquad
 \operatorname{gr}^{m,n}E=
 \operatorname{fib}\bigl(P^{U^\circ_{m,n}}E\longrightarrow P^{m,n}E\bigr).
\]
All fibers are taken over zero in \(\mathrm{CatSH}(S)\).
\end{definition}

An object local for \(P^{U^\circ_{m,n}}\) is local for both neighboring
stages. The only remaining tests for \(P^{m,n}\) have \(a=n\) and
\(k=m-2n+r+1\). By adjunction the transition is the reflection
at their images in this local subcategory. We retain the transition
as well as its fiber, since a fiber over zero need not determine a
map in a pointed category.

Since \(U^\circ_{m,n}-(p,q)=U^\circ_{m-p,n-q}\), the equivalence
\eqref{eq:postnikov-translation} identifies the two transitions.
Twists and shifts preserve fibers, so
\begin{equation}\label{eq:postnikov-layer-translation}
 \operatorname{gr}^{m,n}(E(q)[p])
 \simeq \bigl(\operatorname{gr}^{m-p,n-q}E\bigr)(q)[p].
\end{equation}
Proposition~\ref{prop:postnikov-boolean} gives a nonzero example
in each bidegree over any nonempty base.

\subsection{The Bott telescope}

Write \(i\) for the inclusion of tests of nonnegative rank and
\[
 J_+:\mathcal G_{[0,\infty)}(S)
           \rightleftarrows \mathcal G(S):i^*
\]
for the adjunction of localized left Kan extension and restriction.
Restriction itself has a right adjoint, extension by zero, which
preserves local objects by Lemma~\ref{lem:interval}. Thus restriction
commutes with localization. The unit of \(J_+\dashv i^*\) is
invertible by full faithfulness of the inclusion of tests.
One may use integer twists in the source by Lemma~\ref{lem:basis}.
The left adjoint is computed by \(L i_!\)
on presheaves, and is strong symmetric monoidal by the Day formula
on representables. In particular \(i^*\) has its canonical lax
symmetric monoidal structure.
Write \(\tau_+\) for the geometric test \((S,1)\) on these ranks, as in Lemma~\ref{lem:interval}.
For any local object \(H\), tensoring with \(\tau^n\) is translation,
\[
 (\tau^n\otimes H)(X,\alpha)\simeq H(X,\alpha-n).
\]
Indeed tensor the representing test with \(\tau^{-n}\) and use
Yoneda. The same formula holds before localization, since translation
preserves every graph relation.

The trivial line in twist \(1\) gives a map
\(\tau_+\to i^*\operatorname{Perf}^{\mathrm{cn}}_S\).
Applying \(J_+\) gives the class
\[
 b:\tau\longrightarrow J_+i^*\operatorname{Perf}^{\mathrm{cn}}_S .
\]
Its \(n\)-th power is the class of the line on \((S,n)\).
Evaluation on a degree-\(n\) kernel \(p:Z\to X\) gives
\(Rp_*\mathcal O_Z\) by the transfer formula. On all twisted tests
multiplication by the line induces an equivalence
\[
 \tau\otimes\operatorname{Perf}^{\mathrm{cn}}_S
     \xrightarrow{\ \simeq\ }\operatorname{Perf}^{\mathrm{cn}}_S,
\]
since translating the twist leaves the values and transfers unchanged.
Its inverse is induced by the line in twist \(-1\).

\begin{proposition}\label{prop:level-telescope}
The counit and its translates induce an equivalence of right
\(J_+i^*\operatorname{Perf}^{\mathrm{cn}}_S\)-modules
\[
 \operatorname*{colim}_{n\geq0}
 \tau^{-n}\otimes J_+i^*\operatorname{Perf}^{\mathrm{cn}}_S
 \xrightarrow{\ \simeq\ }\operatorname{Perf}^{\mathrm{cn}}_S.
\]
The transitions are obtained by tensoring multiplication by \(b\)
with \(\tau^{-n-1}\).
\end{proposition}

\begin{proof}
For any local presheaf \(H\), translation of twists identifies
\(\tau^{-n}\otimes J_+i^*(\tau^n\otimes H)\) with left extension
of \(H\) from ranks at least \(-n\), followed by localization.
The successive transitions are the maps of these extensions
associated to nested full subcategories. For
\(H=\operatorname{Perf}^{\mathrm{cn}}_S\), identify
\(\tau^n\otimes H\simeq H\) by the line in twist \(n\).
The resulting transition before tensoring with \(\tau^{-n-1}\)
is adjoint on nonnegative ranks to the identity
\[
 (i^*H)(X,\alpha)\simeq(i^*H)(X,\alpha+1).
\]
Indeed this is the restriction of the translated counit.
By Yoneda the right adjoint of \(\tau_+\otimes-\) evaluates a
presheaf at \((X,\alpha+1)\). This identifies the transition
with multiplication by the line in twist \(1\). Applying \(J_+\)
gives the claimed right module maps, compatible with the
translated counits. Before localization the counit at a fixed
test is an equivalence for all large \(n\) by full faithfulness,
since the ranks on a quasi-compact scheme are bounded. Taking
the colimit and applying \(L\) proves the assertion.
\end{proof}

We specify the universal properties used below. Given a map
\(z:L_0\to R\) from an invertible central object to an associative
algebra, the induced map on a left \(R\)-module \(N\) is
\[
  L_0\otimes N\xrightarrow{z\otimes 1}R\otimes N\longrightarrow N.
\]
Call \(N\) local for \(z\) when this map is an equivalence. Write
\(R[z^{-1}]\) for an algebra under \(R\) initial among algebra maps
\(R\to C\) making the regular left \(C\)-module local for \(z\).
We use the same notation with the universal property taken in
commutative algebras in a symmetric monoidal category. In either
case we prove existence for the classes under consideration.

\begin{theorem}[Bott periodicity]\label{thm:periodic}
The counit induces an equivalence of commutative algebras
\[
 (J_+i^*\operatorname{Perf}^{\mathrm{cn}}_S)[b^{-1}]
       \simeq\operatorname{Perf}^{\mathrm{cn}}_S.
\]
Write \(b\) also for the class obtained by taking the exterior
product with \(\mathbb F\), and \(b_\infty\) for its image under
\(\mathbb F\to A\). In unital associative algebras we have
\[
 \begin{aligned}
 \mathrm{EKGL}_S &\simeq
  (\mathbb F\boxtimes J_+i^*\operatorname{Perf}^{\mathrm{cn}}_S)[b^{-1}],\\
 \mathrm{CatKGL}_S &\simeq
  (A\boxtimes J_+i^*\operatorname{Perf}^{\mathrm{cn}}_S)[b_\infty^{-1}].
 \end{aligned}
\]
Multiplication by the corresponding classes induces equivalences
of right modules over the respective algebras
\[
 T\otimes\mathrm{EKGL}_S\simeq\mathrm{EKGL}_S,\qquad
 T\otimes\mathrm{CatKGL}_S\simeq\mathrm{CatKGL}_S .
\]
\end{theorem}

\begin{proof}
Write \(R\to R'\) for the counit in
Proposition~\ref{prop:level-telescope}. For every left
\(R\)-module \(M\), the proposition identifies \(R'\otimes_R M\)
with the telescope of \(\tau^{-r}\otimes M\) under the translates
of multiplication by \(b\).
If \(M\) is local, the unit \(M\to R'\otimes_R M\) is therefore an
equivalence. Conversely every \(R'\)-module restricts to a local
one, by associativity and invertibility of multiplication on
\(R'\). In particular \(R'\otimes_R R'\to R'\) is an equivalence,
with inverse given by insertion of the unit. The extension and
restriction adjunction thus identifies \(R'\)-modules with the
local \(R\)-modules. Since \(R'\) is an idempotent commutative
\(R\)-algebra, a commutative \(R\)-algebra \(C\) admits a unique
lift up to contractible choice precisely when
\(C\to R'\otimes_R C\) is an equivalence
\cite[Propositions~4.8.2.7 and 4.8.2.9]{higher-algebra}.
This proves the commutative universal property.

Exterior product with \(\mathbb F\) or \(A\) preserves the displayed
right module telescope. For the associative universal property
in \(\mathrm{PCatSH}(S)\), write \(R\to R'\)
now for one of the resulting maps of associative algebras, and let
\(C\) be another associative algebra. On bimodules with fixed
right algebra \(C\), the unit \(N\to R'\otimes_R N\) is an
equivalence whenever the corresponding class acts invertibly,
by the right module telescope. On all \((R',C)\)-bimodules this condition holds, so
restriction to \((R,C)\)-bimodules is fully faithful and its image
consists precisely of the indicated bimodules. An algebra map
\(R\to C\) is an \(R\)-action on the regular right \(C\)-module,
whose endomorphism algebra is \(C\). The space of extensions of
this action to \(R'\) is contractible when the class is inverted
and empty otherwise. This proves the associative universal property.
The equivalences of right modules follow from the multiplication
formula for the line on all twisted tests.
\end{proof}

\begin{corollary}[Laurent presentation]\label{cor:laurent}
Form the associative algebras
\[
 \mathbf1_S[t]=\coprod_{r\geq0}T^r,\qquad
 \mathbf1_S[t,t^{-1}]=\coprod_{r\in\mathbb Z}T^r
\]
by concatenating powers. The pushout of unital associative
algebras along \(t\mapsto b_\infty\) is
\[
 \mathrm{CatKGL}_S\simeq
 (A\boxtimes J_+i^*\operatorname{Perf}^{\mathrm{cn}}_S)
        \amalg_{\mathbf1_S[t]}\mathbf1_S[t,t^{-1}].
\]
The same formula holds for \(\mathrm{EKGL}_S\) with \(\mathbb F\)
and \(b\) in place of \(A\) and \(b_\infty\).
\end{corollary}

\begin{proof}
For an algebra \(C\) the spaces \(\operatorname{Map}(T^r,C)\)
form a monoid graded by \(\mathbb Z\). Maps from the two displayed
coproduct algebras choose coherent powers indexed by \(\mathbb N\)
or \(\mathbb Z\) in their prescribed degrees. The free monoid on
one generator has group completion \(\mathbb Z\). A choice of
generator thus extends to all integer powers in a contractible
space of ways precisely when it is a graded unit, since its
powers then lie in the submonoid of units. This is equivalent
to invertibility of \(T\otimes C\to C\) on the regular right
module, by evaluating the shifted inverse on the unit. The result
now follows from Theorem~\ref{thm:periodic}.
\end{proof}

\begin{remark}
The shift telescope also has a universal property on objects
equipped with a map \(h:F\to T^{-1}\otimes F\). Give the category of
such pairs its usual homotopy coherent commutative squares.
On this category \(U(F,h)=(T^{-1}\otimes F,1\otimes h)\) is an
autoequivalence and the structure maps define \(\eta:\mathrm{id}\to U\)
with \(U\eta=\eta U\). The colimit of \(U^r(F,h)\) is initial among
maps of pairs to objects with invertible structure map.
Indeed its structure map is the comparison with the cofinal tail.
If \(\eta_Y\) is invertible, precomposition by \(\eta_X\) on
\(\operatorname{Map}(UX,Y)\) has inverse \(f\mapsto\eta_Y^{-1}U(f)\).
Taking limits gives the assertion. Apply this to
\(\mathbb F\boxtimes J_+i^*\operatorname{Perf}^{\mathrm{cn}}_S\)
with the adjoint of multiplication by \(b\) to obtain
\(\mathrm{EKGL}_S\) with its periodicity.
\end{remark}

\subsection{A test for adjoining adjoints}

The map induced by \(\mathbb F\to A\) on sections of perfect complexes
has a natural retraction. We construct it using higher spans so that
the same argument can be applied to restrictions on the allowed
complexes.

\begin{lemma}\label{lem:span-test}
There is an iterated span object \(H(\operatorname{Perf}^{\mathrm{cn}}_S)\)
in \(\mathrm{PCatSH}(S)\) for which restriction along
\(\mathbb F\to A\) gives natural equivalences for every
\(U\in\mathcal G(S)\),
\[
 \begin{aligned}
 \operatorname{Map}(A\boxtimes U,H(\operatorname{Perf}^{\mathrm{cn}}_S))
 &\xrightarrow{\ \simeq\ }
 \operatorname{Map}(\mathbb F\boxtimes U,H(\operatorname{Perf}^{\mathrm{cn}}_S))\\
 &\simeq\operatorname{Map}_{\mathcal G(S)}(U,\operatorname{Perf}^{\mathrm{cn}}_S).
 \end{aligned}
\]
In particular the space
\(\operatorname{Map}_{\mathcal G(S)}(U,\operatorname{Perf}^{\mathrm{cn}}_S)\)
is naturally a retract of
\(\operatorname{Map}(\mathbb F\boxtimes U,\mathrm{CatKGL}_S)\).
\end{lemma}

\begin{proof}
Fix a test \((X,\alpha)\) and a categorical level \(\ell\geq0\).
Use iterated spans in \(\operatorname{Perf}(X)\) pointed at zero.
For an \(r\)-cell with apex \(F\), including an object as its own
apex, impose \(F=0\) when \(r<\ell\). When \(r\geq\ell\), impose
\(F\in\operatorname{Perf}^{\leq r-\ell}(X)\).
More precisely, take the Cartesian interval diagrams in each finite
number of span directions \cite[\S5]{haugseng-spans}, counting the
number of nonconstant intervals at each entry to obtain \(r\).
Impose these restrictions before applying the right adjoint to
globular Segal objects. The classes increase with \(r\), so
degeneracies preserve them. Each composition uses a pullback
\[
 F_1\times_{F_0}F_2\simeq
 \operatorname{fib}(F_1\oplus F_2\longrightarrow F_0).
\]
For \(r>\ell\) the common face \(F_0\) has upper bound one less
than \(F_1,F_2\), so the fiber has the required bounds. When
\(r=\ell>0\) the pullback is direct sum over zero. Below this
level all entries are zero. Hence Cartesian extension from
elementary intervals respects the restrictions.

These restrictions are unions of components. In every iterated
slice the two legs of an invertible span are equivalences, so
its apex is equivalent to a boundary entry. Thus the completeness
argument of \cite[Lemma~8.2 and Proposition~8.3]{haugseng-spans}
applies to the restricted diagrams. Evaluation at \([0]\) in the
last direction retains the other bounds, giving compatible models
under right categorical truncation \cite[\S2.1]{catsp}. Reversing
a span gives its two adjoints. Units and counits use the same apex
one dimension higher and a diagonal into a pullback, which are
admissible by the preceding bounds. The triangle homotopies remain
in these full spaces of diagrams
\cite[Lemma~12.3 and Theorem~12.4]{haugseng-spans}.
Endomorphisms of zero use the slice over \(0\times0\), again
\(\operatorname{Perf}(X)\). This increases the ambient cell
dimension by one. Since the bounds depend on \(r-\ell\), taking
categorical loops at level \(\ell+1\) recovers level \(\ell\).

The resulting categorical spectrum on \((X,\alpha)\) has all
adjoints and its zeroth core is \(\operatorname{Perf}^{\leq 0}(X)^{\simeq}\).
The functors \(Rf_*Lg^*\) preserve the indicated bounds by
Lemma~\ref{lem:bounded-push} and preserve the pullbacks defining
composition by exactness. They give the transfers on every
diagram. The graph descent of Proposition~\ref{prop:perfect-local}
holds for the perfect categories with every indicated bound.
In each multidegree one can compute diagrams in the category
with the largest upper bound and impose the smaller bounds at
individual vertices by pullback. Functor categories, cores, these
pullbacks and the right adjoint imposing globularity all commute
with limits. This proves graph descent and additivity of the
categorical spectrum valued presheaf, defining
\(H(\operatorname{Perf}^{\mathrm{cn}}_S)\).

Mapping from \(A\) or from \(\mathbb F\) at each test gives the
same space \(\operatorname{Perf}^{\mathrm{cn}}_S(X,\alpha)\) by
the universal property of \(A\). Extension under colimits in
the test variable proves the first assertion. The identity of
\(\operatorname{Perf}^{\mathrm{cn}}_S\) determines a map
\(\mathrm{CatKGL}_S\to H(\operatorname{Perf}^{\mathrm{cn}}_S)\).
Postcomposition by this map retracts the map on sections
induced by \(\mathbb F\to A\), using Lemma~\ref{lem:cat-eval}
to identify the sections of \(\mathrm{EKGL}_S\).
\end{proof}

\begin{example}
Over a nonempty base the sections of \(\mathrm{EKGL}_S\) and
\(\mathrm{CatKGL}_S\) distinguish the origin from the point \(1\)
of the affine line. Indeed the two-term complex
\([\mathcal O\xrightarrow{t}\mathcal O]\) defines a section of
\(\mathrm{EKGL}_S\) on \(\Pi_S(\mathbb A^1_S)\).
At \(1\) it is zero, and at \(0\) it is
\(\mathcal O_S\oplus\mathcal O_S[1]\). By
Lemma~\ref{lem:span-test} the two restrictions remain distinct
after adjoining adjoints. Thus the projection to \(S\) does not
induce an equivalence on these sections.
\end{example}

\subsection{Integration of connective perfect complexes}

\begin{proposition}\label{prop:bounded-locality}
All four objects of Definition~\ref{def:periodic} and their integer
Tate translates are local for \(\mathrm{CatSH}(S)\).
\end{proposition}

\begin{proof}
For \(\mathrm{EKGL}_S\) the required integration is the finite
support calculation in Section~\ref{loc:finite}. For
\(\mathrm{Vect}_S\) apply the same induction argument as for positive
locally constant labels. On each ordinary framed test a bundle
splits into its locus of positive rank and the remaining open and
closed locus, where it is zero. Transfer along a finite locally free
map takes its positive locus to precisely the image of that locus.
Thus in the category of presentations of a section, restrict the
label to its positive locus and delete the part of the apex labelled
by zero. The partial identity from the original label to this open and
closed part is initial among arrows to positive labels, since
every such arrow must have empty support over the zero locus. For a
transition by a span, restrict the target to the positive locus,
the apex to its inverse image and the source to the finite image.
These restrictions commute with composition by base change.
The proof for positive labels in Section~\ref{loc:finite} therefore
applies, with all paths of bundle labels. The resulting support
has contractible empty fiber. Integration composes the finite leg
on this support with the projection, retaining its bundle label.

Both integrations commute with composition and change of
parameter, also after smooth restriction and translation of
the input rank. Hence the
square comparison of Proposition~\ref{loc:comparison} applies,
including the iterations of Section~\ref{loc:iterate}.
Proposition~\ref{prop:adjoint-locality} gives the assertion with
both categorical coefficients \(\mathbb F\) and \(A\).
\end{proof}

\begin{corollary}\label{cor:iterated-locality}
The iterated span object \(H(\operatorname{Perf}^{\mathrm{cn}}_S)\)
of Lemma~\ref{lem:span-test} belongs to \(\mathrm{CatSH}(S)\).
\end{corollary}
\begin{proof}
Evaluate on \(G_{\ell,r}\). A cell is represented by a finite
diagram of perfect complexes with the bounds and Cartesian
conditions of Lemma~\ref{lem:span-test}. Take the union of the
supports of all its entries. The support is empty precisely for
the zero diagram, whose space is contractible. Pullback takes
inverse images, and finite direct image takes images. This
description includes all the faces of the cell. The diagrams
for a single globe use finitely many elementary intervals,
and all composite entries are recovered by finite limits.

On \(\mathbb A^m_U\) integrate each diagram of bounded support
by affine direct image. This is exact, so it preserves the
Cartesian conditions, zeros, and the identifications of faces.
Affineness preserves each upper bound. The operations therefore
restrict to the prescribed diagram spaces. The composition and
base change comparisons on complexes are natural transformations
of exact functors and hence give those on all diagrams. Apply
Proposition~\ref{loc:comparison} and Section~\ref{loc:iterate}
to these spaces of cells, then use generation by the probes
\(G_{\ell,r}\).
\end{proof}

\section{\'Etale hyperdescent}\label{sec:etale}

A transfer for a finite \'etale surjection becomes a retraction
of pullback after division by its degree. We show how to use these
retractions on Nisnevich truncations. This will give \'etale
hyperdescent without any cohomological dimension assumption on the
residue fields.

\subsection{The \'etale categories}

We use the small \'etale site of a qcqs scheme \(X\) on the
basis of \'etale morphisms of finite presentation \(U\to X\).
It is closed under finite limits over \(X\), and every covering
of a chart admits a finite subcover. We also use the Nisnevich
topology on this same category of charts.

\begin{definition}\label{def:etale-family}
For each twisted test \((X,\alpha)\), take the split hypercovers
\(U_\bullet\to X\) on this site in which each level is a finite
family of charts. Write \(\alpha_n\) for the pullback of \(\alpha\)
at level \(n\). Here split means that each level is the coproduct
of a chosen family of nondegenerate simplices and their prescribed
degeneracies, indexed by the proper surjections out of \([n]\) for
the contributions from lower levels. If \(U_n\) is a family, \(h(U_n,\alpha_n)\)
denotes the coproduct of the twisted representables of its members.
Let
\[
 L_{\acute{e}t}:\mathcal P^{\mathrm{tw}}(S)
                 \longrightarrow\mathcal G_{\acute{e}t}(S)
\]
be the localization at the augmentations
\begin{equation}\label{eq:etale-augmentation}
  |h(U_\bullet,\alpha_\bullet)|\longrightarrow h(X,\alpha).
\end{equation}
Thus the descent requirement concerns the graphs over each test
with its given twist. Put
\[
 \begin{aligned}
 H^{\mathrm{geom}}_{S,R,\acute{e}t}&=L_{\acute{e}t}j_!A_{S,R},\qquad
 HR_{S,\acute{e}t}=\mathbb F\boxtimes H^{\mathrm{geom}}_{S,R,\acute{e}t},\\
 \mathcal G_{\acute{e}t}(S,R)
    &=\operatorname{Mod}_{H^{\mathrm{geom}}_{S,R,\acute{e}t}}
                    (\mathcal G_{\acute{e}t}(S)).
 \end{aligned}
\]
The two categorical theories are
\[
 \begin{aligned}
 \mathrm{PCatSH}_{\acute{e}t}(S)
    &=\mathrm{CatSp}\otimes\mathcal G_{\acute{e}t}(S),\\
 \mathrm{PCatDM}_{\acute{e}t}(S,R)
    &=\mathrm{CatSp}\otimes\mathcal G_{\acute{e}t}(S,R).
 \end{aligned}
\]
\end{definition}

The indicated hypercovers form a set up to isomorphism and are
dense among hypercovers by families of representables. Indeed,
given any such hypercover, build a split refinement from degree
zero upwards. Once it has been constructed below degree \(n\),
its degree-\(n\) matching object is a finite coproduct of
representables. Finite limits of finite coproducts of representables
have this form by first choosing compatible summands and then taking
their limits. Pull back the given matching cover to this object
and choose finitely many charts covering each summand with lifts
to that cover. Use them as new nondegenerate simplices, adjoining
the degeneracies prescribed in earlier degrees. The matching maps
give all face maps of the new simplices, while the simplicial
identities prescribe the operators on degenerate summands. This constructs
the refinement. Thus testing \eqref{eq:etale-augmentation} is
equivalent to hyperdescent on the small sites
\cite[Theorem~6.2 and Corollary~7.1]{dhi}.

\begin{proposition}[Change of topology]\label{prop:etale-family}
For each commutative semiring \(R\) there are functors
\[
 \begin{aligned}
 \mathrm{PCatSH}_{\acute{e}t}:\mathrm{dSch}^{\mathrm{op}}
   &\longrightarrow
     \operatorname{Alg}(\operatorname{Pr}^{\mathrm L})_{\mathrm{CatSp}/},\\
 \mathrm{PCatDM}_{\acute{e}t}(-,R):\mathrm{dSch}^{\mathrm{op}}
   &\longrightarrow
     \operatorname{Alg}(\operatorname{Pr}^{\mathrm L})_{D(R)/}.
 \end{aligned}
\]
Change of topology gives natural transformations from
\(\mathrm{PCatSH}\) and \(\mathrm{PCatDM}(-,R)\) to these functors
in the indicated targets. Their components are monoidal
localizations. The first carries \(HR_S\) to \(HR_{S,\acute{e}t}\)
and the second is its induced functor on modules.
\end{proposition}

\begin{proof}
For \(f:S'\to S\) pull back the charts and their twists to
\(X\times_S S'\). Pullback preserves the finite matching diagrams,
covering families and split degeneracies. It therefore carries
\eqref{eq:etale-augmentation} to the corresponding augmentation
over \(S'\). Exterior product with a test has this same effect,
adding the pullback of its twist on each term. This verifies
both compatibility with the tensor product and stability of the
relations under arbitrary base change. The \v{C}ech nerve of a Nisnevich cover is an \'etale hypercover,
so \(L_{\acute{e}t}\) factors through \(L\). The functorial
localization construction of Theorem~\ref{thm:coherent-pullback}
now gives a natural symmetric monoidal localization
\(a_{S,\acute{e}t}:\mathcal G(S)\to\mathcal G_{\acute{e}t}(S)\).
Its base change equivalences are induced by the identifications on
the original tests for every string of base maps.

By definition \(a_{S,\acute{e}t}H^{\mathrm{geom}}_{S,R}=H^{\mathrm{geom}}_{S,R,\acute{e}t}\).
Proposition~\ref{prop:degree-base} gives the compatible equivalences
under pullback. The module construction of
Theorem~\ref{thm:motivic-pullback} thus identifies
\[
 \mathcal G_{\acute{e}t}(S,R)\simeq
 \mathcal G_{\acute{e}t}(S)\otimes_{\mathcal G(S)}\mathcal G(S,R).
\]
On the right the localization is presented by applying the free
module functor to the additional relations. Indeed, the forgetful
functor detects locality by the free-module adjunction, and the
right adjoint to change of topology endows a local object with its
action by restriction of scalars, as in Proposition~\ref{prop:induced}.
Tensoring both localizations with \(\mathrm{CatSp}\) gives the claimed
functors and transformations. This last step imposes the exterior
products of the relations with all \(G_{n,r}\), by the presentation
in Theorem~\ref{thm:compact}. The identification on categorical
modules follows by the free-module bar construction of
Theorem~\ref{thm:modules}, which commutes with the monoidal left
adjoints in question.
\end{proof}

\subsection{Normalization of finite \'etale transfers}

\begin{lemma}\label{lem:normalized-etale}
Let \(F\) be a presheaf of spaces on the small \'etale site of a
scheme. Suppose for each finite \'etale surjection \(p:V\to U\)
there is a retraction \(r_p:F(V)\to F(U)\) of \(p^*\), coherently
compatible with base change. Then \(F\) satisfies \v{C}ech descent
for all these surjections.
\end{lemma}

\begin{proof}
Write \(V_m=V^{\times_U(m+1)}\) for \(m\geq0\) and \(V_{-1}=U\).
Apply pullback along the projection \(V_m\times_U V\to V_m\)
and then its retraction to obtain an augmented cosimplicial
retraction
\[
 F(V_\bullet)\longrightarrow F(V_\bullet\times_U V)
          \longrightarrow F(V_\bullet).
\]
Every simplicial operator, including each degeneracy, gives a
Cartesian square on these projections. The middle diagram comes
from the split cover \(V\times_U V\to V\) with its diagonal section.
Its descent comparison is therefore an equivalence. The same is
true for the retract.
\end{proof}

\begin{theorem}[\'Etale hyperdescent]\label{thm:etale}
Suppose \(R\) is a commutative semiring equipped with a unital
map \(\mathbb Q_{\geq0}\to R\)
and \(S\) is qcqs of finite Krull dimension. For any
\(j_!A_{S,R}\)-module \(E\) satisfying Nisnevich descent on graphs
and any smooth test \((X,\alpha)\), the presheaf
\[
 (u:U\to X)\longmapsto E(U,u^*\alpha)
\]
on the small \'etale site of \(X\) is an \'etale hypersheaf.
Consequently the comparison functors
\[
 \mathcal G(S,R)\longrightarrow\mathcal G_{\acute{e}t}(S,R),
 \qquad
 \mathrm{PCatDM}(S,R)\longrightarrow\mathrm{PCatDM}_{\acute{e}t}(S,R)
\]
are equivalences, naturally on the full subcategory of
finite-dimensional qcqs schemes. For geometric modules with
\(n\)-truncated values for some fixed \(n\), the hypersheaf
assertion holds over any qcqs base.
\end{theorem}

\begin{proof}
Write \(F\) for the displayed presheaf, considered first as a
Nisnevich sheaf of spaces on the category of \'etale charts.
A finite \'etale surjection \(p:V\to U\) has its canonical framing
of the zero cotangent complex. Its positive rank function \(d_p\)
is invertible in \(A_{S,R}(U)\). Hence
\(r_p=d_p^{-1}\operatorname{tr}_p\) is a retraction of \(p^*\)
by Lemma~\ref{lem:degree}. More explicitly, on a chart
\(T\to U\) use the span \(T\leftarrow T\times_U V\to T\times_U V\)
with its canonical framing, followed by multiplication by the
restriction of \(d_p^{-1}\). Under any map of charts the support
and its framing are Cartesian pullbacks, and restriction commutes
with the scalar action. These formulas therefore give a retraction
in presheaves on the slice, coherently compatible with base change
in \(U\). In particular Lemma~\ref{lem:normalized-etale} applies.

For \(n\geq0\) put \(F_n=\tau_{\leq n}^{\mathrm{Nis}}F\), truncating
in Nisnevich sheaves of spaces. Restriction to a chart commutes
with truncation, since it is the inverse image to a slice topos.
For \(p:V\to U\) finite \'etale there is a natural equivalence
\[
 \tau_{\leq n}^{\mathrm{Nis}}p_*(F|_V)
      \simeq p_*\tau_{\leq n}^{\mathrm{Nis}}(F|_V).
\]
Indeed, over a henselian local Nisnevich point of \(U\) the finite
\'etale scheme splits into finitely many henselian local factors.
The stalk of the direct image is the product of the stalks on
these factors. Here we use the points given by henselizations at
scheme points of all the charts of the small site. To check the
formula, write \(T\) for such a henselian local scheme and descend
the idempotents of \(V\times_U T\) to a pointed Nisnevich
neighborhood. Pointed neighborhoods on the factors admit
sections over the henselian local factors, and finite presentation
descends all of these lifts simultaneously after a further refinement.
The open diagonal of an \'etale map gives agreement of any two
lifts through the same branch after refinement. Thus the stalk formula
uses filtered colimits and finite products, both commuting with space
truncation. Nisnevich stalks detect equivalences between truncated
sheaves. The comparison map itself is the canonical factorization
of \(p_*(F|_V)\to p_*\tau_{\leq n}^{\mathrm{Nis}}(F|_V)\) through
truncation, since the right adjoint \(p_*\) preserves truncated
objects by preservation of limits. It is consequently compatible
with restriction to charts, where \(p_*\) is computed by fiber
product with \(V\).

For \(p\) surjective the retractions give maps of Nisnevich sheaves
\[
 F|_U\longrightarrow p_*(F|_V)\xrightarrow{\ r_p\ } F|_U .
\]
Truncating this diagram gives the same coherent retractions for
\(F_n\). By Lemma~\ref{lem:normalized-etale} each \(F_n\) satisfies
finite \'etale descent. On affine charts this and Nisnevich descent
imply \'etale descent \cite[Remark~4.35]{clausen-mathew}, and
Zariski descent extends the assertion to all charts. Every
truncated \'etale sheaf is an \'etale hypersheaf. This proves the
assertion for truncated modules over arbitrary qcqs bases.

Assume now that \(S\) has finite Krull dimension. Then each test
and each qcqs \'etale chart \(U\) has finite Krull dimension.
Indeed, a chain of specializations maps to a chain in \(S\), and
each block with constant image has length bounded by the dimension
of its fiber. Finite presentation gives a common bound for the
fiber dimensions of any fixed chart. By
\cite[Theorem~3.18]{clausen-mathew} the small Nisnevich topos of
\(U\) has homotopy dimension at most \(d=\dim U\). In particular,
the fiber of \(F|_U\to F_n|_U\) over a given section of \(F_n\)
is \(n\)-connective, so for \(n\geq d\) its space of sections is
\((n-d)\)-connective. Indeed homotopy dimension gives a section,
and the object of paths between two sections is
\((n-1)\)-connective, giving the connectivity bound by induction.
Thus the connectivity of \(F(U)\to F_n(U)\) tends to infinity.
For each fixed \(m\), the tower on \(U\) is therefore eventually
constant after taking \(m\)-truncations, with stable value
\(\tau_{\leq m}F(U)\). By convergence of Postnikov towers of spaces
we have
\[
 \lim_n F_n(U)\simeq\lim_m\lim_n\tau_{\leq m}F_n(U)
        \simeq\lim_m\tau_{\leq m}F(U)\simeq F(U).
\]
Thus \(F\simeq\lim_n F_n\) in presheaves. The limit is
an \'etale hypersheaf since limits commute with the limits defining
hyperdescent.

Finally, testing an augmentation between free test modules against
\(E\) computes exactly the corresponding hyperdescent comparison.
Tensoring the augmentation by any free test module gives a product
hypercover with the additional pulled-back twist. Since free test
modules generate under colimits, this proves locality with all
tensor parameters. Conversely, \'etale hyperdescent implies
Nisnevich descent. Thus the two coefficient localizations agree.
Tensoring with \(\mathrm{CatSp}\) proves the stated equivalences.
\end{proof}

\begin{example}
The semiring map \(\mathbb Q_{\geq0}\to\mathbb B\) taking every
positive number to \(1\) makes the theorem applicable to Boolean
coefficients. In this case geometric modules have discrete values,
as we show in Section~\ref{sec:boolean}.
\end{example}

\subsection{Hyperdescent for categorical motives}

The transfer argument also gives descent for the categories themselves,
including after the localization that defines categorical motivic spectra.
Let \(D_!\) be any system of Definition~\ref{six:system}, with reflections
\(L_T:\mathrm{PCatSH}(T)\to D_!(T)\). For a commutative semiring \(R\) put
\[
 A_T=L_T(HR_T),\qquad
 \mathcal C_R(T)=\operatorname{LMod}_{A_T}\bigl(D_!(T)\bigr).
\]

\begin{theorem}[Hyperdescent after localization]\label{thm:localized-etale}
Suppose \(S\) is qcqs of finite Krull dimension and \(R\) admits a
unital semiring map \(\mathbb Q_{\geq0}\to R\). On the small
\'etale site of \(S\), the functor \(T\mapsto\mathcal C_R(T)\)
is a hypersheaf. In particular, for every \'etale hypercover
\(U_\bullet\to S\) the pullback functors induce a monoidal equivalence
\[
 \mathcal C_R(S)\xrightarrow{\ \simeq\ }
       \lim_{[n]\in\Delta}\mathcal C_R(U_n).
\]
Here a family of charts in a level of the hypercover is evaluated
by taking the product of the corresponding categories. Taking
\(D_!=\mathrm{CatSH}\) gives \'etale hyperdescent for
\(\mathrm{CatDM}(-,R)\), in particular for Boolean motives.
\end{theorem}

\begin{proof}
By Proposition~\ref{prop:degree-base} the algebras \(A_T\) are
preserved by pullback. Their central structures descend from those
of \(HR_T\). Indeed the interchange with \(L_T E\) is obtained by
applying \(L_T\) to the interchange with \(E\), and precomposition
with a localization is fully faithful on functor categories.
Applying this in each variable descends all the coherence diagrams.
The proofs of Propositions~\ref{prop:module-local}
and~\ref{prop:catdm-six} therefore apply with \(L_T\) in place of
\(L_T^0\). In particular the induced reflection on modules
preserves colimits and free modules. For an \'etale map \(p\) of
charts, \(p_\sharp\) on modules satisfies base change and the
projection formula, and takes the unit to the free module on the
image of the corresponding untwisted test. Finite disjoint unions
give products by Nisnevich descent.

\paragraph{Full faithfulness.}
Fix a chart \(T\) and a hypercover \(p_\bullet:V_\bullet\to T\)
as in Definition~\ref{def:etale-family}. Use the disjoint union at each
level. Theorem~\ref{thm:etale} applies over \(T\), which has finite
Krull dimension. Apply the module reflection to the equivalence
of free premotives given by \eqref{eq:etale-augmentation} at twist
zero on \(T\). This gives
\[
 \left|[n]\longmapsto (p_n)_\sharp\mathbf1_{V_n}\right|
       \xrightarrow{\ \simeq\ }\mathbf1_T
       \quad\text{in }\mathcal C_R(T).
\]
Tensoring with \(E\in\mathcal C_R(T)\) identifies the counit map
\[
 \left|[n]\longmapsto(p_n)_\sharp p_n^*E\right|
       \xrightarrow{\ \simeq\ }E
\]
by the projection formula. Mapping into \(F\in\mathcal C_R(T)\)
and using adjunction now gives
\[
 \operatorname{Map}_{\mathcal C_R(T)}(E,F)
    \simeq \lim_{[n]\in\Delta}
       \operatorname{Map}_{\mathcal C_R(V_n)}(p_n^*E,p_n^*F).
\]
The transition maps are restriction, since the arrows on the
realization are the mates of pullback along the simplicial operators.
This proves full faithfulness of the comparison. The same argument
applies to the \v{C}ech nerve of any \'etale covering family with finitely many members,
using hyperdescent of the free premotives for that nerve.

\paragraph{Effectivity.}
For the \v{C}ech nerve of such a family a compatible system \(E_n\)
descends to \(\left|[n]\mapsto(p_n)_\sharp E_n\right|\), with arrows
induced by the counits. Indeed, \(V_m\times_T V_n=V_{m+n+1}\) for
this nerve, so the two pullbacks of \(E_m,E_n\) to the product are
identified by the datum. Base change reduces the restriction of
the realization to \(V_m\) to the preceding counit equivalence for
\(E_m\) and the pulled-back cover. These identifications are
compatible with the simplicial operators as in the proof of
Theorem~\ref{thm:descent}. This proves \'etale sheaf descent.

To pass to hypercovers, work in a larger universe and take the
complete Segal nerve of this sheaf of categories. Its level \(r\)
is the sheaf of spaces
\[
       F_r(T)=\operatorname{Fun}([r],\mathcal C_R(T))^\simeq .
\]
For a chart \(T\) with representable sheaf \(yT\) and two sections
\(x,y\in F_r(T)\), consider the sheaf of paths over \(yT\)
\[
       P_{x,y}=yT\times_{F_r\times F_r}F_r,
\]
where the maps are \((x,y)\) and the diagonal. This sheaf is
hypercomplete. Indeed \(yT\) is discrete, so we can check the
hypercover comparison on each fiber over a map of charts \(V\to T\).
The fiber is the space of equivalences between the restricted
diagrams. Full faithfulness over \(V\) gives descent for this space,
since forming the functor category on \([r]\) preserves limits and
fully faithful functors. The split hypercovers used above suffice by
the density argument following Definition~\ref{def:etale-family}.

Write \(F_r^\wedge\) for the hypercompletion of \(F_r\).
Hypercompletion is left exact and fixes \(P_{x,y}\) and \(yT\).
Consequently the map \(F_r\to F_r^\wedge\) induces equivalences on
all path spaces on every chart. It is thus a monomorphism. The unit
of hypercompletion is also infinitely connective, hence an effective
epimorphism, so it is an equivalence
\cite[\S6.5.2 and Corollary~6.5.3.13]{htt-slices}.
All levels of the nerve are therefore hypercomplete. The complete
Segal nerve preserves limits and detects equivalences, which proves
effectivity for every hypercover. Lemma~\ref{lem:limits-target}
gives the assertion with the monoidal structure and scalar action.
\end{proof}

\begin{remark}[Rational scalars]\label{rem:etale-scalar}
The geometric transfers in \(HR_T\) matter. For example, take modules
in \(\mathrm{CatSH}(T)\) over the image of the scalar
\(H_{\mathrm{cat}}(\mathbb Q)\in\mathrm{CatSp}\) under the structural functor.
These categories fail even \v{C}ech descent for
\(\operatorname{Spec}\mathbb C\to\operatorname{Spec}\mathbb R\).
In fact the augmentation of the free scalar modules on the
untwisted tests of the \v{C}ech nerve becomes an equivalence after
pullback to \(\mathbb C\), since the cover then splits. Over
\(\mathbb R\) apply the realization through \(\mathrm{MS}\) to
\(\mathrm{SH}\) in Corollary~\ref{cor:stable-affine-line}, followed by real
realization \cite[\S10]{bachmann-real}. This composite preserves
colimits and takes an untwisted test to the suspension spectrum of
its real points with a disjoint basepoint. Its action on categorical
scalars is group completion followed by the spectral scalar action.
Every level of the nerve has empty real locus, so the augmentation
of underlying objects realizes to \(0\to H_{\mathrm{top}}(\mathbb Q)\) in spectra.
Thus pullback along this cover is not conservative.
\end{remark}

\section{Group completion and algebraic \texorpdfstring{\(K\)}{K}-theory}
\label{sec:group-perfect}

Direct sum gives a group completion of the space of connective perfect
complexes. To pass from this construction to algebraic \(K\)-theory
one has to account for exact sequences. We show that realization in
\(\mathrm{MS}(S)\) imposes the required relations on Waldhausen
flags. The key calculation uses a framed transfer along \(t^3=0\)
and the projective bundle formula for \(\mathbb P^1\).

\begin{definition}[Group completion for direct sum]\label{def:group-kgl}
The inclusion of vector bundles into connective perfect complexes
induces the top arrow below by Definition~\ref{def:periodic}.
Applying group completion gives the bottom arrow.
\[
 \begin{array}{ccc}
 \mathrm{Vect}_S &\xrightarrow{\ v_S\ }& \mathrm{EKGL}_S\\
 \downarrow &&\downarrow\\
 \mathrm{kgl}_S &\xrightarrow{\ g_S(v_S)\ }& \mathrm{KGL}_S
 \end{array}
\]
The vertical maps are the units of group completion. By
Proposition~\ref{prop:group-completion} the resulting algebras are
\[
 \begin{aligned}
 \mathrm{kgl}_S&=g_S(\mathrm{Vect}_S)
                  =\mathrm{Vect}_S\otimes\mathbb S,\\
 \mathrm{KGL}_S&=g_S(\mathrm{EKGL}_S)
                  =\mathrm{EKGL}_S\otimes\mathbb S
 \end{aligned}
 \qquad\text{in }\mathrm{PCatSH}(S)^{\mathrm{gp}}.
\]
Both group completions use direct sum. They impose
no additional relations from exact triangles. We also write \(T\)
for its image in \(\mathrm{PCatSH}(S)^{\mathrm{gp}}\).
\end{definition}

\begin{proposition}\label{prop:split-kgl}
In \(\mathrm{PCatSH}(S)^{\mathrm{gp}}\) there are equivalences
\[
 \mathrm{KGL}_S\simeq g_S(\mathrm{CatKGL}_S)
 \simeq g_S\bigl(\mathbb F\boxtimes
           J_+i^*\operatorname{Perf}^{\mathrm{cn}}_S\bigr)[b^{-1}].
\]
In particular \(T\otimes\mathrm{KGL}_S\simeq\mathrm{KGL}_S\).
On twisted tests \(\mathrm{KGL}_S\) is the Nisnevich sheafification
in spectra of the objectwise group completion for direct sum of
\(\operatorname{Perf}^{\leq0}(X)^\simeq\), independently of the twist.
\end{proposition}

\begin{proof}
The unit \(\mathbb F\to A\) becomes an equivalence under group
completion because spectra have all adjoints. The monoidal left
adjoint \(g_S\) preserves the telescope of
Proposition~\ref{prop:level-telescope} with coefficient \(\mathbb F\).
The module argument of Theorem~\ref{thm:periodic} then gives
its localization property. The last description follows from
Proposition~\ref{prop:group-completion}, or directly by the
adjunction with the objectwise infinite loop space functor on
Nisnevich sheaves of spectra.
\end{proof}

\subsection{Splitting flags after realization}

We will work on three categories of tests. On ordinary framed
tests consider the exact category of perfect complexes of
Tor-amplitude in \([-n,0]\) for a fixed \(n\geq0\). On all
twisted tests use the exact category of connective perfect
complexes, independently of the twist. On the full subcategory
of tests of nonnegative rank use its restriction.
Denote any one of these systems of exact categories by
\(\mathcal E\) and its core by \(\mathcal E^\simeq\).
The exact structure is inherited from the ambient stable
category, so a cofibration is a morphism whose cofiber lies
in the indicated interval. The intervals are extension closed.
Transfers are exact by Lemma~\ref{lem:bounded-push}.

Write \(F_m=(S_m\mathcal E)^\simeq\) for the groupoid of
Waldhausen flags of length \(m\), including all subquotients.
For any of the three categories of tests \(\mathcal T\) above,
write \(a_{\mathcal T}\) for its inclusion into all twisted tests.
Let \(L\) denote Nisnevich localization on additive presheaves of
spectra on all twisted tests. For additive presheaves \(E\) of
spectra and \(F\) of spaces on \(\mathcal T\), set
\[
 \mathcal R_{\mathcal T}(E)=
     \Gamma_S Q_S L (a_{\mathcal T})_! E,\qquad
 q_{\mathcal T}(F)=\mathcal R_{\mathcal T}(F^{\mathrm{gp}})
        \quad\text{in }\mathrm{MS}(S).
\]
Here \((a_{\mathcal T})_!\) is additive left Kan extension and
\(F^{\mathrm{gp}}\) is the connective spectrum of the objectwise
group completion. The functors \(Q_S\) and \(\Gamma_S\) are those of
Section~\ref{sec:thom-origin}. We omit \(\mathcal T\) when it is
clear from the argument.

Both realization functors preserve colimits and are strong symmetric
monoidal. Indeed, the biproducts of tests induce the additive monoid
structures, and group completion here is left adjoint to objectwise
\(\Omega^\infty\). It takes additive representables to spectral
representables. Left Kan extension carries these to the same tests
on the full category. The assertions about products thus follow
from Day convolution and the symmetric monoidality of the
localizations and the graph equivalence. In particular
\(q_{\mathcal T}\) sends a representable with twist zero to the
corresponding smooth motive. By Proposition~\ref{prop:group-completion}
and the induction adjunction, the value of \(q_{\mathcal T}(F)\)
is the realization under \(\Theta_S\) of the geometric induction of
\(F\) with coefficient \(\mathbb F\). For all three choices of tests,
Theorem~\ref{ms:excision} implies that \(q_{\mathcal T}\) takes the
elementary blowup square of the plane to a pushout in \(\mathrm{MS}(S)\).

\begin{lemma}[Splitting the last extension]\label{lem:split-flags}
For \(m\geq1\) let \(r:F_m\to F_{m-1}\times\mathcal E^\simeq\)
remember the shorter flag and the last quotient. Appending the
split extension gives a section \(s\). Then
\(q(sr)\simeq\mathrm{id}_{q F_m}\).
\end{lemma}

\begin{proof}
The data of a flag consist of a shorter flag ending in \(U\),
a quotient \(V\) and a connecting map \(\delta:V\to U[1]\).
The last term is the fiber of \(\delta\), and the extension
condition for all subquotients follows from extension closure.
Let \(T_v\) replace \(\delta\) by \(v\delta\). Thus
\(T_1=\mathrm{id}\) and \(T_0=sr\). Over an independent factor
\(\mathbb P^1\) with coordinates \([a:b]\), keep the shorter
flag and use
\[
 V\otimes\mathcal O(-1)\xrightarrow{\ b\ }V
                   \xrightarrow{\ \delta\ }U[1].
\]
At \((X,\alpha)\) this gives a flag on
\((\mathbb P^1\times X,\operatorname{pr}_X^*\alpha)\), with quotient
and shorter flag in the prescribed interval. Pullback, tensoring by
a line on the other factor and taking a fiber all commute with
transfers in the flag variable, by Proposition~\ref{prop:perf-transfer}
and exactness. Thus we have a natural transformation from \(F_m\)
to \(F_m((\mathbb P^1,0)\otimes-)\). By Day adjunction this
gives a map from the representable of \((\mathbb P^1,0)\) tensored
with \(F_m\) to \(F_m\). On the chart \(a\ne0\) the map is \(T_v\) for \(v=b/a\).

Write \(Y=\operatorname{Bl}_0\mathbb A^2\) with plane coordinates
\(x,y\) and direction \([a:b]\), so \(xb=ya\). The two maps
\[
 Y\rightrightarrows\mathbb P^1,\qquad
 [a:b],\quad [a:b-xa]
\]
agree on the exceptional divisor. After applying \(q\), subtract
the operations pulled back along these maps. The difference has
a specified nullhomotopy on the divisor. With zero on the center,
the pushout in \(\mathrm{MS}(S)\) tensored with \(q F_m\) gives
a map from the motive of the plane tensored with \(q F_m\) to
\(q F_m\) inducing this difference. Its pullback to \(a\ne0\) is \(T_v-T_{v-x}\).

Let \(p:W=\operatorname{Spec}_S(\mathcal O_S[t]/(t^3))\to S\).
Use the finite syntomic framing from \(t,t^3\) for both spans
\(S\leftarrow W\to Y\) with labels
\[
 (x,v)=(t^2,0),\qquad (x,v)=(t^2,t).
\]
Their composites into the plane agree, since \(y=xv\) and
\(t^3=0\). Evaluating the descended difference gives in the
homotopy category
\begin{equation}\label{eq:flag-cubic}
 p_*T_0-p_*T_{-t^2}=p_*T_t-p_*T_{t-t^2}.
\end{equation}
Here \(p_*T_w\) pulls the flag on \(X\) to \(W\times_S X\),
performs \(T_w\) there and takes direct image to \(X\).
This description follows by evaluating the operation on the
span tensored with the identity of the flag variable. In
particular \(W\) occurs only as the support of a correspondence.

The right side is zero because \(1-t\) is a unit and multiplication
by it on the quotient identifies the two flags. In the basis
\(1,t,t^2\), multiplication by \(-t^2\) takes the first basis
vector to minus the third and the others to zero. Permuting
the copies of the entire earlier flag and changing sign on the
quotient gives the connecting matrix
\(\operatorname{diag}(\delta,0,0)\). These identifications are
natural in the flag and compatible with the transfers. Direct sum
of flags induces addition of maps. Thus \eqref{eq:flag-cubic}
gives \(3T_0=T_1+2T_0\), proving the result by cancellation in
the stable category.
\end{proof}

\begin{proposition}\label{prop:class-map}
For each of the systems of exact categories above, the class map
induces an equivalence in \(\mathrm{MS}(S)\)
\[
 q_{\mathcal T}(\mathcal E^\simeq)
       \xrightarrow{\ \simeq\ }
 \mathcal R_{\mathcal T}\bigl(K^{\mathrm{cn}}(\mathcal E)\bigr),
\]
where \(K^{\mathrm{cn}}\) denotes connective algebraic \(K\)-theory.
In each case inclusion into all perfect complexes induces an
equivalence of connective \(K\)-theories after Nisnevich localization.
\end{proposition}

\begin{proof}
The class map is defined before localization by sending an object
to its one-step Waldhausen flag, hence to a loop in the realization
of \(F_\bullet\). This operation preserves direct sums, so it factors
through the connective group completion. To check that it becomes
an equivalence, observe that the split-flag maps \((\mathcal E^\simeq)^m\to F_m\) become
equivalences under \(q\) by induction, using
Lemma~\ref{lem:split-flags} and \(rs\simeq\mathrm{id}\).
For the simplicial structure, a tuple
\((E_1,\ldots,E_m)\) has subquotient
\(\bigoplus_{i<k\leq j}E_k\) in position \((i,j)\).
Subdivision and deletion of intervals are the canonical sum
and projection maps, so these inclusions define a simplicial
map from the bar construction for direct sum to \(F_\bullet\).
No compatibility between the chosen paths in
Lemma~\ref{lem:split-flags} for different values of \(m\) is
needed for this degreewise equivalence. Realizing, we obtain
\[
 \Sigma q(\mathcal E^\simeq)\simeq q|F_\bullet|
\]
because \(q\) preserves finite biproducts and colimits.
The realization \(|F_\bullet|\) taken before localization is
connected on each test, since \(F_0\) is contractible.
Consequently its direct sum monoid is already grouplike and the
corresponding connective spectrum is
\(\Sigma K^{\mathrm{cn}}(\mathcal E)\) by the Waldhausen
construction. The displayed equivalence is induced by split
flags, so its desuspension is the class map. This proves the first
assertion.

For the second assertion work over an affine \(\operatorname{Spec}B\).
An object of \(\operatorname{Perf}^{[-n,0]}(B)\) is a connective
perfect \(B\)-module with \((-n)\)-connective dual in homological
indexing. It admits a resolution by finite projectives of length
at most \(n\) by Lemma~\ref{lem:amplitude-resolution}.
Successive inclusions from the category of finite projectives
into these exact categories induce equivalences
on connective \(K\)-theory by the bounded resolution theorem
\cite[Lecture~19, Proposition~13, and Lecture~20, Proposition~1]{lurie-k}.
Taking the union over \(n\) gives the comparison with connective
perfect complexes. Finally every perfect complex becomes connective
after a shift. Under identification of consecutive translates
of the connective subcategory, the transition acts by suspension,
which is minus the identity on \(K\)-theory by additivity.
The filtered union thus gives the comparison with all perfect
complexes. This is the equivalence induced by the inclusion.
The calculation is Nisnevich local by Lemma~\ref{lem:basis}.
The inclusion is compatible with the derived transfers on each
of the three test categories.
\end{proof}

\subsection{Realization of the Bott presentation}

Let \(K^{\mathrm{cn}}_{\mathrm{all},S}\) be the presheaf of spectra
with value \(K^{\mathrm{cn}}(X)\) on every twist of \(X\) and with
transfers induced by \(Rf_*Lg^*\). We use \(i_!\) also for the
additive left Kan extension of presheaves of spectra from tests
of nonnegative rank.

\begin{theorem}\label{thm:group}
Write \(\mathcal R=\Gamma_S Q_S L\) on additive spectral presheaves
on all twisted tests. The class maps give natural equivalences in
\(\mathrm{MS}(S)\)
\[
\begin{aligned}
 \Theta_S\bigl(\mathbb F\boxtimes J(\operatorname{Perf}^{[-n,0]}(-)^{\simeq})\bigr)
     &\simeq\Theta_S(\mathrm{kgl}_S) \qquad(n\geq0),\\
 \Theta_S(\mathrm{KGL}_S)
     &\simeq \mathcal R K^{\mathrm{cn}}_{\mathrm{all},S},\\
 \Theta_S\bigl(\mathbb F\boxtimes J_+i^*\operatorname{Perf}^{\mathrm{cn}}_S\bigr)
     &\simeq \mathcal R i_!i^* K^{\mathrm{cn}}_{\mathrm{all},S}.
\end{aligned}
\]
Inclusion of vector bundles induces the inverse of the first
equivalence and is linear over \(\Theta_S(\mathrm{kgl}_S)\).
For the image of the Bott class \(b\) there is an equivalence
of commutative algebras
\[
 \Theta_S(\mathrm{KGL}_S)\simeq
   (\mathcal R i_!i^* K^{\mathrm{cn}}_{\mathrm{all},S})[b^{-1}].
\]
\end{theorem}

\begin{proof}
Apply Proposition~\ref{prop:class-map} on the three test categories.
Extension from ordinary framed tests and extension from nonnegative ranks
commute with group completion, since the left adjoints agree on
representables and preserve colimits. A Nisnevich equivalence on
either subcategory remains an equivalence after extension and
localization, by adjunction against restriction of Nisnevich
sheaves. On ordinary framed tests the inclusions of vector bundles
and of complexes of amplitude \([-n,0]\) into all perfect
complexes both induce equivalences on connective \(K\)-theory
after sheafification. The resulting comparison respects exterior
tensoring with vector bundles by the projection formula.
On all twists and on nonnegative ranks the comparisons are
multiplicative. Indeed the external tensor pairings on perfect
complexes are exact in each variable and their class maps commute
with the pairings on \(K\)-theory, as seen by taking split flags
in each variable of the iterated Waldhausen construction.

Finally apply the monoidal realization to the telescope in
Proposition~\ref{prop:split-kgl}. It preserves the colimit and
the right module action. The argument of Theorem~\ref{thm:periodic}
therefore gives the algebra localization in \(\mathrm{MS}(S)\).
\end{proof}

\subsection{The Bott class on the projective line}
\label{sec:kgl-origin}

Write \(K^{\mathrm{nc}}\) for nonconnective algebraic \(K\)-theory
and \(R=K^{\mathrm{cn}}_{\mathrm{all},S}\) for the connective
algebra of Theorem~\ref{thm:group}. Transporting the equivalence
for \(\Theta_S(\mathrm{KGL}_S)\) along the inverse \(\Phi_S\) of \(\Gamma_S\)
gives \(Q_S\mathrm{KGL}_S\simeq Q_S LR\). Let
\(\mathcal K^{\mathrm{nc}}_S(X,\alpha)=K^{\mathrm{nc}}(X)\) in all twists, with the same
derived pullback and direct image operations. Both are additive
presheaves of spectra on the twisted category. Indeed apply the
lax symmetric monoidal algebraic \(K\)-theory functors
\cite[Proposition~5.9]{k-mult} to Proposition~\ref{prop:perf-transfer}.
The comparison \(R\to\mathcal K^{\mathrm{nc}}_S\) is the connective
cover map on each test. It is multiplicative, using the
connective cover of the nonconnective algebra as the model for \(R\).
The operations on connective covers agree with the operations on
connective \(K\)-theory by restriction to the exact pairings on
perfect complexes.

To distinguish the two localizations, let \(h_{\operatorname{Sp}}\)
denote the additive spectral Yoneda functor before imposing graph
relations. Put
\[
 T_0=h_{\operatorname{Sp}}(S,1),\qquad
 P_0^{\mathrm{red}}=\operatorname{cofib}
 \bigl(h_{\operatorname{Sp}}(S,0)\xrightarrow{\infty}
 h_{\operatorname{Sp}}(\mathbb P^1_S,0)\bigr).
\]
The framed origin gives \(e_0:P_0^{\mathrm{red}}\to T_0\)
before localization, with \(Le_0=e\). We use \(Q_S\) only after
applying \(L\).

\begin{theorem}\label{thm:kgl-origin}
The canonical comparison induces an equivalence
\[
 Q_S\mathrm{KGL}_S\simeq \mathcal K^{\mathrm{nc}}_S
 \quad\text{in }\mathrm{PCatSH}(S)^{\mathrm{gp}}[e^{-1}].
\]
The spectrum \(\Gamma_S Q_S\mathrm{KGL}_S\) in \(\mathrm{MS}(S)\)
represents nonconnective \(K\)-theory with bonding class
\(1-[\mathcal O(-1)]\).
\end{theorem}

\begin{proof}
The line \(\mathcal O_S\) on the test \((S,1)\) gives a homogeneous
unit \(t:T_0\to R\), with inverse the line at twist \(-1\).
The reduced class \(t\circ e_0\) is
\[
 \beta=[\mathcal O]-[\mathcal O(-1)] .
\]
Indeed, the defining transfer pushes the structure sheaf of the origin
to \(\mathbb P^1\). Its resolution
\(\mathcal O(-1)\to\mathcal O\) is invertible at infinity.
This checks both the sign and the chosen basepoint. Multiplication on \(LR\) by \(L\beta\) is therefore the
composite of \(e\otimes LR\) with the equivalence given by \(Lt\).
Applying \(Q_S\) inverts the first map. Tensoring over \(Q_SLR\)
shows that the action is invertible on every \(Q_SLR\)-module.

Nonconnective \(K\)-theory satisfies Nisnevich descent. By \cite[Theorem~A and Corollary~3.6]{khan-slices} the two components
\[
 K^{\mathrm{nc}}(X)\oplus K^{\mathrm{nc}}(X)
   \longrightarrow K^{\mathrm{nc}}(X\times\mathbb P^1),
 \qquad (u,v)\longmapsto\pi^*u+\beta\,\pi^*v
\]
give an equivalence. The reduced summand is exactly the action of
the origin from twist \(a+1\) to twist \(a\) for every \(a\).
More explicitly, applying the mapping spectrum into
\(\mathcal K^{\mathrm{nc}}_S\) to the tensor of \(e\) with
\(g_S\Pi_S(X,a)\) gives multiplication by \(\beta\) into the
fiber of restriction to infinity. This is an equivalence by the
displayed decomposition. These tests and their spectral shifts
generate the grouplike category by
Proposition~\ref{prop:group-completion}. Hence
\(\mathcal K^{\mathrm{nc}}_S\) is already \(e\)-local.
By the graph adjunction, for \(n\geq0\) the \(n\)-th level of
\(\Gamma_S\mathcal K^{\mathrm{nc}}_S\) at \(X\) is
\[
 \operatorname{map}\bigl(Q_S(T^{-n}\otimes g_S\Pi_S(X)),
                          \mathcal K^{\mathrm{nc}}_S\bigr)
 \simeq\mathcal K^{\mathrm{nc}}_S(X,-n)
 = K^{\mathrm{nc}}(X),
\]
where \(\operatorname{map}\) denotes the ordinary mapping spectrum
in the localized stable category. The bonding maps are adjoint
to multiplication by \(\beta\). This identifies
\(\Gamma_S\mathcal K^{\mathrm{nc}}_S\) with nonconnective \(\mathrm{KGL}\), including its
bonding maps \cite[\S5.3.2]{annala-iwasa}, \cite[Proposition~8.10]{ahi}.

\emph{Negative layers.}
In additive spectral presheaves before either localization set
\[
 C=\operatorname{cofib}(R\to \mathcal K^{\mathrm{nc}}_S)
   \simeq\tau_{<0}\mathcal K^{\mathrm{nc}}_S,\qquad
 C_m=\tau_{\geq-m}C\quad (m\geq1).
\]
These are modules over the connective algebra \(R\). Indeed the
objectwise connective part is generated under colimits by additive
spectral representables, by the connective version of the free
additive presheaf construction. Day tensor sends a pair of these
representables to the one indexed by their product. It therefore
adds lower connectivity bounds by shifting and passing to colimits.
Thus the \(R\)-action restricts to every lower connective cover by
the universal property of truncation, also for iterated actions.
We show that after Nisnevich localization the \(m\)-th power of
the Bott class annihilates \(C_m\).

Let \(I\) be the fiber of
\(R\to H_{\mathrm{top}}(\operatorname{LC}(-,\mathbb Z))\), the rank homomorphism.
The target here is the ordinary Eilenberg--Mac Lane spectrum
of locally constant integers in \emph{every} twist. Its transfers
are degree transfers in virtual dimension zero and zero in strictly
negative virtual dimension. This rule is compatible with composition
by Lemma~\ref{lem:rank}. The rank map respects all transfers.
Indeed, in virtual dimension zero the
finite map is finite syntomic, so its action is weighted by the
finite locally free ranks. In strictly negative dimension each local
contribution to Euler rank is zero. Over an algebraically closed
geometric point choose \(d\) independent linear combinations of the
defining equations in a smooth \(d\)-fold that form parameters at the
isolated support point. The resulting complete intersection has
finite length. There remains at least one Koszul factor, of Euler
characteristic zero. Tensoring with a perfect label preserves this
vanishing by additivity on the local support.

The map \(\tau_{\geq1}R\to I\) becomes an equivalence Nisnevich
locally. Locally constant integer ranks are realized by virtual free
bundles, and the kernel on \(K_0\) vanishes locally by local
triviality. This Nisnevich check on graphs suffices for the transfer
localization, by the finite support lifting argument of Lemma~\ref{lem:basis}.

Ranks preserve the exterior tensor products and the unit.
Since \(R\) is connective and the target is discrete, the
multiplicative rank homomorphism on \(\pi_0\) gives a map of
algebras, so \(I\) is an \(R\)-module. The composite of \(\beta\)
with rank is canonically zero. Indeed the pointed mapping space
out of \(P_0^{\mathrm{red}}\) into the rank presheaf is the fiber
of restriction of locally constant functions at infinity. That
restriction is an isomorphism. By free-module adjunction the
multiplication \(P_0^{\mathrm{red}}\otimes R\to R\) by \(\beta\)
therefore factors through \(I\) as an \(R\)-module map.
Consequently its \(m\)-fold action on \(C_m\) factors through
\(I^{\otimes_R m}\otimes_R C_m\).
Before localization the map
\[
  (\tau_{\geq1}R)^{\otimes_R m}\otimes_R C_m\longrightarrow C_m
\]
is null. Its source is connective by the bar construction over
connective \(R\), while the target lies in degrees \(\leq -1\).
Since \(L\) is monoidal and preserves the relative tensor
bar constructions, the preceding Nisnevich comparison replaces
the positive cover in this formula by \(I\) after applying \(L\).
Thus \((L\beta)^m\) acts by zero on \(LC_m\).

After applying \(Q_S\), this same action is invertible by the origin computation.
It follows that \(Q_SLC_m=0\). Taking the filtered colimit over
\(m\) gives \(Q_SLC=0\), proving
\[
 Q_S\mathrm{KGL}_S
           \simeq Q_SLR\xrightarrow{\ \simeq\ }\mathcal K^{\mathrm{nc}}_S.
\]
\end{proof}

\subsection{A criterion for a fixed coefficient}\label{loc:criterion}

The iteration also yields a characterization without an
assumption on supports. It is useful when the target admits
additive inverses. Denote by \(h_X(W,\xi)\) the geometric
representable after Nisnevich sheafification. For a geometric
sheaf of spectra use its suspension spectrum, with the same
notation, and spectral mapping objects.

\begin{proposition}\label{prop:single-square-locality}
Let \(F\) be a geometric sheaf over \(S\). It is local for the
geometric factor of \(\mathrm{CatSH}(S)\) if and only if the following
test holds. Take a smooth affine \(U\) over \(S\), a commutative
square of affines
\[
 \begin{array}{ccc}
 Y &\xrightarrow{h}& V=\mathbb A^m_U\\
 {\scriptstyle q}\downarrow &&\downarrow{\scriptstyle p}\\
 X &\xrightarrow{f}& U
 \end{array}
\]
with \(h,f\) finite and \(q\) smooth, and let \(F'\) be any
integer Tate translate of \(F|_U\). For every smooth affine
\(W/Y\) and \(\gamma\in K(W)\) require that
\[
\begin{aligned}
 &\operatorname{Map}_U
 \bigl(f_*h_X(W,\gamma-[\Omega_q]|_W),F'\bigr)\\
 &\hspace{20mm}\longrightarrow
 \operatorname{Map}_V\bigl(h_*h_Y(W,\gamma),
                p^*F'\otimes\operatorname{Th}_V([\Omega_p])\bigr)
\end{aligned}
\]
be invertible. The arrow is induced by \eqref{six:chi} and
adjunction. For a grouplike premotivic categorical spectrum \(F\)
the same criterion, computed in spectral sheaves with mapping
spectra, is equivalent to locality in \(\mathrm{CatSH}(S)\).
\end{proposition}
\begin{proof}
A local object stays local under smooth restriction, by the
compatibility for smooth pushforward. It stays local under
tensoring with an invertible twist. Since the reflection inverts
the square comparison by Proposition~\ref{six:all}, the condition
is necessary. Conversely the displayed arrows test the square
comparison on a generating family of its input category.
Indeed affine twisted tests suffice by descent, and the two
sources before taking maps preserve colimits. We therefore have
the conclusion of Proposition~\ref{loc:comparison} for every
input, at each smooth restriction of the target and every
integer translate. These are precisely the hypotheses used by
the iteration of Section~\ref{loc:iterate}. This proves
sufficiency, including the tests after arbitrary changes of base
and finite direct images.

For the last assertion, the spectral version of this argument uses
suspensions and desuspensions of the same generating family.
Mapping into a grouplike target first applies group completion to
the source. By Proposition~\ref{prop:group-completion} the
group completions of the generating arrows with their categorical
coefficients are the corresponding spectral arrows with spectral
coefficients. The sphere and all its shifts suffice, because they
generate spectra under colimits. These shifts are tested together
by the mapping spectra in the statement.
\end{proof}

In particular, for the direct sum spectrum \(\mathrm{KGL}_S\)
in Proposition~\ref{prop:split-kgl}, the smooth restrictions
are the same construction over \(U\) and \(V\). This follows
by restriction to the small Nisnevich covers of each test, since
a test smooth over a smooth base is smooth over \(S\). Its
integer translates are equivalent by periodicity. Thus the
criterion for this spectrum only compares transformations
into the sheaf of direct sum group completions on the two
affine bases \(U\) and \(V\). It requires no change of base
assertion for \(\mathrm{KGL}\) along \(f\) or \(h\).

\subsection{Graph transfers and locality in finite dimension}\label{sec:graph-locality}

A finite bound on a presentation permits integration by composition
of spans. After group completion, vanishing on the complementary open
can result from cancellation. The next argument uses the additional
identities supplied by naturality for transfers along graphs.

\begin{theorem}[Locality for induction from framed tests]\label{thm:graph-locality}
Suppose that \(S\) is a qcqs derived scheme of finite Krull dimension.
Let \(N\) be an additive presheaf of spaces on ordinary framed tests
over \(S\), and \(C\) a categorical spectrum. Then
\[
                      F=C\boxtimes JN
\]
is local for \(\mathrm{CatSH}(S)\). Here \(J\) includes Nisnevich
sheafification after induction to twisted tests. More generally,
for \(X\) smooth over \(S\) and any virtual twist \(\alpha\),
\(C\boxtimes (JN\otimes m(X,\alpha))\) is local.
\end{theorem}

\begin{corollary}\label{cor:graph-named}
For such an \(S\) and every commutative semiring \(R\), the
following objects are local.
\[
 \mathrm{kgl}_S,\qquad \mathrm{MGL}_S,\qquad
 HR_S,\qquad M_R^{\mathrm{pre}}(X,\alpha),\qquad g_S\Pi_S(X,\alpha).
\]
In particular \(\mathbb S\) is local and the unit
\(\mathrm{MGL}_S\to i_SL_S^0(\mathrm{MGL}_S)\) is an equivalence.
\end{corollary}
\begin{proof}
In Theorem~\ref{thm:graph-locality} use the pairs
\[
 (C,N)=(\mathbb S,\operatorname{Vect}^{\simeq}),\quad(\mathbb S,\operatorname{FSyn}),
              \quad(\mathbb F,A_{S,R}),
\]
respectively, by Definitions~\ref{def:periodic}, \ref{def:group-kgl},
\ref{def:fsyn}, \ref{def:catmgl} and~\ref{def:motives}.
For \(HR_S\) we retain the categorical unit as coefficient. The
same argument gives \(A\boxtimes H^{\mathrm{geom}}_{S,R}\) and \(g_S(HR_S)\)
by taking \(C=A\) and \(C=\mathbb S\), respectively.
Keeping the additional factor \(m(X,\alpha)\) in the third case
gives the free module. For \(g_S\Pi_S(X,\alpha)\) take
\(C=\mathbb S\) and \(N\) the ordinary framed unit, so that \(JN=m(S)\).
In particular \((X,\alpha)=(S,0)\) gives the sphere.
\end{proof}

\paragraph{Bounded presentations.}
The proof of Theorem~\ref{thm:graph-locality} compares two limits,
one with the prescribed bound and one without it. The comparison
lifts an entire coherent family, including all the identities for
graph transfers. We first describe the two presentations.

Work over an affine chart, with the extension to derived affine inputs
used in Section~\ref{loc:finite}. Before sheafification, write
\[
 H(T,\alpha)=\underset{(Y,c)\in\int N}{\operatorname{colim}}
                   h(Y,0)(T,\alpha).
\]
Here \(h\) is twisted additive Yoneda. The category of elements of \(N\)
has finite coproducts, hence is sifted. For the additional factor \(m(X,\alpha_0)\), Day convolution
replaces each label \((Y,0)\) by
\((Y\times_S X,\operatorname{pr}_X^*\alpha_0)\).
Every transition is the product of the old span with the identity
of \(X\). Thus its finite leg is still finite syntomic, and all
operations below retain the extra label and its framing path. For a closed bound \(K\) cut out locally by
finitely many equations on \(T\), define \(H_K\) by retaining at each label only spans
\(T\leftarrow D\to Y\) whose image in \(T\) is contained in \(K\),
then taking the colimit. This construction is functorial because
postcomposition can only shrink the image. We use the \emph{map}
\(H_K\to H\), without assuming that it is an inclusion after taking
colimits.

Apply the action \(M\mapsto M\odot C\) of commutative monoids in
spaces on categorical spectra, and then Nisnevich sheafification.
This gives \(F_K\to F\) on the small site of \(T\), using the pulled
back bound on every chart. The formula for \(F\) follows from additive
Yoneda and sifted colimits as in Section~\ref{sec:thom}. We may evaluate these
objects on each compact detecting cell \(G\) of Theorem~\ref{thm:compact}. This
yields sheaves of commutative monoids in spaces. Evaluation preserves
limits and filtered colimits, in particular stalks, and sheafification
is computed on compact probes as in Section~\ref{sec:thom}.

\begin{lemma}[Separation of connected components]\label{lem:graph-pieces}
At a henselian local input, \(F_K\to F\) is the inclusion of a
biproduct summand. The other summand uses the connected components
whose images are not contained in \(K\).
\end{lemma}
\begin{proof}
The truncation of a finite apex over a henselian local ring is a
finite disjoint union of local schemes. The decomposition lifts
uniquely to the derived apex and splits all labels and framing paths.
At each representable one can separate the components into the two
specified groups. Disjoint union gives the inverse to this separation.

Each transition acts on the old apex by base change of the
finite syntomic leg of an ordinary framed span. Each connected
component of the new apex maps onto its old connected component.
Indeed the restriction is finite locally free and its positive rank locus
is nonempty and clopen in that component. Thus every surviving
component has exactly the old image. An old component can disappear
altogether. This also commutes with separation. These decompositions
are canonical under equivalences and compositions of spans. Passing
to the colimit and acting by \(C\) preserve biproducts. Finally,
stalks are computed before sheafification, by finite presentation of
the spans and continuity of the framing spaces as in
Sections~\ref{sec:variation} and~\ref{six:foundations}. Indeed,
the idempotents separating the finitely many factors descend
to a common neighborhood. Containment in the bound is witnessed
by nilpotence of its finitely many equations on the selected
factors. The corresponding powers vanish already on a neighborhood.
\end{proof}
This proof uses \emph{all} labels, including zero labels. It explains
why no conicality hypothesis is needed. The complementary pieces need
not be disjoint from \(K\), and the projections need not commute with
arbitrary changes of the henselian input.

\paragraph{Integration with a fixed bound.}
Let \(T=\mathbb A^m_U\), with projection \(r\), and suppose that
\(K\subset T\) is cut out by finitely many equations and is finite
over \(U\). With pullbacks of twists understood, we have
\begin{equation}\label{eq:graph-integral}
   \int_{T/U}\colon F_K(T,\alpha-[\Omega_r])\longrightarrow F(U,\alpha).
\end{equation}
At each label compose the finite leg with \(r\). The composite is
quasi-smooth by cotangent transitivity. Powers of separate monics
in the coordinates vanish on the truncation of the apex, which
proves finiteness. This operation commutes with postcomposition in
the label, disjoint union and enlarging the bound. It therefore
passes to the indicated colimit and to the action by \(C\).

For clarity, sheafification in \eqref{eq:graph-integral} uses the fixed-bound argument of
Section~\ref{loc:finite}. A span bounded by \(K\) lifts uniquely up to contractible
choice through an \'etale neighborhood inducing an isomorphism over
\(K\). This follows by nilpotence of the equations on the truncation
of the apex and \'etale lifting. Consequently the bounded presheaf
on the small site comes by direct image from \(K\). Both \(K\to T\)
and \(K\to U\) are finite. Restriction along each commutes with
sheafification on additive presheaves, by the splitting of finite
schemes over a henselian local input. The same calculation applies
on compact probes. Thus \eqref{eq:graph-integral} descends. It commutes with graph changes
of \(U\) and finite quasi-smooth transfers in \(U\). Integration after
a finite map of relative affine spaces equals integration before it,
using the difference of the two cotangent twists. In particular it
cancels a section transfer.

\paragraph{The auxiliary coordinates.}
Fix equations \(P:T\to\mathbb A^l\) cutting out \(K\). For a finite
index set \(I\) take \(T_I=T\times(\mathbb A^l)^I\) and use the
input twist on \(T\) minus the relative cotangent class of \(T_I/T\).
On the small Nisnevich site of \(T\), let \(C_I\) be the inverse image
along the zero section of the sheaf on \(T_I\) obtained by evaluating
\(F\) on \(G\). Define \(B_I\) similarly using the bound
\(K\times(\mathbb A^l)^I\). There is \emph{no} support constraint on
the auxiliary coordinates. Write \(Q_I\) for the cofiber of
\(B_I\to C_I\) in sheaves of commutative monoids in spaces.

In each new direction use the parallel pair of transfers
\[
             C_I\ \substack{\xrightarrow{\ \Gamma_0\ }\\[-2pt]
                             \xrightarrow[\ \Gamma_P\ ]{}}
             \ C_{I\cup\{j\}}
\]
inserting the indicated graph in block \(j\), and similarly for
\(B,Q\). A representative on an \'etale neighborhood of the old
zero section gives the new representative by taking its product
with the new affine space and transferring along the graph. This
defines the maps on germs. Independent insertions commute with the
coherences from cotangent transitivity. Retaining the cotangent
classes of the actual indexed factors keeps their permutation paths.

\paragraph{Comparison of the two limits.}
Let \(D_n(C)\) be the limit over the product of \(n\) copies of the
category with two objects and two parallel arrows. Its vertices use
the subsets of the first \(n\) blocks as above. Restriction to the
initial vertex in the last factor gives \(D_{n+1}(C)\to D_n(C)\).
Thus each finite stage is an iterated homotopy equalizer, so it works for categorical coefficients without
subtraction. Write \(D_\infty(C)=\lim_n D_n(C)\), and likewise for
\(B,Q\). Equivalently the infinite diagram uses tuples in which
only finitely many coordinates are noninitial, with the projections
to every finite subdiagram. All limits here are homotopy limits.

\begin{lemma}[Comparison on all auxiliary coordinates]\label{lem:graph-limit}
If \(T\) has finite Krull dimension, the map
\(D_\infty(B)\to D_\infty(C)\) is an equivalence.
\end{lemma}
\begin{proof}
On each stalk the pair \(B_I\to C_I\to Q_I\) is a split summand
inclusion followed by projection to its complement by Lemma~\ref{lem:graph-pieces}.
Stalks commute with the cofiber in commutative monoids and with
finite limits. Thus this is a fiber sequence of sheaves, by
Clausen--Mathew \cite[Corollary~3.27]{clausen-mathew}. It suffices to show
\(D_\infty(Q)=0\).

Fix a henselian stalk on \(T\). The germ at vertex \(I\) is computed
at the henselian local ring of the origin in the blocks indexed by
\(I\), over that stalk. Define \(r_j\) on the new vertex by selecting
the connected components supported on \(y_j=0\), then integrating
out \(y_j\). For this step use the fixed-bound neighborhood invariance
above over the old henselian ring. The new ring is the
henselization along the zero section over that ring, since the
quotient is henselian local. The selector of Lemma~\ref{lem:graph-pieces} thus gives a
map on the whole stalk, including all higher homotopies.

It preserves the old bound and descends to \(Q\). On \(Q\) one has
\[
                   r_j\Gamma_0=\mathrm{id},\qquad r_j\Gamma_P=0.
\]
Indeed, on a graph of \(P\) the selected components already project
into \(K\). If \(P\) misses zero at the closed point the graph is
absent from the germ. Otherwise graph insertion identifies each
component with its graph and preserves all conditions on the other
blocks. Selection and integration therefore commute with the earlier
arrows, including their compositions. The two identities hold as
maps of the earlier diagrams. To see this for a string of insertions,
the selected components on its total graph are precisely the graphs
of the selected components before insertion. Forgetting \(y_j\)
and retaining the other graph coordinates gives the same finite
leg in either order, with the same cotangent filtration. Applying \(r_j\) to the equalizer
homotopy makes \(D_{n+1}(Q)\to D_n(Q)\) null at the stalk.

For the passage to sections, the towers of sheaves of components
have zero transition maps. Their limit is zero. We may thus replace
each term by the fiber over zero of its map to its sheaf of components.
These connected commutative monoids are grouplike and correspond to
connective sheaves of spectra. Write \(E_n\) for the resulting spectral tower. On a qcqs
chart \(W\) of dimension \(d\), the Nisnevich descent spectral sequence
\[
 H^a_{\mathrm{Nis}}(W,\pi_b E_n)
       \ \Longrightarrow\ \pi_{b-a}(E_n(W))
\]
converges with a finite filtration in columns \(0,\ldots,d\)
by \cite[Theorem~3.18 and Corollaries~3.27--3.28]{clausen-mathew}.
Each transition acts by zero on homotopy sheaves, hence on the
displayed page and on the associated graded groups. It therefore
raises the filtration by at least one. A composite of \(d+1\)
transitions kills every homotopy group of sections. The Milnor sequence
now gives zero inverse limit on that chart. Here we take the
limit in sheaves of spectra and then apply \(\Omega^\infty\),
which preserves limits. This argument takes stalks only of
\emph{finite} diagrams.
\end{proof}

\begin{proof}[Proof of Theorem~\ref{thm:graph-locality}]
Use the affine square of Proposition~\ref{loc:comparison}, writing its bottom map
as \(f:X\to U_0\), its top map as \(h:Y\to V=\mathbb A^m_{U_0}\),
and the vertical maps as \(q:Y\to X\) and \(p:V\to U_0\).
The horizontal maps are finite and the vertical maps smooth.
The affine tests and auxiliary affine spaces have finite dimension
by the dimension estimate of Section~\ref{sec:etale}.
Work on a compact probe \(G\) and allow a smooth restriction and any
Tate translate of the target. On a smooth restriction use the
same presentation with the labels pulled back to the new base.
Indeed a smooth test there is smooth over the original base, and
a map of its apex to an old label is the same as a map over the
new base to the pulled back label. Its small Nisnevich site is
unchanged. For a smooth affine test \(W/Y\) with twist
\(\gamma\), let \(A'=h_Y(W,\gamma)\). Use \(F\) also for the
result of evaluating on \(G\). For \(\psi:h_*A'\to p^!F\)
we construct its inverse image under the comparison
\[
 \operatorname{Map}_{U_0}(f_*q_! A',F)
 \xrightarrow{\ \chi^*\ }
 \operatorname{Map}_{V}(h_*A',p^!F).
\]
Both sides can be computed by mapping from the raw additive
presheaves into the sheaf targets, by Section~\ref{six:foundations}.

\paragraph{The cone supplied by a span.}
On a test \((U,\alpha)\) of \(U_0\), take a raw span
\(s=(U_X\leftarrow Z\to W)\) of \(f_*q_!A'\). Write \(v:Z\to V\)
for its label coordinate. Inserting the graph gives
\(\widetilde s=(U\times_{U_0}Y\leftarrow Z\to W)\) on
\(T=U\times_{U_0}V\). The twist change is precisely that of
Proposition~\ref{loc:comparison}. Choose equations \(P\) on \(T\) with common zero
finite over \(U\) and a path \(P|_Z\simeq0\). Separate monics supply
such equations since \(Z\) is finite over \(U\).

At each vertex insert zero blocks in \(\widetilde s\). For each
\(P\)-edge the chosen path on \(Z\) identifies its result with the
zero insertion. Taking products of these paths in independent
coordinates gives all the higher squares and their faces. The
framing paths are natural in the coordinate maps by the cotangent
filtration of the projections. Thus applying \(\psi\) and restricting
to germs gives a point of \(D_\infty(C)(T)\). Lemma~\ref{lem:graph-limit} lifts this
cone through \(D_\infty(B)(T)\) with contractible space of choices.
Evaluate at the empty vertex and apply \eqref{eq:graph-integral}. Denote the result by
\((I\psi)(s)\).

\paragraph{Independence of equations.}
Use nonempty finite ordered lists of choices, with sublist inclusions
and paths of entries. This category has contractible classifying space because
prepending a fixed choice receives transformations from the identity
and the constant singleton. Give every list entry its own countable
set of blocks, and use the intersection of its bounds. Impose the
bounds one at a time. The proof of Lemma~\ref{lem:graph-limit} in one family of blocks
preserves all earlier bounds, with every other vertex fixed.
Interchanging limits gives the comparison for the list. Projecting
to a sublist forgets directions and enlarges the bound. The cones
are compatible with these projections. Invert the equivalence of
limits in the diagram category of lists and evaluate at the empty
vertex. Integration takes values in the constant diagram, so this
gives a choice-independent value, with its higher compatibilities.

\paragraph{Naturality and the two inverse identities.}
Graph change of \(U\) pulls equations back. For a finite transfer
use equations on the receiving space and pull them to the source.
The same procedure works for a finite map of relative affine spaces.
The pulled back zero set is still finite over the relevant base.
On auxiliary blocks these maps are products with the identity.
They commute with insertion by composition and derived base change,
and with taking germs by finite base change on small Nisnevich sites.
For the latter assertion a finite algebra over a henselian stalk
splits into its henselian local factors, also after adjoining the
blocks and henselizing at their zero section. This gives the same
stalk comparison on both sides. The operations respect fixed bounds
and \eqref{eq:graph-integral}. There is no use here of naturality of the stalk selectors
under arbitrary changes of \(U\).

More explicitly, for a string of spans use the interval apices
\(D_{ij}\) and supports \(W_{ij}\) of Section~\ref{loc:square}. Evaluate a
transformation on these affine inputs by the extension and counit
of Section~\ref{loc:finite}. This is legitimate because the actual span presheaf
of a finite direct image agrees there with the extended source,
by Lemma~\ref{six:affine} and Section~\ref{loc:finite}. For the target use the same smooth
label diagram evaluated on the enlarged inputs. For terminal enlargement pull a list back along
the change of apex. For initial enlargement pull it back along the
finite transfer and restrict the paths to the graph
\(W_{rj}\to D_{rj}\times_{D_{ij}}W_{ij}\). The latter graph only
restricts paths. The transfer uses \(D_{rj}\to D_{ij}\). For a
chain of enlargements pull the first list throughout the chain.
If extra choices occur at an intermediate vertex, concatenate the
lists and use the sublist projections. The projections compose, and
the pullbacks of lists commute with them. The Cartesian grids of
apices and the cotangent filtrations in Section~\ref{loc:square} give the face
and composition identities for the marked cones. Inverting their
termwise equivalences in the diagram category preserves these
identities. More formally, for a change of input compare both
outputs over the list category of the original equations, by
restriction along pullback of lists. Restriction on limits of
constant diagrams is an equivalence since both indexing spaces
are contractible. No cofinality of pullback on lists is required. Contractibility of the list categories then gives the
required naturality on the unmarked strings. All these inputs have
finite dimension since the smooth tests do and the apices are
finite over them.

For \(\chi^*I\), take the equations \(t-a\) of the structural graph
of the \(V\)-test. Transferring the original value of \(\psi\) along
that graph already gives a bounded cone, since the equations vanish
on the entire graph. Uniqueness of the lifted cone and cancellation
in \eqref{eq:graph-integral} give \(\chi^*I=\mathrm{id}\).

For \(I\chi^*\), take \(\phi:f_*q_!A'\to F\).
The mate of \(\chi\) composes the finite leg with the projection
to \(U_X\) and adjusts the twist by \(-[\Omega_p]\).
On \(\widetilde s\) this gives the graph of \(v\) applied to
\(s\). The identification holds on the whole auxiliary diagram.
Indeed, after adjoining any blocks, composing the finite leg
and inserting the chosen graphs give the same map of the apex
to the product, in either order. The paths over a \(P\)-edge
are the same paths \(P|_Z\simeq0\), and the filtrations of the
relative cotangent complexes identify the framing paths on
strings of edges. Thus the cone for \(\chi^*\phi\) agrees with
the cone obtained by applying \(\phi\) to these graphs.

More generally the same construction assigns to each tuple
\(u:Z\to\mathbb A^n_U\) the integral of the bounded lift of
\(\phi(\Gamma_u s)\). It is compatible with every finite coordinate
map \(b\) by the preceding comparison and
\(b_*\Gamma_u s=\Gamma_{bu}s\). Thus the contractible coordinate
category of Section~\ref{loc:square} identifies the values at the empty tuple
and at \(v\), coherently on the interval diagrams. At the empty
tuple the whole of \(U\) is an admissible bound, so the first
value is \(\phi(s)\). At \(v\) the identification of cones above
gives \((I\chi^*\phi)(s)\). This proves the square comparison.

Finally, write \(F_G\) for the geometric sheaf obtained by evaluating
the original categorical target on \(G\). The comparison just proved
at every smooth restriction and every integer translate gives
locality of \(F_G\) by Proposition~\ref{prop:single-square-locality}.
By Theorem~\ref{six:least} the categorical localization is induced
from the geometric one. The identity
\[
 \operatorname{Map}_{\mathrm{PCatSH}(S)}(G\boxtimes V,F)
 \simeq \operatorname{Map}_{\mathcal G(S)}(V,F_G)
\]
and generation by the cells \(G\) give locality of \(F\).
\end{proof}

\subsection{Limits of the support argument}\label{sec:graph-obstruction}

\begin{example}[A difference supported on a finite section]
There is a precise obstruction to applying the positive support
argument term by term. Take \(U=\operatorname{Spec} k[x]\) over
a field and \(V=\mathbb A^1_U\) with coordinate \(t\).
In direct sum group completion consider
\[
 [\mathcal O_V/(tx)]-[\mathcal O_V/(x)] .
\]
The two modules are connective perfect and canonically agree on
\(D(t)\). Their difference is supported on \(t=0\), finite over
\(U\), in the sense of having a specified trivialization on the
complement. It does not even Nisnevich locally at the origin
come from a difference of complexes whose individual supports
are finite over \(U\).

Indeed pass to the completed local ring \(R=k[[x,t]]\).
Apply zeroth cohomology, an additive functor for direct sums, and
then take the split Grothendieck group of finite \(R\)-modules.
By Krull--Schmidt this group is free on indecomposable modules.
Here one can use that a finite algebra over a complete local
ring is semiperfect, applied to the endomorphism ring of a finite
module. The two cyclic modules are indecomposable, since their
endomorphism rings are local, and they have distinct annihilators.
Each has support containing the generic point of \(x=0\).
No summand of the zeroth cohomology of a complex with the
specified finite bound can have this property. A monic equation
in \(t\) for the bound remains nonzero modulo \(x\) in \(k[[t]]\).
Thus the two coefficients in the free group cannot be obtained
from such summands. Completion here is taken after choosing a
point with residue field \(k\) in the Nisnevich neighborhood,
so the argument applies on every such neighborhood.
\end{example}

The same issue occurs for \(\mathrm{MGL}_S\).
At twist \(-1\) the two closed subschemes \(Z(tx)\) and \(Z(x)\)
give finite quasi-smooth schemes over \(V\) in
Proposition~\ref{prop:fsyn}. Their difference in the group
completion restricts to zero on \(D(t)\). Taking the direct images
of their structure sheaves gives the difference in the example.
In particular the two terms cannot be replaced locally by terms
with finite support over \(U\), even in this geometric setting.
This obstruction concerns a method of integration. For locality
one only needs coherent inverses to the comparisons of
Proposition~\ref{prop:single-square-locality}, whose graph
operations can impose more conditions than vanishing on the
complementary open.

The separation in Lemma~\ref{lem:graph-pieces} depends on the
finite syntomic legs of changes of label. For the periodic spectrum
\(\mathrm{KGL}_S\) one can see the failure of the resulting
vanishing already in the first auxiliary direction.

\begin{example}[Graph transfers on periodic \(K\)-theory]\label{ex:periodic-graph}
Here \(K^\oplus(B)\) denotes the direct-sum group completion of the
core of connective perfect complexes over \(B\), as in Proposition~\ref{prop:split-kgl}.
Take a field \(k\), \(S=\operatorname{Spec}(k[\epsilon]/(\epsilon^2))\),
\(T=\mathbb A^1_S\) with coordinate \(t\), and \(K=V(t)\). Use the
henselian stalks
\[
 R=\mathcal O^h_{T,(\epsilon,t)},\qquad
 A=(R[y])^h_{(\mathfrak m_R,y)} .
\]
At the stalk we can use the raw group completion. Perfect
complexes, equivalences and homotopies descend to \'etale
neighborhoods by finite presentation, and group completion commutes
with filtered colimits. The class \(x=[1+\epsilon]_{R}\in\pi_1 K^\oplus(R)\) survives modulo
the group completion of complexes individually supported on \(K\).
Indeed restriction to \(R[1/t]\), passage to ordinary algebraic
\(K\)-theory and determinant kill the bounded part and give the
nonidentity unit \(1+\epsilon\). The element \(\epsilon\) survives
by faithful flatness of henselization and regularity of \(t\).

Here the bounded part is the group completion of the full
submonoid of complexes vanishing off the bound. For the auxiliary
coordinate \(y\) we use the inverse image of \(K\) as bound, and
the two graphs \(y=0\) and \(y=t\).

Both graph transfers kill \(x\) even before quotienting the target.
To check this put \(s=y\) or \(s=y-t\) and form the complexes
\[
 E=[A\xrightarrow{s}A],\qquad
 M=[A^2\xrightarrow{(s,\epsilon)} A]
\]
in degrees \(-1,0\). The transferred automorphism is \(1+\epsilon\)
on \(E\). Define \(i:E\to M\) by the first basis inclusion and the
identity, and \(r:M\to E\) by \((\epsilon,0)\) and \(\epsilon\).
These are chain maps with \(ri=\epsilon\,\mathrm{id}_E\).
Subtracting the chain homotopy \(h(1)=e_2\) from \(ir\), that is,
replacing it by \(ir-dh-hd\), leaves zero in degree zero and
\[
                     D=\begin{pmatrix}\epsilon&0\\-s&-\epsilon\end{pmatrix}
\]
in degree \(-1\). Since \((s,\epsilon)D=0\), this map factors
through \(A^2[1]\) by the identity in degree \(-1\) followed by \(D\).

In split \(K_1\) the identity \([1+uv]=[1+vu]\) follows by eliminating
the two off-diagonal blocks of
\(\left(\begin{smallmatrix}1&u\\-v&1\end{smallmatrix}\right)\)
in the two orders. Elementary shears are commutators after one
stabilization. Applying the identity twice gives
\[
 [1+\epsilon]_E=[1+ir]_M=[1+D]_{A^2[1]}=0,
\]
since the two diagonal entries of the triangular matrix are mutual inverses,
\(1+\epsilon\) and \(1-\epsilon\). This uses only homotopy and direct
sum, with no exact-sequence relation.

Pass to the cofibers of the maps from the bounded parts in
grouplike commutative monoids. The class \(x\) survives in the
source by the determinant calculation. Consequently
\(\Gamma_0-\Gamma_t\) on the support quotient has
nontrivial kernel on \(\pi_1\). Even the first equalizer transition
fails the vanishing used in Lemma~\ref{lem:graph-limit}. The class \(x\) is nonzero off
\(K\), so it does not itself give a natural transformation violating
the square criterion.
\end{example}

\subsection{Locality of the named spectra}\label{sec:locality-status}

Throughout this subsection locality means that the unit
\(E\to i_SL_S^0(E)\) is an equivalence. We first collect the
statements that hold over every qcqs derived base.

\begin{theorem}\label{thm:local-summary}
On every base \(S\), the following objects are local for \(\mathrm{CatSH}(S)\).
\begin{enumerate}
\item All the canonical compact generators of \(\mathrm{PCatSH}(S)\), the unit and the \(\Pi_S(X,\alpha)\) for smooth \(X/S\)
and arbitrary virtual twists, as well as the objects obtained
from these by adjoining adjoints to the categorical coefficient.
\item The categorical Thom spectra for all stable tangential
structures, including \(\mathrm{CatMGL}_S\), their geometric
Thom objects with coefficient \(\mathbb F\), and \(\mathrm{FSyn}_S\).
\item The four spectra \(\mathrm{Vect}_S\), \(\mathrm{catkgl}_S\),
\(\mathrm{EKGL}_S\) and \(\mathrm{CatKGL}_S\) of
Definition~\ref{def:periodic}, as well as the iterated span object
\(H(\operatorname{Perf}^{\mathrm{cn}}_S)\).
\item \(HR_S\) for every additively conical semiring \(R\),
including \(H\mathbb N_S\), \(H(\mathbb Q_{\geq0})_S\) and
\(H\mathbb B_S\), and their versions with the categorical
coefficient \(A\).
\item Objects with invertible split zero, and objects in the
essential image of the inclusion of \(\mathrm{MS}(S)\).
The latter include the nonconnective \(K\)-theory object
\(\Gamma_S\mathcal K_S^{\mathrm{nc}}\) of Theorem~\ref{thm:kgl-origin}.
\end{enumerate}
The assertions are preserved under arbitrary limits, retracts
and tensor product with an invertible object.
\end{theorem}
\begin{proof}
Apply Theorem~\ref{thm:thom-locality},
Corollary~\ref{cor:compact-locality},
Proposition~\ref{prop:bounded-locality},
Corollary~\ref{cor:iterated-locality},
Theorem~\ref{loc:summary} and Proposition~\ref{loc:split-zero}.
For the coefficient \(A\) in the fourth assertion apply
Proposition~\ref{prop:adjoint-locality} to the positive label
presentation of Section~\ref{loc:finite}. The last assertion
follows by orthogonality. In particular, a test against a tensor
translate by an invertible object is the test against the original
target with the opposite translate on its source. The inverted arrows are closed under tensoring on either side.
\end{proof}

\begin{conjecture}\label{conj:split-locality}
For every qcqs derived scheme \(S\), the spectra
\(\mathrm{kgl}_S\), \(\mathrm{MGL}_S\), \(\mathrm{KGL}_S\)
and \(HR_S\) for every commutative semiring \(R\) are local
for \(\mathrm{CatSH}(S)\).
\end{conjecture}

For \(\mathrm{KGL}_S\) the conjecture remains open even in
finite dimension. Example~\ref{ex:periodic-graph} rules out the
splitting used in the proof. For the other three families
Corollary~\ref{cor:graph-named} settles the finite-dimensional case,
and Theorem~\ref{loc:summary} covers all bases for conical \(R\).

Table~\ref{tab:catsh-locality} concerns the original objects in
\(\mathrm{PCatSH}(S)\). For examples from \(\mathrm{MS}(S)\) we use
the fully faithful right adjoint. Locality for \(\mathrm{CatSH}(S)\)
is weaker than membership in \(\mathrm{MS}(S)\). For instance
\(H\mathbb B_S\) and \(\mathrm{EKGL}_S\) are local for
\(\mathrm{CatSH}(S)\) over every base and lie outside
\(\mathrm{MS}(S)\) over every nonempty base
(Theorem~\ref{loc:obstruction} and Proposition~\ref{prop:ekgl-proper}).

\begin{table}[!ht]
\centering
\caption{Locality for \(\mathrm{CatSH}(S)\) over qcqs derived schemes.}
\label{tab:catsh-locality}
\smallskip
\small
\setlength{\tabcolsep}{4pt}
\renewcommand{\arraystretch}{1.15}
\begin{tabular}{@{}>{\raggedright\arraybackslash}p{.46\linewidth}
 >{\centering\arraybackslash}p{.135\linewidth}
 >{\centering\arraybackslash}p{.16\linewidth}
 >{\raggedright\arraybackslash}p{.18\linewidth}@{}}
\toprule
\textbf{Spectrum or family} & \textbf{Any \(S\)} & \(\boldsymbol{\dim S<\infty}\) & \textbf{Reference}\\
\midrule
\(\mathbf 1_S,\ T,\ \Pi_S(X,\alpha)\), generators
of \eqref{eq:generators} and their versions with adjoints
 & Yes & Yes & \ref{thm:thom-locality}, \ref{cor:compact-locality}\\
\addlinespace
\(\mathbb F\boxtimes\mathcal M_S(\beta),\ \mathrm{CatM}B_S,\ \mathrm{CatM}_S,\ \mathrm{CatM}K_S\)
 & Yes & Yes & \ref{thm:thom-locality}\\
\(\mathrm{FSyn}_S,\ \mathrm{CatMGL}_S\)
 & Yes & Yes & \ref{cor:mgl-local}\\
\(\mathrm{Vect}_S,\ \mathrm{EKGL}_S\)
 & Yes & Yes & \ref{prop:bounded-locality}\\
\(\mathrm{catkgl}_S,\ \mathrm{CatKGL}_S\)
 & Yes & Yes & \ref{prop:bounded-locality}\\
\(H(\operatorname{Perf}^{\mathrm{cn}}_S)\)
 & Yes & Yes & \ref{cor:iterated-locality}\\
\midrule
\(HR_S,\ A\boxtimes H^{\mathrm{geom}}_{S,R},\ M_R^{\mathrm{pre}}(X,\alpha)\) for
conical \(R\), including \(\mathbb N,\ \mathbb Q_{\geq0},\ \mathbb B\)
 & Yes & Yes & \ref{cor:compact-locality}, \ref{thm:local-summary}\\
\addlinespace
\(HR_S,\ A\boxtimes H^{\mathrm{geom}}_{S,R},\ M_R^{\mathrm{pre}}(X,\alpha),\ 
g_S(HR_S)\) for arbitrary \(R\)
 & Open & Yes & \ref{thm:graph-locality}, \ref{cor:graph-named}\\
\(\mathbb S,\ g_S\Pi_S(X,\alpha)\)
 & Open & Yes & \ref{cor:graph-named}\\
\(\mathrm{MGL}_S=g_S(\mathrm{FSyn}_S)\)
 & Open & Yes & \ref{cor:graph-named}\\
\(\mathrm{kgl}_S=g_S(\mathrm{Vect}_S)\)
 & Open & Yes & \ref{cor:graph-named}\\
\(\mathrm{KGL}_S=g_S(\mathrm{EKGL}_S)\)
 & Open & Open & \ref{ex:periodic-graph}, \ref{conj:split-locality}\\
\midrule
Objects with invertible split zero \(d\),
including \(\mathrm{KGL}_S[d^{-1}]\)
 & Yes & Yes & \ref{loc:split-zero}\\
\addlinespace
Objects of \(\mathrm{MS}(S)\), including
\(\Gamma_S\mathcal K^{\mathrm{nc}}_S,\ \mathrm{MGL}^{\mathrm{MS}}_S,\ \Theta_S(HR_S)\)
and \(HR_S^{\mathrm{mot}}\) where defined
 & Yes & Yes & \ref{thm:local-summary}\\
\addlinespace
\(E_r\) concentrated in rank \(r\) over a field
 & No & No & \ref{ex:rank-not-local}\\
\bottomrule
\end{tabular}\par
\smallskip
\begin{minipage}{.99\linewidth}\small
The first column of results imposes no dimension bound.
\emph{Open} means the uniform assertion is unresolved here.
For the last row the base is a field.
\end{minipage}
\end{table}
\clearpage

\subsection{Rank and the categorical Postnikov bifiltration}
\label{sec:postnikov-rank}

At nonnegative Tate ranks the first Postnikov calculation is
governed by maps into discrete sheaves with transfers. For vector
bundles such a map depends only on rank. For their group completion
it depends only on virtual rank. We use this to compute \(P^{1,0}\)
and \(\operatorname{gr}^{0,0}\) of
Section~\ref{sec:categorical-postnikov-bifiltration}.

We distinguish the premotivic coefficient \(HR_S\) of
Definition~\ref{def:motives} from its reflection \(L_S^0 HR_S\)
in Definition~\ref{def:catdm}.
Write \(\widehat P^{m,n}\) for the localization of
\(\mathrm{PCatSH}(S)\) at the same boundary maps before applying
\(L_S^0\). For every premotivic \(E\) the unit induces an equivalence
\begin{equation}\label{eq:postnikov-comparison}
 P^{m,n}L_S^0 E \xrightarrow{\ \simeq\ }
 P^{m,n}L_S^0\widehat P^{m,n} E .
\end{equation}
Indeed \(Y\) is \(P^{m,n}\)-local precisely when \(i_SY\) is
\(\widehat P^{m,n}\)-local, by adjunction. Mapping into such \(Y\)
proves the assertion.

\begin{lemma}\label{lem:postnikov-induction}
For \(N\in\mathcal P^{\mathrm{fr}}(S)\) put
\(\mathcal J_S N=\mathbb F\boxtimes JN\). Then
\(P^{0,0}L_S^0 \mathcal J_S N\simeq0\).
For every \(P^{1,0}\)-local \(Y\) there is a natural equivalence
\[
 \operatorname{Map}_{\mathrm{CatSH}(S)}(L_S^0 \mathcal J_S N,Y)
 \simeq \operatorname{Map}_{\mathcal P^{\mathrm{fr}}(S)}(N,D_Y),
 \qquad
 D_Y(X)=\operatorname{Map}_{\mathrm{CatSH}(S)}
                 (\Pi_S(X,0),Y).
\]
Here \(D_Y\) is a discrete Nisnevich sheaf of commutative monoids
with framed transfers. The same conclusions hold before reflection
with \(L_S^0\) omitted and \(P\) replaced by \(\widehat P\).
\end{lemma}
\begin{proof}
The mapping formula holds for arbitrary \(Y\) by induction from
ordinary framed tests. Indeed \(L_S^0 \mathcal J_S\) preserves colimits and
takes a framed representable to \(\Pi_S(X,0)\).
By \eqref{eq:cell-detection}, \(D_Y(X)\) is the core of level zero
of \(Y(X,0)\). It satisfies Nisnevich descent on graphs and has
addition from finite sums of tests. If \(Y\) is \(P^{0,0}\)-local,
level one is a poset by Proposition~\ref{prop:categorical-postnikov-tests}.
The pointed endomorphism category of a poset is terminal, so
\(D_Y=0\). This proves the vanishing by the mapping formula.
For \(P^{1,0}\)-local \(Y\), level zero is itself a poset, whose
core is discrete. The proof in the premotivic category uses the
same induction adjunction.
\end{proof}

\begin{lemma}[Nonnegative ranks of the coefficients]
\label{lem:postnikov-coeff}
For every qcqs derived scheme \(S\) and every commutative semiring
\(R\), the premotivic spectrum \(HR_S\) is local for both
\(\widehat P^{1,0}\) and \(\widehat P^{2,1}\).
\end{lemma}
\begin{proof}
By Definition~\ref{def:motives}, \(HR_S=\mathcal J_S A_{S,R}\).
Before Nisnevich sheafification, induction has zero value in positive
ranks and agrees in rank zero with
\[
 X\longmapsto B^\infty\operatorname{LC}(X,R),
\]
where \(B^\infty\) denotes connective categorical delooping for
addition. Indeed Lemma~\ref{lem:rank} gives full faithfulness at
rank zero and only the empty span from a positive rank to rank zero.
One can thus check the assertion first on framed representables
and then take sifted colimits, using the identification
\(M\odot\mathbb F\simeq B^\infty M\) in the proof of
Proposition~\ref{prop:group-completion}.

For any discrete commutative monoid \(M\), level \(r\) of
\(B^\infty M\) is categorically \(r\)-truncated. At level zero
the underlying category is discrete. Each further delooping has
a single object up to equivalence, with endomorphism category the
preceding level. The recursive criterion on morphism categories
therefore gives the assertion by induction. This argument allows
nonzero additive units in \(M\).

The boundary conditions survive Nisnevich sheafification. Indeed
\(G_{r,k}\) is compact by the proof of Theorem~\ref{thm:compact},
and \(\partial G_{r,k}\) is a finite colimit of compact objects.
On each compact probe, sheafification of categorical spectra is
ordinary sheafification of spaces on graphs. To see this, present
categorical spectra by finite-limit-preserving functors on the
opposite of their compact objects. Objectwise sheafification preserves
the finite limits and has the required universal property by
Lemma~\ref{lem:basis}. Thus for \(k\geq r+2\) the equivalence on
the two probes in rank zero remains an equivalence. Positive ranks
remain zero since graph covers preserve rank. This proves
\(\widehat P^{1,0}\)-locality. The tests for \(\widehat P^{2,1}\)
all have rank at least one, so they are automatic.
\end{proof}

\begin{theorem}[Rank and the layer in bidegree \((0,0)\)]
\label{thm:postnikov-rank}
Let \(S\) be a qcqs derived scheme. In \(\mathrm{CatSH}(S)\),
rank induces natural equivalences
\[
 P^{1,0}\mathrm{Vect}_S
 \simeq \operatorname{gr}^{0,0}\mathrm{Vect}_S
 \simeq H\mathbb N_S .
\]
If \(S\) has finite Krull dimension, then for every commutative
semiring \(R\) there are natural equivalences
\[
 \begin{aligned}
 P^{1,0}\mathrm{kgl}_S
   &\simeq \operatorname{gr}^{0,0}\mathrm{kgl}_S
    \simeq H\mathbb Z_S,\\
 P^{1,0}HR_S
   &\simeq \operatorname{gr}^{0,0}HR_S
    \simeq HR_S .
 \end{aligned}
\]
Over an arbitrary \(S\) the last line holds whenever \(HR_S\)
is \(L_S^0\)-local, in particular for every additively conical \(R\).
The virtual rank formula for \(L_S^0\mathrm{kgl}_S\) only requires
\(L_S^0\)-locality of \(H\mathbb Z_S\).
\end{theorem}
\begin{proof}
First we work over arbitrary \(S\) before reflection. We claim that
the rank maps and the localization unit give
\begin{equation}\label{eq:postnikov-pre}
 \widehat P^{1,0}\mathrm{Vect}_S\simeq H\mathbb N_S,\qquad
 \widehat P^{1,0}\mathrm{kgl}_S\simeq H\mathbb Z_S,\qquad
 \widehat P^{1,0}HR_S\simeq HR_S .
\end{equation}
Lemma~\ref{lem:postnikov-coeff} proves the last assertion and
locality of all three targets. It remains to check the universal
properties of rank and virtual rank.

Write \(\operatorname{Map}\) for mapping spaces in
\(\mathcal P^{\mathrm{fr}}(S)\). Let \(D\) be a discrete Nisnevich
sheaf of commutative monoids with framed transfers. The rank morphism
\[
 \operatorname{Vect}^{\simeq}\longrightarrow A_{S,\mathbb N},\qquad
 V\longmapsto \operatorname{rank}(V)
\]
respects transfers. On each clopen part of the support where the
pulled back bundle has rank \(d\), finite locally free pushforward
multiplies \(d\) by the degree of that part, exactly as in
Section~\ref{sec:coeff}. Precomposition with rank gives a bijection
\[
 \operatorname{Map}(A_{S,\mathbb N},D)
 \xrightarrow{\ \simeq\ }\operatorname{Map}(\operatorname{Vect}^{\simeq},D).
\]
In fact both mapping spaces are discrete. Two bundles of equal
rank become isomorphic on a common Zariski cover, so have the same
image in \(D\). Every locally constant rank occurs, by taking
trivial bundles on its clopen fibers. The resulting unique
factorization respects every transfer by this surjectivity and
compatibility of rank with transfers.

Group completion in \(\mathcal P^{\mathrm{fr}}(S)\) is computed
objectwise, since it preserves finite products of commutative
monoids in spaces. Also \(\mathcal J_S\) preserves group completion, by
the colimit argument of Proposition~\ref{prop:group-completion}.
Thus \(\mathrm{kgl}_S\simeq \mathcal J_S\bigl((\operatorname{Vect}^{\simeq})^{\mathrm{gp}}\bigr)\).
Write \(D^\times\) for the subsheaf of additively invertible
elements. Transfers preserve it, and inverses glue by uniqueness.
We have natural equivalences
\[
 \begin{aligned}
 \operatorname{Map}\bigl((\operatorname{Vect}^{\simeq})^{\mathrm{gp}},D\bigr)
 &\simeq \operatorname{Map}(\operatorname{Vect}^{\simeq},D^\times)\\
 &\simeq \operatorname{Map}(A_{S,\mathbb N},D^\times)\\
 &\simeq \operatorname{Map}(A_{S,\mathbb Z},D).
 \end{aligned}
\]
The last step uses ordinary group completion of discrete monoids.
Every locally constant integer is a difference of its positive
and negative parts, and the extension to differences respects
degree transfers. The composite is inverse to precomposition
with virtual rank. Applying these calculations to the rank-zero
core of any \(\widehat P^{1,0}\)-local target proves
\eqref{eq:postnikov-pre} by Lemma~\ref{lem:postnikov-induction}.
Thus the virtual rank argument uses group completion on framed
presheaves and requires no commutation of the Postnikov functor
with group completion.

Now \eqref{eq:postnikov-comparison} gives, without a dimension bound,
\begin{equation}\label{eq:postnikov-integral}
 P^{1,0}L_S^0\mathrm{kgl}_S
 \simeq P^{1,0}L_S^0 H\mathbb Z_S .
\end{equation}
The same comparison applies to ordinary rank, and
\(\mathrm{Vect}_S\) is already \(L_S^0\)-local by
Proposition~\ref{prop:bounded-locality}. Whenever \(HR_S\)
is \(L_S^0\)-local, Lemma~\ref{lem:postnikov-coeff} and adjunction
show that it is both \(P^{1,0}\)-local and \(P^{2,1}\)-local in
\(\mathrm{CatSH}(S)\). Theorem~\ref{loc:summary} supplies this
hypothesis for conical coefficients, including \(\mathbb N\).
Corollary~\ref{cor:graph-named} supplies it for every \(R\) in
finite Krull dimension. This proves the stage formulas.

Finally each input \(E\) in the theorem is induced from rank zero,
so \(P^{0,0}E=0\) by Lemma~\ref{lem:postnikov-induction}.
In each case \(P^{1,0}E\) is also \(P^{2,1}\)-local. Since
\(U^\circ_{0,0}=U_{1,0}\cup U_{2,1}\), the unit already exhibits
\(P^{1,0}E\) as \(P^{U^\circ_{0,0}}E\). Taking the fiber of its
map to zero proves the layer formulas.
\end{proof}

\begin{remark}
For a general base, the stage formula for \(L_S^0 HR_S\) requires
only that the sections of \(i_SL_S^0 HR_S\) in nonnegative ranks
satisfy Proposition~\ref{prop:categorical-postnikov-tests} with
\(m=1\) and \(n=0\). Lemma~\ref{lem:postnikov-coeff} checks those
sections before reflection. Conjecture~\ref{conj:split-locality}
would identify them with the sections after reflection.
\end{remark}

\section{Change of base for categorical \texorpdfstring{\(K\)}{K}-theory}
\label{sec:kbase}

Formation of the vector bundle motive commutes with arbitrary change
of base. For perfect complexes the situation depends on the number
of consecutive differentials. Two consecutive differentials already
give a lifting problem through the equation that their composite
vanish. We study how this problem behaves under descent, periodicity
and group completion.

\subsection{The comparison maps}

We describe the comparisons as maps in a family of categories.
Unstraighten the composite
\[
 \mathrm{dSch}^{\mathrm{op}}
   \xrightarrow{\ \mathrm{PCatSH}\ }
   \operatorname{Alg}(\operatorname{Pr}^{\mathrm L})_{\mathrm{CatSp}/}
   \longrightarrow \operatorname{Cat}_\infty,
 \qquad
 \mathrm{PCatSH}(S)\longmapsto
             \operatorname{Alg}(\mathrm{PCatSH}(S)),
\]
using a universe containing the presentable categories. The second
arrow takes the underlying monoidal category to its category of
unital associative algebras. By Theorem~\ref{thm:coherent-pullback}
the transport in this coCartesian fibration is induced by \(u^*\)
for \(u:S'\to S\). A section assigns an algebra \(E_S\) to each
base, together with maps \(u^*E_S\to E_{S'}\) of algebras and
coherences for all strings. We call it \emph{absolute} if these
maps are equivalences, that is, if the section is coCartesian.
For the geometric categories we use the analogous construction
with \(\operatorname{CAlg}(\mathcal G(S))\).

Write \(b_u\) for base change of twisted tests and \(b_u^*\) for
restriction of presheaves along it. Pullback of connective perfect
complexes gives a map of commutative Day algebras
\[
 \operatorname{Perf}^{\mathrm{cn}}_S
       \longrightarrow b_u^*\operatorname{Perf}^{\mathrm{cn}}_{S'}.
\]
Indeed pullback preserves connectivity and exterior tensor products,
and Proposition~\ref{prop:perf-transfer} supplies compatibility with
transfers and all its coherences. Restriction \(b_u^*\) is the lax
monoidal right adjoint of the monoidal left Kan extension and preserves
local objects since base change preserves the defining graph diagrams.
Taking the adjoint and localizing gives
\[
 u^*\operatorname{Perf}^{\mathrm{cn}}_S
       \longrightarrow\operatorname{Perf}^{\mathrm{cn}}_{S'}.
\]
Taking the exterior product with \(\mathbb F\) defines the comparison
\(\sigma_u:u^*\mathrm{EKGL}_S\to\mathrm{EKGL}_{S'}\).
For \(w:S''\to S'\), the identification
\(b_{u\circ w}^*\simeq b_u^*b_w^*\) gives the comparison for the
composite on restrictions. The adjunction carries this pasting to
\begin{equation}\label{eq:k-compose}
 \sigma_{u\circ w}\simeq \sigma_w\circ w^*\sigma_u
\end{equation}
under the composition equivalence for pullbacks, compatibly with
all longer strings and identity maps.

\begin{proposition}\label{prop:per-base}
For every \(u:S'\to S\) there is a natural commutative square of
unital \(E_1\)-algebras in \(\mathrm{PCatSH}(S')\)
\begin{equation}\label{eq:per-base}
 \begin{array}{ccc}
 u^*\mathrm{EKGL}_S &\xrightarrow{\ \sigma_u\ }&
                   \mathrm{EKGL}_{S'}\\
 \big\downarrow &&\big\downarrow\\
 u^*\mathrm{CatKGL}_S &\xrightarrow{\ \rho_u\ }&
                   \mathrm{CatKGL}_{S'} .
 \end{array}
\end{equation}
The top arrow is induced by a map of commutative geometric algebras.
The bottom arrow identifies with
\(\sigma_u\otimes\mathrm{id}_{\mathrm{CatM}_{S'}}\).
Both are compatible with composition and preserve the two inverse
periodicity classes.
\end{proposition}

\begin{proof}
Taking the exterior product of the geometric comparison with the
map \(\mathbb F\to A=L_{\infty\text{-}\mathrm{adj}}\mathbb F\)
gives \eqref{eq:per-base}. Since the geometric unit pulls back
to the unit, \(u^*\mathrm{CatM}_S\simeq\mathrm{CatM}_{S'}\).
This gives the formula for \(\rho_u\), including compatibility
with \eqref{eq:k-compose}. The positive Bott class of
Theorem~\ref{thm:periodic} is represented by the trivial line at
twist one. Pullback preserves this line and its twist, so both
comparisons preserve the class and hence its inverse.
\end{proof}

\subsection{Vector bundles and two-term complexes}

On ordinary framed tests consider the presheaf
\(\operatorname{Perf}^{[-n,0]}_S(X)=\operatorname{Perf}^{[-n,0]}(X)^{\simeq}\) for \(n\geq0\).
The same pullback and adjunction give a comparison before localization
\begin{equation}\label{eq:k-raw}
 u^*_{\mathrm{raw}}\bigl(\operatorname{Perf}^{[-n,0]}_S\bigr)
          \longrightarrow\operatorname{Perf}^{[-n,0]}_{S'} .
\end{equation}
This is the convention of Section~\ref{sec:perfect} with the base as parameter.
For \(S=\operatorname{Spec}R\), \(S'=\operatorname{Spec}R'\) and
\(C\) smooth of finite presentation over \(R'\),
Proposition~\ref{prop:affine-pullback} identifies its evaluation at
\(\operatorname{Spec}C\) with
\begin{equation}\label{eq:k-smooth-models}
 \operatorname*{colim}_{(B\to C)\in\mathcal I_R(C)}
          \operatorname{Perf}^{[-n,0]}(B)^{\simeq}
         \longrightarrow \operatorname{Perf}^{[-n,0]}(C)^{\simeq}.
\end{equation}
In this section \(R,R'\) in formulas for affine bases denote
derived rings, independently of the coefficient semiring of
Section~\ref{sec:coeff}. On a twisted test
\((\operatorname{Spec} C,\alpha)\) the same proposition computes
the geometric comparison underlying \(\sigma_u\) before localization
by the analogous formula with \(\operatorname{Perf}^{\leq0}\)
in place of \(\operatorname{Perf}^{[-n,0]}\), for every twist \(\alpha\).

\begin{lemma}\label{lem:k-small}
For \(n=0,1\) the map \eqref{eq:k-smooth-models} is an equivalence.
Consequently \eqref{eq:k-raw} is a Nisnevich local equivalence for
these values of \(n\).
\end{lemma}

\begin{proof}
We verify Mathew's criterion for left Kan extension from smooth
algebras \cite[Proposition~A.0.1]{cobordism}. For every \(n\), the
functor \(B\mapsto\operatorname{Perf}^{[-n,0]}(B)^{\simeq}\)
preserves filtered colimits of derived rings.
Perfect modules and their mapping spaces do so by finite cell
presentations and retracts. To keep the amplitude bound, descend
a resolution by shifts of finite projectives as in
Lemma~\ref{lem:amplitude-resolution}. Each extension and projective
summand descends after increasing the stage.

For \(n=0\), left Kan extension follows from
\cite[Remark~A.0.9]{cobordism}. We recall also the two properties
of vector bundles needed in the proof for \(n=1\). Along a
henselian surjection, finite projectives lift by lifting their
reductions on \(\pi_0\) \cite[Tag~0D4A]{stacks}, since projectives
are classified up to equivalence by projectives over \(\pi_0\).
For a pair of henselian surjections \(B_1\to B_0\leftarrow B_2\)
with derived pullback \(B\), the groupoid of bundles over \(B\)
is the pullback of the three groupoids. Indeed perfect mapping
modules over \(B\) preserve the fiber sequence
\(B\to B_1\oplus B_2\to B_0\) under tensor product, giving full
faithfulness. Ordinary Milnor patching \cite[Tag~0D2J]{stacks}
glues the projectives on \(\pi_0 B_i\). The natural surjection
\(\pi_0 B\to\pi_0 B_1\times_{\pi_0 B_0}\pi_0 B_2\) has square-zero
kernel. Its kernel is the image of the boundary from \(\pi_1 B_0\)
and is annihilated by the kernel of \(\pi_0 B\to\pi_0 B_0\)
by module linearity. Thus one can lift the patched projective.
The chosen identifications lift up to homotopy because maps
between finite projectives on components are computed over
\(\pi_0\). This proves essential surjectivity, including a path
to the prescribed gluing equivalence.

Every perfect complex of Tor-amplitude in \([-1,0]\) over an
affine is the cofiber of a map between finite projectives. Both terms and the map lift along henselian surjections,
giving surjectivity on components. For patching, start with
\(M_i\in\operatorname{Perf}^{[-1,0]}(B_i)\), \(i=1,2\), identified over \(B_0\) with \(M_0\).
Choose finite systems of generators of \(\pi_0 M_1,\pi_0 M_2\).
For each generator choose a partner on the other side with the
same image over \(B_0\), possible by connectivity and surjectivity.
Choose paths between their images. Together they give compatible
maps \(B_i^r\to M_i\) surjective on \(\pi_0\). Their fibers are
finite projective by the Tor-amplitude test. Patch these fibers
and the arrows into the free modules by the case \(n=0\) and
full faithfulness, then take the cofiber over \(B\). This yields
the prescribed gluing datum. Full faithfulness follows again by
tensoring the ring fiber sequence with a perfect mapping module.
This proves Mathew's criterion.
The affine calculation gives the local assertion by
Lemma~\ref{lem:basis}, working over affine opens on both bases.
\end{proof}

\begin{theorem}[Base change for vector bundles]\label{thm:kbase}
The sections \(\mathrm{Vect}\), \(\mathrm{catkgl}\) and
\(\mathrm{kgl}\) are absolute.
More explicitly, for every \(u:S'\to S\) the canonical maps
\[
 u^*\mathrm{Vect}_S\longrightarrow\mathrm{Vect}_{S'},\quad
 u^*\mathrm{catkgl}_S\longrightarrow\mathrm{catkgl}_{S'},\quad
 u^*\mathrm{kgl}_S\longrightarrow\mathrm{kgl}_{S'}
\]
are equivalences of algebras. Under these identifications
\(\sigma_u\circ u^*v_S\simeq v_{S'}\). The same compatibility holds
after tensoring with \(\mathrm{CatM}_{S'}\) and after group completion.
\end{theorem}

\begin{proof}
The comparison on \(\operatorname{Vect}^{\simeq}\) preserves the tensor product of bundles
and the trivial line. Applying induction and taking exterior product
with the fixed coefficients \(\mathbb F\) and \(A\) gives the
first two sections, since the inclusion of ordinary framed tests into
twisted tests commutes with change of base. The two composite left Kan extensions thus
agree. Both preserve the graph relations after localization, so
induction \(J\) commutes with pullback. The first claim follows by
applying this to Lemma~\ref{lem:k-small} in degree zero.
Since pullback commutes with group completion
(Proposition~\ref{prop:group-completion}), we also have
\[
 u^*\mathrm{kgl}_S\simeq u^*\mathrm{Vect}_S\otimes\mathbb S
 \simeq \mathrm{Vect}_{S'}\otimes\mathbb S=\mathrm{kgl}_{S'}.
\]
Under the induction adjunction the two maps
\(u^*\mathrm{Vect}_S\to\mathrm{EKGL}_{S'}\) both arise from
pulling back vector bundles and viewing them as connective
perfect complexes at twist zero. This gives the compatibility
with \(v_S\) and hence with \(g_S(v_S)\).
Finally \(u^*\mathrm{CatM}_S\simeq\mathrm{CatM}_{S'}\) since the
categorical coefficient is fixed and the geometric unit pulls back
to the unit. Tensoring gives both statements about adjoining adjoints.
\end{proof}

\subsection{Regular morphisms and regular schemes}

For the remainder of this section all base schemes are classical
and noetherian. Recall that a
regular morphism is flat with geometrically regular fibers.

\begin{proposition}\label{prop:k-regular}
If \(u:S'\to S\) is regular, then \(\sigma_u\) and \(\rho_u\) are
equivalences. The same holds if there is a morphism \(S\to B\)
such that both \(S\to B\) and \(S'\to S\to B\) are regular.
\end{proposition}

\begin{proof}
Work locally on affine opens. For a regular map \(R\to R'\),
Popescu's theorem \cite[Tag~07GC]{stacks} writes \(R'\)
as a filtered colimit of smooth finitely presented \(R\)-algebras.
A smooth finitely presented \(R'\)-algebra \(C\) descends to a smooth
finitely presented algebra at one of these stages
\cite[Tags 01ZM and 081C]{stacks}. Base changing this model
to later stages writes \(C\) as a filtered colimit of smooth
finitely presented \(R\)-algebras \(C_i\).

The \(C_i\to C\) form a final diagram in \(\mathcal I_R(C)\).
Indeed, for each \(B\to C\) in this category, finite presentation
of \(B\) gives a factorization through some \(C_i\). Any two
factorizations agree at a later stage, and parallel arrows are
equalized by filteredness. Thus the category of factorizations
is nonempty and filtered, hence contractible.
Consequently \eqref{eq:k-smooth-models} identifies with
\[
 \operatorname*{colim}_i \operatorname{Perf}^{[-n,0]}(C_i)^{\simeq}
           \longrightarrow \operatorname{Perf}^{[-n,0]}(C)^{\simeq},
\]
an equivalence for every \(n\geq0\) by the filtered colimit
argument in Lemma~\ref{lem:k-small}. Every connective perfect
complex on an affine has some finite lower Tor bound. Taking
the filtered union over \(n\) yields the same equivalence for
connective perfect complexes. By Proposition~\ref{prop:affine-pullback}
this computes the geometric comparison for every twist. Thus
\(\sigma_u\) is invertible by Lemma~\ref{lem:basis}, and so is
\(\rho_u\) by Proposition~\ref{prop:per-base}. Apply
\eqref{eq:k-compose} to the two maps to \(B\) for the second
assertion.
\end{proof}

\begin{corollary}\label{cor:k-fields}
Both comparisons are equivalences for morphisms of regular
noetherian schemes over a common perfect field, and for any morphism
\(u:S'\to S\) of regular noetherian schemes with \(S'\) a
\(\mathbb Q\)-scheme. In particular both comparisons hold for
\(\operatorname{Spec}\mathbb Q\to\operatorname{Spec}\mathbb Z\).
\end{corollary}

\begin{proof}
Over a perfect field a regular noetherian algebra is geometrically
regular \cite[Tag 045K]{stacks}. Hence the two structure maps to
the field are regular. For the second assertion factor through
\(S_{\mathbb Q}\). This scheme is regular by localization and
\(S_{\mathbb Q}\to S\) is regular. The assertions follow from
Proposition~\ref{prop:k-regular} and composition.
\end{proof}

The base change from a field \(k\) to the dual numbers
\(R=k[\varepsilon]/(\varepsilon^2)\) behaves differently.
The component of
\[
       [R\xrightarrow{\varepsilon}R\xrightarrow{\varepsilon}R]
                 \quad\text{in degrees }-2,-1,0
\]
is missed by both periodic comparisons on sections over
\(\operatorname{Spec} R\) (Theorem~\ref{thm:per-counter}).
The target ring of this extension is singular. The Nisnevich theory also has
a counterexample between regular schemes
(Corollary~\ref{cor:k-nis-failure}).

\subsection{A complex on the special fiber}

For a prime \(p\), put \(\kappa=\mathbb F_p\) and write
\(i_p:\operatorname{Spec}\kappa\to\operatorname{Spec}\mathbb Z\)
for the closed immersion. For a smooth affine
\(\kappa\)-algebra \(C\), the ordinary framed comparison
\eqref{eq:k-smooth-models} for \(i_p\) in Tor-amplitude \([-n,0]\)
is
\begin{equation}\label{eq:k-special}
 \operatorname*{colim}_{(B\to C)\in\mathcal I_{\mathbb Z}(C)}
      \operatorname{Perf}^{[-n,0]}(B)^{\simeq}
          \longrightarrow\operatorname{Perf}^{[-n,0]}(C)^{\simeq}.
\end{equation}
The comparison is surjective on components at the point
\(\operatorname{Spec}\kappa\), but a family of complexes over
affine space can fail to lift even locally.

\begin{lemma}\label{lem:k-special-point}
For \(C=\kappa\) the map \eqref{eq:k-special} is bijective on
components for every \(n\geq0\).
\end{lemma}

\begin{proof}
A \(\kappa\)-point of a smooth \(\mathbb Z\)-scheme lifts to the
henselization of \(\mathbb Z_{(p)}\), a discrete valuation ring
with residue field \(\kappa\) which is a filtered colimit of smooth
\(\mathbb Z\)-algebras. Over this ring the complex is a direct
sum of single terms and two-term scalar blocks by Smith reduction.
A nonzero pivot forces the adjacent differentials to vanish on the
corresponding summands since the ring is a domain. Unit blocks
are contractible. Each nonunit block is pulled back from
\([\mathbb Z[t]\xrightarrow{t}\mathbb Z[t]]\), using a separate
variable for each block. The same polynomial model also maps to its
split specialization over \(\mathbb Z\) by sending all variables
to zero. These maps are compatible with the chosen residue maps to
\(\kappa\). The finite data over the henselization descend to a
smooth stage by finite presentation. Thus in the colimit every
component is represented by the free graded module over \(\mathbb Z\)
with the dimensions of its special fiber cohomology, with zero
differentials. These graded dimensions also classify the components
of \(\operatorname{Perf}^{[-n,0]}(\kappa)^{\simeq}\).
\end{proof}

Consider now \(C=\kappa[x_1,y_1,x_2,y_2,x_3,y_3]\),
\(X=\operatorname{Spec} C\), \(z_i=x_i y_i\) and
\(g=z_1+z_2+z_3\). Define a complex in degrees \(-2,-1,0\) by
\begin{equation}\label{eq:k-complex}
 \begin{aligned}
 E&=\bigl[C\xrightarrow{v} C^4\xrightarrow{u} C\bigr],\\
 u&=(g,x_1^p,x_2^p,x_3^p),\qquad
 v=(g^{p-1},-y_1^p,-y_2^p,-y_3^p)^{\mathrm t}.
 \end{aligned}
\end{equation}
The composite vanishes in characteristic \(p\). The polynomial
in the next proof also occurs in the divided power obstruction of
\cite[\S4]{langer}.

\begin{proposition}\label{prop:k-raw-failure}
For every \(n\geq2\), the component of \(E\) is missing from the
image of \eqref{eq:k-special}, even Nisnevich locally at the origin.
\end{proposition}

\begin{proof}
Every component of the colimit has a representative at some stage,
since \(\pi_0\) preserves colimits. A representative over a smooth
\(\mathbb Z\)-algebra mapping to \(C\) would give a lift of \(E\)
to \((\mathbb Z/p^2)[x_i,y_i]\) by formal smoothness.
The same reasoning applies after passing to an affine \'etale
neighborhood of the origin. Indeed, such a neighborhood lifts to
an \'etale scheme over the square-zero thickening by nilpotent
invariance of the \'etale site. One can pass to an affine open
of that lift containing the chosen point. Smoothness of the model
algebra over \(\mathbb Z\) then lifts its map to the coordinate
ring of the reduction.

At the origin the displayed free complex is minimal. Any perfect
lift can be made minimal over the lifted local ring by cancelling
unit entries. Its reduction has the same ranks and is chain
isomorphic to the displayed minimal complex. Indeed a homotopy
equivalence between minimal free complexes over a local ring is
an isomorphism modulo the maximal ideal, hence an isomorphism.
Lifting those changes of basis, the two lifted matrices have the
displayed polynomial entries up to corrections divisible by \(p\).

For the polynomial lifts the composite is \(p h\), where
\[
               h=\frac{(z_1+z_2+z_3)^p-\sum_i z_i^p}{p}
                      \ \in\mathbb Z[z_1,z_2,z_3].
\]
The lifted local ring is flat over \(\mathbb Z/p^2\), so the
annihilator of \(p\) is \((p)\). Expanding the composite of the
corrected matrices modulo \(p^2\) shows that a lift requires the
residue of \(h\) to lie in \(I=(g,x_i^p,y_i^p\mid 1\le i\le3)\).
For \(\deg(x_i)=e_i\) and \(\deg(y_i)=-e_i\) in \(\mathbb Z^3\),
the weight-zero part of \(C/I\) is
\[
 \kappa[z_1,z_2,z_3]/(z_1^p,z_2^p,z_3^p,z_1+z_2+z_3)
       \simeq \kappa[z_1,z_2]/(z_1^p,z_2^p).
\]
Indeed weight-zero monomials have identical exponents on each pair.
After substituting \(z_3=-z_1-z_2\) in the integral polynomial \(h\),
the coefficient of \(z_1^{p-1}z_2\) is \((-1)^{p+1}\), nonzero also
for \(p=2\). Thus \(h\) survives in \(C/I\). This quotient is supported
at the origin and the class survives faithfully flat \'etale local
extension. Hence no such lift exists.
\end{proof}

\begin{corollary}\label{cor:k-nis-failure}
For \(i_p:\operatorname{Spec}\mathbb F_p\to\operatorname{Spec}\mathbb Z\)
neither \(\sigma_{i_p}\) nor \(\rho_{i_p}\) is an equivalence in
\(\mathrm{PCatSH}(\mathbb F_p)\). Both still fail after group
completion. The same failures hold after applying
\(L^0_{\mathbb F_p}\), both before and after group completion.
In particular neither \(\mathrm{KGL}\) in \(\mathrm{PCatSH}\)
nor its reflection in \(\mathrm{CatSH}\) is absolute.
\end{corollary}

\begin{proof}
It suffices to prove failure for the group completion of
\(\sigma_{i_p}\), by Proposition~\ref{prop:per-base} and the
equivalence \(g_S(\mathrm{EKGL}_S)\simeq g_S(\mathrm{CatKGL}_S)\).
Use the stalk at the origin of \(X\) on ordinary Nisnevich graphs,
at twist zero. We can compute this stalk before sheafification
by Lemma~\ref{lem:basis}. Equivalently, the stalk functor on
presheaves of spectra inverts the generating Nisnevich diagrams
and all their shifts, by lifting the finite supports over the
henselian local source. By Proposition~\ref{prop:split-kgl},
the target on \(\pi_0\) is the Grothendieck group for direct
sum of connective perfect complexes over the henselian local ring.
Indeed the passage to that ring is a filtered colimit and each
complex, equivalence and homotopy descends to a neighborhood.
By Proposition~\ref{prop:affine-pullback}, every source class
is a finite integral combination of classes pulled back from
smooth \(\mathbb Z\)-algebras, after refining the neighborhood.
Here one uses that \(\pi_0\) on connective spectra preserves
colimits into abelian groups.

For a direct test of cancellation take the quotient of the
henselian local ring by the \(d\)-th power of its maximal ideal,
where \(d>6(p-1)\). This quotient is
\[
 B=\kappa[x_i,y_i]/(x_1,y_1,\ldots,x_3,y_3)^d.
\]
Every pullback occurring in a source class lifts to the flat
thickening
\[
 \widetilde B=(\mathbb Z/p^2)[x_i,y_i]/(x_1,y_1,\ldots,x_3,y_3)^d
\]
by formal smoothness. If the class of \(E\) were in the image,
the equality criterion in the group completion of a monoid
would therefore give
\[
             E_B\oplus N\oplus W\simeq M\oplus W
\]
with \(M,N\) liftable and \(W\) arbitrary. Over \(B\) one may
cancel \(W\). Indeed, pass to minimal bounded free models.
Homotopy equivalences are chain isomorphisms by reduction modulo
the maximal ideal. The category of these models is idempotent
complete, since summands are still minimal and projective modules
are free. Its spaces of chain maps are finite dimensional over
\(\kappa\), so Krull--Schmidt applies.

A direct summand of a liftable perfect complex over \(B\) also
lifts. Take a minimal free model of a lift and lift a basis
change exhibiting the decomposition of its reduction. Both
off-diagonal blocks of the lifted differential have entries
in \((p)\). Their products vanish, so the diagonal block on
\(E_B\) squares to zero and gives a lift. But the obstruction
\(h\) in Proposition~\ref{prop:k-raw-failure} still survives,
since \((x_1,y_1,\ldots,x_3,y_3)^d\subset I\). The identical
matrix calculation over \(\widetilde B\) excludes such a lift.

This argument also excludes any finite direct sum of connective
perfect complexes with \(E\) as a summand from the image on
components after group completion. We use this observation to
pass to \(\mathrm{CatSH}\).

Put \(F=i_p^*\mathrm{KGL}_{\mathbb Z}\) and
\(G=\mathrm{KGL}_{\mathbb F_p}\). Both are periodic, and their
comparison preserves the chosen periodicity classes. Denote the
split zero of Proposition~\ref{loc:split-zero} by
\(d:\mathbf1\to T\). For \(N=F,G\), use multiplication by the
trivial line in twist one to form the endomorphism
\[
 a_N:N\xrightarrow{\,d\otimes 1\,}T\otimes N
                 \xrightarrow{\ \simeq\ }N.
\]
On \(G\) this sends a complex \(M\) to \(M\oplus M[1]\), since
the derived zero of the zero function has underlying module
\(\mathcal O\oplus\mathcal O[1]\). The same construction on
\(F\) is pulled back from the integer base. The comparison
\(F\to G\) intertwines these endomorphisms.

Let \(N'\) be the sequential colimit of \(a_N\) in
\(\mathrm{PCatSH}(\kappa)^{\mathrm{gp}}\). It is also the colimit
in \(\mathrm{PCatSH}(\kappa)\) since the group completion
endofunctor is tensoring with \(\mathbb S\). The periodicity
equivalence is linear over \(N\), and \(a_N\) is multiplication
by a degree-zero element of the commutative algebra \(N\).
Consequently the periodicity equivalence passes to \(N'\).
Under this identification the action of \(d\) on \(N'\) is the
map induced by the transition endomorphism, which is invertible
by cofinality. Thus \(F'\) and \(G'\) are local by
Proposition~\ref{loc:split-zero}. If \(L^0_{\mathbb F_p}\)
inverted \(F\to G\), it would invert \(F'\to G'\) by preservation
of colimits. Locality would imply \(F'\simeq G'\) via this map.

Taking the same stalk commutes with these sequential colimits, by
the presheaf description above. If the image of \([E]\) at the
initial stage of \(G'\) came from \(F'\), at some common stage a
class \(a_G^r[E]\) would come from \(F\). But it is the class
of a finite direct sum of shifts of \(E\) containing \(E\) as
a summand. This contradicts the lifting obstruction. The remaining
claims follow from Proposition~\ref{prop:per-base}, compatibility
of \(L^0\) with pullback, and the formula for group completion
as tensoring with the sphere.
\end{proof}

\section{Eilenberg--Mac Lane coefficients}\label{sec:coefficients}

The realization of the categorical Eilenberg--Mac Lane spectrum
of Definition~\ref{def:motives} and the non-\(\mathbb A^1\)-invariant
motivic cohomology spectrum both belong to \(\mathrm{MS}(S)\). We
construct a comparison, study its fiber and use it to realize
motives with ring coefficients. Throughout this section $S$ is a
classical qcqs scheme. We work integrally unless coefficients are
specified. Recall that \(A_S:\mathrm{MS}(S)\rightleftarrows
\mathrm{SH}(S):j_S\) denotes \(\mathbb A^1\)-localization and its right
adjoint. Here localization is applied after imposing the projective
line formula.

\subsection{The two coefficient spectra}

Let $H\mathbb Z_S^{\mathrm{mot}}$
denote the spectrum representing the weight complexes
$\mathbb Z(i)^{\mathrm{mot}}$ on smooth $S$-schemes. Its construction
uses the graded commutative algebra of motivic complexes and the first
Chern class of $\mathcal O(1)$. The projective bundle formula supplies
the projective-line loop equivalences, compatibly with products, and
elementary blowup excision places the resulting commutative algebra in
$\mathrm{MS}(S)$
\cite[Definition 3.23]{bouis-mixed},
\cite[Theorems 4.7 and 4.18, Corollary 4.20]{bouis-weibel},
\cite[Construction 6.5]{ati}.
Write $H_{\mathrm{top}}(V)$ for the ordinary Eilenberg--Mac Lane
spectrum of an abelian group $V$, acting by spectral scalars.
Since the weight complexes are complexes of abelian groups,
$H\mathbb Z_S^{\mathrm{mot}}$ is an algebra over
$H_{\mathrm{top}}(\mathbb Z)$. Put
\begin{equation}\label{eq:realized-coeff}
 HV_S^{\mathrm{mot}} =
 H\mathbb Z_S^{\mathrm{mot}}
 \otimes_{H_{\mathrm{top}}(\mathbb Z)} H_{\mathrm{top}}(V).
\end{equation}
For a commutative ring $R$ this gives a commutative algebra
$HR_S^{\mathrm{mot}}$. For each morphism $b:T\to S$, naturality of
the complexes, their products and $c_1$ gives a map of algebras
$b^*HR_S^{\mathrm{mot}}\to HR_T^{\mathrm{mot}}$. It is an
equivalence for smooth $b$, by restriction on smooth tests. The
construction below only uses the map for a general $b$.

Write \(HR_S^{\mathrm{SH}}=A_S(HR_S^{\mathrm{mot}})\).
For a motivic spectrum \(D\) we use the grading
\[
 D^{a,b}(X)=\pi_0\operatorname{Map}(M_S(X),D(b)[a]),
\]
where \(D(1)[2]\) is obtained by tensoring with the reduced projective line.

For an abelian group $V$ write $A_{S,V}(X)=\operatorname{LC}(X,V)$
on ordinary framed tests, with the degree transfers of
Section~\ref{sec:coeff}. The additive version of
Definition~\ref{def:motives} gives
\[
 HV_S=\mathbb F\boxtimes J A_{S,V}\in\mathrm{PCatSH}(S).
\]
For a commutative ring $R$, the realization $\Theta_S(HR_S)$
is a commutative algebra. For every morphism $b:T\to S$ we have
\[
 b^*\Theta_S(HR_S)\simeq\Theta_T(HR_T)
\]
by Proposition~\ref{prop:degree-base} and Theorem~\ref{ms:quotient}.
The same base change holds additively by the clopen partition
argument in that proposition.

To compare $\Theta_S(HV_S)$ with \eqref{eq:realized-coeff},
we use the natural equivalence of functors on ordinary framed presheaves
\[
 \Theta_S(\mathbb F\boxtimes J(-))\simeq F_S(-),
\]
where $F_S$ is the Day extension in Proposition~\ref{prop:raw}.
Indeed, on a framed representable with smooth label $Y$ the
left side is computed by the graph telescope of
Theorem~\ref{ms:comparison} at twist zero. Its retraction to
$M_S(Y)$ in Lemma~\ref{lem:graph-telescope} is natural also for
framed arrows. Each stage uses the graph counit followed by
the comparison for the labelled kernel, which commutes with
postcomposition by a framed span. The same construction commutes
with external products, by the product comparison of the
kernels and the origin transitions. Thus the retractions identify
the two functors on the entire framed category, including their
monoidal structures. Both extensions preserve colimits, which proves
the claim. In particular $A_S F_S$ acts on framed tests by the
classical framed suspension spectrum.

\begin{proposition}[Comparison with motivic cohomology]\label{prop:coeffcomparison}
There is a natural map of commutative algebras
\[
 c_{S,R}:\Theta_S(HR_S)\longrightarrow HR_S^{\mathrm{mot}}
\]
for every ordinary commutative ring $R$. It commutes with the
base-change maps and becomes the usual coefficient equivalence in
$\mathrm{SH}(S)$. For every abelian group $V$ the additive comparison
\[
 c_{S,V}:\Theta_S(HV_S)\longrightarrow HV_S^{\mathrm{mot}}
\]
identifies canonically with
$c_{S,\mathbb Z}\otimes_{H_{\mathrm{top}}(\mathbb Z)}H_{\mathrm{top}}(V)$.
In particular, for every prime $p$ and $r\geq1$ we have
\[
 \Theta_S(H\mathbb Z_S)/p^r\simeq \Theta_S(H(\mathbb Z/p^r)_S).
\]
\end{proposition}

\begin{proof}
First take integral coefficients. The space of maps
$M_S(X)\to H\mathbb Z_S^{\mathrm{mot}}$ is the discrete group
$A_{S,\mathbb Z}(X)$. Indeed weight zero is
$R\Gamma_{\mathrm{cdh}}(X,\mathbb Z)$
\cite[Example 4.68]{bouis-mixed}. Its negative cohomology vanishes,
and its degree-zero sections are locally constant functions. For
the latter description one can represent a finite clopen partition
by a map to a finite disjoint union of copies of the base.
Such a partition descends for
Nisnevich covers and for proper completely decomposed covers, since
a surjective proper map is a quotient map on underlying spaces.

The right adjoint of $F_S$ acts on these spaces by framed transfers.
To compute a degree-zero function after a transfer, evaluate at each
$x\in X$. Pull back the correspondence and use the base-change map of
non-\(\mathbb A^1\)-invariant motivic cohomology
under $\operatorname{Spec}\kappa(x)\to S$, then evaluate at the
$\kappa(x)$-point of $X_{\kappa(x)}$. Over a field the restriction
of non-\(\mathbb A^1\)-invariant motivic cohomology to smooth tests is classical
\cite[Corollary 6.4]{elmanto-morrow-equi}, and Proposition~\ref{prop:raw}
gives the classical action after \(\mathbb A^1\)-localization.
In its framed model the transfer of a function is exactly the sum
of the lengths, with residue degrees, on its clopen level sets
\cite[Theorem 21 and Corollary 22]{reconstruction}. This computes
the rank above at $x$, also for a nonreduced support. Discreteness
makes the rank identifications coherent, and the exterior products
are multiplication of functions. Adjunction gives $c_{S,\mathbb Z}$
and its compatibility with change of base.

For the coefficient calculation write $C_X=A_{S,\mathbb Z}(X)$.
It is the filtered colimit of the finite free groups
$\mathbb Z^{\pi}$ over finite clopen partitions $\pi$ of $X$, hence
is flat. There is an identification $A_{S,V}(X)=C_X\otimes_{\mathbb Z}V$
under which every rank transfer is tensored with $V$.
To a connective $H_{\mathrm{top}}(\mathbb Z)$-module $L$ associate
the additive presheaf of spaces
\[
 X\longmapsto\Omega^\infty
 \bigl(H_{\mathrm{top}}(C_X)\otimes_{H_{\mathrm{top}}(\mathbb Z)}L\bigr).
\]
This construction preserves sifted colimits in $L$ and finite sums. These operations are
computed pointwise on additive presheaves for sifted colimits and on
grouplike additive presheaves for finite sums. Since finite coproducts
and sifted colimits generate all colimits, composition with $F_S$
extends by stabilization to a colimit-preserving additive functor
\[
 \operatorname{Mod}_{H_{\mathrm{top}}(\mathbb Z)}(\operatorname{Sp})
 \longrightarrow\mathrm{MS}(S).
\]
It carries $H_{\mathrm{top}}(V)$ to $\Theta_S(HV_S)$ by flatness
of $C_X$. In particular its value on the free module
$H_{\mathrm{top}}(\mathbb Z)$ is $\Theta_S(H\mathbb Z_S)$. The scalar action and the exterior
products induced by $C_X\otimes C_Y\to C_{X\times_S Y}$ therefore give
\[
 \Theta_S(HV_S)\simeq \Theta_S(H\mathbb Z_S)\otimes_{H_{\mathrm{top}}(\mathbb Z)} H_{\mathrm{top}}(V)
\]
with its coefficient pairings. Equivalently, resolve the coefficients
by finite sums and sifted colimits of free modules and extend the
usual pairings from free modules in each variable. This also produces
the $H_{\mathrm{top}}(\mathbb Z)$-algebra structure on $\Theta_S(H\mathbb Z_S)$.
The map from $H_{\mathrm{top}}(\mathbb Z)$ to $H\mathbb Z_S^{\mathrm{mot}}$
obtained by composing with $c_{S,\mathbb Z}$ agrees canonically
with the original scalar map. By the spectral scalar adjunction the two
maps are determined by maps from $H_{\mathrm{top}}(\mathbb Z)$ to the spectrum of sections
of the target on $S$. Its connective cover is $H_{\mathrm{top}}(C_S)$, and the
unital ring map $\mathbb Z\to C_S$ is unique. Extending $c_{S,\mathbb Z}$
by coefficients proves the additive and multiplicative assertions.

Finally $H\mathbb Z_S^{\mathrm{SH}}$ is the absolute motivic
cohomology spectrum in $\mathrm{SH}(S)$. Indeed one can apply
\(\mathbb A^1\)-localization to the weight complexes before forming
the projective-line spectrum, since localization commutes with
the colimit constructing a spectrum from its prespectrum.
Then
\cite[Theorem 6.5]{bouis-mixed} identifies the result with
\(\mathbb A^1\)-invariant motivic cohomology and
\cite[Remark 4.14 and Corollary 9.7]{bem-a1} identifies its
spectrum with Spitzweck's. These identifications preserve $c_1$ and
products. The map $A_S(c_{S,\mathbb Z})$ is the rank comparison
on framed tests. To identify the map, both sides after localization
are absolute, so one can pull back from $\operatorname{Spec}\mathbb Z$.
On its smooth tests weight zero is the discrete group of locally
constant integers in the underlying infinite loop space. The map
on these groups preserves the unit and clopen decompositions,
hence is the canonical rank comparison. Framed adjunction now
identifies the map with the equivalence of
\cite[Theorem 21 and Corollary 22]{reconstruction}. Localization and
coefficient extension commute, proving the result for all $V$.
\end{proof}

\subsection{The rational comparison}

Put $S_0=\operatorname{Spec}\mathbb Z$, $b:S\to S_0$, and
write $\mathbf1_{S,\mathbb Q}^{+}$ for the rational plus unit. Rational non-\(\mathbb A^1\)-invariant motivic cohomology represents the Adams pieces of algebraic $K$-theory,
compatibly with products and the Tate twist
\cite[Corollaries 4.56 and 4.60]{bouis-mixed}. Hence
the zeroth Adams summand, with its projective-line structure
obtained by shifting weights, identifies
$H\mathbb Q_S^{\mathrm{mot}}$ with the rational plus unit
\cite[Proposition 9.13 and Remark 9.20]{ati},
\cite[Corollary 6.3]{sphere}. In particular this target is cartesian.

\begin{lemma}[The splitting over the arithmetic ground]\label{lem:ground-coefficient}
The rational comparison at $S_0$ has a canonical section.
It is an equivalence if and only if $\Theta_{S_0}(H\mathbb Q_{S_0})$ is lisse,
that is, a colimit of dualizable objects in rational motivic spectra.
\end{lemma}
\begin{proof}

First the source belongs to the rational plus summand.
Indeed the rank of the direct image of the structure sheaf
defines an algebra map
\(\mathrm{FSyn}_S\to H\mathbb Q_S\) by the tower formula for
finite locally free ranks in Section~\ref{sec:coeff}.
Realization and Theorem~\ref{thm:thom-origin} make
\(\Theta_S(H\mathbb Q_S)\) an algebra over rational cobordism.
The automorphism of the trivial line given by
\(-1\) acts trivially on the Thom object of that line after
extension to cobordism, by naturality of the orientation under
bundle isomorphisms. Thus the involution
\(\langle-1\rangle\) acts as the identity on this module,
which is exactly the rational plus condition.
At \(S=S_0\) the unit of \(\Theta_{S_0}(H\mathbb Q_{S_0})\)
supplies a section of the comparison to \(\mathbf1_{S_0,\mathbb Q}^{+}\). The rational plus unit at $S_0$ is \(\mathbb A^1\)-local.
Indeed it is a retract of the rational spectrum representing
nonconnective algebraic $K$-theory by the Adams decomposition.
On smooth affine tests over $S_0$ this spectrum satisfies
\(\mathbb A^1\)-invariance in every twist by periodicity and
homotopy invariance of $K$-theory for regular noetherian rings.
If $P$ is dualizable in the rational plus summand, maps from an
acyclic $C$ in this summand to $P$ are maps from
$C\otimes P^\vee$ to its unit, so $P$ is local too. Projection
to the plus summand preserves dualizability as a functor to that
summand. Since local objects are closed under colimits
\cite[Proposition 6.1]{ati}, a lisse source lying in the
plus summand is local. Now apply Proposition~\ref{prop:coeffcomparison}.
Conversely the rational plus unit is a dualizable retract of
the rational unit.
\end{proof}

\begin{proposition}[The rational summand]\label{prop:rational-summand}
On underlying spectra there is a natural splitting
\[
 \Theta_S(H\mathbb Q_S)\simeq \mathbf1_{S,\mathbb Q}^{+}\oplus b^*\operatorname{fib}(c_{S_0,\mathbb Q})
\]
in which $c_{S,\mathbb Q}$ is projection. In particular the rational
comparison is an equivalence for all classical qcqs schemes if and only if it
is an equivalence over $S_0$.
\end{proposition}
\begin{proof}
Both algebras and their comparison are cartesian at rational
coefficients. Pull back the splitting of
Lemma~\ref{lem:ground-coefficient}.
\end{proof}

\begin{conjecture}[Integral realization of the categorical Eilenberg--Mac Lane spectrum]\label{conj:coeff}
For every classical qcqs scheme $S$, the canonical map of algebras
\[
 c_{S,\mathbb Z}:\Theta_S(H\mathbb Z_S)\longrightarrow
                         H\mathbb Z_S^{\mathrm{mot}}
\]
is an equivalence.
\end{conjecture}
By Proposition~\ref{prop:coeffcomparison}, the conjecture implies
the same comparison for every ordinary commutative ring by
derived extension of coefficients.

\begin{example}[A unit on the dual numbers]\label{ex:dual-number-coefficients}
Let $A=\mathbb F_p[\varepsilon]/(\varepsilon^2)$ and $S=\operatorname{Spec}A$.
The unit $1+\varepsilon t$ on $\mathbb A^1_S$ gives a class in
$H^{1,1}_{\mathrm{mot}}(\mathbb A^1_S;\mathbb F_p)$ outside the image
from $S$. It lifts to a class in $\Theta_S(H(\mathbb F_p)_S)^{1,1}(\mathbb A^1_S)$
with the same property. Indeed, in integral weight one the class of
a unit is its usual class in $\mathcal O^\times$
\cite[Example 2.15]{bouis-weibel}. Reduction modulo $p$ embeds
$\mathcal O^\times/(\mathcal O^\times)^p$ into degree $(1,1)$.
Evaluating at $0$ and $1$ gives distinct classes, since
$1+\varepsilon$ is not a $p$th power in $A^\times$.

For the lift, the Bass retraction from the pointed multiplicative
group to $\Sigma^{-1}(\mathbb P^1,\infty)$ assigns to every unit $u$
a spherical symbol $[u]$ of degree $(1,1)$
\cite[Section 3]{sphere}. Compose it with the unit of $\Theta_S(H(\mathbb F_p)_S)$.
Its image under $c_{S,\mathbb F_p}$ is the class of $u$, with the
sign fixed by the coordinate class. Evaluate first on the coordinate of
$\mathbb G_{m,\mathbb Z}$, where non-\(\mathbb A^1\)-invariant motivic cohomology is classical
\cite[Theorem 6.1]{bouis-kundu} and the Bass symbol represents the
coordinate, then pull back. This proves the assertion, including
$p=2$. In particular the coefficient comparison sees a nonzero
failure of \(\mathbb A^1\)-invariance on both sides.
\end{example}

\paragraph{Base change on singular schemes.}
There is a useful sufficient condition for the non-\(\mathbb A^1\)-invariant motivic cohomology spectrum over $S$ to be pulled back from $S_0$. Suppose $S$ is
noetherian of finite dimension and every henselian local ring $B$ of
a smooth $S$-scheme satisfies
$H^j_{\mathrm{mot}}(B,\mathbb Z(i))=0$ for $j>i$, $i\geq0$.
Then $b^*H\mathbb Z_{S_0}^{\mathrm{mot}}\to
H\mathbb Z_S^{\mathrm{mot}}$ is an equivalence.
Indeed, on affine tests, levelwise pullback of a projective-line
prespectrum is ordinary graph left Kan extension followed by
localization and spectrification. In weight $i$ the input over $S_0$
is the classical complex by \cite[Theorem 6.1]{bouis-kundu}.
A map from an affine test into the base change of a smooth affine
$S_0$-scheme is exactly a map into that scheme over $S_0$.
Consequently the left Kan extension is the lisse complex
$\mathbb Z(i)^{\mathrm{lisse}}$. Its map to the non-\(\mathbb A^1\)-invariant motivic cohomology complex on
a local ring $B$ identifies with the inclusion of the truncation
$\tau^{\leq i}\mathbb Z(i)^{\mathrm{mot}}(B)$
\cite[Definition 2.1 and Corollary 2.12]{bouis-weibel}.
The two complexes are finitary, so the hypothesis checks this map
on Nisnevich stalks of each smooth test. Those tests are noetherian
of finite dimension. Nisnevich descent therefore gives equality of
the sheafified levels, and stabilization gives the assertion.

The condition holds for regular noetherian equicharacteristic
schemes and their nilpotent thickenings. Apply
\cite[Theorem 9.2]{elmanto-morrow-equi} to their smooth local
rings, and \cite[Lemma 3.26]{bouis-weibel} to the relative motivic
complex of a local nil ideal. It also holds for finite-type curves
over a field. For a reduced curve take its finite normalization,
isomorphic off a finite closed set. After base change to $B$ the
normalization is a finite product of henselian local schemes.
These factors are essentially ind-smooth over the regular
normalization. The reduced center and its inverse image are finite
unions of spectra of fields before base change. Their smooth
henselian local rings are regular. Their infinitesimal thickenings
still have complexes in degrees at most $i$ by \cite[Lemma 3.26]{bouis-weibel}.
Pro-cdh descent \cite[Theorem 3.23]{bouis-weibel} gives a weakly
cartesian square for the normalization and the two systems of
thickenings. Its exact sequence of pro-cohomology groups gives
$H^j_{\mathrm{mot}}(B,\mathbb Z(i))=0$ for $j>i+1$, since the term
from $B$ is a constant pro-group.
Degree $i+1$ vanishes for a henselian local ring also when $i=0$
\cite[Corollary 2.10]{bouis-weibel}. A final application of \cite[Lemma 3.26]{bouis-weibel}
includes nonreduced curves. In these cases cartesianness of the
target reduces the coefficient comparison to the pullback of the
comparison over $S_0$. Its fiber there still has to be determined.

\clearpage
\section{Realization of categorical motives with coefficients}\label{sec:modules}

Fix an ordinary commutative ring $R$. The stability assertion and
realization into modules over $\Theta_S(HR_S)$ hold for every
derived base. Statements about $HR_S^{\mathrm{mot}}$ concern
classical bases.

\begin{lemma}[Stability with ring coefficients]\label{lem:module-stability}
For $S\in\mathrm{dSch}$ the category $\mathrm{PCatDM}(S,R)$ is stable.
Its monoidal product has a canonical symmetric refinement, and
ordinary stabilization induces a symmetric monoidal equivalence
\begin{equation}\label{eq:stabilized-modules}
 \mathrm{PCatDM}(S,R)\simeq
     \operatorname{Mod}_{g_S(HR_S)}(\mathrm{PCatSH}(S)^{\mathrm{gp}}).
\end{equation}
\end{lemma}
\begin{proof}
We use left modules in $\mathrm{PCatSH}(S)$ as in
Theorem~\ref{thm:modules}. The constant functions of value $1$ and $-1$ in $A_{S,R}(S)$
give elements of the coefficient algebra by induction. They sum
to zero and the first acts by the identity on every module by
Theorem~\ref{thm:modules}. Thus multiplication by $-1$ supplies
an additive inverse to the identity of the underlying object.
Postcomposing gives inverses in every mapping monoid, so the
underlying object is grouplike.

By Proposition~\ref{prop:group-completion} the reflection $g_S$
is smashing. In particular $HR_S$ itself is grouplike and tensoring
any grouplike object with it stays in this full subcategory.
The module monad of Theorem~\ref{thm:modules} restricts there to
tensoring with $g_S(HR_S)$. Fullness identifies module actions and
all their coherences. This proves \eqref{eq:stabilized-modules}.
The right side is a category of modules over a commutative algebra
in a stable symmetric monoidal category, so there we use
$\operatorname{Mod}$ for its module category. The relative tensors
agree by the two-sided bar construction since $g_S$ is monoidal
and preserves colimits. In particular stabilization acts by the
identity, and the equivalence persists after any extension of
spectral scalars.
\end{proof}

Let $U_S$ be the fully faithful right adjoint of the restriction
of $\Theta_S$ to $\mathrm{PCatSH}(S)^{\mathrm{gp}}$.

\begin{proposition}[Reflection onto modules over \(\Theta_S(HR_S)\)]
\label{prop:rank-module-reflection}
For every $S\in\mathrm{dSch}$ realization induces a symmetric
monoidal reflective localization
\[
 \mathrm{PCatDM}(S,R)\longrightarrow
           \operatorname{Mod}_{\Theta_S(HR_S)}(\mathrm{MS}(S)).
\]
A module lies in the image of the right adjoint precisely when
its underlying object satisfies \eqref{ms:pbf} in every twist.
\end{proposition}
\begin{proof}
Use \eqref{eq:stabilized-modules} and apply $\Theta_S$ to the
module and its action. The right adjoint has underlying functor
$U_S$, with the action obtained by lax monoidality and restriction
along $g_S(HR_S)\to U_S\Theta_S(HR_S)$. The adjunction holds on free
modules and therefore on all modules by the free module resolution.
Its counit is invertible on underlying objects by
Theorem~\ref{ms:quotient}, hence on modules. The unit is an
equivalence exactly when it is so on underlying objects, giving
the asserted criterion.
\end{proof}

\begin{theorem}[Realization with motivic cohomology coefficients]\label{thm:coefficient-modules}
For every classical qcqs $S$ and every commutative ring $R$ there is a strong
symmetric monoidal left adjoint
\[
 \Theta_{S,R}:\mathrm{PCatDM}(S,R)\longrightarrow
     \operatorname{Mod}_{HR_S^{\mathrm{mot}}}(\mathrm{MS}(S)).
\]
It carries the free $R$-premotive of a smooth $X/S$ to
$HR_S^{\mathrm{mot}}\otimes M_S(X)$ and respects Tate twists.
\end{theorem}
\begin{proof}
Compose the reflection of Proposition~\ref{prop:rank-module-reflection}
with extension of scalars along $c_{S,R}$. Under
\eqref{eq:stabilized-modules} define
\begin{equation}\label{eq:module-functor}
 \Theta_{S,R}(N)=HR_S^{\mathrm{mot}}\otimes_{\Theta_S(HR_S)}
                              \Theta_S(N).
\end{equation}
In this formula $\Theta_S(N)$ denotes the realization of the
underlying spectrum, equipped with the action obtained by applying
$\Theta_S$ to the $g_S(HR_S)$-action. Realization preserves colimits and relative tensor products by their
bar constructions. Extension of scalars has the same properties.
The right adjoint first restricts scalars along $c_{S,R}$, then
applies the lax monoidal right adjoint of realization with its
induced module action. The formula on free premotives follows by applying
the two functors to a free module, and monoidality gives the twists.
For a change of base use pullback followed by extension along
$b^*HR_S^{\mathrm{mot}}\to HR_T^{\mathrm{mot}}$. Compatibility
follows from transitivity of relative tensors and naturality of
$c_{S,R}$.
\end{proof}

\begin{corollary}\label{cor:localized-realization}
For an ordinary commutative ring \(R\), \(\mathrm{CatDM}(S,R)\)
is stable and the realization of
Proposition~\ref{prop:rank-module-reflection} factors as
\[
 \mathrm{PCatDM}(S,R)\xrightarrow{L^0_{S,R}}\mathrm{CatDM}(S,R)
 \longrightarrow\operatorname{Mod}_{\Theta_S(HR_S)}(\mathrm{MS}(S)).
\]
The second arrow is a symmetric monoidal reflection. Over a
classical base the realization with coefficients in \(HR_S^{\mathrm{mot}}\)
factors through the same category of categorical motives.
\end{corollary}
\begin{proof}
By Lemma~\ref{lem:module-stability} the source is stable and
symmetric monoidal. Its monoidal localization inherits the
symmetry, since the tensor product and its symmetries descend
along the localization in each variable. The target of
\(L^0_{S,R}\) is pointed by the description of local objects in
Proposition~\ref{prop:module-local}. Its suspension is tensoring
with the image of the suspension of the unit, which is invertible.
This proves stability. The right adjoint of realization with coefficients in \(\Theta_S(HR_S)\)
has underlying objects in the image of the right adjoint of
\(\Theta_S\). They are local for \(L_S^0\) by
Theorem~\ref{ms:quotient}. Proposition~\ref{prop:module-local}
therefore factors this fully faithful right adjoint through
\(i_{S,R}\). Passing to left adjoints gives the stated factorization.
For coefficients in \(HR_S^{\mathrm{mot}}\) follow the second arrow by extension
of scalars along \(c_{S,R}\).
\end{proof}

\subsection{The counit with coefficients}

\begin{theorem}[Reflectivity with coefficients]\label{prop:module-localization}
For a classical qcqs scheme $S$, the
functor $\Theta_{S,R}$ is a reflective localization exactly when
\begin{equation}\label{eq:coefficient-epimorphism}
 \mu_{S,R}: HR_S^{\mathrm{mot}}\otimes_{\Theta_S(HR_S)}HR_S^{\mathrm{mot}}
               \longrightarrow HR_S^{\mathrm{mot}}
\end{equation}
is an equivalence.
\end{theorem}
\begin{proof}
By Proposition~\ref{prop:rank-module-reflection}, the right adjoint
of the composite is fully faithful precisely when restriction
along $c_{S,R}$ is fully faithful. On a target module $N$
the latter counit is
\[
 (HR_S^{\mathrm{mot}}\otimes_{\Theta_S(HR_S)}HR_S^{\mathrm{mot}})
       \otimes_{HR_S^{\mathrm{mot}}} N\longrightarrow N.
\]
Testing at the free rank-one module proves necessity, and the formula
proves sufficiency. By Proposition~\ref{prop:coeffcomparison} the
comparison and both coefficient algebras are obtained by extension
of scalars from $\mathbb Z$. The two-sided bar construction then identifies
$\mu_{S,R}$ with $\mu_{S,\mathbb Z}\otimes_{H_{\mathrm{top}}(\mathbb Z)} H_{\mathrm{top}}(R)$.
\end{proof}

\begin{example}[A split augmentation and its relative tensor product]
Work in rational motivic spectra over \(S=\operatorname{Spec}\mathbb Q\).
Write \(K\) for the rational unit and put
\(I=\operatorname{cofib}(\mathbf1\to M_S(\mathbb A^1_S))_{\mathbb Q}\)
using the zero section.
Lemma~\ref{lem:affine-line-ideal} and Proposition~\ref{prop:hh}
give $I\ne0$ and $A_S I=0$. The augmentation of the free algebra
$L=\operatorname{Sym}_{K}(I)$ to $K$ splits by its unit, and
becomes an equivalence under $A_S$. Nevertheless
\[
 K\otimes_L K\simeq\operatorname{Sym}_{K}(\Sigma I),
\]
since the free algebra functor preserves the pushout
$0\leftarrow I\to0$. The first symmetric power $\Sigma I$ is a
nonzero summand in the fiber of multiplication. Thus splitting an
augmentation and computing its derived self-tensor are independent
steps.
\end{example}

\begin{corollary}[A sufficient condition on the coefficient unit]
\label{cor:categorical-coefficient-in-image}
Suppose that after a symmetric monoidal localization of spectral
scalars the realization on modules over \(\mathrm{MGL}_S\)
is an equivalence onto modules over \(\mathrm{MGL}^{\mathrm{MS}}_S\). Then, with
these same scalars, the algebra unit
\[
                 g_S(HR_S)\longrightarrow U_S \Theta_S(HR_S)
\]
is an equivalence for every ordinary commutative ring $R$.
\end{corollary}
\begin{proof}
On ordinary framed tests the assignment
\[
 (f:W\to X)\longmapsto
      \operatorname{rk}(f_*\mathcal O_W)\,1_R
                 \quad\text{in } A_{S,R}(X)
\]
is a morphism of commutative Day algebras from the finite syntomic
presheaf. Ranks commute with pullback, multiply under exterior
products and add under disjoint unions. Compatibility with framed
transfers is the tower formula in Section~\ref{sec:coeff}.
Applying $J$, adjoining categorical coefficients and taking group
completion thus gives $g_S(HR_S)$ an \(\mathrm{MGL}_S\)-action.
After extension of spectral scalars the module unit is invertible
by hypothesis. The right adjoint on modules is computed on
underlying objects as in Proposition~\ref{prop:rank-module-reflection},
so forgetting the action proves the assertion. This unit concerns
locality of the source. The comparison $c_{S,R}$ of the two
realized algebras is the separate question in
Conjecture~\ref{conj:coeff}.
\end{proof}
\clearpage

\part{Boolean motives and change of field}
\section{Boolean motives and the Tate grading}\label{sec:boolean}

Let \(\mathbb B=\{0,1\}\) be the Boolean semiring, with \(1+1=1\).
A \(\mathbb B\)-semimodule is a join semilattice with zero.
We write \(u\vee v\) for the sum and \(u\leq v\) if \(u\vee v=v\).
We first compute mapping modules between smooth premotives in
\(\mathrm{PCatDM}(S,\mathbb B)\). Locality of the Boolean unit
then gives the computation in \(\mathrm{CatDM}(S,\mathbb B)\).
In degree zero the maps to the unit are clopen subsets. In
positive degrees we describe the generators and relations on a
henselian local source and exhibit distinct classes of full
support. Section~\ref{sec:closed} gives a dimension bound on
supports over a field.

Write \(\mathbb B_S^{\mathrm{pre}}=M_{\mathbb B}^{\mathrm{pre}}(S,0)\) for the unit of
\(\mathrm{PCatDM}(S,\mathbb B)\). Its geometric counterpart is
\(H^{\mathrm{geom}}_{S,\mathbb B}=m_{\mathbb B}(S,0)\). Put
\(\tau_{\mathbb B}=m_{\mathbb B}(S,1)\). The derived zero locus of the
zero function on \(S\), with its equation framing, gives a map
\[
                   d:H^{\mathrm{geom}}_{S,\mathbb B}\longrightarrow\tau_{\mathbb B}.
\]
We use \(d\) also for its exterior product with \(\mathbb F\).
Composing with the appropriate tensor translate of \(d\) appends
one zero equation to a correspondence. We call it the \emph{split zero}.

\subsection{The degree relation}

\begin{lemma}\label{lem:boolean-action}
A geometric Boolean motive is equivalently an additive presheaf of
join semilattices with zero on \(\mathrm{Corr}^{\mathrm{tw}}(S)\)
satisfying the graph relations and the following degree relation.
For every framed finite syntomic \(p:W\to U\) and every twist on
\(U\), the span
\begin{equation}\label{eq:boolean-degree}
       [U\xleftarrow{p}W\xrightarrow{p}U]
        =[U\leftarrow U_+\to U]
\end{equation}
acts as the indicated clopen projector, where \(U_+\) is the locus
of positive rank of \(p_*\mathcal O_W\). Both legs on the right
are the inclusion. The twist is pulled back along \(p\) in the
framing on the left. All geometric mapping spaces are discrete.
\end{lemma}

\begin{proof}
First consider modules before graph localization, over the
algebra \(j_!A_{S,\mathbb B}\). For a twisted test \(V\) let
\(J_V\) be the free module on its representable. The value of a
module at \(V\) is the space of module maps out of \(J_V\).
To act on finite sums of \(J_V\), compose \(\operatorname{const}_{S,\mathbb B}\)
of Lemma~\ref{lem:change-degree} with extension of modules along
\(j_!\), then tensor over \(j_!A_{S,\mathbb B}\) with \(J_V\).
This sends finite free Boolean modules to the corresponding sums
of \(J_V\) and matrices to matrices of constant scalars.
Applying maps into the given module defines a product-preserving
presheaf on finite free Boolean modules, hence an animated Boolean
semimodule. Such a semimodule is discrete.
Indeed, model it by a simplicial join semilattice, using a simplicial
resolution by free semimodules. Realization commutes with finite products and gives a topological
semilattice representing the underlying space. At a vertex \(x\),
joining with \(x\)
induces an idempotent endomorphism \(b\) of every positive homotopy
group. Both inclusions of the factors of the join induce \(b\).
The diagonal identity \(v\vee v=v\) therefore gives
\(g=b(g)b(g)\) in the homotopy group. Thus \(b\) is surjective
and hence the identity. Now \(g=g^2\) implies \(g=1\).

Thus the underlying presheaf factors through the homotopy category
of correspondences and takes values in sets. Its transfers preserve
joins, since the scalar action is natural in \(V\). Conversely, in
an additive semilattice-valued presheaf, addition of spans acts by
pointwise join by the diagonal and fold formula for biproducts.

The Day action on a presheaf \(E\) is specified by the operations
\[
 \operatorname{LC}(U,\mathbb B)\times E(V,\gamma)
 \longrightarrow E(U\times_S V,\operatorname{pr}_V^*\gamma)
\]
natural in the ordinary framed variable \(U\) and the twisted
variable \((V,\gamma)\). This follows by the left Kan extension
adjunction in the coefficient variable. By unitality and disjoint
union the operation is pullback on the one-locus of the coefficient
and zero on its complement. The degree identity of
Lemma~\ref{lem:degree} gives \eqref{eq:boolean-degree}.
Conversely, pull a clopen one-locus back to the support of a
framed span into \(U\). The restriction of the finite syntomic
leg to that clopen is finite syntomic. The degree relation for
this restriction, after product with \(V\), is exactly naturality
of the specified operation in \(U\). Naturality in \(V\) follows
by base change, and the multiplication law is intersection of
clopens. This describes the unique action and every map preserving
the transfers and finite joins respects it. The module description
in Theorem~\ref{thm:modules} imposes the graph conditions on the
underlying presheaves. Mapping spaces are discrete since maps
into a discrete presheaf form a set and the module
mapping space is a limit of such spaces, by the free-module
resolution. The same argument for iterated Day actions shows that
the identities for the unit and multiplication supply the coherences.
\end{proof}

In particular a loop changing the framing of an identity acts
trivially. A path from a virtual bundle to its rank thus induces
an isomorphism of Boolean motives independent of the path.
These isomorphisms exist Zariski locally and glue by descent.
For a twist of variable rank use the finite biproduct decomposition
over the clopen rank strata.

\begin{lemma}\label{lem:boolean-etale}
The values of a geometric Boolean motive on each fixed integer
level satisfy \'etale descent over every quasi-compact quasi-separated
base.
\end{lemma}

\begin{proof}
One can apply the truncated assertion of Theorem~\ref{thm:etale}.
Here there is also a direct argument. For a finite \'etale
surjection \(p\), the transfer with its canonical framing satisfies
\(p_*p^*=1\) by \eqref{eq:boolean-degree}. For a section with
equal pullbacks to the fiber square, the same relation and base
change give \(p^*p_*s=s\). This proves descent for such covers.
Nisnevich locally an \'etale covering family admits a refinement
by a finite \'etale surjection. Indeed at a henselian local base
choose a point above the closed point with finite separable residue
extension. Lift that extension to a finite \'etale algebra and
use henselianity to lift the point. The resulting data descend
to a Nisnevich neighborhood. Uniqueness on these refinements and
Nisnevich descent give the assertion.
\end{proof}

\subsection{The categorical mapping module}

For a join semilattice \(D\) with zero, \(H_{\mathrm{cat}}(D)=B^\infty D\)
is the categorical Eilenberg--Mac Lane object of the discrete
symmetric monoidal category \((D,\vee)\). Its degree zero is the
discrete category on \(D\), and its degree \(r\) is the \(r\)-fold
categorical delooping \(B^rD\). In particular
\(\operatorname{Map}_{\mathrm{CatSp}}(\mathbb F,H_{\mathrm{cat}}(D))\simeq D\)
by the suspension and delooping adjunctions
\cite[Proposition~3.3.7 and Example~3.3.10]{catsp}.

By \eqref{eq:base-coefficient-action}, \(\mathrm{PCatDM}(S,\mathbb B)\)
is tensored on the right over right \(H_{\mathrm{cat}}(\mathbb B)\)-modules in \(\mathrm{CatSp}\).
Denote these tensors by \(\triangleleft\) and write
\([P,Q]_{H_{\mathrm{cat}}(\mathbb B)}\) for the module representing
\(V\mapsto\operatorname{Map}(P\mathbin{\triangleleft}V,Q)\).
In particular the free module on \(K\) acts on
\(\mathbb F\boxtimes u\) by \(K\boxtimes u\).

\begin{lemma}\label{lem:boolean-coeff}
For \(u,v\in\mathcal G(S,\mathbb B)\) there is a natural equivalence
of right \(H_{\mathrm{cat}}(\mathbb B)\)-modules
\[
 [\mathbb F\boxtimes u,\mathbb F\boxtimes v]_{H_{\mathrm{cat}}(\mathbb B)}
 \simeq H_{\mathrm{cat}}\bigl(\operatorname{Hom}_{\mathcal G(S,\mathbb B)}(u,v)\bigr).
\]
The Boolean scalar action on the right is the usual one on a
join semilattice.
\end{lemma}

\begin{proof}
Use the presentation of
\(\mathrm{CatSp}\otimes\mathcal G(S,\mathbb B)\) by functors
\(\mathcal G(S,\mathbb B)^{\mathrm{op}}\to\mathrm{CatSp}\)
carrying colimits of the geometric variable to limits. In this
presentation, for any \(K\in\mathrm{CatSp}\),
\[
 \operatorname{Map}_{\mathrm{PCatDM}(S,\mathbb B)}(K\boxtimes U,E)
 \simeq\operatorname{Map}_{\mathrm{CatSp}}(K,E(U)).
\]
Indeed the tensor product identifies \(E\) with the separately
limit-preserving space-valued functor on the opposite factors
obtained by mapping the universal exterior products into \(E\).
Currying in the scalar variable gives the displayed formula.
We claim
that the functor for \(\mathbb F\boxtimes v\) is
\[
 U\longmapsto H_{\mathrm{cat}}\bigl(\operatorname{Hom}_{\mathcal G(S,\mathbb B)}(U,v)\bigr).
\]
First \(H_{\mathrm{cat}}\) preserves limits of join semilattices. For \(r>0\)
the strict \(r\)-category \(B^rD\) has one cell in every dimension
below \(r\), and \(D\) as its \(r\)-cells. Every equivalence cell
is an identity, since only zero is invertible for join. Its iterated
nerve is complete and levelwise discrete, with entries finite
powers of \(D\). Limits of complete nerves and limits of categorical
spectra are computed levelwise. This proves the limit assertion,
including degree zero.

For a functor \(E\) in this presentation,
\(\operatorname{Map}_{\mathrm{CatSp}}(\mathbb F,E(U))\) is a
discrete Boolean semimodule. Indeed, the finite powers of \(U\)
carry the Boolean matrices, and taking coproducts to products
gives an animated Boolean semimodule, to which the argument of
Lemma~\ref{lem:boolean-action} applies. Its join agrees with the
addition from semiadditivity by the biproduct formula. By the
delooping adjunction,
\[
 \operatorname{Map}_{\mathrm{CatSp}}(H_{\mathrm{cat}}(D),E(U))
 \simeq
 \operatorname{Hom}_{\mathbb B}
  \bigl(D,\operatorname{Map}_{\mathrm{CatSp}}(\mathbb F,E(U))\bigr).
\]
A strong symmetric monoidal functor out of the discrete \(D\)
lands in the indicated core, including its monoidal coherences.
Apply this with \(D=\operatorname{Hom}_{\mathcal G(S,\mathbb B)}(U,v)\).
By Yoneda, natural transformations are determined by the image of
\(\mathrm{id}_v\), and every choice gives maps preserving joins
by functoriality for biproducts. This proves the exterior universal
property, hence the claim.

Put \(D=\operatorname{Hom}_{\mathcal G(S,\mathbb B)}(u,v)\).
For \(K\in\mathrm{CatSp}\), maps from the free right scalar module
on \(K\) into the mapping module form the space
\[
 \operatorname{Map}_{\mathrm{PCatDM}(S,\mathbb B)}
  (K\boxtimes u,\mathbb F\boxtimes v)
 \simeq\operatorname{Map}_{\mathrm{CatSp}}(K,H_{\mathrm{cat}}(D)).
\]
Naturality in \(K\) identifies its underlying spectrum with \(H_{\mathrm{cat}}(D)\).
The action on
\(H_{\mathrm{cat}}(D)\) is uniquely determined by additivity and the unit. Indeed
maps \(H_{\mathrm{cat}}(D)\otimes_{\mathrm{Gray}}H_{\mathrm{cat}}(\mathbb B)\to H_{\mathrm{cat}}(D)\) are biadditive
maps \(D\times\mathbb B\to D\) with discrete mapping space by
monoidality of the coefficient functor and the delooping adjunction.
The same holds for iterated actions. The free-module resolution
therefore extends the calculation to all scalar modules.
\end{proof}

\subsection{A presentation in each degree}

For \(n<0\) put \(C_n(X,Y)=0\), the one-element semilattice.
For \(n\geq0\) use the full category of tests \((U,i)\) for
\(0\leq i\leq n\), allowing finite sums. Take the free join
semilattice with zero on the components of each space of spans.
Impose disjoint union as join and the empty span as zero. Extend
composition by distributivity and divide by the least congruence
for joins and composition containing \eqref{eq:boolean-degree}.
Denote the resulting category by \(\mathcal D_n(S)\) and write
\(\mathcal D_{\mathbb Z}(S)\) if all integer levels are allowed.
Both are enriched in join semilattices. A presheaf on these
categories will mean an enriched functor from the opposite
category to join semilattices with zero. In particular a join
of arrows acts by the pointwise join of their actions.

The inclusion of levels induces a fully faithful functor
\(\mathcal D_n(S)\to\mathcal D_{\mathbb Z}(S)\). Indeed, projection
onto the summands in \([0,n]\) defines a retraction functor.
By Lemma~\ref{lem:rank}, in multiplying two matrices an intermediate
summand outside this interval contributes zero to every retained
entry. The projection respects the degree relation, which is
diagonal in the ranks. This proves faithfulness, and fullness
follows from the generators of each semilattice of arrows.

In additive presheaves of join semilattices on \(\mathcal D_n(S)\),
let \(L_{\mathrm{gr}}\) impose unique gluing for Nisnevich
distinguished squares
at each level, with all smooth parameters. Define
\begin{equation}\label{eq:boolean-presentation}
 C_n(X,Y)=
 \bigl(L_{\mathrm{gr}}\mathcal D_n(S)(-,(Y,n))\bigr)(X,0).
\end{equation}
This uses only the indicated interval of integers. The category
before reflection is a category of many-sorted algebras with
finitary operations, given by joins, zero and precomposition.
Finite biproducts are automatically preserved by the biproduct
identities. The subcategory determined by unique gluing is a
reflection in ordinary categories and also in \(\infty\)-categories,
since all mapping spaces are discrete. Explicitly, for a square with ambient
test \(U\), pieces \(V,W\) and overlap \(E\), use the map of
representables \(h_V\amalg_{h_E}h_W\to h_U\) in this presheaf
category. For every matching pair adjoin an extension by pushout.
Identify any two extensions of the same pair by coequalizers.
Repeat these two operations and take the sequential colimit.
The representables and the displayed pushouts are finitely presented,
since filtered colimits commute with finite limits of semilattices.
Thus every matching pair and every equality of restrictions occurs
at a finite stage. Maps into a local object are unchanged at each
step. This proves the stated description of the reflection.

\begin{theorem}[Mapping modules of Boolean premotives]\label{thm:boolean-hom}
For smooth tests \(X,Y\) and integers \(a,b\), the mapping
module in \(\mathrm{PCatDM}(S,\mathbb B)\) admits an equivalence
of right \(H_{\mathrm{cat}}(\mathbb B)\)-modules
\[
 [M_{\mathbb B}^{\mathrm{pre}}(X,a),M_{\mathbb B}^{\mathrm{pre}}(Y,b)]_{H_{\mathrm{cat}}(\mathbb B)}
        \simeq H_{\mathrm{cat}}(C_{b-a}(X,Y)).
\]
The ordinary mapping space is the discrete set \(C_{b-a}(X,Y)\).
For virtual twists one takes the ranks on the clopen pieces and
uses the finite biproduct decomposition.
\end{theorem}

\begin{proof}
By Lemma~\ref{lem:boolean-coeff} it suffices to compute the
geometric Hom. Translate both twists by \(-a\). The description
of Lemma~\ref{lem:boolean-action} applies on integer tests by
Lemma~\ref{lem:basis} and the independence of paths to the rank.
By Lemma~\ref{lem:rank} a nonempty span from level \(i\) to level
\(j\) requires \(i\leq j\). As in Lemma~\ref{lem:interval}, extension
by zero above \(n=b-a\) is left Kan extension from levels at most
\(n\) and preserves graph locality. Thus the free local object
on \((Y,n)\) is zero above \(n\). This proves the case \(n<0\).
For \(n\geq0\), within levels at most \(n\), extension by zero
below zero is right Kan extension from \([0,n]\), also preserving
locality. Indeed a map into a presheaf so extended is determined by the map
on the interval, because the extra arrows from negative source
levels act into zero. Thus restriction to \([0,n]\) commutes with
reflection by testing against these right extensions. The restriction
of the unreflected representable is the representable of this interval
by full faithfulness. Yoneda now gives \eqref{eq:boolean-presentation}.
\end{proof}

In the twist convention of Section~\ref{sec:foundations} this gives
\[
 [M_{\mathbb B}^{\mathrm{pre}}(X),M_{\mathbb B}^{\mathrm{pre}}(Y)(q)]_{H_{\mathrm{cat}}(\mathbb B)}
          \simeq H_{\mathrm{cat}}(C_q(X,Y))[-2q].
\]
Indeed the left action of the categorical shift on the target is
pointwise in the functor presentation of Lemma~\ref{lem:boolean-coeff},
since it is invertible and preserves limits as well as colimits.
Equivalently, move the inverse shift onto \(K\) in the free-module
test above. Left tensoring by the shift commutes with right tensoring
by a scalar module by associativity, so this respects the right action.

\begin{corollary}\label{cor:boolean-unit}
For every smooth test \(X\) there are equivalences
\[
 \begin{aligned}
 \relax [M_{\mathbb B}^{\mathrm{pre}}(X),\mathbb B_S^{\mathrm{pre}}]_{H_{\mathrm{cat}}(\mathbb B)}
     &\simeq H_{\mathrm{cat}}\bigl(\operatorname{LC}(X,\mathbb B)\bigr),\\
 [\mathbb B_S^{\mathrm{pre}},\mathbb B_S^{\mathrm{pre}}]_{H_{\mathrm{cat}}(\mathbb B)}
     &\simeq H_{\mathrm{cat}}\bigl(\operatorname{LC}(S,\mathbb B)\bigr).
 \end{aligned}
\]
Composition of endomorphisms is intersection of clopen subsets.
For \(S\ne\varnothing\) the premotives \(\mathbb B_S^{\mathrm{pre}}(q)[2q]\) are
pairwise inequivalent.
\end{corollary}

\begin{proof}
At level zero, every span to \(S\) is finite syntomic on the left.
By postcomposing \eqref{eq:boolean-degree} with the structure map
it reduces to the positive-rank locus. The assignment of this locus
respects the relations, by finite flat base change and the degree
law, and the inclusions of clopens give the inverse. Clopen subsets
already satisfy Nisnevich descent. This computes
\(C_0(X,S)\). The product is intersection by exterior product
and the diagonal. For nonempty \(S\) the identity differs from
zero, whereas maps from higher to lower twists vanish by
Theorem~\ref{thm:boolean-hom}.
\end{proof}

\begin{remark}
For any additively idempotent commutative semiring \(R\) the
underlying categorical spectrum of the endomorphism module of the
unit is \(H_{\mathrm{cat}}\bigl(\operatorname{LC}(S,R)\bigr)\). Indeed restriction along
\(\mathbb B\to R\) makes the geometric mapping spaces discrete,
and the argument of Lemma~\ref{lem:boolean-coeff} applies with the
\(R\)-scalar matrices. On level zero the induced coefficient is
\(\operatorname{LC}(-,R)\) by the interval adjunction and clopen
descent. The vanishing in higher source ranks holds by the same
adjunction. Hence \(R_S^{\mathrm{pre}}(q)[2q]\) are pairwise inequivalent for
\(R\ne0\) over a nonempty base.
\end{remark}

\subsection{Mapping modules into the Boolean unit}

We now work in the category of Definition~\ref{def:catdm}.
The tensor unit is \(\mathbb B_S=M_{\mathbb B}(S)\).
We write \([M,N]_{H_{\mathrm{cat}}(\mathbb B)}\) for the mapping module
of \eqref{eq:local-mapping-module} in the right-module description
of \(D(\mathbb B)\).

For \(q>0\) and a derived scheme \(U\), let \(\mathcal B_q(U)\)
be the join semilattice
with zero generated by equivalence classes of finite quasi-smooth
\(Z\to U\) of virtual dimension \(-q\), subject to
\[
 [\varnothing]=0,\qquad
 [Z_1\sqcup Z_2]=[Z_1]\vee[Z_2],\qquad
 [W]=[Z].
\]
The last relation is imposed for every finite syntomic surjection
\(W\to Z\) over \(U\). Derived base change preserves these
relations and gives the restriction maps. Write \(a_{\mathrm{Nis}}\)
for Nisnevich sheafification on smooth tests.

\begin{theorem}[Boolean Tate twists]\label{thm:boolean-local-hom}
For every qcqs derived base \(S\), every smooth test \(X/S\) and
every integer \(q\) there is a natural equivalence of right
\(H_{\mathrm{cat}}(\mathbb B)\)-modules
\begin{equation}\label{eq:boolean-local-hom}
 \bigl[M_{\mathbb B}(X),\mathbb B_S(q)[2q]\bigr]_{H_{\mathrm{cat}}(\mathbb B)}
 \simeq
 \begin{cases}
  0 & q<0,\\
  H_{\mathrm{cat}}\bigl(\operatorname{LC}(X,\mathbb B)\bigr) & q=0,\\
  H_{\mathrm{cat}}\bigl((a_{\mathrm{Nis}}\mathcal B_q)(X)\bigr) & q>0 .
 \end{cases}
\end{equation}
The ordinary mapping space is discrete. In degree zero its join
is union of clopen subsets. In positive degree the semilattice
\((a_{\mathrm{Nis}}\mathcal B_q)(X)\) is canonically \(C_q(X,S)\).
For nonempty \(S\) the objects \(\mathbb B_S(q)[2q]\) are pairwise
inequivalent in \(\mathrm{CatDM}(S,\mathbb B)\).
\end{theorem}

\begin{proof}
Since the Boolean semiring is additively conical,
Theorem~\ref{loc:summary} shows that the premotivic categorical spectrum
\(H\mathbb B_S\) and all its integer Tate translates are local
for \(L_S^0\). In particular the premotive
\(M_{\mathbb B}^{\mathrm{pre}}(S,q)\) already has local underlying
object. Proposition~\ref{prop:module-local} therefore gives
\[
 \begin{aligned}
 \bigl[M_{\mathbb B}(X),\mathbb B_S(q)[2q]\bigr]_{H_{\mathrm{cat}}(\mathbb B)}
 &\simeq
 [M_{\mathbb B}^{\mathrm{pre}}(X),
  M_{\mathbb B}^{\mathrm{pre}}(S,q)]_{H_{\mathrm{cat}}(\mathbb B)}\\
 &\simeq H_{\mathrm{cat}}\bigl(C_q(X,S)\bigr)
 \end{aligned}
\]
by Theorem~\ref{thm:boolean-hom}. The twist convention identifies
the target with \(M_{\mathbb B}(S,q)\), so there is no remaining
shift. Negative degrees vanish by the rank inequality in
Lemma~\ref{lem:rank}. At equal ranks the degree relation replaces
each finite syntomic span by its positive-rank locus, giving
Corollary~\ref{cor:boolean-unit}. For positive \(q\) the
identification of \(C_q(X,S)\) with the indicated sheafification
is proved independently in Proposition~\ref{prop:boolean-unframed}
below. The adjunction also identifies the ordinary mapping spaces.
For \(a>b\), cancelling the common twist and shift shows that
every map from \(\mathbb B_S(a)[2a]\) to \(\mathbb B_S(b)[2b]\)
is zero. Over a nonempty base the degree-zero calculation separates
the identity from zero, proving the last assertion.
\end{proof}

\subsection{The categorical Postnikov layers of Boolean coefficients}

\begin{proposition}[Boolean coefficients]\label{prop:postnikov-boolean}
Let \(S\) be a qcqs derived scheme. For every upper set \(U\) in the order
\eqref{eq:postnikov-order} and all integers \(p,q\),
\[
 P^U\bigl(H\mathbb B_S(q)[p]\bigr)\simeq
 \begin{cases}
  0 & (p,q)\in U,\\
  H\mathbb B_S(q)[p] & (p,q)\notin U .
 \end{cases}
\]
In particular the principal stages and layers are given by
\[
 P^{m,n}\bigl(H\mathbb B_S(q)[p]\bigr)\simeq
 \begin{cases}
  0 & (m,n)\preceq(p,q),\\
  H\mathbb B_S(q)[p] & \text{otherwise},
 \end{cases}
\]
\begin{equation}\label{eq:boolean-postnikov-layer}
 \boxed{\displaystyle
 \operatorname{gr}^{m,n}\bigl(H\mathbb B_S(q)[p]\bigr)\simeq
 \begin{cases}
 H\mathbb B_S(q)[p] &(m,n)=(p,q),\\
 0 &\text{otherwise}.
 \end{cases}}
\end{equation}
\end{proposition}
\begin{proof}
By \eqref{eq:postnikov-translation} we can replace \(U\) by
\(U-(p,q)\) and reduce to \(H\mathbb B_S\) in bidegree \((0,0)\).
Suppose first that \((0,0)\notin U\). By
Theorem~\ref{thm:boolean-local-hom} and the free module adjunction,
\((H\mathbb B_S)(X,a)\) vanishes for \(a>0\). For \(a\leq0\)
it is the categorical delooping of a discrete join semilattice
with zero. In particular level \(r\) is categorically \(r\)-truncated.

If \((i,a)\in U\) and \(a\leq0\), then \(i-2a\geq1\).
Indeed \(i-2a\leq0\) would give \((i,a)\preceq(0,0)\) and hence
\((0,0)\in U\). Thus every boundary tested at such a rank has
\(k-r-1=i-2a\geq1\), so \(k\geq r+2\). These boundaries admit
unique fillers by the truncation just proved. This proves that
\(H\mathbb B_S\) is \(P^U\)-local.

If \((0,0)\in U\), then \(U_{0,0}\subseteq U\). Since \(H\mathbb B_S\)
is induced from rank zero, Lemma~\ref{lem:postnikov-induction} gives
\[
 P^U H\mathbb B_S\simeq P^U P^{0,0}H\mathbb B_S\simeq0.
\]
This proves the assertion for \(U\). Taking \(U=U_{m,n}\) gives
the formula for the principal stages by \eqref{eq:postnikov-order}. The sets \(U^\circ_{m,n}\) and \(U_{m,n}\) differ
only at \((m,n)\), so the transition on \(H\mathbb B_S(q)[p]\) is an equivalence
unless \((m,n)=(p,q)\). In that case it is \(H\mathbb B_S(q)[p]\to0\).
Taking fibers proves \eqref{eq:boolean-postnikov-layer}.
\end{proof}

For nonempty \(S\), the distinct constants zero and one in
\(\operatorname{LC}(S,\mathbb B)\) show that \(H\mathbb B_S\ne0\).
The translates \(H\mathbb B_S(q)[p]\) therefore distinguish all upper sets. In particular,
writing \(\mathcal C^{m,n}\) for the \(P^{m,n}\)-local objects, we have
\[
  \mathcal C^{m,n}\subseteq\mathcal C^{p,q}
  \quad\Longleftrightarrow\quad (m,n)\preceq(p,q).
\]
Indeed, if \((m,n)\not\preceq(p,q)\), then \(H\mathbb B_S(q)[p]\) belongs to
\(\mathcal C^{m,n}\) and has zero \(P^{p,q}\)-reflection.
For example \(P^{1,0}\) fixes \(H\mathbb B_S(1)[2]\) and sends
\(H\mathbb B_S[1]\) to zero. The other neighboring stage \(P^{2,1}\)
fixes \(H\mathbb B_S[1]\) and sends \(H\mathbb B_S(1)[2]\) to zero.

\subsection{Positive twists and finite syntomic covers}

\begin{proposition}[An unframed presentation]\label{prop:boolean-unframed}
For \(q>0\) and every smooth test \(X/S\) there is a natural
isomorphism of join semilattices
\[
 C_q(X,S)\cong (a_{\mathrm{Nis}}\mathcal B_q)(X).
\]
For \(x\in X\) put \(T=\operatorname{Spec}\mathcal O^h_{X,x}\).
Let \(I_q(T)\) be the set of nonempty connected finite quasi-smooth
\(T\)-schemes of virtual dimension \(-q\) up to the equivalence
relation generated by finite syntomic surjections over \(T\).
The Nisnevich stalk at \(x\) is
\[
 C_q(-,S)_x\cong P_{\mathrm{fin}}(I_q(T)),
\]
the semilattice of finite subsets with union as join.
\end{proposition}

\begin{proof}
Let \(F_q(U)\) be the value at \((U,0)\) of the free
\(j_!A_{S,\mathbb B}\)-module on \(h(S,q)\) before graph
localization. By the proof of Lemma~\ref{lem:boolean-action}
and Yoneda, it is presented by finite joins of framed spans
from \((U,0)\) to \((S,q)\), with disjoint union as join and
\eqref{eq:boolean-degree} imposed under composition.
Proposition~\ref{prop:induced} computes the localization on
underlying presheaves. By Lemma~\ref{lem:basis} its restriction
to graphs at level zero is the Nisnevich sheafification of
\(F_q\). Thus \(a_{\mathrm{Nis}}F_q=C_q(-,S)\).

Forgetting the framing gives \(F_q\to \mathcal B_q\).
Indeed, inserting the left side of \eqref{eq:boolean-degree}
between two spans gives a finite syntomic surjection from the
resulting support to the support obtained by inserting the
positive-rank projector. This is the base change of the finite
syntomic map restricted to its positive-rank locus.

We check the inverse at \(T\). Finite supports over \(T\) split
into finitely many henselian local factors on truncation, and this
clopen decomposition lifts to the derived schemes. We may work
over an affine open of \(S\) containing the image of the closed
point of \(T\). The finite supports, their framings and the finite
diagrams used below descend to Nisnevich neighborhoods by the
finite-presentation argument of Lemma~\ref{lem:smooth-kernels}.
For a finite syntomic map, surjectivity descends after shrinking
since its rank-zero locus is clopen. In particular the stalk of
\(\mathcal B_q\) is \(\mathcal B_q(T)\), as all its relations involve only finite data.

On each local factor \(Z\), rank identifies \(K_0(Z)\) with
\(\mathbb Z\), so \([L_{Z/T}]+q[\mathcal O_Z]\) admits a path
to zero. Two choices differ up to homotopy by a unit of
\(\pi_0\mathcal O_Z\), by the calculation of \(K_1\) in
Lemma~\ref{lem:equations}. Use this unit as a label
\(Z\to\mathbb G_{m,S}\) at level \(q\). Inserting the identity
of \(\mathbb G_{m,S}\) framed by the universal unit before
forgetting the label changes the framing by that unit.
Equation~\eqref{eq:boolean-degree} identifies this identity span
with the trivially framed one. Thus any choice gives the same germ.

Now let \(W\to Z\) be a finite syntomic surjection. Choose a
framing on its local factors. Lemma~\ref{lem:smooth-kernels}
applied to the affine input \(Z\) with both twists zero and
target the affine base presents this framed map as the pullback
of a framed finite syntomic map \(V'\to V\) along \(Z\to V\),
with \(V\) a smooth test. The label factors through the
positive-rank locus of \(V'\to V\). Insert
\eqref{eq:boolean-degree} at \((V,q)\) between the span
\(T\leftarrow Z\to V\) and the structure graph to \((S,q)\).
The two sides give \(W\) and \(Z\), respectively, with the
framings already shown to be immaterial. This proves the last
relation of \(\mathcal B_q(T)\) and constructs the inverse on stalks.

Finally each connected component of a finite syntomic cover of
a connected factor is itself finite syntomic and surjective onto
that factor, since its image is nonempty and clopen. Taking the
set of classes of all connected factors therefore defines a map
\(\mathcal B_q(T)\to P_{\mathrm{fin}}(I_q(T))\). Its inverse takes the
join of representatives, proving the stalk formula.
\end{proof}

\begin{corollary}\label{cor:boolean-no-top}
For \(q>0\), each point \(\bar x:\operatorname{Spec}k\to X\)
with \(k\) algebraically closed gives a split surjection of join
semilattices
\[
 C_q(X,S)\longrightarrow P_{\mathrm{fin}}(\mathbb Z_{>0}).
\]
In particular, if \(X\) is nonempty then \(C_q(X,S)\) has no
greatest element and infinitely many distinct classes have
support all of \(X\).
\end{corollary}

\begin{proof}
Restrict a germ at the image of \(\bar x\) to
\(\operatorname{Spec}k\) by derived base change.
For each local factor \(A\) of the classical fiber record
\[
 s(A)=\dim_k\operatorname{Soc}(A),\qquad
 \operatorname{Soc}(A)=\{a\in A\mid \mathfrak m_Aa=0\}.
\]
Taking the finite set of these integers sends disjoint union
to union. The closed image of a representative in \(X\) is
unchanged under a finite syntomic surjection. Such images glue
under Nisnevich descent, giving the support used in the statement
(see also Section~\ref{sec:closed}).

To check invariance, let \(A\to B\) be a finite syntomic local
map of such Artin algebras and put \(F=B/\mathfrak m_A B\).
Flatness identifies the annihilator of \(\mathfrak m_A\) in
\(B\) with \(\operatorname{Soc}(A)\otimes_k F\). Taking the
annihilator of the maximal ideal of \(F\) in this module gives
\[
 \operatorname{Soc}(B)\cong
 \operatorname{Soc}(A)\otimes_k\operatorname{Soc}(F).
\]
The local Artin complete intersection \(F\) has socle dimension
one. Indeed write \(F=R/(f_1,\ldots,f_e)\) for a regular sequence
in a regular local ring of dimension \(e\) with residue field
\(k\). Computing \(\operatorname{Tor}_e^R(F,k)\) by the Koszul
resolution of \(k\) gives the socle of \(F\), and the Koszul
resolution of \(F\) gives \(k\). Thus \(s(B)=s(A)\).
Finite syntomic covers induce such maps on local factors of the
classical fiber and meet every factor. Proposition~\ref{prop:boolean-unframed}
now gives the asserted homomorphism.

For \(r\geq1\) let \(Z_r\) be the derived common zero locus in
\(\mathbb A^r_X\) of
\[
 x_1^2,\ldots,x_r^2,\quad x_1\cdots x_r,\quad
 \underbrace{0,\ldots,0}_{q-1}.
\]
Its truncation is finite over \(t_0X\) with image all of
\(|X|\), and its virtual dimension over \(X\) is
\(r-(r+q)=-q\). The classical fiber has local algebra
\[
 k[x_1,\ldots,x_r]/(x_1^2,\ldots,x_r^2,x_1\cdots x_r).
\]
Its socle has basis the \(r\) squarefree monomials of degree
\(r-1\). Hence \([Z_r]\) maps to \(\{r\}\). Taking finite joins
of these classes defines a section. A surjective homomorphism
of join semilattices carries a greatest element to a greatest
element, and the finite subsets of \(\mathbb Z_{>0}\) have none.
\end{proof}

\subsection{Direct image along the projective line}

We return to \(\mathrm{PCatSH}\). Compactness of the test objects
there does not suffice for a proper direct image to admit a right
adjoint. The failure of proper agreement in \(\mathrm{CatSH}\)
was established separately in Proposition~\ref{six:failure}.

\begin{proposition}\label{prop:projective-direct-image}
Let \(S\) be nonempty and \(f:X=\mathbb P^1_S\to S\) the projection.
The functor \(f_*:\mathrm{PCatSH}(X)\to\mathrm{PCatSH}(S)\) preserves
filtered colimits and finite coproducts. It fails to preserve pushouts,
so it has no right adjoint. Its restriction to the grouplike categories
does have a right adjoint.
\end{proposition}

\begin{proof}
The first assertion on filtered colimits follows by testing against
the compact generators and using Corollary~\ref{cor:compact-pullback}
for \(f^*\). As a right adjoint between semiadditive categories,
\(f_*\) preserves finite biproducts.

For an open \(A\subseteq X\) and a twisted test \((Y,\alpha)\) over
\(X\), let \(Y_0\) be the clopen locus of rank zero of \(\alpha\).
Define
\[
 D_A(Y,\alpha)=
    \{C\subseteq Y_0\mid C\text{ clopen in }Y_0,\ C\subseteq Y\times_X A\},
 \qquad E_A(Y,\alpha)=H_{\mathrm{cat}}(D_A(Y,\alpha)),
\]
with union as sum. We check that \(E_A\) is a premotivic categorical
spectrum. For a span \(Y\xleftarrow{p}Z\xrightarrow{g}Y'\) retain
the part over the rank-zero loci at both ends. On this part \(p\)
is finite syntomic, so \(C\mapsto p(g^{-1}C)\) sends clopens to
clopens. Indeed the image is the positive-rank locus of the
corresponding finite locally free summand. The support condition
holds since both legs are over \(X\). By Lemma~\ref{lem:rank},
any composite between two rank-zero pieces passes through the
intermediate rank-zero piece. Images commute with base change here,
so this is functorial. The operations take disjoint unions to
products. They depend only on components of spans, giving all
coherences since the semilattices are discrete.

Clopens glue for the Nisnevich topology. The condition of lying
over \(A\) can be tested on a surjective family, giving descent for
\(D_A\), and \(H_{\mathrm{cat}}\) preserves limits of join semilattices as in
Lemma~\ref{lem:boolean-coeff}. Thus \(E_A\) satisfies Nisnevich descent.

Put \(U=X\setminus\{\infty\}\), \(V=X\setminus\{0\}\) with the
braces denoting the two sections, and \(W=U\cap V\). The square
\[
 \begin{array}{ccc}
 E_W&\longrightarrow&E_U\\
 \downarrow&&\downarrow\\
 E_V&\longrightarrow&E_X
 \end{array}
\]
is a pushout. By Proposition~\ref{prop:smooth-adjunction} pullback to
an open is restriction on local presheaves. Over \(U\) both vertical
arrows become equivalences and over \(V\) both horizontal arrows do.
The restrictions preserve colimits and are jointly conservative by
Theorem~\ref{thm:descent}, proving the claim.

For an \(S\)-test \((Y,\alpha)\), formula~\eqref{eq:direct-image}
computes the direct image by evaluating over \(\mathbb P^1_Y\).
Any clopen in \(\mathbb P^1_{Y_0}\) is pulled back from \(Y_0\).
Indeed its intersection with each connected fiber is either empty
or the whole fiber, and pulling back along the zero section recovers
the required clopen on the base. Consequently
\[
 f_*E_W=f_*E_U=f_*E_V=0,\qquad
 (f_*E_X)(S,0)\simeq H_{\mathrm{cat}}\bigl(\operatorname{LC}(S,\mathbb B)\bigr)\ne0.
\]
This disproves preservation of the displayed pushout.

Finally the restriction formula for \(f_*\) preserves local spectral
presheaves. It is right adjoint to the pullback on the grouplike
categories of Proposition~\ref{prop:group-completion}. There it is
exact, and commutes with filtered colimits by the corresponding
compact generators, or by objectwise computation. Every coproduct
is a filtered colimit of finite coproducts. Exactness and preservation
of coproducts imply preservation of all colimits between stable
categories. The adjoint functor theorem gives the last assertion.
\end{proof}

\section{Obstructions to proper agreement}

Let \(L\) be the reflection to \(E\). We use the intrinsic
comparison, so we assume nothing about commutation of \(L\) with
the old ordinary direct image of a projective line. For a smooth
\(p:X\to S\) satisfying agreement, put
\(N_p=\Pi_S(X,-[\Omega_p])\). The inverse comparison on the unit
applied to the ordinary adjunction unit gives
\[
             \lambda_p:\mathbf 1_E\longrightarrow LN_p .
\]
Its evaluation at every section is the identity by the finite
diagonal formula Theorem~\ref{six:unitcriterion}. This applies also after
base change. A family of such sections is evaluated by the transfer
of its graph, including the conormal framing. In particular for a
local object \(A\), precomposition by \(\lambda_p\) integrates
classes on \(N_p\) with values in \(A\). It is additive and
natural in smooth parameters by tensoring with their generators.
Agreement holds for projective line bundles by open descent,
and for their composites by composition of the comparisons.

\subsection{The Boolean coefficient over a derived base}

Let \(S\) be a nonempty derived scheme. We work with the original
Nisnevich coefficient \(H\mathbb B_S\). Put
\(T=T_S,\ P=\mathbb P^1_S,\ p:P\to S\) and
\(N=\Pi_S(P,-[\Omega_p])\). Write \(\eta:\mathbf1_S\to H\mathbb B_S\)
for the coefficient unit.

\begin{theorem}\label{loc:obstruction}
If a compatible reflection satisfying the exchange and zero-section conditions
has invertible intrinsic \(\nu_p\), then \(H\mathbb B_S\) is
not local. In particular it is not local in any \(E(S)\).
\end{theorem}

By the free module adjunction, Theorem~\ref{thm:boolean-hom} and
Corollary~\ref{cor:boolean-unit} give
\begin{equation}\label{loc:values}
 \operatorname{Map}(\Pi_S(U),H\mathbb B_S)=\operatorname{LC}(U,\mathbb B),
 \qquad
 \operatorname{Map}(\mathbf 1,T^{-1}\otimes H\mathbb B_S)\simeq * .
\end{equation}
The first space is discrete, with \(\eta\) corresponding to \(1\).
More generally, maps from smooth twisted tests into translates
of \(H\mathbb B_S\) form discrete sheaves. A virtual twist can be replaced
by its rank on these sheaves.

Let \(e_0:N\to\mathbf 1\) be the point transfer at \(x=0\).
Construct a map in \(\mathrm{PCatSH}(S)\)
\[
 H:\Pi_S(\mathbb A^1_t)\otimes N\longrightarrow H\mathbb B_S .
\]
On the two charts of \(P\), take the transfers to the point
given by the following derived zero loci, followed by \(\eta\).
\[
\begin{array}{c|c}
 \text{chart}&\text{equation}\\ \hline
 P-\{\infty\}\ \text{with coordinate }x & tx=0\\
 P-\{0\} & t=0
\end{array}
\]
Each is a quasi-smooth closed immersion of virtual dimension
\(-1\) into the parameter times the chart. A chart frame
identifies this class with the required input twist. On the
overlap multiplication by \(x\) is invertible. The changes of
equation and chart frame are units pulled back from the input,
so their changes of framing act trivially. Descent into the
discrete coefficient glues the two maps.

At \(t=1\) the first equation cuts out zero and the second
has empty zero locus. Thus \(H_1=\eta e_0\). At \(t=0\) the
equations both specialize to the zero function. The derived
fiber retains one zero equation. In particular \(H_0\) factors as
\begin{equation}\label{loc:splitzero}
 N\xrightarrow{\,h\,}T^{-1}\otimes H\mathbb B_S
 \xrightarrow{\,d'\otimes\mathrm{id}_{H\mathbb B_S}\,}H\mathbb B_S ,
\end{equation}
where \(d':T^{-1}\to\mathbf 1\) is the transfer for the derived
zero of the zero function. In fact \(h\) is the full clopen of
\(P\) after rank reduction of the source twist and cancellation
of the two twists of rank \(-1\). Locally it is the structure
graph with that twist followed by the translated unit. The
factorization follows on the two charts and hence globally by
discreteness. It uses no trivialization of the cotangent bundle
in the original framed category.

\begin{proof}[Proof of Theorem~\ref{loc:obstruction}]
If \(H\mathbb B_S\) were local, \(T^{-1}\otimes H\mathbb B_S\) would be local as well.
Indeed testing a map into the latter amounts to tensoring the
test with \(T\) and mapping into \(H\mathbb B_S\). Monoidality preserves
the class of local equivalences under that tensor product.

In the quotient choose the normalized class
\(\lambda:\mathbf 1\to LN\) supplied by the intrinsic diagonal
criterion. Pulling \eqref{proper:rho} back along the zero section
restricts the diagonal to that section. The finite section
comparison is precisely the transfer \(e_0\), by the span formula
of Section~\ref{six:squares}. Hence \((Le_0)\lambda=\mathrm{id}\).
The composite
\[
 L\Pi_S(\mathbb A^1_t)
 \xrightarrow{\,\mathrm{id}\otimes\lambda\,}
 L\Pi_S(\mathbb A^1_t)\otimes LN
 \xrightarrow{\,LH\,} L(H\mathbb B_S)
\]
corresponds by locality and \eqref{loc:values} to a locally constant
Boolean function on \(\mathbb A^1_S\). At \(1\) it is the unit
by the normalization. At \(0\) it is zero by \eqref{loc:splitzero},
since \((Lh)\lambda\) belongs to the contractible mapping space
in \eqref{loc:values} by locality of \(T^{-1}\otimes H\mathbb B_S\). This is
impossible. Indeed pullback
\(\operatorname{LC}(S,\mathbb B)\to
\operatorname{LC}(\mathbb A^1_S,\mathbb B)\) is bijective.
Every geometric fiber is connected and the zero section is a
section of the projection. Thus the values at zero and one
must agree on every component, which is a contradiction since
\(S\) has a point.
\end{proof}

Over the empty base the coefficient category is trivial.
Over a nonempty base the theorem concerns the unit of the
reflection on \(H\mathbb B_S\). It does not imply vanishing of \(L(H\mathbb B_S)\).

\subsection{A degeneration of ruled surfaces}

\begin{proposition}\label{loc:positive}
Over any field \(k\), neither \(H\mathbb N_k\) nor \(H\mathbb B_k\)
is local in \(E\).
\end{proposition}
\begin{proof}
Let \(R=\mathbb N\) or \(\mathbb B\). In \(\mathrm{PCatSH}(k)\)
\(\operatorname{Map}(\Pi_k(U),HR_k)=\operatorname{LC}(U,R)\)
is discrete by induction at rank zero. The same holds for rank-zero
virtual twists. Indeed local paths to rank zero differ by framings
of the identity, which act trivially by the degree-one law. Hence
there is a canonical section locally equal to \(1\) at any such
twist. Multiplying by this section using the diagonal changes one
input twist into any other of the same rank. The inverse uses the
opposite rank-zero twist. This argument also works on products
with a parameter.

Assume \(HR_k\) is local. For a smooth projective \(p:X\to S\)
of relative dimension \(r\) having agreement, and a rank \(r\)
bundle \(G\) on \(X\), the derived zero of a section of \(G\)
gives a transfer with input twist \(-[G^\vee]\). Compose with
the unit of \(HR_k\) and change the input twist to \(-[\Omega_p]\)
as above. Its integral lies in \(\operatorname{LC}(S,R)\).
Here the parameter schemes \(S\) are smooth over the ground field.
One can form the class in the fixed ground category by applying
the smooth pushforward from \(S\) to \(k\) to \(\lambda_p\)
and then pairing with the indicated class on the total space.
Specialization to a parameter section agrees with integration
on the fiber, by smooth base change for the smooth pushforward
and the base change identity for \(\lambda_p\). More explicitly,
the graph map from the parameter into its motive followed by the
smooth pushforward of a morphism evaluates its pullback along
that section, followed by the graph of the fiber inclusion.
This follows by the unit and counit for smooth pushforward and
pullback. In particular any affine-line family has equal counts
at \(0\) and \(1\). A simple rational zero contributes \(1\),
by graph normalization. The change of framing at that point
has degree one.

On \(\mathbb P^1_k\times\mathbb A^1_t\) take the rank-two bundle
\(V\) in the extension
\[
 0\longrightarrow\mathcal O(-1)\longrightarrow V
   \longrightarrow\mathcal O(1)\longrightarrow0
\]
whose class is \(t\) times the Euler extension. It is obtained
by pushout of the Euler extension along multiplication by \(t\)
on the subline. At \(1\) its middle term is trivial and at \(0\)
it is the split sum. Set \(X=\mathbb P(V)\) in the lines
convention and \(M=\mathcal O_X(2)\) for the relative twisting
bundle. The map \(X\to\mathbb A^1_t\) is a composite of two
projective line bundles. Integrate the zero section of \(M\oplus M\).

At \(1\), the surface is a product of lines and \(M\) is pulled
back from \(\mathcal O(2)\) on the second factor. Deform the
zero pair to the two squared homogeneous coordinates. They have
no common zero, so the count is zero. At \(0\), deform the first
zero section to the product of the two fiber coordinates. It
is a section of \(M\) since the two summands of \(V_0\) have
trivial product. Its zero divisor is the disjoint union of the
two summand sections. On these two curves \(M\) restricts to
\(\mathcal O(2)\) and \(\mathcal O(-2)\).

Split the transfer along this disjoint union. On the positive
curve deform the second zero section to a section with two
distinct rational simple zeros. This deformation only needs a
section on that curve. Composing the two closed immersions gives
the same input twist by cotangent transitivity. Its contribution
is \(1+1\). The other contribution is some \(b\in R\). We obtain
\(0=1+1+b\), impossible for either rig.
\end{proof}

\subsection{Connective perfect complexes}

\begin{proposition}\label{prop:ekgl-proper}
Over a nonempty base, \(\mathrm{EKGL}\) cannot be local in \(E\).
\end{proposition}
\begin{proof}
Suppose it is local. Use \(P_x=\mathbb P^1_S\). Precomposition with
\(\lambda_{P_x/S}\), with a smooth parameter \(U\), gives natural
additive maps of spaces
\[
 I_U:\operatorname{Perf}^{\leq0}(P_x\times_S U)^\simeq
      \longrightarrow\operatorname{Perf}^{\leq0}(U)^\simeq.
\]
Indeed the input twists are ignored by this coefficient.
If \(s:U\to P_x\times U\) is a graph section, the normalization
of the diagonal gives \(I_U(s_*A)\simeq A\), naturally in the
parameter and in \(A\). To see the naturality, tensor the
normalized diagonal identity with the parameter generator
and use the graph retaining its parameter label. The resulting
composite is the identity on that generator. Mapping it to the
coefficient gives the asserted identity on the space, including
the scalar automorphisms.

Take \(U=P_y\times\mathbb A^1_t\), with \(P_y\) another projective
line. If \(\delta\) is the diagonal equation consider the complex
in degrees \(-1,0\)
\[
 K_t=\left[
    \mathcal O_x(-3)\boxtimes\mathcal O_y(-1)
         \xrightarrow{\ t\delta\ }
    \mathcal O_x(-2)\boxtimes\mathcal O_y
 \right].
\]
Give both terms the same scalar action of \(\mathbb G_m\).
It gives a scalar action on \(I_U(K_t)\), by applying naturality
to \(U\times\mathbb G_m^j\) and the action diagram. Pull the
output and its action back to any residue field \(k\) of \(S\).
The following computation uses this pullback of the output and
requires no claim that the original localization preserves
ordinary direct image along the point.

Let \(\mathcal G\) be the weight-one part of the degree-zero
cohomology sheaf of the resulting complex on \(P_{y,k}\times
\mathbb A^1_k\). This is a coherent sheaf. Degree-zero cohomology
of a connective complex commutes with pullback in the sense
\(H^0(Lu^*C)=u^*H^0(C)\), and taking a fixed weight commutes
with pullback by the grading for \(\mathbb G_m\). Thus the fibers
of \(\mathcal G\) can be calculated directly.

Over \(t\ne0\), \(K_t\) is the diagonal pushforward of
\(\mathcal O_y(-2)\). Graph normalization gives
\(\mathcal G_t=\mathcal O_y(-2)\). At \(0\) additivity gives
\[
 \mathcal G_0=(V_0\otimes_k\mathcal O_y)
       \oplus(V_1\otimes_k\mathcal O_y(-1))
\]
for finite-dimensional vector spaces \(V_0,V_1\). In detail, the
two inputs at zero are the constant family on
\(\mathcal O_x(-2)\) and the family on
\(\mathcal O_x(-3)[1]\) tensored with \(\mathcal O_y(-1)\).
On charts trivializing the latter line, both outputs are pulled
back from the base by naturality. On overlaps the second
transition is the action of the transition scalar on the output.
On its weight-one part this is the scalar itself. This argument
does not assume that \(I\) is linear over perfect complexes.

It follows that \(H^1(P_{y,k},\mathcal G_0)=0\) whereas the
corresponding group over the generic point has dimension one.
Indeed the relative \(H^1\) is a finite \(k[t]\)-module by
properness, and commutes with every change of base here because
it is the last cokernel in the two-affine-chart \v{C}ech complex.
Nakayama's lemma at zero gives a contradiction.
\end{proof}

\section{Finite closed correspondences}\label{sec:closed}

In this section the bases are classical. We extend the resulting
support formulas to derived bases in Corollary~\ref{cor:derived-supports}.
Write \(\mathrm{dSch}_{\mathrm{cl}}\) for the full subcategory of
\(\mathrm{dSch}\) on classical quasi-compact quasi-separated schemes.
Smooth tests over these bases are classical. We continue to use
derived supports and derived composition of twisted correspondences.
Products of smooth tests over their base are already classical.

The image of a framed kernel in the product of its source and target
defines a finite closed correspondence. We study how this image
behaves under composition and how the Tate degree bounds its
codimension.

\subsection{Supports and their functoriality}

Throughout this section \(X,Y\) are smooth tests and \(Y\) is separated over \(S\). Write \(\mathcal R_S(X,Y)\) for the join semilattice of closed
subsets of \(X\times_S Y\) admitting a representative
\[
 C\hookrightarrow X\times_S Y
\]
which is a closed immersion of finite presentation and for which
\(C\to X\) is finite. Representatives define the same element when they
have the same underlying closed subset. Join is finite union and zero is
the empty subset. A finite union can be represented using the product
of the defining ideals. The finite-presentation condition controls the
complement over a non-Noetherian base. For example, in
\(\operatorname{Spec}(k[x_1,x_2,\ldots])\) the simultaneous zero set
of all the \(x_i\) has non-quasi-compact open complement. Although the
corresponding closed immersion is finite, this set does not belong to
\(\mathcal R_S(S,S)\) for that base. For \(Y=S\) put \(L(X)=\mathcal R_S(X,S)\).
These are exactly the closed subsets of \(X\) with quasi-compact open complement.

We record two facts about representatives. On a quasi-compact
quasi-separated scheme a closed subset with quasi-compact open complement
is cut out by a quasi-coherent ideal of finite type
\cite[Tag~01PH]{stacks}. If two closed representatives of finite
presentation in \(X\times_S Y\) have the same underlying set, and one
is finite over \(X\), then so is the other. In fact their intersection
is a closed subscheme of the finite representative and maps onto the
other by a surjective closed immersion. This makes the latter universally
closed over \(X\), with finite geometric fibers. Its map to \(X\) is
separated and of finite presentation. A proper quasi-finite morphism is finite \cite[Tag~02LS]{stacks}. This argument also verifies finiteness for the representative
of a union by taking the disjoint union of the original representatives
as finite surjective cover.

\begin{lemma}\label{lem:closed-local}
Finite closed correspondences form an \'etale sheaf of join
semilattices in the source \(X\). Inverse image along the label
followed by finite image along the left leg gives functorial
transfers for twisted spans. They satisfy the Boolean degree
relation~\eqref{eq:boolean-degree}, and the split zero acts by
the identity. For every \(n\) there is a natural homomorphism
\[
 \operatorname{supp}\colon C_n(X,Y)\longrightarrow\mathcal R_S(X,Y)
\]
which takes a span to the joint image of its two legs.
\end{lemma}

\begin{proof}
For a twisted span \(X\xleftarrow{p}W\xrightarrow{g}V\), work on the
classical truncation of \(W\), writing \(p,g\) also for the induced maps.
Pull a closed representative in \(V\times_S Y\) back along \(g\times\mathrm{id}_Y\),
then take its set-theoretic image under \(p\times\mathrm{id}_Y\).
The pulled-back representative is finite over \(W\) and hence over
\(X\). Its map to \(X\times_S Y\) is finite and of finite presentation
because it is a closed immersion of finite presentation followed by
the base change of \(p\). The zeroth Fitting ideal of its direct image
structure sheaf cuts out the image, commutes with base change and is
locally finitely generated. This same representative maps finitely
and surjectively to this closed subscheme, since the Fitting ideal
annihilates the direct image. The preceding properness argument shows
that the image representative is finite over \(X\). The resulting
operation on sets commutes with base change and composition by the
geometric fiber description of finite image. Disjoint supports give
unions. A coefficient restricts to the clopen pieces with value one.
Pulling a label through a finite locally free span contributes once on
each positive-rank piece and contributes the empty set in rank zero.
Consequently \eqref{eq:boolean-degree} holds.

The presheaf is an \'etale sheaf in the source. Compatible closed subsets
descend because a surjective \'etale map is an open quotient, also after
product with \(Y\). A finite quasi-compact covering family suffices to
check that the complementary open is quasi-compact. Choose a closed
representative of finite presentation downstairs. On the cover it has
the same support as representatives finite over the cover, so it too
is finite there by the intersection argument. Finiteness descends under
faithfully flat quasi-compact base change. This proves in particular
Nisnevich descent.

The truncation of a split zero is the identity. The diagonal
of \(Y\) is a finitely presented closed immersion, finite over its
first factor. Its inverse image along the label of a span from
\(X\) to \(Y\) is the graph of that label on the truncated support.
Taking finite image gives the joint image of the two legs. By the
degree relation, compatibility with composition and Nisnevich
descent just proved, the operation descends through the presentation
of Theorem~\ref{thm:boolean-hom}.
\end{proof}

\begin{proposition}[Projection of finite supports]\label{prop:support-finite-local}
Let \(U\) be affine and smooth over \(S\), and let \(V=\mathbb A^m_U\).
If a finite closed correspondence from \(V\) to \(Y\) has image in
\(V\) contained in a closed subscheme finite over \(U\), its image
in \(U\times_S Y\) belongs to \(\mathcal R_S(U,Y)\). This operation
preserves finite joins and commutes with base change.
\end{proposition}

\begin{proof}
Choose a representative \(C\subset V\times_S Y\). The finite bound
on its image gives a monic equation for each coordinate on \(V\).
Powers of these monics vanish on \(C\) by quasi-compactness. The
simultaneous quotient of \(V\) by those powers is finite free over
\(U\). Thus \(C\) is finite and finitely presented over \(U\).
Its map to \(U\times_S Y\) is finite of finite presentation by
factoring through its graph and using separatedness and finite
presentation of \(Y/S\). The Fitting ideal argument of
Lemma~\ref{lem:closed-local} provides a representative of the
projected support. The assertions on joins and base change follow
by taking geometric fibers.
\end{proof}

\begin{proposition}[Codimension of the support]\label{prop:height}
Let \(X\) be smooth of pure dimension \(d\) over a field \(k\),
and let \(n\geq 0\). Every irreducible component of a nonempty
support of a class in \(C_n(X,\operatorname{Spec} k)\) has
codimension at most \(n\) in \(X\).
\end{proposition}
\begin{proof}
By the presentation of Theorem~\ref{thm:boolean-hom} and the
graph criterion of Lemma~\ref{lem:basis}, a section is Nisnevich
locally a finite join of spans. Its support is the union of their
images. Nonempty summands have finite quasi-smooth left leg
of virtual dimension \(-n\). Locally such a leg is a derived
zero locus of \(r+n\) equations in a smooth scheme of relative
dimension \(r\). By the height theorem every component of the
truncation has dimension at least \(d-n\). A finite map preserves
the dimension of each irreducible component when passing to its
image. An irreducible component of a finite union is maximal
among the components of its terms. This proves the bound locally,
and it descends since \'etale neighborhoods preserve codimension.
\end{proof}

\begin{remark}
For \(Y=S\) and \(q>0\) the support map sends the generators of
Proposition~\ref{prop:boolean-unframed} to their closed images.
For nonempty \(X\), Corollary~\ref{cor:boolean-no-top} shows
that this map is never injective. In fact \(L(X)\) has greatest
element \(X\), whereas \(C_q(X,S)\) has none. The next example
shows that surjectivity can fail as well.
\end{remark}

\begin{example}\label{ex:origin-degree-three}
Let \(X=\mathbb A^d_k\) with \(d>0\). The origin has
codimension \(d\), so it is absent from the image of the support
map for \(q<d\). The common zero locus of the \(d\) coordinates
represents it in degree \(d\). Appending \(q-d\) zero equations
gives a representative for each \(q\geq d\). Thus for every
\(q\geq0\) the origin of \(\mathbb A^{q+1}_k\) is absent in degree
\(q\).
\end{example}

\section{Supports of perfect complexes and zero loci}
\label{sec:supports}

For \(Y=S\), the support of a degree-zero correspondence is a
clopen subset of \(X\). In positive degree even a single equation
can give a proper closed subset of a connected scheme. The same
distinction appears when we pass from vector bundles to perfect
complexes.

\subsection{The multiplicative support map}

As in Section~\ref{sec:closed}, let
\[
 L(X)=\{D\subseteq |X|\mid D\text{ closed},\ |X|\setminus D
                                     \text{ quasi-compact}\}.
\]
We use \(L(X)\) for this semilattice only when the argument is a
scheme. Addition is union and multiplication is intersection.
The exterior product of closed subsets is the intersection of
their inverse images in the product. We first take \(S\) classical.

\begin{theorem}[Support]\label{thm:support}
For every smooth test \(X/S\) there is a commutative square
of semirings
\[
 \begin{array}{ccc}
 \pi_0 \operatorname{Vect}(X)^{\simeq}&\longrightarrow&\pi_0 \operatorname{Perf}^{\leq0}(X)^{\simeq}\\
 \downarrow &&\downarrow\\
 \operatorname{LC}(X,\mathbb B)&\hookrightarrow&L(X).
 \end{array}
\]
The left map takes the positive-rank locus of a bundle and
is induced by a map of central algebras
\(\mathrm{Vect}_S\to H\mathbb B_S\) in \(\mathrm{PCatSH}(S)\).
The right map takes the support of a connective perfect complex,
\[
 \operatorname{Supp}(F)
   =\{x\in |X|\mid F\otimes^{\mathrm L}\kappa(x)\not\simeq0\}.
\]
The square respects pullbacks, exterior products and ordinary
framed transfers. On the values of \(\operatorname{Perf}^{\mathrm{cn}}_S\) in every twist, support
also respects twisted transfers. For \(X\xleftarrow{p}Z
\xrightarrow{g}Y\) the formula is
\[
 \operatorname{Supp}(Rp_*Lg^*F)
     = t_0(p)\bigl(t_0(g)^{-1}\operatorname{Supp}(F)\bigr).
\]
In particular the image of a framed kernel \(p:Z\to X\) under
the support map of Lemma~\ref{lem:closed-local} with target \(S\)
is the support of \(Rp_*\mathcal O_Z\).
\end{theorem}

\begin{proof}
The top arrow includes bundles as complexes concentrated in degree
zero, using the notation of Section~\ref{sec:perfect}. On an affine
trivializing chart the exactness of the fiber of a finite free complex
is tested by finitely many minor conditions. The resulting open is
a finite union of intersections of principal opens. A finite affine
cover proves that the support belongs to \(L(X)\). Over a field the
tensor product of two nonzero perfect complexes is nonzero. Thus
direct sum gives union and tensor product gives intersection.
Extension of residue fields detects vanishing, giving the pullback
and exterior product identities. For a vector bundle the nonzero
fibers are precisely those of positive rank. This proves commutativity.
The left map is the degree formula for bundles on ordinary framed
tests. Indeed finite locally free direct image takes the positive-rank
locus to its finite image. Applying \(J\) to the resulting map
\(\operatorname{Vect}^{\simeq}\to A_{S,\mathbb B}\) and taking the exterior product with
\(\mathbb F\) gives the asserted map of central algebras. The
bottom arrow is the support map in degree zero by
Corollary~\ref{cor:boolean-unit}.

For a twisted correspondence, form a geometric fiber of \(p\) and
use base change as in Lemma~\ref{lem:bounded-push}. Restriction of
scalars for the resulting finite derived algebra is conservative.
A perfect module over this algebra vanishes precisely when its
fibers at all the closed points vanish, by derived Nakayama. This
proves the transfer formula. Taking \(F=\mathcal O_S\) gives the
last assertion.
\end{proof}

\begin{corollary}[Supports over a derived base]\label{cor:derived-supports}
Let \(S\) be a quasi-compact quasi-separated derived scheme. For
smooth \(X,Y\) over \(S\) with \(Y/S\) separated, the support map
has the form
\[
 C_n(X,Y)\longrightarrow\mathcal R_{t_0S}(t_0X,t_0Y).
\]
Theorem~\ref{thm:support} holds with \(L(X)=L(t_0X)\). Both
constructions commute with change of base.
\end{corollary}

\begin{proof}
For every smooth test \(X/S\) the base change to \(t_0S\) is
\(t_0X\), by flatness. Truncation takes the derived fiber products
of the supports to ordinary fiber products of their truncations.
Consequently the construction and the degree identity of
Lemma~\ref{lem:closed-local} apply on truncations. Formation of
the finite image commutes with base change on geometric fibers.

Pullback of a perfect complex to the classical truncation preserves
every residue-field fiber. Base change for a finite quasi-smooth
left leg and the geometric fiber calculation in
Theorem~\ref{thm:support} give transfer compatibility. The
identities for products, ordinary bundles and iterated pullbacks
hold on the same fibers.
\end{proof}

\begin{corollary}\label{cor:periodic-obstruction}
For \(S\ne\varnothing\), the object \(H\mathbb B_S\) admits no
unital \(\mathrm{EKGL}_S\)-module structure in either
\(\mathrm{PCatSH}(S)\) or \(\mathrm{CatSH}(S)\). In particular
there is no unital algebra map
\(\mathrm{EKGL}_S\to H\mathbb B_S\) in either category.
\end{corollary}

\begin{proof}
By Theorem~\ref{thm:periodic}, multiplication by the periodicity
class is an equivalence of right \(\mathrm{EKGL}_S\)-modules
\(T\otimes\mathrm{EKGL}_S\to\mathrm{EKGL}_S\).
Tensoring over \(\mathrm{EKGL}_S\) shows that \(T\otimes E\simeq E\)
for every left module \(E\). On the other hand the free-module
adjunction and Theorem~\ref{thm:boolean-hom} give
\[
 \begin{aligned}
 \operatorname{Map}_{\mathrm{PCatSH}(S)}(T,H\mathbb B_S)&\simeq *,\\
 \operatorname{Map}_{\mathrm{PCatSH}(S)}(\mathbf1_S,H\mathbb B_S)
          &\simeq\operatorname{LC}(S,\mathbb B).
 \end{aligned}
\]
These mapping spaces are unchanged in \(\mathrm{CatSH}(S)\)
by Theorem~\ref{thm:local-summary}, and the monoidal localization
preserves the periodicity equivalence. Since \(T\) is invertible,
the two spaces would be equivalent for a periodic object. The
second has distinct zero and unit sections.
\end{proof}

\begin{example}
On \(\mathbb A^1_S\) the section \([\mathcal O\xrightarrow{t}\mathcal O]\)
has support the origin. In the square of
Theorem~\ref{thm:support} only clopens occur on the lower left.
In the graded Boolean theory the equation \(t\) gives
a class in degree one. Its image under the support comparison
is the origin, which is not a clopen subset if \(S\) is nonempty.
\end{example}

\subsection{Lines with section and norm maps}

We work over a classical base with the Nisnevich theory.
On an $S$-scheme $X$ let $\operatorname{Pair}(X)$ be the groupoid of pairs
$(L,s)$ with $L$ an invertible $\mathcal O_X$-module and
$s:\mathcal O_X\to L$ a section. Morphisms are isomorphisms of line
bundles carrying the specified section to the specified section. Thus
$\operatorname{Pair}=[\mathbb A^1_S/\mathbb G_{m,S}]$ for the scaling action.
Equivalently, stackify the action groupoid of functions and changes of
trivialization $f\mapsto uf$ for units $u$. Its additive law as a
coefficient object is
\[
        (L,s)+(L',s')=(L\otimes L',s\otimes s').
\]
The additive identity is $(\mathcal O_X,1)$. A trivialized section
therefore adds by multiplication of its defining functions.

A finite locally free $p:W\to X$ takes $(L,s)$ to its norm pair.
Explicitly, its line and section are
\[
 N_p L=\det(p_*L)\otimes\det(p_*\mathcal O_W)^{-1},
 \qquad N_p(s)=\det\bigl(p_*s:p_*\mathcal O_W\to p_*L\bigr).
\]
Here the determinant is taken componentwise on the open and closed
loci of constant rank. In a local frame for $L$ the section is the
determinant of multiplication by its defining function. Such frames
exist over each semilocal fiber after shrinking the base around the
point. A change by a unit $u$ multiplies the determinant by $N_p(u)$.
This description gives base change, composition of norms and
multiplicativity under tensor product by the corresponding identities
for finite locally free algebra norms. The norm of a pulled-back
pair is its $d$th tensor power on a rank-$d$ component. Disjoint
components contribute a tensor product. These facts give the
transfers for framed spans by pullback along the right leg and norm
along the left leg.

For precision, write \(\mathcal O_{\mathrm{mult}}\) for the presheaf
of all functions under multiplication on ordinary framed tests, with
the norm transfers just described. Both this presheaf and its unit
subpresheaf \(\mathbb G_m\) are \(A_{S,\mathbb N}\)-modules.
The exterior action of \(a\in\operatorname{LC}(U,\mathbb N)\)
on a function \(f\) on \(Y\) is \(\operatorname{pr}_Y^*f^j\) on
\(a^{-1}(j)\times_S Y\), using \(f^0=1\). Naturality in \(Y\)
follows from multiplicativity of norms, and naturality in \(U\)
from the formula for the norm of a pulled-back function on each
clopen summand. Multiplication of exponents proves the module
identity. These identities are strict on discrete values. Thus the
action groupoid in simplicial degree \(l\) gives a simplicial module
\[
  [l]\longmapsto \mathcal O_{\mathrm{mult}}\times\mathbb G_m^l .
\]
Its faces multiply the first input by a unit, compose successive
changes of frame, or forget the last change. Its degeneracies insert
the identity unit. Denote its realization by \(P_{S,\mathbb N}^{\mathrm{fr}}\).
The underlying realization is computed on tests, since module
forgetful functors preserve realizations. Its Nisnevich stackification
is \(\operatorname{Pair}\) by local triviality of line bundles, and
the norm formula in a frame identifies the induced transfers.

Let \(P_{S,R}\) be the geometric module obtained from
\(P_{S,\mathbb N}^{\mathrm{fr}}\) by extension to \(A_{S,R}\) and
application of \(J\) on modules as in Proposition~\ref{prop:induced}.
Using the stack of pairs instead gives the same object by the graph
criterion of Lemma~\ref{lem:basis}. A map out of \(P_{S,R}\) amounts,
by the two adjunctions and realization, to a compatible family of
maps of ordinary degree modules from the simplicial terms into the
restricted target. When the target is discrete this requires just
an additive operation on functions compatible with norms, degree
scalars and changes of frame. Indeed the last condition equalizes
the two faces in degree one. In particular a pair on \(S\) gives a class in the Nisnevich
sheafification, hence a map from the regular module after induction
and localization. We denote the map for the pair \((\mathcal O,0)\)
by \(z\).

\begin{proposition}\label{prop:pair}
The zero locus of a section gives natural homomorphisms
\[
 P_{S,\mathbb B}(X,\alpha)\longrightarrow L(X)
\]
compatible with transfers. In degree zero, composition with the
map induced by \(z\) gives the inclusion of clopen subsets into
\(L(X)\).

Let \(U_{S,\mathbb Q}\) be the ordinary framed degree module
\(X\mapsto\Gamma(X,\mathcal O_X)^\times\otimes_{\mathbb Z}\mathbb Q\)
with rationalized norm transfers. For rational coefficients the
pair module has a natural equivalence
\[
 P_{S,\mathbb Q}\simeq
 \Sigma\,J(U_{S,\mathbb Q})\quad\text{in }\mathcal G(S,\mathbb Q),
\]
where \(J\) on modules denotes induction followed by localization
and \(\Sigma\) is the pushout of \(0\leftarrow(-)\to0\).
\end{proposition}

\begin{proof}
Send a pair to the zero subset of its section. A product
of sections gives the union of their zero subsets. On a geometric
fiber the determinant of multiplication is zero precisely when
the section fails to be a unit in some local factor. This proves
the norm identity needed for transfer compatibility. On every
test use the operations of Lemma~\ref{lem:closed-local} with
\(Y=S\). Their degree relation and descent allow the operation
on pairs to extend by the induction adjunction above. The zero
section has full support, giving the asserted composite by
restriction to clopen pieces.

For the second assertion, extension from \(A_{S,\mathbb N}\) to
\(A_{S,\mathbb Q}\) on the simplicial terms is computed by animated
extension of scalars on values. To see this, write \(\mathbb Q\)
as a sifted colimit of finite free animated \(\mathbb N\)-modules
and apply the coefficient action of Lemma~\ref{lem:change-degree}.
Tensoring its image with the module and evaluating on an ordinary
test commutes with this colimit. On each finite free term the
formula holds by finite sums and the constant scalar matrices.

We spell out the group completion in this calculation. For any
discrete commutative monoid \(M\), the additive classifying space
of its animated extension to \(\mathbb Z\) agrees with \(BM\).
Indeed on a finite free monoid this follows from the equivalence
\(B\mathbb N\to B\mathbb Z\). One proof of the latter uses the
contractible nerve of the ordered set \(\mathbb Z\), on which
translation acts freely with quotient \(B\mathbb N\). The finite
free case suffices by filtered colimits and a simplicial free resolution, since the bar
construction uses finite products and geometric realization.
The extended module is grouplike, hence recovered by looping its
classifying space. For \(\mathcal O_{\mathrm{mult}}\), the absorbing
zero contracts the classifying space by a natural transformation
from the identity functor of the one-object category to the constant
functor. For \(\mathbb G_m\) this calculation leaves the discrete
group of units unchanged. Further rationalization is a filtered
colimit of multiplication maps, hence gives the ordinary rational
tensor product in the latter case.

The projection in each degree to the unit factors is compatible
with the norm maps and with the simplicial operators. After extension
it is therefore a levelwise equivalence to the bar construction of
\(\mathbb G_m\otimes_{\mathbb Z}\mathbb Q\) with its induced norms.
In a pointed semiadditive category the bar construction of the
additive monoid of an object computes its suspension. Indeed it is
the simplicial model for the tensor with the pointed simplicial
circle, with \(l\) summands in degree \(l\) and fold maps for the
inner faces. Induction and localization preserve this colimit.
\end{proof}

\begin{example}[Testing sections over a valuation ring]\label{ex:valuation}
Suppose \(S\ne\varnothing\). Before inverting \(d\), the map
\(z:H^{\mathrm{geom}}_{S,\mathbb B}\to P_{S,\mathbb B}\) given by the zero section
admits no retraction. Indeed a retraction evaluated on the universal
coordinate of \(\mathbb A^1_S\) would give a clopen subset containing
the origin and disjoint from \(\mathbb G_{m,S}\), by
Corollary~\ref{cor:boolean-unit}. This is impossible on any geometric
fiber. Furthermore \(z[d^{-1}]\) fails to be an equivalence.

Choose a valuation ring \(V\) over \(S\), with nonzero maximal ideal
and algebraically closed fraction field. For instance take a residue
field \(k\) of \(S\) and extend the \(t\)-adic valuation to an
algebraic closure of \(k((t))\). In all twists put
\[
 E(X,\alpha)=\operatorname{Map}(X(V),\mathbb B).
\]
Here \(X(V)\) is the set of \(S\)-morphisms. A correspondence acts
by taking the join of the values at the labels of all lifts of each
\(V\)-point to its support. Classical points of a derived scheme
factor through its truncation, and the functor of \(V\)-points takes
derived fiber products to fiber products of sets. This proves
functoriality. The joins are finite, since a \(V\)-point of a
finite support is determined by its generic fiber and a finite
scheme over a field has finitely many rational points.
A finite locally free algebra of positive rank over \(V\)
admits a \(V\)-point. Indeed a point of its generic fiber extends
over \(V\) by integrality. This gives \eqref{eq:boolean-degree}.
The ring \(V\) is strictly henselian, so Nisnevich covers split
on these point sets. Lemma~\ref{lem:boolean-action} now
gives a geometric Boolean motive, on which \(d\) acts by the identity.

There are two maps \(P_{S,\mathbb B}\to E\). In a trivialization
over \(V\), one tests whether the section is zero, the other whether
it belongs to the maximal ideal. Both tests are independent of the
frame, and both send tensor products to joins. To check the norm
law split a finite syntomic \(V\)-algebra into its henselian local
factors. The norm vanishes exactly when the section vanishes at a
generic geometric point, and lies in the maximal ideal exactly when
the section vanishes at a special geometric point. This follows by
testing the determinant of multiplication in the two fibers.
Every generic point extends over \(V\), and every closed point
is reached by such an extension from the corresponding local
factor. Thus the tests respect transfers and give maps by the
induction adjunction. They agree on the zero section, but the
universal coordinate evaluated at a nonzero nonunit separates them.
Since \(E\) is \(d\)-local, this proves the assertion.
\end{example}

\section{Complex analytic realization}\label{sec:analytic}

We construct categorical motivic spectra on derived complex analytic
spaces using the line exchange and zero section of
\eqref{six:exchange} and \eqref{six:zero}. For a qcqs derived scheme
\(S\) locally almost of finite presentation over \(\mathbb C\),
analytification induces strong monoidal left adjoints
\[
 \begin{aligned}
 \rho_S:\mathrm{CatSH}(S)&\longrightarrow
                    \mathrm{CatSH}_{\mathrm{an}}(S^{\mathrm{an}}),\\
 \rho_{S,R}:\mathrm{CatDM}(S,R)&\longrightarrow
                    \mathrm{CatDM}_{\mathrm{an}}(S^{\mathrm{an}},R).
 \end{aligned}
\]
Here \(R\) is any commutative semiring. The analytic relations make
sense on every analytic base, including those admitting no algebraic
model. To prove descent we compare direct images along finite
quasi-smooth maps at derived analytic germs. The approximation of
Section~\ref{sec:localized-continuity} then handles the full range of
finite maps allowed on the algebraic side.

\subsection{Twisted correspondences on derived analytic spaces}

Write \(\mathrm{dAn}_{\mathbb C}\) for derived complex analytic spaces
and holomorphic maps. We work locally in Hausdorff charts and allow
their gluings, including analytifications of nonseparated schemes.
We bound spaces and atlases by a fixed universe and form
presheaves and presentable categories in a larger one. All fiber products are derived.
A map is finite if its classical truncation is finite. Set
\(\mathbb A^r_B=B\times\mathbb C^r\) in analytic formulas.

Smooth tests are smooth maps \(U\to B\), locally open subspaces of
\(\mathbb A^r_B\) over \(B\). Equivalently the truncation is smooth
and the map of structure sheaves is strong
\cite[Definitions~5.45--5.46 and Proposition~5.50]{complex-cotangent}.
Indeed one lifts local smooth coordinates on the truncation and uses
strongness to identify all homotopy sheaves. Thus over a classical
\(B\) the smooth tests are classical. Even then their correspondence
supports and the sources of finite maps to \(B\) may be derived.
For example the derived self-intersection
\(0\times_{\mathbb C}0\) of the origin has a copy of \(\mathbb C\)
in homotopy degree one. It occurs both as a support over the point
and as a base for tests in the line exchange.

\begin{definition}\label{def:analytic-categories}
An object of \(\mathrm{Corr}^{\mathrm{tw}}_{\mathrm{an}}(B)\) is a
smooth test \(U/B\) with \(\alpha\in K(\operatorname{Perf}(U))\).
A morphism to \((V,\gamma)\) is a span over \(B\) and a path
\[
 U\xleftarrow{p}W\xrightarrow{g}V,\qquad
 [L^{\mathrm{an}}_{W/U}]+g^*\gamma\simeq p^*\alpha
                         \quad\text{in } K(\operatorname{Perf}(W)).
\]
The left leg is finite quasi-smooth, with quasi-smoothness given
locally by a derived zero locus in a smooth relative ambient space.
We take the space of these data, including equivalences and homotopies
of paths. Composition uses pullback of the spans and cotangent
transitivity. The tensor product uses products over \(B\) and addition
of the pulled-back twists.
\end{definition}

Local zero-locus presentations are stable under pullback and
composition. For the latter one works in smooth coordinates, lifts
the equations for the second cut to the first ambient chart and
concatenates the two lists of equations. The lift exists locally on
components since the first cut is a closed immersion on truncations.
The chosen homotopies give the identification of the two derived
zero loci. The paths for composition are intrinsic. As in
Proposition~\ref{prop:twisted-family}, the interval diagrams of
iterated pullbacks give filtrations of the relative cotangent
complexes, functorial under subdivision. Analytic cotangent base
change \cite[Proposition~5.38]{complex-cotangent} and additivity on
filtered perfect complexes give the coherent paths also under every
change of base. We obtain a contravariant diagram of symmetric
monoidal correspondence categories with finite sums.

Let \(L_{\mathrm{an}}\) impose open hyperdescent on additive
presheaves of spaces on these categories. We use the augmentations
of split hypercovers by open charts with the twist pulled back, with
all tensor parameters. A family of charts denotes the coproduct of
their representables, including for infinite families. Write
\(\mathcal G_{\mathrm{an}}(B)\) for this intermediate geometric
category and \(h_B(U,\alpha)\) for the image of the representable.
Day left Kan extension for a base map \(v:B'\to B\) sends this
object to \(h_{B'}(U\times_B B',v^*\alpha)\), with the pullback
on \(U\) understood. This defines \(v^*\), since the covering
relations pull back. For a smooth \(p\), composition of tests gives
\(p_\sharp\dashv p^*\). We put
\[
 p_!=p_\sharp\bigl(\operatorname{Th}(-[\Omega_p])\otimes-\bigr),
 \qquad \Omega_p=L^{\mathrm{an}}_p .
\]
The smooth base change and projection formulas follow on generators
as in Proposition~\ref{prop:smooth-adjunction}.

For the open localization a map of additive presheaves is inverted
exactly when it is an equivalence on the stalks
\[
 P_{T,t,\alpha}=\operatorname*{colim}_{t\in N\subset T}
                                  P(N,\alpha|_N).
\]
Indeed these stalks detect equivalences on the small open sites after
hypercompletion. They carry the covering relations on labels to
equivalences. A finite support over a germ splits into the local factors
of its closed fiber. By properness, after shrinking, each factor lies
over a chosen chart of the label. Local inverses lift the entire derived
label and likewise solve the matching problems in a hypercover.
Filtered colimits over the finite subfamilies suffice at every level.
This proves the assertion by restriction to graphs as in
Lemma~\ref{lem:basis}. It suffices to take integer input twists, since
the class of a perfect complex is locally identified with its rank.
This stalk criterion is used for open hyperdescent. To test
motivic equivalences we will instead use the defining relations
of the compatible localization.

For \(f:X\to B\) finite, the right adjoint \(f_*\) to \(f^*\) is given
by restriction to \(T_X=T\times_B X\). In fact raw restriction
\(R_f\) preserves colimits by additivity and preservation of sifted
colimits, and
\begin{equation}\label{eq:analytic-finite-stalk}
 (R_f P)_{T,t,\alpha}\simeq
        \prod_{x\in (T_X)_t}P_{T_X,x,\alpha|_{T_X}} .
\end{equation}
Here and below the index runs through the points of the classical
fiber. Inverse images of neighborhoods of \(t\) are cofinal among
neighborhoods of that fiber by properness. Disjoint neighborhoods of
the finitely many points are also cofinal, giving the product.
Thus \(R_f\) preserves open local equivalences. It preserves local
objects since open hypercovers pull back. In particular \(f_*\)
preserves colimits. Its base change along a smooth map follows by
evaluating both restrictions on the same test.

\subsection{The two tests and the analytic localization}

For a commutative square of derived analytic spaces
\begin{equation}\label{eq:an-square}
 \begin{array}{ccc}
 Y&\xrightarrow{h}&V\\
 {\scriptstyle q}\downarrow&&\downarrow{\scriptstyle p}\\
 X&\xrightarrow{f}&B
 \end{array}
 \qquad h,f\ \text{finite},\qquad q,p\ \text{smooth},
\end{equation}
form \(\chi_h:p_!h_*\to f_*q_!\) by \eqref{six:mate}.
Indeed for a test \((T,\alpha)\) over \(V\) the map \(T\times_VY\to T\times_BX\)
is finite by the graph argument on truncations. It is a map between
smooth \(X\)-spaces, hence quasi-smooth by local smooth coordinates
and the graph equations. Its cotangent class is
\([\Omega_q]-[\Omega_p]\) by transitivity. The smooth unit followed
by transfer along this map gives the required mate. Explicitly,
for an input \(E\) over \(Y\) the two steps take the form
\[
 \begin{aligned}
 E(T\times_VY,\alpha)&\longrightarrow
     (q_!E)(T\times_VY,\alpha-[\Omega_q])\\
 &\longrightarrow (q_!E)(T\times_BX,\alpha-[\Omega_p]).
 \end{aligned}
\]
The identification of transfers on the common iterated fiber product
proves the pasting law of Lemma~\ref{six:pasting}, with the same
cotangent filtrations. For a Cartesian square the transfer is the
identity. For the zero section the finite leg has cotangent class
\(-1\).

\begin{definition}[Categorical motivic spectra on analytic spaces]
\label{def:analytic-localization}
Let \(\pi_B:\mathbb A^1_B\to B\) denote projection and \(z_B\) its
zero section. For a finite \(f:X\to B\) write
\(f_1:\mathbb A^1_X\to\mathbb A^1_B\) for its base change.
Impose the analytic versions of
\eqref{six:exchange} and \eqref{six:zero},
\begin{align}
 (\pi_B)_\sharp(f_1)_*H &\longrightarrow
       f_*(\pi_X)_\sharp H, \label{eq:an-exchange}\\
 (\pi_B)_!(z_B)_*\mathbf 1_B &\longrightarrow
       \mathbf 1_B. \label{eq:an-zero}
\end{align}
In \eqref{eq:an-exchange} take \(H=h_{\mathbb A^1_X}(W,0)\)
for every smooth analytic test \(W\) over \(\mathbb A^1_X\)
with its given map to the line. It suffices to use smooth charts.
The arrow is Cartesian exchange after cancelling the line twist. In \eqref{eq:an-zero} use
\(\chi_{z_B}\) for \(q=f=\mathrm{id}_B\).
Let \(Q_B:\mathcal G_{\mathrm{an}}(B)\to
\mathcal G^0_{\mathrm{an}}(B)\) be the least compatible symmetric
monoidal localization inverting these arrows. Put
\[
 \boxed{\mathrm{CatSH}_{\mathrm{an}}(B)=
          \mathrm{CatSp}\otimes\mathcal G^0_{\mathrm{an}}(B)},\qquad
 m_{\mathrm{an}}(U,\alpha)=Q_B h_B(U,\alpha).
\]
Write \(\Pi_B^{\mathrm{an}}(U,\alpha)=
\mathbb F\boxtimes m_{\mathrm{an}}(U,\alpha)\).
The Tate object is \(\Pi_B^{\mathrm{an}}(B,1)\), with inverse
\(\Pi_B^{\mathrm{an}}(B,-1)\). No disk invariance is imposed.
\end{definition}

\begin{proposition}\label{prop:analytic-system}
This construction gives the least compatible monoidal localization
with categorical coefficients satisfying the two tests. It defines
a functor
\[
 \mathrm{CatSH}_{\mathrm{an}}:
 \mathrm{dAn}_{\mathbb C}^{\mathrm{op}}\longrightarrow
 \operatorname{Alg}(\operatorname{Pr}^{\mathrm L})_{\mathrm{CatSp}/}.
\]
In this system every comparison \(\chi_h\) of
\eqref{eq:an-square} is invertible.
\end{proposition}
\begin{proof}
Compatibility means closure of the inverted arrows under pullbacks,
smooth \(p_\sharp\) and finite \(f_*\) as in
Definition~\ref{six:compatible}. At each output base take the strong
saturation of \eqref{eq:an-exchange} and \eqref{eq:an-zero} after
every finite string of these operations and tensor products with
twisted representables, including the empty string. This is a set
in the chosen universe. Each operation preserves colimits and
appending it gives another such string. Tensor compatibility extends
to all objects by generation. This constructs \(Q\). Both functors
in each adjunction preserve the classes, so the adjunctions descend
with their units, counits and coherences as in
Proposition~\ref{six:compatible-descent}. Extending by the fixed
Gray factor amounts to using categorical translates on both sides.
Every compatible localization satisfying the tests inverts all
these arrows, proving minimality as in Theorem~\ref{six:least}.

For Cartesian squares with \(p\) an open immersion the comparison is invertible
already after open hyperdescent. On a represented input its target
has finite supports labelled over the open. At a point outside the
open such a support disappears on shrinking by finiteness. Inside,
the comparison restricts to the identity. This gives the open
counit equivalence as in Lemma~\ref{six:etale}. Integer twists
pass through \(f_*\) by invertibility, so open descent and colimits
extend \eqref{eq:an-exchange} to every input. Vertical pasting gives
exchange for affine space projections. Resolve a smooth map on its
source by open charts in such projections and use open exchange on
the preimages of the charts. This proves Cartesian exchange for all
smooth maps. Applying it to a pulled-back input and using the two
smooth projection formulas gives the finite projection formula
as in Proposition~\ref{six:cart}.

For a finite section \(s\) of a smooth map \(a\), write
\(\tau_{a,s}:a_!s_*\to\mathrm{id}\) for its comparison.
The projection formulas identify the line zero comparison on an
object with \eqref{eq:an-zero} tensored by that object, since the
mate keeps the external label. Pasting gives cancellation for the
zero of any affine space. Locally near a section, subtract its
coordinates in a smooth chart, retaining the homotopy to zero.
Open exchange permits this shrinking of the ambient space.
Open restrictions detect equivalences after \(Q\) by the open
resolution of the unit tensored with the object. This proves
cancellation for \(s\).

Finally, if \(i:D\to V\) and \(pi:D\to B\) are finite with \(p\)
smooth, the graph section in \(D\times_B V\) is finite. The
factorization \eqref{six:graph} gives \(p_!i_*\simeq(pi)_*\)
by Cartesian exchange and section cancellation. For
\eqref{eq:an-square} factor through \(X\times_B V\) and use
Cartesian exchange. It remains to compare \(b_!g_*\to a_!\)
for a finite map \(g:Y\to P\) between smooth \(X\)-spaces with
\(bg=a\). Locally on \(B\) and \(V\) we may assume \(p\) separated
by taking smooth charts and using the same open resolution.
Then \(P=X\times_B V\) is separated over \(X\).
The graph \(d:Y\to Y\times_X P\) is finite. For the projections
\(l,r\) to \(Y,P\), the composite
\[
 (al)_!d_*\longrightarrow b_!g_*\longrightarrow a_!
\]
is the triangle comparison for \(l,d\). Its first map is \(b_!\)
of the triangle comparison for \(r,d\). Both are invertible by
the preceding triangle argument, as desired.
\end{proof}

\subsection{Finite supports at a derived analytic germ}

Write \(\mathrm{dSch}^{\mathrm{afp}}_{\mathbb C}\) for qcqs
derived schemes locally almost of finite presentation over
\(\mathbb C\). For these schemes analytification takes values in
\(\mathrm{dAn}_{\mathbb C}\), preserves finite limits and identifies
the analytification of a relative cotangent complex with the analytic
cotangent complex
\cite[Proposition~3.7 and Corollary~5.25]{complex-cotangent},
\cite[Proposition~7.3]{complex-mapping}. It preserves smooth maps,
finite maps and local quasi-smooth presentations. Indeed finiteness
can be checked on truncations and a presentation by equations in
smooth coordinates analytifies to the same derived zero locus.
On perfect complexes analytification is exact symmetric monoidal.
It therefore carries the additivity paths for filtered cotangent
complexes to their analytic counterparts. These comparisons on the
interval diagrams give a morphism of the diagrams of twisted tests,
also on their full subcategories at zero twist.

Throughout this subsection \((T,t)\) is a derived analytic germ.
Put \(D=\mathcal O^{\mathrm{alg}}_{T,t}\), the underlying animated
ring. Thus \(\pi_0D\) is a noetherian analytic local ring with residue
field \(\mathbb C\) and each \(\pi_iD\) is finite over \(\pi_0D\).
We allow infinitely many nonzero homotopy groups. For a finite
support \(Z/T\) denote its algebra of germs along the fiber by
\[
 D_Z=\prod_{z\in Z_t}\mathcal O^{\mathrm{alg}}_{Z,z}.
\]
By finiteness this is the filtered colimit of the functions on the
inverse images of shrinking Stein neighborhoods of \(t\). By a germ
over \((T,t)\) we mean an object defined on such a neighborhood,
with mapping spaces computed by filtered colimit under restriction.

\begin{lemma}[Finite quasi-smooth germs]\label{lem:complex-germ}
The functor \(Z\mapsto\operatorname{Spec}D_Z\) identifies germs of
finite quasi-smooth analytic spaces over \((T,t)\) with finite
quasi-smooth schemes over \(\operatorname{Spec}D\). It identifies
their relative cotangent complexes. If \(A\to C\) presents a finite
quasi-smooth morphism of affine schemes in
\(\mathrm{dSch}^{\mathrm{afp}}_{\mathbb C}\) and a map
\(T\to(\operatorname{Spec}A)^{\mathrm{an}}\) is given, then for
\(Z=T\times_{(\operatorname{Spec}A)^{\mathrm{an}}}
(\operatorname{Spec}C)^{\mathrm{an}}\) the canonical map
\begin{equation}\label{eq:an-finite-algebra}
                 D\otimes_A^{\mathrm L} C\longrightarrow D_Z
\end{equation}
is an equivalence.
\end{lemma}
\begin{proof}
\emph{The local equations.}
Work on a single factor above \(t\). In a smooth ambient germ of
relative dimension \(m\), the equations cut out an isolated point
of the smooth closed fiber. There are \(m+n\) equations for some
\(n\geq0\). Choose \(m\) independent complex linear combinations
forming a system of parameters on that fiber. At each stage avoid
the finitely many subspaces of combinations vanishing on a
positive-dimensional irreducible component and the span of the
previous rows. Complete the rows to an invertible change of equations.

Let \(M\) be the ambient germ ring and \(C_0\) its derived quotient
by the first \(m\) functions. On truncations this cut is finite
near the point by the local analytic finiteness theorem
\cite[Ch.~I, Theorem~1.66]{complex-finite}. The sequence is regular
on the smooth closed fiber. Since \(\pi_0 M\) is flat over \(\pi_0D\),
the local flatness criterion successively gives a regular sequence
on \(\pi_0 M\) and a quotient finite free over \(\pi_0D\).
A derived analytic cut by functions is computed on the underlying
rings by the Koszul construction, by pullback along the zero
section \cite[Propositions~11.12 and 12.10]{dag-analytic}.
Smoothness gives
\(\pi_i M=\pi_i D\otimes_{\pi_0D}\pi_0M\).
The Koszul complex on each \(\pi_i M\) is therefore the base
change by \(\pi_i D\) of a flat resolution over \(\pi_0 D\) with
flat quotient. Its positive homology vanishes. The finite Koszul
filtration gives
\[
       \pi_i C_0\simeq\pi_iD\otimes_{\pi_0D}\pi_0 C_0 .
\]
In particular \(C_0\) is finite free over \(D\), as is seen by
lifting a basis. Its base change to \(\pi_0D\)
is \(\pi_0 C_0\). The closed fiber is a complete intersection also
algebraically, since completion gives the same Artin algebra.
Thus \(\pi_0 C_0\) is syntomic along the closed fiber by the flat
fiber criterion, and everywhere by openness and finiteness over
the local base. The algebra \(C_0\) is almost of finite presentation
over \(D\) by degreewise finiteness over a noetherian animated ring.
The identification
\[
 L_{C_0/D}\otimes_{C_0}^{\mathrm L}\pi_0 C_0
       \simeq L_{\pi_0 C_0/\pi_0 D}
\]
then gives perfectness and Tor-amplitude in \([-1,0]\) by the
cotangent criterion. This proves that \(C_0\) is finite syntomic
over \(D\). For \(m=0\) take \(C_0=D\).

The remaining functions give the germ algebra
\(C_0/\!/(a_1,\ldots,a_n)\) in the notation of
Section~\ref{sec:localized-continuity}. In particular the algebra
is finite quasi-smooth over \(D\). The natural map from its derived
tensor product with the residue field to the germ algebra of the
analytic closed fiber is an equivalence. For the first cut this
follows from freeness and the ordinary fiber calculation. The
remaining derived quotients commute with that tensor product.
Finite products give the assertion on the whole fiber.

\emph{Pullback of algebraic models.}
For \eqref{eq:an-finite-algebra} tensor first with the residue field
of \(D\). The preceding calculation and preservation of finite
limits by analytification identify the resulting map with the
comparison for a finite quasi-smooth scheme over \(\mathbb C\).
In a smooth ambient chart the algebraic and analytic local rings
at a complex point have the same completion
\cite[Exp.~XII, \S1]{sga-analytic}. Completing the two Koszul
complexes therefore identifies them. Their homology modules have
finite length, since the support is finite over the field, so
the comparison itself is an equivalence on the fiber. Both sides
of \eqref{eq:an-finite-algebra} are connective with degreewise
finite homotopy over \(\pi_0D\). For the source use finite
presentation over the noetherian animated ring \(D\) and finiteness
on truncations. For the target use the preceding Koszul description.
A first nonzero homotopy module of the cofiber would survive on
the residue field by Nakayama's lemma. This proves
\eqref{eq:an-finite-algebra}. For these models the cotangent
comparison follows from analytic cotangent base change and
\cite[Corollary~5.25]{complex-cotangent}.

\emph{Models and maps.}
Every finite quasi-smooth \(D\)-algebra descends to a finite
quasi-smooth algebra \(C\) over a finitely presented animated
\(\mathbb C\)-algebra \(A\) mapping to \(D\). Indeed write \(D\)
as a filtered colimit of such algebras. Use finite presentation
approximation for the algebra and its cotangent complex as in
Lemma~\ref{lem:smooth-kernels}. Finiteness on truncations spreads
by finitely many monic relations, and the complement of the
quasi-smooth locus has closed image after imposing finiteness.
The map from \(A\) is represented on a neighborhood of \(t\) by
compactness and the affine analytification adjunction. Thus
\eqref{eq:an-finite-algebra} realizes the given algebra analytically.

For an analytic finite quasi-smooth germ \(Z/T\) and a target model
\(Z'\) obtained from \(A\to C\) as above, one has
\begin{equation}\label{eq:an-germ-maps}
 \operatorname{Map}_{(T,t)}(Z,Z')
 \simeq\operatorname{Map}_{\operatorname{CAlg}_A}(C,D_Z)
 \simeq\operatorname{Map}_{\operatorname{CAlg}_D}
             (D\otimes_A^{\mathrm L}C,D_Z).
\end{equation}
Indeed on Stein neighborhoods take the fiber of the affine
analytification adjunction over the specified map to
\((\operatorname{Spec}A)^{\mathrm{an}}\)
\cite[proof of Theorem~3.10]{complex-mapping}. The inverse images
are Stein by finiteness. Taking the filtered colimit gives the
first equivalence by compactness of \(C\) as an \(A\)-algebra.
This argument for maps works for any finitely presented
\(A\)-algebra \(C\), including a smooth affine target, since only
the source \(Z\) needs to be finite over the germ. Taking the fiber
before the colimit allows \(A\) to be merely almost finitely
presented over \(\mathbb C\), with no uniform bound on the
truncations of the neighborhoods.

Choose a model of \(D_Z\). The corresponding map from \(Z\) to
that model given by \eqref{eq:an-germ-maps} is an equivalence of
germs. Indeed it identifies the finite sets of local factors and
their derived local rings. On truncations it is an isomorphism of
finite analytic germs by the description by finite coherent
algebras. After shrinking, the map is therefore a closed
immersion. Its analytic cotangent complex is
computed on underlying rings by
\cite[Corollary~5.33]{complex-cotangent}, hence vanishes at the
fiber points. Here taking a stalk commutes with the algebraic
cotangent construction. The relative complex is perfect by
transitivity between two quasi-smooth spaces over \(T\), so
it vanishes on a neighborhood of the fiber. Shrink the base by
properness and use the analytic \'etale criterion
\cite[Corollary~5.37]{complex-cotangent}. An \'etale map inducing an
isomorphism on truncations is an equivalence.

Thus every source is a model and \eqref{eq:an-germ-maps} gives
full faithfulness. The cotangent comparison is the canonical map
from the algebraic cotangent complex of \(D_Z/D\) to the germ of
the analytic one induced by the analytic derivation. It is an
equivalence on models as shown above, hence on all objects.
\end{proof}

\subsection{Analytic stalks and the finite direct-image comparison}

Let \(S\in\mathrm{dSch}^{\mathrm{afp}}_{\mathbb C}\) and
\(v:B\to S^{\mathrm{an}}\) be a holomorphic map. Denote by
\(a_{v,!}\) additive left Kan extension for analytification of
tests followed by base change to \(B\), and by \(a_{v,0,!}\)
its counterpart on ordinary framed tests. For \(v=\mathrm{id}\)
write \(a_!,a_{0,!}\). We use these functors to compute the
relations before passing to the motivic quotient.

\begin{lemma}[Evaluation at a germ]\label{prop:analytic-stalks}
Suppose \(S=\operatorname{Spec}A\), let \(T/B\) be smooth,
\(t\in T\) and \(D=\mathcal O^{\mathrm{alg}}_{T,t}\).
For any additive presheaf \(P\) on the algebraic twisted tests
and \(b\in\mathbb Z\), the canonical map
\begin{equation}\label{eq:complex-germ-kernel}
 \widehat P_b(D)=
 \operatorname*{colim}_{C\in\mathcal I_A(D)}
                   P(\operatorname{Spec}C,b)
        \longrightarrow (a_{v,!}P)_{T,t,b}
\end{equation}
is an equivalence. The same holds on ordinary framed tests.
In particular the ordinary framed kernels of degree \(n\geq0\)
satisfy, after open hyperdescent,
\begin{equation}\label{eq:complex-kernel-map}
 a_{v,0,!}K_{n,S}(-,Y)\xrightarrow{\ \simeq\ }
 K^{\mathrm{an}}_{n,B}(-,Y^{\mathrm{an}}\times_{S^{\mathrm{an}}} B),
\end{equation}
where the right side uses analytic spans from twist zero to twist
\(n\).
\end{lemma}
\begin{proof}
An object \(C\) of \(\mathcal I_A(D)\) gives a germ map to
\((\operatorname{Spec}C)^{\mathrm{an}}\) over \(S^{\mathrm{an}}\)
by the relative adjunction used in \eqref{eq:an-germ-maps}.
Together with the projection to \(B\) this gives the comparison by
the Kan extension unit and restriction along graphs. The construction
is a cone on the indexing category, including the homotopies over
\(A\). The index is sifted by Section~\ref{sec:variation}.

On a represented label \((Y,\gamma)\),
Lemma~\ref{lem:smooth-kernels} identifies the left side with
algebraic spans from \((\operatorname{Spec}D,b)\) to that label.
Lemma~\ref{lem:complex-germ} compares the underlying supports with
those of the right side. The map of a support to \(B\) is prescribed
by its left leg. Thus its remaining label is a map to
\(Y^{\mathrm{an}}\) over \(S^{\mathrm{an}}\). Formula
\eqref{eq:an-germ-maps} compares these mapping spaces by taking a
smooth affine chart of \(Y\) at the label of each local factor.
Such a chart contains the image of the corresponding algebraic
local scheme, and on the analytic side one shrinks by properness.
The comparisons agree on overlaps by the adjunction.

For the paths use
\[
 \operatorname{Perf}(D_Z)\simeq
 \operatorname*{colim}_{Z_t\subset N\subset Z}\operatorname{Perf}(N)
\]
by \cite[Corollary~4.15]{complex-mapping}, applied to the finite
set of points in the fiber. One may take disjoint Stein
neighborhoods, or inverse images of shrinking Stein neighborhoods
of \(t\). Algebraic \(K\)-theory preserves these filtered colimits
\cite{k-continuity}. The endpoints agree by cotangent comparison
and functoriality of the target twist, so the finite limit defining
the path space agrees as well. This proves
\eqref{eq:complex-germ-kernel} on representables. Extend by sifted
colimits. The proof at zero twists gives the ordinary assertion,
and its application to \(K_{n,S}(-,Y)\) gives
\eqref{eq:complex-kernel-map} by the same computation in degree \(n\).
All comparisons commute with composition and external products
by the pullback and transitivity paths on the models.
\end{proof}

Analytification sends \'etale hypercovers of smooth tests to
hypercovers by local isomorphisms. Indeed \'etale maps analytify
to local isomorphisms by the cotangent criterion and the classical
assertion on truncations. Covering families remain surjective on
points and the matching diagrams are preserved. The local lifting
of labels used above shows that \(L_{\mathrm{an}}a_!\) inverts
\eqref{eq:etale-augmentation}, including all tensor parameters.
In particular it induces a symmetric monoidal left adjoint
\[
 F_S:\mathcal G(S)\longrightarrow
                         \mathcal G_{\mathrm{an}}(S^{\mathrm{an}}).
\]
The pullback comparisons for maps in
\(\mathrm{dSch}^{\mathrm{afp}}_{\mathbb C}\) are equivalences on
represented tests by preservation of finite limits. The same is
true for smooth pushforward by composition of structure maps,
including its Thom twist by cotangent comparison. These
identifications extend by colimits with all coherences since
restriction along localization and then to additive generators
is fully faithful on colimit-preserving functors.

\paragraph{Finite direct images.}
If \(f:X\to S\) is finite quasi-smooth, the canonical mate
\begin{equation}\label{eq:an-finite-mate}
          F_S f_*\longrightarrow (f^{\mathrm{an}})_* F_X
\end{equation}
is an equivalence. To prove this, restrict to affines by smooth
restriction and write \(S=\operatorname{Spec}A\),
\(X=\operatorname{Spec}C\). Use a raw representative \(H\) over
\(X\), as finite restriction preserves covering equivalences on
both sides by Section~\ref{six:foundations} and
\eqref{eq:analytic-finite-stalk}. At a germ \(t\in T\) over
\(S^{\mathrm{an}}\) put \(D=\mathcal O^{\mathrm{alg}}_{T,t}\)
and \(D_x=\mathcal O^{\mathrm{alg}}_{T\times_{S^{\mathrm{an}}}X^{\mathrm{an}},x}\).
For an integer twist \(b\) the map on stalks is
\[
 \begin{aligned}
 (a_! R_f H)_{T,t,b}
  &\simeq \widehat{(R_f H)}_b(D)
   \simeq \widehat H_b(D\otimes_A^{\mathrm L} C)\\
  &\simeq \prod_{x\mid t}\widehat H_b(D_x)
   \simeq (R_{f^{\mathrm{an}}}a_! H)_{T,t,b}.
 \end{aligned}
\]
The first equivalence is \eqref{eq:complex-germ-kernel}. The
second uses Lemma~\ref{six:affine}, since tensoring with \(C\)
takes a smooth \(A\)-algebra to a smooth \(C\)-algebra and the
composite functor is left Kan extended from smooth algebras.
The third uses \eqref{eq:an-finite-algebra} and additivity on
disjoint unions, first on represented labels and then by sifted
colimits. The last uses \eqref{eq:complex-germ-kernel} over \(X\)
and \eqref{eq:analytic-finite-stalk}. These are the maps of the
mate itself. On the indexing graphs they restrict a label to the
germs of the base-changed test. This proves
\eqref{eq:an-finite-mate}.

These equivalences respect the arrows of the two tests. For the
line exchange the defining smooth unit retains its label and the
identification with smooth restriction is evaluation on the same
fiber product. For the zero section the transfer of
\eqref{six:mate} analytifies to the transfer along the pulled-back
finite leg with its specified cotangent path. These checks on the
Kan extension units determine the two comparisons as arrows by
adjunction. In particular the exchange check applies to \(f_1\)
as well as \(f\), since finite quasi-smooth maps are stable under
base change.

\subsection{Descent to categorical motivic spectra}

\begin{theorem}[Complex analytic realization]\label{thm:analytic-realization}
On \((\mathrm{dSch}^{\mathrm{afp}}_{\mathbb C})^{\mathrm{op}}\)
analytification induces a natural transformation with components
\[
 \boxed{\rho_S:\mathrm{CatSH}(S)\longrightarrow
                   \mathrm{CatSH}_{\mathrm{an}}(S^{\mathrm{an}})}
\]
in \(\operatorname{Alg}(\operatorname{Pr}^{\mathrm L})_{\mathrm{CatSp}/}\).
It takes \(\Pi_S(X,\alpha)\) to
\(\Pi_{S^{\mathrm{an}}}^{\mathrm{an}}(X^{\mathrm{an}},\alpha^{\mathrm{an}})\),
preserves categorical shifts and Tate twists, commutes with smooth
\(p_\sharp,p_!\) and with finite quasi-smooth \(f_*\), and inverts
the images of the \'etale hypercover augmentations.
\end{theorem}

\begin{proof}
Put \(\Phi_S=Q_{S^{\mathrm{an}}}F_S\) on the geometric factor.
For a finite quasi-smooth \(f\) the preceding comparison takes the
algebraic tests to \eqref{eq:an-exchange} and \eqref{eq:an-zero}
under analytification. To pass to the least compatible localization
we must also treat the strings in Theorem~\ref{six:least}.
Finiteness in Section~\ref{sec:foundations} is tested on
truncations and puts no bound on higher homotopy sheaves. We give the argument so as to specify
exactly which maps are analytified.

\paragraph{Reduction to smooth parameters.}
For \(U\) smooth affine of finite presentation over \(\mathbb Z\)
let \(J(U)\) be the arrows \(w\) of \(\mathcal G(U)\) such that
\(\Phi_{U_{\mathbb C}}(w_{\mathbb C})\) is invertible. The subscript
denotes base change along \(\operatorname{Spec}\mathbb C\to
\operatorname{Spec}\mathbb Z\). On an arbitrary derived affine \(D\)
take the strongly saturated class
\[
 V(D)=\left\langle
       h^*w\ \middle|\ h:D\to U,\quad w\in J(U)
       \right\rangle .
\]
This is the construction of \eqref{eq:smooth-parameter-relations}
with the indicated class of arrows on the parameter spaces.
It is stable under affine pullback. For a smooth affine map
\(p:E\to D\) and a label \(h:E\to U\), lift the pair along a
polynomial presentation and descend to finitely many variables as
in the proof of Lemma~\ref{lem:strings}. We obtain a smooth affine
map \(\widetilde p:\widetilde E\to\widetilde D\) with
\(\widetilde D\) smooth affine over \(\mathbb Z\) and a label \(\widetilde h:\widetilde E\to U\)
whose pullback is the given pair. Then
\(\widetilde p_\sharp\widetilde h^*w\in J(\widetilde D)\)
by the smooth comparison and compatibility of \(Q\). Smooth base
change proves \(p_\sharp h^*w\in V(D)\).

Integer twists preserve \(J\), so they preserve \(V\). Tensoring
by a smooth affine represented test with integer twist is
\(p_\sharp p^*\) followed by that twist. This gives tensor
compatibility by generation. Membership in \(V\) on an affine can
now be checked on an affine open cover by the open counit
resolution \eqref{eq:descent-counit}. On any qcqs derived scheme
require membership on all affine opens. This gives stability under
arbitrary pullback and smooth pushforward by resolving the source
over each affine target by affine opens and refining their
intersections, as in Theorem~\ref{thm:localized-continuity}.

\paragraph{Finite direct images and the two tests.}
For finite direct image it suffices by
Proposition~\ref{six:finitebc} and preservation of colimits to
treat \(f_*h^*w\) over an affine target with \(w\in J(U)\).
Lemmas~\ref{lem:finite-parametric} and~\ref{lem:finite-koszul-models}
express this arrow as a colimit of pullbacks of arrows
\(\widetilde f_*\widetilde h^*w\) on schemes
\(\widetilde D=\operatorname{Spec}A\) smooth over \(\mathbb Z\).
Here
\(\widetilde h:\widetilde X\to U\) is the lifted parameter and
\(\widetilde f:\widetilde X\to\widetilde D\) is given by a finite
algebra of the form
\[
 P/\!/(a_1,\ldots,a_r),\qquad
 P=A[x_1,\ldots,x_m]/(g_1(x_1),\ldots,g_m(x_m))
\]
with the \(g_i\) monic. In particular \(\widetilde f\) is
quasi-smooth. The monics form a regular sequence and the remaining
equations are imposed by derived pullback. The source may be
derived even when all the \(a_i\) vanish.

After complex base change both vertices admit analytification.
Algebraic finite base change and \eqref{eq:an-finite-mate} identify
the image of this arrow under \(\Phi_{\widetilde D_{\mathbb C}}\)
with
\[
 ((\widetilde f_{\mathbb C})^{\mathrm{an}})_*
 ((\widetilde h_{\mathbb C})^{\mathrm{an}})^*
                  \Phi_{U_{\mathbb C}}(w_{\mathbb C}).
\]
It is invertible by the definition of \(J(U)\). This proves
\(\widetilde f_*\widetilde h^*w\in J(\widetilde D)\), hence
\(f_*h^*w\in V(D)\).

The zero-section arrow comes from \(\operatorname{Spec}\mathbb Z\) and belongs to
\(J(\operatorname{Spec}\mathbb Z)\) by \eqref{eq:an-zero}.
For the line exchange use the assertion of
Lemma~\ref{lem:finite-koszul-models} for the arrow with its smooth
affine label over the line. Its finite models and their base changes
to the line are quasi-smooth. Their comparisons over the smooth
bases over \(\mathbb Z\) belong to \(J\) by \eqref{eq:an-finite-mate} and
\eqref{eq:an-exchange}. Their pullbacks are the prescribed exchanges
by smooth and finite base change, including the smooth unit defining
the arrow. This places every instance of \eqref{six:exchange} in
\(V\). We have proved that \(V\) contains all the geometric relations
of Theorem~\ref{six:least}.

\paragraph{Factorization.}
For an affine \(S\) over \(\mathbb C\) in the stated domain,
each parameter \(h:S\to U\) factors canonically through
\(h':S\to U_{\mathbb C}\), using the given complex structure.
Thus \(\Phi_S(h^*w)\simeq ((h')^{\mathrm{an}})^*
\Phi_{U_{\mathbb C}}(w_{\mathbb C})\) is invertible. By colimits
\(\Phi_S\) inverts \(V(S)\). On a general \(S\) use an affine open
cover, since analytic open restrictions detect equivalences.
Tensoring with \(\mathrm{CatSp}\) gives the required factorization
\begin{equation}\label{eq:analytic-descent}
       \rho_S L_S^0\simeq
       \mathrm{id}_{\mathrm{CatSp}}\otimes\Phi_S .
\end{equation}
Full faithfulness of restriction along the localizations, also in
several variables, descends the monoidal constraints, the equivalences
\((u^{\mathrm{an}})^*\rho_S\simeq\rho_{S'}u^*\) and the comparisons
for smooth and finite quasi-smooth maps with their coherences.

The formula on tests and the assertion on shifts and twists follow
from the construction. In particular the images of the generators
of Theorem~\ref{thm:compact} go to
\(G_{n,r}\boxtimes m_{\mathrm{an}}(X^{\mathrm{an}},a)\).
The \'etale assertion follows from the hypercover calculation
before \eqref{eq:an-finite-mate} and \eqref{eq:analytic-descent}.
\end{proof}

\subsection{Analytic categorical motives}

Write \(j_{\mathrm{an}}\) for the inclusion of the full subcategory
at zero twist. On this subcategory the left legs are finite
syntomic. Indeed in the first paragraph of the proof of
Lemma~\ref{lem:complex-germ} the framing forces \(n=0\), giving
a finite locally free algebra. The germ calculation gives local
freeness on neighborhoods as well. Indeed on truncations the
finite flat locus is open, and the same Koszul argument applies
there to every homotopy sheaf. For a commutative semiring \(R\) put
\[
 A^{\mathrm{an}}_{B,R}(U)=\operatorname{LC}(|t_0U|,R).
\]
The transfer of a function sums its values on the clopen pieces
of the support weighted by their finite locally free ranks.
Locally the sum is finite even for a function of infinite image,
by the splitting of finite germs and properness. Base change and
composition of finite locally free algebras give functoriality.
Exterior products make this a commutative Day algebra.

\begin{definition}[Analytic categorical motives]\label{def:an-motives}
For \(B\in\mathrm{dAn}_{\mathbb C}\) let
\[
 \begin{aligned}
 H^{\mathrm{geom},\mathrm{an}}_{B,R}
    &=Q_B L_{\mathrm{an}}j_{\mathrm{an},!} A^{\mathrm{an}}_{B,R},
 & HR_B^{\mathrm{an}}&=\mathbb F\boxtimes H^{\mathrm{geom},\mathrm{an}}_{B,R},\\
 M_R^{\mathrm{an}}(U,\alpha)
    &=HR_B^{\mathrm{an}}\otimes\Pi_B^{\mathrm{an}}(U,\alpha).
 \end{aligned}
\]
The geometric symmetry endows \(HR_B^{\mathrm{an}}\) with its
central structure. Define
\[
 \boxed{\mathrm{CatDM}_{\mathrm{an}}(B,R)=
 \operatorname{LMod}_{HR_B^{\mathrm{an}}}
                  \bigl(\mathrm{CatSH}_{\mathrm{an}}(B)\bigr).}
\]
\end{definition}

As in Theorem~\ref{thm:modules}, the description by right modules
is equivalent and the geometric factor gives
\[
 \mathrm{CatDM}_{\mathrm{an}}(B,R)\simeq
 \mathrm{CatSp}\otimes
 \operatorname{Mod}_{H^{\mathrm{geom},\mathrm{an}}_{B,R}}(\mathcal G^0_{\mathrm{an}}(B)).
\]
Indeed the free-module resolution and the bars for relative tensor
products take place in the geometric factor on exterior generators.
This keeps the categorical coefficients in their given order.

For \(S\in\mathrm{dSch}^{\mathrm{afp}}_{\mathbb C}\) the classical
truncation \(t_0S\) is quasi-compact and locally of finite type
over \(\mathbb C\). It therefore has finite Krull dimension.
By Corollary~\ref{cor:graph-named}, \(HR_S\) belongs to
\(\mathrm{CatSH}(S)\) for every commutative semiring \(R\).

\begin{proposition}[Analytic coefficients]\label{prop:an-coeff}
For every holomorphic map \(u:B'\to B\) and every
\(S\in\mathrm{dSch}^{\mathrm{afp}}_{\mathbb C}\) there are canonical
equivalences of central algebras
\[
 u^*HR_B^{\mathrm{an}}\simeq HR_{B'}^{\mathrm{an}},\qquad
 \rho_S(HR_S)\simeq HR_{S^{\mathrm{an}}}^{\mathrm{an}}.
\]
The equivalences are coherent in base maps and natural in \(R\).
\end{proposition}
\begin{proof}
For \(v:B\to S^{\mathrm{an}}\), restriction of clopen partitions
and their values induces a comparison of ordinary framed algebras
\begin{equation}\label{eq:complex-degree}
        a_{v,0,!}A_{S,R}\longrightarrow A^{\mathrm{an}}_{B,R}.
\end{equation}
On finite syntomic supports the ranks agree by
\eqref{eq:an-finite-algebra}. This proves compatibility with
transfers, and the comparison preserves products and constants.
Work over an affine open \(\operatorname{Spec}A\) of \(S\).
At a germ \(t\in T\) the source, by
Lemma~\ref{prop:analytic-stalks}, is
\[
 \operatorname*{colim}_{C\in\mathcal I_A(D)}
        \operatorname{LC}(\operatorname{Spec}C,R)
 \simeq\operatorname{LC}(\operatorname{Spec}D,R)\simeq R.
\]
The first equivalence follows as in
Proposition~\ref{prop:degree-base}. On affine tests the functor
of locally constant functions is the filtered colimit, over finite
subsets of \(R\), of the functors of maps to the corresponding
finite disjoint unions of the base. These are smooth affine
representables, so evaluation by the smooth index gives their
values on \(D\). The last equivalence uses locality of \(\pi_0D\).
The target stalk is also \(R\), and the map is the identity on
constants. Thus \eqref{eq:complex-degree} is an equivalence after
open hyperdescent. For the reduction to an affine open \(U\) of \(S\), restrict first
to \(v^{-1}(U^{\mathrm{an}})\). Base change of labels identifies
this restriction of the Kan extension with the extension for \(U\)
applied to the restriction of the input. This holds on represented
tests by the fiber product formula and extends by sifted colimits.
The restriction of \(A_{S,R}\) is \(A_{U,R}\).

The two inclusions at twist zero commute with the functor on
tests, giving \(a_{v,!}j_!\simeq j_{\mathrm{an},!}a_{v,0,!}\).
Induction preserves open local equivalences by adjunction against
restriction of hypersheaves. Applying induction and the two analytic
localizations to \eqref{eq:complex-degree}, and then extending by
\(\mathbb F\), gives
\[
        v^*\rho_S(HR_S)\simeq HR_B^{\mathrm{an}} .
\]
Taking \(v\) to be the identity gives the realization assertion.
Taking \(S=\operatorname{Spec}\mathbb C\) gives the identification
with the pullback from the analytic point for every \(B\).
The comparisons compose because inverse image of partitions does,
including for a string of base changes. The half-braidings agree
on exterior generators by geometric symmetry, hence on all
objects by colimits.
\end{proof}

\begin{theorem}[Realization with coefficients]\label{thm:an-motives}
For every commutative semiring \(R\), pullback defines
\[
 \mathrm{CatDM}_{\mathrm{an}}(-,R):
 \mathrm{dAn}_{\mathbb C}^{\mathrm{op}}\longrightarrow
           \operatorname{Alg}(\operatorname{Pr}^{\mathrm L})_{D(R)/}.
\]
Analytification induces a natural transformation in this target on
\((\mathrm{dSch}^{\mathrm{afp}}_{\mathbb C})^{\mathrm{op}}\)
with components
\[
 \boxed{\rho_{S,R}:\mathrm{CatDM}(S,R)
           \longrightarrow\mathrm{CatDM}_{\mathrm{an}}(S^{\mathrm{an}},R).}
\]
These strong monoidal left adjoints preserve categorical shifts
and Tate twists, and satisfy
\[
 \rho_{S,R} M_R(X,\alpha)\simeq
 M_R^{\mathrm{an}}(X^{\mathrm{an}},\alpha^{\mathrm{an}}).
\]
\end{theorem}
\begin{proof}
Proposition~\ref{prop:an-coeff} transports algebra actions under
analytic pullback and under \(\rho_S\). The resulting functors
preserve colimits and the two-sided bars for relative tensor
products. Their right adjoints apply the underlying right adjoint,
with action given by its lax monoidal structure and the adjoint
coefficient map. The adjunction on free modules follows from the
underlying adjunction and extends by the free-module resolution.
The comparisons of Proposition~\ref{prop:an-coeff} identify these
resolutions and tensor bars coherently for composites. In particular, for a premotive \(N\) over \(HR_S\) with underlying
premotivic spectrum \(E\), the underlying analytic object of
\(\rho_{S,R}L^0_{S,R}N\) is
\[
          (\mathrm{id}_{\mathrm{CatSp}}\otimes\Phi_S)(E)
\]
with the transported action of \(HR_{S^{\mathrm{an}}}^{\mathrm{an}}\).
This follows on free modules from \eqref{eq:analytic-descent} and
in general from the resolution and
Proposition~\ref{prop:module-local}. On finite free coefficient
modules constant matrices are preserved. Extension by sifted
colimits as in Lemma~\ref{lem:change-degree}, followed by tensoring
with \(\mathrm{CatSp}\), proves compatibility with the scalars
\(D(R)\) of \eqref{eq:base-coefficient-action}. The assertions on
shifts and twists follow from those for \(\rho_S\).
\end{proof}

\subsection{\'Etale localization and Boolean coefficients}

Write \(\mathrm{CatSH}_{\acute{e}t}(S)\) for the monoidal localization
of \(\mathrm{CatSH}(S)\) at the images of
\eqref{eq:etale-augmentation} with categorical coefficients, and
\(\mathrm{CatDM}_{\acute{e}t}(S,R)\) for the analogous localization
at the free-module images. Equivalently these impose together the
motivic relations and the \'etale hypercover relations, by the
universal property of localization and
Proposition~\ref{prop:module-local}. This description requires no
commutation of the two reflections.

\begin{corollary}\label{cor:analytic-divisible}
The two realizations factor naturally through
\(\mathrm{CatSH}_{\acute{e}t}(S)\) and
\(\mathrm{CatDM}_{\acute{e}t}(S,R)\), respectively. If \(R\) admits
a unital map \(\mathbb Q_{\geq0}\to R\), then
\[
 \mathrm{CatDM}(S,R)\xrightarrow{\ \simeq\ }
                 \mathrm{CatDM}_{\acute{e}t}(S,R).
\]
In particular this holds for \(R=\mathbb B\).
\end{corollary}
\begin{proof}
The hypercover assertion of Theorem~\ref{thm:analytic-realization}
passes to free modules by Theorem~\ref{thm:an-motives}. These
relations are preserved by pullback, which gives naturality.
Since \(S\) has finite Krull dimension, Theorem~\ref{thm:etale}
applies to these coefficients and already inverts the free-module augmentations
before motivic localization, so their images under \(L^0_{S,R}\)
are equivalences. The categorical hyperdescent assertion for these
motives is Theorem~\ref{thm:localized-etale}. For \(\mathbb B\)
send every positive rational number to one.
\end{proof}

\begin{conjecture}\label{conj:analytic}
For every \(S\in\mathrm{dSch}^{\mathrm{afp}}_{\mathbb C}\) the functor
\[
 \rho_{S,\mathbb B}:\mathrm{CatDM}(S,\mathbb B)
     \longrightarrow\mathrm{CatDM}_{\mathrm{an}}(S^{\mathrm{an}},\mathbb B)
\]
is conservative.
\end{conjecture}

\section{Extension of the ground field}\label{sec:fields}

Let \(K/k\) be an extension of fields. For a qcqs derived scheme
\(X\) over \(k\), put \(X_A=X\times_k\operatorname{Spec} A\)
for a \(k\)-algebra \(A\), and write \(f_A:X_A\to X\) for the
projection. The finite direct images of Section~\ref{six:foundations}
allow us to use closed points of arbitrary finite type parameter
schemes. In particular inseparability of the residue fields causes
no restriction on the argument.

\begin{theorem}\label{thm:fields}
Let \(R\) be a commutative semiring in which the image of every
positive integer is multiplicatively invertible. For every
extension \(K/k\), pullback
\[
 f_K^*:\mathrm{PCatDM}(X,R)\longrightarrow\mathrm{PCatDM}(X_K,R)
\]
is conservative. The same holds for geometric motives. In
particular these assertions hold for Boolean coefficients over
an arbitrary ground field.
\end{theorem}

\subsection{Transfer back from a finite extension}

\begin{lemma}\label{lem:finite-field-trace}
Suppose \(l/k\) is finite of degree \(d\) and \(h=f_l\).
Let \(C\) be a free module on a generator of
Theorem~\ref{thm:compact}. For every \(M\in\mathrm{PCatDM}(X,R)\)
there is a map, natural in \(M\),
\[
 \operatorname{Map}_{X_l}(h^*C,h^*M)
              \longrightarrow\operatorname{Map}_X(C,M)
\]
whose composite with pullback is multiplication by \(d\).
This also holds for the corresponding free geometric modules.
Here \(R\) may be any commutative semiring.
\end{lemma}
\begin{proof}
A tower of simple extensions presents \(l/k\) as a composite of
finite syntomic maps defined by monic equations. Trivialize each
cotangent class by the equation and the variable. Transitivity
supplies a framing \(\theta\) of \(L_{l/k}\). Pull it back to
\(h\) and to all the tests below. We construct a natural
transformation on the underlying spectra
\[
                  h_*h^*F\longrightarrow F .
\]
We do this first on additive geometric presheaves. For a
representable \(h_X(Y,\gamma)\), the restriction of the
base-changed representable has value on \((U,\alpha)\) given
by spans on the first line below. Send them to the second line,
retaining the same apex,
\[
 \begin{array}{ccccc}
 U_l&\longleftarrow& Z&\longrightarrow&Y_l\\
 \downarrow&&\Vert&&\downarrow\\
 U&\longleftarrow& Z&\longrightarrow&Y .
 \end{array}
\]
The new left leg is finite quasi-smooth. The path for it adds
the chosen trivialization of the pullback of \(L_{l/k}\) to
the original path. The two vertical projections need not be
smooth. Only \(U,Y\) must be smooth over \(X\).

For precomposition with a span of apex \(D\) over \(U\), the two
descriptions have the same apex by
\(D_l\times_{U_l} Z\simeq D\times_U Z\). For postcomposition use
\(Z\times_{Y_l}D_l\simeq Z\times_Y D\). On longer strings
these identifications are the iterated pullback identifications.
Transitivity of the cotangent filtration gives the same path
in either order, since moving the additional summand across
the other summands commutes with its specified path to zero.
This proves naturality on the two categories of tests, with
the coherences for composition. Extend by sifted colimits
of representables. Both functors preserve these colimits.
By Section~\ref{six:foundations}, restriction along the finite
map preserves Nisnevich equivalences. Consequently the map
descends to the indicated transformation and tensoring with
\(\mathrm{CatSp}\) gives it on categorical spectra.

On a representable the composite with the ordinary adjunction
unit pulls a span back to \(l\) and then forgets the two
base-changed endpoints. This is precomposition with
\[
                U\longleftarrow U_l\longrightarrow U
\]
with framing \(\theta\) translated by the given twist. The same
identity follows on all objects by the presheaf construction.
Now forget the module action on \(M\). Pullback of its underlying
object is the underlying object of \(h^*M\) by
Proposition~\ref{prop:degree-base} and the free module resolution.
Thus the transformation just constructed gives the required map
on mapping spaces by free module adjunction.

To identify the composite, Lemma~\ref{lem:degree} makes this
endomorphism of the free geometric module on \((U,\alpha)\)
multiplication by \(d\), by testing on all geometric modules
and applying Yoneda. Its exterior product with \(G_{n,r}\)
is therefore the same scalar on \(C\). This proves the formula
on the entire mapping space, including its higher homotopies.
\end{proof}

\subsection{Passage to arbitrary extensions}

\begin{proof}[Proof of Theorem~\ref{thm:fields}]
Index by the filtered poset of finitely generated \(k\)-subalgebras
\(A\subset K\), including \(k\) itself. For \(C\) as in
Lemma~\ref{lem:finite-field-trace} and for any \(M\), write
\[
 V_A(M)=\operatorname{Map}_{X_A}(f_A^*C,f_A^*M).
\]
We have
\begin{equation}\label{eq:field-mapping}
        \operatorname*{colim}_{A\subset K}V_A(M)\simeq V_K(M).
\end{equation}
Indeed the categories are compactly generated and their transition
functors preserve compact objects by Corollaries~\ref{cor:compact-modules}
and~\ref{cor:compact-pullback}. For compact \(M\) the formula
is the calculation of maps in a filtered colimit of small
categories, applied to the compact objects using
Theorem~\ref{thm:continuity}. More explicitly, the Ind-category
of the filtered colimit of the compact subcategories has the
required universal property for colimit-preserving functors,
since a functor on compact objects extends precisely when it
preserves finite colimits. Idempotent completion leaves maps
between objects of the diagram unchanged. For arbitrary \(M\)
write it as a filtered colimit of compact objects and use compactness
of each \(f_A^*C\), including \(f_K^*C\).

For every \(A\) choose a closed point of
\(\operatorname{Spec}A\). Its residue field \(l\) is finite
over \(k\) by the weak Nullstellensatz. Pullback to that point
gives \(V_A(M)\to V_l(M)\). Follow this by the transfer of
Lemma~\ref{lem:finite-field-trace} multiplied by the inverse
of \([l:k]\) in \(R\). This gives a retraction
\(V_A(M)\to V_k(M)\), natural in \(M\). We do not need the
choices of points at different stages to agree.

Suppose \(M\to M'\) becomes an equivalence over \(K\). Fix
\(y\in V_k(M')\) and write \(F_A\) for the homotopy fiber of
\(V_A(M)\to V_A(M')\) over the image of \(y\).
Filtered colimits of spaces commute with finite limits, so
\eqref{eq:field-mapping} gives
\(\operatorname*{colim}_A F_A\simeq *\).
Each map \(F_k\to F_A\) has a retraction by the naturality just
proved. Some \(F_A\) is nonempty, hence \(F_k\) is nonempty.
Every map from a finite sphere to \(F_k\) becomes nullhomotopic
at some stage by compactness, and applying the retraction makes
it nullhomotopic in \(F_k\). The case of the zero-sphere gives
connectedness. Thus \(F_k\) is contractible. This proves the
equivalence on maps from every \(C\), hence on the motives.
The same proof with the geometric generators gives the geometric
assertion.
\end{proof}

\begin{corollary}
If \(Y\) is any nonempty qcqs derived \(k\)-scheme, pullback
along \(X\times_k Y\to X\) is conservative with the coefficients
of Theorem~\ref{thm:fields}.
\end{corollary}
\begin{proof}
Choose a point of \(Y\) and restrict further to its residue field.
The composite is conservative by the theorem.
\end{proof}

\subsection{Sections on smooth models}
When the ground field extension admits smooth approximation,
sections of geometric Boolean motives have a particularly simple
description.

\begin{lemma}[Sections on smooth models]\label{lem:field-sections}
Suppose \(K\) is a filtered union of smooth finitely generated
\(k\)-subalgebras, \(X\) is classical affine of finite type over
\(k\), and \(f=f_K\).
For a separated smooth test \((V,\alpha)\) of finite presentation
over \(X_K\), choose a model over \(X_{A_0}\) and write
\((V_A,\alpha_A)\) for its pullback to \(X_A\) at each later stage.
For \(H\in\mathcal G(X,\mathbb B)\),
\begin{equation}\label{eq:field-sections}
 (f^*H)(V,\alpha)
     \simeq\operatorname*{colim}_{A\supseteq A_0} H(V_A,\alpha_A).
\end{equation}
In particular geometric pullback preserves finite limits.
\end{lemma}

\begin{proof}
Take all smooth finitely generated \(k\)-subalgebras of \(K\),
ordered by inclusion. They form a filtered system by the union
hypothesis. A model exists by finite presentation
and continuity of \(K\)-theory, and is independent of choices after
passing to the colimit. The composite \(V_A\to X_A\to X\) is smooth
of finite presentation. We view the given twist over \(X\) using
the twist convention of Section~\ref{sec:foundations}.

First compute the left Kan extension on additive presheaves. For the
representable of \((Y,\gamma)\), a label to \(Y\) over \(X\) on a
support over \(V_A\) is exactly a label to \(Y_A\) over \(X_A\), and
the two path conditions coincide. The finite derived supports, labels
and paths over \(V\) descend as spaces by the finite presentation
argument of Theorem~\ref{thm:continuity}. This proves the formula for
representables. It respects precomposition since spans between the
models also spread out and their pullbacks compute the same composition.
The formula follows on all additive presheaves by sifted colimits.
The same proof works for any smooth finitely presented test, using
the finite affine gluing argument of Theorem~\ref{thm:continuity}
when it is nonseparated. Thus the computation on underlying presheaves
precedes any restriction to the separated basis.
It computes the underlying pullback of raw modules as well. Indeed
the change of base of the ordinary degree algebra agrees with the
degree algebra of the new base by this same computation in rank zero,
since finite clopen partitions and their ranks descend. Induction
commutes with this change of base. One can now use the free-module
bar resolution.

For \(H\) local, the resulting presheaf already has the required
descent. Each finite Nisnevich distinguished square descends after
increasing the stage. Since values are sets and the matching limits
are finite, the colimit still satisfies the matching conditions.
This proves \eqref{eq:field-sections}. Limits of local modules are
computed on the underlying presheaves, so the same formula gives
left exactness.
\end{proof}

\clearpage
\part*{Appendices}
\addcontentsline{toc}{part}{Appendices}
\appendix

\section{Operations on framed kernels}\label{app:slice-operations}

We prove Proposition~\ref{prop:operations} on an arbitrary
classical qcqs base $S$. We use the notation of
Section~\ref{sec:perfect}. Fix $j\geq1$ and $n\geq0$. All
products are over $S$ unless another base is displayed, and
pullbacks and intersections involving a derived scheme are derived.
We suppress the identity on the smooth parameter $V$ in the
notation for maps of schemes. All operations below are maps in
$\mathcal P^{\mathrm{fr}}(S)$. In particular their parameter spaces
retain automorphisms of the supports, the paths in the spaces of
framings and compatibility with all strings of framed transfers.
Let $\lambda$ denote the map of spaces in
\eqref{eq:slice-operation}. Its higher naturality follows by
restricting the transfer functor of
Proposition~\ref{prop:perf-transfer} to maps from rank zero to
rank $j$ and taking the product with the identity of $V$.

\subsection{The inverse from the coordinate zero}\label{app:slice-support}

Let $b_j$ be the element of $K_j(\mathbb A^j\times Y,Y)$ with
support $\{0\}\times Y$, label the projection to $Y$ and framing
given by the ordered coordinate equations. Suppose that
$\alpha:K_j(-,Y)\to \operatorname{Perf}^{[-n,0]}_V$ is a framed natural operation.
The proposed inverse in \eqref{eq:slice-operation} sends $\alpha$ to $B$ defined by
\[
  C=\alpha(b_j),\qquad B=\mathrm R\pi_*C,\qquad
  \pi:\mathbb A^j\times Y\times V\longrightarrow Y\times V .
\]
The support of $C$ lies on the zero section, since $b_j$ is empty
off that section. We will show that its direct image is perfect and has Tor-amplitude
in $[j-n,0]$, with the convention that it vanishes if $j>n$.
Write $\mu$ for this operation on mapping spaces. Evaluation at
$b_j$ is a map of spaces and $\mathrm R\pi_*$ is a functor on
complexes, so the asserted bounds suffice to construct $\mu$.

\paragraph{Perfect direct images with finite support.} Locally let $A$ be the base ring and let a perfect
complex on a smooth affine $A$-scheme have support on a closed scheme
finite over $A$. Embed the ambient scheme into affine space over $A$.
The immersion is perfect, since both schemes are smooth over $A$.
Thus the complex is perfect over $R=A[t_1,\ldots,t_b]$. For each
coordinate choose a monic polynomial $f_i(t_i)$ annihilating the
coordinate on the finite support. Inverting $f_i$ kills the complex.
By compactness some power $f_i^{N_i}$ kills its identity morphism.
Hence it is a retract of its tensor product with the Koszul complex
on all these powers, by iteratively using the cofiber of a null map.
This tensor product is perfect over $A$ because the quotient by the
separate monic polynomials is finite free over $A$ and the sequence
is regular. This proves perfectness of the direct image. The same
argument applies to a derived zero locus in the smooth ambient by first
pushing through the perfect Koszul immersion.

One can work near the finite support throughout. For a finite closed
part defined by a finitely generated ideal, the cohomology modules
with that support are unions of submodules killed by powers of the
ideal. An \'etale neighborhood identifying the closed part identifies
all its thickenings. Thus the supported direct image is unchanged
under such passage. Over a henselian local base we may work separately
around the finitely many closed points of the finite support, choosing
disjoint pieces of the support and affine ambient charts there. All
finite presentations and the separation of these pieces spread to
a Nisnevich neighborhood. Derived base change for the direct images
is the affine tensor-product formula on these representatives.

We record the amplitude argument also for later use. A perfect complex
of amplitude $[-a,0]$ on a smooth $b$-dimensional variety over a field,
with zero-dimensional support, has no cohomology below $b-a$.
Indeed it is its own local cohomology with those supports, and local
cohomology of a vector bundle starts in degree $b$ by regularity.
Apply this on geometric fibers of $\pi$, using perfectness just proved
and the geometric fiber criterion for Tor-amplitude. If $j>n$ this forces $B=0$.
More generally, suppose $p$ is finite, quasi-smooth
of virtual dimension $-j$, and $L$ on its source has Tor-amplitude
$[-a,0]$. Locally present the source by $r+j$ equations in a
smooth relative $r$-fold \cite[Proposition~2.3.8]{virtual}.
Pushing $L$ into this ambient gives amplitude $[-a-r-j,0]$ by
the Koszul resolution and the projection formula. Applying the same
local cohomology bound in the fibers gives $[-a-j,0]$ for
$\mathrm Rp_*L$. Thus \eqref{eq:slice-operation} is well defined for $a=n-j$
when $n\geq j$. Derived base change and composition of direct images
give its naturality for framed spans, including all iterates.
Evaluating the operation associated to $B$ on $b_j$ gives the
direct image of $B$ along the zero section. Pushing down along
$\pi$ recovers $B$ since the composite is the identity.
This is an equivalence of functors on the allowed complexes
and gives a homotopy $\mu\lambda\simeq\mathrm{id}$ on cores.

For the converse we compare operations on germs carrying $j$
functions. On the quasi-finite locus the transfer law determines
the comparison. We first prove two lemmas that extend the comparison
over the remaining germs and keep track of the entire space of
choices.

\subsection{Extension of comparisons across high codimension}

For a smooth test $X$ and a quasi-compact open $U\subset X$, say
that the pair has relative codimension at least $c$ if its complement
in every geometric fiber over $S$ has codimension at least $c$.
In the arrow category of Nisnevich sheaves of spaces on smooth
tests, let $\mathcal H_c$ be the closure of these
pairs of representables under arbitrary colimits and retracts. We use
the same terminology for a map of presheaves after sheafification.
Finite products of pairs stay in $\mathcal H_c$, since products
distribute over colimits and products of the generating pairs have the
required codimension.

\begin{lemma}\label{lem:slice-hartogs}
Suppose $A'\to A$ is a map of framed presheaves which on restriction
to graphs belongs to $\mathcal H_c$, where $c\geq n+2$.
For any two maps $a,b:A\to \operatorname{Perf}^{[-n,0]}_V$, restriction gives an equivalence
on the spaces of paths from $a$ to $b$. Equivalently, writing
$\operatorname{Map}$ for the space of framed maps, the square
\[
 \begin{array}{ccc}
 \operatorname{Map}(A,\operatorname{Perf}^{[-n,0]}_V)&\longrightarrow&
                 \operatorname{Map}(A',\operatorname{Perf}^{[-n,0]}_V)\\
 \big\downarrow{\scriptstyle\Delta}&&\big\downarrow{\scriptstyle\Delta}\\
 \operatorname{Map}(A,\operatorname{Perf}^{[-n,0]}_V)^2&\longrightarrow&
                 \operatorname{Map}(A',\operatorname{Perf}^{[-n,0]}_V)^2
 \end{array}
\]
is Cartesian.
\end{lemma}

\begin{proof}
First work on graphs. For a generating pair and complexes $L,N$
on $X\times V$ of the indicated amplitude, the complex
$L^\vee\otimes N$ has Tor-amplitude in $[-n,n]$. Its derived sections
with support in $(X\setminus U)\times V$ start in degree $c-n\geq2$
by the following relative depth argument. On a noetherian base,
the depth at each point of the complement is at least the depth in
its fiber by flatness. The fiber is regular, so its depth is at least
$c$ \cite[Tags 0337 and 0AVZ]{stacks}. For an arbitrary affine base
cut out the closed complement on a smooth affine chart by a
finitely generated ideal. Descend the chart and these generators
to finitely generated $\mathbb Z$-algebras. Work in constant relative
dimension. The set of base points where the bound fails is
constructible by the fiber dimension theorem
\cite[Tag 05F9]{stacks}. Its pullback is empty at a sufficiently
late stage, as follows by writing it as a finite union of locally
closed constructible sets. The bound holds on all later models.
Derived sections with support of a vector bundle pass to this filtered
colimit by the finite \v{C}ech complex for a principal-open cover of the
complement. The claim for $L^\vee\otimes N$ follows using local
vector bundle models in degrees $[-n,n]$. The fiber of restriction
on derived Hom complexes therefore has no cohomology in degrees
$\leq1$. Restriction induces isomorphisms on cohomology in all
degrees $\leq0$, giving an equivalence on mapping spaces. This applies
in both directions, so it is an equivalence on the subspaces of
equivalences. In other words, the square obtained by mapping the pair
into the diagonal of $\operatorname{Perf}^{[-n,0]}_V$ is cartesian. This property passes to
colimits and retracts of pairs by taking limits.

Here are the details needed to retain transfers. Let $L$ be free
framed transfers on graph presheaves taking sums to products, $U_0$
the forgetful functor, and $R=U_0 L$. Here $L$ denotes the left
adjoint to graph restriction, independently of graph localization.
It sends the graph representable of $X$ to $h^{\mathrm{fr}}(X)$.
The graph presheaf category with the finite-product condition is the
localization imposing the empty cover and descent for disjoint unions.
Thus its further localization at the Nisnevich covers is the usual
Nisnevich sheaf category. We check that $R$ takes pairs
in $\mathcal H_c$ to pairs in $\mathcal H_c$. It suffices to do so
on the generating pairs. Indeed $R$ preserves sifted colimits and
takes a finite coproduct to a product, by semiadditivity on the framed
side. An arbitrary coproduct is a filtered colimit of the finite ones.
These facts can be used after Nisnevich sheafification as well.
Indeed $R$ takes the \v{C}ech resolution of a Nisnevich cover
to a Nisnevich equivalence by
\cite[Proposition~2.3.7(ii) and Remark~2.3.18]{framed}.
On henselian local sources the label lifts factor by factor through
the cover, since a finite algebra over a henselian local ring is a
product of henselian local rings. The class of maps sent by $R$
to Nisnevich equivalences is closed under coproducts of arrows
by the product formula, since graph sheafification preserves finite
products. It is also closed under geometric realizations and hence
all colimits of arrows. In particular it is closed under pushouts
of a map, computed as a pushout of arrows using two identity maps.
It satisfies two-out-of-three and contains the generating \v{C}ech
maps, so $R$ respects Nisnevich equivalences.

For clarity, the image under $R$ of any colimit of pairs belongs
to the closure under colimits of finite products of images.
Use the simplicial replacement of the diagram and write each
coproduct in its degrees as a filtered union of finite coproducts.
Thus the preceding argument and product closure reduce the claim
to generating pairs.

On a pair $U\subset X$ the resulting graph presheaves parametrize
finite syntomic framed algebras with a label into $X$, respectively
labels landing in $U$. The following description verifies the
codimension assertion. Work with $X$ quasi-projective and with
a fixed rank $d$. The stack of finite syntomic algebras is smooth
\cite[Example~3.3.2]{cobordism}. Choosing a basis of the underlying
module gives a $\operatorname{GL}_d$-torsor with Zariski local
sections. Its total space is the syntomic open of the scheme of
commutative unital algebra structures on $\mathcal O^d$. Thus we
have a smooth chart and its nerve has smooth terms. Over this
chart the scheme of labels is the Weil restriction
of $X$ along the universal finite locally free algebra. This is smooth
by infinitesimal lifting. On a geometric fiber, evaluation at each
of the finitely many reduced points of the algebra is smooth, by
the same lifting property for $X$ applied to the nilpotent thickening.
The bad labels are the union of the inverse images of $X\setminus U$
under these evaluations. The fiber dimension bound gives codimension
at least $c$ on each geometric $S$-fiber of the chart. The rank-zero part has empty bad locus.

Framings depend only on the finite algebra. Over an affine chart
write the relative cotangent complex as a two-term complex of
finite projectives of equal local ranks. Add an identity complex
on a complement to make the first term free. The second term has
the same constant rank and is free over the semilocal fiber algebra
at each point of the chart. Lift a basis and shrink on the chart,
using finiteness. This gives a reference framing. The remaining
choices form the loop space of the algebraic $K$-theory space of
the algebra, a colimit of smooth relative charts as explained in
Lemma~\ref{lem:slice-parameters} below. Pulling back the label charts to these
charts preserves the bound. Taking the realizations proves the
claim. Arbitrary smooth targets reduce to the affine basis by
Nisnevich covers and the same covers restricted to $U$.

Finally resolve $A$ and $A'$ by the free-forgetful bar construction.
It realizes to the original object since $U_0$ is conservative and
preserves geometric realizations, and the underlying augmented bar
construction is split. Mapping the resolution into $\operatorname{Perf}^{[-n,0]}_V$
gives a totalization whose terms on graphs use $R^aU_0 A$ and
$R^aU_0 A'$ for $a\geq0$. The graph argument applies at every term.
Taking the limit proves the assertion on paths, including their
higher coherences.
\end{proof}

\subsection{Parameters for equations and framings}

We spell out the auxiliary smoothness argument used in the proof.
A presheaf of spaces on affine schemes over an affine base $B$ will be
called a colimit of smooth charts if it is a colimit of representables
smooth and finitely presented over $B$. Equivalently its functor on
rings is left Kan extended from smooth algebras. We will also use this
description after Nisnevich sheafification. In that case the same
colimit description on a smooth base may be used on its smooth test
site, including tests whose map to the base is not smooth. Finite
products of such descriptions are allowed, since the indexing
category of smooth algebras mapping to a given algebra is sifted
(it has finite coproducts). Relative opens are allowed by pulling each
chart back to that open and using universality of colimits.

\begin{lemma}\label{lem:slice-parameters}
Let $B=\operatorname{Spec}R$ be affine and let $E$ be smooth affine
over $B$. Fix a finitely presented finite closed subscheme $D\subset E$ over $B$.
For an ordinary $R$-algebra $A$, let $H(A)$ denote the ring of the
henselization of $E_A$ along $D_A$. Let $G$ be a tuple in $H(R)$ and set
\[
  W(A)=H(A)/\!/G,\qquad
  I(A)=\operatorname{fib}\bigl(H(A)\longrightarrow W(A)\bigr).
\]
Here $/\!/$ denotes a derived quotient and the fiber is taken on
underlying modules. The spaces of elements of $H$, $W$ and $I$ are
colimits of smooth charts. The same holds for finite lists of
alternative equations for $W$ in this ambient, with chosen vanishing
homotopies on $W$ and the requirement that they present $W$ near $D$.
In this assertion $D$ lies on $W$, and the original equations give
the specified complete intersection presentation. Choices of
$K$-theoretic framing of a trivializable virtual bundle on this germ
also have such a description, Nisnevich locally.
\end{lemma}

\begin{proof}
The rings $H(A)$ are flat over $A$ since henselization is ind-\'etale.
They commute with filtered colimits by the \'etale-neighborhood
description. Henselization along a closed subset commutes with
quotients \cite[Tag 0DYE]{stacks}, so
\[
 H(A/J)\simeq H(A)\otimes_A A/J.
\]
If $A=A_1\times_{A_0}A_2$ with surjective arrows to $A_0$, the same
square of $H$'s is thus cartesian, also as a square of complexes.
The underlying modules of $W$ are represented by Koszul complexes
with terms finite free over $H$. The fiber $I$ is represented by the
corresponding shifted positive Koszul terms and is connective.
These complexes have flat terms over $A$ and the same base change
for quotients. In particular their squares are homotopy cartesian
and they give surjections on $\pi_0$ under quotients. Apply Mathew's
criterion \cite[Proposition~A.0.1]{cobordism} to the underlying
spaces. Explicitly, the three conditions are preservation of
filtered colimits, surjectivity on components for henselian
surjections, and preservation of pullbacks of two such surjections.
The flat complexes above verify the pullback condition even for
arbitrary surjections.

An equation with a specified nullhomotopy after pullback to $W$
is exactly an element of $I$. A tuple of the prescribed length
presents $W$ near $D$ if the corresponding conormal matrix is
invertible there. Indeed the tuple with its homotopies gives a map
from $W$ to its derived zero scheme. An invertible conormal matrix
makes the map \'etale there by the cotangent triangle, and the map
is a closed immersion on truncations. This is a relative open
condition because $D$ is finite over the base.

For the framing statement, after one trivialization the space of
choices is $\Omega K(W(A))$. The spaces $\mathrm{GL}_r(W(A))$ are
obtained from matrix spaces by an open condition, since invertibility
on the henselian germ can be tested on $D_A$. Here and below a
function restricting to a unit on the closed part of a henselian
pair is a unit. To see the assertion for higher homotopies, form the
symmetric monoidal groupoid of finite free modules with their
formal ranks and all changes of basis. Its space is
$\coprod_{r\geq0}B\operatorname{GL}_r(W(A))$, retaining the ranks
even over the empty germ. Each classifying space is the realization
of a diagram of finite powers, so these spaces are colimits of
smooth charts. The left Kan extension is computed at each algebra
by a sifted colimit. Group completion preserves these colimits
on underlying spaces, since group completion is a left adjoint
and sifted colimits of monoids and groups are computed on spaces.
The components after completion are the constant group $\mathbb Z$.
Thus the zero component also commutes with these colimits, by
taking the fiber over zero in spaces over $\mathbb Z$. Looping
connected pointed spaces preserves sifted colimits by the
description by group objects in spaces.

This computes $\Omega K(W(A))$. Indeed, after stabilization by
adding one free summand, the zero components for the free and
projective module groupoids both have the model
$B\operatorname{GL}_\infty(W(A))$. A projective in the component
of a free module becomes free after adding a free summand, since
a projective complement can be added to any stabilizing projective.
The same group-completion argument on these zero components gives
their common plus construction
\cite[Lemma~2.1.1 and Example~A.0.6]{cobordism}.
The same proof for finite locally free algebras omits the
henselization step, with invertibility tested on the finite scheme.
\end{proof}

\subsection{Germs and a deformation with fixed zero scheme}

\paragraph{Reduction to affine charts.}
The operation calculation is local on $S$. For an open immersion
$i:U\to S$ the framed pullback is restriction to tests over $U$,
as follows on representables and then on sifted colimits. The target
presheaf $\operatorname{Perf}^{[-n,0]}_V$ is the limit of the direct images of its
restrictions over a Zariski cover and its intersections, by descent
on each $X\times_S V$. Mapping into this limit and using adjunction
reduces \eqref{eq:slice-operation} to the same calculation on the opens, since
the kernels also restrict to the corresponding kernels. One can
first use a finite affine cover, then cover the intersections
(which are separated) by affines with affine intersections.
We may thus suppose $S$ affine.

Fix a smooth affine $Y$ over $S$ with trivialized relative tangent
bundle. Such $Y$ form a basis for the target calculation. For separated $Y$ use an
affine open cover with such trivializations and its \v{C}ech resolution.
Its intersections are affine and inherit a trivialization from the
first factor. An arbitrary smooth target first reduces to the separated
case by an affine cover, since the iterated intersections are separated.
The kernel with target $Y$ is the realization of this resolution
after Nisnevich localization for the purpose of mapping into $\operatorname{Perf}^{[-n,0]}_V$.
Indeed $\operatorname{Perf}^{[-n,0]}_V$ is $(n+1)$-truncated, since the maps between two
such complexes have no homotopy groups above degree $n$.
In this argument and in \eqref{eq:slice-germ-quot} below, equivalences
on Nisnevich stalks suffice after truncation. One may truncate
objectwise, which preserves the finite-product condition, and sheafify
on graphs with framed transfers \cite[\S 3.2]{framed}.
On a henselian local source the finite
support splits into local factors, and the label of each factor lifts
to any open containing the image of its closed point. The same
argument applies to derived labels, since passage to an open is
tested on truncations. This is the target-cover argument of
Section~\ref{sec:foundations}.

\paragraph{The space of germs.}
A section of the framed presheaf $F$ over $X$ consists of
\begin{itemize}
\item a quasi-smooth map $p:W\to X$ of virtual dimension zero
with a framing of $L_{W/X}$,
\item a map $(t,g):W\to\mathbb A^j\times Y$ for which
$Z=W\times^{\mathrm R}_{\mathbb A^j}0$ is finite over $X$.
\end{itemize}
Only the henselian germ of these data along $t_0Z$ is retained.
We give some details of this convention. On affine tests take affine
derived neighborhoods of finite presentation and henselize along
$t_0 Z$, with equivalences of the resulting marked derived germs.
One can equivalently use the filtered system of \'etale neighborhoods
inducing the identity on the closed part. All finite-presentation
data and homotopies are taken on this system. Henselization is
ind-\'etale, so the relative cotangent complex on the germ is the
one pulled back from a neighborhood. For this convention we allow
Nisnevich sheafification throughout. Pullback means derived base
change followed by passage to the germ again. Precomposition by
$X'\leftarrow V'\to X$ pulls back to $V'$ and composes with the
finite syntomic left leg. The framing is the sum given by
transitivity. These rules are well defined on germs because
neighborhoods stay neighborhoods under base change, and they respect
composition by associativity of derived pullback. Taking disjoint
pieces gives the product property. The subpresheaf $F^\circ$ requires
$p$ to be quasi-finite at all points of $t_0Z$.

After Nisnevich sheafification we have maps
\[
     K_j(-,Y)\xrightarrow{\ s\ }F\xrightarrow{\ u\ }K_j(-,Y),
     \qquad us\simeq\mathrm{id}.
\]
Sheafification leaves all mapping spaces into $\operatorname{Perf}^{[-n,0]}_V$ unchanged.
Here $u$ cuts by the $j$ equations and keeps the label. For a kernel
$X\leftarrow Z\to Y$, the section $s$ takes
$W=Z\times\mathbb A^j$, $t$ the projection, and both other maps
pulled back from $Z$. Its relative cotangent class over $X$ is
$[L_{Z/X}]+[\mathcal O_Z^j]$ pulled back to $W$. To specify the
framing without an ordering convention, apply the cotangent triangle
for $Z\to W\to X$ on the zero section. Adding the coordinate-cut
framing gives an equivalence from framings of $L_{W/X}|_Z$ to the
degree-$j$ framings of $Z/X$, by translation of paths in $K(Z)$.
Pull the inverse image of the given framing back along $W\to Z$.
Transitivity then gives $us\simeq\mathrm{id}$ naturally, including
for a derived $Z$.

\begin{lemma}\label{lem:slice-germ}
On restriction to graphs, $F^\circ\to F$ belongs to $\mathcal H_c$
for every positive integer $c$.
\end{lemma}

\begin{proof}
The assertion uses colimits of pairs, so we may use covers and
their entire \v{C}ech nerves. We explain the charts first, then
the deformation on them.

\paragraph{Embeddings.}
Nisnevich locally on $X$ embed the germ as a derived closed subspace
of the germ of
\[
             E=X\times Y\times\mathbb A^j\times\mathbb A^r
\]
over $X\times Y\times\mathbb A^j$. The maps to $Y$ and
$\mathbb A^j$ are the given ones. Such a choice is possible by
taking a finite type affine neighborhood, adding generators of
its ordinary algebra and using the graph. Use all $r$.
A list of embedding choices is one embedding into the product of
the ambient spaces over $X\times Y\times\mathbb A^j$, with the
condition that each projection still embeds the germ. Thus we can
use a combined ambient with extra projection conditions on every
term of this first nerve.

For precision, each projection must embed the ordinary finite closed
part $t_0Z$ and be unramified on truncations along that part. These
are equivalent to a closed immersion of germs. Indeed, after shrinking near the marking, the unramified
projection on truncations is separated and quasi-finite. By
Zariski's Main Theorem it is an open in a finite scheme over the
projected ambient. Over the projected closed part the specified
section is open by unramifiedness and closed by separatedness.
Lift its idempotent over the henselian pair. The resulting finite
summand lies in the original open, since its closed complement has
finite image disjoint from the closed part. Its algebra is generated
as a module by $1$ by Nakayama's lemma. It gives the desired closed
immersion of germs by compatibility of henselization with finite
maps \cite[Tag~0DYE]{stacks}. The conditions are open over
$X$, by finiteness of $t_0Z$. In particular they are unchanged by a
deformation fixing $t_0Z$ and the first-order equations along it.

\paragraph{Equations.}
Let $b$ be the relative dimension of the combined ambient over $X$,
working on components. By the cotangent triangle, this immersion is
quasi-smooth of virtual codimension $b$. Choose $b$ equations
$G=(G_1,\ldots,G_b)$ for it in the ambient henselian germ, including
the identification with their derived zero. These choices cover
locally over $X$. Indeed at a henselian local base the closed part
is finite, the ambient germ is semilocal, and the conormal bundle
has a basis that can be lifted to equations with nullhomotopies.
The derived zero presentation follows from the conormal criterion,
as in \cite[Lemma~2.3.5 and the proof of Proposition~2.3.8]{virtual}. The finite data spread out.
Use a second \v{C}ech nerve for this choice.

Fix the number of ambient coordinates in each of the chosen
embeddings and the dimension of the ambient fiber. We may make
these choices separately on the clopen pieces of the base where
they are constant. The chart with just the first tuple of equations,
forgetting the framing, is a presheaf of ordinary equation data. One records the
finite closed part in the ambient and a tuple in the corresponding
henselization whose common zero with $t$ has that closed part.
The derived scheme, with its identification, is then specified.
In particular its automorphisms respecting this identification
introduce no further data. Extra tuples in the nerve, with their
identifications, are precisely the choices in Lemma~\ref{lem:slice-parameters}.
The chosen ambient tangent basis and first tuple give a reference
framing. All other framings are therefore accounted for by the same
lemma. This treats the full spaces of choices in the two nerves.

\paragraph{Changing the equations.}
On the chart with one tuple, choose a fixed finite set of algebra
generators for $Y\times\mathbb A^j\times\mathbb A^r$ over $S$
(including the coordinates $t_a$). For an integer $N$, take
independent coefficients of polynomials $M_{ia}$ of degree at most
$N$ in these generators and replace
\begin{equation}\label{eq:slice-deform}
           G_i\quad\text{by}\quad
           G_i+\sum_{a=1}^j M_{ia}t_a^2
             \qquad (1\leq i\leq b).
\end{equation}
This is a deformation of the germ over the product with an affine
parameter space. It fixes the entire derived zero of $(G,t)$ by a
triangular change of equations. The use of squares preserves the
first-order conditions of the embedding charts. It also keeps the
ambient henselian germ fixed over the new base, in the sense of base
change followed by henselization. The original datum occurs at zero
parameters.

The bad locus on the parameterized chart has codimension at least
$N+1$, uniformly on geometric fibers over $X$. To check this, descend
the finitely many functions to an affine \'etale neighborhood of the
closed part. On a geometric fiber work off $t=0$ in this
$b$-dimensional neighborhood. Cut there one row at a time.
If all preceding rows have cut the dimension down as expected, the
first failure requires the next equation to vanish identically on
one of finitely many positive-dimensional irreducible components.
On such a component some $t_a$ is nonzero and some ambient generator
$z$ is nonconstant, since the neighborhood is \'etale over the
ambient. The $N+1$ functions
\[
              t_a^2,\ t_a^2z,\ \ldots,\ t_a^2 z^N
\]
are linearly independent on that component. Consequently, for each fixed choice of the preceding rows the
failure locus is a finite union of affine linear subspaces of
codimension at least $N+1$ in the next row. The dimensions of the
successive partial zero schemes off $t=0$ have constructible strata
by \cite[Tag~05F9]{stacks}. Applying the fiber dimension bound
over the preceding rows, then over each geometric fiber of $X/S$,
proves the asserted estimate in the total parameter space. If the
final fiber has positive dimension through a marked point, a
positive-dimensional component must meet the open just considered,
since the intersection with $t=0$ is finite. Thus every failure of
quasi-finiteness along the support is covered by this estimate.
The bad locus on the base is closed, by openness of quasi-finiteness
and finiteness of the marked part. Its complementary open is
quasi-compact by finite presentation. Indeed on a noetherian model of
the neighborhood, equations and marked finite scheme, the quasi-finite
locus is open, and quasi-finiteness at a point is tested by the local
fiber dimension, compatibly with extension of the residue field. The
bad locus on the base is the finite image of the closed bad part
of the marking. The good open therefore pulls back from a quasi-compact
open on such a model. The same approximation applies to the open
conditions on the additional charts.

\paragraph{From a deformation to a statement about pairs.}
This last step is important for coherence. Write $P$ for the
one-tuple chart and $P^\circ$ for its good open. For every smooth
affine $X\to P$, the construction gives $D(X)=X\times\mathbb A^m\to P$,
where $m$ is the number of coefficients in \eqref{eq:slice-deform}.
Here $X$ is smooth over $S$ and its map to $P$ is arbitrary.
For fixed ambient coordinates and fixed $N$, the polynomial
parameters are the same on every such $X$. Under a map of these
tests the deformed tuple pulls back to the deformed tuple, with
the same marking after passing to the germ. Hence this is a functor
on the category of elements. The zero sections give a
natural map from the original diagram to this diagram over $P$.
Consequently
\[
   P\ \longrightarrow\ \operatorname*{colim}_{X\to P}D(X)
           \ \longrightarrow\ P
\]
is the identity, by Yoneda density. Pull back this retraction along
$P^\circ\to P$. The middle pair is a colimit of generating pairs of
codimension at least $c$ as soon as $N+1\geq c$. More generally,
pull it back along any of the charts $P'\to P$ of additional
equations and framings. By Lemma~\ref{lem:slice-parameters},
$D(X)\times_P P'$ is a colimit of smooth charts over $D(X)$, after
Nisnevich sheafification. Codimension is preserved under such smooth
base changes. Universality of colimits gives the same conclusion
for the pair over $P'$. Taking the realizations of the two nerves
proves the lemma.
\end{proof}

\subsection{Recovery from the finite syntomic locus}
\begin{proof}[Conclusion of the proof of Proposition~\ref{prop:operations}]

Fix $\alpha$ in the right side of \eqref{eq:slice-operation} and $C=\alpha(b_j)$.
The two maps from $F$ to $\operatorname{Perf}^{[-n,0]}_V$ that we must compare are
\begin{equation}\label{eq:slice-compare}
   \alpha u,\qquad
   (p,t,g)\longmapsto \mathrm Rp_*(t,g)^*C .
\end{equation}
We justify the second map also for the germs where $p$ is not finite.
The pulled-back complex has cohomology supported on $t_0Z\times V$.
Locally on the base, work with an affine representative near the
support. The finite-support argument in Section~\ref{app:slice-support} proves independence
of the germ representative, derived base change and perfectness.
On a
geometric fiber in an ambient smooth $b$-fold the Koszul complex
for $W$ has length $b$. With the pulled-back complex the amplitude
lies in $[-n-b,0]$, with finite support. The local cohomology argument
of Section~\ref{app:slice-support} therefore gives $[-n,0]$ after pushforward.
These constructions use only pullback, composition of direct images
and base change on complexes with finite support. They give a
natural map for the framed action, since precomposing a germ with
a finite syntomic span performs exactly the corresponding pullback
and direct image. The compatibilities under iterated base change are
those of derived tensor product.

On $F^\circ$ the two maps \eqref{eq:slice-compare} have a specified
equivalence. To see it we use the following identification after
Nisnevich sheafification and truncation through degree $n+1$,
which suffices for mapping into $\operatorname{Perf}^{[-n,0]}_V$.
\begin{equation}\label{eq:slice-germ-quot}
 F^\circ\simeq
 \operatorname{cofib}\left(
   h^{\mathrm{fr}}((\mathbb A^j\setminus 0)\times Y)
       \longrightarrow h^{\mathrm{fr}}(\mathbb A^j\times Y)\right).
\end{equation}
The map from the second representable retains the germ of a finite
syntomic labelled span along its cut. To check \eqref{eq:slice-germ-quot},
take a henselian local source. Every quasi-finite germ here is
represented by the finite summand through the marked closed points,
by the henselian decomposition for quasi-finite morphisms
\cite[Tag~04GJ]{stacks}. This
summand is classical finite syntomic by virtual dimension zero
\cite[Lemma 2.2.1]{cobordism}. It is already henselian along the marked
part, since each of its local factors meets that part at the closed
point. Thus its labels, framing and equivalences are recovered from
the germ. Conversely an arbitrary finite syntomic span splits
canonically into the factors meeting the cut and those disjoint from
it. This gives a product decomposition of the spaces, compatible
with sum, in which the first representable of \eqref{eq:slice-germ-quot}
supplies the disjoint factors. Taking the cofiber deletes those
factors. In this calculation cofibers on evaluation are taken in
commutative monoids in spaces, since evaluation with its additive structure
preserves sifted colimits and finite biproducts, hence colimits.
The calculation passes to stalks by finite presentation and
continuity of framings. It proves \eqref{eq:slice-germ-quot} in the indicated truncation with transfers
since the specified map to the germ is natural.

On the second representable in \eqref{eq:slice-germ-quot} the two maps
agree by the definition of $C$ and the transfer law for $\alpha$.
On the first they are zero with contractible choices, because the
zero complex has contractible automorphism space. This supplies
the path on $F^\circ$. Lemmas~\ref{lem:slice-hartogs} and \ref{lem:slice-germ} extend
it to a path on $F$ with contractible choice. Explicitly,
$\operatorname{Map}(K_j(-,Y),\operatorname{Perf}^{[-n,0]}_V)$ maps to
$\operatorname{Map}(F,\operatorname{Perf}^{[-n,0]}_V)^2$ by \eqref{eq:slice-compare}.
Pull the Cartesian square of Lemma~\ref{lem:slice-hartogs} back
along this map. The path on $F^\circ$ is a section of the
resulting family on the right, since evaluation and the framed
transfer law apply to the universal family of operations. The
Cartesian property lifts this section, giving a homotopy on the
entire space of operations.

Pull the path back along $s$. For $X\xleftarrow{p}Z\xrightarrow{g}Y$
the second expression now pushes from $Z\times\mathbb A^j$. Pushing
first to $Z$ gives $g^*\mathrm R\pi_*C$ by affine derived base change.
Thus the path identifies $\alpha$ with
\[
                (p,g)\longmapsto \mathrm Rp_*g^*\mathrm R\pi_* C.
\]
This is the homotopy $\mathrm{id}\simeq\lambda\mu$.
Together with the other composite in Section~\ref{app:slice-support}
it proves that \eqref{eq:slice-operation} is an equivalence.
\end{proof}

\section{Base change to the dual numbers}\label{app:per-counter}

Let \(k\) be a field, \(R=k[\varepsilon]/(\varepsilon^2)\) and
\(f:\operatorname{Spec}R\to\operatorname{Spec} k\). Subscripts
\(R\) and \(k\) on motives will indicate the corresponding affine
bases. Consider the complex
\begin{equation}\label{eq:per-bad}
 M=\bigl[R\xrightarrow{\varepsilon}R
             \xrightarrow{\varepsilon}R\bigr]
 \qquad\text{in degrees }-2,-1,0 .
\end{equation}
It defines a section of \(\mathrm{EKGL}_R\) by
Proposition~\ref{prop:sections}. It has the same class as the
trivial line in \(K_0(R)\).

\begin{theorem}\label{thm:per-counter}
On components of maps from \(\mathbf 1_R\), the comparison
\(\sigma_f:f^*\mathrm{EKGL}_k\to\mathrm{EKGL}_R\)
misses the component of \(M\). The comparison
\(\rho_f:f^*\mathrm{CatKGL}_k\to\mathrm{CatKGL}_R\)
misses its image under the vertical map of \eqref{eq:per-base}.
In particular neither comparison is an equivalence.
\end{theorem}

Every \(R\)-point of a smooth \(k\)-scheme lifts modulo
\(\varepsilon^3\), whereas the complex \(M\) does not. To use this
observation in \(\mathrm{PCatSH}\) we need a condition on complexes
that survives both transfers and descent. We formulate such a condition
using the square of a lifted differential. We then construct a target
with all adjoints in which the same obstruction can be tested.

\subsection{The obstruction to lifting a differential}

For an algebraically closed extension \(F/k\) write
\(R_a(F)=F[\varepsilon]/(\varepsilon^a)\).
Use the inclusion of constants and the generator \(\varepsilon\)
to regard these as \(k\)-algebras. We use \(R_2(F)\) as an
\(R\)-algebra and the surjection \(R_3(F)\to R_2(F)\) as a
square-zero extension of \(k\)-algebras. For a perfect complex
\(C\) over \(R_2(F)\), choose a bounded free model, lift its graded
modules to free modules over \(R_3(F)\) and lift each differential
as a graded map. We impose no relation on successive lifted maps.
The square of the lifted differential \(\widetilde d\) is divisible
by \(\varepsilon^2\). Its coefficient of \(\varepsilon^2\) defines
a map
\[
 \omega_C=\frac{\widetilde d^{\,2}}{\varepsilon^2}
               \bmod\varepsilon
 \colon C_F\longrightarrow C_F[2],
 \qquad C_F=C\otimes^{\mathrm L}_{R_2(F)}F .
\]
Here division uses the isomorphism \(F\simeq(\varepsilon^2)\)
inside \(R_3(F)\), sending \(1\) to \(\varepsilon^2\), on each
matrix entry. This is a chain map since \(\widetilde d\) commutes
with its square.
Lift a chain map \(a:C\to C'\) on graded modules and write
\(\widetilde d'\widetilde a-\widetilde a\widetilde d=\varepsilon^2 h\).
Taking the difference of the squares gives
\[
 \omega_{C'}a_F-a_F\omega_C=d'_F h_F+h_F d_F .
\]
First take \(a\) to be the identity and vary the lifts. Then take
\(a\) to be a homotopy equivalence between free models. These two
applications show that \(\omega_C\) defines a natural morphism
\(C_F\to C_F[2]\) in the derived category, independent of all choices.
It vanishes if \(C\) lifts as a perfect complex. The calculation
applies also to bounded free models of infinite rank. Indeed
a quasi-isomorphism between bounded complexes of projectives is a
homotopy equivalence.

For each twisted test \((X,\alpha)\) over \(R\), let
\(\operatorname{Perf}^{\mathrm{arc}}_R(X,\alpha)\subset \operatorname{Perf}^{\mathrm{cn}}_R(X,\alpha)\) consist of all complexes
\(E\) with the following property. For every \(F\) as above and every
\(R\)-map \(x:\operatorname{Spec} R_2(F)\to X\), put \(C=x^*E\)
and require
\begin{equation}\label{eq:per-arc}
 \dim_F H^0(C_F)=1\quad\Longrightarrow\quad
 \bigl(H^{-2}(C_F)\xrightarrow{\omega_C}H^0(C_F)\bigr)=0 .
\end{equation}
This selects a union of components preserved by graph pullback.
It is closed under direct sums since the obstruction is block
diagonal and, if the sum has one-dimensional \(H^0\), just one
summand contributes to it. For \(M\) in \eqref{eq:per-bad}, lift both
differentials to multiplication by \(\varepsilon\) in \(R_3(F)\).
Their composite is multiplication by \(\varepsilon^2\). Thus the
map in \eqref{eq:per-arc} is the identity of \(F\), and \(M\)
lies outside \(\operatorname{Perf}^{\mathrm{arc}}_R(\operatorname{Spec}R,0)\).

\begin{lemma}\label{lem:per-arc-descent}
The condition \eqref{eq:per-arc} is local for Nisnevich covers
and can be checked on a coordinate blowup and its center, with
arbitrary smooth parameters.
\end{lemma}

\begin{proof}
The source of \(x\) is henselian local, so \(x\) lifts through a
Nisnevich cover. For a coordinate blowup the ideal generated by
the images of the coordinates in \(R_2(F)\) is generated by one
of the images. Indeed the only ideals are \(0,(\varepsilon)\) and
the whole ring. If \(x_i\) generates this ideal choose \(v_j\) with
\(x_j=x_i v_j\) for \(j\ne i\), giving a lift to the \(i\)th chart
of the blowup. If all the values are zero the map factors through
the center. The parameter is unchanged in these lifts. Since the
condition selects whole components, the descent equivalences of
Proposition~\ref{prop:perfect-local} restrict to these subspaces.
\end{proof}

\subsection{Preservation by finite transfers}

\begin{lemma}\label{lem:per-arc-transfer}
For a twisted correspondence
\((X,\alpha)\xleftarrow{p} Z\xrightarrow{g}(Y,\gamma)\) over
\(R\) and \(E\in \operatorname{Perf}^{\mathrm{arc}}_R(Y,\gamma)\), the complex
\(Rp_*Lg^*E\) belongs to \(\operatorname{Perf}^{\mathrm{arc}}_R(X,\alpha)\).
\end{lemma}

\begin{proof}
Pull the correspondence back along \(x\) by derived base change.
By Lemma~\ref{lem:bounded-push} this computes the pullback of the
output complex, still in nonpositive degrees. The finite truncation
over \(R_2(F)\) splits into local Artin factors. The corresponding
clopen decomposition lifts to the derived scheme because its
underlying topological space is the space of its truncation.
The direct images add, so it suffices to treat a factor
for which the special fiber of the output has one-dimensional
\(H^0\).

Embed this factor in a smooth affine scheme over \(R_2(F)\),
retaining its label by using the graph in an affine chart of
\(Y_{R_2(F)}\) and adjoining affine coordinates. Near the unique
closed point \(w\) of the factor, its quasi-smooth closed immersion
is the derived zero scheme of a tuple \(G\), as in the proof of
Lemma~\ref{lem:equations}. Shrink the ambient scheme to
\(\operatorname{Spec}B\) so that the pullback of \(E\) is represented
by a bounded complex \(L^\bullet\) of finite free modules in
nonpositive degrees. As an \(R_2(F)\)-complex the output from
this factor is
\[
 C=\operatorname{Koszul}_B(G)\otimes_B L^\bullet .
\]
After shrinking again, an \'etale chart over affine space gives
a smooth lift \(\widetilde B\) over \(R_3(F)\) by invariance of
the \'etale site under nilpotent thickenings. Lift the functions
in \(G\) and the matrices of the differential of \(L^\bullet\)
to \(\widetilde B\). The square of the lifted total differential
is \(1\otimes\widetilde d_L^{\,2}\), since the Koszul differential
squares to zero and the cross terms cancel. The lifted terms
are free over \(R_3(F)\), possibly of infinite rank. Indeed
\(\widetilde B\) is flat over \(R_3(F)\). For a flat module over
this Artin local ring a lift of a basis of the reduction gives a
surjection from a free module by nilpotence of the maximal ideal.
Flatness implies that the kernel vanishes modulo this ideal and
hence vanishes. The lifted total differential therefore computes
\(\omega_C\), by independence of the bounded free model.

The augmentation and evaluation at \(w\) define a map
\[
             C_F\longrightarrow L^\bullet_w
                    =L^\bullet\otimes_B F
\]
which is an isomorphism on \(H^0\). Indeed,
nonpositivity means that the only boundaries in degree
zero come from the differential of \(L^\bullet\) and multiplication
by the entries of \(G\). Thus
\(H^0(C_F)=H^0(L^\bullet/\varepsilon L^\bullet)/(G)\).
This is a one-dimensional \(F\)-vector space
supported at \(w\), so its reduction to the residue field there
leaves it unchanged. The latter reduction is exactly
\(H^0(L^\bullet_w)\).

Lift \(w\) by smoothness to an \(R_3(F)\)-point of
\(\operatorname{Spec}\widetilde B\). Its reduction modulo
\(\varepsilon^2\) followed by the ambient label gives
\(y:\operatorname{Spec} R_2(F)\to Y\). Evaluating the lifted
matrices at the chosen point gives a lift of the graded differential
of \(y^*E\). The degree-two operator given by the square of the
lifted total differential preserves Koszul degree. On Koszul
degree zero, evaluation of its coefficient of \(\varepsilon^2\)
at \(w\) is the coefficient of \(\varepsilon^2\) in the square of
the evaluated matrices, by flatness of \(\widetilde B\). The
augmentation, zero on all negative Koszul degrees, therefore gives
a commutative square in the derived category of \(F\)
\[
 \begin{array}{ccc}
 C_F &\xrightarrow{\omega_C}& C_F[2]\\
 \downarrow && \downarrow\\
 L^\bullet_w&\xrightarrow{\omega_{y^*E}}& L^\bullet_w[2].
 \end{array}
\]
The lifted point need only lie in the ambient space, since the
augmentation uses vanishing of the equations at \(w\) on the
special fiber. The latter acts by zero from degree \(-2\)
to degree zero by \eqref{eq:per-arc}. The isomorphism on \(H^0\)
gives the same vanishing for \(C\).
\end{proof}

The two lemmas make \(\operatorname{Perf}^{\mathrm{arc}}_R\) an object of \(\mathcal G(\operatorname{Spec}R)\)
and the inclusion \(i:\operatorname{Perf}^{\mathrm{arc}}_R\to \operatorname{Perf}^{\mathrm{cn}}_R\) a morphism. The coherences
restrict since the prescribed subspaces are unions of components.
For a smooth \(k\)-test \(Y\), every complex in \(\operatorname{Perf}^{\leq0}(Y)^{\simeq}\)
pulls back to an object satisfying \eqref{eq:per-arc} on \(Y_R\).
In fact every \(k\)-map \(\operatorname{Spec} R_2(F)\to Y\) lifts to
\(\operatorname{Spec} R_3(F)\) by smoothness, and the complex pulls
back to this lift. Consequently the map
\(\operatorname{Perf}^{\mathrm{cn}}_k\to b_f^*\operatorname{Perf}^{\mathrm{cn}}_R\) of Section~\ref{sec:kbase} lands in
\(b_f^*\operatorname{Perf}^{\mathrm{arc}}_R\), where \(b_f^*\) is restriction along base change
of tests. In fact this subpresheaf is objectwise a union of
components, so the pointwise factorization also restricts all
naturality homotopies of Proposition~\ref{prop:perf-transfer}.
Taking its mate as in Section~\ref{sec:kbase} gives the
factorization in \(\mathcal G(\operatorname{Spec}R)\)
\begin{equation}\label{eq:per-arc-factor}
                 f^*\operatorname{Perf}^{\mathrm{cn}}_k\longrightarrow \operatorname{Perf}^{\mathrm{arc}}_R
                     \xrightarrow{i}\operatorname{Perf}^{\mathrm{cn}}_R .
\end{equation}

\subsection{Detection after adjoining adjoints}

For a categorical spectrum \(K\), write
\[
 K\boxtimes-:\mathcal G(\operatorname{Spec}R)
     \ \rightleftarrows\ \mathrm{PCatSH}(\operatorname{Spec}R):U_K
\]
for the adjunction induced by exterior product. By the Yoneda
calculation of Theorem~\ref{thm:compact}, \(U_K\) evaluates an object
\(H\) on \((X,\alpha)\) by taking the space
\(\operatorname{Map}_{\mathrm{CatSp}}(K,H(X,\alpha))\). We use
\(A=L_{\infty\text{-}\mathrm{adj}}\mathbb F\) and denote its
unit by \(u:\mathbb F\to A\).

\begin{lemma}\label{lem:per-arc-spans}
There is a map \(H'\to H\) in \(\mathrm{PCatSH}(\operatorname{Spec} R)\)
such that both \(U_A\) and \(U_{\mathbb F}\) identify it with
\(i:\operatorname{Perf}^{\mathrm{arc}}_R\to \operatorname{Perf}^{\mathrm{cn}}_R\). Under these identifications restriction along
\(u\) is the identity.
\end{lemma}

\begin{proof}
Take the iterated spans of Lemma~\ref{lem:span-test} on every
twisted test. At categorical level \(\ell\) impose the following
conditions on the apex \(N\) of each \(r\)-cell, counting an object
as its own apex.
\[
 \begin{array}{c|c|c}
       & H & H'\\ \hline
 r<\ell & N\simeq0 & N\simeq0\\
 r=\ell & N\in \operatorname{Perf}^{\mathrm{cn}}_R(X,\alpha) & N\in \operatorname{Perf}^{\mathrm{arc}}_R(X,\alpha)\\
 r>\ell & N\in\operatorname{Perf}^{\leq r-\ell}(X)
         & N\in\operatorname{Perf}^{\leq r-\ell}(X)
 \end{array}
\]
At \(r=\ell>0\) composition is direct sum over zero, so it
preserves \eqref{eq:per-arc}. At \(r>\ell\) the pullback of two
apices over a common boundary has upper Tor bound \(r-\ell\),
since that boundary has upper bound \(r-\ell-1\).
Degeneracies preserve the conditions. An invertible span has
both legs equivalences, so its apex satisfies the condition on
the corresponding boundary. Thus the Cartesian interval diagrams
in the proof of Lemma~\ref{lem:span-test} give complete higher
categories with these restrictions. Reversing a span gives both
adjoints, with unit and counit using its apex one dimension higher.
Taking endomorphisms of zero increments the ambient cell dimension
by one. The conditions depending on \(r-\ell\) therefore give
the categorical loop equivalences.

The transfer \(Rp_*Lg^*\) is exact, preserves the upper bounds
by Lemma~\ref{lem:bounded-push} and preserves the condition at
\(r=\ell\) by Lemma~\ref{lem:per-arc-transfer}.
Descent follows on each interval diagram by descent for perfect
complexes with Tor bounds and Lemma~\ref{lem:per-arc-descent}.
Indeed the extra conditions select components at individual
entries and their imposition is by pullbacks. Taking cores and
the right adjoint imposing globularity also preserve limits.
This yields \(H'\to H\) with all adjoints on every test. At
categorical level zero the map of cores is \(\operatorname{Perf}^{\mathrm{arc}}_R\to \operatorname{Perf}^{\mathrm{cn}}_R\).
Mapping out of \(\mathbb F\) gives these cores, and mapping out of
\(A\) gives the same cores by the universal property of adjoining
adjoints. These identifications are natural in all twisted tests.
\end{proof}

\begin{proof}[Proof of Theorem~\ref{thm:per-counter}]
The identities of \(\operatorname{Perf}^{\mathrm{arc}}_R\) and \(\operatorname{Perf}^{\mathrm{cn}}_R\) under the adjunction
of Lemma~\ref{lem:per-arc-spans} give a commutative square
\[
 \begin{array}{ccc}
 A\boxtimes \operatorname{Perf}^{\mathrm{arc}}_R &\xrightarrow{\ A\boxtimes i\ }& A\boxtimes \operatorname{Perf}^{\mathrm{cn}}_R\\
 \big\downarrow && \big\downarrow\\
 H' &\longrightarrow& H .
 \end{array}
\]
Apply \(\operatorname{Map}(\mathbf 1_R,-)\). The lower arrow is
the inclusion
\(\operatorname{Perf}^{\mathrm{arc}}_R(\operatorname{Spec} R,0)\to \operatorname{Perf}^{\mathrm{cn}}_R(\operatorname{Spec} R,0)\)
by the description of \(U_{\mathbb F}\).
Let \(m\) be the geometric section of \(\operatorname{Perf}^{\mathrm{cn}}_R\) represented by
\(M\). The right vertical map takes \(u\boxtimes m\) to \(M\)
by compatibility with restriction along \(u\).
By \eqref{eq:per-arc-factor} and Proposition~\ref{prop:per-base}
every section in the image of \(\rho_f\) maps in \(H\) into
\(\operatorname{Perf}^{\mathrm{arc}}_R(\operatorname{Spec} R,0)\). This misses \(M\) by the
calculation following \eqref{eq:per-arc}. Thus the component
of \(u\boxtimes m\) is missed by \(\rho_f\). By commutativity of
\eqref{eq:per-base}, any lift of the original section of
\(\mathrm{EKGL}_R\) along \(\sigma_f\) would give such a lift
along \(\rho_f\). This proves both assertions.
\end{proof}

\clearpage
\phantomsection


\addcontentsline{toc}{part}{References}
\begin{thebibliography}{99}
\setlength{\itemsep}{4pt}
\bibitem{virtual}
A.~A.~Khan and D.~Rydh, \emph{Virtual Cartier divisors and blow-ups},
Selecta Math. (N.S.) \textbf{31} (2025), Art.~67, \S2.3.
\href{https://arxiv.org/abs/1802.05702}{arXiv:1802.05702}.
\bibitem{khan-slices}
A.~A.~Khan, \emph{Algebraic $K$-theory of quasi-smooth blow-ups
and cdh descent}, Ann. Henri Lebesgue \textbf{3} (2020),
1091--1116.
\href{https://doi.org/10.5802/ahl.55}{doi:10.5802/ahl.55}.
\bibitem{filtered-dr}
T. Annala and P. Pstr\k{a}gowski, \emph{A note on weight filtrations at the characteristic}, Remark 3.17, equation (3.16). \href{https://arxiv.org/abs/2502.19626v4}{arXiv:2502.19626v4}.
\bibitem{annala-iwasa}
T.~Annala and R.~Iwasa, \emph{Motivic spectra and universality of \(K\)-theory}. \href{https://arxiv.org/abs/2204.03434}{arXiv:2204.03434}.
\bibitem{ahi}
T.~Annala, M.~Hoyois and R.~Iwasa, \emph{Algebraic cobordism and a Conner--Floyd isomorphism for algebraic \(K\)-theory}. \href{https://arxiv.org/abs/2303.02051}{arXiv:2303.02051}.
\bibitem{ati}
T.~Annala, M.~Hoyois and R.~Iwasa, \emph{Atiyah duality for motivic spectra}. \href{https://arxiv.org/abs/2403.01561}{arXiv:2403.01561}.
\bibitem{bachmann-real}
T.~Bachmann, \emph{Motivic and real \'etale stable homotopy theory},
Compos. Math. \textbf{154} (2018), 883--917.
\href{https://arxiv.org/abs/1608.08855}{arXiv:1608.08855}.
\bibitem{norms-motivic}
T.~Bachmann and M.~Hoyois, \emph{Norms in motivic homotopy theory},
Ast\'erisque \textbf{425} (2021), Appendix~A.
\href{https://arxiv.org/abs/1711.03061}{arXiv:1711.03061}.
\bibitem{bem-a1}
T. Bachmann, E. Elmanto and M. Morrow, \emph{$\mathbb A^1$-invariant motivic cohomology of schemes}. \href{https://arxiv.org/abs/2508.09915}{arXiv:2508.09915}.
\bibitem{bouis-kundu}
T. Bouis and A. Kundu, \emph{Beilinson--Lichtenbaum phenomenon for motivic cohomology}. \href{https://arxiv.org/abs/2506.09910}{arXiv:2506.09910}.
\bibitem{bouis-mixed}
T. Bouis, \emph{Motivic cohomology of mixed characteristic schemes}. \href{https://arxiv.org/abs/2412.06635}{arXiv:2412.06635}.
\bibitem{bouis-weibel}
T. Bouis, \emph{Weibel vanishing and the projective bundle formula for mixed characteristic motivic cohomology}. \href{https://arxiv.org/abs/2507.16501}{arXiv:2507.16501}.
\bibitem{clausen-mathew}
D.~Clausen and A.~Mathew, \emph{Hyperdescent and \'etale \(K\)-theory},
Invent. Math. \textbf{225} (2021), 981--1076.
\href{https://doi.org/10.1007/s00222-021-01043-3}{doi:10.1007/s00222-021-01043-3}.
\bibitem{unfurling}
B.~Cnossen, T.~Lenz and M.~Ramzi, \emph{Universality of Barwick's unfurling construction}. \href{https://arxiv.org/abs/2502.18278}{arXiv:2502.18278}.
\bibitem{conrad}
B. Conrad, \emph{Deligne's notes on Nagata
compactifications},
\href{https://math.stanford.edu/~conrad/papers/nagatafinal.pdf}{Corollary 2.6}.
\bibitem{dhi}
D.~Dugger, S.~Hollander and D.~C.~Isaksen, \emph{Hypercovers and simplicial presheaves}, Math. Proc. Cambridge Philos. Soc. \textbf{136} (2004), 9--51. \href{https://arxiv.org/abs/math/0205027}{arXiv:math/0205027}.
\bibitem{elmanto-morrow-equi}
E. Elmanto and M. Morrow, \emph{Motivic cohomology of equicharacteristic schemes}. \href{https://arxiv.org/abs/2309.08463}{arXiv:2309.08463}.
\bibitem{framed}
E.~Elmanto, M.~Hoyois, A.~A.~Khan, V.~Sosnilo and M.~Yakerson,
\emph{Motivic infinite loop spaces}, \S\S2.3 and 3.2.
\href{https://arxiv.org/abs/1711.05248}{arXiv:1711.05248}.
\bibitem{cobordism}
E.~Elmanto, M.~Hoyois, A.~A.~Khan, V.~Sosnilo and M.~Yakerson,
\emph{Modules over algebraic cobordism}, Forum Math. Pi \textbf{8}
(2020), e14, \S\S2--3 and Appendices~A--B.
\href{https://arxiv.org/abs/1908.02162}{arXiv:1908.02162}.
\bibitem{ggn}
D.~Gepner, M.~Groth and T.~Nikolaus, \emph{Universality of multiplicative
infinite loop space machines}, \S\S4--5.
\href{https://arxiv.org/abs/1305.4550}{arXiv:1305.4550}.
\bibitem{gheorghe-betti}
B.~Gheorghe, \emph{The motivic cofiber of \(\tau\)},
Doc. Math. \textbf{23} (2018), 1077--1127.
\href{https://ems.press/content/serial-article-files/26423}{Online edition}.
\bibitem{complex-finite}
G.-M.~Greuel, C.~Lossen and E.~Shustin, \emph{Introduction to Singularities and Deformations},
Springer, Berlin, 2007, Chap.~I, \S1.
\bibitem{sga-analytic}
A.~Grothendieck et al., \emph{Rev\^etements \'etales et groupe fondamental}
(SGA~1), Lecture Notes in Math. \textbf{224}, Springer, 1971, Exp.~XII, \S1.
\bibitem{haugseng-spans}
R.~Haugseng, \emph{Iterated spans and classical topological field theories},
Math. Z. \textbf{289} (2018), 1427--1488, \S\S5, 8 and 12.
\href{https://arxiv.org/abs/1409.0837}{arXiv:1409.0837}.
\bibitem{complex-mapping}
J.~Holstein and M.~Porta, \emph{Analytification of mapping stacks},
Algebr. Geom. \textbf{12} (2025), 13--83.
\href{https://doi.org/10.14231/AG-2025-002}{doi:10.14231/AG-2025-002}.
Numbering as in \href{https://arxiv.org/abs/1812.09300}{arXiv:1812.09300}.
\bibitem{gorenstein}
M. Hoyois, J. Jelisiejew, D. Nardin and M. Yakerson, \emph{Hermitian $K$-theory via oriented Gorenstein algebras}, Lemma 7.1. \href{https://arxiv.org/abs/2103.15474}{arXiv:2103.15474}.
\bibitem{sphere}
M. Hoyois, \emph{Remarks on the motivic sphere without $\mathbb A^1$-invariance}. \href{https://arxiv.org/abs/2410.16757}{arXiv:2410.16757}.
\bibitem{hoyois-nis}
M.~Hoyois, \emph{The six operations in equivariant motivic homotopy theory}. \href{https://arxiv.org/abs/1509.02145}{arXiv:1509.02145}.
\bibitem{reconstruction}
M. Hoyois, \emph{The localization theorem for framed motivic spaces}, Compos. Math. \textbf{157} (2021), 1--11. \href{https://doi.org/10.1112/S0010437X20007575}{Journal version}.
\bibitem{transfer-jouanolou}
M. Hoyois, \emph{The six operations in equivariant motivic homotopy theory}, Adv. Math. \textbf{305} (2017), 197--279, Proposition 2.20. \href{https://arxiv.org/abs/1509.02145}{arXiv:1509.02145}.
\bibitem{k-continuity}
A.~J.~Blumberg, D.~Gepner and G.~Tabuada, \emph{A universal characterization
of higher algebraic \(K\)-theory}, Geom. Topol. \textbf{17} (2013), 733--838.
\href{https://arxiv.org/abs/1001.2282}{arXiv:1001.2282}.
\bibitem{k-mult}
A.~J.~Blumberg, D.~Gepner and G.~Tabuada, \emph{Uniqueness of the multiplicative cyclotomic trace}. \href{https://arxiv.org/abs/1103.3923}{arXiv:1103.3923}.
\bibitem{langer}
A.~Langer, \emph{Lifting zero-dimensional schemes and divided powers},
\S4. \href{https://arxiv.org/abs/1711.05252}{arXiv:1711.05252}.
\bibitem{lurie-k}
J.~Lurie, \emph{Algebraic $K$-Theory}, Harvard Math 281, 2014.
\href{https://people.math.harvard.edu/~lurie/281notes/Lecture19-Rings.pdf}{Lecture~19,
\emph{Algebraic K-Theory of Ring Spectra}}, Proposition~13, and
\href{https://people.math.harvard.edu/~lurie/281notes/Lecture20-Lower.pdf}{Lecture~20,
\emph{Lower K-Groups of Ring Spectra}}, Proposition~1.
\bibitem{dag-analytic}
J.~Lurie, \emph{Derived Algebraic Geometry IX. Closed Immersions},
2011, \S\S11--12.
\href{https://people.math.harvard.edu/~lurie/papers/DAG-IX.pdf}{Online edition}.
\bibitem{higher-algebra}
J.~Lurie, \emph{Higher Algebra}, 2017. \href{https://www.math.ias.edu/~lurie/papers/HA.pdf}{Author\textquoteright s version}.
\bibitem{htt-slices}
J.~Lurie, \emph{Higher Topos Theory}, Annals of Mathematics Studies \textbf{170}, Princeton University Press, 2009. \href{https://www.math.ias.edu/~lurie/papers/HTT.pdf}{Online edition}.
\bibitem{internal-presentable}
L.~Martini and S.~Wolf, \emph{Presentable categories internal to an
\(\infty\)-topos}.
\href{https://arxiv.org/abs/2209.05103}{arXiv:2209.05103}.
\bibitem{gepner-heine-postnikov}
D.~Gepner and H.~Heine, \emph{Homotopy posets, Postnikov towers, and
hypercompletions of \(\infty\)-categories}.
\href{https://arxiv.org/abs/2603.09903}{arXiv:2603.09903}.
\bibitem{catsp}
N.~Masuda, \emph{The algebra of categorical spectra}. \href{https://arxiv.org/abs/2605.03114}{arXiv:2605.03114}.
\bibitem{mv}
F.~Morel and V.~Voevodsky, \emph{\(\mathbb A^1\)-homotopy theory of schemes}, Publ. Math. Inst. Hautes \'Etudes Sci. \textbf{90} (1999), 45--143.
\bibitem{complex-cotangent}
M.~Porta and T.~Y.~Yu, \emph{Representability theorem in derived analytic geometry},
J. Eur. Math. Soc. \textbf{22} (2020), 3867--3951.
\href{https://doi.org/10.4171/JEMS/998}{doi:10.4171/JEMS/998}.
Numbering as in \href{https://arxiv.org/abs/1704.01683}{arXiv:1704.01683}.
\bibitem{span-squares}
G. Raptis and W. Steimle, \emph{The span-squares adjunction}. \href{https://arxiv.org/abs/2606.10052}{arXiv:2606.10052}.
\bibitem{rezk}
C. Rezk, \emph{A Cartesian presentation of weak $n$-categories}, revised version, \S11. \href{https://arxiv.org/abs/0901.3602}{arXiv:0901.3602}.
\bibitem{robalo}
M.~Robalo, \emph{\(K\)-theory and the bridge from motives to
noncommutative motives}, Adv. Math. \textbf{269} (2015), 399--550,
Remark~2.10 and Corollary~2.22.
\href{https://doi.org/10.1016/j.aim.2014.10.011}{Journal version}.
\bibitem{scholze}
P. Scholze, \emph{Six-Functor Formalisms},
\href{https://ncatlab.org/nlab/files/Scholze-SixOperations.pdf}{Lecture VI}.
\bibitem{stacks}
The Stacks Project Authors, \emph{The Stacks Project}. \url{https://stacks.math.columbia.edu/}.
\bibitem{stefanich}
G.~Stefanich, \emph{Higher Quasicoherent Sheaves}, Ph.D. thesis, University of California, Berkeley, 2021. \url{https://escholarship.org/uc/item/19h1f1tv}.
\bibitem{tang}
L. Tang, \emph{The $\mathbb P^1$-motivic Gysin map}, Constructions 3.1 and 3.8, Theorems 3.9--3.10. \href{https://arxiv.org/abs/2604.24888}{arXiv:2604.24888}.
\bibitem{toen-approximation}
B.~To\"en, \emph{Proper local complete intersection morphisms preserve
perfect complexes}, Proposition~1.6.
\href{https://arxiv.org/abs/1210.2827}{arXiv:1210.2827}.
\bibitem{voevodsky}
V.~Voevodsky, \emph{Triangulated categories of motives over a field}, in \emph{Cycles, Transfers, and Motivic Homology Theories}, Ann. of Math. Stud. \textbf{143}, Princeton University Press, 2000, 188--238.
\bibitem{zavyalov}
B. Zavyalov, \emph{Poincar\'e duality in abstract
6-functor formalisms},
\href{https://bogdanzavyalov.com/refs/papers/duality_revised.pdf}{Section 2.3}.
\end{thebibliography}
\end{document}